\documentclass[11pt]{article}
\usepackage[margin=1.05in]{geometry}
\usepackage[T1]{fontenc}
\usepackage{amsmath,amssymb,amsthm,mathtools}
\IfFileExists{lmodern.sty}{\usepackage{lmodern}}{}
\IfFileExists{microtype.sty}{\usepackage{microtype}}{}
\usepackage{xcolor}
\usepackage[colorlinks=true,linkcolor=blue!42!black,citecolor=blue!42!black,urlcolor=blue!42!black,bookmarksdepth=2]{hyperref}
\hypersetup{pdftitle={Higher Brauer invariants and birational geometry},
 pdfauthor={Andrei V. Ershov},
 pdfsubject={Generic connective K-theory, zero-cycles and symmetric powers}}
\allowdisplaybreaks[2]
\newtheorem{theorem}{Theorem}[section]
\newtheorem{prop}[theorem]{Proposition}
\newtheorem{lemma}[theorem]{Lemma}
\newtheorem{cor}[theorem]{Corollary}
\newtheorem{degreecor}{Corollary}

\newtheorem{followcor}{Corollary}[theorem]
\newtheorem{followprop}[followcor]{Proposition}
\newtheorem{followthm}[followcor]{Theorem}

\newtheorem{detailprop}{Proposition}[followcor]
\newtheorem{detailthm}[detailprop]{Theorem}
\newtheorem{detailcor}[detailprop]{Corollary}
\newtheorem{liftcor}{Corollary}[detailprop]
\newtheorem{liftthm}[liftcor]{Theorem}
\newtheorem{liftprop}[liftcor]{Proposition}

\newtheorem{sixthm}{Theorem}
\newtheorem{sixprop}[sixthm]{Proposition}

\newtheorem{splitthm}{Theorem}

\newtheorem{splitcor}[splitthm]{Corollary}
\newtheorem{splitprop}[splitthm]{Proposition}
\theoremstyle{definition}
\newtheorem{detailexample}[detailprop]{Example}
\newtheorem{liftexample}[liftcor]{Example}
\newtheorem{sixexample}[sixthm]{Example}

\newtheorem{splitexample}[splitthm]{Example}
\newtheorem{example}[theorem]{Example}
\theoremstyle{remark}
\newtheorem{remark}[theorem]{Remark}
\newcommand{\Z}{\mathbb Z}
\newcommand{\Q}{\mathbb Q}
\newcommand{\C}{\mathbb C}
\newcommand{\F}{\mathbb F}
\newcommand{\PP}{\mathbb P}
\newcommand{\T}{\mathcal T}
\newcommand{\G}{\mathcal G}
\newcommand{\Br}{\operatorname{Br}}
\newcommand{\Tor}{\operatorname{Tor}}
\newcommand{\im}{\operatorname{im}}
\newcommand{\rk}{\operatorname{rk}}

\newcommand{\Aut}{\operatorname{Aut}}
\newcommand{\End}{\operatorname{End}}
\newcommand{\fib}{\operatorname{fib}}
\newcommand{\pic}{\operatorname{pic}}
\newcommand{\GL}{\mathrm{GL}}
\newcommand{\GaussP}[2]{\genfrac{[}{]}{0pt}{}{#1}{#2}_{p}}
\newcommand{\ku}{\mathrm{ku}}
\newcommand{\KU}{\mathrm{KU}}
\newcommand{\scs}{\mathrm{Spin}^c}
\newcommand{\alg}{\mathrm{alg}}
\newcommand{\et}{\mathrm{\acute et}}
\newcommand{\cO}{\mathcal O}
\newcommand{\ObRed}{\mathcal O^{\mathrm{red}}}
\newcommand{\ObBott}{\mathcal O^{\mathrm{Bott}}}
\newcommand{\Ccat}{\mathcal C}

\newcommand{\Sym}{\operatorname{Sym}}
\newcommand{\pt}{\mathrm{pt}}

\newcommand{\CH}{\mathrm{CH}}
\newcommand{\edBr}{\operatorname{ed}_{\C}}
\newcommand{\tdC}{\operatorname{trdeg}_{\C}}
\newcommand{\indBr}{\operatorname{ind}}
\newcommand{\LQ}{\mathrm{LQ}}
\newcommand{\gr}{\operatorname{gr}}
\newcommand{\resultpage}[1]{\hyperref[#1]{\pageref*{#1}}}
\title{Higher Brauer invariants and birational geometry\\[5pt]
\large Generic connective $K$-theory, zero-cycles and symmetric powers}
\author{Andrei V. Ershov}
\begin{document}
\maketitle
\begin{abstract}
For a smooth projective complex variety $X$ we study the image $J_p(X)$ of $\ku^4(X;\Q_p/\Z_p)$ on dense Zariski opens. It is the higher summand in the generic image of oriented $K$-theory twists trivialized after inverting $p$. The other summand is the $p$-primary algebraic Brauer group. We compare $J_p$ with ordinary coniveau quotients and give exact descriptions on fourfolds and at large primes.

For $p$ prime, $r\ge2$ and $m\ge3$ prime to $p$, we construct Brauer-trivial
unirational $X(p,r,m)$ of dimension $r(p+1)$ with point-supported torsion
order $p$. At $p=2$ we identify $J_2$ on every stable model with the
generic image of the degree-two comparison cokernel. A naturally
split Bott exact sequence relates successive even degrees and recovers
the filtration of $J_2$, which determines $r$ and $m$.

For \emph{every} $r\ge2$ and odd $m\ge3$, fix $X=X(2,r,m)$.
The classes $[\Sym^n X]$, $n\ge1$, are algebraically independent
over $\Z$ modulo the affine line. The stable birational type of a
product of these symmetric powers determines all sizes with multiplicity.

Divided powers of generic classes give motivic measures under which the Kapranov series is transcendental. For very general Ottem--Rennemo Fano varieties the unique nonzero unramified Brauer class on the $n$th symmetric power has index $2^n$ and essential dimension $2n$, even after odd-degree extensions. On products we compute the entire Brauer group. Its index distribution recovers all the sizes with multiplicity. This gives a negative answer over $\C$ to Shein's question on rationality of the stable birational zeta function of a smooth Fano variety.
\end{abstract}
\bigskip
\begin{center}
  \large\bfseries Guide to the main results
\end{center}
\begingroup\small
\setlength{\parindent}{0pt}\setlength{\parskip}{4pt}
\textbf{The naturally split Bott exact sequence.}
Theorem~\ref{thm:structure-intro} and Corollary~\ref{cor:bott-split-intro} (p.~\resultpage{cor:bott-split-intro}) identify the filtration of $J_2$ and its successive Bott projections. See the \hyperref[par:bott-degree-zero]{degree-zero proof} on p.~\resultpage{par:bott-degree-zero} and Theorem~\ref{thm:field-bott} for the sequence over a field.

\textbf{Symmetric powers at two.}
Theorem~\ref{thm:all-powers-intro} gives algebraic independence for every $r\ge2$.
Theorem~\ref{thm:all-powers} recovers all sizes. See the \hyperref[par:repeated-pair]{proof by supports}.
For height see Theorems~\ref{thm:height-rank} and~\ref{thm:generic-rank}, the \hyperref[prop:one-variable-rank]{one-variable formula}, \hyperref[prop:principal-ranks]{sharp degrees} and the \hyperref[par:binary-height]{binary proof} of Theorem~\ref{thm:height-one}.

\textbf{The higher invariant.}
Theorems~\ref{thm:ordinary} and~\ref{thm:bir} compare $J_p$ with ordinary cohomology and relative twists. For the Bott kernel see Proposition~\ref{prop:bott-kernel} and Theorems~\ref{thm:adams-intervals} (through dimension $4p-1$) and~\ref{thm:geometric-bott} (at two). See \hyperref[thm:valuation-difference]{valuations}, \hyperref[thm:greedy-prefix]{prefixes}, \hyperref[thm:section-polynomials]{sections}, the \hyperref[thm:relative-moment-sequence]{relative sequence}, \hyperref[thm:relative-splitting]{polynomial} and \hyperref[thm:weighted-splitting]{weighted} tests, \hyperref[thm:relative-minimality]{bounds} on \hyperref[prop:relative-split-family]{six nodes}, \hyperref[thm:relative-factors]{cyclic factors} and the \hyperref[thm:least-liftable-multiplier]{least multiplier} (\hyperref[par:scalar-extension]{extension} and \hyperref[par:cyclic-lift]{cyclic} proofs). For \hyperref[cor:lift-fibers]{rows} see \hyperref[thm:lift-nonsplitting]{nonsplitting}, \hyperref[thm:lift-orders]{orders}, \hyperref[thm:no-gap]{no gaps}, the \hyperref[thm:scalar-test]{test} for \hyperref[thm:scalar-orders]{scalar lifts}, \hyperref[thm:sharp-row-bounds]{minimality}, \hyperref[thm:six-node-orders]{six nodes} and \hyperref[par:eight-lifts]{eight lifts} for \hyperref[ex:multiplier-four]{multiplier four}.

\textbf{Unirational examples.}
Theorem~\ref{main} gives the construction, Theorem~\ref{thm:all-point}
the exact support orders and Theorem~\ref{thm:two-filtration} the full filtration at two.
For sixfolds see also the \hyperref[par:degree-two]{degree-two proof} on p.~\resultpage{par:degree-two}.

\textbf{Smooth Fano varieties.}
Theorem~\ref{thm:fano-intro} answers Shein's question.
The \hyperref[par:short-fano]{short proof by Brauer indices} on
p.~\resultpage{par:short-fano} is independent of connective theory.
For details see Section~\ref{sec:fano} (p.~\resultpage{sec:fano}).
\par\endgroup

\clearpage
\begingroup
\makeatletter
\renewcommand*\@pnumwidth{2.1em}
\renewcommand*\l@section[2]{\addvspace{2pt}\@dottedtocline{1}{0em}{2.2em}{\bfseries #1}{\bfseries #2}}
\renewcommand*\l@subsection{\@dottedtocline{2}{2.2em}{3.0em}}
\makeatother
\small\tableofcontents
\endgroup
\clearpage

\section{Introduction}

A smooth projective rational complex variety has trivial algebraic
Brauer group. The converse fails even for unirational varieties.
A natural question is whether the Brauer group belongs to a larger
invariant which can see some of these failures. There is a reason
to look in topological $K$-theory. A matrix algebra bundle of degree $n$ gives a twist and a rank-$n$ section. Dividing the section by $n$ trivializes the twist after inverting $n$.
The two pieces of information can behave very differently on dense
open sets. An absolute torsion twist becomes trivial after shrinking. A class that remembers the chosen trivialization can survive.

Throughout, $X$ is smooth, projective and integral over $\C$ unless
specified otherwise. Write $F=\C(X)$, $D_p=\Q_p/\Z_p$, and
let $\eta$ mean the direct limit over nonempty Zariski opens of
the indicated cohomology of complex points. Write $\Br(X)=
\Br_{\alg}(X)$ for the cohomological algebraic Brauer group.
Our main object is
\[
 \boxed{J_p(X)=\im\big(\ku^4(X;D_p)\longrightarrow
                   \ku^4_\eta(F;D_p)\big).}
\]
Here $\ku$ is connective complex $K$-theory. The generic group
uses the Betti topology on opens throughout. In particular it is
different in definition from algebraic $K$-theory of the field.
The image remembers which generic classes have a global lift.
The generic images carry pullbacks for dominant rational maps. Birational changes of smooth projective model and products with projective spaces induce isomorphisms. The restriction to dominant maps is important. A map with image in a proper closed subset need not meet an open on which a class has been trivialized.

\paragraph{The relation with Brauer groups.}
Let $l\ge2$ be prime to $p$. The homotopy fiber of localization
from oriented $\KU[1/l]$-twists to oriented $\KU[1/lp]$-twists
classifies relative trivializations. Taking the generic image of
this group gives, after choosing a prime-local identification of
the higher factor,
\[
 \boxed{\mathcal G_p(X)\cong\Br(X)[p^\infty]\oplus J_p(X).}
\]
Here and below $[p^\infty]$ denotes primary torsion.
The first summand follows from Kummer theory. The second follows
from the connected units of $K$-theory. This explains both the
coefficient group and the degree shift. The construction was
suggested by the rank sections attached to lax algebra bundles
(LABs). Only the final interpretation in terms of finite diagrams
uses their classification.

\paragraph{What does the higher invariant measure?}
For ordinary cohomology write
\[
 C_p^i(X)=H^i(X;D_p)/N^1H^i(X;D_p),
\]
where $N^1$ means classes vanishing off some proper closed subset.
Thus $C_p^i$ is a familiar coniveau quotient. It embeds in
unramified field cohomology by properness. We do not assume that
every unramified class comes from the cohomology of $X$.
This distinction also occurs in the Bloch--Ogus theory and in
refined unramified cohomology \cite{BO,Schreieder,Voisin}.

\newpage
\begin{theorem}[Comparison with ordinary invariants]\label{thm:ordinary}
Write $d=\dim X$. Then $J_p=0$ for $d\le3$. For $d=4$ and
every prime, $J_p(X)=C_p^4(X)$ via the first edge. For $p\ge d$
there is a natural identification, on varieties of dimension at most
$d$, after fixing coefficient conventions,
\[
 J_p(X)\simeq\bigoplus_{2\le j\le\lfloor d/2\rfloor} C_p^{2j}(X).
\]
For all primes the global skeletal filtration gives a descending
sequence of stable birational subgroups of $J_p$.
\end{theorem}
The proof occupies Sections~\ref{sec:generic}--\ref{sec:fkw}.
Thus in a substantial range the ordinary groups already determine
the answer. Outside this range the lifting conditions and extensions
in connective theory require attention. We leave open whether two
varieties with identical ordinary generic groups can be distinguished
by the abstract group $J_p$. The term higher Brauer invariant here
refers to the relative topological construction. Other uses include
higher étale motivic groups $H^{2i+1}_L(X,\Z(i))$ \cite{Jahn}
and the torsion twists of Dadarlat--Pennig \cite{DP}. We make
no identification with those definitions.

\paragraph{Two filtrations on the generic image.}
Write $F^i$ for the skeletal filtration and $F^i_\eta$ for its direct
limit over opens. For $a\ge2$,
\[
 \underbrace{\im\big(F^{2a}\ku^4(X;D_p)\longrightarrow
              \ku^4_\eta(F;D_p)\big)}_{J_p^{[2a]}(X)}
 \ \subseteq\ J_p(X)\cap F^{2a}_\eta .
\]
On the left a class must have a lift in filtration at least $2a$ on $X$.
On the right the filtration condition applies only after shrinking.
If a class on the left has zero degree-$2a$ field term, its generic
filtration rises to at least $2a+2$ since the odd graded group vanishes. The obstruction to raising its global
filtration lies in
\[
  \ObBott_a(X)=
  \frac{J_p^{[2a]}(X)\cap F^{2a+2}_\eta}{J_p^{[2a+2]}(X)}.
\]
This Bott kernel on generic classes modulo global lifts
(Proposition~\ref{prop:bott-kernel}) also has a description by
supports (Corollary~\ref{cor:coniveau-edge}). The Bott cokernel
strictly contains the graded comparison cokernel exactly when $2a\le d$
(Theorem~\ref{thm:cokernel-size}). The latter cokernel and $\ObBott_a(X)$
are finite $p$-groups. The two filtrations agree if $d\le2p+1$
(Theorem~\ref{thm:finite-graded} and Corollary~\ref{cor:graded-splitting}).
For $2p+2\le d\le4p-1$ the quotient of the right side of the
inclusion above by the left is canonically a direct sum of obstruction
spaces over $\F_p$
(Theorem~\ref{thm:adams-intervals}). In dimensions $2p+2$ and $2p+3$
only $\ObBott_2(X)$ can occur (Corollary~\ref{cor:first-discrepancy}).
In our examples at $p=2$ both filtrations agree for every number of
blocks, including outside these dimension ranges
(Theorem~\ref{thm:two-filtration}).

\paragraph{The geometric result.}
The main construction produces many classes that admit global
connective lifts. For precision define
\[
 L_p^s(X)=\im\big((\ku/p)^s(X)\to H^s(X;\F_p)
                       \to H^s(F;\F_p)\big),
\]
where the first map is Postnikov truncation and the last group is
Galois cohomology. We fix compatible roots of unity over $\C$ and suppress
Tate twists when using symbols.
\par\newpage
\begin{theorem}\label{main}
Fix a prime $p$, an integer $r\ge2$ and an integer $m\ge3$ prime to $p$.
There is a smooth projective unirational $X=X(p,r,m)$ of dimension
$r(p+1)$ admitting a rational parametrization of degree $p^r$, with
\[
 \Br(X)=0,\qquad
 \dim_{\F_p} L_p^{2r}(X)\ \ge\
 B(m,r)=\frac{(m-1)^r+(m-1)(-1)^r}{m}.
\]
Here $\Br$ is the cohomological algebraic Brauer group. For every
smooth projective $X'$ stably birational to $X$ the following hold.
\begin{enumerate}
\item The same lower bound holds for $L_p^{2r}(X')$.
The group $J_p(X')$ is finite elementary abelian of rank at least
$B(m,r)$, with $(\Z/p)^{B(m,r)}$ in filtration $2r$.
For fixed $p,r$ these groups take infinitely many isomorphism types,
giving infinitely many stable birational types.

\item The essential $\CH_0$-dimension of $X'$ is at least $2r$.
Its integral $H^{2r+1}$ has $p$-rank at least $B(m,r)$ in torsion.
\item The cokernel of
$K_{2r-2}^{\rm alg}(X';\Z/p)\to(\KU/p)^{-(2r-2)}(X')$
has an elementary abelian subgroup of rank at least $B(m,r)$.
In particular $d_{\LQ}(X')\ge2r$ in the convention of
Addington--Elmanto \cite{AE}.
\end{enumerate}
\end{theorem}

\paragraph{Structure of the proof of Theorem~\ref{main}.}
Lemma~\ref{block} and the cyclic quotient in Section~\ref{sec:quotient}
give the parametrization and Brauer vanishing. Lemmas~\ref{symbols}
and~\ref{lem:global-lifts} give independent field classes and global
connective representatives of their traces. Proposition~\ref{prop:detect}
then gives the subgroup in filtration $2r$. The Bockstein argument
in Section~\ref{sec:lifts} gives the integral torsion estimate, and
Theorem~\ref{thm:ql} detects the classes in the comparison cokernel.

\paragraph{Exact support order.}
Write $\Tor^{(i)}$ for the least positive coefficient in a diagonal
relation on support of dimension at most $i$ (Section~\ref{sec:diagonal}).
For $X$ and every stable model $X'$ as above, Theorem~\ref{thm:all-point}
gives
\[
                 \boxed{\Tor^{(i)}(X')=p\qquad(0\le i<2r).}
\]
On the product of the blocks, replacing one generic coordinate at a
time by a constant gives coefficient $p$ on point support.
Descent gives $mp$, and the rational parametrization gives $p^r$.
Their gcd is $p$. Theorem~\ref{thm:diag} gives the lower bound.
For the sixfolds the least parametrization degree is still either
two or four.

\paragraph{The full filtration at two.}
For $X=X(2,r,m)$, $m\ge3$ odd, Theorem~\ref{thm:two-filtration} gives
\[
 \boxed{\quad J_2(X)\cong(\Z/2)^{m^{r-1}-1},\qquad
 \dim_{\F_2}J_2^{[2a]}(X)=\sum_{j=a}^r\binom rj B(m,j)
 \quad(a\ge2).\quad}
\]
Each summand counts the invariant products using exactly $j$ positions.
The highest nonzero level recovers $r$, and the rank then recovers $m$.
For $X_m=X(2,2,m)$ the generic edge identifies all of $J_2$ with the
degree-four image (Theorem~\ref{thm:six-rank}). Thus
$J_2(X_m)\cong(\Z/2)^{m-1}$ and $J_2^{[6]}(X_m)=0$. For $m=11$ the
rank is ten on every smooth projective stable model.
Theorem~\ref{thm:structure-intro} gives a second interpretation of
each filtration subgroup in terms of the comparison map.

\newpage
\pdfbookmark[2]{The higher Brauer invariant and the split Bott sequence}{hbIntroStructure}
\subsection*{The higher Brauer invariant and the split Bott sequence}

For the varieties $X(2,r,m)$, the entire filtered group $J_2$ can
be read from the comparison between algebraic and topological
$K$-theory. The key is to ask which failures of surjectivity persist
on passing to the function field.

Let $X'$ be a smooth projective stable model of $X=X(2,r,m)$, and
write $F=\C(X')$. In degree $i\ge0$ consider the comparison maps
\[
 \begin{aligned}
 \mathrm{comp}_{X',i}\colon K_i^{\alg}(X';\Z/2)
     &\longrightarrow(\KU/2)^{-i}(X'),\\
 \mathrm{comp}_{F,i}\colon K_i^{\alg}(F;\Z/2)
     &\longrightarrow(\KU/2)^{-i}_\eta(F).
 \end{aligned}
\]
Write $D_i(X')$ for the image of the first cokernel in the second
under restriction. Thus two global topological classes give the same
element of $D_i(X')$ exactly when their difference becomes algebraic
on some dense open. The argument $X'$ distinguishes the comparison
image $D_2(X')$ from the coefficient group $D_2=\Q_2/\Z_2$.
For the ordinary mod-two image use the notation
\[
 \mathcal W_s(X')=\im\big(H^s(X';\F_2)\longrightarrow H^s(F;\F_2)\big).
\]

\begin{followthm}[The structural isomorphism at two]\label{thm:structure-intro}
Fix $r\ge2$ and odd $m\ge3$. For every $X'$ as above and $q\ge0$,
put $a=\max\{2,q+1\}$. With the chosen coefficient conventions
there are natural isomorphisms
\[
 \boxed{\displaystyle
 D_{2q}(X')\ \simeq\ \bigoplus_{j=a}^r\mathcal W_{2j}(X')
            \ \simeq\ J_2^{[2a]}(X').}
\]
In particular
\[
 D_0(X')\simeq D_2(X')\simeq J_2(X'),\qquad
 D_{2q+1}(X')=0 .
\]
\end{followthm}

\begin{followcor}[The naturally split Bott exact sequence]
\label{cor:bott-split-intro}
For $X'$ as in Theorem~\ref{thm:structure-intro} and every $q\ge0$,
multiplication by the topological Bott class induces a short exact
sequence
\[
 \boxed{\quad 0\longrightarrow\mathcal W_{2q+2}(X')
 \longrightarrow D_{2q}(X')
 \xrightarrow{\ \beta\ } D_{2q+2}(X')\longrightarrow0 .\quad}
\]
The sequence and its splitting are natural for dominant rational
maps between these models.
\end{followcor}

In the direct sum above, $\beta$ discards the summand $j=q+1$.
Its section puts zero in that position. The map
$D_0(X')\to D_2(X')$ is an isomorphism since $\mathcal W_2(X')=0$.
Under the identification with $J_2$ the sections are the inclusions
of successive filtration subgroups.

Theorem~\ref{thm:field-coker} computes the dimensions. The
\hyperref[par:global-cokernel-line]{projective line example}
distinguishes the full cokernel from its generic image.
Theorem~\ref{thm:structure} constructs both isomorphisms from the same
product of integral winding classes, shifted by different Bott powers.
Proposition~\ref{prop:direct-comparison} gives a direct construction
using the unique representative in high filtration.
Theorem~\ref{thm:bott-split} proves the exact sequence.
The \hyperref[par:bott-degree-zero]{degree-zero proof} on
p.~\resultpage{par:bott-degree-zero} gives the section directly
from this representative. Corollary~\ref{cor:edge-coset}
describes the ambiguity when only the ordinary edge is fixed.

\paragraph{What a change of degree detects.}
For $X(2,3,3)$, the three pairs of blocks contribute six dimensions
in degree four and the triple contributes two in degree six. Thus
\[
 D_2(X)\simeq\mathcal W_4(X)\oplus\mathcal W_6(X),\qquad
 D_4(X)\simeq\mathcal W_6(X),\qquad D_6(X)=0 .
\]
The map $D_2(X)\to D_4(X)$ forgets the pairs and retains the triple.
The vanishing of $D_6$ allows global classes that disappear over the field.

\newpage

The construction also gives faithful
nonlinearizable birational actions of elementary abelian groups.
Section~\ref{sec:conics} applies specialization of zero-cycles
to deform the two conics of the sixfold construction. In that family the obstruction on very general fibers is a statement about the diagonal. The nonzero connective classes used in its proof live on a resolution of the special fiber.

Section~\ref{sec:finite} returns to finite matrix diagrams. For fixed $p,r,l$, the independent classes in the construction admit representatives at one common initial matrix size, independent of $m$ (Corollary~\ref{cor:uniform-rank}). The proof gives existence through a finite skeleton. Determining the least such size is a further problem.

\paragraph{Symmetric powers.}
A different way to vary the example is to keep a single $X$ and
consider configurations of more and more points. For a smooth projective
model $Z_n$ of $\Sym^n X$, marking one point gives an injection
$J_p(X)\hookrightarrow J_p(Z_n)$. To distinguish the different $n$
we use operations on its leading classes. The results of
Section~\ref{sec:sym} include the following.

\begin{theorem}[Symmetric powers of a fixed sixfold]\label{thm:symintro}
Take $X=X(2,2,3)$. For every $n\ge1$ the variety $Z_n$ is unirational,
$\Br(Z_n)=0$, and
\[
  \dim_{\F_2}H^{4n}_{\rm nr}(\C(Z_n)/\C,\F_2)\ge n+1,\qquad
  \operatorname{essdim}_{\CH_0} Z_n\ge4n .
\]
The $Z_n$ are pairwise stably birationally inequivalent. The Kapranov
series $\sum_{n\ge0}[\Sym^n X]t^n$ is irrational even modulo the class
of the affine line.
\end{theorem}

Theorem~\ref{thm:symcriterion} gives the criterion for distinguishing
sizes, and Corollary~\ref{cor:symcyclic} verifies its hypotheses.
Theorem~\ref{thm:symtrans} proves the assertion about the series.
For example, the degree-$12$ classes on $Z_3$ alone would give an
inconclusive comparison with $Z_2$, which has dimension twelve. The
proof compares the same finite-dimensional invariant on the two
models. Its restriction after adding a point is onto, and we find
four independent elements of the kernel.

\pdfbookmark[2]{Algebraic independence for every number of blocks at two}{hbAllIntro}
\begin{followthm}[Algebraic independence at two]\label{thm:all-powers-intro}
Fix \emph{any} $r\ge2$ and odd $m\ge3$, and set $X=X(2,r,m)$.
The classes
\[
 \boxed{\quad [\Sym^n X]\quad(n\ge1)
     \quad\text{are algebraically independent over }\Z
     \text{ in }K_0(\mathrm{Var}_{\C})/(\mathbb L).\quad}
\]
More precisely, two finite products of positive symmetric powers of
this fixed $X$ are stably birational if and only if their multisets
of sizes agree.
\end{followthm}

\noindent
Here $\mathbb L=[\mathbb A^1]$. Theorem~\ref{thm:all-powers} proves
the assertion by recovering, for every $j\ge1$, the number of factors
of size at least $j$. See also the
\hyperref[par:ordinary-pair-input]{ordinary cohomology proof of the pair decomposition}. For $j=1$ we use the dimension of
$\mathcal W_4$, the image of global mod-two cohomology in degree four
at the generic point. For $j\ge2$ we first divide out the span of
classes of height $<j$, where $H(v)=\max\{a:\gamma_a(v)\ne0\}$ and
$\gamma_0=1$. Both dimensions count the indicated factors with the
same multiplier $\binom r2(m-1)$.

\paragraph{The more precise distribution for sixfolds.}
For $X_m=X(2,2,m)$ and $P=\prod_{i=1}^b Z_{n_i}(X_m)$,
Theorems~\ref{thm:six-marked} and~\ref{thm:six-heights} give
\[
 \sum_{v\in\mathcal W_4(P)}z^{H(v)}
      =\prod_{i=1}^b\bigl(1+(2^{m-1}-1)z^{n_i}\bigr).
\]
Here every nonzero input on $Z_n(X_m)$ has height $n$. With four
blocks the heights can already differ on $X$ itself. The span in
the general argument is essential. The inputs have global connective
lifts. Whether the divided squares also lift in degree eight remains open.

\newpage
\paragraph{A smooth Fano fourfold and Shein's question.}
Shein asks whether the stable birational zeta function of every
smooth Fano variety is rational \cite[Question~4.2]{Shein}.
The answer over $\C$ is negative. In our examples the nonzero
Brauer class on each positive symmetric power is unique, and its
index records the number of points. Write $\edBr$ for the least
transcendence degree of a field of definition over $\C$ and
$\edBr(-;2)$ for the minimum after finite odd-degree extensions.

\begin{theorem}[Brauer indices and irrationality for smooth Fano varieties]
\label{thm:fano-intro}
Let $a\ge5$ and let $T_a$ be the very general Ottem--Rennemo
section of dimension $2a-6$ described in Section~\ref{subsec:symfano}.
For $n\ge1$ let $Z_n$ be a smooth projective model of $\Sym^nT_a$.
Its Brauer group has order two. For its generator $w_n$, viewed
over $\C(Z_n)$, one has
\[
 \boxed{\indBr(w_n)=2^n,\qquad
        \edBr(w_n;2)=\edBr(w_n)=2n .}
\]
For $P=\prod_{i=1}^b Z_{n_i}$ with $n_i>0$ the full group is
$\Br(P)\cong(\Z/2)^b$ and
\[
 \sum_{\beta\in\Br(P)}z^{\log_2\indBr(\beta_{\C(P)})}
      =\prod_{i=1}^b(1+z^{n_i}).
\]
The classes $[\Sym^n T_a]$, $n\ge1$, are algebraically independent
over $\Z$ modulo the class of the affine line. Both the stable
birational and the Kapranov zeta functions of $T_a$ are irrational.
In particular $T_5$ gives a smooth Fano fourfold with these properties.
\end{theorem}

\pdfbookmark[2]{A short proof of irrationality by Brauer indices}{hbShortFano}
\phantomsection\label{par:short-fano}
\paragraph{A short proof of irrationality by Brauer indices.}
For Shein's question $a=5$ suffices. Mark one of $n$ points and
corestrict the quaternion algebra of the ruling conic. This is the map
$\lambda$ of \cite[Section~4.1 and Theorem~4.5]{LLZ}. The resulting
algebra of degree $2^n$ becomes division after ordering the points
by Lemma~\ref{lem:ORtest}. Since scalar extension cannot increase the
index, $\indBr(w_n)=2^n$. On ordering all the points of $P$, each
selected tensor product embeds in the full division algebra by inserting
units. Thus the sum over $I$ has index $2^{\sum_{i\in I}n_i}$.
By \eqref{eq:LLZ} and Section~\ref{subsec:brauer-products}, these sums
exhaust $\Br(P)$. Proposition~\ref{prop:ORsection} gives the same
group calculation independently of the index, using a
\hyperref[par:ORslice]{coordinate slice} or a
\hyperref[par:ORdistinct]{slice with distinct fixed points}.

The distribution \eqref{eq:ORindexpoly} is a stable birational invariant.
Indeed, the unramified Brauer group is stable birationally invariant
and division algebras remain division on adjoining variables.
The least positive exponent and its coefficient
recover the smallest size and its multiplicity. Cancelling those factors
and repeating recovers the multiset. Distinct monomials in the
positive-degree coefficients of the stable birational series thus give
distinct basis elements of the monoid ring $\Z[\mathrm{SB}]$.
By Proposition~\ref{prop:ORhankel} every finite square Hankel minor
is nonzero. Rationality gives an eventual recurrence solved for the
newest coefficient, forcing a minor to vanish. This proves irrationality
without connective $K$-theory,
divided powers or essential dimension. By \eqref{eq:shein} the
Kapranov series reduces to this series modulo $\mathbb L$, so it too
is irrational.

\paragraph{Two further conclusions.}
Even after an odd-degree extension, defining $w_n$ requires $2n$
parameters. The lower bound allows every Brauer class over a field
of definition that restricts to the given class, with no prior
restriction on its exponent. Theorem~\ref{thm:ORzeta} treats all
sums on products.
Theorem~\ref{thm:symtrans} proves transcendence over $\mathcal K_2(t)$
for $\mu_{2,2}Z(T_a,t)$ and likewise for the Brauer-trivial sixfolds
using $\mu_{2,4}$. Rationality of either original series would imply
rationality of its image, since a ring homomorphism preserves units.

\paragraph{Relation to earlier work.}
Peyre's examples for the linear Noether problem and the higher
examples of Asok and Schreieder show the power of unramified
cohomology beyond degree two \cite{Peyre,Asok,Sch}. In particular,
nonzero higher classes on unirational varieties have extensive
precedents. Here we impose a global lifting condition and control
the rank while keeping the dimension and parametrization degree
fixed. The unramified symbols alone obstruct stable rationality.
The lifts are used to bound the comparison cokernel uniformly over
the stable birational class. This bears on the question raised by
Addington--Elmanto about the effect of higher classes on comparison
\cite[Section 4.5, preprint]{AE}. We treat different examples.

Litt \cite{Litt} and Shein \cite{Shein} study stabilization and
rationality of symmetric powers using differential forms and
plurigenera. These tests do not distinguish our rationally connected
examples. We use Vial's divided powers \cite{Vial} on unramified
classes, with the configuration-space transfers of
\cite[Section~7]{RW}. The Brauer group calculation for symmetric
powers follows from Liang--Liu--Zhang \cite{LLZ}. The passage from
smooth models to the classes of singular symmetric powers uses
Shein's resolution theorem \cite{Shein}. For the lower bound on
the index we give both a field embedding and a
\hyperref[par:ORideals]{specialization of right ideals} on the family
of linear sections. We give two proofs of the
essential dimension bound. The first adapts the method of Ofek and
Reichstein \cite{OfR} to a field embedding that moves the complex
parameters of the linear section. The second specializes the descent
data to a residue field where their valuation theorem applies directly.

\paragraph{Idea of the construction.}
A block $Y$ carries $m$ Brauer symbols in cyclic order, with their
sum zero. A product of $r$ blocks is divided by simultaneous rotation.
No individual degree-two class survives. In degree $2r$ the
invariant tensors have dimension $B(m,r)$. A degeneration turns
the residue test into the incidence matrix of a polygon. Its rank
proves that none of the predicted independent tensors is lost in
the field. Transfer of a global lift then produces the required
classes on a smooth quotient model. The comparison argument for
sixfolds needs only the degree-two calculation by Matsumoto,
norm residue and comparison over the point.

\paragraph{Conventions.}
$E/n$ denotes the cofiber of $n$ on a spectrum $E$.
$E$ with coefficients $D_p$ is the cofiber of $E\to E[1/p]$,
equivalently the filtered colimit of $E/p^a$ with the coefficient inclusions. We denote it by $(E;D_p)$, using
$\Z[1/p]/\Z\cong\Q/\Z_{(p)}\cong\Q_p/\Z_p=D_p$.
Write $\Tor$ for torsion, $[p^\infty]$ for primary torsion and
$R=\Z[1/l]$. We use cohomological grading and the Bott generator
in degree $-2$. AHSS stands for Atiyah--Hirzebruch spectral sequence.
All statements about birational invariance concern smooth projective
models. A dominant rational map induces generic restriction by
passing to opens. Stable invariance includes compatibility with
adjoining independent variables.
\section{What survives on dense opens?}\label{sec:generic}
For $F=\C(X)$ and a topological cohomology theory $E$ write
\[
 E^j_\eta(F)=\varinjlim_{\emptyset\ne V\subset X} E^j(V(\C)),
\]
over Zariski opens ordered by shrinking. The same notation applies to
sets of homotopy classes. Birational models have cofinal systems after
passing to a common open. The symbol $\eta$ denotes this operation, not
a chosen complex point. Smooth affine opens are cofinal and have CW
dimension at most $\dim_\C X$ by the affine Lefschetz theorem. All opens
have finite CW type. The colimit of skeletal AHSS filtrations is bounded
in each total degree. Naturality here uses cellular approximation, or
equivalently the Postnikov filtration of the coefficients.

\begin{lemma}[Generic symbols]\label{lem:symbols}
For $n>1$, every class of $H^i_\eta(F;\Z/n)$ is a sum of reductions
of integral classes pulled back from the top class of $S^i$ on a
sufficiently small open (use constants for $i=0$).
Suppose each coefficient group of a spectrum $E$ is free abelian of finite rank. Then for \emph{every} integer $n>1$ and every $j$ the map
\[
 E^j_\eta(F)\longrightarrow (E/n)^j_\eta(F)
\]
is surjective and the generic finite-coefficient AHSS collapses at $E_2$.
If instead the coefficients are finite free $R=\Z[1/l]$-modules, the same assertions hold for $(n,l)=1$. Multiplication by every prime dividing $l$ is already an equivalence on such an $E$.
\end{lemma}
\begin{proof}
Choose compatible primitive roots of unity to identify finite Tate
twists over $\C$. Comparison on opens and continuity of étale
cohomology identify the group with
$H^i_{\et}(F,\mu_n^{\otimes i})$. The norm residue theorem
\cite{NR} gives sums of symbols of nonzero rational functions.
Shrink until the functions are units. Each Kummer class is the reduction
of the integral winding class under the map to $\C^\times$. A product
of $i$ such classes is pulled back under the map to the real torus
followed by a degree-one collapse to $S^i$.

The coefficient of $E/n$ in each degree is the corresponding coefficient
of $E$ modulo $n$. On every diagonal of the generic AHSS each term at
$E_2$ is generated by these symbols with coefficients. Every generator
comes from a suspended coefficient on a sphere, which lifts integrally
and survives there by the basepoint splitting. By naturality all
outgoing differentials in the colimit vanish, first on page two and
then inductively on every page. This handles incoming differentials as
well. Subtract lifts one filtration at a time. The uniform dimension
bound and exactness of filtered colimits finish the proof. In the integral case this works for all $n$, while for an $R$-basis we use $R/nR=\Z/n$ when $(n,l)=1$. A prime inverted on all the homotopy groups acts invertibly on the spectrum. This argument uses no multiplicative structure on $E/n$.
\end{proof}

For $E=H\Z,\ku,\KU$, surjectivity in degree $j-1$ makes the connecting map to $E^j_\eta(F)$ zero, so the latter group has no $n$-torsion for any $n>1$. Write $A^j=E^j_\eta(F)$. In the coefficient sequence we consequently have
\[
  (E/p^v)^j_\eta(F)=A^j/p^v A^j,\qquad
  [x]_{p^v}\longmapsto[px]_{p^{v+1}}.
\]
The indicated transition is injective by torsion-freeness. Thus every finite stage injects into generic cohomology with $D_p$ coefficients. The same proof applies to the $R$-localized theories for $p\nmid l$. Filtered colimits of the finite-coefficient spectral sequences give generic collapse also for $D_p$. For varying Tate twists the transition maps here are the additive coefficient inclusions in the chosen coordinates.

\subsection{Global lifts and the Bott filtration}\label{subsec:bott-filtration}

For $a\ge2$ set
\[
 J_p^{[2a]}(X)=\im\big(\ku^{2a}(X;D_p)
 \xrightarrow{\beta^{a-2}}\ku^4(X;D_p)
 \longrightarrow\ku^4_\eta(F;D_p)\big).
\]
Thus $J_p^{[4]}=J_p$. On any finite CW complex $S$ the image
of the Bott map here is exactly $F^{2a}\ku^4(S;D_p)$, where
$F^s$ is the kernel of restriction to the $(s-1)$-skeleton.
Indeed the map of representing spectra
$\Sigma^{2a}(\ku;D_p)\to\Sigma^4(\ku;D_p)$ is the
$2a$-connective cover, by its coefficients. Its source vanishes
on the lower skeleton in degree zero. The complementary truncated
spectrum has degree-zero cohomology injecting on that skeleton,
by the relative cell filtration. Exactness proves the assertion.
The same argument works modulo $p^b$ and with periodic target.

There is another filtration obtained by intersecting $J_p$ with
the skeletal filtration of the generic group. The latter condition
only asks for high filtration after shrinking. We use the global
one for conclusions about supports. In either case $2a>\dim X$
gives zero by the affine dimension bound and generic collapse.

\begin{prop}\label{prop:stable}
The groups $J_p^{[2a]}$, $L_p^s$ and $C_p^s$ admit contravariant pullback along dominant rational maps and are stable birational invariants. For a generically finite such map of degree $e$ the kernel is killed by $e$.
\end{prop}
\begin{proof}
For a dominant rational map resolve the graph, pull back a global
representative and push down to the source along the birational
projection. The latter map has relative complex dimension zero.
For a proper map of smooth complex manifolds we use the Gysin map
from a graph embedding and the complex Thom class, with its action
on coefficient modules. This construction restricts to opens by
the tubular neighborhood description. On the common isomorphism
open the resulting class is ordinary pullback in the given theory.
The edge to ordinary cohomology commutes with the operation because
the complex orientation maps to the ordinary orientation.
Bott multiplication commutes by the projection formula.
In particular the resulting generic class is the pullback of the original field class. It is independent of the global lift and the resolution. Functoriality follows from composition on dense opens, and birational invariance follows by applying the construction in both directions.

On a product with projective space use the projective bundle basis
$1,h,\dots,h^n$, with $h$ the oriented hyperplane class. For a
coefficient module the basis follows by induction over the even
cells of projective space and the orientation normalization.
Only the constant term survives on the affine chart. For injectivity, suppose a class pulled back from $X$ vanishes on a dense open in $X\times\PP^n$. Choose a constant slice $X\times\{z\}$ meeting that open. Its intersection is dense in the slice, so the original class is generically zero. This works for both theories, their images and
the Bott filtration.

For the degree assertion shrink until the map is finite étale of degree $e$.
Any further shrinking upstairs needed to kill a class can be
arranged by shrinking downstairs, using finiteness. Transfer after
restriction is multiplication by $e$ in ordinary cohomology.
For connective theory it acts by the transfer of the unit, by the
projection formula. Under $\ku^0\cong\KU^0$ this is the vector
bundle of sheets, the realization of the direct image of the algebraic
structure sheaf. That bundle trivializes on a further dense open,
so the action is again by $e$ there.
\end{proof}

\begin{cor}\label{cor:trace}
A class of order $p^b$ in $J_p(X)$ forces $p^b$ to divide
every degree of a rational parametrization of $X$. The groups $J_p^{[2a]}$, $C_p^s$ and $L_p^s$ for $s>0$ vanish on a stably rational variety.
\end{cor}

\begin{prop}[Detecting independent lifts]\label{prop:detect}
If $\dim_{\F_p} L_p^{2a}(X)\ge b$, $a\ge2$, then
$(\Z/p)^b\subseteq J_p^{[2a]}(X)$.
\end{prop}
\begin{proof}
Choose global connective representatives of independent edge
classes. Multiply by $\beta^{a-2}$ and include coefficients in
$D_p$. Their generic terms in filtration $2a$ remain independent
by Lemma~\ref{lem:symbols} and coefficient injectivity above.
The images have order dividing $p$. Indeed for $M=\ku/p$ the
endomorphism $p$ is zero as a module map. Restriction along
$\ku\to M$ detects endomorphisms by the cofiber sequence since
$\pi_1M=0$. The restriction of $p$ is zero in $\pi_0M$.
The proof gives a subgroup by choices of lifts, without requiring
a canonical map from the entire edge image.
\end{proof}

\section{Relative twists and the ordinary Brauer summand}\label{sec:bir}
Set $A=M_{l^\infty}$, the UHF inductive limit of the complex
matrix algebras $M_{l^n}$, and $K=\KU[1/l]$. Let
\[
 W_l=\tau_{\ge2}\pic(K),\qquad
 T_{p,l}=\fib(W_l\longrightarrow W_{lp}),\qquad
 \T_p(S)=T_{p,l}^0(S).
\]
The Picard spectrum records invertible module spectra. Looping the
zeroth space of $W_l$ gives the rank-one component of multiplicative
units. Thus $W_l^0$ classifies oriented twists, and the fiber retains
a nullhomotopy of the localized twist. The map to $W_{lp}$ inverts $p$, as is seen on homotopy groups.

We recall the identification with the UHF theory. Dadarlat--Pennig identify the Brauer group for $A$ on finite complexes with the torsion subgroup of the oriented twist group \cite[Theorem~2.15(ii)]{DP}. Their comparison with the units of $K$-theory induces an isomorphism on all positive homotopy groups of the associated spectra \cite[Theorem~4.6]{DPU}. The two induced infinite loop space structures on $B\Aut(A\otimes\mathcal K)$ agree by \cite[Theorem~4.9]{DPU}, where $\mathcal K$ denotes the compact operators. In this case the scalar map from $\KU$ to the coefficient ring for $A$ is localization at $l$, by $K_0(A)=R$, $K_1(A)=0$ and Bott periodicity. Passing to the connected units and delooping gives $\Omega^\infty W_l$. Thus $\Br_A(S)=\Tor W_l^0(S)$ for finite complexes. For any open variety $V$ we use
\[
                 \Br_A(V):=\Tor W_l^0(V(\C)).
\]
This is the homotopy-invariant extension using the finite CW type of $V(\C)$. It avoids a compact-base hypothesis on the open itself.

Consequently
\begin{equation}\label{eq:T}
0\to W_l^{-1}(X)\otimes D_p\to\T_p(X)
 \to\Br_A(X)[p^\infty]\to0.
\end{equation}
Indeed the long exact sequence of the fiber uses localization
on the two adjacent groups, since a finite CW complex is compact
for filtered colimits of spectra. The cokernel in degree $-1$ is
the tensor product shown, and the kernel in degree zero is primary
torsion. The left term in \eqref{eq:T} is divisible, but a choice of abstract splitting need not commute with restriction. We work with the spectrum itself.

The connected units of integral complex $K$-theory split into the line factor and $BSU_\otimes$ as infinite loop spaces. This is the splitting of $BU_\otimes$ in \cite[(24)]{DMP}. For clarity, the tensor line inclusion is an infinite loop map and induces an isomorphism on $\pi_2$. Its composite with the first nonzero spectrum Postnikov projection is therefore an equivalence of $\Sigma^2H\Z$, giving the splitting. We never use an infinite loop splitting of all components of the units. At each prime $p$ the Adams--Priddy equivalence identifies $(bsu_\otimes)_{(p)}$ with $(bsu_\oplus)_{(p)}\simeq\Sigma^4\ku_{(p)}$ as spectra. See \cite[Theorem~4.1]{DMP} for the prime-local equivalence of infinite loop spaces and the corresponding spectra.

Passing to localized connected units localizes the associated spectra by homotopy groups. Fix the prime-local equivalence once at each prime. Then naturally in the space
\begin{equation}\label{eq:local}
 (W_l)_{(p)}\simeq\Sigma^3 H\Z_{(p)}\oplus\Sigma^5\ku_{(p)}
 \qquad(p\nmid l).
\end{equation}
The second coordinate depends on a choice. In particular on finite complexes
\[
 \Br_A(X)\cong\Tor H^3(X;R)\oplus\Tor\ku^5(X;R).
\]
We use the prime-local identifications separately on torsion. This torsion is finite because the AHSS on a finite CW complex gives finitely generated $R$-modules in each degree. No integral splitting of the higher unit spectrum is required.
\begin{theorem}[Generic vanishing]\label{thm:vanish}
For every smooth integral complex variety,
\[
 \varinjlim_V\Br_A(V)=0 .
\]
In particular the image of the generalized topological
Brauer group in its generic group is identically zero.
\end{theorem}
\begin{proof}
Apply Lemma~\ref{lem:symbols} to $W_l$, with coefficients $R$ in degrees
$3,5,\ldots$ and zero otherwise. By the cofiber exact sequence its
generic cohomology has no $n$-torsion for $n$ prime to $l$. The other
primes are inverted. Every torsion twist therefore vanishes after a
further shrinking. The proof works equally for integral cohomology
(take arbitrary $n$ in the integral symbol argument) and for $\ku$.
\end{proof}

There is no contradiction with algebraic purity. An algebraic Azumaya
class can remain nonzero over the function field even when its
topological realization on an open is trivial. In degree three the
connecting homomorphism from finite coefficients vanishes generically.
The finite-coefficient classes themselves may survive.

\subsection{The generic image of relative trivializations}
Define
\[
 \G_p(X)=\im\left(\T_p(X)\longrightarrow
                   \varinjlim_V\T_p(V)\right).
\]
Forgetting the trivialization kills every element generically by
Theorem~\ref{thm:vanish}. The group above keeps the trivialization.
The relative class requires no algebraic representative. The sections and
isomorphisms in this definition are topological.

\begin{theorem}\label{thm:bir}
For $p\nmid l$, after fixing the higher prime-local coordinate, there is
a decomposition natural for dominant rational maps of smooth projective
complex varieties
\[
 \boxed{\displaystyle
 \G_p(X)\ \cong\ \Br_{\alg}(X)[p^\infty]\ \oplus\
 J_p(X),\qquad
 J_p(X)=\im\big(\ku^4(X;D_p)\to\ku^4_\eta(F;D_p)\big).}
\]
Here $\Br_{\alg}$ denotes the cohomological algebraic Brauer group.
Both summands and the full image are stable birational invariants. For complex dimension
at most three $J_p=0$. Both summands vanish for stably rational $X$.
\end{theorem}
\begin{proof}
The spectrum $T_{p,l}$ is $p$-primary, since its homotopy groups are
$D_p$ in positive even degrees and zero otherwise. Localize its defining
fiber sequence at $p$. On the source use \eqref{eq:local}, and on the
target use the rationalization of that very equivalence, since the
arrow in the fiber sequence inverts $p$. Taking fibers gives a spectrum
equivalence
\begin{equation}\label{eq:split}
 T_{p,l}\simeq \Sigma^2 HD_p\ \oplus\ \Sigma^4(\ku;D_p).
\end{equation}
This is compatible with restriction to every open. The first coordinate
comes from the degree-three Postnikov projection on twists. In
particular a change of higher coordinates does not affect the definition
of the full image. The kernel of projection to the ordinary summand is intrinsic,
although its identification with the displayed connective group
uses the chosen equivalence.

At each level $n=p^a$ the Kummer exact sequence and comparison give
\[
 0\to\operatorname{Pic}_{\alg}(X)/n\to H^2(X;\mu_n)
       \to\Br_{\alg}(X)[n]\to0.
\]
On the generic field the Picard term is zero. The Brauer group of
a smooth integral model injects into the Brauer group of its field
\cite{CTS}. Hence the image in generic degree two identifies with
$\Br_{\alg}(X)[n]$. Fixing compatible roots identifies the coefficient
inclusions with those for $D_p$, and the Kummer diagrams give inclusions
on Brauer torsion. Passing to the colimit proves the first formula.

The ordinary summand is precisely $C_p^2(X)$ in the chosen coordinates. Thus Proposition~\ref{prop:stable} applies to both summands. The decomposition is induced by a single spectrum equivalence followed by restriction on opens, so it commutes with the maps on generic images even for a dominant rational map. The assertions about vanishing follow by connectivity
and stable invariance.
\end{proof}

For comparison, $\Br_A$ itself can change on blow-up. For odd $l$
embed an Enriques surface $S$ in a projective space of sufficiently
large dimension and blow up along $S$. On the exceptional divisor
$j:E\hookrightarrow\widehat X$, with projection $q:E\to S$, the
map $j_!q^*:\ku^3(S)\to\ku^5(\widehat X)$ is injective.
Indeed restriction back to $E$ multiplies by the Euler class of
the tautological line, a projective bundle basis element. By
duality $H^3(S;\Z)=\Z/2$ \cite{Beauville}, which gives
$\ku^3(S)=\Z/2$ by the AHSS (the possible differential from
degree zero vanishes on the unit). Thus the blow-up has a
nonzero topological torsion twist by \eqref{eq:local}, whereas
projective space has none. Both generic groups vanish.

\section{Comparison with ordinary coniveau}\label{sec:fkw}
There is a useful dictionary with \cite[Definitions 5.1--5.3]{Schreieder}.
Write $F_jX$ here only for the system of open sets containing all
points of codimension at most $j$. In this paragraph take cohomology
on such a system by direct limit. With coefficients $D_p$ put
\[
 H^i_{j,\mathrm{nr}}(X)=
 \im\big(H^i(F_{j+1}X)\longrightarrow H^i(F_jX)\big).
\]
One may work first with finite coefficients and pass to the limit.
For $d=\dim X$, $F_dX$ requires the whole variety and $F_0X$
allows all dense opens. Consequently
\[
 C_p^i(X)=
 \im\big(H^i_{d,\mathrm{nr}}(X)\longrightarrow
                   H^i_{0,\mathrm{nr}}(X)\big).
\]
This identity is formal. In particular, an identification of $J_p$
with such ordinary images makes explicit the part already described
by this established theory. For the connective construction we only
use global-to-generic restriction. No Gersten resolution for the
connective coefficient spectrum is assumed.

\begin{prop}[Separation by Adams operations]\label{prop:weights}
For $p\ge d=\dim X$ the decomposition of
Theorem~\ref{thm:ordinary} holds. Under it the subgroup
$J_p^{[2a]}$ is the sum of the displayed terms in degrees $\ge2a$.
\end{prop}
\begin{proof}
Assume $d\ge4$. Choose a positive integer $u$ generating
$\F_p^\times$ modulo $p$. The stable Adams operation $\psi^u$
exists on $p$-local periodic theory since $u$ is a unit there
(for example use the power map on complex lines in the Bott
localization model \cite{Snaith}, also described in
\cite[Theorem~1.6 and Remark~1.7]{HahnYuan}). Take connective cover and
the coefficient cofiber. On $\pi_{2i}(\ku;D_p)=D_p$ the action
is the scalar $u^i$.

Only the truncation through $2d-4$ of this coefficient spectrum
is needed in cohomological degree four on $X$ and its opens, by
real dimension. Its weights $0,\ldots,d-2$ are distinct modulo
$p-1$. We explain the splitting at the level of spectra. Suppose
the previous Postnikov stage $P$ is split equivariantly for the
single endomorphism into the lower weights. The next attaching map
\[
 P\longrightarrow \Sigma^{2i+1}HD_p
\]
commutes with the endomorphism by naturality. On the weight-$h$
summand it is killed by $u^i-u^h$, a $p$-local unit for $h<i$.
Thus the map vanishes. In an arbitrary splitting of the new stage
the operation is triangular with scalar diagonal and an off-diagonal
map from $P$ to the new layer. Changing the splitting by a map to
that layer removes each off-diagonal entry, by division by the same
unit (equivalently solve $u^i b-bu^h$ equal to the negative entry).
This proves the induction in the stable homotopy category.

We obtain a natural sum of ordinary groups in degrees
$4,6,\ldots,2d$. Restriction to opens respects it. Degrees above
$d$ disappear generically. Skeletal filtration in this sum simply
cuts off the lower degrees, so the assertion about global lifts
follows too. The comparison is natural within the stated dimension
range. One cannot reapply this numerical hypothesis to arbitrarily
large stabilizations at the same prime.
\end{proof}

\begin{prop}[The remaining weight decomposition]\label{prop:blocks}
For $d\ge4$ at any odd prime there is a natural decomposition in bounded
dimension into blocks indexed by $i$ modulo $p-1$. The generic
graded terms of the ambient block have ordinary degrees $4+2i$
with that residue of $i$. The decomposition respects the global
filtration. Thus only weights congruent modulo $p-1$ need to be
considered together in possible lifting and extension problems.
\end{prop}
\begin{proof}
Use the same operation $T=\psi^u$ on the same truncated spectrum.
The polynomial $P(t)=\prod_{i=0}^{d-2}(t-u^i)$ annihilates $T$
as a stable endomorphism. Indeed the factor for the highest layer
kills that layer, so the endomorphism factors through the preceding
stage by the exact triangle. The product of the remaining factors
on the domain then gives zero by naturality of truncation and
induction. Group the factors by residue class. Two different blocks
give comaximal polynomials over $\Z_{(p)}$, since all cross
differences are units. The Chinese remainder idempotents modulo
$P$ give commuting natural projections on cohomology, hence on
the generic image. They respect restriction to skeleta. On each
coefficient layer exactly the projector for its residue is the
identity. Generic collapse proves the assertion on ambient terms.
At two this argument gives just one block.
\end{proof}

For instance on a sixfold at three the only generic degrees are
four and six, in distinct blocks. Even here a lift on the proper
model can encounter higher weights of its own block. Separation of
the generic degrees alone gives no global edge surjectivity.

\begin{prop}[The fourfold formula]\label{prop:four}
For a smooth projective complex fourfold,
\[
 J_p(X)\cong\im\big(H^4(X;D_p)\longrightarrow H^4_\eta(F;D_p)\big).
\]
In particular it lies in ordinary unramified cohomology in degree four
after choosing roots to identify twists.
\end{prop}
\begin{proof}
On a smooth affine open the first edge
$\ku^4(-;D_p)\to H^4(-;D_p)$ is an isomorphism by the dimension bound.
On $X$ it is surjective. Here is a check of the only potential outgoing
differential, $d_3:H^4(X;D_p)\to H^7(X;D_p)$. Multiply by any integral
class of degree one. Such classes are pulled back from the circle and
are permanent in connective theory. By the module rule, up to sign the
product with the differential is the differential of the product.
An incoming differential to top cohomology vanishes here. Indeed after
periodic comparison the top-filtration point class with any coefficient
is a Gysin class detected by integration, since $X$ is $\scs$. To see
this directly, represent the coefficient on a small ball relative to
its boundary. Extension by zero followed by integration returns that
coefficient. Hence the full top group survives, also on the relevant
connective $d_3$ page, where periodic comparison on the target is an
isomorphism. Pairing against integral degree-one classes separates
$H^7(X;D_p)$. Indeed duality and universal coefficients give
\[
 H^7(X;D_p)\cong H_1(X;D_p)
   \cong H_1(X;\Z)\otimes D_p.
\]
The torsion of $H_1(X;\Z)$ tensors to zero, and integral linear functionals separate the remaining copies of $D_p$. Thus $d_3=0$.
All higher targets are out of range and no differential enters the
first edge in connective theory.

A global finite-coefficient class extends across every divisorial
valuation by properness and has zero residue. Pass to the filtered
colimit. The image from global cohomology need not by definition
exhaust the sections of the unramified cohomology sheaf. See
\cite{Voisin,Schreieder} for this distinction and related filtrations.
\end{proof}

\begin{lemma}[A large-prime estimate]\label{lem:large}
For each smooth projective complex $X$ and every sufficiently large prime
$p\nmid l$, $J_p(X)$ contains a subgroup isomorphic to
\[
 (D_p)^{\,\sum_{j\ge2}h^{2j,0}(X)} .
\]
\end{lemma}
\begin{proof}
Exclude the finite set of primes dividing torsion in integral
cohomology. On $X$ the $p$-local connective AHSS collapses. Its initial groups are free over $\Z_{(p)}$, the rational differentials vanish
by the rational Chern character, and induction kills each differential.
For each $i=2j\ge4$, Farb--Kisin--Wolfson
\cite[Corollary~2.2.15]{FKW}, applied with empty boundary, give
\[
 \dim_{\F_p}\im\bigl(H^i(X;\F_p)\longrightarrow
               H^i_\eta(F;\F_p)\bigr)\ge h^{i,0}(X)
\]
for sufficiently large $p$. Here we use Betti--étale comparison on opens and Hodge symmetry. Only finitely many $i$ contribute.

Choose integral classes independent modulo $p$ at the generic point
in these numbers, and lift their filtration classes (with the required
Bott coefficient) to $\ku^4(X)_{(p)}$. Send each lift through the coefficient
maps, first modulo $p^a$ and then into $D_p$, for $a=1,2,\ldots$.
They form compatible towers under multiplication by $p$. We check
independence at the order-$p$ level. Generic integral cohomology is
torsion-free by Lemma~\ref{lem:symbols}, so
$H^i_\eta(F;\F_p)\to H^i_\eta(F;D_p)$ is injective. Indeed reduction
identifies finite-coefficient groups with integral quotients, with
transition multiplication by $p$. The generic AHSS with $D_p$
coefficients collapses by filtered colimit of the finite ones.
Hence any nonzero linear combination is detected in its lowest
nonzero filtration degree. Independence at order $p$ implies
injectivity on the sum of the divisible towers, since any nonzero
$p$-primary kernel contains an element of order $p$.
\end{proof}

\begin{theorem}[A sextic with only the higher generic contribution]
Let $X$ be the Fermat sextic $\sum_{i=0}^5 x_i^6=0$ in $\PP^5$.
Then $\Br_{\alg}(X)=\Br_A(X)=0$, whereas
\[
 D_p\ \subseteq\ J_p(X)=\G_p(X)\qquad(p\ge7,\ p\nmid l)
\]
up to the preceding coordinate identification.
\end{theorem}
\begin{proof}
Lefschetz and duality give zero odd cohomology and torsion-free even
cohomology (including the middle by universal coefficients).
The hyperplane generates $H^2$ and is algebraic. Kummer gives zero
algebraic Brauer group. The connective AHSS gives zero $\ku^5$.
Adjunction gives $h^{4,0}=1$. The defining equation has smooth proper
reduction over $\Z_p$ for $p\ge7$. The unramified good reduction
bound of \cite[Corollary~2.2.13]{FKW} applies with $4<p-2$.
It gives the lower bound on every dense open. To pass to the
generic point, choose an open for which the kernel of restriction
from $H^4(X;\F_p)$ has maximal dimension. Such an open exists
by finite dimensionality. Intersecting it with any other dense open
cannot enlarge this kernel, so it already equals the generic kernel.
Now the proof of Lemma~\ref{lem:large} works at each stated prime.
\end{proof}

\paragraph{What the comparison establishes.}
Equivalently $J_p$ is the quotient of $\ku^4(X;D_p)$ by the
subgroup of classes supported in positive algebraic codimension.
This follows from exactness for the pair $(X,X\setminus Z)$ and
filtered colimits over proper closed $Z$. Applied to ordinary
cohomology this operation gives exactly $C_p^i$. Theorem~\ref{thm:ordinary}
therefore compares two uses of the same coniveau construction.
For example, for $d=6$ and $p\ge7$ it gives
\[
 \mathcal G_p(X)\cong C_p^2(X)\oplus C_p^4(X)\oplus C_p^6(X).
\]
At two this argument gives no splitting for general sixfolds.
In the family of Theorem~\ref{main} the degree-four lifts instead
come from products and transfer (Lemma~\ref{lem:global-lifts}).

The sextic example distinguishes the higher invariant from the classical
Brauer group. Its failure of stable rationality is also detected by
the holomorphic four-form. The unirational examples below have no nonzero holomorphic forms of positive degree.

\section{The diagonal, zero-cycles and a limitation on Fano varieties}
\label{sec:diagonal}

We now turn to rationality. The two main ingredients are passage to
the generic point and a construction with cyclic norm equations.
The construction below produces higher classes even when all
holomorphic forms of positive degree and the algebraic Brauer group
vanish. We work over $\C$ throughout this part.

For clarity, $F^s$ denotes skeletal filtration at least $s$.
Say that a generic class is in $F^s$ if it is there after shrinking.
The spectral sequence argument of Lemma~\ref{lem:symbols} gives a
filtered injection
\[
 \ku^4_\eta(F;D_p)\hookrightarrow\KU^4_\eta(F;D_p).
\]
Indeed on associated gradeds the map includes the terms allowed by
connectivity, and both spectral sequences collapse by symbols and
filtered colimit. The filtrations are finite. In particular all classes
of $J_p$ have filtration at least four. In statements about supports
below we use the filtration of a \emph{global lift}, unless explicitly
indicated otherwise.

\begin{theorem}[Diagonal with a lower dimensional support]\label{thm:diag}
Suppose $N[\eta_X]\in CH_0(X_{\C(X)})$ is represented on $Y_{\C(X)}$
for a closed $Y\subset X$ of dimension less than $s$. Then $N$ kills
the generic image of $F^s\ku^4(X;D_p)$. Here $s$ is positive. If $Y$ is a point, $N$ kills
$\G_p(X)$, including the ordinary summand.
\end{theorem}
\begin{proof}
Send a closed point to the class of its structure sheaf in algebraic
$K_0$ of the smooth generic fiber. To see that this respects rational equivalence, take the normalization of a projective integral curve and write a principal divisor as $D_+-D_-$. The divisor exact sequences and $\cO(-D_+)\simeq\cO(-D_-)$ give $[\cO_{D_+}]=[\cO_{D_-}]$. Push forward in coherent $K$-theory and identify it with vector bundle $K$-theory on the smooth target. The equality counts each point with its length and its residue degree. Spread the
resulting equality to $U\times X$ for some smooth dense open $U$
by continuity of coherent $K_0$. After shrinking, the other points
spread to finite étale schemes $q_i:V_i\to U$ with maps $g_i:V_i\to Y$.
The generic point spreads to the graph of $U\to X$. We may take the $V_i$ to be the closures of the other points in $U\times X$, restricted to the open on which each is finite étale. Their maps to $U\times X$ are then closed immersions.

Realize the equality in topological periodic $K$-theory, multiply by
the class from the second factor and integrate over $X$. For a graph
this gives restriction. For a point spread out as above it gives
$(q_i)_!g_i^*$ with the integer multiplicity of that point. Indeed
the realized structure sheaf of the smooth closed subscheme gives
its complex Gysin class by the Koszul description of the Thom class
(or deformation to the normal bundle). Use the projection formula
and functoriality. This computation works with $D_p$ coefficients
by the module action, with no Riemann--Roch denominators.

For each integral $V_i$ choose a smooth affine open in the closure of its image in $Y$. Removing images under the finite maps of the
discarded subsets makes this possible simultaneously. These affine
opens have CW dimension below $s$. Thus the pullbacks of the given
global class vanish. Use the generic injection above. For the
ordinary Brauer summand use the evaluation pairing of zero-cycles
with Brauer classes, by restriction and corestriction \cite{CTS}.
The complex point has value zero.
\end{proof}

Write $\operatorname{Tor}^{(i)}(X)$ for the least positive such
coefficient allowing supports of dimension at most $i$, or infinity.
At $i=0$ one may allow a sum of constant points. The preceding proof
works unchanged. These are versions of the torsion orders of
Chatzistamatiou--Levine \cite{CL}. The essential $\CH_0$-dimension
is the least dimension of a closed subset supporting zero-cycles
universally, in the sense of surjectivity after every field extension
\cite{VCH}. Thus a surviving class of order $p^a$ with global lift
in $F^s$ implies
\[
 p^a\mid\operatorname{Tor}^{(s-1)}(X)
 \quad\text{if finite},\qquad
 \operatorname{essdim}_{\CH_0}X\ge s .
\]
If there is an infinite tower of unbounded orders at that filtration,
the indicated torsion order is infinite. In particular the Fermat
sextic has maximal essential dimension (also seen by forms).
Stable rationality gives universal triviality of $\CH_0$, hence
coefficient one at level zero.

\begin{cor}[A vanishing test]\label{cor:rc}
If some positive multiple of the diagonal decomposes with point support,
there is a canonical surjection
$\Br_A(X)[p^\infty]\twoheadrightarrow\G_p(X)$.
This applies to rationally connected varieties. In particular all
smooth complex Fano complete intersections, including cubic fourfolds,
have $\G_p=0$.
\end{cor}
\begin{proof}
In \eqref{eq:T} the left group is divisible, and its image is killed
by a fixed positive integer by Theorem~\ref{thm:diag}. Thus its image
is zero. Rational connectedness gives $\CH_0=\Z$ over an algebraic
closure of the function field. The equivalence of a generic and a
constant point descends to a finite extension, and transfer gives
the required multiple. Fano varieties are rationally connected
by Campana and Kollár--Miyaoka--Mori. Complete intersections have
torsion-free integral cohomology by Lefschetz and duality. Their
connective AHSS collapses by rational degeneration and freeness.
The higher topological Brauer group vanishes.
\end{proof}

\section{A test on fourfolds by torsion homology}
\label{sec:torsion}
\begin{theorem}
For a smooth projective complex fourfold $X$ satisfying the point
support hypothesis of Corollary~\ref{cor:rc}, one has
\[
 J_p(X)\cong
 \frac{H_3(X;\Z)[p^\infty]}
 {\sum_{D\subsetneq X}\im\big(H_3(D;\Z)[p^\infty]\to H_3(X;\Z)\big)}.
\]
All proper closed algebraic subsets are allowed, including singular
unions. Moreover $J_p(X)\ne0$ implies essential $\CH_0$-dimension four.
\end{theorem}
\begin{proof}
Proposition~\ref{prop:four} identifies $J_p$ with the quotient of
$H^4(X;D_p)$ by classes supported on proper closed subsets. The
kernel of the integral $p$-local Bockstein is divisible, hence maps
to zero by bounded exponent. The Bockstein surjects onto primary
torsion in $H^5(X;\Z_{(p)})$, dual by cap product to primary torsion
in $H_3(X;\Z_{(p)})$. For each $D$ use duality with supports
$H_D^4(X;D_p)=H_4(D;D_p)$, valid by triangulation. The homological
Bockstein maps the latter onto all primary torsion of $H_3(D)$.
The maps commute up to the harmless boundary sign by naturality of
cap product. Taking the quotient proves the assertion. Apply
Theorem~\ref{thm:diag} with $s=4$.
\end{proof}

There is a useful one-sided simplification. Fix a smooth very ample
threefold section $H$. If its torsion maps onto the indicated torsion
of $X$, then $J_p=0$. A sufficient condition is that the image of the kernel of
$H_3(H)\to H_3(X)$ in the free quotient
of $H_3(H)$ is saturated there. Indeed Lefschetz gives surjectivity
on the whole groups. Under this condition a lift of a torsion element
can be made torsion by subtracting a kernel element. In the opposite
direction one must control torsion from \emph{all} supports. Replacing
the denominator by images from smooth resolutions alone would require
an additional argument. Ordinary surjectivity on homology is insufficient.

\section{A block with a cyclic orbit of arbitrary length}\label{sec:norm}

We begin the proof of Theorem~\ref{main}. Fix $p,r,m$ as there.
All indices of conjugates are read modulo $m$. We use Kummer symbols
$(a,b)_p$, identifying the chosen $p$th roots with constant coefficients.
The names $Y,W$ in this construction are independent of the spectra
of twists above.

Let $\zeta$ be a primitive $m$th root of unity and put
$\sigma(y)=\zeta y$ on the rational surface with coordinates $x,y$.
Define
\[
 g(y)=(y-1)(y-\zeta)^{p-1},\qquad
 P(y)=y^p-g(y)-(y-2)^p-(y-3)^p .
\]
Fix a complex number $t$ transcendental over $\overline{\Q}$ and set
\[
 f=xg(y)+t\big((y-2)^p+xP(y)+x^3(y-3)^p\big),\quad
 f_j=f(x,\zeta^j y),\quad c=\prod_{j\bmod m} f_j .
\]
The zero curves in bidegree $(3,p)$ are geometrically integral and
distinct. Indeed at $t=1$ the polynomial becomes
\[
 (1-x)(y-2)^p+(x^3-x)(y-3)^p+xy^p .
\]
It is Eisenstein in $y$ at $x-1$, since its reduction is $y^p$
and the derivative of its constant term there is
$-(-2)^p+2(-3)^p\ne0$. The three binary forms are linearly independent
by Vandermonde, and their homogenized coefficients have no common
zero. Thus there is no vertical component. Reducibility is closed
by projective multiplication of forms. This proves integrality at
transcendental $t$. The restrictions to $x=0$ distinguish the
conjugates. At each of $x=0,\infty$ their respective boundary zeros
are distinct since 2 and 3 have full orbits.

Take an equivariant smooth projective model $Y$ of the irreducible
component over the generic base point of
\[
 N_{u^p=x}(z_0+z_1u+\cdots+z_{p-1}u^{p-1})=c
\]
with $\sigma$ fixing $x,z_i$. Use equivariant resolution in
characteristic zero. Over $\C(x,y)$ the affine norm equation is
a geometrically integral torsor under the norm-one torus, as one
sees by splitting the norm as a product. Consequently the degree
of adjoining $u$ remains $p$. The resulting field is rational over
$\C$: use $u,y$ and retain $p-1$ of the independent split linear
coordinates, solving for the last. In particular
$\dim Y=p+1$, and $Y$ is simply connected by rational connectedness
\cite[Proposition~2.3]{Kollar}.

\begin{lemma}\label{block}
The symbols $\alpha_j=(x,f_j)_p$ in the field of $Y$ extend to $Y$,
generate its Brauer group and sum to zero. Hence
$\Br(Y)^{\langle\sigma\rangle}=0$.
\end{lemma}
\begin{proof}
The sum vanishes by the norm equation. To test unramifiedness, take a divisorial valuation of $\C(Y)$ trivial on $\C$. We use the center of the induced valuation on $\PP^1_x\times\PP^1_y$, including the possibility of the generic center. A pair of units gives an unramified symbol. If either entry is a $p$th power in the henselization, the symbol there is zero.

At the generic point all entries
are units. At a curve other than $x=0,\infty$ all but at most one
symbol have unit entries modulo powers, since the $y$ poles have
multiplicity divisible by $p$. Use the sum for the remaining symbol.
At $x=0$ the second entry has power residue. At infinity replace
it by $f_j/x^3$ and argue likewise, using $(x,x)_p=0$ over a field
containing $\C$. These tests work after ramification.

At closed centers off the two boundary lines $x$ becomes a power
in the henselization. On either boundary use a local trivialization
of the binary form, changing the entry by a power, and divide by
$x^3$ only at infinity. All but at most one entry have nonzero
constant residue, hence are powers in the henselization. Use the
sum relation again. Purity gives extension.

For generation use the cyclic Severi--Brauer model of the norm
equation \cite[Proposition~7.1.12]{CTS}. Every unramified class
extends on that model over $\C(x,y)$ and comes from a base class
$\beta$ by Hochschild--Serre, since geometric Picard is $\Z$ and
geometric Brauer is zero. After adjoining $u$ the total field is
rational over $\C$, hence the class vanishes there. This extension
is purely transcendental over $\C(u,y)$, so $\beta$ vanishes over
$\C(u,y)$.

The extension of the $y$-line induced by $u^p=x$ is finite étale. At a closed point the residue of $\beta$ vanishes after restriction to the residue field with a $p$th root of $x$ adjoined. By the restriction kernel for characters of a cyclic extension that residue is a multiple of the Kummer character of $x$, with the zero character allowed. Except at the simple zeros of the
$f_j$ the residue is zero: remove a power locally from $c$ and
use the smooth norm model with unit right hand side. Its special
fiber is geometrically integral, yielding an index-one valuation
with regular residue extension, so restriction on characters is
injective. At each remaining prime subtract a multiple of the corresponding symbol, which has just the required residue character up to sign. This introduces no other residues on the $y$-line. In fact each irreducible $f_j$ has a single simple zero as a closed point of that line, and its pole at infinity has order $p$. The remainder lies in $\Br(\PP^1_{\C(x)})=0$ by purity
and Tsen. This proves generation. The cyclic sum annihilates all
generators and multiplies invariants by the unit $m$ modulo $p$.
\end{proof}

\section{Taking the quotient and detecting the products}\label{sec:quotient}

Let $W=Y^r$ with independent variables and common $t$. Let $X$ be
a smooth projective model of $W/C_m$ for the diagonal rotation.
After adjoining all $u_i$ to the upstairs field, let the rotation
fix them. The split coordinates retained in solving the norm equations
are fixed. The invariant field upstairs is rational since the
$y$-invariants are generated by $y_1^m$ and $y_i/y_1$ for $i>1$.
For clarity, write $E=\C(W)$ and
$E'=E(u_1,\ldots,u_r)$. The product of the generic torsors
is geometrically integral over the field of the $2r$ base
coordinates, so adjoining these independent roots has degree
$p^r$. Both vertical extensions $E/E^{C_m}$ and
$E'/(E')^{C_m}$ have degree $m$. Hence the rational field
$(E')^{C_m}$ has degree $p^r$ over $\C(X)=E^{C_m}$. Thus $\Br(X)$ is killed by $p^r$ by corestriction.
Its restriction to $W$ is unramified by properness and purity,
and injective since $(m,p)=1$. For every $n$ degree-two cohomology
with $\Z/n$ coefficients splits on the product by simple connectivity,
Hurewicz and universal coefficients. Kummer and restriction to
constant slices then split $\Br(W)$ as the sum of the factor
groups. There are no invariants by Lemma~\ref{block}.

\begin{lemma}\label{symbols}
Put $V=\F_p^m/\langle(1,\ldots,1)\rangle$ with cyclic shift.
Sending letters to the corresponding $\alpha_j$ in each block
and taking cup products embeds $V^{\otimes r}$ in
$H^{2r}(\C(W),\F_p)$ equivariantly.
\end{lemma}
\begin{proof}
Use field Kummer classes and the sum relation. Here products mean
pullback to the separate factors followed by cup product. Specialize a hypothetical
mod $p$ Milnor symbol relation to $t=0$. We first compute the tests on the special member and then verify that any relation on the given complex variety specializes. On the special open
\[
 \prod_j xg(\zeta^j y)=\lambda x^m (y^m-1)^p,
 \qquad \lambda\in\overline{\Q}^{\,*}.
\]
This is a norm, since $N(u)=(-1)^{p+1}x$ and constants have roots.
The norm-one torus is rational by cyclic Hilbert 90, via projective
coordinates $v\mapsto v/\gamma(v)$ for a generator $\gamma$.
Over the splitting field this parametrization is inverted by
successive coordinate ratios. Thus the special total field is purely
transcendental over the independent variable field.

For one block the specialized symbols are $\{x,g(\zeta^j y)\}$,
since $\{x,x\}=0$ modulo $p$. Take the residue at $x=0$ and then
test orders at all $y=\zeta^k$. Column $j$ of the resulting matrix is
\[
                         e_{-j}-e_{1-j}
                   \quad\text{in }\F_p^m .
\]
If a linear combination of these columns vanishes, comparison at successive coordinates gives equality of all its coefficients. Thus the sum is their only relation, also at $p=2$. In the product first take the $x$-residue and the indicated $y$-residue in one block, leaving all other variables independent, and then do the same in each remaining block. Up to the fixed convention on residue signs, the resulting matrix is the tensor power of this difference matrix. Thus the tests separate $V^{\otimes r}$. The same residues work over the extra independent
variables. This proves independence on the special open.

To justify the test, norm residue \cite{NR} converts a vanishing over $\C$
to a relation of Milnor symbols modulo $p$. Such a relation has a finite witness in the presentation by multilinearity, Steinberg relations and multiples of $p$. Let $k_0$ be the algebraic closure of $\overline{\Q}(t)$ in $\C$. Use an integral affine chart of the product of the norm torsors over $k_0$, geometrically integral by the split norm description. Write the finitely many field elements as fractions in its coordinate ring after scalar extension. The identities, after clearing denominators, are defined over a finitely generated $k_0$-subalgebra of $\C$. For every element required to be nonzero, including each denominator, invert one nonzero coefficient in a $k_0$-basis of the original coordinate ring. A closed point of the remaining nonempty parameter open then specializes the identities to $k_0$ while preserving the relation. The finitely many algebraic constants used now belong to a finite extension of $\overline{\Q}(t)$.

Choose a place of this finite extension over $t=0$. On the open with all entries
units the product family is smooth by étale splitting. Its special
fiber is geometrically integral, so the local ring at its generic
point is a DVR. For a uniformizer $\pi$ of this DVR the homomorphism
\[
       z\longmapsto\partial_\pi\bigl(\{\pi\}\cdot z\bigr)
\]
on Milnor $K$-theory modulo $p$ sends a symbol of units to the symbol of their reductions, with the convention that the uniformizer occurs first. Only the displayed symbols need unit entries. The homomorphism applies to their relation whether or not a chosen witness consists of units. Taking the uniformizer after
base change avoids a ramification multiplier. The relation now
contradicts the residue tests above.
\end{proof}

\paragraph{Counting the independent traces.}
The cyclic trace (sum over rotations) has image the invariants, since $m$ is invertible.
After extending the coefficient field, the characters of $V$ are
all nontrivial characters once each. Count words of length $r$ of
total weight zero. The integer roots-of-unity filter gives exactly
$B(m,r)$, since the sum of the nontrivial characters has value $m-1$
at the identity and $-1$ elsewhere. Choose tensors whose traces form a basis of this image.
For the extension $E/\C(X)$ the restriction of corestriction
is the cyclic trace. Hence their corestrictions are independent
downstairs. The count uses ordinary integer characters only to
count tuples of residues. It involves no reduction of a dimension
formula modulo $p$. Equivalently, if $b_r$ counts zero-sum words of
length $r$ in the nonzero residues modulo $m$, then
\[
 b_1=0,\qquad b_{r+1}=(m-1)^r-b_r .
\]
Indeed, a word of length $r$ has exactly one admissible final
letter when its sum is nonzero and none otherwise. This recurrence
gives the same value $b_r=B(m,r)$.

\begin{example}[Two explicit traces]
For $p=r=2,m=3$, use $a=\alpha_0,b=\alpha_1$ as a basis.
The third symbol is $a+b$. Use primes for the other block and
juxtaposition for cup products. Then
\[
 \operatorname{Tr}(aa')=ab'+ba',\qquad
 \operatorname{Tr}(ab')=aa'+ab'+bb'.
\]
They are independent by Lemma~\ref{symbols}. Among the four independent
words, $ba'$ occurs only in the first trace and $aa'$ only in the second. In this calculation
each individual degree-two trace is zero. The cross terms in the
degree-four traces are exactly what survive the quotient.
For larger odd $m$, the character count gives $m-1$ in place of
two, without increasing either the dimension or the covering degree
from the rational field.
\end{example}

\paragraph{An independent residue calculation for two factors.}
For $r=2$ we can exhibit $B(m,2)=m-1$ independent corestrictions
directly. In particular this gives a uniform choice of classes for
all the sixfolds of Theorem~\ref{main}. Write $\alpha_i\boxtimes\alpha_j$
for the cup product from the first and second factors of $W$, respectively.
For $d\in\Z/m$ put
\[
 \theta_d=\operatorname{cor}_{E/\C(X)}
       (\alpha_0\boxtimes\alpha_d)\in H^4(\C(X),\F_p).
\]
Since restriction of corestriction is the sum over rotations,
\[
 \operatorname{res}_{E/\C(X)}\theta_d
    =\sum_{j\in\Z/m}\alpha_j\boxtimes\alpha_{j+d}.
\]
Suppose $\sum_d c_d\theta_d=0$ with $c_d\in\F_p$. Restrict this relation
to $E$ and specialize the resulting sum of products at $t=0$ as in
the proof of Lemma~\ref{symbols}. This order of operations only requires
specialization on the product of the norm torsors.

In each block the residue at $x=0$ followed by the order at $y=\zeta^k$
takes the specialized $j$th symbol to
$D_{kj}=\delta_{k,-j}-\delta_{k,1-j}$, with indices modulo $m$.
Applying these tests in the two blocks with indices $k$ and $\ell$
gives, for the restricted trace of offset $d$,
\[
 \sum_j D_{kj}D_{\ell,j+d}
   =2\delta_{\ell,k-d}-\delta_{\ell,k-d+1}-\delta_{\ell,k-d-1}.
\]
Indeed, only $j=-k$ and $j=1-k$ contribute. With $s=k-\ell$
the relation therefore implies
\[
                  2c_s-c_{s+1}-c_{s-1}=0
                  \qquad(s\in\Z/m).
\]
All successive differences are equal. Their sum is zero, so the common
difference vanishes since $p\nmid m$. For $p=2$ one can see this
immediately from $c_{s+2}=c_s$ and the oddness of $m$.

Conversely, $\sum_d\theta_d=0$ by $\sum_d\alpha_d=0$ in the second
factor and additivity of corestriction. This is the only relation up
to scalar. In particular $\theta_0,\ldots,\theta_{m-2}$ are independent.
Lemma~\ref{lem:global-lifts} below realizes each of these field classes
by a global connective class.

\section{Global lifts, stable models and zero-cycles}\label{sec:lifts}

\begin{lemma}\label{lem:global-lifts}
Every degree-two mod $p$ class on $Y$ lifts to $(\ku/p)^2(Y)$.
All the independent degree-$2r$ corestrictions above lie in $L_p^{2r}(X)$.
\end{lemma}
\begin{proof}
\emph{The edge on one factor.}
Write $M=\ku/p$ for the cofiber of multiplication by $p$ on $\ku$.
In the connective Atiyah--Hirzebruch spectral sequence (AHSS) we have
\[
 E_2^{s,t}=H^s(Y;\pi_{-t}M)\ \Longrightarrow\ M^{s+t}(Y).
\]
The nonzero rows have $t\le0$ even, with coefficient $\F_p$.
The edge in degree two is induced by the zeroth truncation
$M\to H\F_p$. Any differential entering $(2,0)$ would start in a
positive row, and the only possible maps out are
\[
 d_{2b+1}\colon E_{2b+1}^{2,0}\longrightarrow
               E_{2b+1}^{2b+3,-2b},\qquad b\ge1 .
\]
For $1\le b<p-1$ use a $p$-local stable Adams operation $\psi^q$,
passed to the connective cover and the mod $p$ cofiber. Here $p$ is
odd and we may choose $q$ primitive modulo $p^2$, hence a generator
modulo $p$ \cite[Sections~1--2]{CCW}. Localization at $p$ leaves $M$
unchanged. The operation acts by $1$ on $\pi_0M$ and by $q^b$ on
$\pi_{2b}M$, generated by the reduction of $\beta^b$. These same
scalars act on the respective subquotients of the two $E_2$ terms
on page $2b+1$. Naturality gives $(q^b-1)d_{2b+1}=0$, so the
differential vanishes since $q^b-1$ is a unit modulo $p$.

For $b=p-1$ the target is a subquotient of
$H^{2p+1}(Y;\F_p)=0$ by simple connectivity and Poincaré duality,
since the real dimension is $2p+2$. Later targets vanish by dimension.
This argument includes $p=2$.
In that case $Y$ is a threefold, and the entire obstruction calculation
reduces to
\[
 d_3\colon H^2(Y;\F_2)\longrightarrow H^5(Y;\F_2)
                      \cong H_1(Y;\F_2)=0 .
\]
Every later target has cohomological degree at least seven.
Thus the edge is surjective already on each factor, before taking
products or passing to the quotient. No Adams operation is needed at $2$.

\emph{Kummer lifts and external products.}
Lift the $\alpha_j$ first by Kummer on $Y$ (the field lifts
are unique because the Picard group of a field is zero), then by this edge
surjectivity. More precisely, after identifying $\mu_p$ with $\F_p$,
Kummer and finite-coefficient comparison give
\[
 0\longrightarrow\operatorname{Pic}(Y)/p
   \longrightarrow H^2(Y;\F_p)
   \longrightarrow\Br(Y)[p]\longrightarrow0 .
\]
Choose $a_j$ over $\alpha_j$ and $A_j\in M^2(Y)$ over $a_j$.
The ambiguity from $\operatorname{Pic}(Y)/p$ disappears at the generic
point. We need neither equivariance of these choices nor a sum relation
among the $A_j$.

For external products we construct a binary pairing on $M$ over $\ku$.
Applying $[-,M]_{\ku}$ to the defining cofiber sequence gives
\[
 0=\pi_1M\longrightarrow [M,M]_{\ku}
   \longrightarrow \pi_0M=\F_p\xrightarrow{p}\pi_0M .
\]
Thus restriction to $\ku$ detects module endomorphisms and $p\,1_M=0$.
Tensoring the same cofiber sequence over $\ku$ with $M$ gives
\[
 M\xrightarrow{p}M\xrightarrow{\iota}M\otimes_{\ku}M
   \longrightarrow\Sigma M .
\]
Consequently $1_M$ extends across $\iota$ to a map
$\mu\colon M\otimes_{\ku}M\to M$ with $\mu\iota=1_M$.
On $\pi_0$, the map $\iota$ identifies $\F_p$ with
$\F_p\otimes_{\Z}\F_p$ by $x\mapsto 1\otimes x$, so $\mu$ induces
ordinary multiplication.

The two maps from $M\wedge M$ to $H\F_p$, obtained by pairing and
then truncating or by truncating both factors and then multiplying,
therefore agree on $\pi_0$. They agree up to homotopy since $M\wedge M$
is connective and $H\F_p$ is concentrated in degree zero. Thus the
external product on first edges is the ordinary cup product.
Fix parentheses throughout. No ring structure on a Moore spectrum
is required.

\emph{From the product to the quotient.}
Resolve the rational quotient map, pull the products to the
resolution and push forward to $X$.
Write the resolution as $W\xleftarrow{\rho}\widetilde W\xrightarrow{q}X$.
For $\mathbf j=(j_1,\ldots,j_r)$ the resulting class is
\[
 B_{\mathbf j}=q_!\rho^*(A_{j_1}\boxtimes\cdots\boxtimes A_{j_r})
                       \in M^{2r}(X).
\]
The source and target of $q$ have the same dimension, so the virtual
normal bundle has complex rank zero. Thom collapse and the complex
orientation of $\ku$ acting on $M$ therefore give $q_!$ with no
degree shift. The truncation $M\to H\F_p$ is $\ku$-linear for the
action through $\ku\to H\Z\to H\F_p$, and the complex Thom class
maps to the ordinary Thom class. Hence taking the edge commutes
with $q_!$.

Shrink $X$ so that $q$ is a finite étale $C_m$-cover and $\rho$
is an isomorphism on its inverse image. On this open the ordinary
pushforward is trace, hence field corestriction at the generic point
by finite-coefficient comparison. One can also check this after
pullback to the cover. The pullback of the edge
of $B_{\mathbf j}$ there is the sum of the translates of
$a_{j_1}\boxtimes\cdots\boxtimes a_{j_r}$. At the generic point this
identifies the edge uniquely, since corestriction after restriction
is multiplication by $m$, a unit in $\F_p$. Thus
\[
 \operatorname{edge}(B_{\mathbf j})|_{\C(X)}
     =\operatorname{cor}_{E/\C(X)}
        (\alpha_{j_1}\boxtimes\cdots\boxtimes\alpha_{j_r}).
\]
For $r=2$ this gives the explicit global lifts $B_{(0,d)}$ of the
$\theta_d$ constructed in Section~\ref{sec:quotient}.
\end{proof}

\subsection{Consequences of the lift}
We have proved the bound on $L_p^{2r}$ in Theorem~\ref{main}.
Propositions~\ref{prop:stable} and \ref{prop:detect} give the
same bound on every stable model and an elementary abelian subgroup
of $J_p^{[2r]}$ there. Theorem~\ref{thm:diag} gives the assertion
on essential dimension and divisibility of coefficients by $p$.
Each $L_p^{2r}$ is finite, being an image of a subgroup of ordinary
finite-coefficient cohomology of a compact manifold.
In particular $B(m,r)\to\infty$ for fixed $r$, proving the assertion
about stable types. This conclusion already follows using the full
generic image from global ordinary finite-coefficient cohomology,
by the same proof of invariance.

\begin{cor}[Infinitely many values of the higher summand]\label{cor:many-values}
For fixed $p,r$ the groups $J_p(X(p,r,m))$ take infinitely many
isomorphism types. All are finite, of exponent dividing $p^r$.
In particular, among sixfolds with zero Brauer group admitting
a degree-four parametrization the abstract group $J_2$ alone
distinguishes infinitely many stable birational types.
\end{cor}
\begin{proof}
Unirationality gives rational connectedness, so
Corollary~\ref{cor:rc} gives finiteness as a quotient of a finite
torsion group. Restrict to the rational parametrization and apply
Proposition~\ref{prop:stable} for the exponent. The lower bound
on the rank of the subgroup killed by $p$ tends to infinity.
For instance one can choose the next $m$ so that $B(m,r)$
exceeds the ranks of all previously chosen groups. No computation
of the full groups is needed.
\end{proof}

\subsection{Splitting some of the blocks}

The degree of a parametrization and the coefficient of a relation supported on a positive-dimensional subset need not give the same bound. We isolate the pushforward used to pass from the former to the latter.

\begin{lemma}[Support under a dominant rational map]\label{lem:move}
Let $S$ and $Z$ be smooth projective integral complex varieties. If
$S\times\PP^h\dashrightarrow Z$ is dominant and generically finite of degree $e$, then
\[
  e[\eta_Z]\ \in\
  \im\bigl(\CH_0(D_{\C(Z)})\longrightarrow\CH_0(Z_{\C(Z)})\bigr)
\]
for some closed $D\subset Z$ of dimension at most $\dim S$.
\end{lemma}
\begin{proof}
Resolve the rational map by a sequence of blow-ups in smooth centers
\[
 S\times\PP^h\xleftarrow{\ \pi\ }M\xrightarrow{\ f\ }Z .
\]
For every field extension $K/\C$, the pushforward $\pi_*$ is an isomorphism on $\CH_0$ by the blow-up formula, and the projective bundle formula identifies $\CH_0((S\times\PP^h)_K)$ with $\CH_0(S_K)$ by projection \cite{Fulton}. Choose a constant section $S\times\{a\}$ meeting the open over which $\pi$ is an isomorphism. Its intersection with that open is dense in the section. Let $S'$ be the closure of the lift of this intersection to $M$.

Every zero-cycle class on the product is represented on the constant section. By the moving lemma on the smooth $S_K$ it has a representative in the indicated dense open of that section. Lift this cycle to $S'_K$. Injectivity of $\pi_*$ proves that these lifts represent all classes of $\CH_0(M_K)$. This uses the same $S'$ for every extension.

Take $K=\C(Z)$. The generic fiber of $f$ defines a zero-cycle of degree $e$ on $M_K$, with pushforward $e[\eta_Z]$. Represent its class on $S'_K$ and push forward. We may take $D=f(S')$, which is closed by properness.
\end{proof}

\begin{prop}[Bounds from partial splitting]\label{prop:partial}
For $X=X(p,r,m)$ and $1\le c\le r$, put $d_c=(r-c)(p+1)$. Then
\[
          \operatorname{Tor}^{(d_c)}(X)\mid p^c,\qquad
          p^c J_p^{[2a]}(X)=0\quad\text{if }2a>d_c .
\]
The second bound holds on every smooth projective model stably birational to $X$.
\end{prop}
\begin{proof}
In the notation of Section~\ref{sec:quotient}, adjoin $u_i$ for just $c$ of the blocks to $E=\C(Y^r)$. The extension over $E$ has degree $p^c$ by geometric integrality of the product of generic torsors. Each split block is rational of dimension $p+1$, independently of the others. Since $[E:\C(X)]=m$, this gives a dominant rational map
\[
       Y^{r-c}\times\PP^{c(p+1)}\dashrightarrow X
                  \quad\text{of degree }mp^c .
\]
Here $Y^0$ is a point. By Lemma~\ref{lem:move} this degree is a coefficient on support of dimension at most $d_c$. The degree-$p^r$ rational parametrization already gives a coefficient on point support by the same lemma. The allowable coefficients on support of dimension at most $d_c$ form an ideal in $\Z$, since one may take finite unions of supports. They therefore include $\gcd(mp^c,p^r)=p^c$. Theorem~\ref{thm:diag} applied in filtration $2a>d_c$ gives the annihilation, and Proposition~\ref{prop:stable} transports it to stable models.
\end{proof}

\begin{cor}[Sharp support order and exponent in dimension six]\label{cor:six}
For any odd $m\ge3$, the sixfold $X=X(2,2,m)$ satisfies
\[
  \operatorname{Tor}^{(3)}(X)=2,\qquad
  J_2(X)\cong(\Z/2)^{b_m},\qquad m-1\le b_m<\infty .
\]
\end{cor}
\begin{proof}
Set $c=1$ above. The support dimension is three and the two coefficients are $2m$ and four. Thus coefficient two is possible and $2J_2(X)=0$, since $J_2=J_2^{[4]}$. The independent lifts give a subgroup of rank $m-1$, so coefficient one is impossible by Theorem~\ref{thm:diag}. Finiteness was proved above. A finite abelian group killed by two is a vector space over $\F_2$, proving the formula.
\end{proof}

For point support the degree-four map gives coefficient four by
Lemma~\ref{lem:move} with $S=\pt$. A class of order two forces even
coefficients by Theorem~\ref{thm:diag}. These preliminary bounds give
the three pairs below. Theorem~\ref{thm:all-point} will exclude $(4,4)$
by replacing the coordinates of the product one at a time.

\pdfbookmark[2]{Point support and parametrization degrees}{hbDegreeSupport}
\begin{degreecor}[Preliminary bounds on point support and parametrization degrees]\label{cor:degree-support}
Let $Z$ be a smooth projective unirational complex variety of
dimension $d$. Then $\Tor^{(0)}(Z)$ divides the degree of every
dominant rational map $\PP^d\dashrightarrow Z$. Write $d_{\min}(Z)$
for the least such degree. For odd $m\ge3$ and $X=X(2,2,m)$,
\[
 \boxed{2\mid\Tor^{(0)}(X)\mid d_{\min}(X),\qquad d_{\min}(X)\le4.}
\]
In particular
\[
  \bigl(\Tor^{(0)}(X),d_{\min}(X)\bigr)
     \in\{(2,2),(2,4),(4,4)\}.
\]
\end{degreecor}
\begin{proof}
Put $K=\C(Z)$ and let $I_0(Z)$ consist of the integers $N$ for
which $N[\eta_Z]\in\CH_0(Z_K)$ is represented on a finite set of
complex points after base change to $K$. Two such relations can be
subtracted on the union of their supports. Thus $I_0(Z)$ is a
subgroup of $\Z$. For every parametrization of degree $e$,
Lemma~\ref{lem:move} with $S=\pt$ gives $e\in I_0(Z)$. In particular
this subgroup is nonzero and its positive generator $\Tor^{(0)}(Z)$
divides every such $e$.

For the sixfold, $I_0(X)$ is contained in the ideal of coefficients
on supports of dimension at most three. The latter is $2\Z$ by
Corollary~\ref{cor:six}, so $2\mid\Tor^{(0)}(X)$. The parametrization
of degree four gives $d_{\min}(X)\le4$. Divisibility excludes the
pair $(4,2)$, leaving the three pairs displayed above.
\end{proof}

\pdfbookmark[2]{Parametrization degrees by a projective line}{hbDegreeLine}
\phantomsection\label{par:line-proof}
\begin{proof}[Second proof of Corollary~\ref{cor:degree-support} by a projective line]
Let $\phi:\PP^d\dashrightarrow Z$ have degree $e$. Choose a complex
point $c$ in its domain of definition and set $z=\phi(c)$. We will
obtain a relation supported on this single point. Put $K=\C(Z)$ and
$L=\C(\PP^d)$, with the embedding $K\hookrightarrow L$ induced by
$\phi$. Then $[L:K]=e$.

For $d=0$ the assertion is immediate. Otherwise the generic point
of $\PP^d$ gives an $L$-point $b$ of $\PP^d_L$ with
$\phi_L(b)=(\eta_Z)_L$. The line through $b$ and $c_L$ is defined
over $L$. Both points lie in the domain of $\phi_L$, so its
restriction to the line is defined on a dense open. Since the line
is a smooth curve and $Z_L$ is proper, this restriction extends to
a morphism $\PP^1_L\to Z_L$
(\href{https://stacks.math.columbia.edu/tag/0BXZ}{Stacks Project, Tag 0BXZ}).

The two $L$-points are rationally equivalent on the line. Push
forward to $Z_L$, then along the finite projection $Z_L\to Z_K$.
Each point in the first equality below lies over a $K$-rational
point with residue field extension of degree $e$. Thus
\[
 [(\eta_Z)_L]=[z_L]\ \text{in }\CH_0(Z_L)
 \quad\Longrightarrow\quad
 \boxed{e[\eta_Z]=e[z_K]\ \text{in }\CH_0(Z_K).}
\]
Here we used the degree formula and compatibility of proper
pushforward with rational equivalence
(\href{https://stacks.math.columbia.edu/tag/02R3}{Tag 02R3} and
\href{https://stacks.math.columbia.edu/tag/02S2}{Tag 02S2}).

It follows that $e$ annihilates the image of $[\eta_Z]$ in
$\CH_0(Z_K)/\im(\CH_0(Z)\to\CH_0(Z_K))$. Its order is
$\Tor^{(0)}(Z)$, since the base changes of zero-cycles on $Z$
are exactly the cycles on finite sets of constant points. For the
sixfold, every point-supported coefficient is even by
Theorem~\ref{thm:diag}, and a degree-four map exists. Applying
divisibility to a map of least degree gives all the assertions.
\end{proof}

The distinction between the two minima is visible in the proof.
We can subtract relations on finite sets of points. The proof gives
no corresponding operation on rational maps. Even after we obtain
coefficient two on a point, the least parametrization degree remains
to be determined.

\pdfbookmark[2]{One point for the gcd of parametrization degrees}{hbDegreeGcd}
\paragraph{A common point for several parametrizations.}
In the \hyperref[par:line-proof]{projective-line proof} the constant
point can be chosen anywhere in the image of the domain of definition.
This freedom lets us combine degrees while keeping the support fixed.

\begin{degreecor}[A single point for the gcd]\label{cor:degree-gcd}
Let $Z$ be as in Corollary~\ref{cor:degree-support} and put $K=\C(Z)$.
Write $g(Z)$ for the greatest common divisor of the degrees of all
dominant rational maps $\PP^{\dim Z}\dashrightarrow Z$. There is a
dense open $V\subset Z$ such that every $z\in V(\C)$ satisfies
\[
  \boxed{g(Z)\bigl([\eta_Z]-[z_K]\bigr)=0
                   \quad\text{in }\CH_0(Z_K).}
\]
In particular $\Tor^{(0)}(Z)\mid g(Z)\mid d_{\min}(Z)$.
\end{degreecor}
\begin{proof}
The ideal of $\Z$ generated by the degrees contains its positive
generator $g(Z)$. Thus finitely many parametrizations
$\phi_1,\ldots,\phi_r$ of degrees $e_i$ suffice to write
$g(Z)=\sum_i n_i e_i$ with $n_i\in\Z$.

For each $i$ let $U_i$ be the domain of definition of $\phi_i$.
The image of $U_i$ is constructible by Chevalley's theorem and
contains the generic point of $Z$. It therefore contains a dense
open $V_i$ (Stacks Project,
\href{https://stacks.math.columbia.edu/tag/054K}{Tag 054K} and
\href{https://stacks.math.columbia.edu/tag/005K}{Tag 005K}).
Take $V=\bigcap_i V_i$. For $z\in V(\C)$ the fibre of each
$\phi_i|_{U_i}$ over $z$ is nonempty and of finite type over $\C$.
It therefore contains a complex point $c_i$.

Apply the line argument with $c_i$ for each $\phi_i$. After
pushforward all the relations lie in the same group $\CH_0(Z_K)$
and have the same two terms. Hence
\[
 \sum_i n_i e_i\bigl([\eta_Z]-[z_K]\bigr)=0 .
\]
This gives the asserted relation. Its support gives the first
divisibility, and the second follows from the definition of $g(Z)$.
\end{proof}

For the sixfolds this gives $2\mid g(X)\mid 4$. For example, a
parametrization of degree congruent to two modulo four would give
$g(X)=2$. The point relation in Theorem~\ref{thm:all-point} will
require no such parametrization.

\newpage
\pdfbookmark[2]{The exact order at every complex point}{hbPointOrder}
\paragraph{Removing the restriction on the point.}
The dense open in Corollary~\ref{cor:degree-gcd} was needed to
choose preimages under several maps. We can now dispense with
those choices by first working over $\C$.

\begin{degreecor}[The order of the difference of two points]\label{cor:point-order}
Let $Z$ be smooth, projective and unirational over $\C$, and set
$K=\C(Z)$. For every $z\in Z(\C)$ one has
\[
 \boxed{\operatorname{ord}_{\CH_0(Z_K)}
       \bigl([\eta_Z]-[z_K]\bigr)=\Tor^{(0)}(Z).}
\]
In particular $g(Z)([\eta_Z]-[z_K])=0$ for every such $z$.
\end{degreecor}
\begin{proof}
For a point the difference is zero and its order is one. In positive
dimension fix a parametrization and a dense open $V\subset Z$
contained in the image of its domain of definition. Any two
distinct complex points of $V$ admit complex preimages. The line
joining the preimages maps rationally to $Z$ and the map extends
over the line by properness. Pushing forward the relation on the
line shows that the two points have the same class in $\CH_0(Z)$.

If $Z\setminus V$ is nonempty, choose a projective embedding and
a hypersurface containing $Z\setminus V$ but not $Z$. Its section
on $Z$ is a divisor. The moving lemma
(\href{https://stacks.math.columbia.edu/tag/0B1U}{Stacks Project, Tag 0B1U})
moves any zero-cycle to one meeting this divisor properly, hence
disjoint from it. Thus every zero-cycle is equivalent to one
supported in $V$. It follows that degree gives
$\CH_0(Z)\simeq\Z$.

After base change the image of $\CH_0(Z)$ in $\CH_0(Z_K)$ is
therefore $\Z[z_K]$ for every $z\in Z(\C)$. If $n[\eta_Z]$ belongs
to this image, taking degrees over $K$ gives $n[\eta_Z]=n[z_K]$.
Conversely this equality is a relation on point support.
The least positive $n$ is $\Tor^{(0)}(Z)$ by
Corollary~\ref{cor:degree-support} and its first proof.
The final assertion follows from $\Tor^{(0)}(Z)\mid g(Z)$.
\end{proof}

The least coefficient for a prescribed constant point is thus
independent of the point. Whether it equals $g(Z)$ is a separate
question.

\paragraph{Integral torsion.}

The global edge classes also survive with $D_p$ coefficients by
the generic injection following Lemma~\ref{lem:symbols}.
Every smooth projective stable model $X'$ is unirational. Indeed, after stabilization the degree-$p^r$ parametrization and a birational map to a product of $X'$ with projective space give a dominant rational map from a projective space to $X'$. Projection gives unirationality of the factor. Restricting to a general linear subspace of dimension $\dim X'$ gives a generically finite parametrization, as one sees from surjectivity of the differential at a general point in characteristic zero. Lemma~\ref{lem:move} gives a point-supported diagonal relation with some positive coefficient. For ordinary cohomology with finite coefficients, evaluation
on closed points followed by corestriction respects rational
equivalence. Indeed cup the pulled back étale class with the
zero-cycle class and apply proper trace. Evaluation of a
positive-degree class at a constant complex point is zero. The
diagonal relation therefore kills the whole generic image from global positive-degree
ordinary $D_p$ cohomology by a fixed integer, passing through finite
coefficients. Each smooth projective model thus has a bound independent of the coefficient level. In particular the divisible part of its global cohomology maps to zero.
By the Bockstein sequence for $\Z_{(p)}\to\Q\to D_p$ the generic image in degree $2r$ is
a quotient of $H^{2r+1}(X';\Z)[p^\infty]$. It contains the
independent mod $p$ classes. The finite abelian group structure theorem
gives the stated lower bound on $p$-rank.

\newpage

\subsection{The exact rank on the sixfolds}\label{subsec:exact-rank}

We now determine the integer $b_m$ in Corollary~\ref{cor:six}.
Fix an odd $m\ge3$, let $h=m-1$ and write $k=\F_2$, $D=D_2$,
$S=Y\times Y$ and $X=X(2,2,m)$, with $Y$ the threefold of
Section~\ref{sec:norm}. The map $S\dashrightarrow X$ is the quotient
by the diagonal rotation, up to birational modification. For this
subsection use the notation of Section~\ref{sec:sym} at $p=2$,
\[
 \mathcal W_j(T)=\im\big(H^j(T;k)\longrightarrow H^j(\C(T);k)\big).
\]
We first compute the degree-four image. We then pass to periodic
$K$-theory to rule out classes in $J_2$ with zero generic edge.

\begin{lemma}[Ordinary images of the blocks and the quotient]\label{lem:six-ordinary}
For $V=k^m/k(1,\ldots,1)$ with cyclic shift, we have
$\mathcal W_2(Y)=V$ and $\mathcal W_j(Y)=0$ for $j>0$, $j\ne2$.
Moreover $\mathcal W_j(X)=0$ for $1\le j<4$, and restriction gives
\[
 L_2^4(X)=\mathcal W_4(X)
 \xrightarrow{\ \sim\ }\mathcal W_4(S)^{C_m}
 \simeq(V\otimes_k V)^{C_m},\qquad \dim_k\mathcal W_4(X)=h .
\]
\end{lemma}
\begin{proof}
Simple connectivity gives degree-one vanishing. Kummer theory identifies
$\mathcal W_2(Y)$ with $\Br(Y)[2]$, which is $V$ by
Lemmas~\ref{block} and~\ref{symbols}. The degree-three image is
unramified. It vanishes by Colliot-Thélène--Voisin
\cite[Corollary~6.2]{CTV}, applied with $n=2$ to the smooth projective
uniruled threefold $Y$. Higher degrees vanish by cohomological dimension.

Apply Künneth to the global cohomology of $S$ and then restrict
generically. A factor vanishing on a dense open kills the external
product there. This gives
$\mathcal W_2(S)=V\oplus V$ by the two slices, and zero in degrees one
and three. In degree four only bidegree $(2,2)$ remains. Its image is
$V\otimes_k V$ by the independence in Lemma~\ref{symbols}.
Restriction from $X$ is injective into the invariants since the degree
$m$ is odd. Over $\overline k$ each nontrivial character occurs once
in $V$ and pairs with its inverse in $V\otimes_k V$. Thus $V^{C_m}=0$
and the invariant tensors have dimension $h$. The $h$ independent
traces lifted in Lemma~\ref{lem:global-lifts} attain this bound.
\end{proof}

Put $R=\KU$, $M=R/2$ and $R_D=\operatorname{cofib}(R\to R[1/2])$.
For any theory $E$ write $I_E^j(T)=\im(E^j(T)\to E_\eta^j(\C(T)))$.
A tilde in degree zero denotes the kernel of rank.

\begin{prop}[The full image on the double product]\label{prop:six-cover}
The reduced periodic image $\widetilde I_{R_D}^0(S)$ is an
$\F_2$-vector space of dimension $2h+h^2=m^2-1$. Its part in
generic filtration at least four consists precisely of the mixed
products of the two degree-two families and their sums. The generic
edge gives a $C_m$-equivariant isomorphism
\[
             J_2(S)\xrightarrow{\ \sim\ }\mathcal W_4(S)
                         \simeq V\otimes_k V,\qquad J_2^{[6]}(S)=0 .
\]
Here and below we identify field cohomology with coefficients $k$
with its image under $k\hookrightarrow D$ as explained after Lemma~\ref{lem:symbols}.
\end{prop}
\begin{proof}
\emph{Integral torsion on one block.}
Unirationality gives $H^i(Y,\cO_Y)=0$ for $i>0$ by pullback of
forms to a resolution of a rational parametrization and Hodge
symmetry. The exponential sequence and finite-coefficient comparison
therefore identify the torsion of $H^3(Y;\Z)$ with $\Br(Y)$,
killed by two. The linking pairing gives the dual torsion in
$H^4(Y;\Z)$. Simple connectivity, Poincaré duality and universal
coefficients give $H^1=H^5=0$ and $H^2$ free.

In the integral $R$-AHSS only column three contributes to odd total
degrees. Its incoming $d_3$ vanishes on coefficients from a point.
Its outgoing $d_3$ has torsion image by the rational Chern character
and target in a copy of $\Z$ in column six. There are no higher
incident differentials. Hence $R^1(Y)\simeq H^3(Y;\Z)$. In degree
zero the torsion lies in filtration four since the rank and column
two are free. It injects into $H^4(Y;\Z)$ since filtration six is
free. Indeed the only possible $d_3$ into column four and $d_5$ into
column six start in column one. In particular both parities of
$R^*(Y)$ have torsion killed by two.

\emph{Why no order-four extension occurs on the product.}
Put $N=F(\Sigma^\infty Y_+,R)$, the function spectrum. Choose
generators of cyclic summands of the finitely generated groups
$\pi_0 N,\pi_1 N$. Represent each by a map of $R$-modules from a
shift of $R$. For a generator of order two, exactness extends the
map across the corresponding shift of $M$. The resulting map from
a finite wedge of shifts of $R$ and $M$ induces an isomorphism on
all homotopy groups by Bott periodicity. This gives a splitting
of $N$ as an $R$-module, with no equivariance required.

By finite duality $F(\Sigma^\infty S_+,R)\simeq N\otimes_R N$,
where $\otimes_R$ is the derived tensor product. Indeed, for a
finite spectrum $A$ one has $F(A,R)\simeq A^\vee\wedge R$.
Since $\pi_1M=0$, the defining cofiber sequence gives
\[
 [M,M]_R\hookrightarrow [R,M]_R=\pi_0M=k .
\]
Thus $2\,\mathrm{id}_M=0$ as an $R$-map, and
$M\otimes_R M\simeq\operatorname{cofib}(2\,\mathrm{id}_M)
\simeq M\vee\Sigma M$. It follows that $2R^1(S)_{\rm tors}=0$.

\emph{Reduction of the generic image to mod two.}
The coefficient sequence gives
\[
 0\longrightarrow\widetilde R^0(S)\otimes D
 \longrightarrow\widetilde R_D^0(S)
 \xrightarrow{\partial}R^1(S)[2^\infty]\longrightarrow0 .
\]
For $z$ in the middle term, $2\partial z=0$. Hence the mod-two
Bockstein $M^0(S)\to R^1(S)$ has a preimage $b$ of $\partial z$.
Subtract its constant rank. The map of cofiber sequences from
$R\xrightarrow{2}R$ to $R\to R[1/2]$ uses the identity on the source
and division by two on the target. It commutes with the connecting
maps. Consequently $z-\iota(b)$ lies in the divisible left term,
where $\iota$ is the map induced by $M\to R_D$.

That left term vanishes generically. Each block becomes rational
after adjoining $\sqrt{x}$, so $S$ admits a degree-four rational
parametrization. The pullback of a reduced global class vanishes
generically on $\PP^6$. Indeed, resolving the graph and pushing to
$\PP^6$ gives a class of rank zero, trivial on the affine chart.
As in Proposition~\ref{prop:stable}, on a finite étale open transfer
after pullback is multiplication by the bundle of sheets. This
bundle trivializes on a smaller open and has rank four. The argument
applies to $R_D$ as an $R$-module. Thus four kills the reduced
generic image, so its divisible subgroup vanishes. We have proved
that $\widetilde I_M^0(S)\to\widetilde I_{R_D}^0(S)$ is surjective.

\emph{The external pairing at two.}
On $Y$, odd $M$-classes start in filtration three since $H^1(Y;k)=0$.
Their leading terms vanish generically by Lemma~\ref{lem:six-ordinary},
and generic filtration above three vanishes. For reduced even classes
only column two survives generically. All of $V$ lifts by
Lemma~\ref{lem:global-lifts}. Hence
\[
              I_M^1(Y)=0,\qquad I_M^0(Y)=k\oplus V
\]
by rank and the reduced edge.

Invert Bott in the binary pairing of Lemma~\ref{lem:global-lifts}.
Equivalently, extend $\mathrm{id}_M$ across $M\otimes_R M$ as above.
The left unit holds by construction, and the right unit acts as the
identity since it fixes $\pi_0M$ and $[M,M]_R$ injects into $\pi_0M$.
The pairing is balanced over $B=R^*(\pt)/2=k[\beta^{\pm1}]$, where
$\beta$ is the Bott generator in degree $-2$. For finite CW complexes
the induced map
\[
 M^*(A)\otimes_B M^*(Y)\longrightarrow M^*(A\times Y)
\]
is an isomorphism. Use reduced theories on based spaces and smash
products, adjoining disjoint basepoints for the displayed formula.
Both sides are cohomology theories in the first variable since graded
$B$-modules are free. The left unit gives the assertion on spheres,
and cellular induction finishes. This uses no commutativity of the
pairing at two (compare \cite[Example~8.4]{Strickland}).

\emph{Leading terms and the edge.}
External products with a generically zero factor vanish generically.
The preceding surjections therefore exhibit $\widetilde I_{R_D}^0(S)$
as a quotient of $V\oplus V\oplus(V\otimes_k V)$ over $k$.
Choose lifts $a_i\in(\ku/2)^2(Y)$ of a basis of $V$. The single-factor
classes $\beta a_i$ from the two projections have independent leading
terms in filtration two. Their mixed products are the periodic images
of $a_i\boxtimes a_j$ multiplied by $\beta^2$. The pairing agrees with
ordinary multiplication on first edges, so the mixed terms are
independent in filtration four by Lemma~\ref{symbols}. These
independences persist under $\iota$ by Lemma~\ref{lem:symbols}.
This proves the dimension formula. All products were taken before
passing to $D$ coefficients.

The map $\ku^4_\eta(\C(S);D)\to R^0_{D,\eta}(\C(S))$ obtained by
periodicization and multiplication by $\beta^2$ identifies the
source with generic filtration four. Indeed the generic spectral
sequences collapse by Lemma~\ref{lem:symbols}, the map is an
isomorphism on graded pieces in columns at least four, and the
source has no lower columns. The filtrations are bounded.
Among the basis elements above, exactly the mixed ones span this
filtration in the reduced image. Each already comes from a global
connective class in degree four. Their independent edges exclude
any nonzero element in generic filtration six. The edge is natural
under the rotations, independently of the choices of lifts.
\end{proof}

\begin{theorem}[Exact rank of the sixfold invariant]\label{thm:six-rank}
For $X=X(2,2,m)$ with $m\ge3$ odd, restriction and the generic edge give
\[
 J_2(X)\xrightarrow{\ \sim\ } J_2(S)^{C_m}
 \xrightarrow{\ \sim\ }(V\otimes_k V)^{C_m}
 \simeq\mathcal W_4(X)=L_2^4(X).
\]
In particular $J_2(X)\cong(\Z/2)^{m-1}$ and $J_2^{[6]}(X)=0$.
Distinct odd $m$ give distinct stable birational types.
\end{theorem}
\begin{proof}
Restriction into the invariants is injective by
Proposition~\ref{prop:stable} since $m$ is odd.
Proposition~\ref{prop:six-cover} gives dimension $h$ for the target.
The $h$ classes of Lemma~\ref{lem:six-ordinary} have global mod-two
connective lifts and independent generic edges after inclusion of
coefficients. Thus the injection is onto and its composite with the
edge identifies $J_2(X)$ with the indicated ordinary image by
naturality. The filtration assertion follows by restriction.
Stable birational invariance now distinguishes the different ranks.
\end{proof}

\newpage

\subsection{The point-supported order for every prime}\label{subsec:all-point}
The partial splitting of Proposition~\ref{prop:partial} gives several
maps of different degrees. For a relation on zero-cycles we can instead
vary one coordinate at a time. The same coefficient then works for
the whole product.

\begin{theorem}[Exact support orders]\label{thm:all-point}
Let $X=X(p,r,m)$ be as in Theorem~\ref{main}. For any smooth projective
$X'$ stably birational to $X$, put $K=\C(X')$. For every $z\in X'(\C)$,
\[
 \boxed{\quad
 \operatorname{ord}_{\CH_0(X'_K)}\bigl([\eta_{X'}]-[z_K]\bigr)
   =\Tor^{(i)}(X')=p\qquad(0\le i<2r).\quad}
\]
In particular $J_p(X')$ is a finite elementary abelian group of rank
at least $B(m,r)$.
\end{theorem}
\begin{proof}
\emph{One coordinate at a time.}
Put $W=Y^r$, $E=\C(W)$ and $F=\C(X)$. Write
$\eta_W=(\xi_1,\ldots,\xi_r)$ as an $E$-point. Each projection
$W\to Y$ gives an embedding $\C(Y)\hookrightarrow E$. The degree-$p$
parametrization of $Y$ and Corollaries~\ref{cor:degree-support}
and~\ref{cor:point-order}, followed by this field extension, give
\[
       p\bigl([\xi_i]-[(y_i)_E]\bigr)=0
       \quad\text{in }\CH_0(Y_E)\qquad(y_i\in Y(\C)).
\]
Choose $y=(y_1,\ldots,y_r)$ in the domain of the rational quotient
map to $X$. Suppress base change on constant points and put
$P_i=(y_1,\ldots,y_i,\xi_{i+1},\ldots,\xi_r)$ for $0\le i\le r$.
The closed embedding $Y_E\to W_E$ fixing the other coordinates sends
the $i$th relation to $p([P_{i-1}]-[P_i])=0$. Adding gives
$p([\eta_W]-[y_E])=0$.

\emph{Descent to the quotient.}
Resolve $W\dashrightarrow X$ as
$W\xleftarrow{\rho}\widetilde W\xrightarrow{q}X$ by smooth blow-ups
away from the domain of definition. The map $\rho_{E*}$ is an
isomorphism on $\CH_0$ by the blow-up formula \cite{Fulton}.
Lift the relation at the two points and push by $q_E$. With $x$ the
image of $y$ this gives $p([(\eta_X)_E]-[x_E])=0$.
Push along $X_E\to X_F$ of degree $m$. The class
$[\eta_X]-[x_F]$ is killed by $mp$ and also by $p^r$ by the rational
parametrization and Corollary~\ref{cor:point-order}. Their gcd is $p$.

\emph{Stable models.}
The relation holds at every complex point of $X$ by
Corollary~\ref{cor:point-order}. It passes to $X\times\PP^b$ by
extension of fields and the projective bundle formula on $\CH_0$.
Choose a birational map $X\times\PP^b\dashrightarrow X'\times\PP^c$.
Choosing the constant point in its domain and using the preceding
resolution argument with degree one gives the relation on the target.
Project to $X'$ over $K(t_1,\ldots,t_c)$. Restriction from
$\CH_0(X'_K)$ to this field is injective. Indeed, spread a rational
equivalence over a nonempty open of $\mathbb A^c_K$ and specialize
at a $K$-point there, which exists since $K$ is infinite.
This proves the upper bound at one complex point of $X'$, hence at
every such point by Corollary~\ref{cor:point-order} since $X'$ is
unirational.

Finally the independent lifts and Propositions~\ref{prop:stable}
and~\ref{prop:detect} give a subgroup $(\Z/p)^{B(m,r)}$ of
$J_p^{[2r]}(X')$. Since $B(m,r)>0$, Theorem~\ref{thm:diag} forces
$p$ to divide every coefficient on support of dimension $<2r$.
Applied to the point relation it gives $pJ_p(X')=0$.
Finiteness follows from Corollary~\ref{cor:many-values} and
Proposition~\ref{prop:stable}.
\end{proof}

For $X=X(2,2,m)$ both coefficients $2m$ and four now occur at the
same point. Subtracting $(m-1)/2$ copies of the second relation
from the first gives coefficient two. Thus the list in
Corollary~\ref{cor:degree-support} reduces to
\[
  \bigl(\Tor^{(0)}(X),d_{\min}(X)\bigr)\in\{(2,2),(2,4)\}.
\]
The subtraction takes place in $\CH_0(X_{\C(X)})$. It does not
construct a rational parametrization of degree two.

\newpage

\subsection{The full filtration at the prime two}\label{subsec:two-filtration}
For $r$ blocks a class can use any subset of the positions.
This accounts for the binomial coefficients below. As in
Section~\ref{subsec:exact-rank}, let $k=\F_2$, $D=D_2$,
$V=k^m/k\mathbf1$, and write $\mathcal W_s$ for the image of
ordinary global mod-two cohomology in field cohomology.
For $1\le j\le r$ put
\[
 b_j=\binom rj B(m,j),\qquad
 B(m,j)=\frac{(m-1)^j+(-1)^j(m-1)}{m}.
\]
Thus $b_1=0$. Set $b_j=0$ for $j>r$.

\begin{theorem}[All filtration levels at two]\label{thm:two-filtration}
Let $X=X(2,r,m)$, $r\ge2$, $m\ge3$ odd. For every $j\ge1$,
\[
 L_2^{2j}(X)=\mathcal W_{2j}(X)
 \xrightarrow{\ \sim\ } C_2^{2j}(X),\qquad
 \dim_k C_2^{2j}(X)=b_j ,
\]
where the arrow is coefficient inclusion at the generic point.
Both ordinary images vanish in positive odd degrees. For $a\ge2$,
\[
 \boxed{\begin{aligned}
 J_2^{[2a]}(X)&=J_2(X)\cap F_\eta^{2a},&
 \dim_k J_2^{[2a]}(X)&=\sum_{j=a}^r b_j,\\
 J_2^{[2a]}(X)/J_2^{[2a+2]}(X)&\xrightarrow{\ \sim\ }C_2^{2a}(X),&
 J_2(X)&\cong(\Z/2)^{\,m^{r-1}-1}.
 \end{aligned}}
\]
The arrow in the second row is the generic leading term. All assertions
hold on every smooth projective stable model of $X$.
\end{theorem}
\begin{proof}
\emph{The ordinary images on $S=Y^r$.}
By Lemma~\ref{lem:six-ordinary}, the only positive mod-two image
on $Y$ is $V$ in degree two. Global Künneth followed by generic
restriction therefore gives zero in odd degrees and a surjection
\[
 \bigoplus_{\substack{I\subseteq\{1,\ldots,r\}\\|I|=j}}
              V^{\otimes j}\ \longrightarrow\ \mathcal W_{2j}(S).
\]
Use the factors in $I$ in increasing order and put the unit elsewhere.
To test a relation, choose an open on which it holds. For fixed $I$
freeze the positions outside $I$ at complex points so that the resulting
slice meets this open. The relation then holds generically on the
slice. Every other summand uses at least one frozen position in
positive degree and vanishes. Lemma~\ref{symbols} separates the words
in the remaining summand, with the single-block case given by
Lemma~\ref{lem:six-ordinary}. Thus the map is an isomorphism.
The rotation acts diagonally on each tensor power and preserves $I$.

Every word has a global lift in $(\ku/2)^{2j}(S)$ by
Lemma~\ref{lem:global-lifts}, using the projection onto the active
positions. We always fix parentheses and take products before
including coefficients in $D$.

\newpage

\pdfbookmark[3]{The ordinary and periodic images on the product}{hbTwoPeriodic}
\emph{Passing from $k$ to $D$.}
By the integral calculation in Proposition~\ref{prop:six-cover},
all integral cohomology torsion of $Y$ is killed by two. The integral
Künneth sequence splits as a sequence of abelian groups. Its tensor
and $\Tor$ terms thus give the same assertion on $S$ by induction.
For $s>0$ the coefficient sequence is
\[
 0\longrightarrow H^s(S;\Z)\otimes D
 \longrightarrow H^s(S;D)
 \xrightarrow{\partial} H^{s+1}(S;\Z)[2^\infty]\longrightarrow0 .
\]
The right hand group is killed by two, so each of its elements is a
mod-two Bockstein. The two connecting maps commute with the
coefficient inclusion $k\hookrightarrow D$, as is seen by mapping
$\Z\xrightarrow{2}\Z$ to $\Z\to\Z[1/2]$ by the identity and division
by two. The divisible left term vanishes generically since the
degree-$2^r$ rational parametrization of $S$ kills the positive
generic image by transfer. Thus $\mathcal W_s(S)\to C_2^s(S)$ is
onto, and Lemma~\ref{lem:symbols} gives injectivity.

\emph{A bound on the entire periodic image.}
Keep $R=\KU$, $M=R/2$, $R_D=\operatorname{cofib}(R\to R[1/2])$ and the
notation $I$ of Proposition~\ref{prop:six-cover} for generic images.
For $N=F(\Sigma^\infty Y_+,R)$ finite duality gives
\[
        F(\Sigma^\infty S_+,R)\simeq N^{\otimes_R r}.
\]
The splitting of $N$ into shifts of $R$ and $M$ in that proposition
and the identity $M\otimes_R M\simeq M\vee\Sigma M$ give such a
splitting for every tensor power. In particular
$2R^1(S)_{\rm tors}=0$. This rules out extensions of order four
before applying the coefficient sequence
\[
 0\longrightarrow\widetilde R^0(S)\otimes D
 \longrightarrow\widetilde R_D^0(S)
 \xrightarrow{\partial} R^1(S)[2^\infty]\longrightarrow0 .
\]
Here the tilde denotes the kernel of rank. Again the divisible term
vanishes generically by the parametrization, using the periodic
transfer of Proposition~\ref{prop:six-cover}. Lifting the boundary by
the mod-two Bockstein and subtracting the constant rank gives a
surjection $\widetilde I_M^0(S)\to\widetilde I_{R_D}^0(S)$.

Iterate the external Künneth isomorphism of
Proposition~\ref{prop:six-cover} with fixed parentheses. At each step
the two spaces have finite CW type and the graded modules over
$B=k[\beta^{\pm1}]$ are free. This gives
\[
  M^*(Y)^{\otimes_B r}\ \xrightarrow{\ \sim\ }\ M^*(S).
\]
If a factor restricts to zero on a dense open, the product vanishes
on its inverse image. The map to the generic image therefore factors
through the tensor product of the one-block images. The all-unit
tensor accounts for the constant rank.
Since $I_M^1(Y)=0$ and $I_M^0(Y)=k\oplus V$, the reduced periodic
image with $D$ coefficients is a quotient of
\[
 \bigoplus_{\varnothing\ne I\subseteq\{1,\ldots,r\}}V^{\otimes |I|}.
\]
Its dimension over $k$ is therefore at most
$\sum_{j=1}^r\binom rj(m-1)^j=m^r-1$. The argument uses the
binary pairing on $M$ only. No multiplication on $R_D$ is needed.

\newpage

\pdfbookmark[3]{Leading terms and descent under rotation}{hbTwoDescent}
\emph{The bound is attained in every filtration degree.}
For each nonempty $I$ of size $j$ choose the global connective
lifts of a tensor basis constructed above. Pass to periodic theory,
multiply by $\beta^j$ to reach degree zero and include coefficients
in $D$. Their leading terms in column $2j$ are the basis words
in $\mathcal W_{2j}(S)\simeq C_2^{2j}(S)$. A relation would contradict
independence in the smallest weight occurring. We now have $m^r-1$
independent vectors, so they form a basis. For the same reason the
part of this image in generic filtration at least $2a$ has basis
exactly the vectors of weights $j\ge a$.

Periodicization followed by $\beta^2$ embeds the generic
$\ku^4(-;D)$ group in periodic degree zero and preserves and reflects
filtration. Indeed, by Lemma~\ref{lem:symbols} the map on graded
terms is an isomorphism in columns at least four, and the source
has no lower terms. For $a\ge2$ every basis vector of weight $j\ge a$
comes from $J_2^{[2a]}(S)$ by applying $\beta^{j-a}$ to the
degree-$2j$ lift before mapping to degree four. Hence
\[
 J_2(S)\cap F_\eta^{2a}=J_2^{[2a]}(S),\qquad
 J_2^{[2a]}(S)/J_2^{[2a+2]}(S)
                \xrightarrow{\ \sim\ } C_2^{2a}(S).
\]
The leading-term map is equivariant even if the chosen lifts are not.

\emph{Descent.}
The odd degree $m$ makes restriction from $X$ injective on the
ordinary and connective images. On each $I$ of size $j$ the
invariant subspace of $V^{\otimes j}$ has dimension $B(m,j)$ by
the character count in Section~\ref{sec:quotient}. This gives an
upper bound $b_j$ for $\dim_k C_2^{2j}(X)$. Every invariant word
combination is a trace, since the trace acts on invariants by
$m=1$ in $k$. Apply the resolved pushforward of
Lemma~\ref{lem:global-lifts} to a lift of a preimage under trace.
After restriction the ordinary edge is the desired invariant.
Consequently
\[
 L_2^{2j}(X)=\mathcal W_{2j}(X)\ \simeq\
 C_2^{2j}(X)\ \simeq\ C_2^{2j}(S)^{C_m}
 \qquad(j\ge1).
\]
Odd-degree vanishing follows by restriction.

For $a\ge2$ put $G_a=J_2(X)\cap F_\eta^{2a}$. At this point
an element of $G_a$ need only have filtration $2a$ after shrinking.
Its term in column $2a$ is defined in field cohomology with
coefficients in $D$. Restriction induces an injection
\[
 G_a/G_{a+1}\ \longrightarrow\
 \bigl(J_2^{[2a]}(S)/J_2^{[2a+2]}(S)\bigr)^{C_m}.
\]
Indeed, if its term vanishes upstairs, it vanishes downstairs by
odd-degree restriction in field cohomology. The next possible column
is $2a+2$. The target has dimension $b_a$, and the traces just
constructed give $b_a$ independent leading terms from global lifts.
Consequently
\[
 b_a\ \le\ \dim_k\frac{J_2^{[2a]}(X)+G_{a+1}}{G_{a+1}}
       \ \le\ \dim_k(G_a/G_{a+1})\ \le\ b_a .
\]
Thus $G_a=J_2^{[2a]}(X)+G_{a+1}$. Restriction to $S$ gives
$G_{r+1}=0$ since there are no weights above $r$ upstairs.
Descending induction gives the equality of filtrations, the edge
isomorphisms and the sum formula for their dimensions.

\newpage

\pdfbookmark[3]{Total rank and recovery of the parameters}{hbTwoRank}
\emph{The total rank.}
The representation $k\oplus V$ is the regular representation of
$C_m$, since $m$ is odd. On its $r$-fold tensor product the
diagonal rotation permutes a basis freely, with $m^{r-1}$ orbits.
On expanding the tensor product, the constant summand contributes
one invariant and the summands using one copy of $V$ contribute
none. Hence
\[
  \dim_k J_2(X)=\sum_{j=2}^r\binom rj B(m,j)=m^{r-1}-1 .
\]
This determines the group by Theorem~\ref{thm:all-point}.
Proposition~\ref{prop:stable} transports the global filtration and
the ordinary and connective images to stable models. The leading
terms commute with these identifications. In particular a nonzero
class in the global quotient at level $2a$ still has nonzero generic
term in that degree. This gives equality with the intersection
filtration there as well.
\end{proof}

The leading terms identify the graded pieces canonically. Choosing
lifts of bases gives a vector space splitting of the filtration.
Theorem~\ref{thm:structure} below gives a natural splitting
by realizing the winding classes of field symbols globally.

\begin{cor}[Recovery of the number of blocks and the rotation order]
\label{cor:two-parameters}
The filtered group $J_2$ of $X=X(2,r,m)$ determines both parameters.
In particular two members of this family are stably birational only
if their pairs $(r,m)$ coincide.
\end{cor}
\begin{proof}
Since $B(m,r)>0$, the highest nonzero level is exactly $2r$.
Once $r$ is known, $m$ is the unique positive integer satisfying
$m^{r-1}=1+\dim_k J_2(X)$. Both data are stable birational invariants
by Proposition~\ref{prop:stable}.
\end{proof}

\paragraph{Equal rank and different filtrations.}
For two blocks, $B(m,2)=m-1$ and the entire group is detected in
degree four, as in Theorem~\ref{thm:six-rank}. For three blocks
with $m=3$ we have $B(3,2)=B(3,3)=2$. The three choices of two
positions contribute six dimensions in degree four and the full
set contributes two in degree six. Thus
\[
 \begin{array}{c|ccc}
 &\dim_k J_2&\dim_k J_2^{[6]}&\dim_k J_2^{[8]}\\ \hline
 X(2,2,9)&8&0&0\\
 X(2,3,3)&8&2&0
 \end{array}
\]
The two abstract groups are isomorphic. The filtration distinguishes
their stable birational types, as do the ordinary images degree by
degree.

\paragraph{The two obstructions.}
For every $a\ge2$ in this family we obtain
\[
 \ObRed_{2a}(X)=0,\qquad \ObBott_a(X)=0 .
\]
Indeed $C_2^{2a}(X)[2]=\mathcal W_{2a}(X)$ under coefficient inclusion,
so the reduction quotient of Section~\ref{subsec:evaluation} is zero.
The edge on the global graded piece is injective, so its kernel
in Section~\ref{sec:questions} vanishes as well. These conclusions
also hold on every smooth projective stable model.

\clearpage
\section{A lower bound for the Lichtenbaum--Quillen dimension}
\label{sec:ql}

Following Addington--Elmanto \cite[Definition~A]{AE}, let
$d_{\rm LQ}(X)$ be the least $d$ such that, for every $n>1$,
$K_i^{\alg}(X;\Z/n)\to(\KU/n)^{-i}(X(\C))$ is an isomorphism
for $i\ge d-1$ and injective for $i=d-2$.

For the field calculation compare Pedrini--Weibel
\cite[Theorems~3.1 and~3.2]{PedriniWeibel}. For $n$ a power of two
they describe algebraic $K$-theory by Milnor symbols and Bott powers,
with Bott inverted in étale $K$-theory. Here we locate the comparison
image in the skeletal filtration on dense opens.

\begin{samepage}
\begin{lemma}[Algebraic classes at the generic point]\label{lem:ql}
Let $i\ge0$, $n>1$ and $F=\C(X)$. Write $F^a_\eta$ for skeletal filtration in $B_i=(\KU/n)^{-i}_\eta(F)$. Then
\[
 K_i^{\alg}(F;\Z/n)\xrightarrow{\ \mathrm{comp}\ } B_i
                  \longrightarrow B_i/F^{i+1}_\eta
\]
is an isomorphism of abelian groups. In particular comparison is injective and its image meets $F^{i+1}_\eta$ trivially. The first arrow means spreading over complex opens, comparing there, and taking the filtered colimit.
\end{lemma}
\end{samepage}

\phantomsection\label{par:degree-two}
\pdfbookmark[2]{The elementary comparison argument in degree two}{hbDegreeTwo}
\paragraph{An independent check in degree two.}
For $r=2$ one only needs Lemma~\ref{lem:ql} at $i=2$.
Here is a direct proof. The cofiber sequence and $K_1(F)=F^\times$ give
\[
 0\longrightarrow K_2^{\alg}(F)/n\longrightarrow
 K_2^{\alg}(F;\Z/n)\longrightarrow \mu_n(F)\longrightarrow0.
\]
The right group comes from $\C$, and the coefficient boundary over
$\C$ is an isomorphism by point comparison and the order of the two
groups. Subtract a constant lift. The remaining term is a sum of
integral symbols modulo $n$ by Matsumoto's theorem. Constants are
detected in filtration zero, and the symbols in filtration two
by norm residue. Thus an image in filtration three must vanish. The same constants and symbols give every class through filtration two by the generic AHSS. In particular, the sixfold application is independent of the general motivic filtration argument.

For the sixfold application one can now pass directly to
Theorem~\ref{thm:ql}. We give the proof in every degree next.
\pdfbookmark[2]{Comparison in all degrees}{hbGeneralComparison}

\begin{proof}
We first produce generators of the algebraic group and then detect their images in the skeletal filtration. This does not require identifying the algebraic and topological spectral sequences.

\emph{The filtered module.}
Use the convergent slice filtration of $\mathrm{KGL}$, evaluated on smooth schemes and then on the field. Write $K^{\alg}$ for the integral theory in this paragraph. Its motivic filtration has pairings
\[
 \operatorname{Fil}^u K^{\alg}\otimes\operatorname{Fil}^v K^{\alg}
                  \longrightarrow\operatorname{Fil}^{u+v}K^{\alg},
 \qquad
 \gr^w K^{\alg}\simeq R\Gamma_{\mathrm{mot}}(-,\Z(w))[2w].
\]
For the filtered action see Addington--Elmanto
\cite[Section~1.4, discussion of (11)--(12)]{AE}.
Compatibility of the tower with multiplication is given by
Peláez \cite[Theorem~3.6.9]{Pel}. The motivic nature of the
slices in characteristic zero is explained in
\cite[Theorem~3.6.23]{Pel}.
For the product on the graded pieces we use the graded ring
identification of Röndigs--Østvær \cite[Theorem~3.1]{ROs}
\[
  s_*(\mathrm{KGL})\simeq \mathrm{M}\Z[\beta,\beta^{-1}],
             \qquad |\beta|=(2,1).
\]
Thus multiplication of the coefficients of $\beta^u$ and $\beta^v$
is motivic cup product, with the displayed shifts, and the resulting
coefficient belongs to the summand indexed by $u+v$. The earlier motivic spectral sequence of Friedlander--Suslin \cite{FS} supplies background. Here compatibility of the multiplication is essential.

Take the cofiber of $n$ on each filtered term to define $\operatorname{Fil}^v(K^{\alg}/n)$. Exactness of tensoring in the stable category gives
\[
 \operatorname{Fil}^u K^{\alg}\otimes\operatorname{Fil}^v(K^{\alg}/n)
                  \longrightarrow\operatorname{Fil}^{u+v}(K^{\alg}/n).
\]
Formation of graded pieces is exact, so the graded action is the integral cup product acting on motivic cohomology modulo $n$. We use this module pairing also for even $n$.

\emph{Convergence on passing to the field.}
Take the convergent sequences on smooth nonempty opens $U\subset X$
first. Put $d=\dim X$. In homological degree $i\ge0$ the term of
weight $w$ with coefficients $\Lambda=\Z$ or $\Z/n$ is
\[
 H^{2w-i}_{\rm mot}(U,\Lambda(w))=\CH^w(U,i;\Lambda).
\]
Here the right side is the homology in degree $i$ of the
codimension-$w$ cycle complex with these coefficients. Its degree-$i$
chains are generated by cycles on $U\times\Delta^i$ meeting the faces
properly. Since this scheme has dimension $d+i$, the term vanishes
unless $0\le w\le d+i$. In negative homological degrees the cycle
complex has no chains. The bounds for $i$ and its two adjacent degrees
are independent of $U$. They bound both the length of the filtration
in degree $i$ and the pages on which differentials can affect it.
Exactness of filtered colimits therefore gives a convergent sequence
for $F$, with the induced finite filtration on the colimit of the
abutments. Continuity identifies these abutments with the $K$-groups
of $F$, and the cycle complexes pass to the field by spreading cycles
and their face conditions to a smaller open.

\emph{Weights over the field.}
The weight-$w$ term in homological degree $i$ is
\[
 H^a_{\rm mot}(F,\Z/n(w)),\qquad a=2w-i.
\]
For fields this is zero unless $0\le a\le w$. Above weight use
the dimension bound on higher cycles, and in and below weight
use Beilinson--Lichtenbaum comparison with étale cohomology
\cite{NR}. In particular only $0\le a\le i$ of parity $i$ occur.
The convergent filtration is finite in the degrees used here.
By norm residue, every term is generated by products of $a$
integral units acting on a constant generator of
$H^0_{\rm mot}(\C,\Z/n(w-a))$. Indeed $w-a=(i-a)/2$ and roots
of unity identify the twists.

\emph{Actual representatives.}
The edge from $K_1^{\alg}(F)$ to $H^1_{\rm mot}(F,\Z(1))=F^\times$ is an isomorphism. Indeed, the integral sequence in total degree one has just weight one by the dimension bound above the weight and vanishing in negative degree at weight zero. There is no incoming differential from lower weights, since weight zero in total degree two vanishes, and no outgoing differential to higher weights in degree zero. Thus every integral weight-one class needed in the module action is realized by a unit. Only surjectivity of this edge is needed to generate the graded terms.

One can also check the normalization of this edge directly.
Identify $K_1^{\alg}(F)$ with $F^\times$ and denote the edge by
$\epsilon_F$. Put $f(t)=\epsilon_{\C(t)}(t)$. Naturality for the
three embeddings $\C(t)\hookrightarrow\C(t,u)$ sending $t$ to
$t,u,tu$ gives
\[
                         f(tu)=f(t)f(u).
\]
A zero or pole at $c\in\C^\times$ would give a zero or pole along
$tu=c$ on the left and none there on the right. Thus $f(t)=t^k$
for some $k\in\Z$, since the equation forces the constant factor
to be one. Substituting $ct$ shows $\epsilon_{\C(t)}(c)=c^k$,
and naturality gives the same formula on constants in every $F$.
Every nonconstant element of $F$ is transcendental over $\C$,
so the formula holds on all of $F^\times$. Surjectivity on
$\C(t)^\times$ and the order at $t=0$ force $k=\pm1$.
Either sign gives the same generation statement.

Over $\C$ in finite coefficients only motivic degree zero occurs.
Choose $b_{i-a}\in K^{\alg}_{i-a}(\C;\Z/n)$ lifting a generator.
The edge there is an isomorphism. By Suslin comparison
\cite[Corollary~4.7]{SusLocal}, as used in \cite[Section~1.1]{AE}, this element
maps to a unit multiple of the corresponding topological Bott power.
Act on this constant by the $a$ integral units just described. The weight is $a+(i-a)/2=w$, and the total degree is $a+(i-a)=i$. The resulting graded classes generate each term by the norm residue description. On the first page of motivic cohomology groups every outgoing differential on these generators vanishes by the module rule, permanence of integral units, and naturality from the point. Applying the same argument in all total degrees excludes incoming differentials. Induction on the pages proves degeneration.
Lifting generators of the finite filtration proves surjectivity of
\[
 \bigoplus_{\substack{0\le a\le i\\a\equiv i\ (2)}}K^M_a(F)/n
   \longrightarrow K_i^{\alg}(F;\Z/n),\qquad
 (z_a)\longmapsto\sum_a \iota(z_a)b_{i-a},
\]
where $\iota$ is the integral product of units applied to symbol representatives
and $K^M_0=\Z$. The map is well defined by Steinberg relations
and $n b_{i-a}=0$. This only uses the integral action. In particular
at $n=2$ no product on the Moore spectrum is needed.

\emph{Detection.} Spread units to an open. A unit maps to its winding
class in filtration one by comparison on $\C^\times$. Products
of length $a$ have filtration at least $a$, with degree-$a$ term
the Kummer symbol times a fixed invertible coefficient, since
comparison respects the integral action. The generic topological AHSS
collapses by Lemma~\ref{lem:symbols}. For a nonzero tuple choose the
least $a$ with $z_a\ne0$. Norm residue identifies that summand
with the corresponding ordinary cohomology group, so the degree-$a$
term is nonzero and larger lengths cannot alter it. In particular
a cancelled shorter sum contributes no further term, because a zero Milnor class already maps to zero.
Consequently the composite from the displayed sum into $B_i/F^{i+1}_\eta$ is injective. For $0\le a\le i$, the degree-$a$ graded term is $H^a_\eta(F;\Z/n)$ when $a\equiv i\bmod 2$ and is zero otherwise. Each of these terms is attained by the products just used. Subtracting lifts in increasing order of $a$ proves surjectivity onto the quotient. Since the map from the sum to algebraic $K$-theory is surjective, the conclusion follows.
\end{proof}

\pdfbookmark[2]{Degeneration by filtered lifts}{hbFilteredLifts}
\paragraph{A direct proof of degeneration by filtered lifts.}
Here is another way to prove the degeneration used in
Lemma~\ref{lem:ql}. We first verify convergence on the opens.
Write $\operatorname{Fil}^w K^{\alg}(U)$ for the spectrum obtained
by evaluating the effective cover $f_w\mathrm{KGL}$ on a smooth
nonempty open $U\subset X$. The connectivity estimate in the proof
of Röndigs--Spitzweck--Østvær \cite[Lemma~3.11]{RSO}, applied in
bidegree $(i,0)$, gives
\[
  \pi_i\operatorname{Fil}^w K^{\alg}(U)=0
                   \qquad(w>\dim X+i).
\]
The same bound holds after taking the cofiber of $n$, by the
integral bounds in degrees $i$ and $i-1$. The tower starts at
$K^{\alg}(U)$ in weight zero, since the suspension spectrum of
$U_+$ is effective and $U$ is regular. Thus in each fixed degree
the groups of the tower itself vanish in sufficiently high weight,
uniformly in $U$. This also holds after taking the filtered colimit
over $U$.
Indeed, homotopy groups commute with this colimit, and filtered
colimits of spectra preserve cofiber sequences. The same estimate
applies at $\operatorname{Spec}\C$ with dimension zero.

For $L=\C$ or $F$ put $\mathcal E(L)=K^{\alg}(L)/n$. We show that
every class in $\pi_i\gr^w\mathcal E(F)$ lifts to
$\pi_i\operatorname{Fil}^w\mathcal E(F)$. In a nonzero term put
\[
        a=2w-i,\qquad q=w-a=(i-a)/2 .
\]
As above, the group is generated by products of $a$ integral units
with a constant generator of $H^0_{\rm mot}(\C,\Z/n(q))$.
We lift the factors separately.

We use the following descent twice. For either tower, write $B^v$
for its $v$th term and $G^v$ for the cofiber of $B^{v+1}\to B^v$.
If $\pi_jG^v=0$ for $v\ge r$, exactness gives surjections
$\pi_j B^{v+1}\twoheadrightarrow\pi_j B^v$ throughout this range.
Starting with the vanishing of $\pi_jB^v$ for large $v$ gives
$\pi_jB^r=0$ without assuming degeneration.

For the units the obstruction to lifting from weight one lies in
$\pi_0\operatorname{Fil}^2 K^{\alg}(F)$. This group vanishes.
Indeed, every graded piece of weight $v\ge2$ in degree zero is
$\CH^v(F,0)=0$, so one can descend from high weights using the
cofiber sequences and the bound just proved. Thus each unit lifts
to $\pi_1\operatorname{Fil}^1 K^{\alg}(F)$.
For the constant factor the obstruction lies in
$\pi_{2q-1}\operatorname{Fil}^{q+1}\mathcal E(\C)$. The same descent
applies because all the graded pieces in odd degree over $\C$ vanish
modulo $n$. We obtain a lift in
$\pi_{2q}\operatorname{Fil}^q\mathcal E(\C)$.
This includes $q=0$, when the obstruction is in degree $-1$.

Restrict this last lift to $F$ and let the $a$ integral lifts act
on it. The result has degree $a+2q=i$ and filtration at least
$a+q=w$. Its image in weight $w$ is the prescribed product.
Here we use the filtered integral action constructed at the start
of the proof. Taking the cofiber of $n$ in the second variable
and in the target induces the corresponding action on graded pieces.
For the pairing of the integral and finite-coefficient spectral
sequences see also Weibel \cite[Addendum~VI.4.2.1, second assertion]{Weibel}.
It applies to every $n>1$, including $n\equiv2\pmod4$, since only
one factor has finite coefficients.

We have thus proved surjectivity in every degree and weight.
The long exact sequences of the filtered cofibers consequently give
\[
 0\longrightarrow\pi_i\operatorname{Fil}^{w+1}\mathcal E(F)
 \longrightarrow\pi_i\operatorname{Fil}^w\mathcal E(F)
 \longrightarrow\pi_i\gr^w\mathcal E(F)\longrightarrow0 .
\]
Here injectivity on the left uses surjectivity in degree $i+1$.
It follows that each weight survives to the abutment. No splitting
of these short exact sequences is required.
Subtracting the lifted products in increasing order of weight
exhausts the finite filtration. To obtain the comparison isomorphism
of Lemma~\ref{lem:ql}, one now applies the detection argument above
to these generators in order of increasing symbol length.

\begin{theorem}\label{thm:ql}
If $J_p^{[2r]}(X)\ne0$, $r\ge2$, every smooth projective stable
model $X'$ has $d_{\LQ}(X')\ge2r$. More quantitatively,
\[
 \dim_{\F_p}\operatorname{coker}\big(
 K_{2r-2}^{\alg}(X';\Z/p)\to (\KU/p)^{-(2r-2)}(X')\big)
 \ \ge\ \dim_{\F_p}L_p^{2r}(X).
\]
\end{theorem}
\begin{proof}
Work on $X'$ by Proposition~\ref{prop:stable}. Represent a nonzero
generic class of the indicated subgroup by a global connective lift
in degree $2r$. It comes from a finite stage $n=p^b$, since the
space is a finite complex up to homotopy. Pass to periodic theory
and multiply by $\beta^{2r-1}$ to shift degree from $2r$ to $-(2r-2)$. Its generic image is
still nonzero, since a zero image at the chosen finite stage would give zero after passage to $D_p$, contradicting the generic connective-to-periodic injection. It has filtration at least $2r$,
by connectivity before the shift. By Lemma~\ref{lem:ql} it cannot
come from algebraic theory, since comparison commutes with restriction.
Failure of surjectivity in degree $2r-2$ gives the bound. Indeed a comparison dimension at most $2r-1$ would give an isomorphism in that degree.

For the inequality use independent mod $p$ edge values directly.
The generic leading terms in filtration $2r$ remain independent
under the shift, since it identifies the corresponding coefficient
groups. Thus every nonzero linear combination is outside the
comparison image. The target and its quotient are vector spaces because the module argument of Proposition~\ref{prop:detect} works equally
for periodic theory. This proves the inequality even if finite
coefficient algebraic theory is regarded just as an abelian group.
\end{proof}

This completes the proof of Theorem~\ref{main}. In particular
define
\[
 d_{\LQ}^{\rm sb}(X)=\min_{X'\sim_{\rm sb} X}d_{\LQ}(X')
\]
over smooth projective models. Ordinary comparison dimension can
increase under blow-up \cite{AE}. The minimum measures a bound
that cannot be removed by changing the model. It is unbounded on
unirational varieties with zero Brauer group, by taking $p=2,m=3$
and letting $r$ grow. At fixed $p=r=2$ it is the minimum comparison
\emph{cokernel rank} in degree two that is unbounded as $m$ grows.

\begin{cor}[Categorical consequence]
For any smooth projective stable model $X'$ in Theorem~\ref{main},
$\operatorname{Perf}(X')$ has no enhanced semiorthogonal decomposition
whose components are all equivalent, in the enhanced sense, to
admissible components of smooth projective varieties of dimension
less than $2r$.
\end{cor}
\begin{proof}
Use additivity of algebraic and topological
comparison for enhanced semiorthogonal decompositions as in
\cite[Section~1.2]{AE}. Each admissible component is a direct summand, and in
degree $2r-2$ comparison is surjective on each proposed ambient
variety by the usual dimension upper bound. This contradicts
Theorem~\ref{thm:ql} and its proof.
\end{proof}

\begin{cor}[Consequences of the fourfold results of Addington--Elmanto]
If $X$ is a smooth projective rationally connected fourfold with
$J_p(X)\ne0$, then $d_{\rm LQ}(X)=4$. Consequently either algebraic
and homological equivalence differ on one-cycles or
$N^2H^5(X;\Z)\ne H^5(X;\Z)$. Here $N^2$ means support in codimension
at least two. In particular a fourfold birational to a conic fibration
over a threefold cannot give such an example. For each sixfold
$X(2,2,m)$ of Theorem~\ref{main}, obtained in
Section~\ref{sec:quotient} from two copies of the block of
Section~\ref{sec:norm}, one can choose a smooth projective model with
$4\le d_{\rm LQ}\le5$.
\end{cor}
\begin{proof}
Apply the lower bound at $r=2$, the general dimension upper bound
and \cite[Theorem 4(a) and Proposition 1.9, arXiv version]{AE}.
The latter proposition bounds comparison dimension by the base
dimension for a morphism with generic fiber a conic. In the fourfold
case resolve the fibration and use birational invariance of $J_p$.
For every odd $m$ the sixfold is birational to a product of
two conics over the invariant base field of the four coordinates.
Indeed both norm equations have invariant coefficients and the
action fixes the conic variables, so descent is given by these very
equations. Project to the first conic. On a smooth projective model
of that five-dimensional base spread the remaining smooth generic
conic, compactify and resolve, preserving the smooth generic fiber.
The lower bound on this model follows by Theorem~\ref{thm:ql}. We do not
assume birational invariance of comparison dimension.
\end{proof}

This complements the discussion of higher unramified examples in
\cite[Section 4.5, arXiv version]{AE}. Here we can control the
comparison map because the field class has a global connective lift.
For a general unramified class the existence of such a lift requires
proof.
\clearpage
\pdfbookmark[2]{The comparison cokernel at the generic point}{hbFieldCoker}
\subsection*{The comparison cokernel at the generic point}
The lower bound of Theorem~\ref{thm:ql} detects a global class by
restricting it to the function field. For the varieties $X(2,r,m)$
we can compute exactly how much of the cokernel this test detects
in every nonnegative degree.

Put $M=\KU/2$. For a smooth projective integral $X'$ over $\C$ and
$F=\C(X')$, write $\mathrm{comp}_{X',i}$ and $\mathrm{comp}_{F,i}$
for the horizontal arrows in
\[
 \begin{array}{ccc}
 K_i^{\alg}(X';\Z/2)&\longrightarrow&M^{-i}(X')\\
 \big\downarrow&&\big\downarrow\\
 K_i^{\alg}(F;\Z/2)&\longrightarrow&M^{-i}_\eta(F).
 \end{array}
\]
Denote the image of the induced vertical map on cokernels by
\[
 D_i(X')=\im\big(\operatorname{coker}\mathrm{comp}_{X',i}
             \longrightarrow\operatorname{coker}\mathrm{comp}_{F,i}\big).
\]
Here the index in $D_i(X')$ denotes the comparison degree. All
these cokernels are $\F_2$-vector spaces since $2\,\mathrm{id}_M=0$.

\begin{theorem}[Exact image of the comparison cokernel at two]\label{thm:field-coker}
Let $X'$ be any smooth projective stable model of $X=X(2,r,m)$,
where $r\ge2$ and $m\ge3$ is odd. Put $b_j=\binom rj B(m,j)$.
For every $q\ge0$,
\[
 \boxed{\quad D_{2q+1}(X')=0,\qquad
 \dim_{\F_2}D_{2q}(X')=\sum_{\substack{2\le j\le r\\j>q}} b_j .\quad}
\]
In particular $\dim_{\F_2}\operatorname{coker}\mathrm{comp}_{X',2}
\ge m^{r-1}-1$.
\end{theorem}
\begin{proof}
\emph{The restriction test.}
Let $I^{-i}(X')$ be the image of the right vertical arrow. By
commutativity $D_i(X')$ is the image of $I^{-i}(X')$ modulo
$\im\mathrm{comp}_{F,i}$. Lemma~\ref{lem:ql} gives the natural
direct sum
\[
 M^{-i}_\eta(F)=\im\mathrm{comp}_{F,i}\ \oplus\
                F^{i+1}_\eta M^{-i}_\eta(F).
\]
Indeed projection modulo the second summand is an isomorphism
on the first. Both summands are preserved by restriction.

On the second summand restriction is injective for a purely
transcendental extension and for a finite extension of odd degree.
By Lemma~\ref{lem:symbols} this can be tested on ordinary mod-two
cohomology in the graded pieces of a bounded filtration. In the first
case specialize independent variables to constants on a suitable
open. In the second apply corestriction. Thus restriction is injective
on the field cokernel in both cases.

The graph and Gysin argument of Proposition~\ref{prop:stable} applies
to the $\KU$-module $M$ and identifies $I^{-i}$ on birational
models. On multiplying by projective space only the constant term
of the projective bundle basis survives on the affine chart.
Therefore $I^{-i}$ on the product is the pullback of the old image.
Together with injectivity on field cokernels this proves invariance of
$D_i$. We may work on $X$ and test by the odd-degree extension
$\C(Y^r)/\C(X)$.

\newpage
\emph{A basis on the product.}
Put $S=Y^r$ and $E=\C(S)$. The external Künneth argument in
Proposition~\ref{prop:six-cover} and Theorem~\ref{thm:two-filtration}
reduces the calculation to the images on a single block. These are
zero in odd degree and $\F_2\oplus V$ in degree zero, where
$V=\mathcal W_2(Y)$. Indeed, an external product with a generically
zero factor vanishes on the inverse image of a suitable dense open.
Thus $I^{-2q-1}(S)=0$. In degree $-2q$ the image is spanned by
the constant $\beta^q$ and the following classes. Choose $j$ active
positions and a basis letter of $V$ in each. Use the
degree-two lifts of Lemma~\ref{lem:global-lifts}, take their external
product with fixed parentheses, pass to periodic theory and multiply
by $\beta^{j+q}$. The degree is $2j-2(j+q)=-2q$. For fixed $j$
the leading terms in column $2j$ are independent by the ordinary
calculation in Theorem~\ref{thm:two-filtration}. Taking the least
$j$ in a relation proves independence across all weights.

\emph{Which basis vectors disappear?}
A periodic degree-two lift of a letter on $Y$ has filtration at least
two. Over $\C(Y)$ it equals a sum of products of two integral winding
classes, reduced modulo two and multiplied by $\beta^{-2}$ to shift
degree $-2$ to $2$. Indeed these representatives have the prescribed
edge by the symbol description. Their difference lies in filtration
four, which vanishes generically on the threefold $Y$. In particular
this generic lift is unique in filtration two. Rotation preserves the filtration
and the edge, so the resulting map from $V$ to the periodic generic
group is linear and equivariant.

The binary pairing on $M$ is $\KU$-bilinear and sends the two units
to the unit. Thus a product of reductions of integral classes is
the reduction of their product. After the above shift a weight-$j$
vector over $E$ is a sum of products of $2j$ winding classes in degree
$-1$ multiplied by
\[
                   \beta^{j+q}(\beta^{-2})^j=\beta^{q-j}.
\]
For $j\le q$ this is a comparison class. Use the corresponding
$2j$ integral algebraic $K_1$-classes of units acting on a constant in
$K_{2(q-j)}^{\alg}(\C;\Z/2)$ mapping to $\beta^{q-j}$, as in
Lemma~\ref{lem:ql}. This also takes care of the constant term.
For $j>q$ the filtration is at least $2j>2q$. The direct sum above
shows that these vectors remain independent in the field cokernel.

\emph{Descent.}
Together these calculations give a $C_m$-equivariant isomorphism
\[
  D_{2q}(S)\simeq
  \bigoplus_{\substack{I\subseteq\{1,\ldots,r\}\\ |I|>q}}
         V^{\otimes |I|}.
\]
The action is diagonal on each summand, since the maps from $V$
on the individual blocks are equivariant and the pairing is natural.
Restriction injects $D_{2q}(X)$ into $D_{2q}(S)^{C_m}$. A summand
with $|I|=j$ contributes $B(m,j)$ invariants, zero for $j=1$.
Conversely, take a basis of the invariant subspace of each summand.
Each basis vector is a trace since $m$ is odd. Use the transferred
mod-two lifts in the proof of
Theorem~\ref{thm:two-filtration}. After shifting by $\beta^{j+q}$,
their restrictions have the prescribed leading terms upstairs.
Each lies in filtration at least $2q+1$, so the least-weight argument
gives independence in the cokernel. This attains the upper bound.
Odd-degree vanishing follows from the same injectivity. For $q=1$
the sum is $m^{r-1}-1$ by Theorem~\ref{thm:two-filtration}.
\end{proof}

For example, $r=m=3$ gives $b_2=6$ and $b_3=2$. The dimensions of
$D_2(X')$, $D_4(X')$ and $D_6(X')$ are $8,2,0$, respectively.
Vanishing of the last image leaves open the possibility of global
cokernel classes that disappear over the field.

\clearpage
\pdfbookmark[2]{Global and generic cokernels on a product with the projective line}{hbGlobalCokernelLine}
\phantomsection\label{par:global-cokernel-line}
\subsection*{What the projective line adds to the global cokernel}

Taking a product with $\PP^1$ doubles the full comparison cokernel
while leaving its generic image unchanged.
For a smooth projective integral $T$ and $i\ge0$ write
\[
 C_i^{\rm glob}(T)=\operatorname{coker}\bigl(
 K_i^{\alg}(T;\Z/2)\xrightarrow{\ \mathrm{comp}_{T,i}\ }
                    (\KU/2)^{-i}(T)\bigr),\qquad
 \rho_T\colon C_i^{\rm glob}(T)\twoheadrightarrow D_i(T)
\]
for the full cokernel and its map onto the generic image.
Put $P=T\times\PP^1$ and let $p\colon P\to T$ be the projection.
Then
\[
 \boxed{\quad C_i^{\rm glob}(P)\simeq C_i^{\rm glob}(T)^{\oplus2},
    \qquad p^*\colon D_i(T)\xrightarrow{\ \sim\ }D_i(P).\quad}
\]
In these coordinates the map $\rho_P$ sends $(x,y)$ to
$p^*\rho_T(x)$. In particular the entire second summand disappears
at the generic point.

\begin{proof}
Let $\xi=1-[\cO_{\PP^1}(-1)]$, also denoting its pullback to $P$
and its topological realization by $\xi$. The algebraic projective
bundle theorem \cite[Theorem~V.1.5]{Weibel} gives the two summands
with basis $1,[\cO(-1)]$ already at the level of spectra. Take the
cofiber of multiplication by two and change basis to $1,\xi$.
The topological projective bundle formula gives the same basis
in periodic theory with these coefficients. Equivalently, on the
sphere $\PP^1(\C)$ the reduced class $\xi$ is a Bott generator up
to sign. Thus on each side the isomorphism from two copies of the
group for $T$ is
\[
                (u,v)\longmapsto p^*u+\xi\,p^*v .
\]
Comparison respects pullback and the action of integral vector
bundles. Its matrix is therefore diagonal with $\mathrm{comp}_{T,i}$
in both positions. Taking cokernels proves the first assertion.

On $T\times\mathbb A^1$ the line bundle is trivial, so the second
term vanishes already on this open. The first term restricts by
the extension $\C(T)\subset\C(T)(z)$. On the field comparison
cokernel this restriction is injective by the high-filtration
description in Lemma~\ref{lem:ql} and the pure transcendence test
in the proof of Theorem~\ref{thm:field-coker}. It follows that
$p^*$ identifies the two generic images and that
\[
          \ker\rho_P\simeq \ker\rho_T\oplus C_i^{\rm glob}(T).
\]

One can also check injectivity here by a constant slice. Suppose the
pullback of a global topological class on $T$ becomes algebraic over
$\C(T)(z)$. Spread an algebraic representative and the equality of
the two topological classes to a common dense open
$U\subset T\times\mathbb A^1$. Choose $(x,c)\in U(\C)$. The slice
$T\times\{c\}$ meets $U$ in a nonempty open of $T$, and restriction
of the equality to that open gives an algebraic representative of
the original class there. Thus it was already zero in $D_i(T)$.
\end{proof}

\paragraph{A sixfold with a nonzero second summand.}
Take $T=X(2,2,3)$ and $i=2$. By Theorem~\ref{thm:field-coker},
$\dim_{\F_2}D_2(T)=2$. Write $c=\dim_{\F_2}C_2^{\rm glob}(T)$.
Then $2\le c<\infty$ since the target of comparison has finite
dimension. On $T\times\PP^1$ the full cokernel has dimension $2c$
and the generic image still has dimension two. In particular any
nonzero $y\in C_2^{\rm glob}(T)$ gives a nonzero class $(0,y)$
which becomes zero on the affine chart. This explains the use of
$D_i$ in the structural isomorphism and the split Bott sequence.

\clearpage
\pdfbookmark[2]{The comparison image and the filtration of J at two}{hbComparisonStructure}
\subsection*{A natural identification of the comparison image}

The equal dimensions in Theorems~\ref{thm:two-filtration}
and~\ref{thm:field-coker} suggest comparing the groups directly.
We construct both maps out of ordinary field cohomology. The main
point is to realize a specified generic lift on the projective model.

\begin{theorem}[The comparison image and the higher Brauer invariant]
\label{thm:structure}
Let $X'$ be a smooth projective stable model of $X=X(2,r,m)$,
with $r\ge2$ and $m\ge3$ odd. For $q\ge0$ put $a=\max\{2,q+1\}$.
There are isomorphisms
\[
 \boxed{\displaystyle
 D_{2q}(X')\ \xleftarrow{\ \Phi_q\ }\ 
 \bigoplus_{j=a}^{r}\mathcal W_{2j}(X')
 \ \xrightarrow{\ \Theta_a\ }\ J_2^{[2a]}(X').}
\]
With fixed coefficient conventions these maps commute with pullback
by dominant rational maps between such models. The maps $\Theta_a$
are restrictions of $\Theta_2$, and the induced map in filtration
$2j$ is inverse to the leading-term isomorphism of
Theorem~\ref{thm:two-filtration}. The empty sum is zero.
\end{theorem}
\begin{proof}
\emph{A section over the field.}
Let $K$ be a function field over $\C$ and $f\in K^\times$.
On a dense open where $f$ is a unit, pull the suspended unit
of $\widetilde\ku^1(S^1)=\Z$ back by $f$ using
$\C^\times\simeq S^1$. Write $\lambda(f)\in\ku^1_\eta(K)$ for
the resulting class. Then
\[
 \lambda(fg)=\lambda(f)+\lambda(g),\qquad
 \lambda(f)\lambda(1-f)=0\quad(f\ne1).
\]
Indeed on $S^1\times S^1$ the class pulled back by multiplication
restricts to the generator on each circle. These restrictions determine
it since $\widetilde\ku^1(S^2)=\pi_1\ku=0$. The second product pulls
back from $\ku^2(\C\setminus\{0,1\})=0$ by the one-dimensional
CW model and connectivity.

It follows from the Milnor presentation and norm residue that for $j\ge1$
there is a natural homomorphism
\[
 \begin{aligned}
 \sigma_{j,K}\colon H^{2j}(K;\F_2)&\longrightarrow
                                  (\ku/2)^{2j}_\eta(K),\\
 \{f_1,\ldots,f_{2j}\}&\longmapsto
     \overline{\lambda(f_1)\cdots\lambda(f_{2j})}.
 \end{aligned}
\]
The bar means reduction of the integral product. The reduction
kills multiples of two. The edge of each winding class is the
integral class from the circle, whose reduction is the Kummer class.
Multiplicativity of the integral edge therefore gives
$\mathrm{edge}\circ\sigma_{j,K}=1$. In periodic theory the winding
class in degree one is $\beta^{-1}$ times the winding class in degree
$-1$ with the compatible choice of generator.

\emph{Realization on the product.}
Put $S=Y^r$ and $V=\mathcal W_2(Y)$. On the threefold $Y$ the
generic connective edge in degree two is an isomorphism. Indeed
column two is the first possible column and the next one is four,
above the affine dimension bound. Thus the global lifts of the
letters in Lemma~\ref{lem:global-lifts} restrict to the prescribed
classes $\sigma_{1,\C(Y)}(v)$, $v\in V$.

\newpage
Use the binary pairing of that lemma with fixed parentheses. Its
$\ku$-linearity and unit property give
$\mu(\bar x,\bar y)=\overline{xy}$ on reductions of integral classes.
Hence external products of these global lifts realize
$\sigma_{j,\C(S)}$ on each tensor word supported on $j$ positions.
The ordinary calculation of Theorem~\ref{thm:two-filtration} shows
that these words span $\mathcal W_{2j}(S)$. This proves realizability
on $S$ without choosing an equivariant system of global lifts.

\emph{Descent of the whole connective class.}
Let $v\in\mathcal W_{2j}(X)$ and write
$x=\sigma_{j,\C(S)}(v|_S)$. Choose a global representative of $x$
on $S$ as above. Resolve the quotient map as
$S\xleftarrow{\rho}\widetilde S\xrightarrow{f}X$ and apply
$f_!\rho^*$ to the representative. Over the open where the map is
a finite étale $C_m$-cover, pullback of the transfer is the sum
of the translates. This follows by base change to the cover, where
the covering splits into the graphs of the deck transformations.
Thus the resulting generic class restricts to
\[
             \sum_{g\in C_m} g^*x=m x=x
          =\sigma_{j,\C(X)}(v)|_S .
\]
Here $x$ is invariant by naturality of the field section and $m$
is odd. Restriction is injective on generic connective theory modulo
two. Indeed it is injective on the graded pieces by
Lemma~\ref{lem:symbols} and odd-degree corestriction, and the filtration
is bounded. This proves equality of the generic lifts themselves.

The same conclusion passes to $X'$. The graph argument in
Proposition~\ref{prop:stable} transports the generic image of
$(\ku/2)^{2j}$ through a birational map. On a projective factor
only the constant part of the projective bundle basis survives
generically. Restriction to a purely transcendental extension is
injective, as one sees by choosing a constant slice meeting a
vanishing open. Apply these facts to the common stabilization,
using naturality of $\sigma_j$ and stable invariance of
$\mathcal W_{2j}$.

\emph{The two maps.}
Put $F=\C(X')$. For $v\in\mathcal W_{2j}(X')$, $j\ge a$, write
$x=\sigma_{j,F}(v)$. Let $\mathrm{per}$ denote passage to periodic
theory and $\iota$ the coefficient inclusion $\F_2\hookrightarrow \Q_2/\Z_2$.
On this summand put
\[
 \Phi_q(v)=\big[\beta^{j+q}\mathrm{per}(x)\big]
                      \pmod{\im\mathrm{comp}_{F,2q}},
 \qquad
 \Theta_a(v)=\iota_*\big(\beta^{j-2}x\big).
\]
Realizability puts the first class in $D_{2q}(X')$. For the second,
first multiply a global lift by $\beta^{j-a}$ to reach degree $2a$.
The remaining factor $\beta^{a-2}$ gives the required global filtration.

Both maps are injective by considering the least $j$ with nonzero
input. For $\Phi_q$ the term in column $2j>2q$ survives by
Lemma~\ref{lem:ql}. For $\Theta_a$ it is the image of $v$ under
the injective coefficient map of Lemma~\ref{lem:symbols}.
Theorems~\ref{thm:field-coker} and~\ref{thm:two-filtration} give
surjectivity by dimension. These field formulas prove naturality
and compatibility with the leading terms and inclusions, and finish
the proof of Theorem~\ref{thm:structure-intro}.
\end{proof}

\clearpage
\pdfbookmark[2]{A direct map from the comparison cokernel}{hbDirectFieldMap}
\subsection*{A direct construction by representatives in high filtration}

Keep the hypotheses of Theorem~\ref{thm:structure}. Write $F=\C(X')$,
$M=\ku/2$, $P=\KU/2$, $P_q=P^{-2q}_\eta(F)$ and
$T_q=F_\eta^{2q+1}P_q=F_\eta^{2q+2}P_q$. The last equality holds
because only even columns contribute in this degree.
By Lemma~\ref{lem:ql} there is a natural decomposition
\[
 P_q=\im\mathrm{comp}_{F,2q}\oplus T_q.
\]
Let $R_q$ take a class of the field cokernel to its unique
representative in $T_q$. Both summands are preserved under extension
of fields. Also, the natural map
\[
 L_q=\beta^{q+2}\mathrm{per}\colon
     M^4_\eta(F)\xrightarrow{\ \sim\ } F_\eta^4P_q
\]
is an isomorphism. The source starts in column four and the map is
an isomorphism on every graded piece from there on, by the bounded
generic spectral sequences of Lemma~\ref{lem:symbols}.

\begin{prop}[Direct comparison]\label{prop:direct-comparison}
For $a=\max\{2,q+1\}$ the formula
\[
  \boxed{\quad \Xi_q\colon D_{2q}(X')\xrightarrow{\ \sim\ }J_2^{[2a]}(X'),
          \qquad d\longmapsto\iota_*L_q^{-1}R_q(d) \quad}
\]
defines a natural isomorphism. It agrees with $\Theta_a\Phi_q^{-1}$.
\end{prop}
\begin{proof}
We first prove the isomorphism directly.
For $q\ge1$, $T_q\subseteq F_\eta^4P_q$.
For $q=0$, remove the constant rank of a global representative.
This subtracts an algebraic class and gives the representative in
$T_0$ upon restriction. Its column-two term comes from ordinary
cohomology on $X'$ since no differential enters that column.
It vanishes in $\mathcal W_2(X')=0$ by
Theorem~\ref{thm:two-filtration}. Hence $R_0(d)$ also has filtration
at least four. The formula is injective by generic coefficient
injectivity in Lemma~\ref{lem:symbols}.

We check global representability first on $X=X(2,r,m)$. Restrict
to $S=Y^r$. In the product basis in the proof of
Theorem~\ref{thm:field-coker}, $R_q$ removes precisely the weights
$j\le q$, including the rank. If $q=0$, there is no weight one in
the remaining sum by the column-two calculation. Each term left is
$\beta^{j+q}\mathrm{per}(y_\eta)$ with $j\ge a$ and $y\in M^{2j}(S)$.
Thus the restriction of $z=L_q^{-1}R_q(d)$ is $\beta^{a-2}b_\eta$
for some $b\in M^{2a}(S)$, by summing $\beta^{j-a}y$.

On the resolution used in Theorem~\ref{thm:structure}, take
$f_!\rho^*b$. After multiplication by $\beta^{a-2}$ its generic
restriction upstairs is the sum of the translates of $z|_S$, hence
$m\,z|_S=z|_S$. Odd-degree restriction is injective, so this realizes
$z$ downstairs in the required filtration. Apply $\iota_*$.
For $X'$ the same conclusion follows on a common stabilization
by the graph and projective bundle arguments for $D_{2q}$ and
$J_2^{[2a]}$, using injectivity on generic classes under adjoining
variables. Equality of dimensions in Theorems~\ref{thm:field-coker}
and~\ref{thm:two-filtration} proves surjectivity.

Every operation in the formula commutes with field restriction.
Finally $R_q\Phi_q(v)=\beta^{j+q}\mathrm{per}(\sigma_{j,F}(v))$
for $j\ge a$, so applying $\iota_*L_q^{-1}$ gives $\Theta_a(v)$.
\end{proof}

\newpage
\pdfbookmark[2]{The naturally split Bott exact sequence}{hbBottSplit}
\subsection*{The naturally split Bott exact sequence}

We can now relate the different comparison degrees. Throughout this
argument $D_i(X')$ is the image in the field cokernel. This distinction
allows us to identify exactly what disappears at each Bott step.

\begin{theorem}[The naturally split Bott exact sequence]
\label{thm:bott-split}
For every smooth projective stable model $X'$ of $X(2,r,m)$,
$r\ge2$ and $m\ge3$ odd, and every $q\ge0$, there is a short exact
sequence
\[
 \boxed{\quad 0\longrightarrow\mathcal W_{2q+2}(X')
 \xrightarrow{\ \kappa_q\ }D_{2q}(X')
 \xrightarrow{\ \beta\ }D_{2q+2}(X')\longrightarrow0 .\quad}
\]
Here $\kappa_q$ is the restriction of $\Phi_q$ to weight $q+1$,
with the zero map from zero when this weight is absent.
A natural section of $\beta$ is
\[
 s_q=\Xi_q^{-1}\circ\mathrm{incl}\circ\Xi_{q+1},
 \qquad
 \mathrm{incl}\colon J_2^{[2q+4]}(X')
             \hookrightarrow J_2^{[2\max\{2,q+1\}]}(X').
\]
All maps commute with pullback by dominant rational maps between
these models.
\end{theorem}
\begin{proof}
First check that topological Bott multiplication descends to these
images. In degree $-2q$ the field comparison image is generated by
products of $2j$ integral winding classes in degree $-1$ acting on
the reduction of $\beta^{q-j}$, $0\le j\le q$, by the proof of
Lemma~\ref{lem:ql}. Multiplication by $\beta$ changes the exponent
to $q+1-j$. The resulting class is again algebraic by comparison
on the point and the integral action of units. Bott multiplication
also preserves global representability in periodic theory.

For $v\in\mathcal W_{2j}(X')$ in the sum of Theorem~\ref{thm:structure},
the new representative is $\beta^{j+q+1}\mathrm{per}(\sigma_{j,F}(v))$.
If $j=q+1$, expressing the winding factors in degree $-1$ leaves
the Bott power $\beta^{q+1-j}=1$, so this is algebraic.
If $j>q+1$, the displayed class represents $\Phi_{q+1}(v)$.
Thus the map is the projection onto the retained summands.
By Proposition~\ref{prop:direct-comparison}, $s_q$ is their inclusion,
so $\beta s_q=\mathrm{id}$. This proves exactness and naturality, including
Corollary~\ref{cor:bott-split-intro}. For $q=0$ the kernel is zero
since $\mathcal W_2(X')=0$, and for $q\ge r$ all three terms vanish.
\end{proof}

\begin{example}[The ambiguity of an arbitrary edge lift]
\label{ex:edge-lift-choice}
On $X=X(2,3,3)$ choose $0\ne w\in\mathcal W_6(X)$, a space of
dimension two, and a global lift $B\in(\ku/2)^6(X)$ of
$\sigma_{3,\C(X)}(w)$. For any $A\in(\ku/2)^4(X)$ the classes
$A$ and $A+\beta B$ have the same ordinary degree-four edge, since
$\beta B$ has filtration at least six. Their images in $J_2(X)$
differ by $\Theta_2(w)\ne0$. Thus the ordinary edge alone leaves
an ambiguity. The natural splitting fixes the \emph{whole generic
class} before choosing a global representative. Two representatives
of that prescribed class always give the same answer.
\end{example}

\clearpage
\pdfbookmark[2]{A degree-zero proof and an explicit Bott section}{hbBottDegreeZero}
\phantomsection\label{par:bott-degree-zero}
\subsection*{A common degree-zero model for the Bott sequence}

There is a second way to see the sequence in Theorem~\ref{thm:bott-split}.
Bott periodicity lets us keep the topological group fixed throughout.
As the comparison degree increases, the subgroup of classes represented
by algebraic classes over the field grows.

\begin{proof}[Independent proof of Theorem~\ref{thm:bott-split}]
Write $k=\F_2$, $P=\KU/2$ and $F=\C(X')$. In $E=P^0_\eta(F)$ put
\[
 I=\im\big(P^0(X')\longrightarrow E\big),\qquad
 A_q=\beta^{-q}\im\mathrm{comp}_{F,2q}.
\]
Multiplication by $\beta^{-q}$ identifies the ambient periodic groups.
A global class now gives $x\in I$ and its image in the field cokernel
is $x+A_q$. Consequently
\[
                D_{2q}(X')\ \simeq\ I/(I\cap A_q).
\]
By the proof of Lemma~\ref{lem:ql}, the generators of $A_q$ are
products of $2j$ integral winding classes of degree $-1$ acting on the
reduction of $\beta^{-j}$, $0\le j\le q$. Consequently $A_q\subseteq
A_{q+1}$. Since $\beta^{-(q+1)}\beta=\beta^{-q}$, the Bott map is
the quotient map induced by the identity of $I$. In particular
\[
        \ker\beta\simeq (I\cap A_{q+1})/(I\cap A_q).
\]

For $2\le j\le r$ write
$U_j=\beta^j\mathrm{per}\,\sigma_{j,F}(\mathcal W_{2j}(X'))$.
The global realization in the proof of Theorem~\ref{thm:structure}
puts $U_j$ in $I$. Its leading term in column $2j$ is the input,
so these spaces and the constants are independent. In fact
\[
       I=k\oplus\bigoplus_{j=2}^r U_j,\qquad
       I\cap A_q=k\oplus\bigoplus_{2\le j\le\min(q,r)} U_j .
\]
For the first equality use $A_0=k$ and the dimension of $I/k=D_0(X')$
in Theorem~\ref{thm:field-coker}. For the second, each indicated
summand belongs to $A_q$. All remaining terms start above column $2q$
and meet $A_q$ trivially by Lemma~\ref{lem:ql}.
Thus the kernel is the image under $\kappa_q$ of
$\mathcal W_{2q+2}(X')$, with zero kernel when $q=0$ or $q\ge r$.

To split the projection, recall the unique high-filtration
representative $R_{q+1}(d)$ of Proposition~\ref{prop:direct-comparison}.
In the common model it is the sum of the terms of weights $j\ge q+2$.
Each has a global representative. Returning to the original degrees gives
\[
 \boxed{\quad s_q(d)=\big[\beta^{-1}R_{q+1}(d)\big]
       \ \pmod{\im\mathrm{comp}_{F,2q}},\qquad d\in D_{2q+2}(X').\quad}
\]
The class inside the brackets still lies above column $2q$. Hence
$R_q(s_qd)=\beta^{-1}R_{q+1}(d)$ and $\beta s_qd=d$.
Since $L_{q+1}=\beta L_q$, this gives
$\Xi_qs_q=\mathrm{incl}\,\Xi_{q+1}$, the section of the theorem.
The formula commutes with pullback because the field maps preserve
both summands defining $R_{q+1}$.
\end{proof}

\newpage
\pdfbookmark[2]{The ambiguity of connective lifts with fixed edge}{hbEdgeCoset}
\subsection*{What is determined by the ordinary edge?}

The choice of representative matters at two different steps.
For the Bott section it is essential to take $R_{q+1}$ before
inverting $\beta$. For example, on $X(2,2,3)$ one has
$D_2(X)\cong\F_2^2$ and $D_4(X)=0$. If $x$ represents a nonzero
class in $D_2(X)$, then $0$ and $\beta x$ represent the same zero
class in $D_4(X)$. Applying $\beta^{-1}$ directly to those two
representatives gives different classes in $D_2(X)$.

For a connective lift, fixing the global ordinary edge still permits
changes in the higher generic terms. We compute this ambiguity exactly.
Let $X'$ be as in Theorem~\ref{thm:structure}, $M=\ku/2$ and $a\ge2$.
For $A\in M^{2a}(X')$ write
\[
 e_{2a}(A)\in H^{2a}(X';\F_2),\qquad
 [A]_a=\iota_*(\beta^{a-2}A_\eta)\in J_2^{[2a]}(X')
\]
for the ordinary edge and the shifted generic class, respectively.

\begin{cor}[All generic images of lifts of a fixed edge]
\label{cor:edge-coset}
Fix $\alpha\in\im e_{2a}$ and a lift $A$ of $\alpha$. Then
\[
 \boxed{\quad
   \{\,[A']_a:e_{2a}(A')=\alpha\,\}
            =[A]_a+J_2^{[2a+2]}(X').\quad}
\]
In particular the number of distinct images is
$2^{\sum_{j=a+1}^{r}\binom rj B(m,j)}$, with the empty sum zero.
\end{cor}
\begin{proof}
For any other lift $A'$, the term in column $2a$ of
$[A']_a-[A]_a$ is the coefficient inclusion of the generic restriction
of $e_{2a}(A'-A)=0$. The leading-term isomorphism of
Theorem~\ref{thm:two-filtration} therefore puts the difference in
$J_2^{[2a+2]}(X')$.

Conversely, let $z$ belong to that subgroup. By
Theorem~\ref{thm:structure} write $z=\Theta_{a+1}((v_j)_{j\ge a+1})$.
For each $v_j$ choose a global $B_j\in M^{2j}(X')$ realizing the
specified generic lift $\sigma_{j,F}(v_j)$, where $F=\C(X')$.
Set
\[
                  A'=A+\sum_{j=a+1}^r\beta^{j-a}B_j .
\]
Every added term has positive Bott exponent, so it has zero
ordinary edge already on $X'$. Moreover
$[A']_a-[A]_a=\sum_j\iota_*(\beta^{j-2}(B_j)_\eta)=z$.
This proves the reverse inclusion. The dimension formula in
Theorem~\ref{thm:two-filtration} gives the count.
\end{proof}

For $a=2$ this is the coset $[A]_2+J_2^{[6]}(X')$.
On $X(2,3,3)$ the only higher contribution is
$\mathcal W_6(X)\cong\F_2^2$. Thus every liftable degree-four edge
in Example~\ref{ex:edge-lift-choice} has exactly four possible images
in $J_2(X)$. This counts generic images, with no assertion about
the number of representatives on $X$.

\begin{proof}[Second proof of Corollary~\ref{cor:edge-coset}]
The cofiber of $\beta\colon\Sigma^2M\to M$ is $H\F_2$.
Indeed $\beta$ identifies successive even coefficient groups and
the cofiber has only $\pi_0=\F_2$. The map to it is the zeroth
truncation, so there is an exact sequence
\[
 M^{2a+2}(X')\xrightarrow{\ \beta\ }M^{2a}(X')
       \xrightarrow{\ e_{2a}\ }H^{2a}(X';\F_2).
\]
Write $f_a(A)=[A]_a$. Since $f_a(\beta B)=f_{a+1}(B)$, the set
of images is $f_a(A)+\im f_{a+1}$. The inclusion
$\im f_{a+1}\subseteq J_2^{[2a+2]}(X')$ follows by definition.
For equality one needs mod-two realizations despite the
$\Q_2/\Z_2$ coefficients of $J_2$. Theorem~\ref{thm:structure}
supplies them. With $B_j$ as in the first proof, the single class
$\sum_{j\ge a+1}\beta^{j-a-1}B_j$ maps to $z$ under $f_{a+1}$.
\end{proof}

\clearpage
\pdfbookmark[2]{The split Bott sequence over a function field}{hbFieldBott}
\subsection*{The Bott sequence over a function field}

The construction of the section in degree zero separates the field
calculation from the question of global realization. For a finitely
generated field $F$ over $\C$ put
\[
 P=\KU/2,\qquad
 \overline D_i(F)=P^{-i}_\eta(F)/\im\mathrm{comp}_{F,i}.
\]
Thus $D_i(X')$ is the subspace of $\overline D_i(\C(X'))$
represented by global classes on $X'$. By Lemma~\ref{lem:ql},
each class $d$ of $\overline D_{2q}(F)$ has a unique representative
$R_q(d)$ in filtration at least $2q+2$. Indeed the first possible
column above $2q$ is even.

\begin{theorem}[The full field comparison cokernels]\label{thm:field-bott}
For $q\ge0$ there is a naturally split exact sequence
\[
 \boxed{\quad 0\longrightarrow H^{2q+2}(F;\F_2)
 \xrightarrow{\ \overline\kappa_q\ }\overline D_{2q}(F)
 \xrightarrow{\ \beta\ }\overline D_{2q+2}(F)\longrightarrow0 .\quad}
\]
With the coefficient conventions of Theorem~\ref{thm:structure},
the maps are natural for field extensions over $\C$. The section is
$\overline s_q(d)=[\beta^{-1}R_{q+1}(d)]$.
For the models in Theorem~\ref{thm:bott-split} the sequence restricts,
with its section, to the sequence of that theorem.
\end{theorem}
\begin{proof}
Put $E=P^0_\eta(F)$. Let $S_0$ include the constants, and for
$j\ge1$ put
\[
 S_j(v)=\beta^j\mathrm{per}\,\sigma_{j,F}(v),
 \qquad v\in H^{2j}(F;\F_2).
\]
The term of $S_j(v)$ in column $2j$ is $v$ and its lower terms
vanish. By Lemma~\ref{lem:symbols} the filtration is bounded and
only even columns occur in degree zero. Subtracting these lifts
in order of increasing column gives
\[
 E=\bigoplus_{j\ge0}S_j H^{2j}(F;\F_2),\qquad
 \beta^{-q}\im\mathrm{comp}_{F,2q}
     =\bigoplus_{0\le j\le q}S_j H^{2j}(F;\F_2).
\]
The least nonzero term gives uniqueness. For the second equality
use the generators in Lemma~\ref{lem:ql}. A product of $2j$ winding
classes in degree $-1$ occurs with the power $\beta^{-j}$ after
the shift, exactly as in $S_j$.

We obtain the natural coordinates
\[
 \bigoplus_{j>q}H^{2j}(F;\F_2)\xrightarrow{\ \sim\ }
 \overline D_{2q}(F),\qquad
 (v_j)_{j>q}\longmapsto
     \left[\beta^q\sum_{j>q}S_j(v_j)\right].
\]
In these coordinates $\beta$ discards weight $q+1$ and the section
inserts zero there. In the original degrees the injection is
$\overline\kappa_q(v)=[\beta^q S_{q+1}(v)]$. The sum in weights
$j\ge q+2$, shifted by $\beta^{q+1}$, is precisely $R_{q+1}(d)$.
This proves the section formula. All the $S_j$ commute with field
restriction. Finally the \hyperref[par:bott-degree-zero]{degree-zero
calculation} identifies the global image in $E$ with the constants
and the summands $S_j\mathcal W_{2j}(X')$, $2\le j\le r$.
Both projection and insertion of zero preserve these subspaces.
\end{proof}

\newpage
\pdfbookmark[2]{An intrinsic filtration proof of the field sequence}{hbIntrinsicField}
\subsection*{The field sequence from successive filtration levels}
\phantomsection\label{par:intrinsic-field}

The section over the field can be read directly from the comparison
image and the skeletal filtration. The only ordinary cohomology
group needed to identify the kernel at step $q$ is the one in
degree $2q+2$.

\begin{proof}[Second proof of Theorem~\ref{thm:field-bott}]
Normalize to degree zero as before. In $E=(\KU/2)^0_\eta(F)$ put
\[
 A_q=\beta^{-q}\im\mathrm{comp}_{F,2q},\qquad
 T_q=F_\eta^{2q+2}E .
\]
Here $T_q$ denotes the degree-zero translate of the high-filtration
subgroup used in Proposition~\ref{prop:direct-comparison}.
Bott periodicity preserves the skeletal filtration, so
Lemma~\ref{lem:ql} gives $E=A_q\oplus T_q$.
The comparison generators in that lemma give $A_q\subseteq A_{q+1}$,
and $T_{q+1}\subseteq T_q$ by definition.

Decompose $x\in T_q$ as $x=y+z$ in $A_{q+1}\oplus T_{q+1}$.
Then $y=x-z$ still belongs to $T_q$. Thus
\[
 \boxed{\quad T_q=(T_q\cap A_{q+1})\oplus T_{q+1}.\quad}
\]
Under $\overline D_{2q}(F)\simeq E/A_q\simeq T_q$, the Bott map
is precisely $x\mapsto z$. Indeed $\beta^{-(q+1)}\beta=\beta^{-q}$.
Its kernel maps isomorphically to
\[
 T_q/T_{q+1}
  \simeq \gr^{2q+2}_\eta E
  \simeq H^{2q+2}(F;\F_2).
\]
Here the odd column vanishes and the generic spectral sequence
collapses by Lemma~\ref{lem:symbols}. The inverse sends $v$ to
$S_{q+1}(v)$, since this element belongs to $T_q\cap A_{q+1}$
and has leading term $v$.

The section is inclusion of $T_{q+1}$. Indeed a class $d$ in
$\overline D_{2q+2}(F)$ corresponds to $\beta^{-q-1}R_{q+1}(d)$
in $T_{q+1}$. On passing back from $T_q$ to degree $-2q$ this gives
\[
           \big[\beta^q\beta^{-q-1}R_{q+1}(d)\big]
                 =\big[\beta^{-1}R_{q+1}(d)\big].
\]
Field restriction preserves
the comparison images and the filtrations, hence both projections
and the section. For the models of Theorem~\ref{thm:bott-split},
the \hyperref[par:bott-degree-zero]{degree-zero calculation} shows
that the inclusion restricts to the section on the global images.
\end{proof}

\paragraph{The distinction at the first step.}
The global kernel at $q=0$ vanishes for these models because
$\mathcal W_2(X')=0$. The full field kernel can already be seen
on a smooth model of dimension at least two. Take two members
$x,y$ of a regular system of parameters at a closed point. Along
the local flag given by $x=0$ and then $y=0$ on this divisor, the
symbol $\{x,y\}$ has successive residues $\{\bar y\}$ and $1$.
It therefore gives a nonzero field kernel class.

\clearpage
\section{Specialization to pairs of conic bundles}\label{sec:conics}

We give a concrete application of specialization. The special obstruction is a sum of products of degree-two symbols after pullback to the product of blocks.
After descent the ordinary Brauer group vanishes. We use the classical
specialization method of Voisin, Colliot-Thélène--Pirutka and Schreieder
\cite{Vsp,CTP,Survey}. In this argument the ordinary mod two edge is
enough. We do not assert that the global connective lift specializes
in the opposite direction.

Take $p=r=2$, $m=3$ in Section~\ref{sec:norm}. Let $B$ be a smooth projective
resolution of
$(\PP^1\times\PP^1)^2/C_3$, further modified so that both rational
maps
\[
 \phi_i=[1:-x_i:-c_i]:B\longrightarrow\PP^2,\qquad i=1,2
\]
are morphisms. Here $c_i$ is the orbit product in block $i$. This is possible by elimination of indeterminacies.
The fourfold $B$ is rational by the invariant-coordinate calculation.
Each map is dominant, and their product is generically finite, since
$c_i$ is nonconstant in $y_i$ over $\C(x_i)$. Put
$L_i=\phi_i^*\cO(1)$.
Put $V_i=\phi_i^*H^0(\PP^2,\cO(1))\subset H^0(B,L_i)$, writing the pullback for its image. Let the parameter space be the product
\[
  \prod_{i=1}^{2}\PP\big(V_i\otimes H^0(\PP^2,\cO(2))\big),
\]
with $\PP$ parametrizing lines. In the $i$th plane each quadratic coefficient therefore runs through the indicated linear system on $B$. We take the fiber product of the two conics over $B$.

\begin{samepage}
\begin{theorem}\label{thm:spec}
A very general member of this family is a smooth projective rationally connected
sixfold with trivial algebraic Brauer group. Its essential
$\CH_0$-dimension is at least four. Every diagonal relation with
support of dimension at most three has even coefficient. In particular
it fails stable rationality. The assertion on very general members concerns zero-cycles. The proof uses the degree-four edge of a class on a smooth model of the special fiber.
\end{theorem}
\end{samepage}

\textit{Proof of the assertions on smoothness, rational connectedness and the Brauer group.}
The special equations are the diagonal conics with coefficients
$1,-x_i,-c_i$ in generic coordinates. Their generic fiber product
has the quotient field used above, since the norm variables are fixed
by the simultaneous action. No equation becomes identically zero
on a plane fiber, both here and for general coefficients (three
independent entries suffice). Work on the parameter open where the coefficient systems have no base points.
Each conic family is flat there over the base times the parameter
space by the constant Hilbert polynomial, and so is their product. The total
special member $Z$ is integral. Flatness over the integral base gives
injection into the generic fiber locally and that fiber is geometrically
integral. General members are smooth by successive basepoint-free
Bertini on the smooth ambient product. They are rationally connected
by the fibration theorem of Graber--Harris--Starr \cite[Corollary~1.3]{GHS}, since
base and general fibers are rationally connected.

\newpage
For general coefficients the determinant discriminants on $B$ are
distinct integral divisors, generically reduced with corank one.
Here are details. The determinant of a symmetric matrix of linear
forms dominates the space of plane cubics. Its differential spans
the cubics when the six cofactors span the quadrics. Take diagonal
entries $X,Y,Z$ and off-diagonal entries $sZ,sY,sX$ in positions
$12,13,23$. After division by $s$ for the off-diagonal cofactors
their limits together with the diagonal limits span all quadrics
as $s\to0$. Explicitly, ordering the cofactors by $11,22,33,12,13,23$
and the monomials by $YZ,XZ,XY,Z^2,Y^2,X^2$, the determinant before
division is $s^3(s^3-1)^3$. In differentiating with respect to a symmetric
off-diagonal entry one gets twice its cofactor, since both transposed
entries vary together. This factor is invertible over $\C$. Pullbacks of general cubics are integral by Bertini
irreducibility for the basepoint-free system of image dimension two,
and smooth by Bertini smoothness. The choices are independent.
At a rank-one matrix the differential of the determinant would vanish, contradicting smoothness of the pulled-back cubic.

Write $K_B=\C(B)$. By Hochschild--Serre every Brauer class of the
generic product of conics comes from $\Br(K_B)$, since geometric
Picard is the trivial lattice $\Z^2$ and geometric Brauer vanishes.
A lift of a global class has zero residue off the discriminants by
the geometrically integral fiber test of Lemma~\ref{block}.
At the generic point of discriminant $i$ the two lines are separated
by a quadratic character $\chi_i$, possibly zero. The residue must
be zero or $\chi_i$. Indeed the generic points of the reduced components
give valuations of index one, regular in residue over the field
of definition of the lines, since the other conic is geometrically
integral there. The generic quaternion of conic $i$ has exactly
this residue and no others. Indeed over the local DVR diagonalize
as $\langle a,b,\pi c\rangle$ with $a,b,c$ units and $\pi$ a uniformizer. The quaternion $(-b/a,-\pi c/a)_2$ has residue the square class of $-b/a$, which separates the two lines of the special conic. Subtract
the appropriate quaternions, which split on the total field.
The remaining base class is unramified and hence zero by rationality
of $B$. This proves Brauer vanishing.

\begin{lemma}[Boundary vanishing]\label{lem:boundary}
Let $\widetilde Z\to Z$ be a projective resolution which is an
isomorphism over the following good open. Take both base blocks
off their coordinate boundaries, conjugate zero curves, poles,
fixed loci and all translates of these sets, so the quotient is étale. We may choose the resolution
of the base unchanged there, since the maps are regular there.
Take the full inverse image of this open in the special member. Both conics are smooth over it. On $\widetilde Z$ take any global étale degree-four class modulo two whose generic value is one of the traces in the preceding construction. It evaluates to zero at every scheme point outside this good open.
\end{lemma}
\begin{proof}
Use a resolution unchanged over the indicated open and take it as
the model $X$ in the construction. Global classes and evaluations
in this proof are étale, via finite-coefficient comparison. For a
point outside the open take a divisorial valuation centered there
with purely transcendental extension of its residue field. To obtain it, blow up the closure of the point at its smooth generic locus, or
use the point itself in codimension one. Restriction to the residue
extension is injective. Extend the valuation to $\C(W)$. The residue
degree is one or three, hence restriction remains injective at two.
This follows from the decomposition group description for a cyclic
cubic extension in residue characteristic zero.

The center on the proper product of base surfaces lies outside the good open in at least one block. Indeed its image in the quotient is the center of the original valuation there, by separatedness. Over the chosen open the base resolution is an isomorphism and the total resolution is unchanged. An upstairs center in that open would therefore force the original point to belong to the good open. All three Brauer symbols of that block vanish in the
henselian valued field. For closed centers this was checked in
Lemma~\ref{block}. For a curve center, use the unit representatives
there for all but at most one symbol and the sum relation. At $x=0$ use $f_j$ itself, and at $x=\infty$ use $f_j/x^3$.
In either case the second entry is a unit with power residue,
hence a power in the henselization.
For the other curves each pair of unit residues gives a Brauer class over
a complex curve field, zero by Tsen, and hence zero after passage to
the henselization. This includes fixed curves. The restriction of the chosen corestriction, namely a sum of
products over the orbit, therefore vanishes in the extended henselian field. For torsion coefficients
invertible in the residue field, cohomology of a henselian DVR
identifies with residue cohomology and injects into that of the field
(the usual split residue sequence). Apply this to the global edge
class as follows. Write $z$ for the scheme point in question and
$R'$ for the extended valuation ring. Properness and separatedness
give a compatible center on $\widetilde Z$. Evaluation at $z$,
followed by restriction to $\kappa(R')$, is reduction of the
pullback to the henselization of $R'$. Its fraction-field value
is the trace just proved zero. Hence its reduction vanishes.
Restriction from $\kappa(z)$ is injective by the purely transcendental
step followed by the odd-degree step. This proves the required
vanishing at $z$, also after any further residue field extension.
\end{proof}

\begin{proof}[Specialization and completion of Theorem~\ref{thm:spec}]
Suppose the geometric generic member has a diagonal relation with
odd coefficient $N$ and support of dimension at most three on the
second side. In product notation the other error term is supported
over a proper closed subset on the first side, by localization for
Chow groups. A finite field extension suffices to define this relation.
Specialize to the displayed member. Explicitly one can use the
DVR at the generic exceptional divisor of the blow-up of the smooth
parameter space at the special point, then a DVR over it in the finite
extension. The residue field may be larger than $\C$. Specialize
cycles on the flat product by Chow specialization \cite{Fulton}.
Closures of the supporting subsets are flat over the DVR and proper,
so the dimension bounds persist. The diagonal specializes to the
diagonal. A resulting relation on the constant complex special
member over an extension descends to $\C$ by spreading cycles,
supports and rational equivalences and specializing at a closed
complex point of a smooth open of a parameter model.

Restrict to the generic point of the first factor. In
$\CH_0(Z_{\C(Z)})$ we obtain $N[\eta_Z]$ supported on the specialized
subset. Restrict to the good open, lift there via the isomorphism,
and use localization on $\widetilde Z_{\C(Z)}$. This expresses the
multiple of the generic point there as a sum of points over a subset
of dimension at most three in the good open, plus points over the
bad boundary. Pair with the unramified mod two degree-four class
by evaluation and corestriction. This pairing on a smooth proper
variety factors through $\CH_0$ by reciprocity for Galois cohomology
\cite{Rost,Survey}. We can use a nonzero trace here because $B(3,2)=2$, and the resolution is a smooth projective model of the special function field. Every boundary value is zero by
Lemma~\ref{lem:boundary}, also after field extension. Each remaining
point factors through a scheme point of the original complex variety of transcendence degree
at most three, where degree-four cohomology vanishes by cohomological
dimension. More explicitly, a point with residue extension $L/\C(Z)$
has a morphism $\operatorname{Spec}L\to\widetilde Z$ factoring
through the residue field of its image on the original model. The
dimension estimate applies to that intermediate field, not necessarily
to $L$. For the global étale class used here the pairing can also
be obtained by cupping the pullback of the class with the étale
zero-cycle class and applying proper trace. This factors through Chow
and gives the stated evaluations by the projection formula.
The generic value has order two. This contradicts odd $N$.

Finally use the usual very general argument. All data are defined
over a countable algebraically closed subfield of $\C$. Parameters
generic over it are very general. A relation over $\C$ there would
descend to the algebraic closure of the parameter function field over
that countable subfield by the same spreading argument. Base changing
along an embedding of this algebraic closure into the algebraic closure
of the complex parameter function field would give the excluded
geometric generic relation. This proves the theorem.
\end{proof}

The family depends on the resolved base and the two specified linear systems. A putative Chow relation on the very general member would specialize to the singular member and contradict the trace calculation on its resolution. This argument leaves open the value of $J_2$ on the very general member itself.

\begin{cor}[Products of any number of conics]
For every $r\ge2$ the analogous construction on a resolved rational
base of dimension $2r$ gives a family of smooth rationally connected
$3r$-folds (over the smooth parameter open). Very general members
have zero Brauer group and admit no odd diagonal coefficient with
support dimension below $2r$.
\end{cor}
\begin{proof}
Use $r$ copies and the same diagonal order-three quotient. Resolve
all $r$ maps $\phi_i$ and use the indicated linear system for each
plane separately. The generic product has geometric Picard $\Z^r$.
At the generic point of one discriminant all other conics are
geometrically integral, so the residue and subtraction argument is
unchanged. In the special model use any nonzero invariant trace from Lemma~\ref{symbols} and the character count. At each bad boundary point at least one
block has all its symbols zero over the extended henselian field.
Every trace term contains that block. Thus the degree-$2r$ value
vanishes on the boundary. On the remaining support it vanishes by
cohomological dimension below $2r$. Specialize as above.
\end{proof}

\section{Finite groups, transfer and the linear Noether problem}

\begin{cor}[Nonlinear abelian actions]
For every $p,r,m$ in Theorem~\ref{main} there is a faithful
birational action of $(\Z/p)^r$ on a rational variety of dimension
$r(p+1)$ with Brauer-trivial, stably irrational quotient. The action
cannot be stably birationally linearized by adjoining trivial variables.
\end{cor}
\begin{proof}
Take the rational field obtained by adjoining the $u_i$ and then
taking $H$-invariants as in the quotient construction ($H=C_m$). Independent Kummer
automorphisms $u_i\mapsto\zeta_p u_i$ commute with $H$ and give the
Galois group over $\C(X)$ by the degree calculation. A linear action
of a finite abelian group over $\C$ diagonalizes. The invariant
Laurent monomials are indexed by a free lattice of full rank and a
basis gives a rational field. This contradicts stable irrationality.
\end{proof}

The classical linear Noether problem is different. For a finite group
$G$ let $X_G$ be a smooth projective model of $V/G$ for a faithful
complex representation $V$, and define
\[
 \mathcal B_p^{KU}(G)=J_p(X_G).
\]
Comparing with $V\oplus V'$ by the two projections gives independence
by stable birational invariance: over a free open each projection
gives a vector bundle after quotienting, trivial on a smaller open.
The identifications satisfy transitivity by using three summands.
The group is finite since the quotient is unirational, by Corollary~\ref{cor:rc}. The ordinary summand
of $\G_p(X_G)$ is the primary Bogomolov multiplier \cite{CTS}.
A degree-three unramified example alone, such as those studied in
\cite{Peyre}, would not establish nonvanishing of the higher group.

\begin{theorem}[Stable elements and a bound]
Let $P$ be a Sylow $p$-subgroup of $G$. Restriction embeds
$\mathcal B_p^{KU}(G)$ in $\mathcal B_p^{KU}(P)$, with image precisely
the stable elements. Explicitly, for every $g\in G$, restrictions of
$x$ and $g\cdot x$ must agree on $P\cap gPg^{-1}$. Moreover the exponent
divides $\gcd_{A\le G,\ A\ {\rm abelian}} [G:A]$.
In particular abelian Sylow $p$ gives zero. If $P$ is normal,
the answer is the $G/P$-invariant subgroup.
\end{theorem}
\begin{proof}
Here the conjugation map is induced by the action on the common
representation. Use the same faithful representation for all subgroups. Restrictions
are pullbacks on generic images and preserve them by resolving maps
and using birational invariance. For transfer along the generically
finite quotient map resolve it to a morphism of smooth projective
models, pull the representative to the resolution of the source
and apply the degree-zero complex-oriented pushforward on $\ku$
with $D_p$ coefficients. Over a smaller open this is finite étale
transfer. If the original class vanishes generically, shrink to avoid
the image of the discarded locus upstairs. This proves independence
of representative and model. For adding a representation $V'$, on a common free open $U$
of the original representation the square for $P\le G$ with
vertical projections from $(U\times V')/P,(U\times V')/G$
is cartesian by descent of the associated vector bundle. Base change
for finite coverings gives the required transfer compatibility.
To compare two copies of the same representation one can also use
three copies. The three comparison isomorphisms are the same after
relabelling, and transitivity makes this automorphism idempotent,
hence the identity.

Transfer after restriction acts by the degree generically, by the
permutation bundle argument of Proposition~\ref{prop:stable}.
Here $D_p$ coefficients need only be a module. On a common
nearby open one trivializes the algebraic direct image of the
structure sheaf, so the double transfer calculation uses an actual
rank scalar there. Multiplication by the degree on every open in a
generalized theory would require more justification.
The double coset identity holds by the decomposition of the fiber
product of finite coverings on a common free open, additivity and
base change there. Hence restriction is injective for prime-to-$p$
index and has stable image. Conversely, for stable $x$, restriction
of its transfer from $P$ is
\[
 \sum_{PgP\in P\backslash G/P}
 [P:P\cap gPg^{-1}]x=[G:P]x.
\]
The transfer of $x$ is therefore a class whose restriction is
$[G:P]x$. Invert this scalar on the $p$-primary group downstairs. For the exponent bound use
restriction and transfer through each abelian subgroup. For normal
$P$ the stability condition is exactly invariance.
\end{proof}

The same proof allows any subgroup with stably rational invariant
field in the index bound. Taking a direct product with an abelian group
does not change the answer, using separate representations. These
reductions leave open the problem of finding a finite
$p$-group with nonzero $\mathcal B_p^{KU}$ and ideally zero ordinary
multiplier. The nonlinear examples cannot be used as if the Kummer
automorphisms were linear in independent rational coordinates.

\section{Return to finite matrix diagrams}\label{sec:finite}

The preceding arguments require no classification of LABs.
Here we state exactly what the companion results \cite{LAB} add.
Fix $l\ge2$ and let $n$ denote the initial matrix size, coprime to $l$.
Let $\Ccat_{n,l}$ be the topological category with objects
$M_{nl^h}(\C)$, $h\ge0$, and spaces of unital $*$-embeddings.
A strict LAB has a matrix algebra bundle on each nonempty multiple
intersection of a cover, of size $nl^h$ with size $n$ on single
patches. It includes compatible embeddings when the index set
increases. The equivalence relation allows the diagram morphisms,
refinements and concordances specified in \cite{LAB}.

Put
\[
  U_l=\GL_1(K)_1,\qquad Y_n=(\Omega^\infty K)_n,\qquad
  \mathcal P_{n,l}=Y_n\mathbin{/\mkern-6mu/} U_l ,
       \qquad K=\KU[1/l].
\]
The homotopy quotient is for multiplication. It classifies $K$-lines with a chosen reduction of structure group to $U_l$ and a section of fiber rank $n$. Projection to $BU_l$ forgets the section. The fixed-size comparison of \cite[Corollary~11.2 and Theorem~16.1]{LAB} gives
\[
 |N\Ccat_{n,l}|\simeq B\Aut(M_n\otimes A)\simeq\mathcal P_{n,l}
\]
and interprets maps into this space as classes of strict LABs on finite complexes. The statements below can be read directly for the spaces $\mathcal P_{n,l}$. Only the passage to strict diagrams requires the companion classification.

\subsection{A uniform bound for classes of bounded order}
For $n=p^a$ and $p\nmid l$, the section $s$ gives a trivialization $s/p^a$ after inverting $p$. This defines compatible maps to the relative space $B_{p,l}=\Omega^\infty T_{p,l}$. In fact
\begin{equation}\label{eq:telescope}
 \operatorname*{hocolim}_{a\ge0}\mathcal P_{p^a,l}
     \ \simeq\ U_{lp}\mathbin{/\mkern-6mu/} U_l
     \ \simeq\ B_{p,l}.
\end{equation}
For the first equivalence take the telescope of $Y_{p^a}$ under $s\mapsto ps$. Division by $p^a$ in $K[1/p]$ gives a compatible $U_l$-equivariant map to $U_{lp}$. On positive homotopy groups this is localization of $\pi_* K$ at the powers of $p$, and the spaces are connected. Homotopy quotients commute with this telescope. The second equivalence identifies the homotopy quotient with the fiber of $BU_l\to BU_{lp}$. This also explains the space underlying the connected group completion in \cite{LAB}.

For each finite complex $S$ it follows by compactness that every class of $\T_p(S)$ occurs at some finite size. We give a uniform version, which will apply to all the examples of a given dimension at once.

\begin{prop}[Uniform size for bounded order]\label{prop:uniform-rank}
Fix $p\nmid l$, $b\ge1$ and $d\ge0$. There is an integer $a=a(p,l,b,d)$ such that, for every finite CW complex $S$ of dimension at most $d$,
\[
   \T_p(S)[p^b]\ \subseteq\
   \im\bigl([S,\mathcal P_{p^a,l}]\longrightarrow \T_p(S)\bigr).
\]
Here the order condition is imposed on the relative class on $S$, including its trivialization.
\end{prop}
\begin{proof}
Put $B=B_{p,l}$ and let $H$ be the homotopy fiber of multiplication by $p^b$ on $B$ at the neutral point. A map $S\to B$ representing a class killed by $p^b$ lifts to $H$ after choosing a nullhomotopy. The groups of $B$ are $D_p$ in positive even degrees and zero otherwise. Multiplication by $p^b$ on $D_p$ is surjective with kernel $\Z/p^b$. Hence $H$ is simply connected and
\[
       \pi_{2j}H\cong\Z/p^b,\qquad \pi_{2j-1}H=0
                       \quad(j\ge1).
\]
In particular $\tau_{\le d}H$ has a simplicial model finite in each degree. To see this, build its finite Postnikov tower from a point. The usual simplicial $K(A,i)$ for a finite abelian group $A$ is finite in every simplicial degree, as is its path space. Taking the pullback of that path fibration along a representative of each Postnikov invariant preserves this property.

Let $D$ be the $d$-skeleton of the realization of this model. It is a finite CW complex depending only on the indicated parameters. The map $D\to\tau_{\le d}H$ lifts up to homotopy to a map $j:D\to H$, because the fiber of $H\to\tau_{\le d}H$ is $d$-connected. Every map $S\to H$ as above factors up to homotopy through $j$. Indeed its truncation factors through $D$ by cellular approximation, and $[S,H]\to[S,\tau_{\le d}H]$ is bijective by the same connectivity estimate.

Apply \eqref{eq:telescope} once to the single composite $D\xrightarrow{j}H\to B$. It factors up to homotopy through some $\mathcal P_{p^a,l}$ because $D$ is finite. Precomposition with $S\to D$ proves the assertion simultaneously for every $S$.
\end{proof}

\begin{cor}[Uniform size in the norm construction]\label{cor:uniform-rank}
Fix a prime $p$ and integers $r,l\ge2$ with $p\nmid l$. There is an initial size $p^a$, independent of the rotation order $m$, at which one can represent a subgroup of $\G_p(X(p,r,m))$ isomorphic to $(\Z/p)^{B(m,r)}$ for every admissible $m$. In particular, for any fixed odd $l$ a single initial size suffices for subgroups of unbounded rank in the sixfold examples.
\end{cor}
\begin{proof}
Use the global mod-$p$ lifts constructed in Section~\ref{sec:lifts}. Their images in $\ku^4(X;D_p)$ under Bott multiplication and inclusion of coefficients are killed by $p$ already on $X$. Indeed $p$ acts trivially on the source $\ku/p$ as a $\ku$-module, as proved in Proposition~\ref{prop:detect}. In the splitting \eqref{eq:split} take the ordinary coordinate zero. Every linear combination is thus a relative class killed by $p$ before passing to the generic point. The $B(m,r)$ chosen generators have independent generic images by Proposition~\ref{prop:detect} and its proof. Apply Proposition~\ref{prop:uniform-rank} with $b=1$ and $d=2r(p+1)$, the real dimension. Distinct stabilized generic classes cannot come from generically equivalent fixed-size pairs.
\end{proof}

The subgroup in the corollary lies in the stabilized target. The assertion gives representatives of its elements at a common size. It does not require the fixed-size space to have a group law. Nor does an order bound on a generic image alone supply the global order bound used in the proof.

\subsection{Restriction at fixed size}
For $n$ coprime to $l$, the generic image at initial size $n$ means the image of
\[
   [X,\mathcal P_{n,l}]\longrightarrow
           \varinjlim_{\emptyset\ne V\subset X}[V,\mathcal P_{n,l}].
\]
\begin{prop}[Injectivity at the generic point]
The generic image at size $p^a$ injects as a set into $\G_p(X)$.
Thus on a smooth cubic fourfold even the fixed-size generic image
is a singleton. The same holds for every size prime to $l$ if all
the corresponding primary groups vanish.
\end{prop}
\begin{proof}
Put $n=p^a$ and take two pairs on $X$ with the same stabilized generic class. Each section of rank $n$ gives a trivialization after inverting $p$. Both underlying twists are therefore torsion by \eqref{eq:T}. By Theorem~\ref{thm:vanish} both twists become trivial on a common dense open. With such trivializations the sections are classes $s,t$ of rank $n$, up to multiplication by rank-one units. Inverting $p$
makes $s/n,t/n$ units because the reduced ideal on a finite complex
is nilpotent. Equality in the relative group means by the fiber exact
sequence that their ratio comes from a rank-one unit $u$ over $R$,
after further shrinking. Thus $s=ut$ after localization. Generic
$K^0$ over $R$ has no torsion by Lemma~\ref{lem:symbols}, so equality
holds generically over $R$. This gives equal fixed-size classes.
For composite $n$ use the fiber for inverting $n$. It is the sum
of the primary fibers, by the maps from each primary fiber and the
coefficient sequence on homotopy groups. The same argument applies.
\end{proof}

This limitation concerns generic restriction. Global diagrams on a
cubic can still be highly nontrivial. Any argument for irrationality
of smooth cubics using the present invariant would need additional
geometry, for instance a suitable degeneration.

\subsection{A fixed-size recovery theorem on surfaces}
For a smooth
projective surface $S$ and $(n,l)=1$,
\begin{equation}\label{eq:surface}
 \im\left([S,|N\Ccat_{n,l}|]\longrightarrow
              \varinjlim_V[V,|N\Ccat_{n,l}|]\right)
       \ \cong\ \Br_{\alg}(S)[n].
\end{equation}
To prove this, choose the degree-two coordinate using the Bott generator
and roots of unity. The target space is simply connected with
$\pi_2=\Z/n,\ \pi_3=0,\ \pi_4=\Z/n$. Every degree-two class on $S$
lifts by obstruction theory, since the next obstruction has degree five.
On affine surface opens the degree-two coordinate classifies maps.
The Kummer argument now proves \eqref{eq:surface}, giving a group law
on the image. The same proof works for curves. It compares generic
equivalence classes of diagrams and makes no assertion of algebraic
descent of each diagram.

For instance, on a projective K3 surface of Picard number $\rho$, the
image is $(\Z/n)^{22-\rho}$. Indeed $H^2$ is free of rank 22,
$H^3=0$ and the integral $(1,1)$ lattice is primitive. For a trivial
twist with a rank-$n$ section $s$, this coordinate is $c_1(s)\bmod n$
up to the fixed convention. This follows on the first Postnikov stage
from the orbit map, multiplication by $n$ on $\pi_2$. Thus a
topologically trivial underlying twist can encode nonzero algebraic
Brauer classes through its section. In this example a lift of an
integral degree-two class is obtained with an ordinary topological
line $H$ by taking $\End(H\oplus\C^{n-1})$.

For comparison, on any simply connected closed oriented four-manifold
the number of fixed-size LAB classes is $n^{b_2+1}$. Over every degree-two
coordinate the lifts form an $H^4(-;\Z/n)$-torsor, since the loop
ambiguity $H^1(-;\Z/n)$ vanishes. This counts the global classes before
shrinking. Blowing up a simply connected smooth projective complex surface at a point multiplies this number by $n$ but preserves the generic image.

\renewcommand*{\thesubsection}{\thesection.\Alph{subsection}}
\section{Symmetric powers and the motivic zeta function}\label{sec:sym}

An unordered configuration of $n$ points carries a natural operation on
cohomology. Mark one point, evaluate a class there, and take the trace
over the $n$ choices. On the ordered product this gives a sum. The
ordinary $n$th power of that sum can lose all the information when
$p\mid n!$. Its $n$th \emph{divided} power can still detect the product
of the classes on all $n$ factors.

We use this observation twice. For the varieties of Theorem~\ref{main}
it gives unramified classes in growing degrees even though the Brauer
groups stay zero. For certain smooth Fano varieties the original class
is itself a Brauer class. In this case even the indices of the Brauer
classes distinguish products of symmetric powers.

Throughout this section $T$ is smooth, integral and projective over
$\C$, and $Z_n(T)$ is a smooth projective model of
$\Sym^n T$, with $Z_0(T)=\pt$. We take a resolution unchanged over the
configuration open when using maps there. The function field and the
stable birational statements are independent of this choice.
Write $F_T=\C(T)$ and $H^i(F)=H^i(F,\F_p)$, with the coefficient
conventions of Section~\ref{sec:generic}. For $s>0$ put
\[
 \mathcal W_s(T)=\im\big(H^s(T;\F_p)\longrightarrow H^s(F_T)\big).
\]
In particular $L_p^s(T)\subset \mathcal W_s(T)$. All the values in $\mathcal W_s(T)$
are unramified by properness. We use $H_{\rm nr}$ for field classes
unramified over $\C$.

\newpage
\subsection{Evaluation and transfer}\label{subsec:evaluation}

We record why adding a fixed point is permissible here. For a rational
map $S\dashrightarrow T$, evaluate a global representative of
$v\in \mathcal W_s(T)$ at the image of the generic point of $S$. This makes
sense even if the image lies in a proper closed subset. Indeed, global
representatives with the same generic value agree in the regular local
ring of the image point by local injectivity for étale cohomology
\cite[Theorem~3.6 and Proposition~4.8]{Survey}. Resolving the map and
pushing down along the birational projection gives a global representative
on $S$. For transfers, compactify a finite étale cover of a dense open,
resolve the compactification and the required maps, and use the
degree-zero pushforward. On a smaller open this gives the ordinary
trace. Vanishing on a dense open upstairs implies generic vanishing
after trace by finiteness. These arguments preserve $L_p^s$ by the
connective Gysin construction in Proposition~\ref{prop:stable}.

The spaces $\mathcal W_s$ are finite-dimensional and stable birationally
invariant. For a product with projective space this follows directly
from Künneth, since the positive powers of the hyperplane class vanish
generically and a constant slice gives a left inverse.

In fact the same arguments on ordinary edges apply, for even $s\ge4$, to
\[
 V_s(T)=\im\big(\ku^s(T;D_p)\longrightarrow H^s(F_T;D_p)\big)[p].
\]
This is the subgroup killed by $p$ in the leading term of $J_p^{[s]}$.
It contains $L_p^s$ and is a subspace of $H^s(F_T)$ by the coefficient
sequence and Lemma~\ref{lem:symbols}. It is finite since the global
group is an extension of a finite group by a finite sum of Prüfer groups.
Any quotient has finite $p$-rank, since its Pontryagin dual embeds
in the finitely generated $\Z_p$-module dual to the global group.
Local injectivity with $D_p$ coefficients follows by filtered colimit.
Injectivity on fields with finite coefficients mapping into $D_p$,
also on residue fields, gives unramifiedness and compatibility with
evaluation for $V_s$ in mod-$p$ cohomology. A birational pushforward
gives the required $D_p$-coefficient connective lift after evaluation.
Only the field class needs to be identified modulo $p$ here. On a
projective space factor use the same constant slice on the ordinary edge.

\phantomsection\label{par:ordinary-lift}
\smallskip\noindent
\emph{When does the field class have a global representative modulo $p$?}
For $V_s(T)$ the order condition is imposed after generic restriction.
For $\mathcal W_s(T)$ we need a representative on $T$ itself with
coefficients $\F_p$. The distinction will matter in
Corollary~\ref{cor:symiterate}. Put
\[
 A=H^s(T;D_p),\qquad N_1=N^1H^s(T;D_p),\qquad C=A/N_1=C_p^s(T).
\]
The coefficient sequence
$0\to\F_p\to D_p\xrightarrow{p}D_p\to0$ maps $H^s(T;\F_p)$
onto $A[p]$. At the field it identifies $H^s(F_T;\F_p)$
with $H^s(F_T;D_p)[p]$, by Lemma~\ref{lem:symbols} and the
coefficient injectivity following it. Thus the image of $A[p]$
in $C[p]$ is exactly $\mathcal W_s(T)$ under this identification.
We obtain an exact sequence
\[
 0\longrightarrow\mathcal W_s(T)\longrightarrow C[p]
 \xrightarrow{\ \delta\ } N_1/pN_1\longrightarrow A/pA,
 \qquad \delta(\bar a)=pa\bmod pN_1 .
\]
Indeed, if $\bar a\in C[p]$, then $pa\in N_1$ and changing the
lift $a$ changes $pa$ by an element of $pN_1$. The image of
$\delta$ is $(N_1\cap pA)/pN_1$. Its value is zero precisely
when $pa=pn$ for some $n\in N_1$, in which case $a-n\in A[p]$
has the same generic value. In particular a class $v\in V_s(T)$
belongs to $\mathcal W_s(T)$ exactly when $\delta(v)=0$.

Thus $N_1\cap pA=pN_1$ suffices for
$V_s(T)\subseteq\mathcal W_s(T)$. The need to check divisibility
can already be seen in the abstract example $A=\Z/p^2$, $N_1=pA$.
Here $A[p]\to(A/N_1)[p]$ is zero although the target is nonzero.
We make no claim that this pair occurs geometrically.

For even $s\ge4$ write $\delta_T$ for $\delta$. We call its image
the \emph{reduction obstruction group} in degree $s$ and write
\[
 \ObRed_s(T)=\delta_T(C[p])\simeq C_p^s(T)[p]/\mathcal W_s(T).
\]
It measures whether a generic value killed by $p$ has a global
representative modulo $p$. Restricting the inputs to $V_s(T)$ gives
\[
 \mathcal Q_s(T)=V_s(T)/(V_s(T)\cap\mathcal W_s(T))
 \xrightarrow{\ \sim\ }\delta_T(V_s(T))\subseteq\ObRed_s(T),
 \qquad [u]\longmapsto\delta_T(u).
\] The \hyperref[par:obstruction-transfer]{marked transfer}
on these quotients admits a geometric left inverse under iteration
(Theorem~\ref{thm:obstruction-splitting}).
Proposition~\ref{prop:compare-two-obs} compares $\delta_T$ on $V_s(T)$
with the lifting problem for the Bott filtration in degree $s=2a$.

Fix $T$ of positive dimension and abbreviate $Z_n=Z_n(T)$. For any
of these spaces of ordinary classes write $R_n$ for restriction from
$Z_n$ to $Z_{n-1}$ by adjoining a fixed $x_0\in T(\C)$. The generic
configuration after adjunction has distinct points. Write $A_{n,k}$
for the map from $Z_k$ to $Z_n$ on classes obtained by marking an
unordered $k$-element subset, pulling back by evaluation on that subset
and tracing over the cover. Put $A_{n,n}=1$ for $n>0$ and $A_{n,0}=0$.

\begin{lemma}[Restriction after adding a point]\label{lem:addpoint}
For $1\le k<n$,
\[
 R_n A_{n,k}=A_{n-1,k}+A_{n-1,k-1}R_k .
\]
In particular $R_n$ is split surjective.
\end{lemma}
\begin{proof}
This is the cohomological form of the Nakaoka--Dold transfer
identity for configuration spaces \cite[Section~7]{RW}. To see it
on the generic images, trace a global ordinary representative over
the whole configuration open. It agrees generically with the resolved
pushforward and hence at the point where we evaluate, by local
injectivity. Finite étale base change splits the choices into those
avoiding $x_0$ and those containing $x_0$, each with multiplicity one.
The splitting for $n=1$ is immediate since the target is zero.
For $n\ge2$ and $v_{n-1}$ in the target set $v_{k-1}=R_kv_k$ successively. Since
$v_0=0$, cancellation gives
\[
 R_n\left(\sum_{k=1}^{n-1}(-1)^{n-1-k}A_{n,k}v_k\right)=v_{n-1}.
\]
Each restriction is made separately on its smooth configuration locus.
There is no need to evaluate on a cycle with repeated points.
\end{proof}

\begin{prop}[The marked transfer on the higher summand]\label{prop:markJ}
For every $n\ge1$ the marked-point correspondence gives an injection
$J_p(T)\hookrightarrow J_p(Z_n)$ respecting the global Bott filtration.
\end{prop}
\begin{proof}
Use evaluation at the marked point and the resolved Gysin map on
$\ku^4(-;D_p)$. Evaluation is dominant and the covering is finite on a
dense open, which proves independence of representatives by shrinking.
The pushforward is $\ku$-linear. After pullback to $T^n$ the covering
splits, giving generically $\sum_i\mathrm{pr}_i^*v$. If this sum
vanishes on a dense open, choose constants in all but one factor so
the resulting slice meets that open. The constant terms of a global
representative vanish since $\ku^4(\pt;D_p)=0$. Thus $v$ vanishes
generically. No degree is inverted. This argument uses a slice chosen
after shrinking and makes no assumption of arbitrary nondominant
pullback on $J_p$.
\end{proof}

\newpage
\subsection{Divided powers of unramified classes}\label{subsec:six-divided}

Let $s\ge2$ be even. In Milnor $K$-theory modulo $p$, identified with
field cohomology by norm residue, write $v$ as a sum of degree-$s$
symbols $z_i$. Use the divided powers of Vial
\cite[Proposition~2.2 and Properties~2.3]{Vial}
\[
 \Gamma_v(z)=\sum_{j\ge0}\gamma_j(v)z^j=\prod_i(1+z_i z).
\]
Here $\gamma_0=1$, $\gamma_1(v)=v$ and
$\Gamma_{v+w}=\Gamma_v\Gamma_w$. For clarity, $\{a,a\}=\{a,-1\}=0$
over our fields. On expanding a symbol in one entry, the two resulting
symbols share another entry, so their product vanishes. This proves
compatibility with multilinearity. Steinberg symbols vanish and
$(1+z_i z)^p=1$. The symbols commute, which proves that the series is
well defined in every characteristic of the coefficient field.

At a discrete valuation trivial on $\C$ write $v=A+\{\pi\}B$, with
$\pi$ a uniformizer and $A,B$ sums of unit symbols. Terms sharing
$\pi$ multiply to zero, so
\[
 \gamma_j(v)=\gamma_j(A)+\{\pi\}B\,\gamma_{j-1}(A)\qquad(j\ge1).
\]
With the uniformizer first and $s^\pi(v)=\partial(\{\pi\}v)$ this gives
\begin{equation}\label{eq:gammares}
 \partial\gamma_j(v)=(\partial v)\gamma_{j-1}(s^\pi v),
 \qquad s^\pi\gamma_j(v)=\gamma_j(s^\pi v).
\end{equation}
Thus unramifiedness modulo $p$ suffices. Specialization also preserves
products, by the same calculation.

\phantomsection\label{par:regularflag}
\emph{Evaluation along a regular flag.}
Let $x$ be a scheme point of a smooth integral variety $T$ and put
$R=\mathcal O_{T,x}$. An unramified class $v$ and each $\gamma_j(v)$
have unique lifts to the \'etale cohomology of $R$ by
\cite[Theorem~3.6 and Proposition~4.8]{Survey}. Choose a regular
system of parameters $t_1,\ldots,t_c$ of $R$ and set
$R_i=R/(t_1,\ldots,t_i)$, $R_0=R$, $F_i=\operatorname{Frac}(R_i)$.
At step $i$ the ring $(R_{i-1})_{(t_i)}$ is a discrete valuation
ring with fraction field $F_{i-1}$ and residue field $F_i$.
For any class $\alpha$ extending over this ring the residue formula
for cup products gives
\[
  s^{t_i}(\alpha|_{F_{i-1}})
   =\partial_{t_i}\bigl(\{t_i\}\cup\alpha|_{F_{i-1}}\bigr)
   =\alpha|_{F_i},
\]
since $\partial_{t_i}\{t_i\}=1$. Apply this identity to the successive
restrictions of the two lifts. The composite specialization is their
evaluation in $F_c=\kappa(x)$ and is independent of the flag.
Using \eqref{eq:gammares} at each step gives
$\gamma_j(v)|_x=\gamma_j(v|_x)$. This justifies evaluation on the
slices used below even when the divided powers have only local lifts.

For $E=\mathcal W_s,L_p^s$, or $V_s$ when defined, set
\[
 \mathcal D_j(E,T)=
 \operatorname{span}_{\F_p}
 \left\{\prod_i\gamma_{a_i}(v_i)\ \middle|\
    v_i\in E(T),\ a_i\ge1,\ \sum_i a_i=j\right\}
 \subseteq H^{sj}_{\rm nr}(F_T/\C,\F_p).
\]
For fixed $j>0$ this is a finite-dimensional stable birational
invariant. Indeed there are only finitely many possible inputs, and
field restriction under purely transcendental extension is injective
by specialization. By Lemma~\ref{lem:addpoint} and \eqref{eq:gammares}
evaluation surjects from $\mathcal D_j(E,Z_n)$ onto
$\mathcal D_j(E,Z_{n-1})$. Lift the inputs of each generating product
separately, since a divided power need not be additive.

\newpage
\subsection{A criterion distinguishing every pair of powers}

\begin{theorem}\label{thm:symcriterion}
Let $u_1,\ldots,u_h\in E(T)$ with $h>0$ and suppose that
\begin{enumerate}
\item the classes come from a single field $\C(B)$ via a dominant
rational map $T\dashrightarrow B$ with $\dim B=s$,
\item for every $n\ge1$ the $h^n$ products
$\prod_{b=1}^n\mathrm{pr}_b^*u_{i_b}$ are linearly independent in
$H^{sn}(\C(T^n))$.
\end{enumerate}
For each $n\ge1$ put $w_{i,n}=A_{n,1}u_i$. These classes generate, under
products and divided powers, a copy of the divided power algebra on
$h$ letters truncated above weight $n$, with weight $j$ in degree $sj$.
In particular, for $n\ge1$,
\begin{equation}\label{eq:symjump}
 \dim\mathcal D_n(E,Z_n)-\dim\mathcal D_n(E,Z_{n-1})
       \ \ge\ \binom{n+h-1}{n}.
\end{equation}
All $Z_n$, $n\ge0$, have distinct stable birational types. For $n>0$,
\[
 \dim_{\F_p}H^{sj}_{\rm nr}(F_{Z_n}/\C,\F_p)
    \ge\binom{j+h-1}{j}\quad(1\le j\le n),\qquad
 \operatorname{essdim}_{\CH_0} Z_n\ge sn .
\]
Every coefficient of a diagonal decomposition on support of dimension
$<sn$ is divisible by $p$.
\end{theorem}

\begin{proof}
The $w_{i,n}$ descend together to $\C(\Sym^n B)$. Indeed restrict to
the open where the $n$ images in $B$ are defined and distinct. Marking
a point of $T$ in the configuration is the base change of marking its
image. Apply trace base change. The classes over the base field may
be ramified. All expressions of weight $>n$ therefore vanish by
cohomological dimension.

Put $w_{i,0}=0$. Lemma~\ref{lem:addpoint} gives
$R_nw_{i,n}=w_{i,n-1}$. For $\mathbf a=(a_1,\ldots,a_h)\in
\Z_{\ge0}^h$ of weight $1\le|\mathbf a|=\sum_i a_i\le n$, put
\[
 b_{\mathbf a,n}=\prod_i\gamma_{a_i}(w_{i,n}).
\]
First suppose $|\mathbf a|=n$. By \eqref{eq:gammares}, evaluation
on $Z_{n-1}$ replaces each $w_{i,n}$ by $w_{i,n-1}$. The resulting
class of degree $sn$ vanishes because the inputs descend to a common
field of transcendence degree $s(n-1)$. For $n=1$ it vanishes by
positive degree.

Still in weight $n$, pull back to $T^n$. The value of $w_{i,n}$ is $\sum_b\mathrm{pr}_b^*u_i$. On
a single factor the product of any two letters and every divided
power of index at least two vanish by the first hypothesis. Thus
\begin{equation}\label{eq:symwords}
 b_{\mathbf a,n}\big|_{\C(T^n)}=
 \sum_{\substack{\lambda:\{1,\ldots,n\}\to\{1,\ldots,h\}\\
                 |\lambda^{-1}(i)|=a_i\ \forall i}}
       \prod_{b=1}^n\mathrm{pr}_b^*u_{\lambda(b)} .
\end{equation}
One chooses a subset of positions for each letter. The subsets are
disjoint and exhaust all positions, so every assignment occurs once,
including when $p\mid n!$. These sums have disjoint nonempty supports
in an independent family. Independence upstairs implies independence
downstairs without injectivity of the full restriction map.

There are $\binom{n+h-1}{n}$ such multi-indices, proving
\eqref{eq:symjump} by surjectivity on $\mathcal D_n$.
For $1\le j=|\mathbf a|<n$, successive evaluation down to $Z_j$
takes $b_{\mathbf a,n}$ to $b_{\mathbf a,j}$. Independence in
weight $j$ on $Z_j$ thus gives independence in weight $j$ on $Z_n$.
The multiplication
rule $\gamma_a(v)\gamma_b(v)=\binom{a+b}{a}\gamma_{a+b}(v)$ follows
by expanding in symbols. Together with the addition and iteration
rules \cite[Properties~2.3]{Vial} this proves the assertion about the
truncated algebra. For $k<n$ keep the index $n$ fixed to obtain
\[
 \dim\mathcal D_n(E,Z_k)\le\dim\mathcal D_n(E,Z_{n-1})
                      <\dim\mathcal D_n(E,Z_n).
\]
The lower bound for unramified cohomology follows in every stated
degree. Choose $|\mathbf a|=n$ and pair the nonzero class
$b_{\mathbf a,n}$ with a generic zero-cycle relation using
Merkurjev's pairing
\cite[Proposition~5.1 and Corollary~5.2]{Survey}. At a point supported
over a complex subvariety of dimension $<sn$ the evaluation factors
through the residue field of its image on that subvariety, where
degree $sn$ cohomology vanishes. The generic value has order $p$.
This proves both assertions on supports.
\end{proof}

\begin{cor}[Fields of definition]\label{cor:symed}
For $n\ge1$, every nonzero linear combination $w$ of the $w_{i,n}$
has least transcendence degree of definition over $\C$ as an element
of $H^s(-,\F_p)$ equal to $sn$, even
if a finite extension of degree prime to $p$ is allowed first. Its
symbol length is at least $n$.
\end{cor}
\begin{proof}
Extend the given linear combination of the letters to a basis.
The corresponding tensor power of the change of basis is invertible,
so \eqref{eq:symwords} gives $\gamma_n(w)\ne0$.
This persists under a prime-to-$p$ extension by corestriction. Any
field of definition also defines this degree-$sn$ class, giving the
lower bound. It suffices to consider finitely generated fields by the
symbol presentation. The field $\C(\Sym^n B)$ gives equality. Fewer
than $n$ symbols would give $\gamma_n(w)=0$.
\end{proof}

\subsection{The cyclic quotients and their connective lifts}

\begin{cor}\label{cor:symcyclic}
Take $X=X(p,r,m)$ of Theorem~\ref{main}, $s=2r$, $h=B(m,r)$ and
$Z_n=Z_n(X)$. Then Theorem~\ref{thm:symcriterion} applies for all
three choices of $E$. Each $Z_n$ with $n>0$ is unirational with
$\Br(Z_n)=0$ and is not retract rational. For $1\le j\le n$ put
\[
 c_{p,h}(j)=[z^j](1+z+\cdots+z^{p-1})^h .
\]
On every smooth projective stable model $Z'$ of $Z_n$,
\[
 \begin{gathered}
 \dim_{\F_p} L_p^{sj}(Z')\ge c_{p,h}(j),\qquad
 (\Z/p)^{c_{p,h}(j)}\subseteq J_p^{[sj]}(Z'),\\
 \dim_{\F_p}\operatorname{coker}\big(
 K_{sj-2}^{\alg}(Z';\Z/p)\longrightarrow
             (\KU/p)^{-(sj-2)}(Z')\big)
             \ \ge\ c_{p,h}(j).
 \end{gathered}
\]
In particular $d_{\LQ}^{\rm sb}(Z_n)\ge s\min(n,h(p-1))$.
\end{cor}
\begin{proof}
Use the $h$ corestrictions in Sections~\ref{sec:quotient}--\ref{sec:lifts}.
Set $B_0=(\PP^1_x\times\PP^1_y)^r$ and $B=B_0/C_m$. The compositum
of $\C(B_0)$ and $\C(X)$ in $\C(Y^r)$ is the latter field, since the
rotation group acts faithfully on $\C(B_0)$. Both rotation extensions
have degree $m$, so
\[
 \C(B_0)\otimes_{\C(B)}\C(X)=\C(Y^r).
\]
The symbols before corestriction are already over $\C(B_0)$. Base change
of corestriction gives simultaneous descent to $\C(B)$. For the second
hypothesis restrict a putative relation to $Y^{rn}$. The letters
restrict to independent traces in the tensor product of $r$ symbol
spaces. Their tensor words are independent by linear algebra.
Lemma~\ref{symbols} with $rn$ blocks, independent variables and the
same transcendental parameter $t$, injects this tensor product into
field cohomology. No Künneth assertion about function fields is needed.

The dominant map $X^n\dashrightarrow Z_n$ proves unirationality.
For any smooth projective $T/\C$ with torsion-free Picard group,
Liang--Liu--Zhang \cite[Theorem~4.5]{LLZ} give
\begin{equation}\label{eq:LLZ}
     \Br(T)\ \simeq\ \Br(Z_n(T))\qquad (n\ge1).
\end{equation}
Indeed, over $\C$ the map $\epsilon_T$ of their (2.3) is $0\to0$
and $\Br(\C)=0$. Simple connectivity of a smooth projective
unirational variety and Kummer give the Picard hypothesis here.
The positive-degree unramified classes obstruct retract rationality
by universal $\CH_0$-triviality \cite{Survey}.

For $1\le j\le n$ and $|\mathbf a|=j$ with every $a_i<p$, the
divided power multiplication rule gives
\[
 b_{\mathbf a,n}=\left(\prod_i a_i!\right)^{-1}
                      \prod_i w_{i,n}^{a_i}.
\]
The marked classes have global mod-$p$ connective lifts. The binary
pairing of Section~\ref{sec:lifts} with fixed parentheses lifts the
right hand side. Counting these independent classes and applying
Propositions~\ref{prop:stable} and~\ref{prop:detect} and
Theorem~\ref{thm:ql} proves the assertions. The coefficient is
positive in every weight from $0$ to $h(p-1)$.
\end{proof}

\begin{example}
For $X(2,2,3)$, $s=4$ and $h=2$. Thus
\[
 \dim_{\F_2} H^{4j}_{\rm nr}(F_{Z_n}/\C,\F_2)\ge j+1
                     \quad(1\le j\le n).
\]
With the two letters $u,v$ of Section~\ref{sec:quotient}, the three
degree-eight classes on $Z_2$ restrict to
$u\boxtimes u$, $u\boxtimes v+v\boxtimes u$, $v\boxtimes v$.
The middle one gives a connective lift and
$d_{\LQ}^{\rm sb}(Z_n)\ge8$ for all $n\ge2$.
The outer two involve genuine divided squares. We have not proved
that these have global connective lifts. In degree twelve the four
classes on $Z_3$ vanish after evaluation on $Z_2$ because the inputs
then descend to a field of transcendence degree eight. Here
$\dim Z_2=12$ alone would give no such vanishing.
\end{example}

\subsection{An additive invariant from the degrees of divided powers}

For a class $v$ of degree $s$ write
\[
 H(v)=\deg_z\Gamma_v(z)=\max\{a:\gamma_a(v)\ne0\}.
\]
This integer is the highest weight detected by the divided powers
of one class. In particular $H(0)=0$ and $H(v+w)\le H(v)+H(w)$. For $c\in\F_p^*$
one has $H(cv)=H(v)$, since $\gamma_a(cv)=c^a\gamma_a(v)$ by
multilinearity on the symbol entries. Evaluation on a smooth
subvariety cannot increase $H$ by \eqref{eq:gammares}.

\begin{lemma}\label{lem:mixed}
For field classes $x,y$ of positive degrees adding up to $s$,
$H(xy)\le p-1$. If $s=2$, then $H(xy)\le1$.
\end{lemma}
\begin{proof}
Write $x=\sum x_i$, $y=\sum y_k$ as sums of symbols. In the expansion
of $\gamma_a(xy)$ using the symbols $x_i y_k$, a repeated $i$ or $k$
forces zero by a common entry. Fix sets of $a$ indices on each side.
The choices left are bijections between the two sets. If both degrees
are even all $a!$ terms agree. If both are odd their signs, up to a
common sign, are those of the bijections, by graded commutativity.
Thus for $a\ge p$ the sum is zero in either case, including $p=2$.
For $s=2$ each of $x,y$ is a single Kummer class, so $xy$ is a
symbol and $H(xy)\le1$ for every $p$.
\end{proof}

For $j\ge p$, and also for every $j\ge2$ when $s=2$, define
\[
 U_{s,j}(T)=\operatorname{span}_{\F_p}
   \{v\in \mathcal W_s(T):H(v)<j\},\qquad
 b_{s,j}(T)=\dim_{\F_p}\big(\mathcal W_s(T)/U_{s,j}(T)\big),
\]
where taking a span is
essential since the condition $H(v)<j$ need not be additive.

\begin{prop}\label{prop:heightadd}
The integers $b_{s,j}$ are stable birational invariants, zero for
$sj>\dim T$. For smooth integral projective $S,T$,
\[
 b_{s,j}(S\times T)=b_{s,j}(S)+b_{s,j}(T).
\]
\end{prop}
\begin{proof}
Invariance follows from invariance of $\mathcal W_s$ and injectivity under
adjoining variables. The dimension bound follows from cohomological
dimension. Projection pullbacks give a map from the direct sum of
the two quotient spaces to the quotient for $S\times T$. By Künneth
on \emph{global} cohomology, the only other terms needed to generate
$\mathcal W_s(S\times T)$ are restrictions of external products of two
positive-degree classes. Each individual product belongs to $U_{s,j}$
by Lemma~\ref{lem:mixed}, using its sharper bound for $s=2$.
Thus the map is onto. Restriction to two
constant slices carries $U_{s,j}$ into the corresponding subspaces
and kills the opposite summands, giving a left inverse.
\end{proof}

Write $\mathbb L=[\mathbb A^1]$ in the Grothendieck ring of varieties
and $\mathrm{SB}$ for the monoid of stable birational types over $\C$.
The Larsen--Lunts isomorphism \cite[Proposition~2.7]{LL} and Proposition~\ref{prop:heightadd}
give a motivic measure, that is, a unital ring homomorphism
\begin{equation}\label{eq:symmeasure}
 \begin{split}
 \mu_{p,s}:K_0(\mathrm{Var}_{\C})&\longrightarrow
 K_0(\mathrm{Var}_{\C})/(\mathbb L)\simeq\Z[\mathrm{SB}]
 \longrightarrow \mathcal K_p:=\Q(q_p,q_{p+1},\ldots),\\
 [T]&\longmapsto\prod_{j\ge p}q_j^{\,b_{s,j}(T)}
 \qquad(T\text{ smooth integral projective}).
 \end{split}
\end{equation}
The $q_j$ are independent variables and each monomial has finite
support. In degree two we also have the refinement
\[
  \widehat\mu_{p,2}([T])=\prod_{j\ge2}q_j^{\,b_{2,j}(T)}
        \quad\text{in }\Q(q_2,q_3,\ldots).
\]
It agrees with $\mu_{2,2}$ at $p=2$. For odd $p$, setting
$q_2,\ldots,q_{p-1}$ equal to one on the polynomial image recovers
$\mu_{p,2}$. We apply the measures coefficientwise.

For singular symmetric powers we use Shein's resolution
theorem \cite[Corollary~2.15 and Section~4]{Shein}, which gives
\begin{equation}\label{eq:shein}
  [\Sym^n T]=[Z_n(T)]\quad\bmod\mathbb L
\end{equation}
for smooth integral projective $T$. Birationality by itself would
not justify this substitution for singular varieties.

\subsection{Transcendence after applying a motivic measure}

For a smooth integral projective $T$ write
\[
 Z(T,t)=\sum_{n\ge0}[\Sym^n T]t^n,\qquad
 Z_{\rm SB}(T,t)=\sum_{n\ge0}\langle Z_n(T)\rangle t^n
\]
for the Kapranov series and its reduction in $\Z[\mathrm{SB}][[t]]$.
Rationality over a ring means a quotient of polynomials with the
denominator invertible at zero \cite[Definition~3.1]{Shein}.
Pairwise distinct coefficients alone
would not rule out such a quotient.

\begin{samepage}
\begin{theorem}\label{thm:symtrans}
Let $s\ge2$ be even. Suppose there is one $u\in \mathcal W_s(T)$ for which
\[
 \prod_{i=1}^n\mathrm{pr}_i^*u\ne0\quad\text{in }H^{sn}(\C(T^n))
\]
for arbitrarily large $n$. Then $\mu_{p,s}Z(T,t)$ is transcendental
over $\mathcal K_p(t)$. In particular both $Z_{\rm SB}(T,t)$ and
$Z(T,t)$ are irrational. The $Z_n(T)$ have an infinite subsequence whose classes
are algebraically independent over $\Z$ modulo $\mathbb L$.
Their types are contained in no finitely generated submonoid of
$\mathrm{SB}$. For $s=2$ the refined series $\widehat\mu_{p,2}Z(T,t)$
is transcendental over $\Q(q_2,q_3,\ldots)(t)$ as well.
\end{theorem}
\end{samepage}
\begin{proof}
\emph{Detection on the ordered product.}
The hypothesis holds for every $n\ge1$. A vanishing for $n$ would
force the product to vanish for all larger numbers of factors by
pullback and multiplication. We claim that $H(A_{n,1}u)\ge n$.
Even without descent
to an $s$-dimensional base, the coefficient of $z^n$ in
$\prod_{i=1}^n\Gamma_{\mathrm{pr}_i^*u}(z)$ has a unique term using
every factor, namely the displayed product. To isolate it on
$T^n$, apply $\prod_{i=1}^n(1-e_i)$, where $e_i$ evaluates the $i$th
coordinate at a fixed point and pulls back again. Each summand is
a product of unramified classes on separate factors. By
\eqref{eq:gammares}, $e_i$ kills summands using that factor in
positive degree and fixes those omitting it. On these terms the
operators commute. The only surviving multi-index is $(1,\ldots,1)$.
This proves nonvanishing on the ordered product and hence downstairs.
Only the inputs must have global representatives.

\emph{A uniform bound in the input degree.}
Let $C_n$ be the space of unordered configurations of $n$ distinct
points of $T(\C)\setminus\{x_0\}$. This is a dense open in the
chosen resolution, so generic restriction factors through $H^s(C_n,\F_p)$.
We obtain
\begin{equation}\label{eq:symbound}
 \dim_{\F_p}\mathcal W_s(Z_n(T))\le M,\qquad
 M=\max_{1\le b\le 2s}\dim_{\F_p}H^s(C_b,\F_p).
\end{equation}
Indeed, the punctured manifold is connected of real dimension at
least two and is the interior of a compact manifold with boundary.
By Randal-Williams \cite[Theorem~A]{RW}, stabilization from $n$ to
$n+1$ induces integral homology isomorphisms in degrees $s,s-1$
for $n\ge2s$. Apply universal coefficients and use finite CW type
of each $C_n$. In particular the bound is independent of the output
degree of a divided power.

If $b_{s,j}(Z_n(T))=0$, a basis of $\mathcal W_s(Z_n(T))$ can be selected
from classes with $H<j$. Thus every element has $H\le M(j-1)$ by
subadditivity. It follows that
\begin{equation}\label{eq:symvariables}
 b_{s,j}(Z_n(T))>0\quad\text{when}\quad
      j\ge p,\quad n>M(j-1)
\end{equation}
for all $n\ge1$. Thus by \eqref{eq:shein} the coefficient of $t^n$
in $\mu_{p,s}Z(T,t)$ involves every $q_j$ with
$p\le j\le 1+\lfloor(n-1)/M\rfloor$. For $\widehat\mu_{p,2}$ the
same proof starts at $j=2$.

\emph{Transcendence.}
Let $f=\mu_{p,s}Z(T,t)$. If $f$ were algebraic
over $\mathcal K_p(t)$, its minimal polynomial would use only finitely
many $q_j$. For any other $j$, differentiate its equation coefficientwise
with respect to $q_j$, fixing $t$. Separability in characteristic zero
would give $\partial f/\partial q_j=0$. This contradicts
\eqref{eq:symvariables}. The same differentiation applies to
$\widehat\mu_{p,2}Z(T,t)$ when $s=2$. A rational expression over
either original ring would remain rational on applying the measure.
Successively select a coefficient involving a variable absent from
all those already chosen. Each selected monomial is transcendental
over the field generated by the preceding ones, proving algebraic
independence also before applying the measure. Finally a finite
list of stable types involves only finitely many variables under
the measure, as do all products of these types.
\end{proof}

For $X(p,r,m)$ one may take any nonzero linear combination of the
letters in Corollary~\ref{cor:symcyclic}. Together with that corollary
this completes the proof of Theorem~\ref{thm:symintro}. Thus even on these Brauer-trivial unirational varieties an infinite
subsequence of positive symmetric powers generates a free commutative
submonoid. At $p=2$ we now prove this for all positive sizes and every $r\ge2$.
The test only uses ordinary global images. The filtered
injection of Proposition~\ref{prop:markJ} and the comparison bounds
in Corollary~\ref{cor:symcyclic} are additional connective conclusions.

\newpage
\subsection{Marked transfer and algebraic independence at two}\label{subsec:marked-six}

We treat the sixfolds first and then pass to any number of blocks
in Theorem~\ref{thm:all-powers}. In both cases the key is to
determine all degree-four inputs to the divided powers. An ordering
of the points gives a cover of degree $n!$, so restriction to the
ordered product alone could miss classes modulo two. We account for
these classes on the configuration space.

\begin{sixthm}[Marked transfer in degree four]\label{thm:six-marked}
Let $T$ be a smooth projective integral unirational variety over $\C$,
of dimension $d\ge3$. Use $k=\F_2$ as coefficients and suppose
$\mathcal W_i(T)=0$ for $1\le i<4$. For every $n\ge1$ we have
\[
 \mathcal W_i(Z_n(T))=0\quad(1\le i<4),\qquad
 A_{n,1}\colon\mathcal W_4(T)\xrightarrow{\ \sim\ }\mathcal W_4(Z_n(T)).
\]
\end{sixthm}
\begin{proof}
For $n=1$ use birational invariance. Put $G=S_n$ and let $F_nT$
be the open set of ordered distinct points in $T^n$. Take a
resolution $Z=Z_n(T)$ unchanged on $F_nT/G$. Write
$H_G^*(B)=H^*(EG\times_G B;k)$ for Borel cohomology.
For $1\le s\le4$ a global representative on $Z$ gives a unique
class $a$ on the left by restriction to configurations and the maps
\[
 H_G^s(T^n)\xrightarrow{\ \sim\ }H_G^s(F_nT)
                          \simeq H^s(F_nT/G;k).
\]
Indeed the union of diagonals has real dimension at most $2dn-2d$.
Duality with supports in the compact manifold $T^n$ gives vanishing
of relative cohomology below degree $2d$. The relative Borel spectral
sequence gives the same vanishing equivariantly. Both $s$ and $s+1$
are below $2d$, even for $s=4$, $d=3$. The second isomorphism uses
the free action.

\emph{Remove the single-factor terms.}
For $s=4$ the ordinary restriction of $a$ to the fiber is invariant.
Its components in the $n$ copies of $H^4(T;k)$ therefore have a
common value $\alpha$. Let $G_1$ fix the first position and subtract
\[
                 \operatorname{tr}_{G_1}^{G}(\mathrm{pr}_1^*\alpha)
\]
from $a$. Here $\mathrm{pr}_1$ is defined on $EG\times_{G_1}T^n$,
and the transfer is for the covering of Borel spaces of degree $n$.
Its ordinary restriction is $\sum_i\mathrm{pr}_i^*\alpha$ by the
coset formula. Over configurations the cover marks one point. Its
generic value is $A_{n,1}$ of the generic value of $\alpha$ and has
a global representative by Section~\ref{subsec:evaluation}. Denote
the remainder by $a'$, putting $a'=a$ when $s<4$.

\emph{Restriction after shrinking.}
Choose a dense open $U\subset T$ such that $H^i(T;k)\to H^i(U;k)$
vanishes for $1\le i\le3$. This is possible by finite dimensionality
and the hypotheses on $\mathcal W_i$. We claim that
\[
 a'|_{U^n}\in\im\big(H^s(BG;k)\longrightarrow H_G^s(U^n)\big).
 \tag{*}
\]
Both proofs work on chains to rule out a shift to a different filtration piece.

Write $C_*$ for normalized singular chains over $k$ and
$P_*=C_*(EG;k)$ for the free right $kG$-resolution. For $B=T,U$
a chain model for the Borel construction on $B^n$ is
\[
 \operatorname{Tot}\big(P_*\otimes_{kG}C_*(B)^{\otimes n}\big).
\]
The natural shuffle equivalence is associative and symmetric
\cite[Section~0.4]{BergerFresse}, hence respects permutations.
For the product with $EG$, the shuffle is a quasi-isomorphism of
bounded-below complexes of free $kG$-modules, so it remains one
on coinvariants. Indeed its acyclic cone splits degree by degree
starting from the bottom. Chains of the free quotient are the
coinvariants by lifting simplices. Inside the model, tensoring
an equivariant quasi-isomorphism with $P_*$ over $kG$ and totalizing
preserves it by the first-quadrant filtration and freeness of each $P_i$.

\newpage
\emph{First proof of \textup{(*)}.}
For the inclusion $i:U\hookrightarrow T$, choose a section of cycles
on $U$ and a chain projection to homology on $T$, both inducing the
identity in homology. These choices exist over $k$. With zero
differentials on homology the composite
\[
 H_*(U)\longrightarrow C_*(U)\xrightarrow{C_*(i)} C_*(T)
                         \longrightarrow H_*(T)
\]
is exactly $H_*(i)$. Take the $n$th tensor power of each map.
The end maps are equivariant quasi-isomorphisms and still give
isomorphisms in homology in the Borel model. The composite is
$H_*(i)^{\otimes n}$. To see what this gives on cohomology, put
$D_B^q=(H^*(B;k)^{\otimes n})^q$, the part of total tensor degree $q$.
With homology in place of chains, the only differential in the
model is the resolution differential. Dualizing over $k$ gives
\[
  \bigoplus_{q=0}^{s} H^{s-q}\big(G;D_B^q\big)
\]
in degree $s$, since the homology of $B$ is finite dimensional.
The composite above therefore computes restriction separately
in each internal degree by
\[
 H^{s-q}(G;D_T^q)\longrightarrow H^{s-q}(G;D_U^q),
 \qquad\text{induced by }(i^*)^{\otimes n}.
\]
No simultaneous natural choice of splittings is required.

For $0<q<4$ the coefficient map is zero. At $q=s$ the projection
is ordinary restriction to the fiber with values in $(D_B^s)^G$.
Indeed, inserting a vertex of $EG$ evaluates resolution degree zero
and kills every positive resolution degree. The chosen end maps
induce the identity on the ordinary homology of the fiber. Thus
for $q=s=4$ the projection of $a'$ contains only mixed terms, and
each has a factor of degree one, two or three. These too restrict
to zero. The $q=0$ term is pulled back from $BG$ since both chain
maps preserve the augmentation. This proves \textup{(*)}.

\emph{Independent proof of \textup{(*)} by relative cocycles.}
Fix a basis $(e_{qj})_j$ of $H_q(T;k)$ and cocycles $\varphi_{qj}$
dual to it. For $1\le q\le3$ take them in $C^q(T,U;k)$ by exactness of
\[
 H^q(T,U;k)\longrightarrow H^q(T;k)\xrightarrow{i^*}H^q(U;k).
\]
In degree zero use the constant one. Define
\[
 r_q:C_q(T)\longrightarrow H_q(T;k),\qquad
 r_q(c)=\sum_j\varphi_{qj}(c)e_{qj}.
\]
Every $r_q$ kills boundaries and sends a cycle to its class. Together
these maps give an augmentation-preserving chain quasi-isomorphism
to homology with zero differential. The relative representatives give
the stronger identity
\[
                  r_q C_q(i)=0\qquad(1\le q\le3)
\]
on \emph{all} chains in these degrees.

Use $r^{\otimes n}$ to represent $a'$ by a cochain on the Borel model
with $H_*(T)^{\otimes n}$ in the second factor. Pullback to $U$ is
then precomposition in that factor with $(r C_*(i))^{\otimes n}$.
Every tensor of positive degree below four has a factor killed
by this map. In degree four this holds for every mixed tensor.
When $s=4$, the degree-four part of the cochain has resolution
degree zero and is precisely the invariant functional given by
fiber restriction. It vanishes on the single-factor summands by
the subtraction defining $a'$. Thus only the augmentation term
can remain. This proves \textup{(*)} without choosing any splitting
on $U$.

\newpage
\emph{Eliminate the remaining base term.}
Write $c\in H^s(BG;k)$ for the class in \textup{(*)}.
Its value on the ordering torsor over $F_nU/G$ agrees generically
with the remainder, so this value has a global representative on $Z$.
Choose a dominant rational parametrization $\mathbb A^d\dashrightarrow T$.
Pull back the remainder along the induced dominant rational map from
$\Sym^n\mathbb A^d$. It vanishes generically by
Section~\ref{subsec:evaluation}, since $\Sym^n\mathbb A^d$ is
rational. Indeed, on the locus of distinct first coordinates use the
monic polynomial of those coordinates and the $d-1$ interpolation
polynomials of degree $<n$ for the remaining coordinates.

On the open where all images are defined, distinct and in $U$, the
map on ordered tuples identifies the source ordering torsor with
the pullback of the target torsor. It is equivariant and bijective
on every set of orderings. Thus $c$ evaluates to zero generically
on $E/G$, where $E=(\mathbb A^d)^n$ with its permutation action.
To carry this vanishing back, consider
\[
 F_nU/G\ \longleftarrow\ (F_nU\times E)/G\ \longrightarrow\ E/G .
\]
Over the free open of $E$ the two pulled-back torsors are both the
diagonal torsor. The left projection is the vector bundle associated
to the linear representation $E$. Hence its field extension is purely
transcendental and restriction is injective by specialization.
Removing the nonfree locus does not change this field. It follows
that $c$ evaluates to zero generically on $F_nU/G$. All evaluations
use classifying maps on free opens before passing to the direct limit.
We need no vanishing of $c$ in $H^s(BG;k)$ itself.

This proves the lower-degree vanishing and surjectivity in degree
four. If $A_{n,1}u=0$, its pullback $\sum_i\mathrm{pr}_i^*u$ vanishes
generically on $T^n$. Choose a global representative of $u$ and a
dense open on which the sum vanishes. A slice with one free factor
through a complex point of that open meets it densely. Constant
terms vanish in positive degree and the free term gives $u=0$.
\end{proof}

\begin{sixthm}[All products of symmetric powers of a sixfold]\label{thm:six-heights}
Fix an odd $m\ge3$, put $h=m-1$ and take $X=X(2,2,m)$.
Write $Z_n=Z_n(X)$. For every $n\ge1$ we have
\[
 L_2^4(Z_n)=\mathcal W_4(Z_n)=A_{n,1}\mathcal W_4(X)
                  \simeq\F_2^h .
\]
Every nonzero element of this space has height $n$. For
$P=\prod_{i=1}^b Z_{n_i}$ with $n_i\ge1$, the complete distribution is
\[
 \boxed{\displaystyle
 \Phi_P(z):=\sum_{v\in\mathcal W_4(P)}z^{H(v)}
      =\prod_{i=1}^b\bigl(1+(2^h-1)z^{n_i}\bigr).}
\]
The stable birational type of $P$ determines the multiset of the
$n_i$. The classes $[\Sym^n X]$, $n\ge1$, are algebraically
independent over $\Z$ in $K_0(\mathrm{Var}_{\C})/(\mathbb L)$.
\end{sixthm}
\begin{proof}
Lemma~\ref{lem:six-ordinary} verifies the vanishing hypotheses of
Theorem~\ref{thm:six-marked}. All the degree-four classes on $X$
in this generic image have global mod-two connective lifts. The
marked correspondence preserves such lifts, giving the first formula.

Let $v=A_{n,1}u$ with $0\ne u\in\mathcal W_4(X)$. The letters in
Corollary~\ref{cor:symcyclic} span this entire input space by
Lemma~\ref{lem:six-ordinary}. They descend to one four-dimensional
base $B$. As in Theorem~\ref{thm:symcriterion}, the marked cover is
pulled back from the corresponding cover on the locus of distinct
images in $B$. Thus $v$ descends to $\C(\Sym^n B)$, of cohomological
dimension $4n$, and $H(v)\le n$. On $X^n$ the divided-power addition
formula gives
\[
                \gamma_n(v)|_{\C(X^n)}=u^{\boxtimes n}.
\]
Indeed $\gamma_j(u)=0$ for $j>1$ by descent to $B$, leaving one
contribution using every position once. The result is nonzero
by the independence of the words in \eqref{eq:symwords} and
Corollary~\ref{cor:symcyclic}. This proves equality without dividing
by $n!$.

\emph{Products.}
Each $Z_{n_i}$ has zero $\mathcal W_j$ for $1\le j<4$. In the Künneth
decomposition of global cohomology every mixed summand in degree
four therefore vanishes on a product of dense opens. The remaining
summands give an isomorphism
\[
 \bigoplus_{i=1}^b\mathcal W_4(Z_{n_i})
 \xrightarrow{\ \sim\ }\mathcal W_4(P),\qquad
 (v_i)_i\longmapsto\sum_i\mathrm{pr}_i^*v_i .
\]
Injectivity follows by restricting a vanishing relation to slices
through a point of the open on which it holds.

If $v$ has nonzero components exactly in $I$, the addition rule
bounds $H(v)$ by $\sum_{i\in I}n_i$. In that weight the only term is
the product of the top divided powers. Pull it to the ordered product
of the selected blocks. The result is the image of the tensor
$\bigotimes_{i\in I}u_i^{\otimes n_i}$ for the corresponding nonzero
inputs $u_i$. This tensor is nonzero over a field and the word map is
injective by Lemma~\ref{symbols} on $2\sum_{i\in I}n_i$ blocks as in
Corollary~\ref{cor:symcyclic}. The unused factors preserve nonvanishing
by constant slices. Writing $\operatorname{supp}(v)=\{i:v_i\ne0\}$, we obtain
\[
 H(v)=\sum_{i\in\operatorname{supp}(v)}n_i,\qquad
 \#\{v:\operatorname{supp}(v)=I\}=(2^h-1)^{|I|}.
\]
The empty support contributes the constant term since $H(0)=0$.
Summing over all subsets proves the polynomial formula.

\emph{Recovery of the sizes.}
The polynomial is a stable birational invariant by invariance of
$\mathcal W_4$, naturality of divided powers and injectivity under
adjoining variables. Its smallest positive exponent gives the least
size, and the coefficient divided by $2^h-1$ gives its multiplicity.
Cancel these factors and repeat. Distinct monomials, including the
empty product, give distinct basis elements of $\Z[\mathrm{SB}]$.
Apply the Larsen--Lunts isomorphism and \eqref{eq:shein} to obtain
the asserted algebraic independence.
\end{proof}

\paragraph{Exact value of the motivic measure.}
For $2\le j\le n$ only zero has height $<j$ in $\mathcal W_4(Z_n)$.
For $j>n$ every class does. Hence \eqref{eq:symmeasure} gives
\[
 \mu_{2,4}([Z_n])=\prod_{j=2}^{n}q_j^{\,h},\qquad
 \mu_{2,4}Z(X,t)=1+\sum_{n\ge1}\left(\prod_{j=2}^{n}q_j^{\,h}\right)t^n .
\]
The first product is empty for $n=1$. The distribution $\Phi_P$
retains the multiplicity of size one lost by this measure.
The equality for $L_2^4$ concerns the inputs to the operations.
The existence of global connective lifts for the divided squares
in degree eight remains open.

\smallskip
The geometric conclusions above and the Fano results of
Section~\ref{sec:fano} are independent of the finite algebra
in Appendices~\ref{app:words}--\ref{app:sections}.
The computation for two products of the same dimension appears in
Example~\ref{ex:six-heights}. Appendix~\ref{app:words} gives a second
test using the divided square. The reconstruction from graded
multiplication alone is Theorem~\ref{thm:six-reconstruction}.

\clearpage
\pdfbookmark[2]{Algebraic independence for arbitrary r at the prime two}{hbAllPowers}
\subsubsection*{Algebraic independence for any number of blocks at two}
We now prove Theorem~\ref{thm:all-powers-intro}. The new feature is
that degree four can come from several different pairs of blocks.
A single pair still has a base of dimension four. We use these pairs
separately, first to detect a class and then to span the input space.

\begin{sixthm}[Recovery of all sizes at two]\label{thm:all-powers}
Fix $r\ge2$ and odd $m\ge3$. Put $X=X(2,r,m)$,
$Z_n=Z_n(X)$ and $h=\binom r2(m-1)$. For $n\ge1$ we have
\[
 L_2^4(Z_n)=\mathcal W_4(Z_n)=A_{n,1}\mathcal W_4(X)
                 \simeq\F_2^h .
\]
For $P=\prod_{i=1}^b Z_{n_i}$ with $n_i\ge1$,
\[
 \boxed{\begin{aligned}
 \dim_{\F_2}\mathcal W_4(P)&=h b,\\
 b_{4,j}(P)&=h\,\#\{i:n_i\ge j\}\qquad(j\ge2).
 \end{aligned}}
\]
The stable birational type of $P$ determines the multiset of the
$n_i$. Consequently the classes $[\Sym^n X]$ for $n\ge1$ are
algebraically independent over $\Z$ modulo $\mathbb L$.
\end{sixthm}

\begin{proof}
\emph{The pair subspaces.}
Write $S=Y^r$ and $V=\mathcal W_2(Y)$. By Theorem~\ref{thm:two-filtration},
$\mathcal W_i(X)=0$ for $1\le i<4$, and restriction identifies
\[
 \mathcal W_4(X)\ \simeq\
 \bigoplus_{\substack{I\subseteq\{1,\ldots,r\}\\ |I|=2}}
       (V^{\otimes 2})^{C_m}_I .
\]
The subscript records the two active positions on $S$. Each summand
has dimension $B(m,2)=m-1$. Indeed the equivariant projection
$S\to Y^I$ induces a dominant rational map from $X$ to the
two-block quotient $X_I$. The pullback of $\mathcal W_4(X_I)$
restricts to precisely the indicated summand by the same theorem
for two blocks. Write $u=\sum_I u_I$ accordingly.
Every $u_I$ descends to the field of
$B_I=((\PP^1_x\times\PP^1_y)^I)/C_m$ by
Corollary~\ref{cor:symcyclic} for two blocks. This assertion concerns
one pair at a time.

The variety $X$ is unirational of dimension $3r$. Hence
Theorem~\ref{thm:six-marked} applies. It identifies $\mathcal W_4(Z_n)$
with $\mathcal W_4(X)$ by marking one point, and the lower positive
images on $Z_n$ vanish. The lifts on $X$ from
Theorem~\ref{thm:two-filtration} pass through the marked correspondence
as in Theorem~\ref{thm:six-heights}. This proves the assertion about
$L_2^4(Z_n)$.

\emph{A lower bound for every nonzero input.}
Let $u\ne0$ and choose $I$ with $u_I\ne0$. Let
$v\in\mathcal W_4(Y^I)$ be the nonzero tensor for that pair, so
$u_I|_S=\mathrm{pr}_I^*v$. On $S^n$ the marked class $A_{n,1}u$
restricts to the sum of the $n$ copies of $u|_S$. In each copy,
fix complex points in the positions outside $I$. This gives a
closed embedding $\iota:(Y^I)^n\hookrightarrow S^n$. For every
other pair at least one of its two positive-degree factors is
evaluated at a complex point. It therefore contributes zero, giving
\[
 \iota^*\big((A_{n,1}u)|_{S^n}\big)=
     \sum_{c=1}^n\mathrm{pr}_c^*v
      \quad\text{in }\mathcal W_4((Y^I)^n).
\]
Here $\iota^*$ denotes evaluation at the generic point of the slice.

\newpage
The slice need not dominate $S^n$. The input on $S^n$ has a global
representative and its divided
powers are unramified. The \hyperref[par:regularflag]{regular flag
argument} and \eqref{eq:gammares} show that evaluation at the generic
point of the slice commutes with divided powers. Since $v$ comes
from a field of transcendence degree four, $\gamma_a(v)=0$ for $a>1$.
Consequently the restriction of $\gamma_n(A_{n,1}u)$ to $S^n$ evaluates to
\[
 \gamma_n\left(\sum_{c=1}^n\mathrm{pr}_c^*v\right)
   =\prod_{c=1}^n\mathrm{pr}_c^*v
   =v^{\boxtimes n}\ne0 .
\]
Indeed $v^{\otimes n}$ is nonzero and Lemma~\ref{symbols} on $2n$
blocks injects the tensor space into field cohomology. Thus
$H(A_{n,1}u)\ge n$. This implication needs no injectivity of
restriction along the ordering cover.

\emph{An upper bound on a spanning set.}
For an input $u_I$ supported on a single pair, the marked class
$A_{n,1}u_I$ descends to $\C(\Sym^n B_I)$. To see this, restrict to
the open where the map to $B_I$ is defined and the $n$ images are
distinct. Marking one of the points is then equivalent to marking
one of their images, so the two traces agree by base change.
This field has cohomological dimension $4n$. Thus every nonzero
single-pair input has marked height exactly $n$.

Recall that $U_{4,j}$ is the \emph{span} of the classes of height
$<j$. For $2\le j\le n$ the lower bound shows that this span is zero.
For $j>n$ it contains all the marked pair subspaces, so it is the
whole input space. In particular
\[
 b_{4,j}(Z_n)=
 \begin{cases}h&2\le j\le n,\\0&j>n.\end{cases}
\]
This includes $n=1$, when the first range is empty.

\emph{Products and recovery.}
Proposition~\ref{prop:heightadd} gives the formula for $b_{4,j}(P)$.
In degree four the mixed terms in global Künneth vanish generically
because the lower positive images vanish on each factor. Constant
slices separate the pullbacks of the remaining terms, giving the
dimension formula. Set $c_1=\dim_{\F_2}\mathcal W_4(P)/h$ and
$c_j=b_{4,j}(P)/h$ for $j\ge2$. The multiplicity of size $j$ is
$c_j-c_{j+1}$. These are stable birational invariants. Conversely
equal multisets give birational products by permutation of the factors.

Every monomial in the positive symmetric powers, including the empty
product, therefore gives a distinct basis element in $\Z[\mathrm{SB}]$.
Apply \cite[Proposition~2.7]{LL} and \eqref{eq:shein} to obtain algebraic
independence and complete the proof of Theorem~\ref{thm:all-powers-intro}.
\end{proof}

\paragraph{Recovering factors of size one.}
For example, if $(c_1,c_2,c_3,c_4,c_5)=(4,3,1,1,0)$, successive
differences give one factor of size one, two of size two and one
of size four. The numbers $c_j$ for $j\ge2$ alone would miss the
first factor.

\paragraph{Why one must take the span.}
Take $r=4$ and nonzero inputs $u_{12}$ and $u_{34}$ on disjoint
pairs. Each has height one, whereas
\[
 \gamma_2(u_{12}+u_{34})=u_{12}u_{34}\ne0
\]
by restriction to $Y^4$ and Lemma~\ref{symbols}. The sum has height
two by subadditivity. Thus even on $Z_1$ the classes of height $<2$
need not form a subspace. Nevertheless the formula
$\mu_{2,4}([Z_n])=\prod_{j=2}^n q_j^{\,h}$ holds for every $r\ge2$
by \eqref{eq:symmeasure}.

\clearpage
\pdfbookmark[2]{The pair subspaces by ordinary cohomology and transfer}{hbOrdinaryPairInput}
\phantomsection\label{par:ordinary-pair-input}
\subsubsection*{The pair subspaces by ordinary cohomology and transfer}

The recovery of the sizes in Theorem~\ref{thm:all-powers} can be
proved independently of the calculation of the periodic image in
Theorem~\ref{thm:two-filtration}. We give a direct proof of the
ordinary cohomology assertions used at the start of the argument.

\begin{proof}[Independent proof of the ordinary input to Theorem~\ref{thm:all-powers}]
Put $k=\F_2$, $S=Y^r$ and $G=C_m$. By the one-block calculation
in Lemma~\ref{lem:six-ordinary}, the only nonzero positive image on
$Y$ is $V=\mathcal W_2(Y)=k^m/k\mathbf1$. Apply Künneth over $k$
to \emph{global} classes on $S$. An external product with a factor
zero on a dense open vanishes generically. Thus $\mathcal W_1(S)$
and $\mathcal W_3(S)$ vanish, and the natural maps
\[
 \bigoplus_{i=1}^r V_i\longrightarrow\mathcal W_2(S),\qquad
 \bigoplus_{i<j}V_i\otimes_k V_j\longrightarrow\mathcal W_4(S)
\]
are onto, where $V_i$ denotes the copy in position $i$.

Both maps are injective. For a relation among pairs, choose a dense
open on which the relation between global representatives vanishes.
Fix a pair $I=\{i,j\}$ and freeze all other coordinates at those of
a complex point of this open. On the resulting slice the relation
holds on a dense open of $Y^I$. Every other pair has a positive-degree
factor evaluated at a point. The remaining tensor is zero by
Lemma~\ref{symbols} for two blocks. The same slice argument with one
free position proves the degree-two assertion.

For $1\le s\le4$ restriction gives an isomorphism
\[
        \mathcal W_s(X)\xrightarrow{\ \sim\ }\mathcal W_s(S)^G .
\]
Indeed corestriction after restriction acts by $m$, which is odd.
Conversely take an invariant \emph{generic} value $v$ upstairs and
any global representative. Resolve $S\dashrightarrow X$, pull the
representative to the resolution and push it forward in ordinary
cohomology. On the finite étale open this is trace, whose restriction
back has value $\sum_{g\in G}g^*v=mv=v$. No invariance of the
representative is required.

Over $\overline k$ each nontrivial character occurs once in $V$.
Hence $V^G=0$, and pairing each character with its inverse gives
$\dim_k(V_i\otimes_k V_j)^G=m-1$. Consequently
\[
 \mathcal W_s(X)=0\quad(1\le s<4),\qquad
 \mathcal W_4(X)\simeq\bigoplus_{i<j}(V_i\otimes_k V_j)^G .
\]
Let $X_I$ be a smooth projective model of $Y^I/G$. The projection
$S\to Y^I$ is equivariant, so it induces $X\dashrightarrow X_I$.
Restriction to $S$ takes the pullback of $\mathcal W_4(X_I)$ to
the pullback of $\mathcal W_4(Y^I)^G$, by the same calculation for
two blocks. This is precisely the summand for $I$.
\end{proof}

Each pair subspace is thus spanned by traces of two-block symbols.
Before transfer these symbols are defined on the product of the two base surfaces.
Trace base change as in Corollary~\ref{cor:symcyclic} therefore gives
descent to $\C(B_I)$ separately for each pair. Theorem~\ref{thm:six-marked}
and the slice argument above give height at least $n$ for every
nonzero marked input. Inputs from a single pair span, and each such
input has marked height at most $n$ by descent to $\C(\Sym^n B_I)$.
This gives the same dimension and threshold formulas, hence recovery
and algebraic independence.

For the additional equality $L_2^4(Z_n)=\mathcal W_4(Z_n)$,
lift the two-block traces by Lemma~\ref{lem:global-lifts}, pull back
to $X$ and apply the marked transfer. These lifts suffice without
computing the full filtration of $J_2$.

\clearpage
\pdfbookmark[2]{Detecting the lower bound on a repeated pair of blocks}{hbRepeatedPair}
\phantomsection\label{par:repeated-pair}
\subsubsection*{Detecting the lower bound on a repeated pair of blocks}

The lower bound in Theorem~\ref{thm:all-powers} can be read from
one component of a divided power. We first expand in the field of
the ordered product. We then use ordinary cohomology to separate
the supports of the terms in that expansion.

\begin{proof}[Proof of the lower bound by supports]
Keep $S=Y^r$ and $V=\mathcal W_2(Y)$. For $0\ne u\in\mathcal W_4(X)$
write
\[
  u|_S=\sum_{|J|=2}\mathrm{pr}_J^*v_J,\qquad
  v_J\in\bigotimes_{i\in J}V_i .
\]
Choose $I$ with $v_I\ne0$. Index the blocks of $S^n$ by $(c,i)$,
where $1\le c\le n$ and $1\le i\le r$. Write $w$ for the restriction
of $A_{n,1}u$ to $\C(S^n)$. Over ordered distinct points the
marked cover splits into $n$ copies, one for each possible mark.
Thus, writing $\mathrm{pr}_c:S^n\to S$ for projection, we have
\[
 w=\sum_{c=1}^n\mathrm{pr}_c^*(u|_S).
\]
We claim that
the component of $\gamma_n(w)$ supported on
$T=\{1,\ldots,n\}\times I$ is
\[
                 \boxed{\quad \big(\gamma_n(w)\big)_T
                              =v_I^{\otimes n}.\quad}
\]

Choose a basis of $V$ from the symbols in Lemma~\ref{block}.
Expand each $v_J$ in the product basis. This writes $w$ as a sum
of degree-four symbols, each using two blocks in one copy of $S$.
In the product formula for $\Gamma_w$ a selection of $n$ symbols
contributes zero if two use the same block. Their two letters in
that block multiply in $H^4(\C(Y),\F_2)=0$, since $\dim Y=3$.
Thus every surviving term uses exactly $2n$ blocks.

To justify taking a component, group the products by their sets of
$2n$ blocks. Each product has a global ordinary representative, by
taking products of the Kummer lifts of its letters. In any relation
between these sums, choose a dense open on which the relation of
representatives vanishes. Fix all coordinates outside one support
at the corresponding coordinates of a complex point of this open.
The slice meets the open densely and kills every other support.
Lemma~\ref{symbols} on the $2n$ free blocks detects the remaining
tensor. This proves that the indicated components are well defined.

On $T$ each copy has just two available blocks, so a surviving
selection must use the pair $I$ once in every copy. More explicitly, write
$v_I=\sum_\alpha b_\alpha z_\alpha$ in the basis of two-block
symbols. For a prescribed word $(\alpha_1,\ldots,\alpha_n)$
the coefficient on $T$ is
\[
 [z_{\alpha_1}\otimes\cdots\otimes z_{\alpha_n}]
       \big(\gamma_n(w)\big)_T=\prod_{c=1}^n b_{\alpha_c}.
\]
Indeed the positions specify a unique selection in the product
formula, even for a word with repeated letters. There is no
factorial multiplier. Repeating any letter with nonzero coefficient
proves nonvanishing. By naturality
$\gamma_n(A_{n,1}u)\ne0$, hence $H(A_{n,1}u)\ge n$.
\end{proof}

The slices here act on global products after the expansion.
This proof needs neither specialization of divided powers along
the slice nor injectivity of restriction to the ordering cover.

\paragraph{The connective lifts.}
For clarity, the pullback of a lift used in the
\hyperref[par:ordinary-pair-input]{ordinary argument} can be made
on a resolution $X\xleftarrow{p}\widetilde X\xrightarrow{q}X_I$
of the projection to the two-block quotient. For a lift $B$ of
a trace on $X_I$, use $p_!q^*B$ on $X$. Since $p$ is birational,
this has the required edge on the open where $p$ is an isomorphism.
The marked transfer of Section~\ref{subsec:evaluation} then gives
the lift on $Z_n$.

\clearpage
\pdfbookmark[2]{Exact height on the ordered product of the blocks}{hbOrderedHeight}
\subsubsection*{An independent height calculation on the ordered product}

The \hyperref[par:repeated-pair]{preceding proof} uses one pair in each copy.
Keeping track of all the positions gives the exact height after
restriction and another proof of the lower bound in Theorem~\ref{thm:all-powers}.

\begin{sixprop}[Height after ordering and passage to the blocks]
\label{prop:ordered-height}
Let $X=X(2,r,m)$, $r\ge2$, $m\ge3$ odd, and $S=Y^r$. For $n\ge1$
let $\rho_n$ denote restriction along
$S^n\dashrightarrow X^n\dashrightarrow Z_n(X)$.
For every $u\in\mathcal W_4(X)$,
\[
 \boxed{\quad H(A_{n,1}u)\ \ge\ H(\rho_n A_{n,1}u)=nH(u).\quad}
\]
If $u$ is a sum of $e$ nonzero pair components whose supports
are pairwise disjoint, then $H(u)=e$ and $H(A_{n,1}u)=ne$.
\end{sixprop}
\begin{proof}
Write $x=u|_S$. Since $[\C(S):\C(X)]=m$ is odd, restriction is
injective on mod-two field cohomology. It commutes with each
$\gamma_d$, so $H(x)=H(u)$.

\emph{The support of a divided power.}
Choose a basis of $V=\mathcal W_2(Y)$ among the field symbols
of Lemma~\ref{block}. By the pair decomposition, $x$ is a sum
of degree-four symbols $x_\alpha$, each a product of two basis
letters in distinct positions. Expand
$\Gamma_x(z)=\prod_\alpha(1+x_\alpha z)$. If two selected terms
use the same position, their product contains a degree-four class
from $\C(Y)$ and is zero since $\dim Y=3$. Thus a surviving term
of weight $d$ uses precisely $2d$ positions. In particular for $d>0$
\[
 \gamma_d(x)\ \in\
    \bigoplus_{\substack{I\subseteq\{1,\ldots,r\}\\|I|=2d}}
         V^{\otimes 2d}_I\ \subseteq\ \mathcal W_{4d}(S).
\]
Here the direct sum embeds in the field by the ordinary calculation
in Theorem~\ref{thm:two-filtration}. This calculation takes place
after pullback and requires no global connective lift of a divided power.

\emph{The highest coefficient.}
Suppose $t=H(x)>0$. Choose a support $I$ on which $\gamma_t(x)$
has nonzero component $v$. In $S^n$ the component of
$\gamma_t(x)^{\boxtimes n}$ on the union of the $n$ copies of $I$
is $v^{\otimes n}$. The union specifies the support in every copy,
so no other choice contributes to this component. The tensor is
nonzero, and the same direct sum on $Y^{rn}$ detects it by
Lemma~\ref{symbols} and separation of the supports.

On $S^n$ the marked input is the sum of the $n$ copies of $x$. Hence
\[
 \Gamma_{\rho_n A_{n,1}u}(z)=
      \prod_{c=1}^n\Gamma_{\mathrm{pr}_c^*x}(z).
\]
The term of degree $nt$ is the nonzero external product just computed,
and higher terms vanish. The case $t=0$ means $u=0$. Naturality gives
the inequality, with no injectivity assumption on the ordering cover.

For disjoint pairs, each component has height one and their product
is nonzero by the tensor test on $2e$ blocks. Thus $H(u)=e$.
The marked components each have height $n$ by the four-dimensional
descent in Theorem~\ref{thm:all-powers}. Subadditivity gives the
matching upper bound $ne$.
\end{proof}

\newpage
\pdfbookmark[2]{The complete four-block height distribution at m=3}{hbFourHeight}
\subsubsection*{The full height distribution on four blocks at rotation order three}
In particular two disjoint pairs give height $2n$ on every $Z_n(X)$
when $r=4$, whereas one pair gives height $n$. We can count all
heights on $X$ itself for the smallest odd rotation order.

\begin{sixexample}[Four blocks]\label{ex:four-height}
For $X=X(2,4,3)$ one has
\[
 \boxed{\displaystyle
     \sum_{u\in\mathcal W_4(X)} z^{H(u)}=1+369z+3726z^2.}
\]
\end{sixexample}
\begin{proof}
The six pair subspaces have dimension two each, so there are
$2^{12}=4096$ inputs. By Proposition~\ref{prop:ordered-height}
their heights can be read on $S=Y^4$ and are at most two.

\emph{Coordinates on a pair.}
Extend the coefficient vector space $V$ from $\F_2$ to $\F_4$.
Choose an eigenvector $e_+$ for one nontrivial character of $C_3$
and let $e_-$ be its coefficient Frobenius conjugate. On the pair
$i,j$ the invariant tensors defined over $\F_2$ are exactly
\[
 z_{ij} e_+^{(i)}\otimes e_-^{(j)}
       +z_{ji} e_-^{(i)}\otimes e_+^{(j)},\qquad
 z_{ij}\in\F_4,\quad z_{ji}=z_{ij}^2 .
\]
Indeed the two indicated basis tensors are exchanged by Frobenius.
The edge $ij$ is present when $z_{ij}\ne0$.

\emph{Testing the divided square.}
Over $\F_2$ each pair component has divided square zero.
The addition formula and the support calculation leave only products
from disjoint pairs. We now read the coefficients of this ordinary
tensor over $\F_4$. For distinct $i,j,k,l$ the coefficient with plus
signs at $i,j$ and minus signs at $k,l$ is
\[
                       z_{ik}z_{jl}+z_{il}z_{jk}.
\]
The two terms correspond to the two matchings across the partition.
Reversing the partition squares the coefficient. Thus the divided
square vanishes exactly when the three tests, one for each unordered
partition into two pairs, vanish.

\emph{Counting the zeroes.}
If the support has no disjoint edges, all tests vanish. Its edges
form the empty set, a single edge, two adjacent edges, a three-edge
star or a triangle. There are four stars and four triangles.
With three possible labels per nonzero edge this gives
\[
             1+6\cdot3+12\cdot3^2+8\cdot3^3=343
\]
inputs. If a disjoint pair occurs and the tests vanish, the two
partitions across which it is a matching force both other matchings
to be present. Hence all six edges occur.

In the latter case replace $z_{ij}$ by $d_i d_j^{-1}z_{ij}$ with
$d_i\in\F_4^\times$. The two terms in each test acquire the same
factor, and $d_i^3=1$ preserves the Frobenius condition. Fix $d_1=1$.
There is a unique normalization $z_{12}=z_{13}=z_{14}=1$.
The tests now give
\[
       z_{23}=z_{24},\qquad z_{32}=z_{34},\qquad z_{42}=z_{43}.
\]
Putting $b=z_{23}$ gives $b^2=b$, so $b=1$. All normalized labels
are therefore one. Undoing the normalization gives $3^3=27$ inputs.
Of the $343+27=370$ with zero divided square, one is zero and
$369$ have height one. The remaining $4096-370=3726$ have height two.
\end{proof}

\clearpage
\pdfbookmark[2]{A common base for all degree-four inputs}{hbCommonBase}
\subsubsection*{A common base for the marked classes}

For a single pair, descent to a four-dimensional base gave the upper
bound in Theorem~\ref{thm:all-powers}. For a sum of many pairs there
is a second option. We can retain all the base coordinates at once
and use the diagonal rotation only once.

\begin{sixprop}[Two bounds for the marked height]
\label{prop:marked-range}
Let $X=X(2,r,m)$, $r\ge2$ and $m\ge3$ odd. For every
$u\in\mathcal W_4(X)$ and $n\ge1$,
\[
 \boxed{\quad nH(u)\ \le\ H(A_{n,1}u)\
                  \le\ \left\lfloor\frac{rn}{2}\right\rfloor .\quad}
\]
If $r$ is even and $H(u)=r/2$, the marked height is exactly $rn/2$.
\end{sixprop}
\begin{proof}
The lower bound is Proposition~\ref{prop:ordered-height}.
Put
\[
 B_0=(\PP^1_x\times\PP^1_y)^r,\quad B=B_0/C_m,\quad
 B_I=((\PP^1_x\times\PP^1_y)^I)/C_m \quad (|I|=2).
\]
The projection to each pair is equivariant. It gives a dominant map
$B\dashrightarrow B_I$ compatible with $X\dashrightarrow B$ and the
pair projections used in Theorem~\ref{thm:all-powers}.
Write $u=\sum_I u_I$. For each $I$ choose a field class on $B_I$
pulling back to $u_I$. Pull all these classes to $\C(B)$ and add
them. The resulting class $v\in H^4(\C(B);\F_2)$ pulls back to $u$.
No global extension of $v$ on a compactification of $B$ is needed.

An unordered collection of $n$ points of $X$ with distinct images
in $B$ has exactly one point over each of those images. Hence
marking one point of the collection is equivalent to marking one
image. More formally, on the dense configuration open where the map
is defined and the images are distinct, the cover marking one point
is the pullback of the corresponding finite étale cover on the base.
Base change for corestriction shows that $A_{n,1}u$ is pulled back
from the marked transfer of $v$ over $\C(\Sym^n B)$.

This field has transcendence degree $2rn$ over $\C$.
The divided power of index $d$ has degree $4d$, so it vanishes on
the base for $4d>2rn$. Its pullback vanishes as well. This gives
the stated upper bound and the equality when the bounds coincide.
\end{proof}

\paragraph{All maximal-height inputs on four blocks.}
For $X=X(2,4,3)$, Example~\ref{ex:four-height} gives $3726$ inputs of
height two. Every one of them has marked height $2n$ on $Z_n(X)$,
regardless of how many pair components occur. For the other $369$
nonzero inputs the bounds are $n\le H(A_{n,1}u)\le 2n$.
For a single nonzero pair the height is exactly $n$.

This separates two questions. The height distribution on $X$ counts
individual inputs. The invariant in Theorem~\ref{thm:all-powers}
uses the span of inputs below a threshold. Its calculation only
requires a spanning set of marked classes of height $n$.

\newpage
\pdfbookmark[2]{Classification of inputs of height one}{hbHeightOne}
\subsubsection*{Classification of all inputs of height one}

On the product $Y^r$ write the restriction of $u\in\mathcal W_4(X)$
as a sum of invariant pair tensors. Draw a graph on the $r$ positions
with edge $ij$ when the corresponding tensor is nonzero. Its label
is that tensor. A star consists of edges through one common vertex.
A clique on a set of vertices contains every edge between them.
In describing a graph we allow additional isolated vertices.

\begin{sixthm}[Height one for every rotation order]\label{thm:height-one}
Let $X=X(2,r,m)$, $r\ge2$, $m\ge3$ odd, and $0\ne u\in\mathcal W_4(X)$.
Then $H(u)=1$ if and only if $\gamma_2(u)=0$.
These equivalent conditions hold precisely in the following cases.
\begin{enumerate}
\item The graph is a single edge, a star with at least two edges,
or a triangle. The nonzero invariant labels are arbitrary.
\item One has $3\mid m$ and the graph is a clique on $s\ge4$ vertices.
In each position choose the same eigenvector over $\F_4$ for a fixed
character of order three and its Frobenius conjugate for the inverse
character. Only this pair of characters occurs. In the notation of
Example~\ref{ex:four-height}, the oriented coefficients have the form
\[
                   z_{ij}=d_i/d_j,\qquad d_i\in\F_4^\times .
\]
The $d_i$ are determined up to common multiplication.
\end{enumerate}
\end{sixthm}
\begin{proof}
By odd-degree restriction we may test all divided powers on $Y^r$.
Height one implies zero divided square. Conversely, suppose the
square vanishes. By the support calculation in
Proposition~\ref{prop:ordered-height}, its component on any four
vertices is the sum of the three matching products on those vertices.
These components vanish separately.

If no two edges are disjoint, the graph has the first form. Indeed,
given two edges through a vertex, an edge avoiding that vertex must
join their other ends. Once this happens there is a triangle and
every further edge would miss one of its sides. In this case every
product contributing to a higher divided power repeats a position,
so all such powers are zero.

\emph{The restriction on characters.}
Suppose two disjoint edges occur. Over $\overline{\F}_2$ the
representation $V$ contains each nontrivial character of $C_m$
exactly once. On an edge only ordered pairs $(\chi,\chi^{-1})$
can occur. Choose a nonzero character term on each of the two edges.
If their unordered inverse pairs were different, the resulting
fourfold basis word could come from just one matching. Its nonzero
coefficient would contradict vanishing of the square. Varying both
choices shows that the two edges use the same single inverse pair.

This pair is stable under coefficient Frobenius, which sends $\chi$
to $\chi^2$. The alternative $\chi^2=\chi$ would give the trivial
character. Hence $\chi^2=\chi^{-1}$ and $\chi$ has order three.
The two eigenvalues belong to $\F_4$, so we may choose conjugate
eigenvectors over $\F_4$. Both orientations occur with conjugate
nonzero coefficients. This applies to each edge having a disjoint
partner. Since $C_m$ is cyclic there is only one inverse pair of
order three.

\newpage
\emph{The shape of the graph.}
Both other matchings on the four vertices are forced by the two
tests in which the chosen matching occurs, exactly as in
Example~\ref{ex:four-height}. The four vertices form a clique.
Take a maximal clique containing them. An edge from a new vertex
to a vertex of the clique can be paired with any edge of the clique
avoiding the latter vertex. The resulting four-vertex cliques join
the new vertex to every vertex in the old clique, contradicting
maximality. An edge entirely outside would first pair with an edge
inside, forcing an edge between the two sets. Thus every other
vertex is isolated.

\emph{The labels and the higher divided powers.}
Choose a vertex $o$ of the clique. Scale the oriented coefficients
by $c_i/c_j$ with $c_o=1$ and $c_i=z_{oi}$ for $i\ne o$.
Then every coefficient out of $o$ is one. On each quadruple
containing $o$ the normalized tests of Example~\ref{ex:four-height}
force the remaining labels to be one. Undoing this normalization
gives $d_i=c_i^{-1}$ and $z_{ij}=d_i/d_j$. The ratios determine
the $d_i$ up to a common factor.

Conversely, for these labels expand $\gamma_d$ over $\F_2$ as a sum
over matchings of $d$ edges, then read the tensor over $\F_4$.
Every word on $2d$ positions has $d$ plus signs and $d$ minus signs
if it occurs. For plus set $P$ and minus set $N$, each matching
between the sets contributes the same coefficient
$\prod_{i\in P}d_i/\prod_{j\in N}d_j$. There are $d!$ bijections.
For $d\ge2$ the sum is zero in characteristic two. Thus all higher
powers vanish.
\end{proof}

\begin{sixprop}[The number of inputs of height one]\label{prop:height-one-count}
Put $L=2^{m-1}-1$. The number of height-one classes in
$\mathcal W_4(X(2,r,m))$ is
\[
 \boxed{\begin{aligned}
 N_1(r,m)={}&\binom r2L+
 r\big((1+L)^{r-1}-1-(r-1)L\big)+\binom r3L^3\\
 &+\mathbf 1_{3\mid m}\sum_{s=4}^r\binom rs\,3^{s-1}.
 \end{aligned}}
\]
\end{sixprop}
\begin{proof}
Each pair space has dimension $m-1$, giving $L$ nonzero choices.
The first term counts single edges. For a star choose its unique
center, allow any label including zero on each incident edge,
and remove the empty and single-edge cases. A triangle has three
independent nonzero labels. Finally choose the $s$ vertices of a
clique and fix one $d_i=1$ to remove the common factor. The other
$s-1$ values each have three choices. Theorem~\ref{thm:height-one}
makes the cases disjoint and exhaustive.
\end{proof}

For $r=4$ the formula reduces to
$6L+12L^2+8L^3+27\mathbf 1_{3\mid m}$. At $m=3$ this gives
$18+108+216+27=369$. The last term accounts for precisely the
complete graphs in Example~\ref{ex:four-height}.

\paragraph{What follows from the divided square alone.}
There is a second proof of the implication from $\gamma_2(u)=0$
to vanishing of every higher divided power. Let $v$ be any class
of degree at least two in mod-two field cohomology over $\C$.
Since $-1$ is a square, the composition and product formulas of
Vial \cite[Proposition~2.2(2) and Properties~2.3(5),(3)]{Vial}
give, for $d\ge1$,
\[
 \begin{aligned}
 \gamma_d(\gamma_2(v))
   &=\frac{(2d)!}{2^d d!}\,\gamma_{2d}(v)=\gamma_{2d}(v),\\
 v\,\gamma_{2d}(v)&=(2d+1)\gamma_{2d+1}(v)=\gamma_{2d+1}(v).
 \end{aligned}
\]
The first integer counts pairings of $2d$ indices and equals
$1\cdot3\cdots(2d-1)$. Both coefficients are odd before reduction.
Thus the even powers vanish if $\gamma_2(v)=0$, and the second
identity gives the odd powers of index at least three. For the
inputs on $X$, Proposition~\ref{prop:matching-recurrence} below
will allow us to start at \emph{any} vanishing index.

\clearpage
\pdfbookmark[2]{A height bound from the connected components}{hbComponentBound}
\subsubsection*{A height bound from the connected components}

The common base in Proposition~\ref{prop:marked-range} remembers
two coordinates for every vertex. When the support graph is
disconnected, we can descend the contributions of its components
separately. This removes unused coordinates and allows us to round
down once for each component.

\begin{sixprop}[The component bound]\label{prop:height-components}
Let $X=X(2,r,m)$, $r\ge2$ and $m\ge3$ odd. For
$u\in\mathcal W_4(X)$ let $C_1,\ldots,C_b$ be the connected components
of its support graph that contain an edge, and put $s_i=|C_i|$.
For every $n\ge1$,
\[
 \boxed{\quad nH(u)\ \le\ H(A_{n,1}u)\
          \le\ \sum_{i=1}^{b}\left\lfloor\frac{ns_i}{2}\right\rfloor
          \le\left\lfloor\frac{nr}{2}\right\rfloor .\quad}
\]
The sum is zero for the empty graph.
\end{sixprop}
\begin{proof}
Write $u^{(i)}=\sum_{I\subseteq C_i,\ |I|=2}u_I$ for the sum of
the pair components on $C_i$. Each pair belongs to just one component,
so $u=\sum_i u^{(i)}$, omitting zero pairs. For each $i$ use the base
\[
           B_{C_i}=\left(\prod_{\ell\in C_i}
                    (\PP^1_x\times\PP^1_y)_\ell\right)/C_m .
\]
Projection to these positions and then to any pair in $C_i$ commutes
with the rotation. The antecedents on the pair bases therefore pull
back and add to a class on $\C(B_{C_i})$ restricting to $u^{(i)}$.
On the dense open of configurations with distinct images in $B_{C_i}$,
the marked cover is pulled back from the corresponding cover of the base.
As in Proposition~\ref{prop:marked-range}, $A_{n,1}u^{(i)}$ descends
to $\C(\Sym^n B_{C_i})$, of transcendence degree $2ns_i$.
Its height is at most $\lfloor ns_i/2\rfloor$.

The transfer $A_{n,1}$ is additive. The divided-power addition
formula gives subadditivity of height, so summing the component
bounds proves the middle inequality. The last follows from
$\sum_i s_i\le r$. Proposition~\ref{prop:ordered-height} gives the
first inequality, including $u=0$.
\end{proof}

\paragraph{The effect of rounding.}
Let $s=\sum_i s_i$ and let $o$ be the number of components with
odd $s_i$. The new upper bound is $ns/2$ for even $n$ and
$(ns-o)/2$ for odd $n$. In particular, two disjoint triangles on
six vertices give $3n-1$ for odd $n$, even though all six vertices
are used. With $e$ disjoint edges the upper bound is $ne$ for
every $n$, agreeing with Proposition~\ref{prop:ordered-height}.

The lower bound uses the height of the whole input. To see directly
how its divided powers depend on the graph, we next compute each
support component by a recurrence.

\newpage
\pdfbookmark[2]{The matching recurrence and absence of gaps}{hbMatchingRecurrence}
\subsubsection*{A matching recurrence for the divided powers}

Keep $X$ and $u$ as above. Write $x=u|_{Y^r}$ and let $V_i$ denote
the copy of $V=\mathcal W_2(Y)$ at vertex $i$. For a pair $\{i,j\}$
write $T_{ij}$ for its tensor, with $T_{ij}=0$ if the edge is absent.
We always place tensor factors in increasing vertex order, so
reversing the names $i,j$ exchanges their slots. For a set $I$ of
$2d$ vertices let $T_I$ be the component of $\gamma_d(x)$ in
$\bigotimes_{i\in I}V_i$ given by Proposition~\ref{prop:ordered-height}.
Put $T_\varnothing=1$.

\begin{sixprop}[Matching recurrence and absence of gaps]
\label{prop:matching-recurrence}
For every nonempty even set $I$ and any $i\in I$,
\[
 \boxed{\qquad T_I=\sum_{j\in I\setminus\{i\}}
                 T_{ij}\otimes T_{I\setminus\{i,j\}} .\qquad}
\]
For these inputs, if $\gamma_d(u)=0$ for some $d\ge1$, then
$\gamma_e(u)=0$ for every $e\ge d$. Equivalently, the positive
indices with nonzero divided power are precisely $1,\ldots,H(u)$.
\end{sixprop}
\begin{proof}
Work first over $\F_2$. Each nonzero pair component has height one
by Proposition~\ref{prop:ordered-height} for a single edge.
Consequently
\[
           \Gamma_x(z)=\prod_{i<j}(1+T_{ij}z),
\]
where the tensors are read as ordinary classes over $\C(Y^r)$.
Any product with two edges meeting a vertex is zero. Indeed,
expanding both edge labels into simple tensors produces at that
vertex a class in $H^4(\C(Y);\F_2)=0$.

Thus a term on $I$ consists of disjoint edges covering each vertex
of $I$ exactly once, that is, a perfect matching of $I$. Each matching
occurs once, without an ordering of its edges. For a fixed $i$,
partition the matchings according to the unique vertex $j$ paired
with $i$. The remaining edges form an arbitrary matching covering
$I\setminus\{i,j\}$. This proves the formula.

Odd-degree restriction detects each $\gamma_d(u)$. By the direct sum
over supports in Theorem~\ref{thm:two-filtration} and the tensor
injection in Lemma~\ref{symbols}, its vanishing is equivalent to
$T_I=0$ for every $I$ of size $2d$. The recurrence then gives zero
on every set of size $2d+2$. Induction proves the assertion, with
automatic vanishing for $2d>r$.
\end{proof}

For $u\ne0$ this gives a second proof that $H(u)=1$ precisely when
$\gamma_2(u)=0$. The entire test consists of the equations
\[
            T_{ij}\otimes T_{k\ell}
           +T_{ik}\otimes T_{j\ell}
           +T_{i\ell}\otimes T_{jk}=0
\]
on four distinct vertices, with the slot convention above.
In particular, the implication for higher powers comes from the
support decomposition and does not require division by a factorial.

\newpage
\pdfbookmark[2]{Height as the maximum rank of an alternating matrix}{hbRankHeight}
\subsubsection*{Computing height by alternating matrices}

Choose one covector $a_i\in V_i^*$ at each vertex. Evaluating the
edge labels gives the alternating matrix $M(a)$ over $\F_2$ with
zero diagonal and
\[
              M(a)_{ij}=M(a)_{ji}=T_{ij}(a_i,a_j)
                      \qquad(i<j).
\]
We may vary the covectors independently, using the same $a_i$
on every edge at vertex $i$.

\begin{sixthm}[Height and matrix rank]\label{thm:height-rank}
For $X=X(2,r,m)$, $r\ge2$ and $m\ge3$ odd, and
$u\in\mathcal W_4(X)$, one has
\[
       \boxed{\qquad H(u)=\tfrac12\max_{a_i\in V_i^*}\rk M(a).\qquad}
\]
The maximum is unchanged if at each vertex the choices are restricted
to any fixed basis of $V_i^*$. For the components of
Proposition~\ref{prop:height-components} one has
\[
                    H(u)=\sum_{i=1}^{b}H(u^{(i)}).
\]
\end{sixthm}
\begin{proof}
For an even set $I$ write $M(a)_I$ for the principal submatrix on $I$.
The matching expansion of Proposition~\ref{prop:matching-recurrence}
gives
\[
              \det M(a)_I=\bigl(T_I((a_i)_{i\in I})\bigr)^2 .
\]
Indeed a fixed point in the determinant expansion gives zero.
If a permutation has cycles longer than two, reverse the one
containing the least vertex in such cycles. The two terms agree
by symmetry and cancel in characteristic two. Each remaining
permutation contributes the square of a matching product.
Summing gives the displayed square. A tensor is nonzero precisely
when some tuple of dual basis vectors detects it.

An alternating matrix of rank $2t$ has nonsingular principal
submatrices of all even orders through $2t$. To see this, pivot on
a nonzero off-diagonal entry. The two indices give an invertible
alternating block. Simultaneous row and column elimination leaves
an alternating Schur complement of rank two less. By the block
determinant formula, adjoining the pivot pair to a nonsingular
principal submatrix of the complement gives one in the original
matrix. Induction from the empty minor proves the assertion and
evenness of the rank.

By the support decomposition and odd-degree restriction,
$\gamma_d(u)\ne0$ exactly when some $T_I$ with $|I|=2d$ is
nonzero. A detecting tuple on $I$ extends to the other vertices
by arbitrary basis choices. The two calculations therefore give
$\gamma_d(u)\ne0$ exactly when some $M(a)$ has rank at least $2d$. This proves the formula and again gives absence of gaps.
Ordering the vertices by components makes $M(a)$ block diagonal.
The choices in different blocks are independent, so the maximum
of the rank equals the sum of the separate maxima. Isolated vertices
give zero rows and columns.
\end{proof}

\newpage
\pdfbookmark[2]{Generic rank and simultaneous detection of all indices}{hbGenericRank}
\subsubsection*{Generic rank and simultaneous detection}

\begin{proof}[Second proof of Theorem~\ref{thm:height-rank}]
Let $B$ be the alternating form on $\F_2^r$ with matrix $M(a)$.
On the quotient by its radical the induced form is nondegenerate.
The images of the coordinate vectors span the quotient. Choose a
basis among them, with index set $I$. Its Gram matrix $M(a)_I$ is
nonsingular of order $\rk M(a)$. This order is even, since a
nondegenerate alternating form splits off planes by taking a vector
and a partner pairing to one.

Write $p_I(a)=T_I((a_i)_{i\in I})$. The determinant identity gives
$p_I(a)\ne0$, so $\rk M(a)\le 2H(u)$. Conversely take a nonzero
$T_I$ with $|I|=2H(u)$. It has a nonzero coordinate in the tensor
basis dual to any chosen bases of the $V_i^*$. The corresponding
covectors, extended by arbitrary basis choices off $I$, give a
nonsingular minor of this order. This includes $u=0$ by the empty
minor convention. For distinct components the matching sums factor
on disjoint positions. The product of top nonzero tensors on those
positions is nonzero, while a higher index would exceed the height
of some component. This gives additivity as well.
\end{proof}

Choose a basis $b_{i1},\ldots,b_{i,m-1}$ of each $V_i^*$.
For independent indeterminates $\mathbf t=(t_{i\ell})$ put
$K=\F_2(\mathbf t)$ and $a_i(\mathbf t)=\sum_\ell t_{i\ell}b_{i\ell}$.
Write $M(\mathbf t)$ for the resulting matrix over $K$.

\begin{sixthm}[Generic rank and simultaneous detection]\label{thm:generic-rank}
Under the hypotheses of Theorem~\ref{thm:height-rank},
\[
          \boxed{\qquad 2H(u)=\rk_K M(\mathbf t).\qquad}
\]
For every tuple $a$ maximizing $\rk M(a)$ over $\F_2$ there are nested sets
$\varnothing=I_0\subset I_1\subset\cdots\subset I_{H(u)}$ with
$|I_d|=2d$ and $p_{I_d}(a)\ne0$ for every $d$. In particular a
single tuple from the prescribed bases detects all nonzero indices.
\end{sixthm}
\begin{proof}
In $p_I(a(\mathbf t))$ each tensor coordinate is the coefficient of
a distinct monomial $\prod_{i\in I}t_{i,\ell_i}$. Thus the polynomial
is nonzero precisely when $T_I\ne0$. The determinant identity and
the radical argument over $K$ give the formula.

For a maximizing tuple choose a nonsingular principal minor of full
rank as above. If $I$ is its nonempty index set, fix $i\in I$.
By Proposition~\ref{prop:matching-recurrence},
\[
  0\ne p_I(a)=\sum_{j\in I\setminus\{i\}}M(a)_{ij}\,
                              p_{I\setminus\{i,j\}}(a).
\]
One summand is nonzero. Delete its two vertices and repeat, keeping
the covectors fixed throughout. For $u=0$ the empty set alone
gives the assertion.
\end{proof}

\paragraph{Cancellation on a complete graph.}
Take $m=3$ and label every pair on six vertices by the same
nonzero alternating form on $V^*$. If $J$ is its matrix and
$A$ has the six covectors as columns, then $M(a)=A^t J A$.
Its maximum rank is two, attained by taking two independent
columns. The height is therefore one. Keeping just three disjoint
edges instead gives three independent blocks of rank two for a
suitable tuple, hence height three.

\newpage
\pdfbookmark[2]{One variable and the limits of simultaneous detection}{hbOneVariableRank}
\subsubsection*{Computing the generic rank in one variable}

The matrix of Theorem~\ref{thm:generic-rank} uses one indeterminate
for each basis covector at each vertex. To compute its rank we need
only distinguish the coordinates of a tensor on a \emph{fixed}
support. This can be done with a single indeterminate.

\begin{sixprop}[One-variable rank formula]\label{prop:one-variable-rank}
Under the hypotheses of Theorem~\ref{thm:height-rank}, put $b=m-1$.
At vertex $i$, numbered from $1$ to $r$, choose any basis
$b_{i1},\ldots,b_{ib}$ of $V_i^*$. For an indeterminate $z$ set
\[
 a_i(z)=\sum_{\ell=0}^{b-1}z^{\ell b^{i-1}}b_{i,\ell+1}.
\]
Then
\[
 \boxed{\quad \rk_{\F_2(z)} M(a(z))
        =\rk_{\F_2(\mathbf t)} M(\mathbf t)=2H(u).\quad}
\]
\end{sixprop}
\begin{proof}
For each even support $I$, multilinearity gives
\[
 p_I(a(z))=
 \sum_{(\ell_i)\in\{0,\ldots,b-1\}^I}
   T_I\big((b_{i,\ell_i+1})_{i\in I}\big)
       z^{\sum_{i\in I}\ell_i b^{i-1}} .
\]
Since $b\ge2$, the base-$b$ digits recover every $\ell_i$, using
zero digits outside $I$. Thus $p_I(a(z))$ is nonzero precisely when
$T_I$ is nonzero. This also covers $I=\varnothing$, with value one.
The principal determinant on $I$ is $p_I(a(z))^2$. Over $\F_2(z)$
the quotient by the radical again supplies a nonsingular principal
submatrix of full rank. The largest possible order is therefore
$2H(u)$, as in Theorem~\ref{thm:generic-rank}.
\end{proof}

The matching polynomials have degree at most $b^r-1$. For even $r$
this bound is attained on $r/2$ disjoint nonzero edges by choosing
the last basis covectors to detect each edge. Thus reducing the
number of variables may give high degrees.

\begin{sixexample}[Which supports can one tuple detect?]\label{ex:simultaneous-supports}
Return to the complete graph on six vertices with $m=3$.
The common label $J$ is invariant under rotation, since
$g^tJg=(\det g)J=J$ for every $g\in\GL_2(\F_2)$.
All fifteen pair tensors are nonzero. For two binary covectors the
pairing $a_i^tJa_j$ is nonzero exactly when they are independent.
A tuple detecting every pair would therefore require six distinct
nonzero vectors in $\F_2^2$, which has only three.

Theorem~\ref{thm:generic-rank} gives one nested family of witnesses,
one support for each nonzero index. In the example the sole positive
index is one, and any tuple containing two independent columns
detects it. The example rules out simultaneous detection of all
nonzero supports by a single binary tuple.
\end{sixexample}

\newpage
\pdfbookmark[2]{Principal ranks, sharp degrees and binary specialization}{hbPrincipalRanks}
\subsubsection*{Principal ranks and the degree of the substitution}

Keep the bases and the substitution of
Proposition~\ref{prop:one-variable-rank}. For a vertex set $J$,
write $M_J$ for the principal submatrix on $J$.

\begin{sixprop}[All principal ranks and sharp degrees]\label{prop:principal-ranks}
For every $J\subseteq\{1,\ldots,r\}$,
\[
 \rk_{\F_2(z)} M(a(z))_J
 =\rk_{\F_2(\mathbf t)} M(\mathbf t)_J
 =\max\{|I|: I\subseteq J,\ |I|\text{ even},\ T_I\ne0\}.
\]
For $|I|=2d$ and $T_I\ne0$ one has
\[
 \boxed{\quad \deg_z p_I(a(z))
   \le (b-1)\sum_{i\in I}b^{i-1}\le b^r-b^{r-2d}.\quad}
\]
The final bound is sharp for each $0\le d\le\lfloor r/2\rfloor$.
\end{sixprop}
\begin{proof}
For each even $I\subseteq J$ the two principal determinants on $I$
are squares of the respective matching polynomials. By the distinct
monomials in Theorem~\ref{thm:generic-rank} and the distinct
exponents in Proposition~\ref{prop:one-variable-rank}, both are
nonzero exactly when $T_I\ne0$. Taking the largest such order
computes the rank on $J$ by the radical argument, including the
empty minor. Collisions of exponents on different supports do not
affect this test.

Each active digit is at most $b-1$. The sum is largest on the last
$2d$ vertices, giving the displayed geometric sum. Pair those
vertices by $d$ disjoint nonzero invariant edges, leaving all other
labels zero. Such labels exist by the pair decomposition in the
proof of Theorem~\ref{thm:all-powers}. Choose the last basis
covectors on each edge to detect its label. Only one matching
contributes, so the coefficient with all active digits $b-1$ is one.
For $d=0$ use $p_\varnothing=1$.
\end{proof}
Thus the sharp uniform degree bound is $b^r-1$ for even $r$ and
$b^r-b$ for odd $r$. The nonzero principal determinants have twice
the degrees of the corresponding matching polynomials.

\begin{sixprop}[Binary detection on six vertices]\label{prop:binary-detection}
In Example~\ref{ex:simultaneous-supports} a binary tuple detects at
most twelve pairs. Exactly $90$ ordered tuples attain twelve.
With the same ordered basis at each vertex both binary specializations
of the one-variable matrix have rank zero, although its rank over
$\F_2(z)$ is two.
\end{sixprop}
\begin{proof}
Let $n_1,n_2,n_3$ count the three nonzero covectors and put
$s=n_1+n_2+n_3\le6$. Distinct nonzero columns give precisely the
detected pairs. Their number is
$\sum_{i<j}n_i n_j=(s^2-\sum_i n_i^2)/2\le s^2/3\le12$.
Equality requires two copies of each, giving $6!/(2!)^3=90$ tuples.

With the same ordered basis at every vertex the columns are
$(1,z^{2^{i-1}})^t$. For $i\ne j$ their pairing is
\[
                z^{2^{i-1}}+z^{2^{j-1}}\ne0\quad\text{in }\F_2[z].
\]
At either $z=0$ or $z=1$ all columns coincide and every pairing vanishes.
The generic rank is two by Proposition~\ref{prop:one-variable-rank}.
\end{proof}

\newpage
\pdfbookmark[2]{A binary proof of the height-one classification}{hbBinaryHeight}
\phantomsection\label{par:binary-height}
\subsubsection*{A proof of the classification over the binary field}

\begin{proof}[Independent proof of Theorem~\ref{thm:height-one}]
We work over $k=\F_2$. By Proposition~\ref{prop:matching-recurrence}
it suffices to classify the nonempty graphs satisfying the four-vertex
equations. If no two edges are disjoint, these equations are automatic.
The graph is a single edge, a star or a triangle, since an edge
avoiding the center of two adjacent edges must join their other ends.

\emph{The rank test.}
Suppose $T_{12}$ and $T_{34}$ are nonzero. Regard each tensor as a
bilinear form on the two dual vertex spaces. For all $a,b,c,d\in V^*$
we have
\[
 T_{12}(a,b)T_{34}(c,d)+T_{13}(a,c)T_{24}(b,d)
                         +T_{14}(a,d)T_{23}(b,c)=0 .
\]
Fix $c,d$ such that $T_{34}(c,d)=1$. This expresses $T_{12}$ as
a sum of two forms of rank at most one. A nonzero invariant tensor
cannot have rank one. Its image under contraction would be a stable
line in $V$, fixed over $k$, whereas $V^{C_m}=0$. Thus $T_{12}$ has
rank two, and both other products are necessary. All six edges occur.

Every disjoint pair therefore gives a clique on four vertices.
Take a maximal clique containing the first four. An edge from an
outside vertex to the clique, paired with edges avoiding its endpoint
inside, forces the new vertex to join every vertex of the clique.
An edge entirely outside gives such a connection when paired with
an inside edge. Both contradict maximality. Thus only isolated
vertices remain outside, and every edge has a disjoint partner.

\emph{The unique plane.}
Let $g$ generate $C_m$. Each contraction image of a nonzero edge
is a stable plane. Since $|\GL_2(k)|=6$, the restriction of $g$
has odd order dividing three. It cannot be the identity.
Identify $V$ with the sum-zero subspace of the permutation module,
using oddness of $m$. The permutation $g^3$ has $\gcd(m,3)$ cycles
of odd length, so $\dim V^{g^3}=\gcd(m,3)-1$. Hence $3\mid m$
and all these planes equal $U=V^{g^3}$. Both contraction images
lie in $U$, so every label belongs to $U\otimes U$.

Restriction $V^*\to U^*$ is surjective, and a label in $U\otimes U$
depends only on the two restrictions. Thus in each equation we
may choose the covectors in $U^*$ independently at all vertices.

\emph{Normalization.}
On $U^*$ let $\Omega$ be the unique nonzero alternating form.
It is invariant. The nonzero invariant forms are
$\Omega(a,g^e b)$, $e=0,1,2$, where $g$ acts on the dual.
Indeed, relative to $\Omega$ they correspond to invertible maps
commuting with $g$. Such a map is determined by the image of one
nonzero vector, since that vector and its translate form a basis.
The three powers of $g$ realize all possibilities.

Apply independent powers at the vertices to make all edges out of
vertex 1 equal to $\Omega$. This preserves the tensor equations.
On any quadruple containing vertex 1, nondegeneracy in $a$ gives
\[
            bT_{34}(c,d)+cT_{24}(b,d)+dT_{23}(b,c)=0 .
\]
Set $b=c\ne0$ and choose $d$ independent. Then $T_{23}(b,b)=0$.
Permuting the three vertices shows all their forms equal $\Omega$.
Conversely, equal alternating forms satisfy the equation by the
two-dimensional determinant identity. Undoing the vertex powers
therefore gives exactly the desired labels. In the conjugate basis
of Theorem~\ref{thm:height-one}, $\Omega$ has both oriented
coefficients one. The vertex powers scale the two orientations by
reciprocal factors, giving precisely $z_{ij}=d_i/d_j$.
\end{proof}

\clearpage
\subsection{Iteration and the obstruction to a global lift}\label{subsec:iteration}
\begin{samepage}
\begin{cor}[Iteration]\label{cor:symiterate}
Under the hypotheses of Theorem~\ref{thm:symcriterion}, start with
$T$ and take successive positive symmetric powers in any order,
passing to a smooth projective model at each step. If the sizes are
$n_1,\ldots,n_a$ and $N=\prod_i n_i$, the resulting model $P$ has
\[
 \dim_{\F_p} H^{sN}_{\rm nr}(\C(P)/\C,\F_p)\ge
       \binom{N+h-1}{N},\qquad
 \operatorname{essdim}_{\CH_0}P\ge sN .
\]
If, in addition,
\[
 \operatorname{span}_{\F_p}\{u_1,\ldots,u_h\}
                  \cap \mathcal W_s(T)\ne 0 ,
\]
then $\mu_{p,s}Z(P,t)$ is transcendental over $\mathcal K_p(t)$.
This additional hypothesis is automatic for $E=\mathcal W_s$ and
$E=L_p^s$.
\end{cor}
\end{samepage}
\begin{proof}
Grouping and then forgetting the groups gives dominant generically
finite rational maps $T^N\dashrightarrow P\dashrightarrow\Sym^N T$.
Pull the marked classes to $P$. The products of divided powers
remain independent since they are independent after further pullback
to $T^N$ by \eqref{eq:symwords}. The same zero-cycle pairing gives
the bound on support.

For the transcendence assertion, choose a nonzero class $u$ in the
indicated intersection. Taking words of length one in
Theorem~\ref{thm:symcriterion} shows that $u_1,\ldots,u_h$ are
independent. Choose a new basis of their span with first letter $u$.
All the new letters descend to the same field. In length $b$ the
change of basis on the words is the $b$th tensor power of the
change of basis on the letters, hence invertible. In particular
$u^{\boxtimes b}\ne0$ for every $b\ge1$.

In this basis $w_{1,N}=A_{N,1}u$ has a global mod-$p$ representative
by the marked transfer of Section~\ref{subsec:evaluation}.
The pullback of $w_{1,N}$ belongs to $\mathcal W_s(P)$.
On $b$ separate copies its external product pulls back to $T^{Nb}$
as the product of $b$ sums, each over its own group of $N$ positions.
Freeze all but one position per group at constant points to recover
the nonzero external product on $T^b$. Apply Theorem~\ref{thm:symtrans}.
\end{proof}

\smallskip\noindent
\emph{A direct check on words.}
If $u=\sum_i\lambda_i u_i$ and $\lambda_k\ne0$, the coefficient
of the word $(k,\ldots,k)$ in $u^{\boxtimes b}$ is $\lambda_k^b\ne0$.
Independence of the ordered words gives the same nonvanishing
without a change of basis.

\smallskip\noindent
\emph{Why the additional hypothesis enters only the last assertion.}
The two lower bounds use unramified classes and hold for all three
choices of $E$. Theorem~\ref{thm:symtrans} requires an input in
$\mathcal W_s(P)$. For $E=V_s$ one can test the additional hypothesis
by asking whether the
\hyperref[par:ordinary-lift]{map $\delta$} has a nonzero kernel on the
span of the letters.

In fact, for any $u\in V_s(T)$ let $v$ be the pullback of $A_{N,1}u$
to $P$. Then
\[
                  v\in\mathcal W_s(P)
           \quad\Longleftrightarrow\quad u\in\mathcal W_s(T).
\]
The reverse implication was used in the proof. For the forward
implication, pull $v$ back to $T^N$. Its value there is
$\sum_{i=1}^N\mathrm{pr}_i^*u$. Evaluate on a slice with one free
coordinate, fixing the other coordinates at complex points.
By the evaluation argument of Section~\ref{subsec:evaluation} on the smooth
ordered product, the result belongs to $\mathcal W_s(T)$ and
equals $u$, since $s>0$. Thus iteration cannot supply a missing
global mod-$p$ representative for this particular marked class.

The letters in Corollary~\ref{cor:symcyclic} already belong to
$L_p^s(T)\subseteq\mathcal W_s(T)$. For the Brauer classes used
below, Kummer theory gives the required global representatives
in degree two.

\newpage
\phantomsection\label{par:obstruction-transfer}
\paragraph{The injection on obstruction quotients.}
Let $s\ge4$ be even. For any $T$ of positive dimension form $P$
and $N$ by the iteration of Corollary~\ref{cor:symiterate}.
No choice of letters is needed here. Write $M_Nu$ for the pullback of
$A_{N,1}u$ along $P\dashrightarrow Z_N(T)$. The marked transfer
induces an injection
\[
 \frac{V_s(T)}{V_s(T)\cap\mathcal W_s(T)}
   \ \xhookrightarrow{\ \overline{M}_N\ }\
 \frac{V_s(P)}{V_s(P)\cap\mathcal W_s(P)},\qquad
                  [u]\longmapsto[M_Nu].
\]
Indeed, for $u\in V_s(T)$ apply the marked correspondence to a
global connective lift with $D_p$ coefficients, then pull back to
$P$ as in Section~\ref{subsec:evaluation}. On the ordinary edge
these operations give trace and restriction at the field. Thus the
generic edge of the resulting lift is killed by $p$, even if the
chosen global lift is not. Compatibility with the coefficient
inclusion at the field gives $M_Nu\in V_s(P)$. The same operations
on global mod-$p$ representatives carry $\mathcal W_s(T)$ into
$\mathcal W_s(P)$. This proves that the linear map on quotients is
well defined. The slice equivalence above gives its injectivity.
By the \hyperref[par:ordinary-lift]{obstruction sequence}, the two
quotients identify with the images of $\delta$ on $V_s(T)$ and
$V_s(P)$, respectively. In these terms the injection sends
$\delta_T(u)$ to $\delta_P(M_Nu)$, where the subscript indicates
the variety on which the obstruction is computed.

\paragraph{An independent proof using a dense open.}
We can prove injectivity directly by choosing a slice after shrinking.
Suppose $u\in V_s(T)$ and $M_Nu\in\mathcal W_s(P)$. Pull back along
$T^N\dashrightarrow P$ and choose a global representative
$\alpha\in H^s(T^N;\F_p)$ of the result. Choose a representative
$\xi\in H^s(O;\F_p)$ of $u$ on some nonempty open $O\subset T$.
Over the ordered configuration the marked cover splits into $N$
copies, so the two classes below agree at the generic point.
By the definition of the filtered colimit there is a nonempty open
$D\subset O^N$ on which
\[
          \alpha|_D=\sum_{i=1}^N(\mathrm{pr}_i|_D)^*\xi .
\]
Choose $(x_1,\ldots,x_N)\in D(\C)$ and set
$\iota(x)=(x,x_2,\ldots,x_N)$. Then $\iota^{-1}(D)$ is a nonempty
open of $T$, since it contains $x_1$. On this open all terms except
the first vanish after pullback, since the corresponding projections
are constant and $s>0$. Hence
$\iota^*\alpha$ agrees there with $\xi$. As $\iota^*\alpha$ is
defined on all of $T$, it represents $u$ globally modulo $p$.

The same argument verifies the external product test in
Corollary~\ref{cor:symiterate}. Fix $b\ge1$. If $(M_Nu)^{\boxtimes b}$
vanished, the product of the $b$ sums on $T^{Nb}$ would vanish on
some nonempty open $D_b\subset O^{Nb}$. Choose a complex point
$z=(z_{k,i})_{1\le k\le b,\,1\le i\le N}$ of $D_b$. In each block
fix all but the first coordinate at its value in $z$. This gives
\[
 \iota_b\colon T^b\longrightarrow T^{Nb},\qquad
 (y_1,\ldots,y_b)\longmapsto
          \big((y_k,z_{k,2},\ldots,z_{k,N})\big)_{k=1}^b .
\]
The open $\iota_b^{-1}(D_b)$ contains $(z_{1,1},\ldots,z_{b,1})$
and is therefore dense in $T^b$. On this open only the product
of the first terms remains. This would give $u^{\boxtimes b}=0$.
Both $D_b$ and $z$ may depend on $b$. The argument uses no division
by the degree of a covering. It also applies to the degree-two
letters of Corollary~\ref{cor:symiterate}, since here only positive
degree and ordinary cohomology are needed.

In the dense-open argument we chose the slice after shrinking.
For a retraction we can fix it in advance. The key is to restrict
a global representative and then take its generic value.
Theorem~\ref{thm:obstruction-splitting} and the
\hyperref[par:slice-homology]{homological proof} following it explain
why this works. Example~\ref{ex:slice-plane} shows why the final
passage to the generic point matters.

\newpage
\begin{splitthm}[Geometric splitting of the obstruction quotients]
\label{thm:obstruction-splitting}
Let $T$ be smooth, integral and projective over $\C$ of positive
dimension, and let $s\ge4$ be even. Let $P$ be obtained by successive
positive symmetric powers of sizes $n_1,\ldots,n_a$, taking a smooth
projective model at each step. Put $N=\prod_i n_i$ and fix the
grouping map $f\colon T^N\dashrightarrow P$. Then
\[
 \mathcal Q_s(T)\xrightarrow{\ \overline M_N\ }\mathcal Q_s(P)
       \xrightarrow{\ \overline{\rho}_N\ }\mathcal Q_s(T),
 \qquad \overline{\rho}_N\overline M_N=\mathrm{id}_{\mathcal Q_s(T)} .
\]
More precisely, fix $c\in T^{N-1}(\C)$ and put $j_c(x)=(x,c)$.
For $v\in V_s(P)$ choose $\alpha\in H^s(T^N;D_p)$ representing
$f^*v$ generically. Writing $[-]_\eta$ for a generic value, set
\[
 \rho_N v=[j_c^*\alpha]_\eta,\qquad
 \overline{\rho}_N([v])=[\rho_N v].
\]
The map $\rho_N\colon V_s(P)\to V_s(T)$ is independent of $\alpha$
and $c$. The splitting holds even when $p\mid N!$ and requires
no hypothesis on a system of letters.
\end{splitthm}
\begin{proof}
\emph{Restriction to a fixed slice.}
For $\Lambda=\F_p$ or $D_p$ put
\[
 G_\Lambda(X)=\im\big(H^s(X;\Lambda)\longrightarrow
               H^s_\eta(F_X;\Lambda)\big).
\]
Thus $G_{\F_p}(X)=\mathcal W_s(X)$ and $G_{D_p}(X)=C_p^s(X)$. We claim that
\[
 S_c\colon G_\Lambda(T^N)\longrightarrow G_\Lambda(T),\qquad
 [\alpha]_\eta\longmapsto [j_c^*\alpha]_\eta
\]
is well defined. Suppose that a global class $\alpha$ vanishes on a
nonempty open $D\subset T^N$. Choose $(x,c')\in D(\C)$.
Then $j_{c'}^*\alpha$ vanishes on the dense open $j_{c'}^{-1}(D)$.
Since $T(\C)$ is path connected, a path from $c$ to $c'$ in
$T^{N-1}(\C)$ gives a homotopy from $j_c$ to $j_{c'}$ on all of
$T(\C)$. Hence $j_c^*\alpha=j_{c'}^*\alpha$ in global cohomology.
Applying this to a difference proves independence of representatives.
The same homotopy gives independence of $c$. The homotopy takes
place in the whole product, so it need not stay in $D$.

\emph{Compatibility with global lifts.}
Set $\rho_N=S_c f^*$. Compute $f^*$ on generic images by resolving
the graph as in Proposition~\ref{prop:stable}. For $\Lambda=\F_p$
this carries $\mathcal W_s(P)$ into $\mathcal W_s(T)$.
For $v\in V_s(P)$ choose a global class in $\ku^s(P;D_p)$ whose
ordinary edge represents $v$ generically. Carry this lift to $T^N$
by the resolved graph and restrict it along $j_c$. Its ordinary edge
represents $\rho_N v$. Since $\rho_N$ is additive on $G_{D_p}$,
$p\rho_N v=\rho_N(pv)=0$ generically. Thus $\rho_N v\in V_s(T)$.
The two constructions commute with the coefficient inclusion
$\F_p\hookrightarrow D_p$, so $\rho_N$ induces $\overline{\rho}_N$.

\emph{The composite.}
Represent $u\in V_s(T)$ by the global ordinary edge $\omega\in H^s(T;D_p)$
of a connective lift. On the ordered configuration the marked cover
splits into $N$ sheets, one for each choice of a marked position. Thus
\[
 f^*M_Nu=\left[\sum_{i=1}^N\mathrm{pr}_i^*\omega\right]_\eta,\qquad
 j_c^*\left(\sum_{i=1}^N\mathrm{pr}_i^*\omega\right)=\omega .
\]
Indeed $\mathrm{pr}_1j_c$ is the identity and the constant projections
contribute zero in positive degree. Hence $\rho_N M_Nu=u$, giving
the asserted splitting on the quotients.
\end{proof}

Under the \hyperref[par:ordinary-lift]{obstruction sequence} the
retraction takes the form
\[
 \delta_P(V_s(P))\longrightarrow\delta_T(V_s(T)),\qquad
          \delta_P(v)\longmapsto\delta_T(\rho_N v).
\]
Two choices of $v$ differ by an element of $V_s(P)\cap\mathcal W_s(P)$,
which $\rho_N$ carries into $\ker\delta_T$. The splitting concerns
these obstruction images. It asserts neither a splitting on the ambient
groups $N^1H^s(-;D_p)/pN^1H^s(-;D_p)$ nor the existence of a
nonzero obstruction on any particular variety.
\newpage

\phantomsection\label{par:slice-homology}
\paragraph{A homological proof of independence of the slice.}
We give a second proof of the first step of
Theorem~\ref{thm:obstruction-splitting}. Write $B=T^{N-1}$,
$Y=T\times B$ and $j_c(x)=(x,c)$. For $R=\Z$ or $\F_p$, naturality
of the homology cross product gives
\[
 (j_c)_*\colon H_s(T;R)\longrightarrow H_s(Y;R),\qquad
                  z\longmapsto z\times[c].
\]
Indeed, identify $T$ with $T\times\pt$ and apply the map induced
by $\pt\to B$ with value $c$ in the second factor.
Since $B(\C)$ is path connected, all points $c$ give the same
class in $H_0(B;R)$. Hence $(j_c)_*$ is independent of $c$.

To pass to cohomology, use the natural evaluation isomorphisms
\[
 \begin{aligned}
 H^s(X;\F_p)&\simeq
     \operatorname{Hom}_{\F_p}(H_s(X;\F_p),\F_p),\\
 H^s(X;D_p)&\simeq
     \operatorname{Hom}_{\Z}(H_s(X;\Z),D_p)
 \end{aligned}
 \qquad (X=T,Y).
\]
The first follows by duality over a field. In the second, the
universal coefficient theorem \cite[Theorem~3.2]{Hatcher} applies
with $\operatorname{Ext}^1_{\Z}(H_{s-1}(X;\Z),D_p)=0$ because
$D_p$ is divisible. In either case $j_c^*$ is precomposition with
$(j_c)_*$, so it is independent of $c$ on global classes.

Now let two global representatives agree on a nonempty open
$U\subset Y$. Choose $(x,c')\in U(\C)$. Their restrictions along
$j_{c'}$ agree on $j_{c'}^{-1}(U)$, which is dense in $T$ since
it contains $x$. By the homology calculation each restriction
along $j_c$ equals the corresponding one along $j_{c'}$ globally.
Thus the two restrictions along $j_c$ have the same generic value,
even if $j_c(T)$ misses $U$. This proves that $S_c$ is well defined.

\begin{splitcor}[Independence of the free coordinate]\label{cor:slice-position}
In Theorem~\ref{thm:obstruction-splitting}, let $S_i$ denote restriction
on $G_\Lambda(T^N)$ with the $i$th coordinate free and all other
coordinates constant, for $\Lambda=\F_p$ or $D_p$. Then
\[
              S_i f^*=S_1 f^*\quad\text{on }G_\Lambda(P)
                        \qquad (1\le i\le N).
\]
Thus one may leave any coordinate free or reorder the inputs to $f$
without changing $\rho_N$ or $\overline{\rho}_N$.
\end{splitcor}
\begin{proof}
Here $S_1$ is the common value of the maps $S_c$ in
Theorem~\ref{thm:obstruction-splitting}. Let $\sigma$ act by moving
the entry in position $k$ to position $\sigma(k)$. If $\sigma(1)=i$,
the composite $\sigma\circ j_c$ leaves position $i$ free.
Thus $S_i=S_1\sigma^*$ by independence of the constants.

The permutations preserving the successive groupings act transitively
on the $N$ positions. At the first stage one can permute all entries
within a block. At each subsequent stage one can permute the equal
subblocks within a block and apply the preceding permutations inside
each subblock. Thus one can first move a position to the desired
subblock and then move it to any position there. This proves
transitivity by induction. Each such permutation leaves $f$ unchanged
as a rational map, since at every stage the corresponding symmetric
power forgets the order of its inputs. Choosing one with $\sigma(1)=i$
gives
\[
             S_i f^*=S_1\sigma^*f^*=S_1(f\circ\sigma)^*=S_1f^* .
\]
Finally, an arbitrary reordering $\tau$ need not preserve the grouping.
The identity just proved for every free position nevertheless gives
\[
             S_1(f\circ\tau)^*=S_1\tau^*f^*=S_{\tau(1)}f^*=S_1f^* .
             \qedhere
\]
\end{proof}

\newpage
\begin{splitcor}[Splitting of the reduction obstruction group]\label{cor:full-obstruction}
Keep the assumptions of Theorem~\ref{thm:obstruction-splitting}.
For $X=T,P$ put $C_X=C_p^s(X)$ and
\[
 \ObRed_s(X)=\delta_X(C_X[p])
      \simeq C_X[p]/\mathcal W_s(X).
\]
The marked transfer and restriction to a slice give a splitting
\[
  \ObRed_s(T)\xrightarrow{\ M_N^\delta\ }\ObRed_s(P)
       \xrightarrow{\ \rho_N^\delta\ }\ObRed_s(T),\qquad
             \rho_N^\delta M_N^\delta=\mathrm{id}_{\ObRed_s(T)} .
\]
Under the inclusions $\mathcal Q_s(X)\simeq\delta_X(V_s(X))
\subseteq\ObRed_s(X)$ these maps restrict to the two maps of
Theorem~\ref{thm:obstruction-splitting}.
\end{splitcor}
\begin{proof}
Use ordinary $D_p$-coefficients throughout. For $u\in C_T$ choose
a global representative $\omega\in H^s(T;D_p)$. The marked
correspondence of Section~\ref{subsec:evaluation} followed by pullback
to $P$ defines $M_Nu\in C_P$. Indeed, evaluation at the marked point
is dominant, and over the configuration open the cover is finite.
Thus an equality on a dense open upstairs becomes an equality after
trace on a smaller open downstairs. The resolved correspondence gives
a global representative. In the other direction put $\rho_N=S_1f^*$
on $C_P=G_{D_p}(P)$. By Corollary~\ref{cor:slice-position} any free
coordinate gives this map.

The ordered cover calculation applies to every $\omega$ above.
It gives $f^*M_Nu=[\sum_i\mathrm{pr}_i^*\omega]_\eta$ and hence
$\rho_N M_Nu=u$ on all of $C_T$. Both maps are additive, so they
preserve the subgroups killed by $p$. Both commute with the inclusion
$\F_p\hookrightarrow D_p$ and carry ordinary global mod-$p$
representatives to ordinary global mod-$p$ representatives.
They therefore preserve the kernels $\mathcal W_s(X)$ of $\delta_X$
on $C_X[p]$. The formulas
\[
 M_N^\delta(\delta_T(u))=\delta_P(M_Nu),\qquad
 \rho_N^\delta(\delta_P(v))=\delta_T(\rho_Nv)
 \quad(u\in C_T[p],\,v\in C_P[p])
\]
are consequently well defined and give the claimed identity.
On $V_s$ these are precisely the original constructions.
\end{proof}

This removes the requirement of a connective lift. To see the precise
scope, write $A_X=H^s(X;D_p)$ and $N_X=N^1A_X$. The
\hyperref[par:ordinary-lift]{obstruction sequence} identifies the
space in Corollary~\ref{cor:full-obstruction} with
$(N_X\cap pA_X)/pN_X\subseteq N_X/pN_X$.

\begin{proof}[Second proof of Corollary~\ref{cor:full-obstruction} using obstruction representatives]
We work directly with classes $[pa]\in (N_X\cap pA_X)/pN_X$.
Choose additive maps on global cohomology
\[
 \widetilde M\colon A_T\longrightarrow A_P,\qquad
 \widetilde R\colon A_P\longrightarrow A_T .
\]
For $\widetilde M$ use the resolved marked correspondence of
Section~\ref{subsec:evaluation} followed by pullback along
$P\dashrightarrow Z_N(T)$. For $\widetilde R$ resolve the graph of
$f$ as in Proposition~\ref{prop:stable} and then restrict to a fixed slice.
The first map carries $N_T$ into $N_P$. Indeed, evaluation is dominant
and the marked cover is finite, so a class vanishing generically on $T$
has trace zero on a dense open of $Z_N(T)$. The second carries $N_P$ into $N_T$ by
dominance of $f$ and the fixed-slice argument of
Theorem~\ref{thm:obstruction-splitting}. The induced maps on the generic images are $M_N$ and $\rho_N$, respectively.

For either map $\widetilde F\colon A_X\to A_Y$ set
\[
 [pa]\longmapsto [p\widetilde F(a)]\in (N_Y\cap pA_Y)/pN_Y .
\]
Indeed $p\widetilde F(a)=\widetilde F(pa)\in N_Y$. If $pa-pa'=pn$
with $n\in N_X$, then
$p\widetilde F(a)-p\widetilde F(a')=p\widetilde F(n)\in pN_Y$.

The formula is also independent of the geometric choices. If
$\widetilde F'$ comes from another resolution or another slice, then
$\widetilde F'(a)-\widetilde F(a)\in N_Y$ by equality of the generic
values. Hence $p\widetilde F'(a)-p\widetilde F(a)\in pN_Y$.

For $a\in A_T$ the marked cover splits over the ordered configuration.
Since $s>0$, only the first term of the resulting sum survives on
the slice with first coordinate free. Consequently
\[
 [\widetilde R\widetilde M(a)]_\eta
   = S_1 f^*[\widetilde M(a)]_\eta
   = S_1\left[\sum_{i=1}^N \mathrm{pr}_i^*a\right]_\eta
   = [a]_\eta .
\]
Thus $\widetilde R\widetilde M(a)-a\in N_T$. Multiplying this difference
by $p$ gives, whenever $pa\in N_T$,
\[
 [p\widetilde R\widetilde M(a)]=[pa]\qquad\text{in }\ObRed_s(T).
\]
Finally $[pa]=\delta_X([a]_\eta)$, so the two maps have the stated
formulas. On $\delta_X(V_s(X))$ they agree with the maps of
Theorem~\ref{thm:obstruction-splitting}.
\end{proof}

\begin{splitexample}[Dependence on the global representative]\label{ex:slice-plane}
Take $T=\PP^2$, $s=4$ and $N=2$. Choose
$\theta\in H^4(T;D_p)\simeq D_p$ of order $p^2$.
Since $\theta$ vanishes on the affine chart $\C^2\subset T$,
the classes $0$ and $\alpha=\mathrm{pr}_1^*\theta$ on $T^2$
agree on $\C^2\times T$ and both represent the zero generic class. Yet for every $c\in T(\C)$,
\[
      j_c^*0=0,\qquad j_c^*\alpha=\theta\ne0
                        \quad\text{in }H^4(T;D_p).
\]
Both representatives admit global connective lifts. In the AHSS for
$\ku^4(T;D_p)$ the only term of total degree four is $E_2^{4,0}$
by connectivity and the real CW dimension four of $T(\C)$.
Any incoming differential would start in positive coefficient degree
and any outgoing differential would land beyond dimension four.
Thus the edge $\ku^4(T;D_p)\to H^4(T;D_p)$ is an isomorphism.
Pull a lift of $\theta$ back along $\mathrm{pr}_1$ to lift $\alpha$.

For a fixed representative the global restriction is independent
of $c$. Changing the representative can change the global restriction
from zero to a class of order $p^2$. Both restrictions become zero on
$\C^2$, as required by Theorem~\ref{thm:obstruction-splitting}.
\end{splitexample}

\paragraph{A symmetric counterexample of arbitrary $p$-power order.}
Keep $T=\PP^2$ as in Example~\ref{ex:slice-plane} and put $U=\C^2\subset T$.
For any $m\ge1$ choose
$\theta_m\in H^4(T;D_p)$ corresponding to $p^{-m}+\Z_p$ under
evaluation on the fundamental class. Put
\[
 \beta_m=\mathrm{pr}_1^*\theta_m+\mathrm{pr}_2^*\theta_m
           \in H^4(T^2;D_p).
\]
Both $\beta_m$ and $0$ are invariant under exchange of the factors
and agree on $U^2$. Moreover, if $\widetilde\theta_m\in\ku^4(T;D_p)$
is the lift given by the edge isomorphism above, then
$\mathrm{pr}_1^*\widetilde\theta_m+\mathrm{pr}_2^*\widetilde\theta_m$
is itself a symmetric global connective lift of $\beta_m$.

For any $c\in T(\C)$ write $j_{1,c}(x)=(x,c)$ and $j_{2,c}(x)=(c,x)$.
The constant projection contributes zero in degree four, so
\[
 j_{1,c}^*\beta_m=j_{2,c}^*\beta_m=\theta_m,\qquad
                 \mathrm{ord}(\theta_m)=p^m .
\]
In particular $\beta_m$ itself has order $p^m$, since $p^m\beta_m=0$
and its restriction has this order. Thus the same zero generic class has
symmetric representatives with symmetric connective lifts whose global
restrictions differ by a class of any prescribed $p$-power order.
The difference vanishes on $U$. In fact every class in $H^4(T;D_p)$
vanishes on $U$, so $C_T=0$ and $\ObRed_4(T)=0$ here.
\newpage

\paragraph{The order of the symmetric connective lift.}
In the symmetric example above, put
\[
 \widetilde\beta_m
 =\mathrm{pr}_1^*\widetilde\theta_m+\mathrm{pr}_2^*\widetilde\theta_m
 \in\ku^4(T^2;D_p).
\]
The edge isomorphism in Example~\ref{ex:slice-plane} shows that
$\widetilde\theta_m$ has exact order $p^m$. Thus $p^m\widetilde\beta_m=0$.
To see that no smaller positive integer kills $\widetilde\beta_m$,
restrict to either slice. The constant projection factors through a
point and $\ku^4(\pt;D_p)=0$ by connectivity. Hence
\[
 j_{1,c}^*\widetilde\beta_m=j_{2,c}^*\widetilde\beta_m
     =\widetilde\theta_m,\qquad
 \mathrm{ord}(\widetilde\beta_m)=\mathrm{ord}(\beta_m)=p^m .
\]
This holds also for $p=2$. The lift itself vanishes on the
contractible open $U^2$.

We now determine all possible global restrictions when the generic
class is fixed and its representatives admit symmetric connective lifts.
Symmetry here means invariance on the ordered product.

\begin{splitprop}[Ambiguity of global slice restrictions]\label{prop:slice-ambiguity}
Let $T$ be smooth, integral and projective over $\C$, let $s>0$
and $r\ge1$, and fix a prime $p$. For $X=T,T^r$ put
\[
 A_X=H^s(X;D_p),\qquad N_X=N^1 A_X,\qquad
 B_X=\im\big(\ku^s(X;D_p)\xrightarrow{\mathrm{edge}} A_X\big).
\]
Let $K_r\subseteq N_{T^r}$ be the subgroup of classes admitting a global
connective lift invariant under all permutations of the factors of $T^r$.
For any slice $j\colon T\to T^r$ with one coordinate free and the
others constant, restriction has image $j^*(K_r)=N_T\cap B_T$
and admits the additive section
\[
 \Sigma_r\colon N_T\cap B_T\longrightarrow K_r,\qquad
 w\longmapsto\sum_{i=1}^r\mathrm{pr}_i^*w .
\]
More generally, suppose $\alpha_0\in A_{T^r}$ admits such an invariant
lift. As $\alpha$ ranges over all representatives of $[\alpha_0]_\eta$
admitting invariant lifts, the global values $j^*\alpha$ form exactly
the coset
\[
                     j^*\alpha_0+(N_T\cap B_T).
\]
\end{splitprop}
\begin{proof}
Let $\gamma\in K_r$ vanish on a nonempty open $D\subset T^r$.
Choose $z\in D(\C)$ and form $j'$ by keeping the same coordinate
free and fixing the others at their values in $z$. Then $(j')^{-1}D$
is nonempty and hence dense in $T$. A path between the two tuples of
constants in $T^{r-1}(\C)$ gives a homotopy from $j$ to $j'$ on complex
points. Thus $j^*\gamma=(j')^*\gamma\in N_T$.
Restricting a lift of
$\gamma$ gives a lift of $j^*\gamma$ by naturality of the edge, so
$j^*\gamma\in B_T$.

Conversely, let $w\in N_T\cap B_T$ vanish on a dense open $V\subset T$
and choose a lift $\widetilde w$. Then $\Sigma_r(w)$ vanishes on $V^r$
and $\sum_i\mathrm{pr}_i^*\widetilde w$ is an invariant lift by
naturality and additivity of the edge. Hence $\Sigma_r(w)\in K_r$.
Only the free coordinate contributes to $j^*\Sigma_r(w)$ since $s>0$.
Thus $j^*\Sigma_r(w)=w$. The section is additive because its formula
uses only $w$, independently of the choice of $\widetilde w$.

Finally, $\alpha-\alpha_0$ vanishes generically and the difference
of the two invariant lifts is an invariant lift of this difference.
Thus $\alpha-\alpha_0\in K_r$, giving one inclusion in the coset
formula. Conversely, $\alpha_0+\Sigma_r(w)$ has the same generic value
as $\alpha_0$, admits an invariant lift and restricts to $j^*\alpha_0+w$
for every $w\in N_T\cap B_T$.
\end{proof}

For $T=\PP^2$ and $s=4$ we have $N_T=B_T=A_T\simeq D_p$.
Thus Proposition~\ref{prop:slice-ambiguity} realizes every class in
$H^4(T;D_p)$ as the restriction of a representative of the zero generic
class on $T^r$ with an invariant connective lift, for every $r\ge1$.
\newpage

\begin{splitcor}[Direct sum decomposition of the ambiguity]\label{cor:slice-direct-sum}
In Proposition~\ref{prop:slice-ambiguity} put $L=N_T\cap B_T$.
The restriction $R=j^*|_{K_r}$ is the same for every slice with one
coordinate free, and
\[
 K_r=\Sigma_r(L)\oplus\ker R,\qquad
 \gamma=\Sigma_r(R\gamma)+\big(\gamma-\Sigma_r(R\gamma)\big).
\]
For $w\in L$, the representatives of $[\alpha_0]_\eta$ admitting
invariant lifts and restricting to $j^*\alpha_0+w$ form precisely
$\alpha_0+\Sigma_r(w)+\ker R$.
\end{splitcor}
\begin{proof}
Changing the constants gives homotopic slices. Changing the free
position amounts to a permutation, and every element of $K_r$ is
invariant by naturality of the edge. Since $R\Sigma_r=\mathrm{id}_L$,
the endomorphism $\Sigma_rR$ is a projection with image $\Sigma_r(L)$
and kernel $\ker R$. In particular the second summand consists exactly
of the classes in $K_r$ vanishing on every such slice.
By Proposition~\ref{prop:slice-ambiguity} the representatives with
invariant lifts form $\alpha_0+K_r$. For $\alpha_0+\gamma$ the prescribed
restriction is equivalent to $R\gamma=w$, which fixes the first
component at $\Sigma_r(w)$ and leaves the second arbitrary.
\end{proof}

We now fix the ordinary class itself and vary its connective lift.
Even when all lifts agree on every slice, their orders can differ.

\begin{splitprop}[Orders of symmetric connective lifts]\label{prop:symmetric-lift-orders}
Let $T=\PP^2$, $Y=T^2$ and let $\tau$ exchange the factors.
Fix a prime $p$, an integer $m\ge1$ and a class
$\theta_m\in H^4(T;D_p)$ of order $p^m$. For
$\beta_m=\mathrm{pr}_1^*\theta_m+\mathrm{pr}_2^*\theta_m$ we have
\[
 \big\{\mathrm{ord}(x):x\in\ku^4(Y;D_p),\
          \tau^*x=x,\ \mathrm{edge}(x)=\beta_m\big\}
                 =\{p^n:n\ge m\}.
\]
Every such lift restricts to $\widetilde\theta_m$ on either slice.
The sum of pullbacks $\widetilde\beta_m$ attains the minimum.
\end{splitprop}
\begin{proof}
Write $E=(\ku;D_p)$. The cofiber sequence
$\ku\to\ku[1/p]\to E$ gives $E^b(\pt)=D_p$ for nonpositive even $b$
and zero otherwise. The finite cell filtration of $Y$ thus makes
$E^4(Y)$ a $p$-primary torsion group, since the relative groups at each
stage are finite sums of copies of $D_p$ or zero and $p$-primary
torsion is preserved by subquotients and extensions. The order of
a lift is divisible by the order $p^m$ of its edge. Naturality and the edge
isomorphism on $T$ in Example~\ref{ex:slice-plane} force both slice
restrictions to equal $\widetilde\theta_m$.

Use the cells of $T(\C)$ in dimensions $0,2,4$. In the product the
six-skeleton $F=(\PP^1\times T)\cup(T\times\PP^1)$ is preserved by
the swap. Collapsing it gives
\[
 q\colon Y\longrightarrow Y/F
 \cong (T/\PP^1)\wedge(T/\PP^1)\cong S^4\wedge S^4\cong S^8 .
\]
Since $F$ has only even cells, $E^3(F)=0$ by induction over the
skeleta using the coefficient groups above. The exact sequence
\[
 0=\widetilde E^3(F)\longrightarrow
 \widetilde E^4(S^8)=E^{-4}(\pt)
 \xrightarrow{\ q^*\ } E^4(Y)
\]
therefore embeds a copy of $D_p$ in $E^4(Y)$. On $S^4\wedge S^4$
the swap interchanges two oriented real four-dimensional blocks.
Its degree is $(-1)^{4\cdot4}=1$, so it is homotopic to the identity.
Thus $\tau^*$ fixes $\im q^*$ pointwise. By naturality the edge kills
this subgroup since $H^4(S^8;D_p)=0$.

For $n>m$ take $z_n\in\im q^*$ of order $p^n$. Then
$\widetilde\beta_m+z_n$ is a symmetric lift of $\beta_m$ and
\[
 p^n(\widetilde\beta_m+z_n)=0,\qquad
 p^{n-1}(\widetilde\beta_m+z_n)=p^{n-1}z_n\ne0 .
\]
This realizes every $n>m$, while $\widetilde\beta_m$ realizes $n=m$.
\end{proof}
\newpage

\begin{splitprop}[Symmetric lifts in six coordinates]\label{prop:six-lift-coordinates}
Keep the notation of Proposition~\ref{prop:symmetric-lift-orders}.
Let $h$ be the integral hyperplane class on $T$ and write
$\theta_m=d h^2$ with $d\in D_p$ of order $p^m$.
There are additive coordinates $\ku^4(Y;D_p)\simeq D_p^6$ in which
the edge is projection onto the first three entries and $\tau^*$
acts by $(1\,3)(4\,5)$. The symmetric lifts of $\beta_m$ are precisely
\[
                 (d,0,d,u,u,v),\qquad (u,v)\in D_p^2 .
\]
The lift $\widetilde\beta_m$ corresponds to $(u,v)=(0,0)$.
\end{splitprop}
\begin{proof}
First work integrally. Put $h_i=\mathrm{pr}_i^*h$ and let
$b\in\ku^{-2}(\pt)$ be the Bott generator. We have
\[
 H^*(Y;\Z)=\Z[h_1,h_2]/(h_1^3,h_2^3),\qquad
 \ku^*(\pt)=\Z[b].
\]
The AHSS for $\ku$ on $T$ and $Y$ has only even bidegrees, so all
differentials vanish and $\ku^5(Y)=0$. Choose $x\in\ku^2(T)$ with
edge $h$ and put $x_i=\mathrm{pr}_i^*x$. By multiplicativity of the
AHSS (see \href{https://pages.uoregon.edu/ddugger/kgeom_040524.pdf\#page=330}{D.~Dugger,
\emph{A geometric introduction to $K$-theory}, Theorem~34.14}),
the following classes in $\ku^4(Y)$ have the indicated leading terms.
\[
 \begin{array}{c@{\qquad}l@{\qquad}l}
 \text{Filtration}&\text{Integral classes}&\text{Leading terms}\\ \hline
 4 & x_1^2,\ x_1x_2,\ x_2^2 & h_1^2,\ h_1h_2,\ h_2^2\\
 6 & b x_1^2x_2,\ b x_1x_2^2 & b h_1^2h_2,\ b h_1h_2^2\\
 8 & b^2 x_1^2x_2^2 & b^2 h_1^2h_2^2
 \end{array}
\]
The leading terms form bases of the graded pieces. Successive subtraction
in filtrations $4,6,8$ gives a unique expansion in the middle column,
read row by row. As both factors use the same even class $x$, the swap
permutes these basis elements exactly as claimed.

Since $Y$ is a finite CW complex, localization commutes with cohomology. The
coefficient cofiber sequence and $\ku^5(Y)=0$ give
\[
 \ku^4(Y;D_p)\simeq\ku^4(Y)[1/p]/\ku^4(Y)
          \simeq(\Z[1/p]/\Z)^6\simeq D_p^6 .
\]
The map $\ku\to H\Z$ sends $x_i$ to $h_i$ and kills $b$. By naturality
and $H^5(Y;\Z)=0$, the edge reads off the first three coordinates
in the basis $h_1^2,h_1h_2,h_2^2$. All products were taken integrally.
The edge condition fixes the first three entries at $(d,0,d)$, and symmetry equates the next two.
The sum of pullbacks has $u=v=0$. Restriction to a slice gives the first or third entry.
\end{proof}

On the six-skeleton $F$ the same argument gives the first five
coordinates, and the sixth class restricts to zero. Exactness for $(Y,F)$
therefore identifies $\im q^*$ with the sixth coordinate subgroup.

\begin{splitcor}[Counting symmetric lifts]\label{cor:symmetric-lift-count}
Let $c_m(n)$ count the symmetric lifts of $\beta_m$ of exact order $p^n$.
For $n\ge0$ we have
\[
 c_m(n)=
 \begin{cases}
 0 & n<m,\\
 p^{2m} & n=m,\\
 p^{2n}-p^{2n-2} & n>m .
 \end{cases}
\]
\end{splitcor}
\begin{proof}
Put $e(a)=\min\{j\ge0:p^ja=0\}$ for $a\in D_p$. The tuple in
Proposition~\ref{prop:six-lift-coordinates} has order
$p^{\max\{m,e(u),e(v)\}}$, so varying $v$ alone recovers
Proposition~\ref{prop:symmetric-lift-orders}. No lift is killed by $p^{m-1}$.
For $n\ge m$ the lifts killed by $p^n$ correspond to pairs in
$D_p[p^n]^2$. There are $p^{2n}$ pairs since $D_p[p^n]=p^{-n}\Z_p/\Z_p$.
For $n>m$ subtract the count at $n-1$.
\end{proof}

For $p=2$ and $m=1$ there are four symmetric lifts of order two and
twelve of order four.
\newpage

\subsection{Brauer groups of products and a single norm block}\label{subsec:brauer-products}
We record a calculation used for both the norm blocks and the Fano
varieties below. Let $S=\prod_{i=1}^b S_i$ with each $S_i$ smooth,
projective and rationally connected over $\C$. Then
\[
 \bigoplus_{i=1}^b\Br(S_i)\ \xrightarrow{\ \sum_i\mathrm{pr}_i^*\ }\
 \Br(S)
 \quad\text{is an isomorphism.}
\]
Indeed, each $S_i$ is simply connected \cite[Proposition~2.3]{Kollar},
so $H_1(S_i,\Z)=0$. Integral Künneth identifies $H_2(S,\Z)$ with
$\bigoplus_i H_2(S_i,\Z)$ by projection. For every $N\ge2$,
universal coefficients and comparison with singular cohomology
therefore give
\[
 H^2_{\et}(S,\mu_N)=
 \bigoplus_i\mathrm{pr}_i^*H^2_{\et}(S_i,\mu_N).
\]
Kummer now gives surjectivity on $N$-torsion. Restriction to
the slices obtained by fixing a complex point on every other factor
gives a left inverse, since $\Br(\C)=0$. The groups are torsion by
injection into the Brauer groups of their function fields. Varying
$N$ proves the assertion.

\begin{prop}[A single norm block]\label{prop:symblock}
Let $Y$ be the variety of Section~\ref{sec:norm} and put $h=m-1$.
For any finite list of positive integers $n_i$ and
$P=\prod_i Z_{n_i}(Y)$ we have
\[
 \sum_{v\in\Br(P)[p]} z^{H(v)}
      =\prod_i\big(1+(p^h-1)z^{n_i}\big).
\]
Thus these positive symmetric powers generate a free commutative
submonoid of $\mathrm{SB}$. Their classes are algebraically independent
over $\Z$ modulo $\mathbb L$.
\end{prop}
\begin{proof}
Kummer identifies $\mathcal W_2(S)$ with $\Br(S)[p]$ for every smooth integral
projective $S$. Lemmas~\ref{block} and~\ref{symbols} give
$\Br(Y)\simeq(\Z/p)^h$. Indeed the single-block residue test has
kernel just the sum relation. A basis of letters comes from the common
field $\C(x,y)$ and its external words are independent by the same
residue test. By \eqref{eq:LLZ} and Theorem~\ref{thm:symcriterion},
the marked transfers form a basis of $\mathcal W_2(Z_n(Y))$. Every nonzero
combination has $H=n$, by descent and \eqref{eq:symwords} after an
invertible change of letters.

All factors are unirational, hence rationally connected. The product
calculation above gives $\Br(P)\cong\bigoplus_i\Br(Z_{n_i}(Y))$.
In particular $\mathcal W_2(P)$ is the direct sum of the corresponding
spaces of the factors. Let $v$ have nonzero
components exactly in a set $I$ of factors. Then $H(v)\le\sum_{i\in I}n_i$
by subadditivity. The coefficient at that weight is the product
of the highest divided powers of those components. On the ordered
product of the selected groups this is the external product of
nonzero letters, one per position, allowing different linear
combinations in different groups. It is nonzero by independence of
the tensor words. The remaining factors preserve nonvanishing by
constant slices. This proves equality and the polynomial identity.
The polynomial is a stable birational invariant. Its first positive
exponent gives the smallest size and the coefficient divided by
$p^h-1$ its multiplicity. Divide off these factors and repeat.
Distinct monomials therefore give distinct basis elements in the
monoid ring, and \eqref{eq:shein} proves algebraic independence.
\end{proof}

For the single block the measure has the particularly simple value
\[
 \mu_{p,2} Z(Y,t)=\sum_{n\ge0}\left(\prod_{j=p}^n q_j^{\,m-1}\right)t^n
\]
with empty products equal to one. The refined measure
$\widehat\mu_{p,2}$ gives the same formula with the product starting
at $j=2$. Passing from a product of blocks to its diagonal cyclic
quotient kills the ordinary Brauer group. In that case the higher
degree $s=2r$ in \eqref{eq:symmeasure} still detects transcendence.

\clearpage
\renewcommand*{\thesubsection}{\thesection.\arabic{subsection}}
\section{Brauer indices and zeta functions of smooth Fano varieties}\label{sec:fano}

We prove Theorem~\ref{thm:fano-intro}. The irrationality argument
can be read independently of the preceding connective theory.
Write $\mathrm{SB}$ for the monoid of stable birational types over
$\C$, with multiplication induced by products. For a smooth
projective model $Z_n(T)$ of $\Sym^nT$, write $\langle Z_n(T)\rangle$
for its basis element in the monoid ring. Shein's question
\cite[Question~4.2]{Shein} concerns rationality of the series
\[
 Z_{\rm SB}(T,t)=1+\sum_{n\ge1}\langle Z_n(T)\rangle t^n
        \quad\text{in }\Z[\mathrm{SB}][[t]]
\]
when $T$ is smooth Fano. This is the reduction of the Kapranov
series modulo the class of the affine line by \eqref{eq:shein}.

\paragraph{How the index detects the size.}
On the Ottem--Rennemo varieties a ruling conic gives a quaternion
class $u$. Marking one point of a generic unordered $n$-tuple and
taking corestriction gives $w_n=A_{n,1}u$, represented by an
algebra of degree $2^n$. Its index therefore divides $2^n$.
After ordering the points, its restriction is the sum of the
$n$ quaternion classes. Lemma~\ref{lem:ORtest} proves that their
tensor product is division. Since the index after extension
divides the original index, this gives the reverse divisibility.

One test on the full product suffices for all subsets, by
\hyperref[par:ORsubalgebra]{subalgebras} or by
\hyperref[par:ORcomplement]{complementary subsets}. Equation~\eqref{eq:LLZ} and
the product calculation in Section~\ref{subsec:brauer-products}
ensure that the distribution in \eqref{eq:ORindexpoly} counts
the entire Brauer group. From there one can pass directly to
Proposition~\ref{prop:ORhankel} for irrationality. The arguments
for essential dimension and for transcendence of the measured
series are separate parts of Theorem~\ref{thm:ORzeta}.

\subsection{The ruling conic and the ordered product}\label{subsec:symfano}

Let $a\ge5$. In the projective space of symmetric $a\times a$
matrices let $D_{4,a}$ denote the locus of rank at most four, and
$W_{4,a}\to D_{4,a}$ the double cover choosing a ruling in rank four.
We follow the notation of \cite{OR}. Let $T_a$ be the inverse image of a very
general linear subspace of codimension $2a-1$. By
\cite[Definition~2.13, Remark~3.7 and Theorem~4.1]{OR}, $T_a$ is
smooth Fano of dimension $2a-6$, of Picard number one, and
\[
 \Br(T_a)=\Z/2 .
\]
On the rank-four open, the nonzero class $u$ is given by the conic
parametrizing maximal linear spaces in the chosen ruling. Indeed,
quotienting the quadratic space by its radical reduces this description
to the lines of one ruling on a smooth quadric surface. We regard $u$
as an element of $\mathcal W_2(T_a)$ for $p=2$ via Kummer. Our goal is
Theorem~\ref{thm:ORzeta} below. Its key step is the following field test.

\begin{lemma}[Independent quaternion parameters]\label{lem:ORtest}
For every $n\ge1$,
\[
 u^{\boxtimes n}:=\prod_{i=1}^n\mathrm{pr}_i^*u
   \ne0\quad\text{in }H^{2n}(\C(T_a^n),\F_2).
\]
The tensor product of the $n$ generic ruling quaternion algebras
over this field is a division algebra of degree $2^n$.
\end{lemma}

\begin{proof}
We test both assertions on a generic tuple of $n$ matrices lying
in the \emph{same} linear section, using a single embedding of constants.

\emph{Coordinates.}
On the chart where the leading symmetric $4\times4$ block $A$ is
invertible and $A_{11}=1$, a rank-four matrix has the form
\[
 M(A,B)=
 \begin{pmatrix} A&B\\ B^t&B^t A^{-1}B\end{pmatrix},
 \qquad B\in\operatorname{Mat}_{4\times(a-4)}.
\]
There are $4a-7$ free entries in $A,B$. Select $c=2a-1$ entries
$z_1,\ldots,z_c$ among the six off-diagonal entries of $A$ and the
$4(a-4)$ entries of $B$. This is possible since $4a-10\ge2a-1$.
Call the remaining free entries $v_1,\ldots,v_d$, where $d=2a-6$.
In a Grassmannian chart the equations of the linear space read
\begin{equation}\label{eq:ORchart}
 z_\nu=\sum_k c_{\nu k}M_k ,
\end{equation}
where $M_k$ runs through the other ambient symmetric coordinates,
including $M_{11}$ and the entries in the bottom right block. The
coefficients can be taken algebraically independent over
$\overline{\Q}$. Failure of this condition in the chart is a
countable union of proper closed subsets, which explains the
very general hypothesis.

\emph{One change of constants.}
Let $\tau$ be an indeterminate. By the Newton--Puiseux theorem
$\mathcal P=\bigcup_{e\ge1}\C((\tau^{1/e}))$ is algebraically closed.
Choose a field embedding
\[
 \iota:\C\hookrightarrow\mathcal P,\qquad
       c_{\nu k}\longmapsto\tau c_{\nu k}
\]
fixing $\overline{\Q}$. To construct it, complete the coefficients to
a transcendence basis, leave the remaining basis elements constant,
and extend across the algebraic extension. The new basis elements
remain algebraically independent. Collecting powers of $\tau$ in
a polynomial relation would give a relation among the original
basis elements. The same embedding is used in
every factor. The rank locus, its ruling cover and its incidence
conic are defined over $\overline{\Q}$, so applying $\iota$ changes
only the coefficients in \eqref{eq:ORchart}.

Let
\[
 K=\C(x_i,y_i,\lambda_{i\ell}:1\le i\le n,\ 1\le\ell\le d),
 \qquad L=\bigcup_{e\ge1}K((\tau^{1/e})),
\]
with all the displayed variables independent. For factor $i$ let
$v_i^0$ denote the free coordinates $v$ of the matrix with
$A=\operatorname{diag}(1,-x_i,-y_i,x_i y_i)$ and $B=0$. Assign
\[
          v_{i\ell}=v^0_{i\ell}+\tau\lambda_{i\ell}.
\]
In $K[[\tau]]$ solve \eqref{eq:ORchart}, with coefficients
$\tau c_{\nu k}$ and with these free entries, for $z$ reducing to
zero. At $\tau=0$ the determinant of $A$ is a unit and the Jacobian
of the equations in $z$ is the identity. The multivariable Hensel
lemma therefore applies.

\emph{The conics and the generic point.}
The resulting form modulo its radical over $K((\tau))$ is isometric
to $\langle1,-x_i,-y_i,x_i y_i\rangle$. Indeed each successive pivot
is its nonzero residue times a square in $1+\tau K[[\tau]]$.
This is the norm form of $(x_i,y_i)_2$. Its square discriminant gives
two rational choices of ruling over $L$. Each choice is a point on
the double cover, even when the conic of lines in that ruling has no
rational point. Both conics represent $\{x_i,y_i\}$. Over a splitting
field the norm becomes the determinant on $2\times2$ matrices.
Lines on the rank-one quadric fix the kernel or the image, so descent
gives the varieties of minimal left or right ideals. The two opposite
algebras have the same Brauer class.

The $nd$ elements $v_{i\ell}$ are algebraically independent over
$\mathcal P$. In fact $x_i,y_i,\lambda_{i\ell}$ are independent even
over $\mathcal P$ by comparing Laurent coefficients at a common
denominator, and over $\mathcal P(x_i,y_i:1\le i\le n)$ the change
from the $\lambda_{i\ell}$ is invertible. Thus the tuple over $L$
maps to the generic point of the integral $nd$-dimensional product
$T_a^n$ over $\C$ via $\iota$. In particular, writing $u_i=\mathrm{pr}_i^*u$, we have
\begin{equation}\label{eq:ORfield}
 \C(T_a^n)\hookrightarrow L,\qquad
 c\longmapsto\iota(c)\quad(c\in\C),\qquad (u_i)_L=(x_i,y_i)_2 .
\end{equation}
The perturbations by $\tau\lambda_{i\ell}$ ensure genericity.

\emph{Two tests over the resulting field.}
The product $\{x_1,y_1,\ldots,x_n,y_n\}$ is nonzero over $K$ by
successive residues in the indicated variables. It remains nonzero
over each $K((\tau^{1/e}))$ by specialization, hence over $L$ by
continuity. For the index assertion, first extend $K$ to an iterated
Laurent series field in the $x_i,y_i$ over $\C(\lambda_{i\ell})$.
Use its rank-$2n$ valuation. The monomials in the quaternion
generators with exponents $0,1$ form a basis. Give the generators
half the values of their respective squares $x_i,y_i$. The basis
monomials have distinct values modulo the integral value group.
Thus a nonzero sum with scalar coefficients has a unique term of
least value. In a product the product of the two least terms is
the unique least term, since the basis multiplication changes values
additively. There are no zero divisors. This proves division already
over $K$. It persists under each Laurent extension in $\tau^{1/e}$
by the leading coefficient rule, hence over $L$. Both tests therefore
hold over the original function field.
\end{proof}

The $\tau$-adic valuation is nontrivial on the embedded constants
since $\iota(c_{\nu k})=\tau c_{\nu k}$. We will account for this
in the essential dimension argument. The field test requires no
smooth projective special fiber or specialization of its Brauer group.
A \hyperref[par:ORcup]{second proof of the external-product assertion}
appears after the specialization argument for the index in
Section~\ref{subsec:ORindex}.

\subsection{Indices and fields of definition on the Fano examples}
\label{subsec:ORindex}

For $F/\C$ and $\alpha\in\Br(F)$ let $\edBr(\alpha)$ be the least
$\tdC E$ over fields $\C\subseteq E\subseteq F$ such that $\alpha$
comes from $\Br(E)$. Write $\edBr(\alpha;2)$ for the minimum of
$\edBr(\alpha_{F'})$ over finite odd-degree extensions $F'/F$,
including $F$ itself. Both minima allow \emph{arbitrary} Brauer classes
over the field of definition. A class of order two could a priori
descend from a class of higher exponent. This distinction between
$\Br(-)[2]$ and $\Br(-)$ is discussed after
\cite[Theorem~1.3]{OfR}.

\paragraph{Alternative proofs.}
The first proof uses a field embedding to detect the index and
a valuation to bound the number of parameters. For the index
one can instead \hyperref[par:ORideals]{specialize right ideals}
(p.~\resultpage{par:ORideals}). For the lower bound on essential
dimension, the \hyperref[par:ORsecond]{second proof}
(p.~\resultpage{par:ORsecond}) specializes the field of definition
and the Brauer class together. A separate
\hyperref[par:ORcup]{specialization of the cup product}
(p.~\resultpage{par:ORcup}) recovers the cohomological
nonvanishing in Lemma~\ref{lem:ORtest}.
\newpage
\begin{theorem}[Symmetric powers of smooth Fano varieties]\label{thm:ORzeta}
For $T=T_a$ as in Section~\ref{subsec:symfano}, put $Z_n=Z_n(T)$ and
$w_n=A_{n,1}u$ for $n\ge1$. Compute indices and essential dimensions
at the generic point.
\begin{enumerate}
\item $\Br(Z_n)\cong\Z/2$ with generator $w_n$, and
\[
  \indBr(w_n)=2^n,\qquad
  \edBr(w_n;2)=\edBr(w_n)=2n .
\]
\item $H^{2n}_{\rm nr}(F_{Z_n}/\C,\F_2)\ne0$ and
$\operatorname{essdim}_{\CH_0} Z_n\ge2n$.
\item Let $P=\prod_{i=1}^b Z_{n_i}$ with $n_i\ge1$. For a subset
$I\subseteq\{1,\ldots,b\}$ write
$\beta_I=\sum_{i\in I}\mathrm{pr}_i^*w_{n_i}$ and
$r_I=\sum_{i\in I}n_i$. The full Brauer group is
\[
 \Br(P)=\bigoplus_{i=1}^b\langle \mathrm{pr}_i^*w_{n_i}\rangle
       \cong(\Z/2)^b.
\]
Every class has a unique expression $\beta_I$, and
\begin{equation}\label{eq:ORproduct}
 \indBr(\beta_I)=2^{r_I},\qquad
 \edBr(\beta_I;2)=\edBr(\beta_I)=2r_I .
\end{equation}
The stable birational types of the positive symmetric powers freely
generate a commutative submonoid of $\mathrm{SB}$. Their classes in
$K_0(\mathrm{Var}_{\C})/(\mathbb L)$ are algebraically independent
over $\Z$.
\item $\mu_{2,2}Z(T,t)$ is transcendental over $\mathcal K_2(t)$.
In particular $Z_{\rm SB}(T,t)$ and $Z(T,t)$ are irrational.
\end{enumerate}
\end{theorem}

\begin{proof}
\emph{The marked class and its index.}
The smooth Fano variety $T$ is simply connected, so its Picard
group is torsion-free by Kummer. By \eqref{eq:LLZ},
$\Br(Z_n)\cong\Br(T)\cong\Z/2$. We identify the generator directly.
Over $F_{Z_n}$, marking one point gives a separable extension of
degree $n$. The trace on $H^2(-,\mu_2)$ is Brauer corestriction
by compatibility with Kummer. Hence $w_n$ is represented by the
corestriction of the quaternion algebra of the marked point.
Over a normal closure one tensors its $n$ conjugates, with the
natural descent datum permuting the factors. The descended algebra
has degree $2^n$. After restriction to $\C(T^n)$ its class is
$\sum_i\mathrm{pr}_i^*u$, of index $2^n$ by Lemma~\ref{lem:ORtest}.
Since the index after scalar extension divides the original index,
$\indBr(w_n)=2^n$. This also proves that $w_n$ is the generator.

\smallskip\noindent
\emph{Unramified classes and the upper bound on parameters.}
The ruling conic gives a symbol $u=\{f,g\}$ for some $f,g\in F_T^*$.
Nonvanishing and cohomological dimension imply
$\tdC\C(f,g)=2$. Thus $(f,g)$ gives a dominant rational map
$T\dashrightarrow\mathbb A^2$. By the marked-cover base change in
Theorem~\ref{thm:symcriterion}, $w_n$ descends to
$\C(\Sym^n\mathbb A^2)$. In particular $\edBr(w_n)\le 2n$.
The same theorem applies with $s=2$ and $h=1$, since
Lemma~\ref{lem:ORtest} supplies its external-product hypothesis.
Explicitly,
\[
 \left.\gamma_n(w_n)\right|_{\C(T^n)}=u^{\boxtimes n}\ne0 .
\]
This proves (2) by the unramifiedness and zero-cycle argument of
that theorem. It also gives $H(w_n)=n$, since weights above $n$
vanish over the field of definition just exhibited.

\smallskip\noindent
\emph{Products and stable birational types.}
Since $T$ is Fano, $T^{n_i}$ is rationally connected. Its dominant
rational map to $Z_{n_i}$ shows that $Z_{n_i}$ is rationally connected
as well. The product calculation preceding Proposition~\ref{prop:symblock}
identifies $\Br(P)$ with the direct sum of the full groups just computed.
In particular, every nonzero element of $\Br(P)$ has order two.

Set $N_0=\sum_i n_i$. On the ordered cover $T^{N_0}$ the pullback
of $\beta_I$ is the sum of the ruling classes at the $r_I$
selected positions. Apply \eqref{eq:ORfield} to all $N_0$ positions
at once. The division argument of Lemma~\ref{lem:ORtest} uses just
the $r_I$ selected pairs, with the unused variables in the
coefficient field. This proves the lower index bound $2^{r_I}$
over the full product field. Tensoring the selected corestrictions
gives the reverse bound. The empty subset gives the zero class of
index one. These indices persist under every finite extension of odd
degree. Indeed, the original index divides the product of the extension
degree and the new index, as one sees by taking a maximal subfield
of the new division algebra. We give a
\hyperref[par:ORideals]{second proof of the index formula} at the
end of the essential dimension arguments.

Summing over all subsets $I$, including the empty set, gives
the distribution of indices on the entire group.
\begin{equation}\label{eq:ORindexpoly}
 \sum_{\beta\in\Br(P)}
      z^{\log_2\indBr(\beta_{F_P})}=\prod_{i=1}^b(1+z^{n_i}).
\end{equation}
The left side is a stable birational invariant. Indeed the
unramified Brauer group is stable birationally invariant and
division algebras remain division on adjoining independent variables.
The least positive exponent on the right and its coefficient recover
the smallest size and its multiplicity. Divide off the corresponding
factors in $\Z[z]$ and repeat. This proves freeness. Distinct monomials
give distinct basis elements in $\Z[\mathrm{SB}]$, proving algebraic
independence by \eqref{eq:shein}.

\smallskip\noindent
\emph{Descent in the full Brauer group.}
It remains to prove the essential dimension assertion for $\beta_I$,
which includes the assertion for $w_n$. The case $I=\varnothing$
is clear. For $r=r_I>0$ the product of the selected parameter spaces
$\Sym^{n_i}\mathbb A^2$ gives a field of definition of transcendence
degree $2r$. Indeed the corresponding maps with disjoint sets of
factors give a dominant rational map from $P$ to their product,
and the sum of the pulled-back parameter classes defines $\beta_I$.

Corollary~\ref{cor:symed} concerns descent in mod-two cohomology.
To allow higher exponent over the smaller field we adapt the
valuation argument of \cite[Theorem~1.3 and Example~8.2]{OfR}.
Let $F=F_P$, let $F'/F$ be any finite extension of odd degree and
suppose $\beta\in\Br(E)$ maps to $(\beta_I)_{F'}$, where
$\C\subseteq E\subseteq F'$. We prove $\tdC E\ge 2r$.

\smallskip\noindent
\emph{Step 1. A valuation and its projection.}
Compose the ordered-cover inclusion $F\hookrightarrow\C(T^{N_0})$
with \eqref{eq:ORfield}. Relabel the selected pairs first. We get
\[
 F\hookrightarrow L,\qquad
 (\beta_I)_L=\sum_{i=1}^r (x_i,y_i)_2,\qquad
 \C\longmapsto\iota(\C)\subset\mathcal P .
\]
On $L$ take the composite valuation $v$ given first by the
$\tau$-order and then by the successive coordinate valuations of
the leading coefficient in $x_1,y_1,\ldots,x_r,y_r$. Here all
$\lambda_{i\ell}$ and all unselected pairs are in the coefficient
field. The value group is $\Q\oplus\Z^{2r}$ in lexicographic order.
Since every nonzero Puiseux series in $\mathcal P$ has leading
coefficient in $\C^\times$, we have
$v(\iota(\C^\times))\subset\Q\oplus0$. Its first coordinate can
be nonzero. Thus this valuation does not satisfy the hypothesis
on constants in \cite[Theorem~1.3]{OfR}.

Pass to the henselization $L^h$ for $v$. Its value group is unchanged
\cite[Section~2]{OfR}. The finite étale algebra $L^h\otimes_F F'$
has odd total dimension, so some field factor $D$ has odd degree
$m$ over $L^h$. This embeds $F'$ in $D$. Denote the unique extended
valuation again by $v$. All conjugates of $d\in D^\times$ have the
same value, whence
\[
 m\,v(d)=v\bigl(N_{D/L^h}(d)\bigr).
\]
Inside the divisible hull of the value group, project to the last
$2r$ coordinates. Write $\omega$ for the resulting homomorphism
on $D^\times$ and $\Lambda$ for its image. Then
\[
 \Z^{2r}\subseteq\Lambda\subseteq m^{-1}\Z^{2r},
 \qquad \omega(\iota(\C^\times))=0 .
\]
The finite group $\Lambda/\Z^{2r}$ has odd order. Thus the elements
$e_{2i-1}=\omega(x_i)$, $e_{2i}=\omega(y_i)$ for $1\le i\le r$
form a basis of $\Lambda/2\Lambda$ over $\F_2$.

The distinction between $v$ and $\omega$ matters. For example,
$z=\tau/x_1$ satisfies $\omega(z)=-e_1<0$ and $\omega(1+z)=0$,
since the $\tau$-leading coefficient of $1+z$ is $1$. Thus
$\omega$ fails the valuation rule for two terms of unequal value.

We use $\omega$ only as a group homomorphism. Identify $E$ with
its image in $D$, so its base field is $\iota(\C)$. If elements of
$E^\times$ have rationally independent projected values, then the
nonzero terms of a polynomial in these elements over $\iota(\C)$
have distinct projected values. Their full values under $v$ are
therefore distinct. The term of least full value cannot cancel,
which proves algebraic independence. Consequently
\begin{equation}\label{eq:ORrank}
 \tdC E\ \ge\ \rk_{\Z}\omega(E^\times).
\end{equation}

\smallskip\noindent
\emph{Step 2. Detecting all $2r$ directions.}
Choose a positive even integer $N$ annihilating the class $\beta$
over $E$. Fix a primitive $N$th root $\zeta_N\in\overline{\Q}$ and
put $\zeta_2=\zeta_N^{N/2}=-1$. These roots are fixed by $\iota$.
For $B=E,D$ and $d=2,N$ we use the identifications
\[
 K_2^M(B)/d
  \xrightarrow{\ \sim\ }H^2(B,\mu_d^{\otimes 2})
  \xrightarrow{\ \sim\ }H^2(B,\mu_d)
  \xrightarrow{\ \sim\ }\Br(B)[d]
\]
given by norm residue \cite{NR}, by
$\zeta_d\otimes\zeta_d\mapsto\zeta_d$ and by Kummer, respectively.
They commute with restriction. On $D$ we obtain
\[
 \Br(D)[N]\simeq K_2^M(D)/N
    \longrightarrow (\textstyle\bigwedge^2\Lambda)/N,\qquad
 \{a,b\}\longmapsto\omega(a)\wedge\omega(b).
\]
Indeed, for $a\ne0,1$ the full values $v(a),v(1-a)$ are equal
or one of them is zero. This property survives projection and
gives the Steinberg relation.

Write $[x,y]_N$ for the image of $\{x,y\}$ in $\Br(D)[N]$.
The map $\rho:\mu_N\to\mu_2$, $\xi\mapsto\xi^{N/2}$, takes
the level-$N$ Kummer class of $x$ to its level-two class.
Under the chosen tensor identifications $\rho\otimes\rho$
corresponds to $\rho$, as one sees on the generator. After identifying
$\mu_2^{\otimes 2}$ with $\mu_2$, use the single inclusion
$\mu_2\hookrightarrow\mu_N$. By Kummer this induces the inclusion
$\Br(D)[2]\hookrightarrow\Br(D)[N]$. The composite on $\mu_N$
is multiplication by $N/2$, so
\[
       (x,y)_2=(N/2)[x,y]_N\quad\text{in }\Br(D)[N].
\]
In particular the image of $\beta_D=(\beta_I)_D$ is
\begin{equation}\label{eq:ORwedge}
  \frac{N}{2}\sum_{i=1}^{r}e_{2i-1}\wedge e_{2i}
   \quad\text{in }(\textstyle\bigwedge^2\Lambda)/N .
\end{equation}

If $\omega(E^\times)$ had rank less than $2r$, take a nonzero
rational functional annihilating its span. Clearing denominators
and dividing by the gcd of the coordinates gives a primitive
$\ell\in\operatorname{Hom}(\Lambda,\Z)$ annihilating $\omega(E^\times)$.
Contraction with $\ell$ kills the image of every symbol from $E$,
hence the image of $\beta$ by naturality. Yet contraction of
\eqref{eq:ORwedge} gives
\[
 \frac N2 \sum_{i=1}^r
   \bigl(\ell(e_{2i-1})e_{2i}-\ell(e_{2i})e_{2i-1}\bigr)
   \quad\text{in }\Lambda/N\Lambda .
\]
The sum before multiplication by $N/2$ is nonzero modulo two,
since $\ell$ is primitive and the $e_j$ form a basis modulo two.
Multiplication by $N/2$ induces an injection
$\Lambda/2\Lambda\hookrightarrow\Lambda/N\Lambda$. Indeed, if
$(N/2)b=Nc$ in the free lattice, then $b=2c$. Thus the contraction
is nonzero, even when $4\mid N$, a contradiction.
Now \eqref{eq:ORrank} gives $\tdC E\ge2r$. Together with the upper
bound this proves \eqref{eq:ORproduct} and completes (1)--(3).

\smallskip\noindent
\emph{The zeta series.}
Lemma~\ref{lem:ORtest} verifies the hypothesis of
Theorem~\ref{thm:symtrans} for $p=s=2$. This gives (4).
\end{proof}

\pdfbookmark[2]{The full Brauer group by a rational section}{hbORSection}
\begin{followprop}[The Brauer group by a rational section]\label{prop:ORsection}
For $T=T_a$ and every $n\ge1$, the marked class $w_n$ generates
$\Br(Z_n)\cong\Z/2$. Consequently the classes $\beta_I$ of
Theorem~\ref{thm:ORzeta} exhaust $\Br(P)$.
\end{followprop}

\begin{proof}[Independent proof over $\C$]
We adapt the auxiliary projective line in the proof of
\cite[Theorem~4.5]{LLZ}. A rational section detects the classes
coming from the base. We will not use \eqref{eq:LLZ}.

\emph{The auxiliary fibration.}
Resolve $\Sym^n(T\times\PP^1)$ to obtain a smooth projective $W$ with
its projection $f:W\to\Sym^n\PP^1=\PP^n$. Leave unchanged the smooth
open where the $\PP^1$ coordinates are pairwise distinct. To see the
stable birational type of $W$, instead take the open with distinct
$T$ coordinates and affine auxiliary coordinates. Before resolution
this is the rank-$n$ vector bundle over the unordered configuration
space of $T$ associated to its ordering cover by the permutation
representation. Thus $\C(W)$ is purely transcendental over $\C(Z_n)$
and $\Br(W)\simeq\Br(Z_n)$.

\emph{The geometric generic fiber.}
Put $K=\C(\PP^n)$, $Y=W\times_{\PP^n}\operatorname{Spec}K$, and
$\Gamma=\operatorname{Gal}(\overline K/K)$. Ordering the $n$ auxiliary
coordinates identifies the geometric generic fiber
$\overline Y=Y_{\overline K}$ with $T_{\overline K}^{\,n}$.
The ordering cover is integral, so the factors are permuted transitively.
We have
\[
 \operatorname{Pic}(\overline Y)=\operatorname{Pic}(T)^{\oplus n},
 \qquad \Br(\overline Y)=\Br(T)^{\oplus n}=(\Z/2)^n .
\]
Indeed $\operatorname{Pic}^0(T)=0$ and the Picard group of $T$ is
free of finite rank. The Picard product formula follows by restricting
to the factors and applying the see-saw principle. The Brauer product
formula is that of Section~\ref{subsec:brauer-products}. Both formulas
persist over $\overline K$ by invariance of the geometric Néron--Severi
group and proper base change for finite coefficients with Kummer.
Each copy comes from $T$ over $\C$, so the descent action of $\Gamma$
only permutes the factors. Shapiro's lemma gives $H^1(K,\operatorname{Pic}(\overline Y))=0$,
since a continuous homomorphism from a profinite group to a discrete
free abelian group is zero. Hochschild--Serre
\cite[(2.1)--(2.2)]{LLZ} therefore yields
\[
 \Br(Y)/\im\Br(K)\hookrightarrow\Br(\overline Y)^\Gamma\simeq\Z/2.
\]

\emph{The rational section.}
Fix $t_0\in T(\C)$. Attaching $t_0$ to each of the distinct auxiliary
coordinates gives a section over that open of $\PP^n$, hence a point
$y\in Y(K)$. Suppose $\alpha\in\Br(W)$ restricts to the image of
$b\in\Br(K)$ on $Y$. Then $b=y^*\alpha$. For each divisorial
valuation ring $R$ of $K$ over $\C$, the morphism
$\operatorname{Spec}K\to W$ given by $y$ extends to
$\operatorname{Spec}R$ by properness of $W$. Pulling back $\alpha$
shows that $b$ comes from $\Br(R)$. Hence $b$ is unramified and
belongs to $\Br(\PP^n)=0$. Now $\alpha$ vanishes in $\Br(\C(W))$,
so $\alpha=0$. This proves $|\Br(Z_n)|\le2$.

\emph{The nonzero class.}
Take a Kummer lift of $u$ in $H^2_{\et}(T,\mu_2)$. On a smooth
projective model of the marked cover resolve both evaluation to $T$
and projection to $Z_n$. Pull back the lift by evaluation, then push
it forward by projection. The latter map is between smooth varieties
of the same dimension and over a dense configuration open its Gysin
map is the finite étale trace. By Kummer the resulting global class
has generic Brauer value $w_n$. On ordering the points this value
has index $2^n$ by Lemma~\ref{lem:ORtest}, so it is nonzero.
Finally each $Z_{n_i}$ is rationally connected, being dominated by
$T^{n_i}$. Section~\ref{subsec:brauer-products} gives the assertion
for $P$.
\end{proof}

\newpage
\pdfbookmark[2]{The marked class on a coordinate slice}{hbORSlice}
\phantomsection\label{par:ORslice}
\begin{proof}[Alternative proof of nonvanishing in Proposition~\ref{prop:ORsection} by a coordinate slice]
Let $q:T^n\dashrightarrow Z_n$ send an ordered tuple to its unordered
cycle. Write $\lambda_n:\Br(T)\to\Br(Z_n)$ for the marked transfer,
so $\lambda_n(u)=w_n$. We use only the construction of the class
in the preceding proof. After base change to the ordered configuration
space, the marked cover splits into $n$ copies, one for each choice
of the marked coordinate. On the $j$th copy evaluation is
$\mathrm{pr}_j$. Additivity of the trace gives
\[
 q^*\lambda_n(u)=\sum_{j=1}^n\mathrm{pr}_j^*u
                 \qquad\text{in }\Br(T^n).
\]
Indeed the calculation gives equality over $\C(T^n)$. The right hand
side extends over $T^n$ and is the unique such extension by injectivity
into the Brauer group of the function field. This describes the
rational pullback on unramified classes.

Now fix $t_0\in T(\C)$ and take the morphism
$i:T\to T^n$, $t\mapsto(t,t_0,\ldots,t_0)$. We restrict the equality
of global classes on $T^n$ to this slice. Thus the argument works
even if the slice lies in the indeterminacy locus of $q$. The first
projection restricts to the identity and the others factor through
$\operatorname{Spec}\C$. Since $\Br(\C)=0$, we obtain
\[
 i^*q^*w_n=u\ne0.
\]
Since $u$ generates $\Br(T)$, the composite $i^*q^*\lambda_n$ is
the identity on $\Br(T)$. Together with the rational-section bound
$|\Br(Z_n)|\le2$, this proves that $w_n$ generates $\Br(Z_n)$ for
every $n$, including even $n$. Thus the group calculation is
independent of Lemma~\ref{lem:ORtest}, which gives the stronger
conclusion $\indBr(w_n)=2^n$ after the ordered field test.
\end{proof}

\pdfbookmark[2]{A slice with distinct fixed points}{hbORDistinct}
\phantomsection\label{par:ORdistinct}
\begin{proof}[Nonvanishing in Proposition~\ref{prop:ORsection} on the configuration space]
For $n=1$ the transfer is the identity. Suppose $n\ge2$.
We can keep the entire calculation on the open where the marked
cover is finite \'etale. Choose a nonempty open $V\subset Z_n$
of unordered configurations on which $w_n$ is given by the marked
trace. Choose an ordered tuple $(t_1,\ldots,t_n)$ of distinct complex
points lying over $V$. Fix $t_2,\ldots,t_n$ and let $U$ consist of
the points $t\in T\setminus\{t_2,\ldots,t_n\}$ for which the cycle
$t+t_2+\cdots+t_n$ belongs to $V$. This open contains $t_1$.

The morphism $j:U\to V$ sending $t$ to that cycle pulls the marked
cover back to the disjoint union of $n$ copies of $U$. On the first
copy evaluation is the inclusion $U\hookrightarrow T$, and on each
remaining copy it is constant. By base change for the finite \'etale
trace and $\Br(\C)=0$,
\[
 j^*(w_n|_V)=u|_U\quad\text{in }\Br(U).
\]
Since $\Br(T)\to\Br(\C(T))$ is injective and factors through
$\Br(U)$, this restriction is nonzero. Thus $w_n\ne0$. This proof
uses only the restriction of the transfer to $V$ and never evaluates
a rational map on a tuple with coincident points.
\end{proof}

\pdfbookmark[2]{The simultaneous index bound by subalgebras}{hbORSubalgebra}
\phantomsection\label{par:ORsubalgebra}
\begin{proof}[Short proof of the index bound in \eqref{eq:ORproduct} by subalgebras]
Put $N_0=\sum_i n_i$ and order all points, including those outside
$I$. Over $G=\C(T^{N_0})$ let $D_j$ be the ruling quaternion algebra
of the $j$th point. The full tensor product $\bigotimes_{j=1}^{N_0}D_j$
over $G$ is division by Lemma~\ref{lem:ORtest}. The tensor of the
$r_I$ selected algebras embeds in it by inserting $1$ in all unused
positions. It has no zero divisors and is finite-dimensional over $G$,
so multiplication by any nonzero element is bijective. Thus it too
is division. It represents $(\beta_I)_G$. Downstairs the tensor of
the selected corestrictions has degree $2^{r_I}$, whence
\[
  2^{r_I}=\indBr((\beta_I)_G)\mid\indBr(\beta_I)\mid 2^{r_I}.
\]
This covers repeated sizes and the empty selection, for which the
tensor over $G$ is $G$ itself.
\end{proof}

\newpage

\pdfbookmark[2]{The index bound by complementary subsets}{hbORComplement}
\phantomsection\label{par:ORcomplement}
\begin{proof}[Alternative proof of the index formula in \eqref{eq:ORproduct} by complementary subsets]
Let $J$ be the complement of $I$ in $\{1,\ldots,b\}$ and put
$N_0=r_I+r_J$. Over $\C(P)$ the marked corestrictions give
representatives of $\beta_I$ and $\beta_J$ of degrees $2^{r_I}$
and $2^{r_J}$. Their tensor product becomes division over
$\C(T^{N_0})$ by Lemma~\ref{lem:ORtest}, so the full class already
has index $2^{N_0}$ over $\C(P)$.

Now work entirely over $\C(P)$. Tensoring the division representatives
of the two classes gives a representative of their sum of degree
$\indBr(\beta_I)\indBr(\beta_J)$. Hence
\[
 2^{N_0}=\indBr(\beta_I+\beta_J)
 \mid \indBr(\beta_I)\indBr(\beta_J)
 \mid 2^{r_I+r_J}=2^{N_0}.
\]
Each index must attain its own degree bound, since the product
attains the product of the bounds. This includes the empty subset,
whose class has index one.
\end{proof}

\paragraph{An integral form of the first valuation argument.}
One can also work in the fixed lattice $\Z^{2r}$ throughout. Replace
$\omega$ by
\[
 \omega'(z)=\operatorname{pr}_{\Z^{2r}}
          v\big(N_{D/L^h}(z)\big)=m\,\omega(z).
\]
This homomorphism kills the embedded constants and respects the
Steinberg relation. Since $m\ne0$, distinctness of projected values
is unchanged, so the argument for \eqref{eq:ORrank} still applies. The paired vectors become $m e_j$ in
the standard lattice. Since $m$ is odd, they still form a basis
modulo two. The contraction argument now takes place in $\Z^{2r}$.

\phantomsection\label{par:ORsecond}
\pdfbookmark[2]{Essential dimension by specialization}{hbEssentialSpecial}
\begin{proof}[Second proof of the essential dimension bound in \eqref{eq:ORproduct}]
We specialize the field of definition and its class together.
This recovers the original constants and lets us apply
\cite[Theorem~1.3(a)]{OfR} to a valuation trivial on the base field.

Keep $r=r_I>0$, $F=\C(P)$ and the embedding $F\hookrightarrow L$
obtained from \eqref{eq:ORfield} with $N_0=\sum_i n_i$ positions.
The image of $\beta_I$ is the scalar extension of
\[
 \alpha=\sum_{i=1}^r(x_i,y_i)_2\in\Br(K),\qquad
 L=\bigcup_{e\ge1}K((\tau^{1/e})),\qquad
 \mathcal P=\bigcup_{e\ge1}\C((\tau^{1/e}))\subset L.
\]
Here $K$ contains the original coefficient copy of $\C$, whereas
the base field of $F$ maps into $\mathcal P$ by $\iota$. As before,
let $F'/F$ be finite of odd degree and let $\beta\in\Br(E)$ with
$\C\subseteq E\subseteq F'$ satisfy $\beta_{F'}=(\beta_I)_{F'}$.

\smallskip\noindent
\emph{The residue extension has odd degree.}
Give $L$ just the $\tau$-valuation, normalized by $v_\tau(\tau)=1$.
It is henselian, since $L$ is algebraic over the complete discretely
valued field $K((\tau))$. Its value group is $\Q$ and its residue
field is $K$. Choose a field factor $M$ of $L\otimes_F F'$ of
odd degree over $L$. Such a factor exists because the finite étale
algebra has odd dimension. Identify $F'$ with its image in $M$.
For $z\in M^\times$ the norm identity gives
$[M:L]\,v_\tau(z)=v_\tau(N_{M/L}z)\in\Q$.
As $\Q$ is divisible and the value group is torsion-free, the
value group of $M$ is still $\Q$.

Write $K'$ for the residue field of $M$. The extension $K'/K$ is
finite since independent residues lift to elements linearly independent
over $L$. Choose a primitive element $\bar b$ of $K'/K$ and let
$f\in K[X]$ be its minimal polynomial. The root $\bar b$ is simple
in characteristic zero. View $f$ as a polynomial over the valuation ring of $M$ via
$K\subset L\subset M$. Hensel's lemma gives $b\in M$ with $f(b)=0$
and residue $\bar b$. Then
\[
 [K':K]\le [L(b):L]\le\deg f=[K':K].
\]
For the first inequality lift the basis of powers of $\bar b$.
A putative relation among the lifts over $L$ can be divided by
a coefficient of least value and reduced, contradicting independence. In particular $[K':K]$
divides $[M:L]$ and is odd.

\smallskip\noindent
\emph{The field of definition.}
Inside $M$ form the compositum $E^+=\mathcal P E$ and let $E_0$
be its residue field. We have $\C\subseteq E_0\subseteq K'$ and
\[
 \tdC E_0
 \ \le\ \operatorname{trdeg}_{\mathcal P} E^+
 \ \le\ \operatorname{trdeg}_{\iota(\C)} E .
\]
For the first inequality lift any finite family of residues
algebraically independent over $\C$ to units in $E^+$. In a proposed polynomial relation over
$\mathcal P$, divide by a coefficient of minimal value and reduce.
The resulting polynomial over $\C$ is nonzero, a contradiction.
For the second inequality a transcendence basis of $E/\iota(\C)$
generates $E^+$ up to algebraic extension over $\mathcal P$.

\smallskip\noindent
\emph{Specialization of the class.}
Use compatible rational powers of $\tau$ in $\mathcal P$. The angular
component
\[
 \operatorname{ac}(z)=\overline{\tau^{-v_\tau(z)}z}
 \quad(z\in M^\times)
\]
is multiplicative. It takes $(E^+)^\times$ into $E_0^\times$ since
$\tau^q\in\mathcal P\subseteq E^+$ for every $q\in\Q$. It induces
a homomorphism on Milnor $K_2$. Indeed, for $z\ne0,1$
of positive value the second entry of $\{z,1-z\}$ specializes to $1$.
For negative value the entries specialize to $a,-a$ and
$\{a,-a\}=0$. At value zero either the first entry reduces to $1$
or the two entries reduce to a Steinberg pair.

Choose any positive even $N$ killing $\beta$. Using norm residue and
Kummer with a primitive $N$th root in $\overline{\Q}$, the preceding
maps modulo $N$ give a commutative square
\[
 \begin{array}{ccc}
  \Br(E^+)[N]&\longrightarrow&\Br(M)[N]\\
  \big\downarrow{\scriptstyle\operatorname{sp}}&&
  \big\downarrow{\scriptstyle\operatorname{sp}}\\
  \Br(E_0)[N]&\longrightarrow&\Br(K')[N].
 \end{array}
\]
The horizontal arrows are restrictions. The square commutes because
the same powers of $\tau$ and the same root of unity are used on
both sides. On the right, restriction
from $K$ followed by specialization is ordinary restriction to $K'$,
since the angular component fixes $K^\times$. As $\beta_M=\alpha_M$,
the class $\operatorname{sp}(\beta_{E^+})$ defines $\alpha_{K'}$
over $E_0$. This argument allows $\beta$ to have higher exponent
and requires no unramifiedness assumption on it.

\smallskip\noindent
\emph{The coordinate valuation.}
On $K$ use the successive valuations in $x_1,y_1,\ldots,x_r,y_r$,
keeping all unused variables in the coefficient field. This valuation
is trivial on $\C$ and has value group $\Z^{2r}$. The alternating
matrix of $\alpha$ in \cite[Theorem~1.3]{OfR} has $r$ diagonal
blocks $\left(\begin{smallmatrix}0&1\\-1&0\end{smallmatrix}\right)$.
All its elementary divisors are $1$, so part~(a) of that theorem
gives $\edBr(\alpha;2)\ge2r$ for the full Brauer functor.
Since $[K':K]$ is odd, the descent just constructed gives
\[
  2r\le\edBr(\alpha;2)\le\tdC E_0
      \le\operatorname{trdeg}_{\iota(\C)}E .
\]
The last degree is the transcendence degree of the original field
of definition over $\C$. This proves the claimed lower bound.
\end{proof}

\pdfbookmark[2]{The index by specialization of right ideals}{hbIndexSpecial}
\phantomsection\label{par:ORideals}
\begin{proof}[Alternative proof of the index formula in \eqref{eq:ORproduct} by specialization of right ideals]
We retain the diagonal forms of Lemma~\ref{lem:ORtest} but replace the
embedding \eqref{eq:ORfield} by a specialization on the family of
linear sections. Only the local ring at one point of this family
will enter the proof.

\smallskip\noindent
\emph{Local specialization.}
Let $R$ be a regular local ring with fraction field $H$ and residue
field $\kappa$, and let $\mathcal A$ be an Azumaya algebra of degree
$D$ over $R$. Then
\[
  \indBr(\mathcal A_\kappa)\mid\indBr(\mathcal A_H).
\]
Indeed, set $m=\indBr(\mathcal A_H)$. Over a field the reduced
dimensions of right ideals in a central simple algebra are the
multiples of its index between $0$ and its degree, by the matrix
description over the underlying division algebra. The scheme of
right ideals of reduced dimension $m$ is projective over $R$.
It is cut out in the Grassmannian of rank-$Dm$ subbundles of
$\mathcal A$ by the condition that right multiplication preserve
the universal subbundle. It has an $H$-point.

Choose a regular system of parameters $t_1,\ldots,t_s$ and put
$R_0=R$, $R_i=R/(t_1,\ldots,t_i)$. Each $R_i$ is a regular local
domain. Localizing $R_{i-1}$ at the height-one prime generated by
the image of $t_i$ gives a discrete valuation ring with fraction
field $\operatorname{Frac}(R_{i-1})$ and residue field
$\operatorname{Frac}(R_i)$. By properness the point specializes
successively to a $\kappa$-point, proving the divisibility
(see also the Stacks Project, tags
\href{https://stacks.math.columbia.edu/tag/00NN}{00NN} and
\href{https://stacks.math.columbia.edu/tag/0BX5}{0BX5}).

\smallskip\noindent
\emph{Descent of a right ideal.}
Write $N_0=\sum_i n_i$ and let $J$ be the union of the blocks of
ordered positions indexed by $I$. We may assume $r=|J|=r_I>0$.
Over $G=\C(T^{N_0})$ the class $(\beta_I)_G$ is represented by the
tensor product of the ruling quaternion algebras at the positions in
$J$. Its degree is $D=2^r$. Suppose it has a right ideal of reduced
dimension $m$ with $0<m<D$.

Write $\mathbf c$ for the coefficients $c_{\nu k}$ of
\eqref{eq:ORchart}. Complete this algebraically independent tuple
to a transcendence basis $\mathbf c\cup B_0$ of $\C/\overline{\Q}$
and put $k=\overline{\Q}(B_0)$. Thus $\C$ is algebraic over
$k(\mathbf c)$. The ordered product, its rank-four open and the
selected tensor of ruling algebras there are defined over
$k(\mathbf c)$. The Grassmannian point of the ideal has coordinates
given by finitely many rational functions. Their coefficients lie
in some finite extension $E/k(\mathbf c)$ inside $\C$. Hence the
ideal exists over the function field of the ordered product over $E$.

\smallskip\noindent
\emph{A regular point of the family.}
Enumerate $\mathbf c=(c_1,\ldots,c_h)$ and take the $c_1$-adic
valuation of
\[
  k(\mathbf c)=k(c_2/c_1,\ldots,c_h/c_1)(c_1).
\]
Extend it to $E$. The extension is still discrete since the
ramification index is finite. Let $V$ be its valuation ring and
$\kappa$ its residue field. All the $c_{\nu k}$ have positive value.

On the rank-four chart of Lemma~\ref{lem:ORtest} impose
\eqref{eq:ORchart} over $V$ and take the double cover choosing a
ruling. Form the $N_0$-fold product over $V$, using the same
coefficients in every position. Each incidence conic gives an
Azumaya algebra of degree two by $\mathrm{PGL}_2$-descent of $M_2$.
Let $\mathcal A$ be the tensor of their pullbacks at the positions
in $J$.

The special fiber has equations $z_\nu=0$ in every factor before
taking the ruling covers. Over the rational function field
$K_0=\kappa(x_j,y_j:1\le j\le N_0)$ take the tuple
\[
 A_j=\operatorname{diag}(1,-x_j,-y_j,x_jy_j),\qquad B_j=0 .
\]
It satisfies these equations because the pivots were chosen among
the off-diagonal entries of $A$ and the entries of $B$.
Each discriminant is a nonzero square, so the tuple lifts to the
ruling covers. At its image point $\xi$ the family is smooth over
$V$. Indeed, the Jacobian in the pivot variables is the identity
on the special fiber and the ruling covers are \'etale on this
chart. Consequently the local ring at $\xi$ is regular and flat
over $V$. Its fraction field is the function field used in the
descent step, since the generic fiber is an open subset of the
geometrically integral ordered product over $E$.

\smallskip\noindent
\emph{Division on the special fiber.}
The right ideal specializes to $\kappa(\xi)$ by the local argument
and then extends to $K_0$. But there the chosen rulings give
\[
   \mathcal A_{K_0}\cong\bigotimes_{j\in J}(x_j,y_j)_2 .
\]
This algebra is division by the least-term argument of
Lemma~\ref{lem:ORtest}, applied to the $2r$ selected variables with
all unused pairs in the coefficient field. This contradicts
$0<m<D$. Thus the ordered tensor is division, and the
corestriction bound gives
\[
  2^r=\indBr((\beta_I)_G)\mid\indBr((\beta_I)_{F_P})\mid 2^r .
\]
This proves the index formula without any assumption on the
special fiber away from $\xi$.
\end{proof}

\pdfbookmark[2]{Nonvanishing by specialization of the cup product}{hbCupSpecial}
\phantomsection\label{par:ORcup}
\begin{proof}[Alternative proof of the nonvanishing in Lemma~\ref{lem:ORtest} by specialization]
We use the same family as in the
\hyperref[par:ORideals]{specialization of right ideals}, now with
$N_0=n$ and all positions selected. We specialize the cup product
of the individual ruling classes directly.

Suppose $u^{\boxtimes n}=0$ over $\C(T^n)$. Keep the field
$k=\overline{\Q}(B_0)$ and the coefficients $\mathbf c$ of
\eqref{eq:ORchart} from the preceding proof. Since $\C$ is algebraic
over $k(\mathbf c)$ and the ordered product is geometrically integral,
its complex function field is the filtered union of the function
fields obtained over finite extensions $E/k(\mathbf c)$ in $\C$.
The ruling classes are defined over $k(\mathbf c)$ on the rank-four
open. By continuity of field cohomology with finite coefficients,
their cup product vanishes already over the function field for
some such $E$.

Extend the valuation at the coefficient origin to this $E$ and
write $V$ for its valuation ring and $\kappa$ for its residue field.
As above, the special fiber admits the tuple
\[
 A_j=\operatorname{diag}(1,-x_j,-y_j,x_jy_j),\qquad B_j=0
 \quad(1\le j\le n)
\]
over $K_0=\kappa(x_1,y_1,\ldots,x_n,y_n)$ with independent variables.
Choose a ruling at each position. The local ring $R$ of the ordered
family at the resulting image point $\xi$ is regular by the same
Jacobian and \'etaleness argument. Its fraction field is the one
over $E$ on which the cup product vanishes.

Each ruling conic defines a class in $\Br(R)[2]$. It lifts uniquely
to $H^2_{\et}(R,\mu_2)$ by Kummer since $\operatorname{Pic}(R)=0$.
Take the cup product of these lifts. Along a
\hyperref[par:regularflag]{regular flag} in $R$ the uniformizer
formula applies at every step, since $2$ is invertible in $V$.
The vanishing at the generic point therefore specializes to
vanishing in $\kappa(\xi)$ and then in $K_0$. On the diagonal tuple
each conic has class $(x_j,y_j)_2$, so this gives
\[
  \{x_1,y_1,\ldots,x_n,y_n\}=0
      \quad\text{in }H^{2n}(K_0,\F_2).
\]
Successive residues at $x_1=0,y_1=0,\ldots,x_n=0,y_n=0$ give
$1\in H^0(\kappa,\F_2)$, a contradiction.
\end{proof}

\begin{remark}\label{rem:ORseries}
For $n\ge1$ the only nonzero element of $\mathcal W_2(Z_n)$ is
$w_n$. We recall the two bounds giving $H(w_n)=n$. On the ordered
product, $\gamma_n(w_n)$ restricts to $u^{\boxtimes n}\ne0$ by
Lemma~\ref{lem:ORtest}, giving $H(w_n)\ge n$. For the reverse
inequality, write $u=\{f,g\}$. As in the proof of
Theorem~\ref{thm:ORzeta}, the pair $(f,g)$ gives a dominant rational
map $T\dashrightarrow\mathbb A^2$. Over the open where the images
of the $n$ points are distinct, marking one point is the base change
of marking its image. Thus $w_n$ comes from a degree-two class over
$K_n=\C(\Sym^n\mathbb A^2)$ by compatibility of trace with base change.
Since $\tdC K_n=2n$, we have $H^{2j}(K_n,\F_2)=0$ for $j>n$.
Naturality of divided powers gives $\gamma_j(w_n)=0$ for all such
$j$ already over $F_{Z_n}$. This proves the upper bound without
assuming injectivity of restriction to the ordered product.

Thus $b_{2,j}(Z_n)$ is one for $2\le j\le n$ and zero for $j>n$,
giving the explicit formula
\[
  \mu_{2,2}Z(T_a,t)=1+t+\sum_{n\ge2}(q_2q_3\cdots q_n)t^n.
\]
For $a=5$ the variety is a smooth Fano fourfold. It is a section
of a double symmetric determinantal locus, so the vanishing for
smooth Fano complete intersections in projective space in
Corollary~\ref{cor:rc} does not apply. This fourfold already gives
a negative answer to \cite[Question~4.2]{Shein} over $\C$.
\end{remark}

For example, $Z_1\times Z_3$ and $Z_2\times Z_2$ both have
Brauer group $(\Z/2)^2$ and maximum index $16$.
Their polynomials \eqref{eq:ORindexpoly} are respectively
$1+z+z^3+z^4$ and $1+2z^2+z^4$. Thus the distribution of the
indices separates these two stable birational types.

\subsection{Two proofs of irrationality from the indices}\label{subsec:ORrational}

The Fano examples admit a direct answer to \cite[Question~4.2]{Shein}.
Both arguments below use the same geometric input, the index
distribution \eqref{eq:ORindexpoly}. They require neither the lower
bound on essential dimension nor the divided powers and configuration
spaces used in Theorem~\ref{thm:symtrans}.

In this subsection write $R=\Z[\mathrm{SB}]$. Put $a_0=1$ and
$a_n=\langle Z_n(T_a)\rangle$ for $n\ge1$. Distinct monomials in the
coefficients $a_n$ with $n\ge1$ correspond to different multisets of sizes.
By \eqref{eq:ORindexpoly} they are distinct basis elements of $R$,
so the $a_n$ for $n\ge1$ are algebraically independent over $\Z$.
Proposition~\ref{prop:symblock} gives the same conclusion for $Y$.

\begin{prop}[Irrationality and Hankel minors]\label{prop:ORhankel}
Let $a_0=1$ and let $a_1,a_2,\ldots$ be algebraically independent
over $\Z$ in $R$. Then $A(t)=\sum_{n\ge0}a_nt^n$ is irrational
over $R$. Moreover, for every $k\ge1$ and every two strictly
increasing lists of nonnegative integers
$u_1<\cdots<u_k$ and $v_1<\cdots<v_k$,
\begin{equation}\label{eq:ORhankel}
     \det\big(a_{u_i+v_j}\big)_{1\le i,j\le k}\ne0.
\end{equation}
In particular all finite square minors of the infinite Hankel
matrix $(a_{i+j})_{i,j\ge0}$ are nonzero.
\end{prop}

Use the convention of \cite[Definition~3.1]{Shein}. A rational
expression would give $Q(t)A(t)=P(t)$ with $P,Q\in R[t]$ and
$Q(0)$ a unit. Normalize $Q(0)=1$, write
$Q(t)=1+\sum_{j=1}^d q_jt^j$ and compare coefficients to get
\[
  a_n=[t^n]P-\sum_{j=1}^{\min(n,d)}q_j a_{n-j}.
\]
We give two contradictions to this recurrence, both valid in the
presence of zero divisors.

\begin{proof}[First proof of irrationality by finite generation]
The coefficients $a_n$ belong recursively to the $\Q$-subalgebra
of $\Q[\mathrm{SB}]$ generated by the coefficients of $P,Q$.
They remain algebraically independent for $n\ge1$, by clearing
denominators and using that $R$ is free abelian on $\mathrm{SB}$.

A $\Q$-algebra generated by $m$ elements cannot contain $m+1$
algebraically independent elements. Indeed, express such elements
by polynomials of degree at most $c$ in the generators. Their
monomials of total degree at most $b$ span a space of dimension
at most $\binom{m+cb}{m}$, whereas independence requires dimension
$\binom{m+1+b}{m+1}$. These bounds are incompatible for large $b$.
\end{proof}

\begin{proof}[Proof of \eqref{eq:ORhankel} and second proof of irrationality]
Assign weight $j^2$ to $a_j$. The term of the determinant
corresponding to a permutation $\sigma$ has weight
\[
 \sum_{i=1}^k (u_i+v_{\sigma(i)})^2
  =\sum_i u_i^2+\sum_i v_i^2+2\sum_i u_i v_{\sigma(i)}.
\]
The weight depends only on the monomial, even when it contains
$a_0=1$, since that factor contributes zero. Removing an inversion
$i<j$, $\sigma(i)>\sigma(j)$ increases the weight by
$2(u_j-u_i)(v_{\sigma(i)}-v_{\sigma(j)})>0$.
Thus the identity permutation is the unique maximizer. Its
monomial occurs with coefficient $+1$, proving \eqref{eq:ORhankel}
by algebraic independence.

Now suppose $d\ge1$ and take $h\ge0$ so large that $h+d>\deg P$.
In the consecutive minor with columns
$C_j=(a_{h+i+j})_{0\le i\le d}$, $0\le j\le d$, the recurrence gives
\[
 C_d=-\sum_{j=1}^d q_j C_{d-j}.
\]
Alternating multilinearity over $R$ makes its determinant zero,
contrary to \eqref{eq:ORhankel}. If $d=0$ the recurrence forces
eventual vanishing, contradicting the one-by-one minors.
\end{proof}

For the consecutive minors there is also a direct check. In
$\det(a_{h+i+j})_{0\le i,j\le d}$ with $h\ge1$, only the reversing
permutation contributes $a_{h+d}^{d+1}$. Its coefficient is
$(-1)^{d(d+1)/2}$.

\pdfbookmark[2]{Hankel minors by Vandermonde determinants}{hbORVandermonde}
\phantomsection\label{par:ORvandermonde}
\begin{proof}[Independent proof of \eqref{eq:ORhankel} by Vandermonde determinants]
Put $x_0=1$ and form $\det(x_{u_i+v_j})$ in $\Z[x_1,x_2,\ldots]$.
For a fixed minor of size $k$, take the average of $k$ geometric
sequences with respective ratios $2^s$ for $0\le s<k$. Thus over
$\Q$ we specialize
\[
 x_m\longmapsto \frac1k\sum_{s=0}^{k-1}2^{sm},
 \qquad
 x_{u_i+v_j}\longmapsto
 \frac1k\sum_{s=0}^{k-1}(2^{u_i})^s(2^{v_j})^s .
\]
This respects $x_0=1$. The specialized matrix is $k^{-1}V_u V_v^{\,t}$,
where $(V_u)_{is}=(2^{u_i})^s$ and $(V_v)_{js}=(2^{v_j})^s$ for
$0\le s<k$. The two Vandermonde determinants give
\[
 k^{-k}\prod_{i<j}(2^{u_j}-2^{u_i})\prod_{i<j}(2^{v_j}-2^{v_i})>0.
\]
Both lists are strictly increasing, so the polynomial is nonzero.
The substitution $x_m\mapsto a_m$ for $m\ge1$ is injective by
algebraic independence. This proves \eqref{eq:ORhankel} without
extending the specialization to a homomorphism $R\to\Q$.
\end{proof}

\pdfbookmark[2]{One specialization for all Hankel minors}{hbORCauchy}
\phantomsection\label{par:ORcauchy}
\begin{proof}[Proof of \eqref{eq:ORhankel} by a single specialization for all sizes]
One specialization of the universal Hankel matrix suffices for
all the minors at once. In $\Z[x_1,x_2,\ldots]$ take
\[
 x_m\longmapsto\frac{1}{m+1}\qquad(m\ge0).
\]
This respects $x_0=1$ and gives the Hilbert matrix. For arbitrary
index lists as in Proposition~\ref{prop:ORhankel}, suppose that
a linear combination of the columns of the submatrix
$\big(1/(u_i+v_j+1)\big)_{i,j=1}^k$ with coefficients $c_j\in\Q$
vanishes. The rational function
\[
 f(z)=\sum_{j=1}^k\frac{c_j}{z+v_j+1}
\]
then vanishes at the $k$ distinct points $u_i$, none of which is a
pole. Multiplying by $\prod_j(z+v_j+1)$ gives a polynomial of degree
at most $k-1$ with these $k$ roots. It is identically zero. Evaluating
this polynomial at $-v_j-1$ gives
\[
 c_j\prod_{\ell\ne j}(v_\ell-v_j)=0.
\]
The $v_j$ are distinct, so all $c_j$ vanish. Hence every specialized
minor is nonzero, including when $k=1$. Each original determinant
is therefore a nonzero polynomial in $x_1,x_2,\ldots$, and algebraic
independence gives \eqref{eq:ORhankel} in $R$.
\end{proof}

Taking $T=T_a$ or $T=Y$ gives irrationality of $Z_{\rm SB}(T,t)$.
By \eqref{eq:shein} the same holds for $Z(T,t)$, since a unit
constant coefficient stays a unit in the quotient. Every corresponding minor of the Kapranov series is nonzero
in the Grothendieck ring, since its reduction is nonzero. These statements concern the series before inverting
$\mathbb L$ and leave convergence in the dimension completion open.

\newpage

\pdfbookmark[2]{Recurrences over rings with zero divisors}{hbHankelUnit}
\phantomsection\label{par:monic-recurrence}
\paragraph{The role of the unit constant term.}
The recurrence used above expresses the newest coefficient in terms
of earlier ones. In a ring with zero divisors a relation
$c C_d=\sum_{j<d}r_j C_j$ by itself gives only
$c\det(C_0,\ldots,C_d)=0$. For example, take
\[
 R'=\Z\times\Z[x_1,x_2,\ldots],\qquad
 b_0=(1,1),\qquad b_n=(0,x_n)\quad(n\ge1).
\]
Then $(1,0)b_n=0$ for every $n\ge1$. Yet every square minor of
$(b_{i+j})_{i,j\ge0}$ is nonzero. Projecting to the second factor
gives the sequence $1,x_1,x_2,\ldots$, for which the unique term
of highest weight survives by the proof of
Proposition~\ref{prop:ORhankel}. The \hyperref[par:ORvandermonde]{Vandermonde calculation}
and the \hyperref[par:ORcauchy]{Hilbert matrix specialization}
each give the same conclusion. In \cite[Definition~3.1]{Shein}
the denominator is invertible in the power series ring. Its constant
term is therefore a unit, so one can always solve the recurrence
for the newest coefficient.

\begin{remark}[A field-valued measure from algebraic independence]
The same hypothesis gives a third consequence. There is a homomorphism
$R\to\kappa$ to a field of characteristic zero such that the image
of $A(t)$ is transcendental over $\kappa(t)$. Indeed, localize
$\Q[\mathrm{SB}]$ at all nonzero elements of $\Q[a_1,a_2,\ldots]$.
This multiplicative set avoids zero, so the localization is nonzero.
Take its quotient by a maximal ideal. The map to the resulting field $\kappa$ embeds
$\Q(a_1,a_2,\ldots)$ because every nonzero polynomial in the $a_j$
has become a unit. We identify the $a_j$ with their images.

Extend $a_1,a_2,\ldots$ to a transcendence basis $B$ of $\kappa/\Q$.
Algebraicity over $\kappa(t)$ would imply algebraicity over
$\Q(B)(t)$ by transitivity. Choose $a_j$ absent from the finitely
many coefficients of a minimal polynomial over $\Q(B)(t)$.
Differentiation in $a_j$ on $\Q(B)((t))$ would annihilate the
series by separability, yet its derivative is $t^j$.
Composing $R\to\kappa$ with reduction modulo $\mathbb L$ gives
a motivic measure for the two examples. This construction depends
on a choice of field quotient. Theorem~\ref{thm:symtrans} supplies
an explicit measure and also treats examples for which only a
subsequence of coefficients is known to be algebraically independent.
\end{remark}

For each fixed $r\ge2$ and odd $m\ge3$, Theorem~\ref{thm:all-powers}
supplies the same algebraic independence hypothesis for $X(2,r,m)$. Thus
Proposition~\ref{prop:ORhankel} also gives nonvanishing of every
minor in \eqref{eq:ORhankel} for its stable birational series and
hence for its Kapranov series.

\clearpage

\section{Questions suggested by the comparison}\label{sec:questions}

\paragraph{Can small primes detect additional information?}
There is a precise test. The generic AHSS identifies its degree-$2a$
graded term with field cohomology. For the global filtration there is
an exact sequence
\[
 0\to\frac{J_p^{[2a]}\cap F^{2a+2}_\eta}{J_p^{[2a+2]}}
 \to\frac{J_p^{[2a]}}{J_p^{[2a+2]}}
 \to \im\big(\ku^{2a}(X;D_p)\to H^{2a}_\eta(F;D_p)\big)
 \to0 .
\]
Indeed the final arrow takes the generic leading term. It is the
ordinary edge of a global lift before Bott multiplication. Its
kernel is as displayed since odd filtration quotients vanish.
The right hand group lies in $C_p^{2a}$. In the separated range
of Proposition~\ref{prop:weights} this inclusion is equality, the
left hand term vanishes and the filtration splits. At small primes
one can look separately for failure of edge surjectivity, for a
nonzero left hand term, or for a nonsplit extension.
For $X(2,r,m)$, Theorem~\ref{thm:two-filtration} rules out all three
phenomena. The ordinary mod-two images give every graded piece,
and $J_2$ is an $\F_2$-vector space.

\pdfbookmark[2]{The obstruction to raising global filtration}{hbFiltrationGap}
\paragraph{Raising the filtration of a global lift.}
Fix $a\ge2$ and $F=\C(X)$. Inside $\ku^4_\eta(F;D_p)$ put
\[
 B_a=J_p^{[2a]}(X),\qquad
 G_a=J_p(X)\cap F^{2a}_\eta,\qquad
 \Delta_a=G_a/B_a .
\]
The quotient $\Delta_a$ compares the two filtrations at level $2a$.
The left hand term $\ObBott_a(X)$ of the exact sequence above
measures the obstruction to raising the filtration of a global lift.
If a class in $B_a$ has zero generic leading term, does it have a
global lift in filtration at least $2a+2$?

The two obstruction groups use different indices. In degree $2a$,
$\ObRed_{2a}(X)$ of Corollary~\ref{cor:full-obstruction} tests the
existence of a global mod-$p$ representative of an ordinary generic
class killed by $p$ that already has a global $D_p$-representative.
The Bott obstruction $\ObBott_a(X)$ starts with a global connective
lift whose first edge vanishes generically and asks whether its
generic Bott factor lifts to $X$ (Proposition~\ref{prop:bott-kernel}).
For instance, in degree four we compare $\ObRed_4(X)$ with
$\ObBott_2(X)$.
Propositions~\ref{prop:compare-two-obs} and~\ref{prop:common-quotients}
compare the two tests on representatives and determine when their
kernels agree. Proposition~\ref{prop:joint-intrinsic} measures what
can remain when both tests vanish. Theorem~\ref{thm:joint-minimal}
classifies the smallest finite abelian groups with prescribed
dimension of this quotient. Theorem~\ref{thm:joint-refined} sharpens
the bound by keeping track of both kernels.
For equality in the two bounds on $|A/pL|$ see
Theorems~\ref{thm:joint-quotient} and~\ref{thm:joint-refined-quotient}.
For incomparable kernels see Theorems~\ref{thm:joint-fixed-incomparable}
and~\ref{thm:joint-small-copy} and Propositions~\ref{prop:joint-small-count}
and~\ref{prop:joint-lower-copies}. Proposition~\ref{prop:joint-full-count}
counts ambient minima. At quotient equality,
Theorems~\ref{thm:joint-quotient-count} and~\ref{thm:joint-weighted} count
triples, and Theorems~\ref{thm:joint-prime-orbits} and~\ref{thm:joint-flag-orbits}
classify orbits for $s=d=0$ and $G=C_{p^2}^a\oplus C_{p^k}^b$.

\begin{prop}[The kernel between successive quotients]\label{prop:filtration-kernel}
The inclusions of the two decreasing filtrations induce a map
$\delta_a:\Delta_{a+1}\to\Delta_a$, and there is a canonical identification
\[
 \boxed{\ObBott_a(X)=\frac{B_a\cap G_{a+1}}{B_{a+1}}
       \ \cong\ \ker\bigl(\Delta_{a+1}\xrightarrow{\delta_a}\Delta_a\bigr).}
\]
In particular $\ObBott_2(X)=\Delta_3$.
\end{prop}
\begin{proof}
The rule $x+B_{a+1}\mapsto x+B_a$ is well defined since
$B_{a+1}\subseteq B_a$ and $G_{a+1}\subseteq G_a$. A class represented by $x\in G_{a+1}$
maps to zero precisely when $x\in B_a$. This gives the stated
kernel. At the first step $G_2=B_2=J_p(X)$, so $\Delta_2=0$.
\end{proof}

\newpage

\pdfbookmark[2]{Comparison of the associated graded groups}{hbGradedComparison}
\paragraph{Comparing the two associated graded groups.}
Can a class in $B_a$ have generic filtration at least $2a+2$
without belonging to $B_{a+1}$? Does every class in $G_a$ agree
modulo $G_{a+1}$ with a class in $B_a$? The kernel and cokernel
of the comparison map answer these two questions separately.

\begin{followcor}[Comparison of the graded groups]\label{cor:graded-comparison}
For each $a\ge2$ there is a natural exact sequence
\[
 \boxed{0\longrightarrow\ObBott_a(X)
 \longrightarrow B_a/B_{a+1}
 \xrightarrow{\iota_a} G_a/G_{a+1}
 \longrightarrow\operatorname{coker}\delta_a\longrightarrow0.}
\]
In particular the two filtrations agree at every level if and only if
$\ObBott_a(X)=0$ for every $a\ge2$.
\end{followcor}
\begin{proof}
The inclusions at levels $a+1$ and $a$ give a commutative diagram
with exact rows
\[
\begin{array}{ccccccccc}
0&\longrightarrow&B_{a+1}&\longrightarrow&G_{a+1}&\longrightarrow&
                 \Delta_{a+1}&\longrightarrow&0\\
 &&\big\downarrow&&\big\downarrow&&\big\downarrow{\scriptstyle\delta_a}\\
0&\longrightarrow&B_a&\longrightarrow&G_a&\longrightarrow&
                 \Delta_a&\longrightarrow&0 .
\end{array}
\]
The first two vertical maps are injective. The snake lemma and
Proposition~\ref{prop:filtration-kernel} give the sequence.
Explicitly, $\iota_a$ sends $x+B_{a+1}$ to $x+G_{a+1}$.
Its kernel is $(B_a\cap G_{a+1})/B_{a+1}$, and the final map is
the quotient onto
\[
 G_a/(B_a+G_{a+1})\cong\Delta_a/\delta_a(\Delta_{a+1}).
\]

If $B_a=G_a$ for all $a$, every $\Delta_a$ vanishes. Conversely,
if all $\ObBott_a(X)$ vanish, all the maps $\delta_a$ are
injective. Since $\Delta_2=0$, induction gives $\Delta_a=0$
for every $a\ge2$.
\end{proof}

The generic leading term identifies $\im\iota_a$ with the last
group $\im(\ku^{2a}(X;D_p)\to H^{2a}_\eta(F;D_p))$ of the first
exact sequence in this section.

\pdfbookmark[2]{A cokernel criterion for equality of the filtrations}{hbCokernelCriterion}
\begin{followcor}[The cokernel criterion]\label{cor:cokernel-test}
The following conditions are equivalent.
\[
\begin{aligned}
 &B_a=G_a &&\text{for all }a\ge2,\\
 &\ObBott_a(X)=0 &&\text{for all }a\ge2,\\
 &\operatorname{coker}\delta_a=0 &&\text{for all }a\ge2.
\end{aligned}
\]
These are also equivalent to surjectivity of every $\iota_a$.
\end{followcor}
\begin{proof}
Corollary~\ref{cor:graded-comparison} gives the first equivalence
and identifies the two cokernels. Equality of the filtrations gives
$\Delta_a=0$ at every level. Conversely, if all $\delta_a$ are
surjective, start with $\Delta_b=0$ for $2b>\dim_\C X$ by the affine
dimension bound of Section~\ref{subsec:bott-filtration}.
Descending induction along $\Delta_{a+1}\twoheadrightarrow\Delta_a$
gives $\Delta_a=0$ for every $a\ge2$.
\end{proof}

\begin{proof}[Direct proof of Corollary~\ref{cor:cokernel-test}]
Surjectivity of $\iota_a$ means $G_a=B_a+G_{a+1}$.
If this holds at every level, iteration gives $G_a=B_a+G_b$
for every $b>a$, since $B_{a+1}\subseteq B_a$. Take $2b>\dim X$
to obtain $G_a=B_a$. In the other direction of induction,
$\ObBott_a(X)=0$ means $B_a\cap G_{a+1}=B_{a+1}$.
Starting with $B_2=G_2$ gives $G_{a+1}=B_{a+1}$ successively.
Equality at all levels makes each $\iota_a$ an isomorphism, and
$\operatorname{coker}\iota_a=\operatorname{coker}\delta_a$ by
Corollary~\ref{cor:graded-comparison}.
\end{proof}

\newpage

\paragraph{A test on global representatives.}
Set $M_a=\ku^{2a}(X;D_p)$ and $N_a=N^1H^{2a}(X;D_p)$. Write
\[
 e_a:M_a\longrightarrow H^{2a}(X;D_p),\qquad
 q_a:M_a\twoheadrightarrow B_a,\quad
 q_a(x)=\operatorname{res}_\eta(\beta^{a-2}x)
\]
for the first ordinary edge and the generic Bott image, respectively.

\begin{prop}[The obstruction in ordinary cohomology]\label{prop:filtration-representatives}
There is a canonical isomorphism
\[
 \boxed{\ObBott_a(X)\ \xrightarrow{\ \sim\ }\
          \frac{e_a(M_a)\cap N_a}{e_a(\ker q_a)},\qquad
          q_a(x)+B_{a+1}\longmapsto e_a(x)+e_a(\ker q_a).}
\]
For $x\in M_a$ with $e_a(x)\in N_a$, the obstruction vanishes
precisely when one can cancel the global edge while keeping
$q_a(x)$ fixed.
\end{prop}
\begin{proof}
The generic degree-$2a$ term of $q_a(x)$ is the restriction of
$e_a(x)$. Bott multiplication identifies the coefficients in column
$2a$, and the generic spectral sequence collapses by
Lemma~\ref{lem:symbols} and passage to $D_p$ coefficients.
Since the intervening odd graded group is zero,
\[
 q_a^{-1}(B_a\cap G_{a+1})=e_a^{-1}(N_a).
\]
In particular $e_a(\ker q_a)\subseteq e_a(M_a)\cap N_a$.

Write $E=(\ku;D_p)$. The Bott cofiber sequence
$\Sigma^2 E\xrightarrow{\beta}E\to H D_p$ gives
$\ker e_a=\beta M_{a+1}$. Indeed $\beta$ induces isomorphisms on homotopy in degrees at
least two, and $\pi_1 E=0$. The cofiber therefore has just
$\pi_0=D_p$, and the quotient map induces the first edge. Since
$q_a(\beta y)=q_{a+1}(y)$, we obtain
\[
 q_a^{-1}(B_{a+1})=\ker q_a+\beta M_{a+1}.
\]
Consequently $q_a$ identifies $\ObBott_a(X)$ with the quotient
of $e_a^{-1}(N_a)$ by this sum. On the same group $e_a$ maps onto
$e_a(M_a)\cap N_a$, and the inverse image of $e_a(\ker q_a)$ is
$\ker q_a+\ker e_a$, exactly the same sum. This proves the formula. Concretely, if $e_a(x)=e_a(z)$
for some $z\in\ker q_a$, then $x-z=\beta y$ for some $y\in M_{a+1}$,
and $q_{a+1}(y)=q_a(x)$. This $y$ supplies the desired lift.
\end{proof}

\newpage

\pdfbookmark[2]{Generic Bott multiplication and coniveau}{hbConiveauEdge}
\paragraph{The first edge and coniveau.}
For a global connective class we use the same support condition as
for ordinary cohomology. Write $E=(\ku;D_p)$ and put
\[
 r_a:M_a\longrightarrow E^{2a}_\eta(F),\qquad N^1M_a=\ker r_a .
\]
Thus $x\in N^1M_a$ means that $x$ vanishes on some dense open.
Naturality gives $e_a(N^1M_a)\subseteq e_a(M_a)\cap N_a$.

\begin{followcor}[The coniveau formula]\label{cor:coniveau-edge}
Multiplication by $\beta$ on generic $E$-cohomology is injective
in every degree. For each $a\ge2$ one has $\ker q_a=N^1M_a$ and
\[
 \boxed{\ObBott_a(X)\cong
 \frac{e_a(M_a)\cap N^1H^{2a}(X;D_p)}{e_a(N^1M_a)}.}
\]
Consequently the two filtrations on $J_p(X)$ agree at every level
precisely when, for every $a\ge2$, each $u\in e_a(M_a)$ vanishing
on a dense open admits a lift in $M_a$ vanishing on a dense open.
\end{followcor}

\begin{proof}[Proof of Corollary~\ref{cor:coniveau-edge} and a second proof of Proposition~\ref{prop:filtration-representatives}]
In place of generic degeneration we use the sphere classes of
Lemma~\ref{lem:symbols} and the Bott exact sequence.

\emph{Lifting the ordinary generic classes.}
The edge $E^j_\eta(F)\to H^j_\eta(F;D_p)$ is onto for every $j$.
For $j>0$, represent a class on an open of finite CW type. Since
$D_p$ is the filtered union of its finite cyclic subgroups, the class
comes from a finite coefficient stage. By Lemma~\ref{lem:symbols},
after shrinking it is a sum of pullbacks of classes on $S^j$ with
these coefficients. Each summand lifts after coefficient inclusion,
since
\[
 \widetilde E^j(S^j)\longrightarrow\widetilde H^j(S^j;D_p)
\]
is the identity on $D_p$ under suspension. For $j=0$ use constants,
and for $j<0$ the target is zero.

\emph{Cancelling a generic Bott power.}
The cofiber sequence $\Sigma^2 E\xrightarrow{\beta}E\to H D_p$
gives, by exactness of filtered colimits over opens,
\[
 E^j_\eta(F)\longrightarrow H^j_\eta(F;D_p)
 \longrightarrow E^{j+3}_\eta(F)
 \xrightarrow{\beta}E^{j+1}_\eta(F).
\]
Surjectivity of the first arrow proves injectivity of the last.
In particular $q_a=\beta^{a-2}r_a$ has kernel $N^1M_a$.
Section~\ref{subsec:bott-filtration} identifies generic filtration
$2a+2$ in $E^4_\eta(F)$ with the image of $\beta^{a-1}$ by applying
the connective-cover calculation on each open and taking the colimit.
Hence, for $x\in M_a$,
\[
\begin{aligned}
 q_a(x)\in G_{a+1}
 &\iff \beta^{a-2}r_a(x)\in\beta^{a-1} E^{2a+2}_\eta(F)\\
 &\iff r_a(x)\in\beta E^{2a+2}_\eta(F)
 \iff e_a(x)\in N_a .
\end{aligned}
\]
The last step uses exactness at $E^{2a}_\eta(F)$ and naturality
of the edge. We have cancelled Bott multiplication only after
restriction to the generic point.

\emph{The inverse on representatives.}
For $u\in e_a(M_a)\cap N_a$ choose $x$ with $e_a(x)=u$ and send
$[u]$ to $q_a(x)+B_{a+1}$. Choose likewise $x'$ over $u'$. If
$u'-u=e_a(z)$ with $z\in N^1M_a$, then $x'-x-z$ has zero global
edge. Global Bott exactness gives
$x'-x-z=\beta y$ for some $y\in M_{a+1}$, whence
$q_a(x')-q_a(x)=q_{a+1}(y)$. The map is therefore well defined
and additive. The equivalence above proves surjectivity. If
$q_a(x)=q_{a+1}(y)$, then $x-\beta y\in N^1M_a$ has edge $u$,
so $[u]=0$. This proves injectivity and recovers the isomorphism
of Proposition~\ref{prop:filtration-representatives} in the reverse
direction. Corollary~\ref{cor:graded-comparison} gives the final
criterion.
\end{proof}

\newpage

\pdfbookmark[2]{Reduction and Bott obstructions on representatives}{hbComparedObs}
\paragraph{Comparing the two obstruction groups.}
Fix $s=2a\ge4$. For this comparison abbreviate
\[
 \begin{aligned}
 A&=H^{2a}(X;D_p),& N&=N^1A,& C&=A/N=C_p^{2a}(X),\\
 H&=e_a(M_a),& L&=H\cap N,& L_0&=e_a(N^1M_a).
 \end{aligned}
\]
Write $D=(H+N)/N\subseteq C$. Then $L_0\subseteq L$ and
$V_{2a}(X)=D[p]$. Recall from Section~\ref{subsec:evaluation} that
$\ObRed_{2a}(X)=(N\cap pA)/pN$ under the map $\delta_X$.

\begin{detailprop}[Comparison on representatives]\label{prop:compare-two-obs}
Taking the edge of a lift identifies $B_a/B_{a+1}$ with $H/L_0$
and identifies the exact sequences
\[
 \begin{aligned}
 0&\longrightarrow\ObBott_a(X)\longrightarrow B_a/B_{a+1}
                   \longrightarrow D\longrightarrow0,\\
 0&\longrightarrow L/L_0\longrightarrow H/L_0
                   \longrightarrow D\longrightarrow0.
 \end{aligned}
\]
For $v\in D[p]$ choose $h\in H$ over $v$. The class $[ph]\in L/pL$
is independent of $h$. The maps induced by $L\hookrightarrow N$
and $L\twoheadrightarrow L/L_0$ send it respectively to
\[
 \begin{aligned}
 \delta_X(v)&=ph+pN &&\text{in }N/pN,\\
 \partial_a(v)&=ph+(L_0+pL) &&\text{in }L/(L_0+pL)
             \simeq\ObBott_a(X)/p\ObBott_a(X).
 \end{aligned}
\]
The first vanishes exactly when $v$ has a global mod-$p$
representative. The second vanishes exactly when $v$ lifts to
$(B_a/B_{a+1})[p]$.
\end{detailprop}
\begin{proof}
For $x\in M_a$ the map is $q_a(x)+B_{a+1}\mapsto e_a(x)+L_0$.
By generic Bott injectivity and global Bott exactness,
\[
 q_a^{-1}(B_{a+1})=N^1M_a+\beta M_{a+1}
                 =N^1M_a+\ker e_a=e_a^{-1}(L_0).
\]
This gives the isomorphism. Restricting the edge to the generic
point gives $D$ and its kernel is $L/L_0$ by
Corollary~\ref{cor:coniveau-edge}. Since $pv=0$, we have $ph\in L$.
Changing $h$ adds an element of $L$, so $[ph]$ is well defined.
The two formulas follow by mapping $0\to L\to H\to D\to0$ into
$0\to N\to A\to C\to0$ and onto the second row above.
Indeed $ph\in pN$ exactly when some $h-n$, $n\in N$, lies in
$A[p]$. The image of $A[p]$ in $C$ is $\mathcal W_{2a}(X)$. A lift $h-\ell+L_0$ with $\ell\in L$ is killed by
$p$ exactly when $ph-p\ell\in L_0$. Such an $\ell$ exists precisely
when $ph\in L_0+pL$.
\end{proof}

The image $\delta_X(D[p])\subseteq\ObRed_{2a}(X)$ is canonically
isomorphic to $\mathcal Q_{2a}(X)$. The map $\partial_a$ is the
connecting map for multiplication
by $p$ on the graded exact sequence. It tests the order of a possible
graded lift. The full Bott obstruction instead tests whether a fixed
generic connective value can be represented one filtration step higher.

\paragraph{Two abstract examples.}
Take $A=H=\Z/p^2$ and $N=L_0=pA$. Then $(N\cap pA)/pN$ has order
$p$ while $L/L_0=0$. Conversely, take
\[
 A=\Z/p^2\oplus\Z/p,\quad N=\Z/p^2\oplus0,\quad
 H=\langle(1,1)\rangle,\quad L_0=0 .
\]
Here $A[p]\to C$ is onto, so reduction gives zero. But
$L=\langle(p,0)\rangle$ has order $p$ and $\partial_a$ sends the
generator of $D$ to the nonzero class of $(p,0)$. These examples
concern abelian groups alone. They separate the two tests formally
and make no assertion of geometric realization.

\newpage

\pdfbookmark[2]{Common quotient for the two obstruction maps}{hbCommonQuotients}
\begin{detailprop}[A common quotient for the two tests]\label{prop:common-quotients}
In the notation of Proposition~\ref{prop:compare-two-obs} put
\[
 U=L\cap pH,\qquad R=U\cap pN,\qquad S=U\cap(L_0+pL).
\]
Then $pL\subseteq R\cap S$. The two tests on $D[p]$ factor through
the same surjection
\[
 \chi:D[p]\longrightarrow U/pL,\qquad h+N\longmapsto ph+pL,
 \qquad \ker\chi=\im\big(H[p]\to D[p]\big).
\]
There are canonical identifications
\[
 \boxed{\mathcal Q_{2a}(X)\ \simeq\ \delta_X(D[p])\ \simeq\ U/R,
 \qquad \im\partial_a\ \simeq\ U/S.}
\]
Under these identifications the joint image of $(\delta_X,\partial_a)$
is the image of the first map in the short exact sequence
\[
 0\longrightarrow U/(R\cap S)
   \xrightarrow{\ \Delta\ } U/R\oplus U/S
   \xrightarrow{\ d\ } U/(R+S)\longrightarrow0,
\]
where $\Delta$ is the diagonal map and $d$ takes the difference.
The kernels of the two tests on $D[p]$ agree exactly when $R=S$.
Moreover, $R\cap S=pL$ if and only if every $v\in D[p]$ with
$\delta_X(v)=0$ and $\partial_a(v)=0$ has a representative in $H[p]$.
\end{detailprop}

\begin{proof}
If $v=h+N\in D[p]$ with $h\in H$, then $ph\in U$. Any other
such $h$ differs by an element of $L$, so $\chi$ is well defined.
Conversely every $u\in U$ equals $ph$ for some $h\in H$, and
$ph\in N$ gives $h+N\in D[p]$. This proves surjectivity.
Moreover $ph=p\ell$ for some $\ell\in L$ precisely when one can
replace $h$ by a representative $h-\ell$ killed by $p$.

By Proposition~\ref{prop:compare-two-obs}, the two maps out of $U/pL$
send $u+pL$ to $u+pN$ and $u+(L_0+pL)$, respectively. Their kernels
are $R/pL$ and $S/pL$. This proves the image formulas, since
$\mathcal Q_{2a}(X)$ is the quotient of $D[p]$ by the kernel of
$\delta_X$ on $D[p]$. In particular no injectivity of $L/pL\to N/pN$
is required.

Since $\chi$ is onto, equality of the two kernels on $D[p]$ is
equivalent to $R/pL=S/pL$, hence to $R=S$. Taking their intersection
gives
\[
 \frac{\ker(\delta_X|_{D[p]})\cap\ker\partial_a}{\im(H[p]\to D[p])}
 \ \simeq\ \frac{R\cap S}{pL}.
\]
This proves the last assertion. The joint image consists of all
pairs $(u+R,u+S)$ with $u\in U$, which is precisely $\im\Delta$.

Finally $\Delta$ is injective and $d$ is well defined and onto.
If $d(x+R,y+S)=0$, write $x-y=r+s$ with $r\in R$ and $s\in S$.
Then $x-r=y+s$ represents both components. This proves exactness.
\end{proof}

\pdfbookmark[2]{Simultaneous vanishing without a lift killed by p in H}{hbThirdExample}
\begin{detailexample}[Simultaneous vanishing]\label{ex:joint-vanishing}
In the two preceding abstract examples one has respectively
$(R,S)=(0,U)$ and $(R,S)=(U,0)$. For a third example take
\[
 A=\Z/p^2\oplus\Z/p,\quad N=\Z/p^2\oplus0,\quad
 H=\langle(1,1)\rangle,\quad L_0=L=\langle(p,0)\rangle .
\]
Now $U=R=S=L$ and $pL=0$. For the generator $v=(1,1)+N$ of
$D\simeq\Z/p$, the representative $(0,1)$ in $A$ is killed by $p$,
and so is $(1,1)+L_0$ in $H/L_0$. Thus both tests vanish. Yet
$\chi(v)=(p,0)+pL\ne0$. Indeed $H[p]=L$ maps to zero in $D$.
This example concerns abelian groups alone. We make no claim of
geometric realization.
\end{detailexample}

\newpage

\pdfbookmark[2]{An intrinsic formula for simultaneous vanishing}{hbJointIntrinsic}
\paragraph{Representatives killed by \texorpdfstring{$p$}{p} in the edge image.}
The two tests may use different representatives. To ask when a
single $h\in H[p]$ suffices, we work with the underlying abelian
groups. Fix a prime $p$, subgroups $H,N$ of an abelian group $A$,
and $L_0\subseteq L=H\cap N$. Put $D=(H+N)/N$. As in
Proposition~\ref{prop:compare-two-obs}, write
\[
 \delta(h+N)=ph+pN,\qquad
 \partial(h+N)=ph+(L_0+pL)
 \quad(h\in H,\ ph\in N).
\]
These maps on $D[p]$ take values in $N/pN$ and $L/(L_0+pL)$.
In the geometric setting they are $\delta_X|_{D[p]}$ and
$\partial_a$. Define
\[
 \mathcal E=
 \frac{\ker\delta\cap\ker\partial}{\im(H[p]\to D[p])}.
\]
Both kernels contain $\im(H[p]\to D[p])$, so $\mathcal E$ is an
$\F_p$-vector space. It vanishes precisely when every class passing
both tests has a representative in $H$ killed by $p$.

\begin{detailprop}[An intrinsic formula]\label{prop:joint-intrinsic}
There are canonical isomorphisms
\[
 \boxed{\quad\mathcal E\simeq\frac{R\cap S}{pL}
 \simeq\frac{pH\cap pN\cap L_0}{pL\cap L_0}\quad}
\]
with $R,S$ as in Proposition~\ref{prop:common-quotients}.
\end{detailprop}
\begin{proof}
The first isomorphism is induced by $\chi$ in
Proposition~\ref{prop:common-quotients}, whose proof uses only the
subgroup inclusions. Since $pH\cap pN\subseteq L$, we have
$R=pH\cap pN$. Also $pL\subseteq R$, so
\[
 R\cap S=R\cap(L_0+pL)=(R\cap L_0)+pL.
\]
Indeed, if $u_0+p\ell\in R$ with $u_0\in L_0$ and $\ell\in L$,
then $u_0\in R$. The second isomorphism follows by reduction
modulo $pL$ on $R\cap L_0$, with kernel $pL\cap L_0$.

Explicitly, given $h+N$ in both kernels, choose $\ell\in L$ with
$ph-p\ell\in L_0$. Then $u=p(h-\ell)\in pH\cap pN\cap L_0$
represents the corresponding class on the right. Conversely, for
$u=ph=pn\in L_0$ with $h\in H$ and $n\in N$, take the class of
$h+N$ in $\mathcal E$. Changing $h$ over $u$ adds an element
of $H[p]$, and adding $p\ell\in pL\cap L_0$ to $u$ allows us to
replace $h$ by $h+\ell$.
\end{proof}

\pdfbookmark[2]{The exact sequence on simultaneous representatives}{hbJointExact}
\begin{proof}[Second proof of Proposition~\ref{prop:joint-intrinsic} by an exact sequence]
Put $J=pH\cap pN\cap L_0$. For every abelian group $A$ we have
the exact sequence
\[
 0\longrightarrow pL\cap L_0\longrightarrow J
 \xrightarrow{\ \theta\ }\mathcal E\longrightarrow0,\qquad
 \theta(ph)=[h+N]\quad(h\in H).
\]
Indeed, $ph\in J$ puts $h+N$ in both kernels. Two choices of $h$
differ by an element of $H[p]$, so $\theta$ is well defined and
additive. If $\theta(ph)=0$, then $h-z\in N$ for some $z\in H[p]$.
Thus $h-z\in L$ and $ph=p(h-z)\in pL\cap L_0$. Conversely,
$\theta(p\ell)=0$ whenever $\ell\in L$ and $p\ell\in L_0$.

For surjectivity take $h+N$ in both kernels. Then $ph\in pN$ and
$ph=u+p\ell$ for $u\in L_0$, $\ell\in L$. Hence
$u=p(h-\ell)\in J$ and $\theta(u)=[h+N]$. Changing $\ell$ changes
$u$ by an element of $pL\cap L_0$. The map induced by $\chi$
on $\mathcal E$ sends $\theta(u)$ to $u+pL$. This proves directly
that the two identifications agree.
\end{proof}

\newpage

\pdfbookmark[2]{Two distinct nonzero kernels}{hbTwoKernels}
\begin{detailexample}[Two distinct nonzero kernels]\label{ex:two-kernels}
In $A=(\Z/p^2)^2\oplus\Z/p$ with standard generators $e_1,e_2,f$ put
\[
 H=\langle e_1+f,e_2\rangle,\qquad
 N=\langle e_1,pe_2\rangle,\qquad L_0=\langle p(e_1+e_2)\rangle .
\]
An element $x(e_1+f)+ye_2$ lies in $N$ exactly when both $x$ and
$y$ are divisible by $p$. Thus $L=pH=H[p]=U$ and $pL=0$. We get
$R=pN=\langle pe_1\rangle$ and $S=L_0$, two distinct lines.
Use $e_1+f+N,e_2+N$ as a basis of $D=D[p]$. Modulo $pN$ we have
$pe_1=0$, whereas modulo $L_0$ we have $pe_1=-pe_2$. Taking the
class of $pe_2$ as a basis in each image gives
\[
 \delta(x,y)=y,\qquad \partial(x,y)=y-x,
\]
so the kernels are the lines $y=0$ and $y=x$. The two values can
be prescribed independently. The common kernel is zero and hence
$\mathcal E=0$.
\end{detailexample}

The joint map to the two images has determinant $1$ and inverse
$(a,b)\mapsto(a-b,a)$, even at $p=2$. Here $\im\delta$ is the line
generated by $pe_2+pN$ in the two-dimensional space $N/pN$.

\paragraph{Why the intersection in the denominator is necessary.}
In Example~\ref{ex:two-kernels} keep $A,H,L_0$ and enlarge $N$ to
$\langle e_1,e_2\rangle$. Membership in this new $N$ requires only
$p\mid x$. Thus $L=\langle pe_1,e_2\rangle$ and
\[
 pL=\langle pe_2\rangle,\qquad
 J=pH\cap pN\cap L_0=L_0,\qquad pL\cap L_0=0 .
\]
The exact sequence gives $\mathcal E\simeq\Z/p$. In this case
$pL$ is not contained in $J$, so $J/pL$ would be undefined.

\paragraph{How large must the ambient group be?}
For each basis vector of $\mathcal E$ choose $ph=pn$ in $L_0$ as
above. Modulo $pL$ the element $n$ contributes a cyclic group of
order $p^2$ and $h-n$ a factor of order $p$. The key point is that
all these contributions are independent.

\pdfbookmark[2]{Sharp minimality and classification of finite examples}{hbJointMinimal}
\begin{detailthm}[Sharp minimality and classification]\label{thm:joint-minimal}
Suppose $A$ is finite abelian. Put $d=\dim_{\F_p}\mathcal E$.
Then $A/pL$ contains a subgroup isomorphic to
$(\Z/p^2)^d\oplus\F_p^d$. In particular
\[
 \boxed{\qquad |A|\ \ge\ |A/pL|\ \ge\ p^{3d}.\qquad}
\]
Equality $|A|=p^{3d}$ holds if and only if $(A,N,H,L_0)$ is
isomorphic to the direct sum of $d$ copies of
Example~\ref{ex:joint-vanishing}. Explicitly, with
$M_d=(\Z/p^2)^d$ and $\rho:M_d\to\F_p^d$ reduction modulo $p$,
the unique configuration at equality is
\[
 \begin{aligned}
 A_*&=M_d\oplus\F_p^d,& N_*&=M_d\oplus0,\\
 H_*&=\{(x,\rho(x)):x\in M_d\},& L_{0,*}&=pM_d\oplus0 .
 \end{aligned}
\]
An isomorphism carries $N,H,L_0$ to the respective indicated
subgroups of $A_*$.
\end{detailthm}
\begin{proof}
\emph{Choosing simultaneous representatives.}
By Proposition~\ref{prop:joint-intrinsic} choose
$u_1,\ldots,u_d\in pH\cap pN\cap L_0$ whose classes modulo $pL$
form a basis of $(R\cap S)/pL$. Choose
\[
 h_i\in H,\qquad n_i\in N,\qquad ph_i=pn_i=u_i,\qquad
 t_i=h_i-n_i\in A[p].
\]
The classes $t_i+N=h_i+N$ in $D[p]$ are independent, since their
images under $\chi$ are the independent classes $u_i+pL$.

\emph{A subgroup of the required order.}
Use bars for images in $\bar A=A/pL$, so in particular
$\overline{L_0}=(L_0+pL)/pL$. Put
$M=\langle\bar n_1,\ldots,\bar n_d\rangle$ and
$T=\langle\bar t_1,\ldots,\bar t_d\rangle$.
Each $\bar n_i$ is killed by $p^2$, since $u_i\in L$.
In a relation $\sum_i a_i\bar n_i=0$, multiplication by $p$
gives $\sum_i a_i\bar u_i=0$. Thus $p\mid a_i$ for all $i$.
Writing $a_i=pb_i$ in the original relation gives
$\sum_i b_i\bar u_i=0$, so $p^2\mid a_i$ for all $i$.
Consequently $M\simeq(\Z/p^2)^d$. Independence modulo $N$ gives
$T\simeq\F_p^d$ and $T\cap\bar N=0$. Since $M\subseteq\bar N$,
\[
 B=M\oplus T\subseteq\bar A,\qquad |B|=p^{3d}.
\]
Thus $|A/pL|$ is a multiple of $p^{3d}$, proving the bound.

\emph{Recovering the distinguished subgroups.}
We have $B\cap\bar N=M$. Given $b\in B\cap\bar H$, subtract a
linear combination of $\bar h_i=\bar n_i+\bar t_i$ to cancel its
$T$ component. The remainder lies in $M\cap\bar H$, hence in
$\bar N\cap\bar H=\bar L$ since $pL$ lies in both $N$ and $H$.
As $p\bar L=0$, the remainder belongs to
$M[p]=pM=\langle\bar u_i\rangle$. Each $\bar u_i=p\bar h_i$
also lies in $\overline{L_0}$. We conclude that
\[
 B\cap\bar H=\langle\bar n_i+\bar t_i:1\le i\le d\rangle,
 \qquad B\cap\overline{L_0}=B\cap\bar L=pM .
\]
In the coordinates given by $\bar n_i$ and $\bar t_i$, a sum
$\sum_i a_i\bar h_i$ has coordinates $(x,\rho(x))$ with
$x=(a_i\bmod p^2)_i$. Thus the three intersections inside $B$
are exactly the subgroups displayed in the statement.

\emph{Equality.}
If $|A|=p^{3d}$, then $|B|\le |A/pL|\le |A|$ forces $pL=0$
and $B=A$. Conversely, in the displayed configuration
$L=L_0=pH=pN=pM_d\oplus0$ and $pL=0$. The intrinsic formula gives
$\dim_{\F_p}\mathcal E=d$, and $|A_*|=p^{3d}$.
\end{proof}

In particular the least possible order for $\mathcal E\ne0$ is
$p^3$, with Example~\ref{ex:joint-vanishing} unique up to isomorphism
at that order. This classification concerns abstract abelian groups.
It makes no assertion of geometric realization.

\pdfbookmark[2]{Counting the labelled triples at minimum order}{hbJointCount}
\begin{detailprop}[Counting the triples at equality]\label{prop:joint-count}
Fix $A=M_d\oplus\F_p^d$ as in Theorem~\ref{thm:joint-minimal}.
The number of ordered triples $(H,N,L_0)$ in this group with
$\dim_{\F_p}\mathcal E=d$, before taking isomorphism classes, is
\[
 \boxed{\quad p^{d^2}|\GL_d(\F_p)|
       =p^{d^2}\prod_{i=0}^{d-1}(p^d-p^i).\quad}
\]
They form a single orbit under $\Aut(A)$.
\end{detailprop}
\begin{proof}
Write $W=\F_p^d$ and let $\rho:M_d\to W$ be reduction.
The equality case gives $pH=pN=L_0=L=pA$ and $|H|=|N|=|M_d|$.
For $x\in M_d$ choose $(y,w)\in H$ with $py=px$.
Then $x-y\in M_d[p]=pM_d$, so $(x-y,0)\in H$.
Thus projection $H\to M_d$ is surjective, hence an isomorphism.
The same argument applies to $N$.

Every homomorphism $M_d\to W$ factors uniquely through $\rho$.
Consequently $H$ and $N$ are the graphs of $a\rho$ and $b\rho$
for unique $a,b\in\End_{\F_p}(W)$. The projection of their intersection
is $\rho^{-1}(\ker(a-b))$. It equals $pM_d$ precisely when $a-b$
is invertible. Conversely, for any such pair, setting $L_0=pA$
gives $pH=pN=L=L_0$ and $pL=0$, so
Proposition~\ref{prop:joint-intrinsic} gives dimension $d$.

There are $p^{d^2}$ choices of $b$. The columns of $a-b$ form an
ordered basis, giving the product in the formula. The orbit assertion
follows from Theorem~\ref{thm:joint-minimal}.
\end{proof}

For instance, when $p=2$ and $d=2$, there are $16\cdot6=96$
triples in the fixed group. For $d=0$ the empty product gives the
unique triple in the trivial group.

\newpage

\pdfbookmark[2]{The sharp bound with both kernels prescribed}{hbJointRefined}
\paragraph{Keeping track of the two kernels.}
Write $C_n=\Z/n\Z$. For finite $A$ put
\[
 V=U/pL,\quad R'=R/pL,\quad S'=S/pL,\qquad
 (m,r,s,d)=\bigl(\dim V,\dim R',\dim S',\dim(R'\cap S')\bigr)
\]
over $\F_p$. By Propositions~\ref{prop:common-quotients}
and~\ref{prop:joint-intrinsic}, $\chi$ maps $D[p]$ onto $V$,
the two kernels are the inverse images of $R',S'$, and
$d=\dim\mathcal E$. In particular $r+s-d=\dim(R'+S')\le m$.

\begin{detailthm}[Sharp bound for prescribed dimensions]\label{thm:joint-refined}
For finite abelian $A$ one has
\[
 \boxed{\qquad p^{2m+r}\mid |A/pL|,\qquad 2m+r\ge 3d.\qquad}
\]
For every quadruple of nonnegative integers satisfying
$d\le\min(r,s)$ and $r+s-d\le m$, the least possible $|A|$
is $p^{2m+r}$. Up to isomorphism preserving $N,H,L_0$ there is
exactly one configuration of this order.
\end{detailthm}
\begin{proof}
\emph{The indices.}
Since $H\cap N=L$, the formula for the order of $H+N$ gives
\[
 |A/pL|=[A:H+N]\,|H/L|\,|N/L|\,|L/pL|.
\]
Multiplication by $p$ maps $H/L$ onto $pH/pL$, which contains
$V$, and $N/L$ onto $pN/pL$, which contains $R'$. Also $V\le L/pL$.
Thus the last three orders are divisible by $p^m,p^r,p^m$,
respectively. Both $m$ and $r$ are at least $d$. This also proves the
numerical bound in Theorem~\ref{thm:joint-minimal} independently.

\emph{Attainment.}
Let $A=C_{p^2}^m\oplus C_p^r$ with standard generators $h_i,f_j$
in the respective factors. Take
\[
 \begin{aligned}
 H&=\langle h_1,\ldots,h_m\rangle,\qquad
 N=pH+\langle h_j+f_j:1\le j\le r\rangle,\\
 L_0&=\langle ph_i:1\le i\le d\ \text{or}\ r<i\le r+s-d\rangle .
 \end{aligned}
\]
Vanishing of the $f_j$ coordinates forces each coefficient of
$h_j+f_j$ to be divisible by $p$. Hence $L=pH$, $pL=0$,
$V=pH$, $R'=pN=\langle ph_1,\ldots,ph_r\rangle$ and $S'=L_0$.
These give the required dimensions, with empty spans understood as zero.

\emph{Uniqueness.}
If $|A|=p^{2m+r}$, then $pL=0$, $A=H+N$ and the three orders
attain their respective minima. Thus $V=L=pH$, $R'=pN$ and
$S'=L_0$. Multiplication by $p$ identifies $H/L$ with $V$ and
$N/L$ with $R'$. Choose a basis $u_1,\ldots,u_m$ of $V$ by
extending a basis of $R'\cap S'$ first to $R'$, then adjoining
a basis of a complement of $R'\cap S'$ in $S'$, then completing
in $V$. Lift $u_i=ph_i$ in $H$ and $u_j=pn_j$ in $N$ for $j\le r$.
The $h_i$ generate $H$ modulo $L$ and their multiples generate $L$.
As $p^2H=0$ and $|H|=p^{2m}$, they identify $H$ with $C_{p^2}^m$.
The $f_j=n_j-h_j$ are killed by $p$ and project to a basis of
$A/H\simeq N/L$. They span a complement to $H$ and give precisely
the displayed model.
\end{proof}

\pdfbookmark[2]{Minimum order for incomparable kernels}{hbIncomparable}
\begin{detailcor}[Incomparable kernels]\label{cor:joint-incomparable}
If neither kernel contains the other, then $|A|\ge p^5$.
Example~\ref{ex:two-kernels} is unique at equality up to isomorphism.
\end{detailcor}
\begin{proof}
Since $\chi$ is onto, $R'$ and $S'$ are incomparable. Thus
$m\ge2$ and $r\ge1$. Equality forces $m=2$, $r=1$ and two
distinct lines, so $(m,r,s,d)=(2,1,1,0)$. Apply
Theorem~\ref{thm:joint-refined} and Example~\ref{ex:two-kernels}.
\end{proof}

Distinct nonzero kernels can be nested. For $A=H=C_{p^2}\oplus C_p$
and $N=L_0=pA$, one has $D[p]=A/pA$. Since $pN=0$, the map
$\delta$ is multiplication by $p$ from $A/pA$ onto $pA$, while
$\partial=0$. Thus one kernel is a line and the other is all of $D[p]$.

\newpage

\pdfbookmark[2]{Classifying equality for the quotient alone}{hbJointQuotient}
\paragraph{Equality for the quotient alone.}
The bound in Theorem~\ref{thm:joint-minimal} involves two orders.
For instance, take $N=C_{p^3}$ in the first factor of
$A=N\oplus C_p$, let $H$ be the graph of reduction modulo $p$,
and put $L_0=pN$. Then $L=pH=pN=L_0$, $pL=p^2N\ne0$, and
$\mathcal E\simeq pN/p^2N$. Thus
\[
 d=1,\qquad |A/pL|=p^3,\qquad |A|=p^4 .
\]
The cyclic summands of $N$ can have arbitrarily large exponents.
A part of order prime to $p$ may also disappear in the quotient.

\begin{detailthm}[Classification of quotient equality]\label{thm:joint-quotient}
Let $A$ be finite abelian and $d=\dim_{\F_p}\mathcal E$.
Write $N=N_p\oplus N_{p'}$ for its $p$-primary and prime-to-$p$
parts. Then $|A/pL|=p^{3d}$ if and only if the configuration is
isomorphic to a configuration of the following form. Embed $N$ in
the first factor and write $q:N\to N/pN$ for the quotient map.
\[
 \begin{aligned}
 N_p&=\bigoplus_{i=1}^{d} C_{p^{e_i}},\qquad e_i\ge2,\qquad
             K\le N_{p'},\\
 A&=N\oplus(N/pN),\qquad H=\{(x,q(x)):x\in N\},\\
 L_0&=(pN_p\oplus K)\oplus0 .
 \end{aligned}
\]
The complete invariants are the multiset of exponents $e_i$ and
the isomorphism class of the pair $(N_{p'},K)$.
\end{detailthm}
\begin{proof}
\emph{Recovering $N$ and $L_0$.}
Equality forces $m=r=s=d$ in Theorem~\ref{thm:joint-refined}.
In its index formula $[A:H+N]=1$ and each of the other three
factors equals $p^d$. Thus $V=R'=S'=L/pL$, and multiplication
by $p$ induces isomorphisms from $H/L$ and $N/L$ onto $L/pL$.
Indeed each image contains $L/pL$ and the orders coincide. Hence
\[
 A=H+N,\qquad L=pH=pN=L_0+pL,\qquad H[p]\subseteq L .
\]
In particular $|N/pN|=|pN/p^2N|=p^d$. A cyclic $p$-primary
summand contributes a factor $p$ to the first order and to the
second only if its order is at least $p^2$. This gives the asserted
exponents. Since multiplication by $p$ is onto $L/L_0$, this finite
group has order prime to $p$. Thus $L_0$ contains $pN_p$, and
$L=pN=pN_p\oplus N_{p'}$ gives $K=L_0\cap N_{p'}$.

\emph{Recovering the graph.}
For $h\in H$ choose $n\in N$ with $pn=ph$. Then $h-n\in A[p]$,
so $A[p]\to A/N$ is onto. A linear section gives a complement
$T\le A[p]$ to $N$. Since $H[p]\subseteq L$, we have $H\cap T=0$.
Also $|H|=|N|$, so projection identifies $H$ with $N$. The resulting
map $N\to T$ is onto because $A=H+N$, and its kernel is $L=pN$.
Identifying $T$ with $N/pN$ gives the graph.

\emph{Converse and uniqueness.}
In the displayed model $L=pN=pH$ and $pL=p^2N$.
Proposition~\ref{prop:joint-intrinsic} gives
$\mathcal E\simeq pN_p/p^2N_p$, and
$|A/pL|=|N/p^2N|\,|N/pN|=p^{3d}$. An isomorphism of configurations
preserves the indicated data by restriction to $N$ and $L_0$.
Conversely an isomorphism of the data gives an isomorphism of
the groups $N$ carrying $K$ to its counterpart. Its direct sum
with the induced map modulo $p$ preserves the graph and both
remaining distinguished subgroups.
\end{proof}

The order of the subgroup removed in passing to the quotient is
\[
 \frac{|A|}{p^{3d}}=|pL|=|N_{p'}|\,p^{\sum_{i=1}^{d}(e_i-2)} .
\]
Thus $|A|=p^{3d}$ precisely when $N_{p'}=0$ and all $e_i=2$.
This gives a second proof of the equality classification in
Theorem~\ref{thm:joint-minimal}. For $d=0$ quotient equality allows
any finite abelian $A=H=N$ of order prime to $p$, with any $L_0\le N$.

\newpage

\pdfbookmark[2]{Exact factorization of the refined bound}{hbJointFactors}
\paragraph{How far is a configuration from the minimum?}
Continue with a finite abelian group $A$ and the labelled subgroups
$H,N,L_0$. Recall that $L=H\cap N$, $L_0\le L$ and
\[
 U=L\cap pH,\qquad R=pH\cap pN,\qquad S=U\cap(L_0+pL).
\]
In $L/pL$ the space $V=U/pL$ has dimension $m$. Its subspaces
$R'=R/pL$ and $S'=S/pL$ have dimensions $r$ and $s$ and meet in
dimension $d=\dim_{\F_p}\mathcal E$. The order of $A/pL$ has a
lower bound depending only on $m,r$. We first account for every
factor in the ratio to that bound.

\begin{detailprop}[Exact factorization]\label{prop:joint-factors}
One has
\[
 \boxed{\begin{aligned}
 \frac{|A/pL|}{p^{2m+r}}
  ={}&[A:H+N]\,[L:U]\,[pH:U]\,[pN:R]\\
     &{}\cdot[H[p]:L[p]]\,[N[p]:L[p]] .
 \end{aligned}}
\]
In particular $|A/pL|=p^{2m+r}$ if and only if
\[
 A=H+N,\qquad L=pH,\qquad pN\le L,\qquad
 H[p],N[p]\le L .
\]
For $|A|=p^{2m+r}$ the additional condition is $pL=0$.
\end{detailprop}
\begin{proof}
The surjection $H/L\to pH/pL$ induced by multiplication by $p$
has kernel $(H[p]+L)/L\simeq H[p]/L[p]$. Indeed $ph=p\ell$
with $\ell\in L$ precisely when $h-\ell\in H[p]$. The same
calculation applies to $N$. Taking orders gives
\[
 \begin{aligned}
 |H/L|&=[H[p]:L[p]]\,[pH:U]\,p^m,\\
 |N/L|&=[N[p]:L[p]]\,[pN:R]\,p^r,\\
 |L/pL|&=[L:U]\,p^m .
 \end{aligned}
\]
Substitute in $|A/pL|=[A:H+N]\,|H/L|\,|N/L|\,|L/pL|$.
Every index is a positive integer. The two indices involving $U$
are both one exactly when $L=pH$. In that case $pN=R$ means
$pN\le L$. The remaining conditions follow from $|A|=|pL|\,|A/pL|$
and $L[p]=H[p]\cap N[p]$.
\end{proof}

\pdfbookmark[2]{The minimal configuration inside the quotient}{hbJointSubgroup}
\paragraph{An independent subgroup proof of the refined bound.}
The subgroup construction of Theorem~\ref{thm:joint-minimal}
can retain both subspaces $R'$ and $S'$, including the directions
outside their intersection. Write bars for images in $\bar A=A/pL$.

\begin{detailthm}[The minimal configuration inside the quotient]\label{thm:joint-inside}
There exists a subgroup $B\le\bar A$ isomorphic to
$C_{p^2}^m\oplus C_p^r$ such that
\[
 (B,\ B\cap\bar N,\ B\cap\bar H,\ B\cap\overline{L_0})
\]
is the configuration of Theorem~\ref{thm:joint-refined} for
$(m,r,s,d)$, up to an isomorphism respecting the labels.
\end{detailthm}
\begin{proof}
Since $pL$ lies in $H,N,pH,pN$, we have
\[
 \bar H\cap\bar N=\bar L,\qquad
 V=p\bar H\cap\bar L,\qquad R'=p\bar H\cap p\bar N,\qquad
 S'=V\cap\overline{L_0}.
\]
Here $\overline{L_0}=(L_0+pL)/pL$, whether or not $pL\le L_0$.

Choose a basis $u_1,\ldots,u_m$ of $V$ starting with the $d$ common
directions and extending them to a basis of $R'$. Next append a basis
of a complement of $R'\cap S'$ in $S'$ and complete in $V$.
Thus $S'$ is spanned by the $u_i$ with $i\le d$ or
$r<i\le r+s-d$. Choose $h_i\in\bar H$ and $n_j\in\bar N$ with
\[
 ph_i=u_i\quad(1\le i\le m),\qquad pn_j=u_j\quad(1\le j\le r).
\]
Let $M=\langle h_i\rangle$ and $T=\langle n_j-h_j\rangle$.
Since $p\bar L=0$, each $h_i$ is killed by $p^2$.
In a relation $\sum_i a_i h_i=0$, multiplication by $p$ shows
$p\mid a_i$ for all $i$. Substituting $a_i=pb_i$ gives
$\sum_i b_i u_i=0$, so $p^2\mid a_i$. Thus $M\simeq C_{p^2}^m$
and $M[p]=pM=V$.

Each $n_j-h_j$ is killed by $p$. If $\sum_j a_j(n_j-h_j)$ lies
in $\bar H$, then $\sum_j a_j n_j\in\bar L$. Multiplying by $p$
gives $\sum_j a_j u_j=0$. Hence $T\simeq C_p^r$ and
$T\cap\bar H=0$. Set $B=M\oplus T$. We claim that
\[
 \begin{aligned}
 B\cap\bar H&=M, & B\cap\bar L&=V,\\
 B\cap\bar N&=V+\langle n_1,\ldots,n_r\rangle,
 & B\cap\overline{L_0}&=S'.
 \end{aligned}
\]
Indeed $T\cap\bar H=0$ and $V\le\bar L$, so
$M\cap\bar L=M[p]=V$. For $b\in B\cap\bar N$, subtract a
combination of the $n_j$ to cancel its $T$ coordinate. The
remainder lies in $M\cap\bar N=V$, proving the third identity.
The last follows from $\overline{L_0}\le\bar L$.
Taking $f_j=n_j-h_j$ gives the asserted model.
\end{proof}

In particular $p^{2m+r}\mid |A/pL|$. If $|A|=p^{2m+r}$ then
$pL=0$ and $B=A$, which recovers uniqueness in
Theorem~\ref{thm:joint-refined}. In general $B$ need not be a direct
summand. For $A=H=C_{p^3}$, $N=p^2A$, $L_0=0$ we have $pL=0$,
$m=1$, $r=0$. The only subgroup of order $p^2$ is $pA$, which
contains the unique subgroup of order $p$.

\pdfbookmark[2]{Incomparable kernels at fixed obstruction dimension}{hbJointFixed}
\begin{detailthm}[Incomparable kernels at fixed dimension]\label{thm:joint-fixed-incomparable}
Suppose neither of $\ker\delta,\ker\partial$ contains the other.
For $d=\dim_{\F_p}\mathcal E$ one has
\[
 \boxed{\qquad p^{3d+5}\mid |A/pL|,\qquad |A|\ge p^{3d+5}.\qquad}
\]
For every $d\ge0$ the minimum $|A|=p^{3d+5}$ is attained by
exactly one configuration up to isomorphism preserving $N,H,L_0$.
It is the direct sum of $d$ copies of Example~\ref{ex:joint-vanishing}
and one copy of Example~\ref{ex:two-kernels}.
\end{detailthm}
\begin{proof}
The kernels are the inverse images of $R',S'$ under the surjection
$\chi:D[p]\to V$. Thus neither contains the other precisely when
$r>d$ and $s>d$. It follows that
\[
 r,s\ge d+1,\qquad m\ge r+s-d\ge d+2,\qquad 2m+r\ge 3d+5 .
\]
The divisibility follows from Theorem~\ref{thm:joint-inside}.
At $|A|=p^{3d+5}$ we must have $pL=0$ and
$(m,r,s,d)=(d+2,d+1,d+1,d)$.

The four dimensions add under direct sums, since all the sums,
intersections and multiplication maps defining the spaces are
coordinatewise. Examples~\ref{ex:joint-vanishing}
and~\ref{ex:two-kernels} have quadruples $(1,1,1,1)$ and $(2,1,1,0)$
and orders $p^3$ and $p^5$, respectively. Their stated direct sum
therefore has the required dimensions, incomparable kernels and
order $p^{3d+5}$. Uniqueness follows from
Theorem~\ref{thm:joint-refined}.
\end{proof}

For $d=0$ this gives Corollary~\ref{cor:joint-incomparable}.
In Example~\ref{ex:two-kernels} put
\[
 h_1=e_1+f,\qquad h_2=e_1+f+e_2,\qquad f_1=-f .
\]
Then $e_1=h_1+f_1$, $e_2=h_2-h_1$ and $f=-f_1$. Thus
$H=\langle h_1,h_2\rangle$, $N=pH+\langle h_1+f_1\rangle$ and
$L_0=\langle ph_2\rangle$, also for $p=2$.

\newpage

\pdfbookmark[2]{Classification for the refined quotient bound}{hbJointRefinedQuotient}
\paragraph{Equality for the refined quotient bound.}
Theorem~\ref{thm:joint-quotient} concerns $|A/pL|=p^{3d}$.
We now allow $2m+r>3d$. We describe the extra data needed to
recover $A$ and the three labelled subgroups from a configuration
of minimum order in the quotient.

\begin{detailthm}[Refined quotient classification]\label{thm:joint-refined-quotient}
Fix $(m,r,s,d)$ as in Theorem~\ref{thm:joint-refined}.
The configurations with $|A/pL|=p^{2m+r}$ are classified by
triples $(G,P,B)$ up to the equivalence below.

Let $G$ be a finite abelian group with
$G_p\simeq\bigoplus_{i=1}^{m}C_{p^{e_i}}$, $e_i\ge2$,
and arbitrary prime-to-$p$ part. Write $q:G\to G/pG$ for the
quotient and $b:G/pG\xrightarrow{\sim}pG/p^2G$ for multiplication
by $p$. Choose an $r$-dimensional subspace $P\le G/pG$ and a
subgroup $B\le pG$ such that
\[
 Q=b^{-1}\bigl((B+p^2G)/p^2G\bigr),\qquad
 \dim Q=s,\qquad \dim(P\cap Q)=d .
\]
The corresponding configuration is
\[
 \boxed{\begin{aligned}
 A&=G\oplus P,& H&=G\oplus0,\\
 N&=\{(x,t)\in G\oplus P:q(x)=t\},& L_0&=B\oplus0 .
 \end{aligned}}
\]
Two triples $(G,P,B)$ and $(\widetilde G,\widetilde P,\widetilde B)$
are equivalent if and only if there is an isomorphism
$a:G\to\widetilde G$ such that
\[
 a(B)=\widetilde B,\qquad \bar a(P)=\widetilde P,
 \qquad \bar a:G/pG\longrightarrow\widetilde G/p\widetilde G .
\]
\end{detailthm}
\begin{proof}
\emph{Verification.}
Each cyclic factor of $G_p$ contributes one dimension to both
spaces of $b$, and multiplication by $p$ is onto $pG/p^2G$.
Thus $b$ is an isomorphism. In the model $L=pG\oplus0$ and
$pL=p^2G\oplus0$, so $|A/pL|=|G/p^2G|\,|P|=p^{2m+r}$.
Under $b$ the spaces $V,R',S'$ correspond to $G/pG,P,Q$.
Indeed $pN/pL=b(P)$ and $S'=(B+p^2G)/p^2G$ in the first factor.

\emph{Recovery.}
Suppose $|A/pL|=p^{2m+r}$. Proposition~\ref{prop:joint-factors}
gives $A=H+N$, $L=pH$, $pN\le L$ and $H[p],N[p]\le L$.
Multiplication by $p$ therefore identifies $H/L$ with $L/pL$
and $N/L$ with $pN/pL$. Taking $G=H$ gives
$|G/pG|=|pG/p^2G|=p^m$. As in Theorem~\ref{thm:joint-quotient},
this forces the indicated cyclic factors. Take $B=L_0$ and
$P=b^{-1}(pN/pL)$. Since $V=L/pL$, these data have the required
dimensions.

Choose a basis $t_j$ of $P$ and lift each $t_j$ to $h_j\in H$.
Since $b(t_j)\in pN/pL$ and $pL\le pN$, there is $n_j\in N$
with $pn_j=ph_j$. The classes $n_j+L$ form a basis of $N/L$
because their images $b(t_j)$ form a basis of $pN/pL$.
The differences $n_j-h_j$ are killed by $p$ and project to a basis
of $A/H\simeq N/L$. Consequently the linear map $\sigma:P\to A[p]$
given by $\sigma(t_j)=n_j-h_j$ induces an isomorphism $P\to A/H$.
It follows that
\[
 \Phi:G\oplus P\xrightarrow{\sim}A,\qquad
 \Phi(x,t)=x+\sigma(t).
\]
The subgroup specified by $q(x)=t$ is generated by $pG\oplus0$
and the $(h_j,t_j)$, since subtracting a combination of the latter
kills the second coordinate and leaves the first in $\ker q$.
Its image under $\Phi$ is $L+\langle n_j\rangle=N$. The first
factor maps to $H$ and $B\oplus0$ maps to $L_0$.

\emph{Equivalence.}
A labelled isomorphism restricts to an isomorphism of $H$
preserving $L_0$ and carrying $pN/pL$ to the corresponding subspace.
By naturality of multiplication by $p$, its reduction carries
$P=b^{-1}(pN/pL)$ to $\widetilde P$. Conversely the map
$(x,t)\mapsto(a(x),\bar a(t))$ carries all three subgroups
of the model to their counterparts.
\end{proof}

\newpage

\paragraph{Two checks on the classification.}
For $m=r=s=d$ we have $P=G/pG$ and $B+p^2G=pG$.
Multiplication by $p$ on $pG/B$ is then onto, so $B=pG_p\oplus K$
for some $K\le G_{p'}$. The involution $(x,t)\mapsto(x,q(x)-t)$
takes $N$ to the first factor and $H$ to the graph in
Theorem~\ref{thm:joint-quotient}. In general $Q$ cannot replace $B$.
For $G=C_{p^3}$ and $P=0$, both $B=0$ and $B=p^2G$ give $Q=0$,
but the resulting $L_0$ have different orders.

\pdfbookmark[2]{Enumeration at the refined ambient minimum}{hbJointFullCount}
\paragraph{How many triples realize the minimum?}
For the rest of the count fix the ambient group itself.
Write $\GaussP{n}{k}$ for the number of $k$-dimensional
subspaces of $\F_p^n$. Counting ordered independent $k$-tuples
in $\F_p^n$ and dividing by the number of ordered bases of each
$k$-plane gives
\[
 \GaussP{n}{k}=\prod_{i=0}^{k-1}\frac{p^n-p^i}{p^k-p^i}
 \qquad(0\le k\le n).
\]
The empty product and $|\GL_0(\F_p)|$ are both one.

\begin{detailprop}[Enumeration at the refined minimum]\label{prop:joint-full-count}
For an admissible quadruple $(m,r,s,d)$, the number of ordered
triples $(H,N,L_0)$ realizing it in the fixed group
$A=C_{p^2}^m\oplus C_p^r$ is
\[
 \boxed{\displaystyle
 p^{mr+(r-d)(s-d)}|\GL_r(\F_p)|\,
 \GaussP{m}{r}\GaussP{r}{d}\GaussP{m-r}{s-d}.}
\]
These triples form one orbit under $\Aut(A)$.
\end{detailprop}
\begin{proof}
\emph{Choosing $H$.}
Let $E=pA$ and $W=A/pA$. Multiplication by $p$ gives a surjection
$\mu:W\to E$ with kernel $T=A[p]/pA$ of dimension $r$.
At the minimum $pL=0$, $A=H+N$, $pN\le L=pH$ and $H[p],N[p]\le L$
by Proposition~\ref{prop:joint-factors}. Hence $E=L$, and
$X=H/E$ maps isomorphically to $E$ by $\mu$. Thus $X$ is the image
of a unique linear section $x:E\to W$. There are $p^{mr}$ such
sections, since they differ by arbitrary maps $E\to T$.

\emph{Choosing $N$.}
The space $Y=N/E$ complements $X$, and $\mu$ maps $Y$
isomorphically onto the $r$-plane $P=pN$ in $E$. Hence
\[
 Y=\{x(v)+\gamma(v):v\in P\}
\]
for a unique linear map $\gamma:P\to T$. The condition $Y\cap X=0$
means that $\gamma$ is injective, hence an isomorphism.
Conversely each such choice gives a complement. This contributes
$\GaussP{m}{r}|\GL_r(\F_p)|$ possibilities. Full inverse images
of $X,Y$ in $A$ recover $H,N$ with $H\cap N=E$, $pH=E$ and $pN=P$.

\emph{Choosing $L_0$.}
We have $V=E$, $R'=P$ and $S'=L_0$. Choose $I=L_0\cap P$
of dimension $d$ in $P$ and the image $J$ of $L_0$ in $E/P$
of dimension $s-d$. For $\pi:E/I\to E/P$, the subspace $L_0/I$
is the image of a unique section of $\pi^{-1}(J)\to J$.
These sections differ by arbitrary maps $J\to P/I$. Thus there are
$\GaussP{r}{d}\GaussP{m-r}{s-d}p^{(s-d)(r-d)}$ choices.
Multiplying gives the formula. The orbit assertion follows from
Theorem~\ref{thm:joint-refined}.
\end{proof}

For $m=r=s=d$ we recover Proposition~\ref{prop:joint-count}.
For incomparable kernels at the minimum in
Theorem~\ref{thm:joint-fixed-incomparable}, the quadruple
$(d+2,d+1,d+1,d)$ gives
\[
 p^{(d+2)(d+1)+1}|\GL_{d+1}(\F_p)|
 \GaussP{d+2}{d+1}\GaussP{d+1}{d}.
\]
At $d=0$ this is $p^3(p^2-1)$, giving $24$ triples at $p=2$
and $216$ at $p=3$. These results concern abstract abelian groups
and make no assertion of geometric realization.

\newpage

\pdfbookmark[2]{Counting minimal subgroups in the quotient}{hbJointCopies}
\paragraph{Counting the subgroups inside a given quotient.}
Fix $A,H,N,L_0$ and again use bars for images in $\bar A=A/pL$.
A subgroup $B_*\le\bar A$ inherits the three labels by intersection
with $\bar H,\bar N,\overline{L_0}$. We first count distinct subgroups
giving the model of Theorem~\ref{thm:joint-inside} for the full
quadruple $(m,r,s,d)$.

\begin{detailprop}[Number of minimal subgroups]\label{prop:joint-copies}
The number of such $B_*$ is
\[
 \boxed{\displaystyle
 [\bar H[p]:V]^m[\bar N[p]:V]^r
   = [L:U]^{m+r}[H[p]:L[p]]^m[N[p]:L[p]]^r.}
\]
\end{detailprop}
\begin{proof}
Fix the adapted basis $u_1,\ldots,u_m$ of $V$ once and for all.
In Theorem~\ref{thm:joint-inside} each lift $h_i$ of $u_i$ under
multiplication by $p$ varies by $\bar H[p]$, and each lift $n_j$
of $u_j$ for $j\le r$ varies by $\bar N[p]$. The subgroup generated
by all these lifts contains $V$. Adding elements of $V$ to any lifts
leaves it unchanged. Conversely, for two choices generating the same $B_*$,
the differences of corresponding lifts lie in
\[
 (B_*\cap\bar H)[p]=V=(B_*\cap\bar N)[p],
\]
by the intersection formulas of that theorem.

To see that every copy occurs, take any $B_*$ with the prescribed
labels. In the model the common intersection of the first two labels
is $p(B_*\cap\bar H)$ and contains $p(B_*\cap\bar N)$. Thus these
two images lie in $V$ and $R'$, respectively. Their dimensions are
$m$ and $r$, so they equal $V$ and $R'$. We may therefore lift the
fixed basis inside the copy. The resulting subgroup has order
$p^{2m+r}=|B_*|$. This proves the first count, with independent
choices for each lift. Finally $\bar H[p]=(H[p]+L)/pL$, since
$ph\in pL$ exactly when $h\in H[p]+L$. Taking the index over
$U/pL$ and doing the same for $N$ proves the second expression.
\end{proof}

\pdfbookmark[2]{The fixed-d minimum as a subgroup}{hbJointSmallCopy}
\paragraph{Keeping only the directions needed for incomparability.}
Put $a=r-d$, $b=s-d$ and $c=m-r-s+d$. If the kernels are
incomparable then $a,b\ge1$ and $c\ge0$. The identity
\[
 2m+r=3d+5+3(a-1)+2(b-1)+2c
\]
shows that the minimum keeps all common directions and just one
direction exclusive to each of $R',S'$. We can select these
directions inside the given configuration.

\begin{detailthm}[The minimum for incomparable kernels as a subgroup]\label{thm:joint-small-copy}
If the kernels are incomparable, $\bar A$ contains a subgroup of
order $p^{3d+5}$ whose inherited labels give the unique minimum in
Theorem~\ref{thm:joint-fixed-incomparable}.
\end{detailthm}
\begin{proof}
Put $I=R'\cap S'$. Choose $u\in R'\setminus I$ and $v\in S'\setminus I$.
Their classes are independent modulo $I$. In
$W=I\oplus\F_pu\oplus\F_pv$ the intersections with $R',S'$ are
$I\oplus\F_pu$ and $I\oplus\F_pv$. In the construction of
Theorem~\ref{thm:joint-inside} lift a basis of $I$ followed by $u,v$
in $\bar H$, and the same list without $v$ in $\bar N$.
Let $M$ be generated by the first list of lifts and $Y$ by $W$
and the second list. The prescribed images in each list are independent
in $W$, so $M[p]=Y[p]=W$, and $M\cap Y=W$ since
$p\bar L=0$. Hence $B_W=M+Y$ has order
$|M||Y|/|W|=p^{2(d+2)+(d+1)}$. As $M\cap\bar N=Y\cap\bar H=W$,
the two induced subgroups are exactly $M,Y$. Thus
\[
 B_W\cap\bar L=p(B_W\cap\bar H)=W,\qquad
 p(B_W\cap\bar N)=I\oplus\F_pu .
\]
Moreover $B_W\cap\overline{L_0}=W\cap S'=I\oplus\F_pv$.
Thus its quadruple is $(d+2,d+1,d+1,d)$ and its kernels are
incomparable, as required.
\end{proof}

\newpage

\pdfbookmark[2]{Reconstruction by a retraction}{hbJointRetract}
\paragraph{A second reconstruction at quotient equality.}
Return to $|A/pL|=p^{2m+r}$. In the proof of
Theorem~\ref{thm:joint-refined-quotient} the lifts can be matched
exactly. Indeed, if $ph_j=pn'_j+p\ell_j$ with $n'_j\in N$ and
$\ell_j\in L$, then $n_j=n'_j+\ell_j$ belongs to $N$ and
$pn_j=ph_j$. The following argument recovers the model without
choosing these pairs.

\begin{proof}[Independent proof of the reconstruction in Theorem~\ref{thm:joint-refined-quotient}]
By Proposition~\ref{prop:joint-factors}, $A=H+N$, $L=pH$,
$pN\le L$ and $H[p],N[p]\le L$. Thus $pA=pH$, so for every
$x\in A$ some $h\in H$ satisfies $px=ph$. This gives $A=H+A[p]$.
Choose an $\F_p$-linear retraction $e:A[p]\to H[p]$. Put
\[
 \pi:A\longrightarrow H,\qquad \pi(h+z)=h+e(z)
       \quad(h\in H,\ z\in A[p]).
\]
The ambiguity in the decomposition lies in $H[p]$, on which $e$
is the identity. Hence $\pi$ is a well-defined retraction and
$p\pi(x)=px$ for every $x$.

Put $G=H$, $B=L_0$, and let $q:G\to G/pG$ be reduction.
Multiplication by $p$ gives $b:G/pG\xrightarrow{\sim}pG/p^2G$
because $G[p]\le pG$. Take $P=b^{-1}(pN/pL)$. For $n\in N$,
\[
 b(q(\pi(n)))=p\pi(n)+pL=pn+pL.
\]
Since multiplication
by $p$ identifies $N/L$ with $pN/pL$, the map $q\pi$ on $N$
induces an isomorphism $N/L\to P$. Thus
$\psi(h+n)=q(\pi(n))$ is well defined on $H+N=A$ because the
choice of $n$ is unique modulo $L$. This homomorphism has kernel
$H$ and image $P$. Now
\[
 (\pi,\psi):A\longrightarrow G\oplus P
\]
is injective since $\pi$ fixes $H$, and is onto since $|A|=|H||P|$.
It carries $H,L_0$ to $G\oplus0,B\oplus0$. The image of $N$ lies
in the subgroup $q(x)=t$. For each $t\in P$ the solutions $x$
form one coset of $pG=L$, so this subgroup has order
$|L||P|=|N|$. This recovers all three labels.
\end{proof}

\pdfbookmark[2]{All labelled isomorphisms and the stabilizer}{hbJointIsom}
\begin{detailprop}[All labelled isomorphisms]\label{prop:joint-isom}
Between the models for $(G,P,B)$ and
$(\widetilde G,\widetilde P,\widetilde B)$ every labelled
isomorphism has a unique expression
\[
 (x,t)\longmapsto\bigl(a(x)+\lambda(t),\bar a(t)\bigr),
 \qquad \lambda\in\operatorname{Hom}_{\F_p}(P,\widetilde G[p]),
\]
where $a:G\to\widetilde G$ is an isomorphism with
$a(B)=\widetilde B$ and $\bar a(P)=\widetilde P$. All such choices work.
For $K=\{a\in\Aut(G): a(B)=B,\ \bar a(P)=P\}$ one has
\[
 \boxed{\Aut(A;H,N,L_0)\simeq
   \operatorname{Hom}_{\F_p}(P,G[p])\rtimes K,\qquad
   a\cdot\lambda=a\lambda(\bar a|_P)^{-1}.}
\]
\end{detailprop}
\begin{proof}
Preserving $H$ gives a triangular map $(a(x)+\lambda(t),u(t))$
with $a,u$ isomorphisms on the first factor and the quotient.
Preserving $L_0$ says $a(B)=\widetilde B$. Since $pP=0$, the image
of $\lambda$ lies in $\widetilde G[p]\le p\widetilde G$,
the last inclusion following from the orders of the cyclic
$p$-primary factors.
For each $t\in P$ take $x$ with $q(x)=t$. Preserving $N$ forces
$u(t)=\bar a(t)$ by reduction modulo $p$. Conversely the displayed
maps are invertible and carry each label onto its counterpart.

For automorphisms, the kernel of restriction to $H$ consists of
the shears $s_\lambda(x,t)=(x+\lambda(t),t)$. The diagonal maps
$D_a(x,t)=(a(x),\bar a(t))$ give a section over $K$. The action
follows from
\[
 D_a s_\lambda D_a^{-1}(x,t)
   =\bigl(x+a\lambda((\bar a|_P)^{-1}t),t\bigr).
 \qedhere
\]
\end{proof}

\newpage

\pdfbookmark[2]{Orbit sizes for the quotient classification}{hbJointOrbitSize}
\paragraph{Orbit sizes and the count at the ambient minimum.}
Write $g_i=|\GL_i(\F_p)|$, with $g_0=1$. At quotient equality we
first compute the size of each orbit of ordered triples in the
fixed group $A$. This gives a second proof of
Proposition~\ref{prop:joint-full-count} and also applies when
$pL\ne0$.

\begin{detailprop}[Orbit size at quotient equality]\label{prop:joint-orbit-size}
For data $(G,P,B)$ of Theorem~\ref{thm:joint-refined-quotient}
identify $A=G\oplus P$ with $G\oplus C_p^r$ by any choice of
basis of $P$. With $K$ as in Proposition~\ref{prop:joint-isom},
the orbit of the associated triple under $\Aut(A)$ has size
\[
 \boxed{\quad p^{mr}g_r[\Aut(G):K].\quad}
\]
\end{detailprop}
\begin{proof}
Put $T=\F_p^r$. In the decomposition $G\oplus T$, an endomorphism
has blocks
\[
 \begin{pmatrix}u&v\\w&z\end{pmatrix},\qquad
 u\in\End(G),\quad v:T\to G[p],\quad
 w:G/pG\to T,\quad z\in\End(T),
\]
where the lower left block is composed with reduction.
Since $G[p]\le pG$, the reduction modulo $pA$ is block lower triangular.
This reduction is invertible precisely when $\bar u$ and $z$ are
invertible. On a finite abelian $p$-group $X$, surjectivity of $f$
modulo $pX$ gives $X=f(X)+p^kX$ for every $k$ by iteration,
so $f$ is invertible. On the prime-to-$p$ part only $u$ acts.
Consequently the original matrix is invertible exactly when
$u\in\Aut(G)$ and $z\in\GL(T)$, with $v,w$ arbitrary.
Both $G[p]$ and $G/pG$ have dimension $m$, so
\[
 |\Aut(A)|=|\Aut(G)|g_rp^{2mr}.
\]
The stabilizer has order $p^{mr}|K|$ by
Proposition~\ref{prop:joint-isom}. Division proves the assertion.
\end{proof}

\pdfbookmark[2]{A second proof of the minimum count}{hbJointOrbitProof}
\begin{proof}[Orbit--stabilizer proof of Proposition~\ref{prop:joint-full-count}]
At the ambient minimum, $G=C_{p^2}^m$. Multiplication by $p$
identifies $G/pG$ with $pG$, so $B$ corresponds to the $s$-plane
$Q=b^{-1}(B)$. Every change of basis of $G/pG$ lifts to an
automorphism of $G$ by lifting its matrix modulo $p^2$.
The ordered pair $P,Q$ is determined up to a change of basis by
$r,s,d$, as is seen by extending a basis of $P\cap Q$ first in
each subspace and then in $G/pG$. Thus the triples form one orbit.

Put $a=r-d$, $b_0=s-d$, $c=m-r-s+d$. In the adapted basis the
stabilizer $K_0$ of $P,Q$ in $\GL_m(\F_p)$ has block sizes
$d,a,b_0,c$ and the form
\[
 \begin{pmatrix}
 *&*&*&*\\0&*&0&*\\0&0&*&*\\0&0&0&*
 \end{pmatrix},
 \qquad |K_0|=g_dg_ag_{b_0}g_c\,p^{da+db_0+dc+ac+b_0c}.
\]
Indeed the diagonal blocks are invertible and the indicated
off-diagonal blocks are free. Since $K$ is the full inverse image
of $K_0$, the preceding orbit formula gives
\[
 p^{mr}g_r\frac{g_m}{|K_0|}
 =p^{mr+(r-d)(s-d)}g_r
   \GaussP{m}{r}\GaussP{r}{d}\GaussP{m-r}{s-d},
\]
using $\GaussP{n}{k}=g_n/(g_kg_{n-k}p^{k(n-k)})$.
This also covers blocks of size zero.
\end{proof}

\newpage

\pdfbookmark[2]{Counting all triples at quotient equality}{hbJointQuotientCount}
\paragraph{Counting all triples at quotient equality.}
Fix an admissible $(m,r,s,d)$ and a group $A=G\oplus C_p^r$ with
$G$ as in Theorem~\ref{thm:joint-refined-quotient}. This exhausts
the possible ambient groups. The isomorphism type of $G$ is forced
by $A$ since the $r$ cyclic factors of order $p$ in the primary
decomposition all come from the second summand.
Define
\[
 b_s(G)=\#\{B\le pG:\dim_{\F_p}((B+p^2G)/p^2G)=s\}.
\]

\begin{detailthm}[Enumeration at quotient equality]\label{thm:joint-quotient-count}
The number of ordered triples $(H,N,L_0)$ in this fixed $A$
realizing $(m,r,s,d)$ and satisfying $|A/pL|=p^{2m+r}$ is
\[
 \boxed{\displaystyle
 p^{mr+(r-d)(s-d)}g_r\,b_s(G)\,
 \GaussP{s}{d}\GaussP{m-s}{r-d}.}
\]
Put $F=p^2G$ and $t_C=\dim_{\F_p}\bigl((F/C)[p]\bigr)$ for $C\le F$. Then
\[
 b_s(G)=\sum_{C\le F}p^{s t_C}\GaussP{m-t_C}{s},
\]
where a Gaussian coefficient is zero if its lower index exceeds
its upper index.
\end{detailthm}
\begin{proof}
By Theorem~\ref{thm:joint-refined-quotient} the orbits of triples
correspond to the $\Aut(G)$-orbits of data $(P,B)$. For each
representative, $[\Aut(G):K]$ counts its orbit of data. Summing the orbit
sizes in Proposition~\ref{prop:joint-orbit-size} gives $p^{mr}g_r$
times the number of actual pairs $(P,B)$. Each $B$ counted by
$b_s(G)$ determines an $s$-plane $Q$. For $P$ choose $P\cap Q$
in $Q$ and the image of $P$ in $(G/pG)/Q$, of dimensions $d$
and $r-d$. As in Proposition~\ref{prop:joint-full-count}, the
remaining choices are sections differing by maps from that image
to $Q/(P\cap Q)$. This gives the two Gaussian coefficients and
$p^{(r-d)(s-d)}$.

To compute $b_s(G)$, fix $C=B\cap F$. Then $B/C$ is an $s$-plane
in $X[p]$, where $X=pG/C$, disjoint from $(F/C)[p]$.
Indeed $pB\le B\cap p^2G=C$ and $B/C\simeq(B+F)/F$. Conversely
the inverse image in $pG$ of any such plane meets $F$ exactly in
$C$ and has image of dimension $s$ modulo $F$.
Since $C\le p^2G$, $X/pX\simeq pG/p^2G$ and
$|X[p]|=|X/pX|=p^m$. Choose the image of the plane in
$X[p]/(F/C)[p]$ and lift by a section, with $p^{s t_C}$
choices. Summing over all $C$, including their prime-to-$p$
parts, proves the formula.
\end{proof}

When $p^2G=0$, $b_s(G)=\GaussP{m}{s}$. Counting the same pairs
of planes in the reverse order recovers Proposition~\ref{prop:joint-full-count}.

\pdfbookmark[2]{Four orbits at quotient equality}{hbJointFour}
\begin{detailexample}[Four orbits at quotient equality]\label{ex:joint-four-orbits}
Take $p=2$, $G=C_4\oplus C_8$, $A=G\oplus C_2$ and
$(m,r,s,d)=(2,1,0,0)$. Here $F=4G\simeq C_2$.
Since $Q=0$, either $B=0$ or $B=F$. Each allows all three lines
$P\le G/2G$, giving $4\cdot2\cdot3=24$ triples.
Here $|A|=64$ and $|A/pL|=32$.

Let $e,f$ generate $C_4,C_8$, respectively. The line
$\langle\bar e\rangle=(G[4]+2G)/2G$ is invariant under $\Aut(G)$.
The automorphism $e\mapsto e$, $f\mapsto f+e$ interchanges the
other two lines modulo $2G$. Both choices of $B$ are invariant.
Thus for each $B$ the two orbits of data have sizes $1,2$.
Proposition~\ref{prop:joint-orbit-size} multiplies each size by
$2^{2}g_1=4$. Each entry below is the size of one orbit of triples.
\[
 \begin{array}{c|cc}
     &P=\langle\bar e\rangle
     &P\in\{\langle\bar f\rangle,\langle\bar e+\bar f\rangle\}\\ \hline
   B=0&4&8\\
   B=F&4&8
 \end{array}
\]
Thus equality for the quotient can give several orbits even for a
fixed group and a fixed quadruple.
\end{detailexample}

\newpage

\pdfbookmark[2]{Counting embedded minima for incomparable kernels}{hbJointSmallCount}
\paragraph{How many copies attain the minimum for fixed $d$?}
Proposition~\ref{prop:joint-copies} counts subgroups retaining all
four dimensions. We now retain only $d$ and incomparability.
Fix $A,H,N,L_0$, use bars for images in $\bar A=A/pL$, and put
\[
 I=R'\cap S',\qquad h=\dim_{\F_p}\bar H[p],\qquad
 n=\dim_{\F_p}\bar N[p].
\]
The three labels on a subgroup of $\bar A$ are again obtained by
intersection with $\bar H,\bar N,\overline{L_0}$.

\begin{detailprop}[Number of embedded minima at fixed dimension]\label{prop:joint-small-count}
Suppose the two kernels are incomparable. The number of distinct
subgroups of $\bar A$ with the inherited minimal configuration of
Theorem~\ref{thm:joint-fixed-incomparable} is
\[
 \boxed{\displaystyle
 \GaussP{r-d}{1}\GaussP{s-d}{1}
 p^{(d+2)(h-d-2)+(d+1)(n-d-2)}.}
\]
\end{detailprop}
\begin{proof}
\emph{Recovering the two lines.}
Write $M=B_*\cap\bar H$ and $Y=B_*\cap\bar N$ for such a subgroup
$B_*$. In the minimal model $B_*=M+Y$ and
\[
 W=M\cap Y=pM=M[p]=Y[p],\qquad J=pY,\qquad
 Z=B_*\cap\overline{L_0}.
\]
Thus $W\le V$, $J\le W\cap R'$ and $Z=W\cap S'$.
The dimensions of $W,J,Z,J\cap Z$ are $d+2,d+1,d+1,d$.
Consequently $J\cap Z=I$ and $W=J+Z$. The lines $J/I$ in $R'/I$
and $Z/I$ in $S'/I$ recover $J,Z$ by inverse image, hence also $W$.
Conversely any two such lines give $W$ with $W\cap R'=J$ and
$W\cap S'=Z$, since $R'/I$ and $S'/I$ meet trivially.

\emph{Counting the lifts.}
For $(X,D)=(\bar H,W)$ or $(\bar N,J)$ put
$E_X(D)=\{x\in X:px\in D\}$. As $D\le W\le X[p]$ and $D\le pX$,
there is an exact sequence of $\F_p$-spaces
\[
 0\longrightarrow X[p]/W\longrightarrow E_X(D)/W
 \xrightarrow{\ p\ }D\longrightarrow0 .
\]
For each sequence choose a linear section $\sigma:D\to E_X(D)/W$.
Take $M$ and $Y$ to be the subgroups obtained by pulling the two
subspaces $\sigma(D)$ back to $E_X(D)$. In each subgroup the
elements killed by $p$ are exactly $W$, because multiplication by
$p$ is injective on the section image. Also $pM=W$ and $pY=J$. Since $p\bar L=0$ we have
$M\cap\bar N=Y\cap\bar H=W$. Thus $M+Y$ recovers $M,Y$ by
intersection and has third label $Z$. Its order is
$|M||Y|/|W|=p^{3d+5}$ and it realizes the required minimum.

Conversely, in every such copy $M/W$ and $Y/W$ are the images of
unique sections, since multiplication by $p$ restricts to an
isomorphism on each. Sections differ by arbitrary maps
$D\to X[p]/W$, giving $[X[p]:W]^{\dim D}$ choices. Multiplying
these two numbers by the two line counts proves the formula.
\end{proof}

If $m=d+2$ then $r=s=d+1$ and both lines are forced. We recover
Proposition~\ref{prop:joint-copies} in this case.

For an example with $m>d+2$, take the model of Theorem~\ref{thm:joint-refined}
at $p=2$ with $(m,r,s,d)=(3,2,1,0)$. Here $h=n=3$.
The whole group is the only copy retaining all four dimensions.
There are three choices of $J$, one of $Z$ and $2^2\cdot2$
pairs of sections for each choice. Thus there are $24$ embedded
minima of order $2^5$.

\newpage

\pdfbookmark[2]{A direct parametrization by graphs}{hbJointGraphs}
\paragraph{A direct count in the fixed ambient group.}
Return to equality $|A/pL|=p^{2m+r}$. Fix $A=G\oplus T$ as in
Theorem~\ref{thm:joint-refined-quotient}, where $T=\F_p^r$.
Write $E=G/pG$, $q:G\to E$ and $b:E\xrightarrow{\sim}pG/p^2G$
for reduction and multiplication by $p$, respectively.
Identify $pA$ with $pG$ in the first factor.

\begin{detailprop}[Parametrization by two graphs]\label{prop:joint-graphs}
At quotient equality $L=pA$ and the data of a triple are
$P=b^{-1}(pN/p^2A)$ and $B=L_0$. Fix an $r$-plane $P\le E$ and $B\le pG$ such that
$Q=b^{-1}((B+p^2G)/p^2G)$ has dimension $s$ and
$\dim(P\cap Q)=d$. All triples over $(P,B)$ are
obtained uniquely by taking $H,N$ to be the full inverse images
in $A$ of the subspaces $X,Y$ of $A/pA=E\oplus T$ given by
\[
 \begin{aligned}
 X&=\{(v,\alpha v):v\in E\},\\
 Y&=\{(v,\alpha v+\gamma v):v\in P\},
 \end{aligned}
 \qquad
 \begin{aligned}
 &\alpha:E\to T\ \text{linear},\\
 &\gamma:P\xrightarrow{\sim}T\ \text{linear}.
 \end{aligned}
\]
Each pair $(P,B)$ gives exactly $p^{mr}g_r$ triples. The triples
over one $\Aut(G)$-orbit of pairs form one $\Aut(A)$-orbit.
\end{detailprop}
\begin{proof}
Proposition~\ref{prop:joint-factors} gives $L=pH=pA$, so both
labels contain $pA$ and $pN$ contains $p^2A$. Multiplication by
$p$ from $A/pA$ to $pA/p^2A$ sends $(v,t)$ to $b(v)$.
Its kernel is $0\oplus T$. On $H/pA$ and $N/pA$ it is injective.
Indeed, for $x$ in either subgroup, $px\in p^2A$ gives $px=py$
for some $y\in pA$. Then $x-y$ lies in $H[p]$ or $N[p]$, hence
in $pA$. The images of the two restrictions are $b(E)$ and $b(P)$. Thus both subspaces are graphs,
the first on $E$ and the second on $P$. Subtracting $\alpha|_P$
from the second graph map gives $\gamma$. The graphs meet trivially
exactly when $\gamma$ is injective, hence an isomorphism by dimension.

Conversely the displayed graphs are complementary, so $A=H+N$
and $L=pA$. Both $p$-images contain $p^2A$, and reduction gives
$pH=pA$ and $pN/p^2A=b(P)$. The two graphs meet $0\oplus T$
trivially, so $H[p],N[p]\le pA$. This verifies equality and
recovers the data. There are $p^{mr}$ choices of $\alpha$ and
$g_r$ choices of $\gamma$.

For $z\in\GL(T)$ and $w:E\to T$ linear, the automorphism
$(x,t)\mapsto(x,zt+wq(x))$ fixes $pA$ pointwise and acts by
\[
 (\alpha,\gamma)\longmapsto(z\alpha+w,z\gamma).
\]
Thus it preserves $(P,B)$. To reach any $(\alpha',\gamma')$
over this pair take $z=\gamma'\gamma^{-1}$ and $w=\alpha'-z\alpha$.

Finally $H=\{(x,\alpha q(x)):x\in G\}$, so projection identifies
$H$ with $G$ and fixes $pA$ pointwise. A labelled isomorphism
between two triples therefore induces an automorphism $a$ of $G$
carrying $B$ and $pN/p^2A$ to their counterparts. Since
$b\bar a$ is the action of $a$ on $pG/p^2G$ composed with $b$,
the induced map $\bar a$ also carries $P$ to its counterpart.
Conversely any matching $a$ acts by $(x,t)\mapsto(a(x),t)$,
after which the preceding graph changes suffice.
\end{proof}

This proves Proposition~\ref{prop:joint-orbit-size} independently,
since the orbit of the pair has size $[\Aut(G):K]$, where
$K$ is its stabilizer in $\Aut(G)$. To recover
Theorem~\ref{thm:joint-quotient-count}, choose $B$ in $b_s(G)$ ways.
For this $B$ the subspace $Q$ is fixed, so the number of $P$ is
\[
 \GaussP{s}{d}\GaussP{m-s}{r-d}p^{(r-d)(s-d)}
\]
by the subspace count in that theorem. Multiplication by $p^{mr}g_r$ gives the
first formula directly, without computing either automorphism order.

\newpage

\pdfbookmark[2]{Lifting a prescribed subspace}{hbJointLiftPlane}
\paragraph{Which subspaces lift with a prescribed intersection?}
In the second formula of Theorem~\ref{thm:joint-quotient-count}
we counted subgroups by first choosing their intersection with
$p^2G$. We can also decide which images are possible for each
intersection. We state the criterion for a finite abelian group $X$,
to be applied first to $X=pG$ and then to the groups $p^iG$.

\begin{detailprop}[Lifting a prescribed subspace]\label{prop:joint-lift-plane}
Fix $C\le pX$ and an $s$-plane $D\le X/pX$. Put
\[
 \kappa_C:X/pX\longrightarrow pX/(C+p^2X),\qquad
 x+pX\longmapsto px+(C+p^2X).
\]
There exists a subgroup $B\le X$ with
\[
 B\cap pX=C,\qquad (B+pX)/pX=D
\]
if and only if $D\le\ker\kappa_C$. In that case the number of such
subgroups is $p^{s t_C}$, where $t_C=\dim_{\F_p}((pX/C)[p])$.
\end{detailprop}
\begin{proof}
The map is well defined since multiplication by $p$ sends $pX$
into $p^2X$. It is onto. Its target has dimension $t_C$, since for
$Y=pX/C$ it is $Y/pY$ and $|Y/pY|=|Y[p]|$.

If $B$ has the required intersection then $pB\le C$. Thus its
image lies in $\ker\kappa_C$. Conversely, if $x+pX$ is in that
kernel, we can write $px=c+pf$ with $c\in C$ and $f\in pX$.
Then $x-f$ has the same image as $x$ and $p(x-f)\in C$. We obtain
an exact sequence
\[
 0\longrightarrow (pX/C)[p]\longrightarrow (X/C)[p]
 \longrightarrow \ker\kappa_C\longrightarrow 0.
\]
For $D\le\ker\kappa_C$, fix a basis of $D$ and lift each basis
vector to $(X/C)[p]$. Their span projects isomorphically to $D$,
so its inverse image in $X$ meets $pX$ precisely in $C$.
Conversely $B/C$ for any eligible $B$ projects isomorphically to
$D$ and determines each lift uniquely. There are $p^{t_C}$ choices
per basis vector, proving the count.
\end{proof}

\begin{proof}[Second proof of the subgroup sum in Theorem~\ref{thm:joint-quotient-count}]
Set $X=pG$ and $F=p^2G$. For each $C\le F$ the kernel is an
$(m-t_C)$-plane in $pG/F$. Choosing $D$ in this kernel, then
lifting it, gives
\[
 b_s(G)=\sum_{C\le F}\GaussP{m-t_C}{s}\,p^{s t_C}.
 \qedhere
\]
\end{proof}

For $s=0$ this counts every subgroup of $F$. For $s=m$ only
$t_C=0$ contributes, which means that $C$ contains the entire
$p$-primary part of $F$. Thus $b_m(G)$ is the number of subgroups
of $G_{p'}$, including the trivial subgroup.

\paragraph{A line that does not lift for $C=0$.}
Take $p=2$ and $X=C_2 e\oplus C_4 f$. For $C=0$ the map
$\kappa_0$ sends $\bar e$ to zero and $\bar f$ to $2f$.
Indeed every representative of $\bar f$ doubles to $2f\ne0$.
Thus $\langle\bar f\rangle$ cannot lift with $C=0$.
Only the line $\langle\bar e\rangle$ lifts with trivial intersection
with $2X$. Its two lifts are $\langle e\rangle$ and
$\langle e+2f\rangle$. For $C=2X$ the obstruction vanishes and
each of the three lines lifts uniquely, to its full inverse image.
Thus among the subgroups with one-dimensional image, two have
order two and three have order four.

\newpage

\pdfbookmark[2]{A recurrence weighted by subgroup order}{hbJointWeighted}
\paragraph{Keeping track of the order of the third label.}
For a finite abelian group $X$ put $\rho(X)=\dim_{\F_p}X/pX$.
For $s\ge0$ define a polynomial
\[
 R_s(X;z)=
 \sum_{\substack{B\le X\\\dim_{\F_p}((B+pX)/pX)=s}}
 z^{v_p(|B|)} .
\]
Thus $b_s(G)=R_s(pG;1)$. For a $p$-group the coefficient of $z^a$
counts the subgroups of order $p^a$ with the prescribed image
dimension.

\begin{detailthm}[Weighted recurrence]\label{thm:joint-weighted}
Let $n=\rho(X)$ and $h=\rho(pX)$. If $n>0$, then
\[
 \boxed{\displaystyle
 R_s(X;z)=z^s\sum_{j=0}^{h}
 p^{s(h-j)}\GaussP{n-h+j}{s}\,R_j(pX;z).}
\]
If $n=0$, $R_0(X;z)$ is the number of subgroups of $X$ and
$R_s(X;z)=0$ for $s>0$. In the setting of
Theorem~\ref{thm:joint-quotient-count} one has
\[
 \sum_{(H,N,L_0)} z^{v_p(|L_0|)}
 =
 p^{mr+(r-d)(s-d)}g_r
 \GaussP{s}{d}\GaussP{m-s}{r-d}\,R_s(pG;z),
\]
where the sum runs over the ordered triples in the fixed group
$A$ realizing $(m,r,s,d)$ at quotient equality.
\end{detailthm}
\begin{proof}
Group the summands of $R_s(X;z)$ by $C=B\cap pX$. If the image
of $C$ in $pX/p^2X$ has dimension $j$, then
\[
 t_C=\dim_{\F_p}\bigl((pX/C)[p]\bigr)
     =\dim_{\F_p}\bigl(pX/(C+p^2X)\bigr)=h-j.
\]
Proposition~\ref{prop:joint-lift-plane} gives an $(n-h+j)$-dimensional
kernel in which to choose the image of $B$ and $p^{s(h-j)}$
lifts of each $s$-plane there. Moreover $|B|=p^s|C|$. The total
weight of the possible $C$ for fixed $j$ is $R_j(pX;z)$.
This proves the recurrence. If $n=0$ then $pX=X$ and $p\nmid |X|$,
giving the initial values.

In the count of triples, once $B=L_0$ is fixed, the number of
choices of $P$ depends only on the dimension $s$ of its associated
space $Q$. Each pair gives $p^{mr}g_r$ triples by
Proposition~\ref{prop:joint-graphs}. Weighting each such triple by $z^{v_p(|B|)}$
therefore gives the last identity.
\end{proof}

Each step removes one power of $p$ from every nontrivial cyclic
$p$-factor. For a $p$-group the initial value is $R_0(0;z)=1$.
For mixed orders the prime-to-$p$ part contributes its subgroup
count as a common factor. By primary decomposition this is the
product of $\sum_j R_j(X_\ell;1)$ over primes $\ell\ne p$ dividing
$|X|$, using the recurrence at $\ell$ on the $\ell$-primary part.

For Example~\ref{ex:joint-four-orbits}, $X=2G=C_2\oplus C_4$ and
$pX=C_2$. With $n=2$ and $h=1$ the recurrence gives
\[
 R_0=1+z,\qquad R_1=2z+3z^2,\qquad R_2=z^3 .
\]
The middle polynomial records the five lifts just described.
At $s=d=0$ the polynomial for triples is $12(1+z)$.
Thus twelve triples have $L_0=0$ and twelve have $|L_0|=2$.

\newpage

\pdfbookmark[2]{An intrinsic orbit classification at every prime}{hbJointFamily}
\paragraph{Distinguishing the orbits by the labels alone.}
In Example~\ref{ex:joint-four-orbits}, projection to $G$ identifies
$N$ with $q^{-1}(P)$. For $P=\langle\bar e\rangle$ this is
$\langle e,2f\rangle\simeq C_4^2$. For the other two lines it is
isomorphic to $\langle 2e,f\rangle\simeq C_2\oplus C_8$.
Thus the pair $(|L_0|,\exp N)$ distinguishes all four orbits.
Here $\exp N$ denotes the least positive integer annihilating $N$.

\begin{detailthm}[Orbit classification for every prime]\label{thm:joint-prime-orbits}
Let $p$ be any prime, $m\ge2$, $1\le r<m$ and $k\ge3$. Take
\[
 G=C_{p^2}^{m-1}\oplus C_{p^k},\qquad A=G\oplus C_p^r .
\]
For the quadruple $(m,r,0,0)$ at $|A/pL|=p^{2m+r}$ the pair
$(|L_0|,\exp N)$ is a complete invariant under $\Aut(A)$.
There are exactly $2(k-1)$ orbits. For each $0\le j\le k-2$
there are two with $|L_0|=p^j$, of sizes
\[
 \boxed{\begin{array}{c|c}
 \exp N & \text{Orbit size}\\ \hline
 p^{k-1} & \rule{0pt}{15pt}\displaystyle p^{mr}g_r\GaussP{m-1}{r}\\[5pt]
 p^k     & \displaystyle p^{mr}g_r\,p^{m-r}\GaussP{m-1}{r-1}
 \end{array}}
\]
\end{detailthm}
\begin{proof}
Since $Q=0$, $B$ can be any subgroup of $p^2G\simeq C_{p^{k-2}}$.
There is one of each indicated order and all are invariant.
In $E=G/pG$ let $D$ be the image of the first $m-1$ factors.
It is an invariant hyperplane since $D=(G[p^2]+pG)/pG$.

The image of $\Aut(G)$ in $\GL(E)$ is the full stabilizer of $D$.
Indeed a change of basis on $D$ lifts by lifting its matrix modulo
$p^2$. A nonzero scalar on the last coordinate lifts to a unit
modulo $p^k$. One can also add any element of the first summand
to the last generator while fixing the first summand. These maps
give all invertible block upper triangular matrices.

The $r$-planes $P$ contained in $D$ form one orbit of size
$\GaussP{m-1}{r}$. Otherwise $P$ meets $D$ in an $(r-1)$-plane $J$.
Writing $f$ for the last generator, we have
\[
 P=J\oplus\F_p(\bar f+v),\qquad v\in D.
\]
For fixed $J$ two vectors give the same $P$ exactly when they
agree modulo $J$. Hence there are $p^{m-r}$ choices for each
of the $\GaussP{m-1}{r-1}$ choices of $J$. Changes of basis on
$D$ move $J$ transitively and additions to $f$ realize all the
choices of $v$. This gives a second orbit.
Proposition~\ref{prop:joint-graphs} multiplies each plane count
by $p^{mr}g_r$.

Finally $N\simeq q^{-1}(P)$ contains a copy of $pG$ of exponent
$p^{k-1}$. Its exponent is $p^k$ exactly when some lift has last
coordinate prime to $p$, equivalently when $P\nsubseteq D$.
This separates the two orbits for each $j$.
\end{proof}

As a check, the two orbits for each $j$ together have size
$p^{mr}g_r\GaussP{m}{r}$, since they exhaust all $r$-planes.
Summing the weights gives
\[
 p^{mr}g_r\GaussP{m}{r}(1+z+\cdots+z^{k-2}),
\]
in agreement with Theorem~\ref{thm:joint-weighted}.
For $(m,r,k)=(2,1,3)$ the two sizes for each $j=0,1$ are
$p^2(p-1)$ and $p^3(p-1)$. These are $4$ and $8$ at $p=2$
and $18$ and $54$ at $p=3$.

\newpage

\pdfbookmark[2]{Embedded minima of smaller common dimension}{hbJointLowerCopies}
\paragraph{Allowing the common dimension to decrease.}
In Proposition~\ref{prop:joint-small-count} the copy retained all of
$I=R'\cap S'$. What changes if we keep only $e$ common directions?
Use the same notation in $\bar A=A/pL$, so that
\[
 V=p\bar H\cap\bar L,\qquad R'=p\bar H\cap p\bar N,\qquad
 S'=V\cap\overline{L_0},\qquad h=\dim\bar H[p],\quad n=\dim\bar N[p].
\]

\begin{detailprop}[Embedded minima of smaller dimension]\label{prop:joint-lower-copies}
Suppose the kernels are incomparable and $0\le e\le d$.
The number of subgroups of $\bar A$ whose inherited labels give
the incomparable minimum of Theorem~\ref{thm:joint-fixed-incomparable}
with common dimension $e$ and order $p^{3e+5}$ is
\[
 \boxed{\displaystyle
 \GaussP{d}{e}\GaussP{r-d}{1}p^{d-e}\GaussP{s-e}{1}
 p^{(e+2)(h-e-2)+(e+1)(n-e-2)}.}
\]
\end{detailprop}
\begin{proof}
For a copy $B_*$ write $M=B_*\cap\bar H$ and $Y=B_*\cap\bar N$.
In the minimal model
\[
 B_*=M+Y,\qquad W=M\cap Y=pM=M[p]=Y[p],\quad
 J=pY,\quad Z=W\cap S'.
\]
Here $W$ has dimension $e+2$ and $J,Z$ are distinct hyperplanes
of $W$. In particular $W=J+Z$. As $J\le R'$ and $Z=W\cap S'$,
\[
 I_0:=J\cap Z=J\cap S'=J\cap I,\qquad \dim I_0=e .
\]

Choose $I_0\le I$ and the image line of $J$ in $R'/I$.
The line $J/I_0$ maps isomorphically to this image. It is the
image of a section of $R'/I_0\to R'/I$ over the chosen line,
so there are $p^{d-e}$ choices. Now $J\cap S'=I_0$. Thus we
can take for $Z/I_0$ any line of $S'/I_0$. Indeed $W=J+Z$
then has $W\cap S'=Z$ and $\dim W=e+2$.

For each choice, $W\le V$ and $J\le p\bar N$. The two section
constructions of Proposition~\ref{prop:joint-small-count} apply
to $(\bar H,W)$ and $(\bar N,J)$ with the same denominator $W$.
The number of pairs $(M,Y)$ is therefore
\[
 [\bar H[p]:W]^{e+2}[\bar N[p]:W]^{e+1}
 =p^{(e+2)(h-e-2)+(e+1)(n-e-2)}.
\]
As $\bar L$ is killed by $p$, the sum recovers both labels by
intersection and has third label $Z$. Its order is
$p^{2e+4+2e+3-(e+2)}=p^{3e+5}$. All choices are recovered from
the labels, which proves the count.
\end{proof}

The distinction for $e<d$ is that $W\cap R'$ may strictly contain
$J$. For example, take $Z$ inside $I$ with $\dim Z=e+1$. Then
$W\le R'$ but $pY=J$ is still a hyperplane of $W$. Requiring
$W\cap R'=J$ would discard these copies. At $e=d$ the formula
reduces to Proposition~\ref{prop:joint-small-count}.

\paragraph{Example.}
Take the ambient minimum of Theorem~\ref{thm:joint-refined} at
$p=2$ with $(m,r,s,d)=(4,3,2,1)$. Here $h=n=4$.
For $e=0$ there are three choices for the image of $J$ in
$R'/I$, two lifts of this line and three choices for $Z$.
Each pair gives $2^6$ copies. Of the $3\cdot2\cdot3\cdot2^6=1152$
copies, the $384$ with $Z=I$ would be lost under the extra
condition above. For $e=1$ the count is $3\cdot2^5=96$.

\newpage

\pdfbookmark[2]{The full action on the graph parameters}{hbJointGraphAction}
\paragraph{Changing both graphs by an ambient automorphism.}
Return to quotient equality and the notation of
Proposition~\ref{prop:joint-graphs}. Thus $A=G\oplus T$,
$T=\F_p^r$, $q:G\to E=G/pG$ and $B=L_0\le pG$. The two
graphs in $E\oplus T$ have maps $\alpha$ on $E$ and
$\alpha|_P+\gamma$ on $P$, where $\gamma:P\to T$ is invertible.

\begin{detailprop}[The full action on the graphs]\label{prop:joint-graph-action}
The automorphisms of $A$ are exactly the maps
\[
 \Phi(x,t)=(u(x)+v(t),\,wq(x)+zt),
 \qquad u\in\Aut(G),\quad z\in\GL(T),
\]
where $v:T\to G[p]$ and $w:E\to T$ are arbitrary linear maps.
Write $\bar u$ for the action of $u$ on $E$. The transformed data are
\[
 \boxed{\begin{aligned}
 P'&=\bar u(P), & B'&=u(B),\\
 \alpha'&=(w+z\alpha)\bar u^{-1},&
 \gamma'&=z\gamma(\bar u|_P)^{-1}.
 \end{aligned}}
\]
The subgroup with $u=1$ and $v=0$ acts simply transitively on the
triples over each fixed $(P,B)$.
\end{detailprop}
\begin{proof}
Every endomorphism has the indicated block form before imposing
invertibility. Indeed $pT=0$, so every map from $G$ to $T$ factors
through $q$ and every map from $T$ to $G$ lands in $G[p]$.
Since $G[p]\le pG$, reduction gives
\[
 \Phi=\begin{pmatrix}u&v\\wq&z\end{pmatrix}
 \quad\longmapsto\quad
 \bar\Phi=\begin{pmatrix}\bar u&0\\w&z\end{pmatrix}
 \quad\text{on }E\oplus T.
\]
On the prime-to-$p$ part only $u$ acts.

For an endomorphism of a finite abelian $p$-group $K$ with image
$U$, surjectivity modulo $p$ implies $K=U+pK=U+p^2K=\cdots=U$.
Applying this first to the $p$-part of $G$ and then to that of $A$
proves the asserted invertibility criterion in both directions.

On the two graphs the reduced automorphism acts by
\[
 \begin{aligned}
 (x,\alpha x)&\longmapsto(\bar u x,(w+z\alpha)x) &&(x\in E),\\
 (x,\alpha x+\gamma x)&\longmapsto
 (\bar u x,(w+z\alpha)x+z\gamma x) &&(x\in P).
 \end{aligned}
\]
Subtracting the first transformed graph map on $\bar u P$ from
the second gives $\gamma'$. Also $\Phi$ restricts to $u$ on
$pG$ since $q(pG)=0$. For fixed $(P,B)$ the unique change with
$u=1,v=0$ between any two choices is
\[
 z=\gamma'\gamma^{-1},\qquad w=\alpha'-z\alpha .\qedhere
\]
\end{proof}

The formula recovers the orbit reduction directly. Any matching $u$ carries one pair to the
other, and the remaining graph parameters can then be matched
in exactly one way by the indicated subgroup of order $p^{mr}g_r$.

\paragraph{Compatibility with composition.}
The transformed data are independent of $v$, although the upper
left block of $\Phi_2\Phi_1$ is $u_2u_1+v_2w_1q$. The extra term
vanishes on $pG$ and has image in $G[p]\le pG$. It therefore
affects neither the restriction to $pG$ nor the map on $E$.
These are exactly the two actions of $u$ used in the formula.

\newpage

\pdfbookmark[2]{The lifting obstruction under enlargement of the intersection}{hbJointLiftChange}
\paragraph{Changing the prescribed intersection.}
For a finite abelian group $X$ and $C\le pX$ put $Y_C=pX/C$.
Fix an $s$-plane $D\le X/pX$. Denote by $\mathcal L_C(D)$
the set of subgroups $B\le X$ with $B\cap pX=C$ and image $D$.

\begin{detailprop}[The obstruction sequence and change of intersection]\label{prop:joint-lift-change}
There is a natural exact sequence
\[
 \boxed{0\longrightarrow Y_C[p]\longrightarrow (X/C)[p]
 \xrightarrow{\pi_C} X/pX \xrightarrow{\kappa_C} Y_C/pY_C
 \longrightarrow0.}
\]
When nonempty, $\mathcal L_C(D)$ is an affine space under
$\operatorname{Hom}_{\F_p}(D,Y_C[p])$. For $C\le C'\le pX$ the map
\[
 \mathcal L_C(D)\longrightarrow\mathcal L_{C'}(D),\qquad
 B\longmapsto B+C'
\]
is affine if the source is nonempty. Its linear part is induced by
$Y_C[p]\to Y_{C'}[p]$. Each nonempty fibre has size
$|(C'/C)[p]|^s$.
\end{detailprop}
\begin{proof}
Apply multiplication by $p$ to the short exact sequence
\[
 0\longrightarrow Y_C\longrightarrow X/C
   \longrightarrow X/pX\longrightarrow0.
\]
The connecting map in the snake lemma sends $x+pX$ to
$px+(C+p^2X)$ in $Y_C/pY_C=pX/(C+p^2X)$. It is onto and is precisely
$\kappa_C$ of Proposition~\ref{prop:joint-lift-plane}.
The quotient maps for $C\le C'$ commute with multiplication by
$p$ and induce the identity on $X/pX$, giving naturality.

For an admissible $B$, the inverse of $\pi_C:B/C\to D$ is a
section over $D$. Conversely the inverse image in $X$ of a
section image is such a $B$. Two sections differ uniquely by a
map $D\to Y_C[p]$, and adding any such map gives another section.
Reducing a section modulo $C'$ gives the section with image
$(B+C')/C'$. Thus the difference of two sections reduces by the
stated linear map. Its kernel on differences is
$\operatorname{Hom}_{\F_p}(D,(C'/C)[p])$, giving the fibre size.
\end{proof}

\paragraph{An independent count of lifts.}
Fix representatives $x_1,\ldots,x_s$ in $X$ of a basis of $D$.
Correct them by $f_i\in pX$ satisfying
\[
 pf_i\equiv px_i\pmod C .
\]
This is possible precisely when $D\le\ker\kappa_C$. Each equation
then has $|C|\,|Y_C[p]|$ solutions, since the permissible differences
form the inverse image of $Y_C[p]$ in $pX$. The group generated by $C$
and the $x_i-f_i$ meets $pX$ in $C$, since independence forces
all coefficients of a combination in $pX$ to be divisible by $p$.
For a fixed group the representatives over each basis vector
form a coset of $C$, so exactly $|C|^s$ lists give it. Division
gives $|Y_C[p]|^s=p^{s t_C}$, as in Proposition~\ref{prop:joint-lift-plane}.

\paragraph{A lift that is missed.}
Let $X=C_p e\oplus C_{p^3}f$, $D=\langle\bar e\rangle$,
$C=0$ and $C'=\langle p^2 f\rangle$. The $p$ lifts over $C$
are $\langle e+\lambda p^2 f\rangle$ for $\lambda\in\F_p$.
All give $C'+\langle e\rangle$ after enlargement. Yet
$C'+\langle e+pf\rangle$ is another lift over $C'$ since
$p(e+pf)=p^2 f\in C'$ and $pf\notin C'$.
Here even $\kappa_C$ and $\kappa_{C'}$ agree under the natural
identification of their targets, since $C'\le p^2X$. Equality of
obstructions does not imply surjectivity on lifts.

\newpage

\pdfbookmark[2]{A dual proof of the weighted recurrence}{hbJointDualWeights}
\paragraph{Counting from the dual group.}
The intersection of $B$ with $pX$ can also be recovered from
the $p$-multiples of its annihilator. This gives another way to
count subgroups. The key step is to see why an extension splits
even when the quotient has exponent greater than $p$.

\begin{proof}[Second proof of the recurrence in Theorem~\ref{thm:joint-weighted}]
By primary decomposition the prime-to-$p$ part contributes its
subgroup count throughout. Take $X$ to be a finite abelian
$p$-group and put $Y=\widehat X=\operatorname{Hom}(X,\Q/\Z)$,
$n=\rho(X)$ and $h=\rho(pX)$. It suffices to treat $0\le s\le n$
and $n>0$. Annihilators give a bijection $B\mapsto U=B^\perp$
with
\[
 U\simeq\widehat{X/B},\qquad \rho(U)=n-s,\qquad |B|=|X|/|U|.
\]
Indeed a finite abelian group and its dual have the same cyclic
type, and characters separate points, so taking annihilators
twice recovers the original subgroup. The rank identity follows
from $(X/B)/p(X/B)\simeq X/(B+pX)$.

\emph{Lifting the group of multiples.}
Fix $V\le pY$ and seek $U$ with $pU=V$. Write $\ell=n-s$ and $i=\rho(V)$. The space
$W=U[p]$ is an $\ell$-plane in $Y[p]$ containing $V[p]$.
There are $\GaussP{n-i}{\ell-i}$ choices, understood as zero
for $i>\ell$. For fixed $W$ consider
\[
 0\longrightarrow Y[p]/W\longrightarrow p^{-1}(V)/W
 \xrightarrow{\ p\ }V\longrightarrow0,\qquad
 p^{-1}(V)=\{y\in Y:py\in V\}.
\]
Choose generators $v_j$ for cyclic direct summands of $V$ of
orders $p^{a_j}$, and choose $y_j$ with $py_j=v_j$. Since
\[
 p^{a_j}y_j=p^{a_j-1}v_j\in V[p]\le W,
\]
the assignment $v_j\mapsto y_j+W$ respects all the relations
and defines a section. Each section image pulls back to one $U$
with $pU=V$ and $U[p]=W$. Conversely multiplication by $p$
identifies $U/W$ with $V$, recovering the section. Differences
of sections are arbitrary maps $V\to Y[p]/W$, giving
$p^{i(n-\ell)}$ choices.

\emph{Recovering the intersection and the weight.}
Dualizing $X\to pX$, $x\mapsto px$, identifies $\widehat{pX}$
with $pY$. Indeed its image contains every $p\chi$, by restricting
$\chi$ to $pX$, and the orders agree. Under this identification
$V$ consists of the restrictions to $pX$ of characters in $U$.
Its annihilator in $pX$ is therefore
\[
 C=U^\perp\cap pX=B\cap pX.
\]
As $V$ ranges over subgroups of $pY$ of rank $i$, these $C$
range bijectively over subgroups of $pX$ of image dimension
$j=h-i$ modulo $p^2X$, by the same rank identity. The order
of $C$ is $|pX|/|V|$, while
\[
 |B|=\frac{|X|}{p^\ell|V|}=p^s\frac{|pX|}{|V|}.
\]
The weight gains $z^s$. The multiplicity, by Gaussian symmetry, is
\[
 p^{i(n-\ell)}\GaussP{n-i}{\ell-i}
 =p^{s(h-j)}\GaussP{n-h+j}{s}.
\]
For $i>\ell$ both Gaussian coefficients vanish. Summing over $C$
gives the recurrence independently of the lifting criterion.
\end{proof}

\newpage

\pdfbookmark[2]{Quotient types and the exact support of the weights}{hbJointQuotientType}
\paragraph{Keeping the entire quotient type.}
For a finite abelian $p$-group $X$ and a subgroup $B$ put
\[
 n_i=\rho(p^iX),\qquad u_i=\rho\bigl(p^i(X/B)\bigr),\qquad i\ge0.
\]
The difference $u_i-u_{i+1}$ counts the cyclic factors of $X/B$
of order $p^{i+1}$. Thus the sequence describes the quotient up
to isomorphism. The product below is Birkhoff's subgroup formula
\cite{Birkhoff} applied to the dual group. We derive it in the
notation of the recurrence to keep track of the weights.

\begin{detailprop}[Quotient types and exact support]\label{prop:joint-quotient-types}
For each nonincreasing sequence of integers $0\le u_i\le n_i$,
the number of subgroups $B\le X$ with the indicated quotient type is
\[
 \boxed{\displaystyle
 M_X(u)=\prod_{i\ge0}p^{(n_i-u_i)u_{i+1}}
       \GaussP{n_i-u_{i+1}}{u_i-u_{i+1}}.}
\]
The same product counts subgroups of that type. For $0\le s\le n_0$
put $\ell=n_0-s$. The exponents of $z$ with nonzero coefficient in
$R_s(X;z)$ are precisely the integers in
\[
 \boxed{\displaystyle\left[\ \sum_{i\ge0}\max(n_i-\ell,0),\
                     v_p(|X|)-\ell\ \right].}
\]
\end{detailprop}
\begin{proof}
In the dual proof, $U=B^\perp$ and $V=pU$ have ranks $u_0,u_1$.
For fixed $V$ the choice of $W$ and of the section gives the
factor with $i=0$. Repeating in $pY$ proves the product, since
all ranks eventually vanish. Duality gives the subgroup assertion.

One can also work in $X$ itself. Set $C_i=B\cap p^iX$. The quotient
$p^iX/C_i$ is $p^i(X/B)$, so the image of $C_i$ modulo $p^{i+1}X$
has dimension $n_i-u_i$. With $C_{i+1}$ fixed, apply the count in
Theorem~\ref{thm:joint-weighted} at level $i$ with
$s_i=n_i-u_i$ and $j_i=n_{i+1}-u_{i+1}$. Gaussian symmetry gives
the same factor, and $[C_i:C_{i+1}]=p^{s_i}$. Multiplying these
indices gives the weight of $B$. In particular
\[
 R_s(X;z)=
 \sum_{\substack{n_i\ge u_i\ge u_{i+1}\ge0\ (i\ge0)\\u_0=n_0-s}}
 M_X(u)\,z^{\sum_{i\ge0}(n_i-u_i)}.
\]
All sequences are eventually zero and the products have only
finitely many factors different from one.

Fixing $s$ fixes $u_0=\ell$. The largest possible sequence is
$u_i=\min(n_i,\ell)$ and the smallest is $(\ell,0,\ldots)$.
Their exponents are the two stated endpoints, since
$\sum_i n_i=v_p(|X|)$. Starting at the largest sequence, decrease
the last nonzero entry with index $i\ge1$ by one at each step. This preserves all inequalities,
increases the weight exponent by one and ends at the smallest.
Every product along this path is positive, proving exact support.
\end{proof}

For a group of mixed order apply the statement to its $p$-part.
The subgroup count of the prime-to-$p$ part multiplies each
coefficient by the same positive integer and leaves the support
unchanged.

\newpage

\pdfbookmark[2]{Why several long cyclic factors require a flag}{hbJointWhyFlags}
\paragraph{What does the exponent of $N$ detect?}
Consider the following generalization of
Theorem~\ref{thm:joint-prime-orbits} at an arbitrary prime $p$.
Write $a,b\ge1$ for the multiplicities of the two cyclic orders.
Fix $k\ge3$, $m=a+b$ and $1\le r<m$, and set
\[
 G=C_{p^2}^{a}\oplus C_{p^k}^{b},\qquad A=G\oplus C_p^r .
\]
We classify ordered triples $(H,N,L_0)$ for $(m,r,0,0)$ at
$|A/pL|=p^{2m+r}$. By Proposition~\ref{prop:joint-graphs} the
data are an $r$-plane $P\le E=G/pG$ and an arbitrary subgroup
$B=L_0\le F=p^2A=p^2G$. Let $D\le E$ be the image of the
$a$ factors of order $p^2$. Multiplication induces a surjection
\[
 \theta:E\longrightarrow V_*=p^{k-1}A,\qquad
 x+pG\longmapsto p^{k-1}x .
\]
It is well defined since $p^kG=0$, and its kernel is $D$.
Projection to $G$ identifies $N$ with $q^{-1}(P)$, so
\[
 J:=p^{k-1}N=\theta(P),\qquad \dim(P\cap D)=r-\dim J.
\]
Since $pG$ has exponent $p^{k-1}$, the exponent of $N$ records
exactly whether $J$ vanishes. For $b=1$ the only possibilities
are $0$ and $V_*$. Also $F$ is cyclic and $|B|$ determines $B$.

More precisely put $u_0=\dim J$ and $t=r-u_0$. Choose bases
in the two factors so that $P\cap D$ and $J$ are coordinate
spaces. The remaining short components of lifts of a basis of
$J$ can be removed by adding short components to the long
generators. Such changes lift to automorphisms of $G$. Taking the
full inverse image of the resulting plane gives
\[
 N\simeq C_{p^2}^{t}\oplus C_p^{a-t}\oplus C_{p^k}^{u_0}
                       \oplus C_{p^{k-1}}^{b-u_0}.
\]
Indeed each chosen direction contributes its full cyclic factor
and each unused direction contributes the multiples of $p$ in
that factor.

\paragraph{Two triples with the same order and exponent.}
Take $a=1$, $b=2$, $k=3$ and $r=1$. Let $f_1,f_2$ generate
the factors of order $p^3$. For both triples take
$P=\langle\bar f_1\rangle$, $\alpha=0$ and
$\gamma(\bar f_1)=1$ in the graph description. Change only the
third label, choosing respectively
\[
 B_1=\langle p^2f_1\rangle,\qquad B_2=\langle p^2f_2\rangle .
\]
Both triples have $(|L_0|,\exp N)=(p,p^3)$. Yet $B_1=J$ and
$B_2\cap J=0$. Every labelled isomorphism carries $p^2N$ to
the corresponding subgroup, so these triples are inequivalent.

\paragraph{A flag defined by the labels.}
For general $a,b,k$ we have $F\simeq C_{p^{k-2}}^b$ and $F[p]=V_*$. For an arbitrary
$B\le F$, consider the decreasing flag, allowing repetitions,
\[
 F_0=V_*,\qquad F_i=(p^{i-1}B)[p]\quad(1\le i\le k-2),
 \qquad F_{k-1}=0 .
\]
Put $n_i=\dim F_i$ and $u_i=\dim(J\cap F_i)$. A cyclic factor of
$B$ of order $p^\ell$ contributes one to $n_i$ for $1\le i\le\ell$
and zero thereafter. Thus the $n_i$ determine the type of $B$.
The $u_i$ record the position of $J$ in this flag. Both lists
are intrinsic to the triple, independently of the chosen splitting
of $A$.

\newpage

\pdfbookmark[2]{Classification by flags and exact orbit sizes}{hbJointFlagOrbits}
\begin{detailthm}[Classification by flags and exact orbit sizes]\label{thm:joint-flag-orbits}
Let $G=C_{p^2}^{a}\oplus C_{p^k}^{b}$, $A=G\oplus C_p^r$,
$a,b\ge1$, $k\ge3$, $m=a+b$ and $1\le r<m$.
For $(m,r,0,0)$ at $|A/pL|=p^{2m+r}$ the two sequences
\[
 n_i=\dim F_i,\qquad u_i=\dim(p^{k-1}N\cap F_i)
 \qquad(0\le i\le k-1)
\]
of the flag defined by $B=L_0$ form a complete invariant under
$\Aut(A)$. Set
$t=r-u_0$ and $w_i=u_i-u_{i+1}$ for $0\le i\le k-2$.
The possible integer sequences are characterized by
\[
 \begin{gathered}
 b=n_0\ge n_1\ge\cdots\ge n_{k-1}=0,\qquad u_{k-1}=0,\\
 0\le t\le a,\qquad 0\le w_i\le n_i-n_{i+1}\quad(0\le i\le k-2).
 \end{gathered}
\]
Put
\[
 M(n)=\prod_{i=1}^{k-2}
 p^{(b-n_i)n_{i+1}}\GaussP{b-n_{i+1}}{n_i-n_{i+1}}.
\]
The corresponding orbit of ordered triples has size
\[
 \boxed{\displaystyle
 p^{mr}g_r\,M(n)\,\GaussP{a}{t}\,p^{u_0(a-t)}
 \prod_{i=0}^{k-2}
 \GaussP{n_i-n_{i+1}}{w_i}p^{w_i(n_{i+1}-u_{i+1})}.}
\]
\end{detailthm}
\begin{proof}
The invariance follows from the construction of $J=p^{k-1}N$
and the $F_i$ by multiplication and passage to $p$-torsion. The
inequalities follow from $\dim(P\cap D)=t$ and the injections
\[
 (J\cap F_i)/(J\cap F_{i+1})\hookrightarrow F_i/F_{i+1}.
\]
We construct and count all choices for a given pair of sequences,
checking transitivity at each step.

\emph{The choice of $B$.}
Proposition~\ref{prop:joint-quotient-types} gives $M(n)$ choices
of $B$ in $F$, since $\rho(p^{i-1}F)=b$ and
$\rho(p^{i-1}B)=n_i$ for $1\le i\le k-2$. All these subgroups
form a single orbit. For $B=0$ this
is immediate. Otherwise choose an entry
of least $p$-adic valuation $c$ among all nonzero coordinates
of elements of $B$ in a basis of $F$ over $\Z/p^{k-2}\Z$.
Use a permutation and a unit scaling to put $p^c$ in the first
coordinate of the chosen element. All its other coordinates are
multiples of $p^c$, so row additions kill them. Subtracting multiples clears the first
coordinate of every other generator. Repeating on the remaining
coordinates diagonalizes $B$, including the case of zero
remaining subgroup. Every basis change on $F$ lifts to the factors
of order $p^k$ in $G$ since the determinant remains a unit.

Thus for generators $f_j$ of these factors we may take
\[
 B=\bigoplus_{j=1}^b\langle p^{k-\ell_j}f_j\rangle,\qquad
 k-2\ge\ell_1\ge\cdots\ge\ell_b\ge0 .
\]
The number of lengths equal to $i$ is $n_i-n_{i+1}$ for
$0\le i\le k-2$, with length zero representing a zero summand.
This also realizes every admissible list $(n_i)$.

\newpage

\pdfbookmark[2]{The flag stabilizer and a seven-orbit example}{hbJointFlagExample}
\emph{The action on $J$.}
The stabilizer of $B$ in $\Aut(G)$ preserves each $F_i$.
In the basis $p^{k-1}f_j$ of $V_*$, the space $F_i$ is spanned
by the vectors with $\ell_j\ge i$. Every invertible matrix preserving
this flag is block upper triangular with blocks for equal lengths.
Lift it in this form modulo $p^k$, keeping the zero blocks.
An entry in row $h$ of column $j$ can be nonzero only if
$\ell_h\ge\ell_j$. Hence $p^{k-\ell_j}f_j$ maps into $B$,
since $p^{k-\ell_j}$ is divisible by $p^{k-\ell_h}$ in every
such row. Invertibility gives equality. Thus the full group
preserving the flag acts.

Write $J_i=J\cap F_i$. Starting with $J_{k-1}=0$, construct
$J_i$ in descending order. Choose its image, a $w_i$-plane in
$F_i/F_{i+1}$. Then $J_i/J_{i+1}$ is the image of a unique
section over that plane in the sequence
\[
 0\longrightarrow F_{i+1}/J_{i+1}\longrightarrow F_i/J_{i+1}
 \longrightarrow F_i/F_{i+1}\longrightarrow0 .
\]
This gives $\GaussP{n_i-n_{i+1}}{w_i}p^{w_i(n_{i+1}-u_{i+1})}$
choices. Their product counts the possible $J$ since $J$ recovers
every intermediate space. These choices realize all the indicated
dimensions.

To match two choices of $J$, extend a basis of $J\cap F_{i+1}$ to one of
$J\cap F_i$ at each step. Adjoin the new vectors to the basis
already chosen for $F_{i+1}$ and complete to a basis of $F_i$.
Matching the resulting bases preserves the flag and carries one
$J$ to the other.

\emph{The choice of $P$ and of the graphs.}
For fixed $J$ choose $P\cap D$ in $\GaussP{a}{t}$ ways.
Since $E/D\simeq V_*$, a splitting identifies the remaining
choices with graphs of maps $J\to D/(P\cap D)$. Thus for this $J$
the number of planes is
\[
 \GaussP{a}{t}
 \left|\operatorname{Hom}_{\F_p}(J,D/(P\cap D))\right|
 =\GaussP{a}{t}p^{u_0(a-t)} .
\]
All graphs lie in one orbit for fixed intersection.
Indeed any difference lifts to a map $J\to D$ and extends to
$V_*\to D$. Adding the corresponding short components to the
generators $f_j$ realizes this change and fixes $F$ pointwise,
since $p^2$ kills the short factors. Basis changes on $D$ also
lift and act transitively on its $t$-planes. Finally
Proposition~\ref{prop:joint-graph-action} supplies the $p^{mr}g_r$
graph choices in each fibre. This proves existence, completeness
and the orbit formula.
\end{proof}

\paragraph{Checks in multiplicities one and two.}
For $b=1$ the order of $B$ fixes its flag. Both $M(n)$ and
the last product equal one. For $u_0=0$ or $1$ the plane count
is respectively $\GaussP{m-1}{r}$ or
$p^{m-r}\GaussP{m-1}{r-1}$, recovering
Theorem~\ref{thm:joint-prime-orbits}.

In the counterexample family $a=r=1$, $b=2$, $k=3$ we have
$F=V_*$ of dimension two. Dividing the orbit sizes by $p^3(p-1)$
gives the following numbers of pairs $(P,B)$.
\[
 \renewcommand{\arraystretch}{1.2}
 \begin{array}{c|c|c|c}
 B & J=0 & \dim J=1,\ J\le B & \dim J=1,\ J\nleq B\\ \hline
 0 &1 & - &p(p+1)\\
 \text{line}&p+1 &p(p+1)&p^2(p+1)\\
 V_*&1&p(p+1)&-
 \end{array}
\]
For example, when $B$ is a line and $J$ is a different line,
there are $p+1$ choices of $B$, then $p$ choices of $J$ and $p$
graphs over $J$. Each occupied cell is one orbit. The seven entries sum to
$(p+3)(p^2+p+1)$, the product of the number of subgroups of
$F$ and the number of lines of $E$.
At $p=2$ this gives $35$ pairs and $280$ triples.

\newpage

\pdfbookmark[2]{Generic classes modulo global lifts}{hbGenericQuotient}
\paragraph{When does a generic Bott factor lift?}
The proof of Corollary~\ref{cor:coniveau-edge} gives a short exact
sequence in every degree $j$,
\[
 0\longrightarrow E^{j+2}_\eta(F)
 \xrightarrow{\beta} E^j_\eta(F)
 \xrightarrow{\epsilon} H^j_\eta(F;D_p)\longrightarrow0.
\]
Thus a generic class with zero first edge has a unique generic
Bott factor. If the class lifts to $X$, must its factor also lift?

To isolate this question put, for $a\ge2$,
\[
 P_a=E^{2a}_\eta(F),\qquad I_a=r_a(M_a),\qquad Q_a=P_a/I_a,
\]
and write $\epsilon_a$ for the generic edge in degree $2a$.
The identity $\beta r_{a+1}(y)=r_a(\beta y)$ gives
$\beta I_{a+1}\subseteq I_a$. Hence multiplication by $\beta$
induces $\bar\beta_a:Q_{a+1}\to Q_a$.

\pdfbookmark[2]{The Bott kernel and its exact sequence}{hbBottKernel}
\begin{followprop}[The obstruction as a Bott kernel]\label{prop:bott-kernel}
For every $a\ge2$ there is a canonical exact sequence
\[
 \boxed{0\longrightarrow\ObBott_a(X)
 \xrightarrow{\lambda_a}Q_{a+1}
 \xrightarrow{\bar\beta_a} Q_a
 \xrightarrow{\bar\epsilon_a}
 \frac{H^{2a}_\eta(F;D_p)}{\epsilon_a(I_a)}
 \longrightarrow0.}
\]
In particular $\ObBott_a(X)$ is the kernel of Bott multiplication
on generic classes modulo those admitting global lifts.
For $z\in B_a\cap G_{a+1}$, the map $\lambda_a$ sends $z+B_{a+1}$
to $w+I_{a+1}$, where $\beta^{a-1}w=z$ in $P_2$.
\end{followprop}
\begin{proof}
The generic short exact sequence above makes each Bott power
injective. By Section~\ref{subsec:bott-filtration},
\[
 B_a=\beta^{a-2}I_a,\qquad
 G_{a+1}=I_2\cap\beta^{a-1}P_{a+1},\qquad I_2=J_p(X).
\]
Thus $w$ exists and is unique. Replacing $z$ by $z+\beta^{a-1}v$
with $v\in I_{a+1}$ replaces $w$ by $w+v$. This proves that
$\lambda_a$ is well defined and additive. If $w\in I_{a+1}$ then
$z\in B_{a+1}$, so $\lambda_a$ is injective.

Since $z\in B_a$, we have $\beta^{a-1}w=\beta^{a-2}u$ for some
$u\in I_a$. Cancelling the common generic Bott power gives
$\beta w=u$. Conversely, if $\beta w\in I_a$, then
$z=\beta^{a-1}w$ belongs to $B_a\cap G_{a+1}$. These two
constructions are inverse on the indicated cosets. Explicitly,
\[
 \ObBott_a(X)\ \cong\
 \frac{I_a\cap\beta P_{a+1}}{\beta I_{a+1}}
 \ \cong\ \ker\bar\beta_a.
\]
Finally, $\bar\epsilon_a$ sends $u+I_a$ to
$\epsilon_a(u)+\epsilon_a(I_a)$. This is independent of the
representative and is onto because $\epsilon_a$ is onto.
Since $\ker\epsilon_a=\beta P_{a+1}$, we get
\[
 \ker\bar\epsilon_a
 =\frac{I_a+\beta P_{a+1}}{I_a}=\im\bar\beta_a .
\]
This proves exactness at the two remaining terms.
\end{proof}

\paragraph{From a supported edge to a Bott kernel.}
Start with $x\in M_a$ such that $e_a(x)$ vanishes on a dense open.
Then $\epsilon_a r_a(x)=0$, so $r_a(x)=\beta w$ for a unique
$w\in P_{a+1}$. Under Corollary~\ref{cor:coniveau-edge} and
Proposition~\ref{prop:bott-kernel} the correspondence is
\[
 e_a(x)+e_a(N^1M_a)\ \longmapsto\
 q_a(x)+B_{a+1}\ \longmapsto\ w+I_{a+1}.
\]
Indeed $q_a(x)=\beta^{a-1}w$. Adding a class in $N^1M_a$ to $x$
leaves $w$ unchanged, and adding $\beta y$ for $y\in M_{a+1}$
changes $w$ by $r_{a+1}(y)$. These exhaust the choices by global
exactness at $M_a$.

\newpage
\pdfbookmark[2]{A direct proof inside generic degree four}{hbBottDirect}
\begin{proof}[Second proof of Proposition~\ref{prop:bott-kernel} inside a single group]
Work in $P_2$ and set $J=I_2=J_p(X)$. Write
\[
 b_a=\beta^{a-2}:P_a\longrightarrow P_2,\qquad
 T_a=b_aP_a=F^{2a}_\eta .
\]
By generic Bott injectivity and Section~\ref{subsec:bott-filtration},
\[
 b_aI_a=B_a,\qquad J\cap T_a=G_a,\qquad
 Q_a\xrightarrow{\sim}T_a/B_a,\quad u+I_a\longmapsto b_au+B_a.
\]
Since $b_a\beta=b_{a+1}$, the map $\bar\beta_a$ now sends
$t+B_{a+1}$ to $t+B_a$ for $t\in T_{a+1}$. Hence
\[
 \ker\bar\beta_a\simeq
 \frac{B_a\cap T_{a+1}}{B_{a+1}}=\ObBott_a(X),\qquad
 \operatorname{coker}\bar\beta_a\simeq
 \frac{T_a}{B_a+T_{a+1}} .
\]
Since $B_a\subseteq J$, one has
$B_a\cap T_{a+1}=B_a\cap G_{a+1}$. The inverse isomorphism
from $\ObBott_a(X)$ to $\ker\bar\beta_a$ sends $z+B_{a+1}$
to $b_{a+1}^{-1}(z)+I_{a+1}$, exactly as in $\lambda_a$.
For the second formula, the edge $\epsilon_a b_a^{-1}$ on $T_a$
is onto $H^{2a}_\eta(F;D_p)$ with kernel $T_{a+1}$. It carries
$B_a$ onto $\epsilon_a(I_a)$. Passing to quotients gives the
last arrow and the asserted exact sequence.
\end{proof}

\paragraph{Comparison with the graded sequence.}
Let $\rho_a:Q_a\to Q_2$ be induced by $\beta^{a-2}$.
Multiplication by this power identifies $\ker\rho_a$ with
$\Delta_a$ by $u+I_a\mapsto\beta^{a-2}u+B_a$. Indeed the condition
on $u+I_a$ is $\beta^{a-2}u\in I_2$, and the images of $P_a$ and
$I_a$ are $F^{2a}_\eta$ and $B_a$, respectively.
Since $\rho_{a+1}=\rho_a\bar\beta_a$, the restriction of
$\bar\beta_a$ to these kernels is $\delta_a$. In particular
\[
 \operatorname{coker}\delta_a\ \lhook\joinrel\longrightarrow\
 \operatorname{coker}\bar\beta_a
 \ \cong\ H^{2a}_\eta(F;D_p)/\epsilon_a(I_a).
\]
Indeed, if $\bar\beta_a y$ belongs to $\ker\rho_a$, then $y$
already belongs to $\ker\rho_{a+1}$. This proves injectivity and
locates the graded cokernel inside the ordinary cohomology quotient.

\pdfbookmark[2]{The cokernel comparison sequence}{hbCokernelComparison}
\begin{followprop}[Comparison of the two cokernels]\label{prop:cokernel-comparison}
Retain $b_a,T_a,J$ from the second proof and put
$R_a=\im\rho_a=(T_a+J)/J\subseteq Q_2$.
There is a canonical exact sequence
\[
 \boxed{0\longrightarrow \operatorname{coker}\delta_a
 \longrightarrow \operatorname{coker}\bar\beta_a
 \xrightarrow{\pi_a} R_a/R_{a+1}\longrightarrow0.}
\]
If $\Lambda_a=\epsilon_a(b_a^{-1}(G_a))$, then
\[
 R_a/R_{a+1}\cong H^{2a}_\eta(F;D_p)/\Lambda_a .
\]
\end{followprop}
\begin{proof}
In $P_2$ the first map sends the class of $t\in G_a$ modulo
$B_a+G_{a+1}$ to its class modulo $B_a+T_{a+1}$.
It is injective since $G_a\cap(B_a+T_{a+1})=B_a+G_{a+1}$.
Now send $t\in T_a$ to $t+(J+T_{a+1})$ in
$(T_a+J)/(T_{a+1}+J)$. This induces the surjection $\pi_a$.
Its kernel before quotienting $T_a$ is
\[
 T_a\cap(J+T_{a+1})=G_a+T_{a+1}.
\]
Modulo $B_a+T_{a+1}$ this is precisely the image of the first map.
Finally $\epsilon_a b_a^{-1}$ identifies $T_a/T_{a+1}$ with
$H^{2a}_\eta(F;D_p)$ and sends $G_a$ onto $\Lambda_a$.
\end{proof}

\newpage
\pdfbookmark[2]{A second proof by the snake lemma}{hbSnakeCokernel}
\begin{proof}[Second proof of Proposition~\ref{prop:cokernel-comparison} by the snake lemma]
We can compare the kernels and the cokernels in one diagram.
For $i=a,a+1$ the isomorphism $Q_i\simeq T_i/B_i$ identifies
$\rho_i$ with the map $t+B_i\mapsto t+J$ into $P_2/J$.
Its kernel is $G_i/B_i=\Delta_i$. Write $\jmath_i$ for the
resulting inclusion of $\Delta_i$ in $Q_i$. In the original
coordinates this is
\[
  \jmath_i(t+B_i)=b_i^{-1}(t)+I_i\qquad(t\in G_i).
\]
Here $b_i^{-1}$ is defined on $T_i$ and sends $B_i$ onto $I_i$.
We obtain a commutative diagram with exact rows, using the same
symbol for each $\rho_i$ with codomain restricted to its image.
\[
\begin{array}{ccccccccc}
0&\longrightarrow&\Delta_{a+1}&\xrightarrow{\jmath_{a+1}}&
Q_{a+1}&\xrightarrow{\rho_{a+1}}&R_{a+1}&\longrightarrow&0\\
 &&\big\downarrow{\scriptstyle\delta_a}
 &&\big\downarrow{\scriptstyle\bar\beta_a}
 &&\big\downarrow{\scriptstyle\mathrm{incl}}\\
0&\longrightarrow&\Delta_a&\xrightarrow{\jmath_a}&
Q_a&\xrightarrow{\rho_a}&R_a&\longrightarrow&0 .
\end{array}
\]
The left square commutes because $b_a\beta=b_{a+1}$. The right
square expresses $\rho_{a+1}=\rho_a\bar\beta_a$ in $Q_2$, which
also gives $R_{a+1}\subseteq R_a$.

The right vertical map has zero kernel. The snake lemma therefore
gives both $\ker\delta_a\simeq\ker\bar\beta_a$ and the short exact
sequence
\[
 0\longrightarrow\operatorname{coker}\delta_a
 \xrightarrow{\ (\jmath_a)_*\ }\operatorname{coker}\bar\beta_a
 \xrightarrow{\ (\rho_a)_*\ }R_a/R_{a+1}
 \longrightarrow0 .
\]
On kernels we recover $\lambda_a$ via
Proposition~\ref{prop:filtration-kernel}. On cokernels
$(\rho_a)_*$ sends the class of $u+I_a$ to
$(b_au+J)+R_{a+1}$, so it is precisely $\pi_a$.

Finally set $H=H^{2a}_\eta(F;D_p)$ and $L_a=\epsilon_a(I_a)$.
The edge $\epsilon_a b_a^{-1}$ identifies $T_a/T_{a+1}$ with $H$.
It carries $G_a/G_{a+1}$ isomorphically onto $\Lambda_a$, since
$G_a\cap T_{a+1}=G_{a+1}$, and the image of $B_a$ is $L_a$.
Thus the sequence, including both maps, is the quotient sequence
\[
 \boxed{0\longrightarrow\Lambda_a/L_a\longrightarrow H/L_a
 \longrightarrow H/\Lambda_a\longrightarrow0.}
\]
\end{proof}

\paragraph{Interpreting the maps.}
The two criteria for equality of the filtrations in
Corollaries~\ref{cor:graded-comparison} and~\ref{cor:cokernel-test}
concern the groups $\ObBott_a(X)$ and $\Lambda_a/L_a$,
respectively. In the comparison just proved, $\Lambda_a/L_a$
is the kernel of $\pi_a$. Strictness of the inclusion
of cokernels asks whether $H/\Lambda_a$ is nonzero.

\paragraph{The first step.}
At $a=2$ we have $B_2=G_2=J$, hence $\Lambda_2=L_2$.
Thus $\operatorname{coker}\delta_2=0$ and $\pi_2$ is an
isomorphism. The first arrow in the comparison can still have
proper image. For example, on $\PP^4$ the affine chart kills
$J$ by contractibility, whereas the next theorem gives an
uncountable group $R_2/R_3$.

\newpage
\pdfbookmark[2]{Strictness and the size of the quotient}{hbCokernelSize}
\paragraph{How large is the difference?}
The group $\Lambda_a$ consists of leading terms of classes in
$J$ whose generic filtration is at least $2a$. It contains
$\epsilon_a(I_a)$, the terms obtained from global lifts in
filtration $2a$. The graded cokernel is
$\Lambda_a/\epsilon_a(I_a)$. The Bott cokernel allows arbitrary
generic leading terms.

\begin{followthm}[Strictness of the cokernel comparison]\label{thm:cokernel-size}
Let $X$ be smooth, projective and integral over $\C$,
$d=\dim X$, $a\ge2$ and $\mathfrak c=|\C|$. The injection in
Proposition~\ref{prop:cokernel-comparison} is strict exactly when
$2a\le d$. In this range $\operatorname{coker}\delta_a$ is at
most countable and there are noncanonical isomorphisms of
abelian groups
\[
 \boxed{\operatorname{coker}\bar\beta_a\ \simeq\
 R_a/R_{a+1}\ \simeq\ \bigoplus_{\mathfrak c} D_p .}
\]
For $2a>d$ both cokernels vanish.
\end{followthm}
\begin{proof}
Put $j=2a$. If $j>d$, then $T_a=0$ by the affine dimension bound.
Suppose $j\le d$. Since $X(\C)$ has finite CW type and the
coefficient groups of $E$ are countable, induction over cells
shows that $M_2$ is countable. So are $J$, $G_a$, $\Lambda_a$
and $\epsilon_a(I_a)$. It remains to compute the quotient of
$H^j_\eta(F;D_p)$ by either of the last two groups.

\emph{Classes surviving every shrinking.}
Choose regular functions $t_1,\ldots,t_d$ on an affine neighbourhood
$U$ of a complex point, vanishing there with independent differentials.
The map $t=(t_1,\ldots,t_d)$ admits a local analytic inverse on a
polydisc about zero. For $c$ in the first coordinate disc, take the
cup product of the integral winding classes of
\[
                    t_1-c,\ t_2,\ \ldots,\ t_j
\]
on the open where these functions are units. Send $1\in\Z$ to
$1/p+\Z\in D_p$. The resulting classes $\alpha_c$ are linearly
independent in $H^j_\eta(F;D_p)[p]$ over $\F_p$.

Indeed, a finite relation vanishes on a common dense open
$W\subset U$. Fix one parameter $c$ in the relation. The closure
of $t(U\setminus W)$ has dimension less than $d$, so it lies in
the zero set of a nonzero polynomial. In coordinates centred at
$(c,0,\ldots,0)$ choose positive integer weights $m_i$ giving
distinct weights to its monomials. Powers of a base exceeding all
exponents suffice. On the product of circles of radii $s^{m_i}$
the term of least weight dominates uniformly for small $s>0$.
Thus the local inverse carries this torus into $W$. Fixing the last
$d-j$ angles gives a $j$-torus on which $\alpha_c$ evaluates to
$1/p+\Z$. For every other parameter $c'$ the first factor has
winding zero once $s^{m_1}<|c-c'|$. This isolates each coefficient.

\emph{The abelian group.}
There are at most $\mathfrak c$ Zariski opens, by finite equations.
Each has finite CW type and hence countable cohomology with these
coefficients. The generic group therefore has cardinal $\mathfrak c$.
It is $p$-primary and divisible. Indeed, each class comes from a
finite coefficient stage, and Lemma~\ref{lem:symbols} writes it
generically as a finite sum of integral sphere classes with
coefficients in $D_p$, which admit division. These properties and
the cardinality persist on quotienting by a countable subgroup.

For either quotient $A$, multiplication by $p$ maps $A[p^n]$ into
$A[p^{n-1}]$ with kernel $A[p]$. Thus $|A[p^n]|\le |A[p]|^n$.
Since $A=\bigcup_n A[p^n]$, we get $|A[p]|=\mathfrak c$.
Over the finite field $\F_p$ a basis of $A[p]$ therefore has
size $\mathfrak c$. Lift each basis vector through successive
$p$-roots. The resulting copies of $D_p$ form a direct sum,
since any nonzero kernel of the sum map would contain an element
of order $p$, contradicting independence. For $x\in A[p^n]$,
divisibility of this sum gives $y$ in it with
$p^{n-1}y=p^{n-1}x$. Now $x-y\in A[p^{n-1}]$, so induction
proves surjectivity. In particular $R_a/R_{a+1}\ne0$.
\end{proof}

\newpage
\pdfbookmark[2]{Detecting winding classes modulo global lifts}{hbTorDetection}
\paragraph{Testing the quotient on small tori.}
The cardinality argument leaves open which individual classes survive
in $H^{2a}_\eta(F;D_p)/\Lambda_a$. We show that the winding classes
remain independent there, even when their coefficients have arbitrary
$p$-power order. We use the same local coordinates and write $\Omega$
for the first coordinate disc.

\begin{followprop}[Winding classes modulo global leading terms]\label{prop:torus-leading}
Let $j=2a\le d$ with $a\ge2$. For $c\in\Omega$ let $\gamma_c$ be the
cup product of the integral winding classes of $t_1-c,t_2,\ldots,t_j$
on their common unit locus. For $h\in D_p$ write $\gamma_c(h)$ for the
generic image of $\gamma_c$ under the coefficient homomorphism
$\Z\to D_p$ taking $1$ to $h$. Then the following map is injective.
\[
 \boxed{\quad\bigoplus_{c\in\Omega}D_p
 \longrightarrow H^j_\eta(F;D_p)/\Lambda_a\simeq R_a/R_{a+1},
 \qquad (h_c)\longmapsto\left[\sum_c\gamma_c(h_c)\right].\quad}
\]
\end{followprop}
\begin{proof}
Suppose a finite sum belongs to $\Lambda_a$. By definition there are
$u\in P_a$ and $x\in M_2$ satisfying
\[
 \epsilon_a(u)=\sum_c\gamma_c(h_c),\qquad
 \beta^{a-2}u=r_2(x).
\]
Choose an open representing $u$ and then a common dense open
$W\subset U$ on which both equalities hold and all the functions
used in the sum are units. This is possible by the definition of
the two filtered colimits.

Fix a parameter $c$ in the sum. The construction in the proof of
Theorem~\ref{thm:cokernel-size} gives an oriented torus
$S_c\simeq(S^1)^j$ inside $W(\C)$ in the inverse image of the
polydisc under the chosen local chart. In particular its inclusion
in $X(\C)$ factors through a contractible open set. Since
$E^4(\pt)=0$, the restriction of $x$ to $S_c$ vanishes. Thus
$\beta^{a-2}(u|_{S_c})=0$.

To cancel this Bott power on the torus, choose a point on the
circle. The inclusion $S^0\to (S^1)_+$ given by that point has a
retraction and cofiber $S^1$. Thus
$\Sigma^\infty (S^1)_+\simeq\mathbb S\vee\Sigma\mathbb S$,
where $\mathbb S$ is the sphere spectrum. Taking $j$ smash powers gives
\[
 \Sigma^\infty(S_c)_+\simeq
 \bigvee_{I\subseteq\{1,\ldots,j\}}\Sigma^{|I|}\mathbb S .
\]
In $E^j(S_c)$ only the sphere of dimension $j$ contributes, by
connectivity. On this summand multiplication by $\beta^{a-2}$
is the isomorphism $\pi_0 E\to\pi_{j-4}E$ onto the corresponding
summand in degree four. Hence $u|_{S_c}=0$.

Restrict the first equality to $S_c$ and evaluate on its fundamental
class. The selected term has value $h_c$. Every other term has value
zero because the first circle has winding number zero about the
other parameter. Thus $h_c=0$ for every $c$.
\end{proof}

The torus is chosen after $W$ and may depend on the relation.
The construction therefore requires no evaluation of arbitrary
generic classes on a fixed torus. It proves strictness directly,
since the quotient $R_a/R_{a+1}$ contains the displayed direct sum.

\newpage
\pdfbookmark[2]{An independent lower bound by valuations}{hbValueDet}
\begin{proof}[Alternative proof of the lower bound in Theorem~\ref{thm:cokernel-size} by valuations]
Let $j=2a\le d$. We first detect the symbols with finite coefficients.
One can choose the parameters algebraically. After shrinking a
nonempty affine open, local coordinates give an étale map
$t=(t_1,\ldots,t_d)$ to $\mathbb A^d_\C$. Its image is open.
Translate the coordinates so that the image contains the origin.
It then contains $(c,0,\ldots,0)$ for all $c$ in a nonempty Zariski
open subset of the affine line. This supplies $\mathfrak c$ parameters.

Choose a complex point $z_c$ over each such point. Write
$s_1=t_1-c$ and $s_i=t_i$ for $2\le i\le d$. These form a regular
system of parameters at $z_c$. Since $t$ is étale at $z_c$ with
unchanged residue field, the completed local ring is
$\C[[s_1,\ldots,s_d]]$. The local ring injects into its completion
by the Krull intersection theorem, so $F$ embeds in the fraction
field of this power series ring. Give a nonzero series the lexicographically least
exponent of a monomial with nonzero coefficient. The least exponents
add under multiplication, since the product of the two least terms
is the unique contribution at that exponent. The inequality for a
sum follows by inspection. Taking differences on fractions and keeping
the first $j$ coordinates gives a valuation
\[
 v_c:F^\times\longrightarrow \Z^j_{\rm lex}.
\]
Projection to these initial coordinates preserves the weak order.

The rule
\[
 \{f_1,\ldots,f_j\}\longmapsto
       \det\big(v_c(f_1),\ldots,v_c(f_j)\big)
\]
defines a homomorphism $\partial_c:K_j^M(F)\to\Z$. It is multilinear
for multiplication of the entries. In a Steinberg pair $f,1-f$, if
$v_c(f)>0$ then $v_c(1-f)=0$, and if $v_c(f)<0$ then
$v_c(1-f)=v_c(f)$. When $v_c(f)=0$ the first of the two columns is
already zero. In each case the determinant vanishes.

For $\sigma_{c'}=\{t_1-c',t_2,\ldots,t_j\}$ we obtain
\[
 \boxed{\partial_c(\sigma_{c'})=
 \begin{cases}
 1 & c'=c,\\
 0 & c'\ne c .
 \end{cases}}
\]
Indeed the columns are the standard basis for $c'=c$, while $t_1-c'$
is a unit at $z_c$ for $c'\ne c$. Reducing modulo $p$ and using
norm residue \cite{NR}, or \cite[Corollary~VI.4.1.1]{Weibel}, gives
$\mathfrak c$ independent classes in $H^j_\eta(F;\F_p)$ with
the twist convention of Lemma~\ref{lem:symbols}.

For clarity put $A^i=H^i_\eta(F;\Z)$. By Lemma~\ref{lem:symbols}
integral reduction is onto in degree $i-1$, so $A^i[p^n]=0$
for all $i,n\ge1$ by the coefficient sequence. Hence
\[
 H^j_\eta(F;\Z/p^n)=A^j/p^n A^j,\qquad
 [z]_{p^n}\longmapsto[pz]_{p^{n+1}} .
\]
Each transition is injective by cancellation of $p$ in $A^j$.
The independent classes therefore survive in $H^j_\eta(F;D_p)$.
Let $V$ be their $\F_p$-span. For $L=\epsilon_a(I_a)$ or
$L=\Lambda_a$, the subspace $V\cap L$ has at most countable
dimension by the global countability argument. Consequently
\[
 \dim_{\F_p}\big(V/(V\cap L)\big)=\mathfrak c,\qquad
 V/(V\cap L)\lhook\joinrel\longrightarrow
        \big(H^j_\eta(F;D_p)/L\big)[p].
\]
This proves the required lower bound without choosing a test torus.
\end{proof}

\newpage
\pdfbookmark[2]{Finiteness and an explicit annihilator}{hbFiniteGraded}
\paragraph{Finiteness of the obstruction groups.}
We now sharpen the countability assertion in
Theorem~\ref{thm:cokernel-size}. Even when two Adams weights agree
modulo $p$, their distinct integer values give an annihilator.

\begin{followthm}[Finiteness and an Adams annihilator]\label{thm:finite-graded}
Let $X$ be smooth, projective and integral over $\C$ and let $p$
be any prime. For every $a\ge2$ the groups
\[
 \operatorname{coker}\delta_a,\qquad \Delta_a,\qquad \ObBott_a(X)
\]
are finite abelian $p$-groups. For any integer $u>1$ prime to $p$,
put $m=a-2$. Then
\[
 \boxed{N_m(u)\,\operatorname{coker}\delta_a=0,\qquad
 N_m(u)=\prod_{i=0}^{m-1}(u^m-u^i),\qquad N_0(u)=1.}
\]
\end{followthm}
\begin{proof}
\emph{The operation on coefficients.}
Use the stable Adams operation of Proposition~\ref{prop:weights}.
We recall why the construction works for the present $u$, including
odd $u$ at $p=2$. In the Bott localization model
\cite{Snaith,HahnYuan}, the $u$th tensor power of lines sends
the reduced Bott generator to $u\beta$, as is seen on $\PP^1(\C)$.
Since $u$ is a unit at $p$, inverting $\beta$ gives an operation
on $\KU_{(p)}$. Take the connective cover and then the induced map
on the cofiber of $\ku_{(p)}\to\ku_{\Q}$. The natural map from $E$
to this cofiber is an equivalence by
$\Z[1/p]/\Z\simeq\Q/\Z_{(p)}$. We obtain an operation $\Psi$ on
$E$ acting by $u^i$ on $\pi_{2i}E=D_p$ for $i\ge0$.

\emph{Raising global filtration.}
In total degree four the skeletal quotient in filtration $4+2i$
is a subquotient of $H^{4+2i}(-;\pi_{2i}E)$. Naturality of the AHSS
makes $\Psi$ act on it by $u^i$. The odd filtration quotients vanish.
Consequently $\Psi-u^i$ takes filtration $4+2i$ into filtration
$6+2i$. As $M_2=F^4M_2$ by connectivity, the polynomial
\[
 f_m(s)=\prod_{i=0}^{m-1}(s-u^i)
 \quad\text{satisfies}\quad
 f_m(\Psi)M_2\subseteq F^{2a}M_2,\qquad f_m(\Psi)J\subseteq B_a .
\]
The second inclusion follows by restriction. The calculation uses
only the action on the graded pieces, so it requires no degeneration
of the global AHSS.

\emph{Reading the generic leading term.}
The same calculation on opens gives scalar $u^m$ on
$T_a/T_{a+1}$. The subgroup $G_a/G_{a+1}$ embeds there and is
preserved by $\Psi$. Thus for $g\in G_a$ we have
\[
 f_m(\Psi)g\in B_a,\qquad
 f_m(\Psi)g-f_m(u^m)g\in G_{a+1}.
\]
It follows that $N_m(u)=f_m(u^m)$ kills
$G_a/(B_a+G_{a+1})=\operatorname{coker}\delta_a$.

\emph{From an annihilator to finiteness.}
The group $D_p$ is Artinian. Indeed, any subgroup containing elements
of unbounded order contains each cyclic subgroup $D_p[p^n]$, hence
all of $D_p$. Every proper subgroup is therefore finite. The descending
chain condition passes to subgroups, quotients and extensions. The
finite cellular filtration of $X(\C)$ exhibits the graded pieces of
$M_2$ as subquotients of finite sums of $D_p$. Thus $M_2$ is an
Artinian $p$-primary group, as is its subquotient
$C=\operatorname{coker}\delta_a$.

Since $u>1$, the integer $N_m(u)$ is nonzero. Put
$e=v_p(N_m(u))$. Multiplication by its prime-to-$p$ part is invertible
on $C$, so $p^e C=0$. Each of the finitely many groups
$p^iC/p^{i+1}C$ for $0\le i<e$ is an Artinian vector space over
$\F_p$, hence finite-dimensional and finite. This proves that $C$
is finite, including the case $e=0$ when $C=0$.

Finally $\Delta_b=0$ for $2b>\dim X$. Descending induction in
$\Delta_{a+1}\xrightarrow{\delta_a}\Delta_a\to
\operatorname{coker}\delta_a\to0$ gives finiteness of every $\Delta_a$.
Now $\ObBott_a(X)\simeq\ker\delta_a$ is finite as well.
\end{proof}

\newpage
\pdfbookmark[2]{Splitting and equality of the filtrations}{hbGradedConsequences}
\begin{followcor}[Splitting and the range of equality]\label{cor:graded-splitting}
Under the hypotheses of Theorem~\ref{thm:finite-graded} the following
statements hold.
\begin{enumerate}
\item The sequence in Proposition~\ref{prop:cokernel-comparison}
splits as abelian groups if and only if
$\operatorname{coker}\delta_a=0$, equivalently if and only if
$\pi_a$ is an isomorphism.
\item For $2\le a\le p$ one has $\operatorname{coker}\delta_a=0$.
In particular
\[
 \boxed{\dim_\C X\le2p+1\quad\Longrightarrow\quad
 B_a=G_a\text{ and }\ObBott_a(X)=0\quad\text{for all }a\ge2.}
\]
\item If $p=2$ and $\dim_\C X$ is six or seven, then
$\ObBott_2(X)\simeq\Delta_3\simeq\operatorname{coker}\delta_3$
is a finite group killed by two.
\end{enumerate}
\end{followcor}
\begin{proof}
By Theorem~\ref{thm:cokernel-size}, $\operatorname{coker}\bar\beta_a$
is divisible, including when it is zero. Any direct summand is
divisible, and a finite divisible group is zero. This proves necessity
in (1). When the kernel of $\pi_a$ vanishes its inverse supplies
the splitting.

Choose $u>1$ whose residue generates $\F_p^\times$. For
$0\le m=a-2\le p-2$ the powers $1,u,\ldots,u^m$ are distinct
modulo $p$. Thus $N_m(u)$ is a unit at $p$, also for the empty
product at $p=2$. Theorem~\ref{thm:finite-graded} gives the first
assertion of (2). If $\dim X\le2p+1$, every $a>p$ satisfies
$2a>\dim X$. The remaining cokernels vanish by dimension, so
Corollary~\ref{cor:cokernel-test} applies.

For (3) we have $\Delta_2=0$ and $\Delta_4=0$. Hence
$\ker\delta_2=\Delta_3=\operatorname{coker}\delta_3$.
Take $u=3$ in the theorem to obtain $N_1(3)=2$.
\end{proof}

\paragraph{Bounds for the other two groups.}
The annihilators in Theorem~\ref{thm:finite-graded} also bound the
exponents of $\Delta_a$ and $\ObBott_a(X)$. For the same $u$
put $s=\lfloor\dim X/2\rfloor$ and define
\[
 \mathcal N_a(u)=\prod_{b=a}^{s}N_{b-2}(u)
 \qquad\text{with empty product equal to one}.
\]
For every $a\ge2$ one has
\[
 \mathcal N_a(u)\Delta_a=0,\qquad
 \mathcal N_{a+1}(u)\ObBott_a(X)=0 .
\]
For $a>s$ this follows by dimension. Descending from there,
let $a\le s$ and take $z\in\Delta_a$. The bound on
$\operatorname{coker}\delta_a$ gives $w\in\Delta_{a+1}$ with
$N_{a-2}(u)z=\delta_a(w)$. The induction hypothesis yields
\[
 \mathcal N_a(u)z=\delta_a\big(\mathcal N_{a+1}(u)w\big)=0 .
\]
The second bound follows by applying the first at level $a+1$
to $\ObBott_a(X)\simeq\ker\delta_a\subseteq\Delta_{a+1}$.

\paragraph{What equality detects.}
Equality in (2) means that every class of $J$ of generic filtration
at least $2a$ admits a global lift in that filtration. It leaves open
whether every ordinary generic class coming from $X$ admits a
connective lift. Likewise, splitting in (1) can coexist with
strictness of the first inclusion, as at $a=2$ when $\dim X\ge4$.

\newpage
\pdfbookmark[2]{The filtration shift and the obstruction bound}{hbUpperWeights}
\paragraph{The filtration shift via connective covers.}
For the next two results we need the shift of
Theorem~\ref{thm:finite-graded} on both filtrations. Keep the
hypotheses of that theorem, including $u>1$ and $p\nmid u$.
Let $\Psi$ be its stable operation on $E=(\ku;D_p)$.

\begin{proof}[Second proof of the filtration shift]
Put $E_i=\tau_{\ge 2i}E$ for $i\ge0$. Since $\pi_{2i+1}E=0$,
two successive covers fit into a natural cofiber sequence
\[
 E_{i+1}\longrightarrow E_i
       \xrightarrow{\alpha_i}\Sigma^{2i}HD_p .
\]
The endomorphism $\Psi_i$ induced by $\Psi$ on $E_i$ acts by
$u^i$ on $\pi_{2i}$. An endomorphism of the last spectrum is
determined by its effect on that group. Thus
$\alpha_i(\Psi_i-u^i)=0$ in the stable homotopy category.

For a finite CW complex $S$, the image of $E_i^4(S)\to E^4(S)$
is $F^{4+2i}E^4(S)$ by Section~\ref{subsec:bott-filtration},
since $\Sigma^4 E_i$ is the $(4+2i)$-connective cover of $\Sigma^4E$.
Choose a preimage $y\in E_i^4(S)$ of a class in this filtration.
Exactness lifts $(\Psi_i-u^i)y$ to $E_{i+1}^4(S)$. Mapping back to
$E^4(S)$ gives
\[
 (\Psi-u^i)F^{4+2i}E^4(S)\subseteq F^{6+2i}E^4(S).
\]
This argument uses only the images of the covers. It requires
neither injectivity of global Bott multiplication nor a choice of
lifts compatible with restriction. The inclusion passes to the
filtered colimit over opens.
\end{proof}

By naturality $\Psi$ preserves the image $J$ of restriction.
It preserves $B_a$ as the image of $F^{2a}M_2$ and $G_a$ as
the intersection of $J$ with $F^{2a}_\eta$. Applying the shift
before restriction and on the generic group, respectively, gives
for $i\ge0$
\begin{equation}\label{eq:both-adams-shifts}
 (\Psi-u^i)B_{i+2}\subseteq B_{i+3},\qquad
 (\Psi-u^i)G_{i+2}\subseteq G_{i+3}.
\end{equation}
Put $s=\lfloor\dim_\C X/2\rfloor$. For $2\le a\le s$ write
$r=s-2$ and $m=a-2$. Call $t-u^j$ the factor of weight $j$.
Theorem~\ref{thm:finite-graded} uses weights $0,\ldots,m-1$ to
control the cokernel of $\delta_a$. We now use weights
$m+1,\ldots,r$ to control its kernel.

\begin{followthm}[An annihilator for the obstruction]\label{thm:upper-weights}
Let $X,p,u$ be as in Theorem~\ref{thm:finite-graded}.
For $2\le a\le s$ one has
\[
 \boxed{N_{s-a}(u)\,\ObBott_a(X)=0.}
\]
In particular $\ObBott_a(X)=0$ whenever $s-a<p-1$.
\end{followthm}
\begin{proof}
By Proposition~\ref{prop:filtration-kernel}, an obstruction is
represented by $z\in B_a\cap G_{a+1}$ modulo $B_{a+1}$.
Set $h_m(t)=\prod_{j=m+1}^{r}(t-u^j)$. By \eqref{eq:both-adams-shifts},
$h_m(\Psi)$ takes $G_{a+1}$ into $G_{s+1}=0$. On $B_a/B_{a+1}$
it acts by $h_m(u^m)$. Hence $h_m(u^m)z\in B_{a+1}$. Now
\[
 h_m(u^m)=(-1)^{r-m}u^{m(r-m)}
             \prod_{k=1}^{r-m}(u^k-1),\qquad
 N_n(u)=u^{\binom n2}\prod_{k=1}^n(u^k-1).
\]
The two integers for $n=r-m=s-a$ have the same $p$-valuation.
They therefore kill the same elements of a $p$-group.
If $s-a<p-1$, choose $u>1$ whose residue generates $\F_p^\times$.
Then $p\nmid u^k-1$ for $1\le k\le s-a$, so $N_{s-a}(u)$ is a
unit at $p$. This includes $a=s$, when $N_0(u)=1$.
\end{proof}

\newpage
\pdfbookmark[2]{A uniform annihilator by interpolation}{hbAdamsInterpolation}
\paragraph{One annihilator for all the discrepancies.}
To control $\Delta_a$ itself we use both inclusions in
\eqref{eq:both-adams-shifts}. A polynomial containing every factor
of weight below $m$ takes $J=B_2$ into $B_a$. A polynomial
containing every factor of weight at least $m$ up to $r$ kills $G_a$.
Interpolation expresses a single integer as a sum of such polynomials.

\begin{followthm}[Uniform annihilator]\label{thm:uniform-discrepancy}
Let $X,p,u$ be as in Theorem~\ref{thm:finite-graded}.
If $s=\lfloor\dim_\C X/2\rfloor\ge2$, then for every $a\ge2$
\[
 \boxed{N_{s-2}(u)\,\Delta_a=0.}
\]
\end{followthm}
\begin{proof}
Assume $a\le s$, since otherwise $\Delta_a=0$. As above put $r=s-2$
and $m=a-2$. Write $w_j=u^j$ and define
\[
 P_i(t)=\prod_{\substack{0\le j\le r\\j\ne i}}(t-w_j),
 \qquad d_i=P_i(w_i)\qquad(0\le i\le r).
\]
The $w_j$ are distinct integers. Interpolating the constant
polynomial $N_r(u)$ at these $r+1$ points over $\Q$ gives
\begin{equation}\label{eq:adams-interpolation}
 N_r(u)=\sum_{i=0}^r\frac{N_r(u)}{d_i}P_i(t).
\end{equation}
Indeed both sides have degree at most $r$ and agree at each $w_j$.

\emph{The coefficients are integral at $p$.}
Let $o_h$ be the multiplicative order of $u$ modulo $p^h$ and write
$e_u(n)=v_p(N_n(u))$. Counting the multiples of each $o_h$ gives
\begin{equation}\label{eq:adams-order-sum}
 e_u(n)=\sum_{k=1}^n v_p(u^k-1)
       =\sum_{h\ge1}\left\lfloor\frac{n}{o_h}\right\rfloor .
\end{equation}
Only finitely many summands are nonzero since $u^k-1\ne0$ for
$k\ge1$. As $u$ is a unit at $p$, the factor $w_i-w_j$ contributes
$v_p(u^{|i-j|}-1)$. Separating $j<i$ from $j>i$ gives
\[
 v_p(d_i)=e_u(i)+e_u(r-i)\le e_u(r),
\]
where the inequality follows term by term from
\eqref{eq:adams-order-sum}. Thus $N_r(u)/d_i\in\Z_{(p)}$ even
when some weights coincide modulo $p$.

\emph{Apply the identity.}
Each $p$-primary group here is naturally a $\Z_{(p)}$-module,
since multiplication by an integer prime to $p$ is invertible.
In particular \eqref{eq:adams-interpolation} can be evaluated at
$\Psi$ on $J$. Take $g\in G_a$. For $i<m$ the factors with
$j=m,\ldots,r$ occur in $P_i$ and take $g$ into $G_{s+1}=0$. For $i\ge m$
the factors with $j=0,\ldots,m-1$ occur and send $g$ into $B_a$.
All the factors commute and preserve $B_a$. Since $B_a$ is itself
$p$-primary, it is closed under the scalars $N_r(u)/d_i$.
Equation~\eqref{eq:adams-interpolation} now gives $N_r(u)g\in B_a$
without dividing any element of $J$ by a nonunit at $p$.
\end{proof}

\paragraph{Comparison with the product bounds.}
For $\Delta_a$ the last factor of $\mathcal N_a(u)$ suffices.
For $\ObBott_a(X)$ with $a<s$, the factor $N_{s-a}(u)$
has valuation at most $e_u(s-2)$ by \eqref{eq:adams-order-sum},
so it gives at least as strong a bound as $\mathcal N_{a+1}(u)$.
For example, take $p=2$, $u=3$ and $\dim X=8$ or $9$. Then
$N_1(3)=2$ and $N_2(3)=48$. Removing odd factors, the bound for
$\Delta_3$ drops from $32$ to $16$ and that for $\ObBott_3(X)$
from $16$ to $2$.

\newpage
\pdfbookmark[2]{Minimum p-adic valuations of the annihilators}{hbAdamsMinima}
\paragraph{Choosing the Adams operation.}
We now minimize the $p$-part of the integers used in the three
annihilators. A single choice of $u$ works for all levels.

\begin{followprop}[Minimum valuations]\label{prop:adams-minima}
For $n\ge0$ put $\nu_p(n)=\min_{u>1,\ p\nmid u}v_p(N_n(u))$.
Then
\[
 \boxed{\begin{aligned}
 \nu_p(n)&=k+v_p(k!),       & k&=\lfloor n/(p-1)\rfloor &&(p\text{ odd}),\\
 \nu_2(n)&=n+2k+v_2(k!),    & k&=\lfloor n/2\rfloor .
 \end{aligned}}
\]
For odd $p$ any generator modulo $p^2$ attains all the minima.
At $p=2$ one may take $u=3$.
\end{followprop}
\begin{proof}
By \eqref{eq:adams-order-sum} it suffices to attain the largest
possible order $o_h$ for each $h$ simultaneously.

For odd $p$ the order divides $(p-1)p^{h-1}$. Lift a generator
modulo $p$ to an integer $u>1$ with $v_p(u^{p-1}-1)=1$.
Such a lift exists, since replacing $u$ by $u+p$ changes
$u^{p-1}$ by $(p-1)u^{p-2}p$ modulo $p^2$. These lifts are
precisely the generators modulo $p^2$. For $z>1$ with $z\equiv1\bmod p$
the binomial expansion of $(1+(z-1))^p$ gives
$v_p(z^p-1)=v_p(z-1)+1$. Hence
$v_p(u^{(p-1)p^j}-1)=j+1$, so $o_h=(p-1)p^{h-1}$.
Counting the multiples of each power of $p$ among $1,\ldots,k$,
we obtain from \eqref{eq:adams-order-sum} the sum
$k+\sum_{j\ge1}\lfloor k/p^j\rfloor=k+v_p(k!)$.

At two, $o_1=1$ and $o_2\le2$. Every odd square is $1$ modulo $8$,
so repeated squaring gives $o_h\mid 2^{h-2}$ for $h\ge3$.
For $u=3$ the order modulo four is two and
$v_2(3^{2^j}-1)=j+2$ for $j\ge1$. Indeed the first valuation is
three and each further squaring adds one, since the preceding
power is $1$ modulo four. Thus $o_h=2^{h-2}$ for $h\ge3$.
The terms for $h=1,2,3$ give $n+2k$, and the remaining sum is
$\sum_{j\ge1}\lfloor k/2^j\rfloor=v_2(k!)$.
\end{proof}

For $2\le a\le s$ we therefore have the simultaneous bounds
\[
 p^{\nu_p(a-2)}\operatorname{coker}\delta_a=0,\qquad
 p^{\nu_p(s-a)}\ObBott_a(X)=0,\qquad
 p^{\nu_p(s-2)}\Delta_a=0 .
\]
The minima concern the integers $N_n(u)$. The actual exponents
of the groups may be smaller.

\paragraph{Beyond the range of equality.}
The formulas give $\nu_p(n)=0$ for $0\le n<p-1$ and
$\nu_p(p-1)=1$. When $s$ first reaches $p+1$, the cokernel bound
therefore allows a nonzero group only at the last level, while
the kernel bound allows one only at the first.

\pdfbookmark[2]{The first possible discrepancy at every prime}{hbFirstDiscrepancy}
\begin{followcor}[The first possible discrepancy at every prime]\label{cor:first-discrepancy}
Let $X$ be smooth, projective and integral over $\C$.
If $\dim_\C X=2p+2$ or $2p+3$, there are canonical isomorphisms
\[
 \boxed{\ObBott_2(X)\simeq\Delta_3\simeq\cdots\simeq
             \Delta_{p+1}\simeq\operatorname{coker}\delta_{p+1}.}
\]
The common group is a finite $\F_p$-vector space, possibly zero.
All other $\ObBott_a(X)$ and all other $\operatorname{coker}\delta_a$
vanish.
\end{followcor}
\begin{proof}
Here $s=p+1$. Corollary~\ref{cor:graded-splitting}(2) gives
surjectivity of $\delta_a$ for $2\le a\le p$.
For $3\le a\le s$ we have $s-a\le p-2$, so
Theorem~\ref{thm:upper-weights} gives injectivity.
Thus $\delta_a$ is an isomorphism for $3\le a\le p$.
Since $\Delta_2=0$ and $\Delta_b=0$ for $b\ge p+2$, the two ends are
\[
 \ObBott_2(X)\cong\ker\delta_2=\Delta_3,\qquad
 \Delta_{p+1}\cong\operatorname{coker}\delta_{p+1}.
\]
Theorem~\ref{thm:finite-graded} gives finiteness, and
$\nu_p(p-1)=1$ shows that multiplication by $p$ vanishes.
At $p=2$ there are no intermediate maps and we recover
Corollary~\ref{cor:graded-splitting}(3).
\end{proof}

\newpage
\pdfbookmark[2]{Integral interpolation for the Adams weights}{hbIntegralAdams}
\paragraph{Interpolation over the integers.}
The proof of Theorem~\ref{thm:uniform-discrepancy} shows that the
coefficients in \eqref{eq:adams-interpolation} are integral at $p$.
For the geometric progression $1,u,\ldots,u^r$ they are in fact
integers. They can all be read off from a single polynomial.

\begin{followprop}[Integral interpolation identity]\label{prop:integral-adams}
For integers $u>1$ and $r\ge0$, set $w_i=u^i$ for $0\le i\le r$ and define
\[
 A(z)=\prod_{j=0}^{r-1}(z-w_j)=\sum_{i=0}^r c_i z^i,\qquad
 P_i(t)=\prod_{\substack{0\le j\le r\\j\ne i}}(t-w_j).
\]
Then in $\Z[t]$ one has
\[
 \boxed{\sum_{i=0}^r c_i P_i(t)=N_r(u).}
\]
In particular $c_i P_i(w_i)=N_r(u)$, so the coefficient
$N_r(u)/d_i$ in \eqref{eq:adams-interpolation} equals $c_i$.
\end{followprop}
\begin{proof}
The key symmetry is $w_i^k=w_k^i$. Define the $\Z[t]$-linear map
$\mathcal L:\Z[t,z]\to\Z[t]$ by
$\mathcal L(f)=\sum_{i=0}^r c_i f(t,w_i)$. For $0\le k\le r$,
\[
 \mathcal L(z^k)=\sum_{i=0}^r c_i (u^k)^i=A(u^k)
 =\begin{cases}
 0&0\le k<r,\\
 N_r(u)&k=r.
 \end{cases}
\]
Thus on polynomials of degree at most $r$ in $z$ the map extracts
the coefficient of $z^r$ and multiplies it by $N_r(u)$.

Set $Q(t)=\prod_{j=0}^r(t-w_j)$. The difference quotient
\[
 R(t,z)=\frac{Q(t)-Q(z)}{t-z}
\]
belongs to $\Z[t,z]$ and is monic of degree $r$ in $z$. Indeed
each $t^j-z^j$ is divisible by $t-z$, and the highest power
contributes $t^r+t^{r-1}z+\cdots+z^r$. Since $Q(w_i)=0$,
we have $R(t,w_i)=P_i(t)$. Consequently
\[
 N_r(u)=\mathcal L(R)=\sum_{i=0}^r c_iR(t,w_i)
                    =\sum_{i=0}^r c_iP_i(t).
\]
Substituting $t=w_i$ leaves only the $i$th term. This includes $r=0$, when $A=R=P_0=1$.
\end{proof}

\paragraph{Application to the uniform bound.}
For $2\le a\le s$ put $r=s-2$ and $m=a-2$. Evaluate the identity
at $\Psi$ on $g\in G_a$. If $i<m$, the factors of $P_i$ with indices
$m,\ldots,r$ send $g$ to zero by \eqref{eq:both-adams-shifts}.
If $i\ge m$, the factors with indices $0,\ldots,m-1$ send $J$ into
$B_a$. The other factors commute with these and preserve $B_a$.
Summing with coefficients $c_i$ gives $N_r(u)g\in B_a$ directly
over $\Z$.

For example, when $r=2$ and $u=3$, $A(z)=z^2-4z+3$ and
\[
 3(t-3)(t-9)-4(t-1)(t-9)+(t-1)(t-3)=48.
\]
The three values $d_i$ are $16,-12,48$. All are even, yet the
displayed identity applies directly to a $2$-primary group.

\newpage
\pdfbookmark[2]{Exact valuations and all minimizing choices}{hbFixedU}
\paragraph{Which Adams operations attain the minimum?}
We compute the valuation for a fixed choice of $u$. This also
gives a second derivation of the minima in
Proposition~\ref{prop:adams-minima}.

\begin{followprop}[Exact valuations and minimizers]\label{prop:adams-fixed}
Let $n\ge0$, $u>1$ and $p\nmid u$. Write
$e_u(n)=v_p(N_n(u))$.
\begin{enumerate}
\item For odd $p$ put $t=\operatorname{ord}_p(u)$,
$h=v_p(u^t-1)$ and $\ell=\lfloor n/t\rfloor$. Then
\[
 \boxed{e_u(n)=\ell h+v_p(\ell!).}
\]
For $n<p-1$ the minimum occurs exactly when $t>n$.
For $n\ge p-1$ it occurs exactly when $u$ generates
$(\Z/p^2\Z)^\times$.
\item For $p=2$ put $A=v_2(u-1)$, $B=v_2(u+1)$ and
$k=\lfloor n/2\rfloor$. Then
\[
 \boxed{e_u(n)=nA+kB+v_2(k!).}
\]
Every odd $u>1$ minimizes at $n=0$. The minimizing choices are
precisely $u\equiv3\pmod4$ for $n=1$ and $u\equiv3\pmod8$
for $n\ge2$.
\end{enumerate}
\end{followprop}
\begin{proof}
By \eqref{eq:adams-order-sum} we sum $v_p(u^i-1)$ for $1\le i\le n$.
If $z\equiv1\pmod p$, $z>1$ and $p\nmid c$ with $c>0$, then
$v_p(z^c-1)=v_p(z-1)$ since $1+z+\cdots+z^{c-1}\equiv c\pmod p$.

For odd $p$ only $i=tj$ contribute. In $(1+x)^p-1$ with $p\mid x$
and $x>0$, the term $px$ has strictly smallest valuation. Applying
this to the $p$-part of $j$ and the geometric sum to its other
part gives $v_p(u^{tj}-1)=h+v_p(j)$. Summing gives (1).
Write $k=\lfloor n/(p-1)\rfloor$. If $k=0$ the sum vanishes
exactly for $t>n$. If $k>0$, a proper divisor $t$ of $p-1$
gives $\ell\ge2k>k$. Hence the minimum $k+v_p(k!)$ is attained precisely for $t=p-1$
and $h=1$. The reduction map on units from modulus $p^2$ to
modulus $p$ has kernel of order $p$. For $t=p-1$ the order of $u$
modulo $p^2$ is therefore $p-1$ or $p(p-1)$, and $h=1$ selects
the latter. Such a lift exists by the argument in
Proposition~\ref{prop:adams-minima}.

At $p=2$ each odd $i$ contributes $A$. For $i=2j$ the contribution
is $A+B+v_2(j)$ since $u^2\equiv1\pmod8$ and every further
squaring adds one. This proves (2). For $n>0$, if $A\ge2$ then
$B=1$ and the excess over $n+2k+v_2(k!)$ is $n(A-1)-k>0$.
If $A=1$ then $B\ge2$ and the excess is $k(B-2)$. This gives
the stated congruences, including the case $k=0$.
\end{proof}

\paragraph{Individual factors.}
For $n\ge1$ put $\lambda_p(n)=\nu_p(n)-\nu_p(n-1)$. The same
$u$ minimizes each individual valuation. Indeed for odd $p$
and $(p-1)\mid n$, every $t$ as above divides $n$ and
$v_p(u^n-1)=h+v_p(n)$. Taking $u$ primitive modulo $p^2$ gives $h=1$ and valuation
zero at every index not divisible by $p-1$. At $p=2$ use $A\ge1$
and $A+B\ge3$, with equality in both for $u=3$. Subtracting
successive minima now gives
\begin{equation}\label{eq:adams-increments}
 \min_{u>1,\ p\nmid u} v_p(u^n-1)=\lambda_p(n)=
 \begin{cases}
 0 & p\text{ odd},\ (p-1)\nmid n,\\
 1+v_p(n)& p\text{ odd},\ (p-1)\mid n,\\
 1& p=2,\ n\text{ odd},\\
 2+v_2(n)& p=2,\ n\text{ even}.
 \end{cases}
\end{equation}

\newpage
\pdfbookmark[2]{A second proof of the first discrepancy}{hbFirstAgain}
\paragraph{Two annihilating polynomials at each level.}
We give an independent proof of Corollary~\ref{cor:first-discrepancy}
from the two filtration shifts. It will also describe the maps
between the discrepancies in a larger dimension range.

Put $q=p-1$, $s=\lfloor\dim_\C X/2\rfloor$ and $r=s-2$.
In this argument $s\ge p+1$. Choose $u>1$ generating
$(\Z/p^2\Z)^\times$ for odd $p$, and take $u=3$ for $p=2$.
Then $\operatorname{ord}_p(u)=q$ and $v_p(u^q-1)=1$.
Write $T$ for the action of $\Psi$ on each subquotient and
$w_i=u^i$. For brevity put $C_b=\operatorname{coker}\delta_b$.

Fix $2\le b\le s+1$ and set $m=b-2$. Both polynomials
\begin{equation}\label{eq:adams-two-polynomials}
 L_m(t)=\prod_{0\le i<m}(t-w_i),\qquad
 U_m(t)=\prod_{m\le i\le r}(t-w_i)
\end{equation}
annihilate $\Delta_b$. Indeed by \eqref{eq:both-adams-shifts},
$L_m(\Psi)$ takes $J=B_2$ into $B_b$ and $U_m(\Psi)$ takes
$G_b$ into $G_{s+1}=0$. At either endpoint one polynomial is
$1$, in agreement with $\Delta_2=\Delta_{s+1}=0$.

\emph{Cancellation.}
If a root $w_i$ of one polynomial is distinct modulo $p$ from
all roots of the other polynomial $P$, then $T-w_i$ is invertible
on $\Delta_b$. In fact, write
\[
 P(t)=P(w_i)+(t-w_i)H(t).
\]
Since $P(w_i)$ is a unit at $p$ and $P(T)=0$, the inverse is
$-P(w_i)^{-1}H(T)$. This calculation is valid on every $p$-primary
group. In each product we can therefore cancel all factors whose
residues do not occur in the opposite product.

\emph{The action on kernels and cokernels.}
For $2\le b\le s$ we have
\[
 \ker\delta_b=\frac{B_b\cap G_{b+1}}{B_{b+1}}
       \ \subseteq\ B_b/B_{b+1},\qquad
 C_b=\frac{G_b}{B_b+G_{b+1}}.
\]
Thus $T$ acts by $w_{b-2}$ on both groups by
\eqref{eq:both-adams-shifts}. Each $\delta_b$ commutes with $T$,
since the operation preserves both filtrations.

\begin{proof}[Second proof of Corollary~\ref{cor:first-discrepancy}]
Here $s=p+1$ and $r=q$. For $3\le b\le p+1$ the only two
distinct indices giving equal residues among $w_0,\ldots,w_q$
are $0$ and $q$. They lie on opposite sides of every cut
$1\le m\le q$. Cancelling the other factors leaves
\[
 T-1=0,\qquad T-u^q=0\qquad\text{on }\Delta_b.
\]
It follows that $p\Delta_b=0$, since $v_p(u^q-1)=1$.
These groups are finite by Theorem~\ref{thm:finite-graded}.

For $3\le b\le p$, $\ker\delta_b$ and $C_b$ inherit the identity
action from the adjacent groups. They also carry the scalar $w_{b-2}$,
whose difference from $1$ is a unit at $p$. Thus both vanish.
For $3\le b\le p+1$ the composite
$\Delta_b\to\Delta_3$ is an isomorphism, with the identity
understood at $b=3$. Since $\Delta_2=0$ and $\Delta_b=0$ for
$b\ge p+2$, the only possible nonzero kernel and cokernel are
\[
 \ObBott_2(X)\cong\ker\delta_2=\Delta_3,\qquad
 C_{p+1}\cong\Delta_{p+1}.
\]
All identifications use the original maps, independently of $u$.
For $p=2$ there is just $\Delta_3$ and no intermediate map.
\end{proof}

\paragraph{Composites of the comparison maps.}
For $\ell\le h$ put
\[
 D_{\ell,h}=\delta_\ell\circ\cdots\circ\delta_{h-1}:
       \Delta_h\longrightarrow\Delta_\ell,\qquad
 D_{h,h}=\mathrm{id}_{\Delta_h}.
\]
Thus $D_{\ell,h}$ sends $g+B_h$ to $g+B_\ell$. When $s$ is larger,
more than one pair of weights may survive at a single level.
We will use the Adams operations to split that level and the maps
$D_{\ell,h}$ to identify the resulting summands with the obstructions.

\newpage
\pdfbookmark[2]{Canonical decomposition of the discrepancies}{hbIntervalDecomposition}
\paragraph{Canonical decomposition of the discrepancies.}
Each obstruction contributes to $p-1$ consecutive levels in the
following range. Write $q=p-1$, $s=\lfloor\dim_\C X/2\rfloor$
and $C_a=\operatorname{coker}\delta_a$.

\begin{followthm}[Canonical decomposition]\label{thm:adams-intervals}
Let $X$ be smooth, projective and integral over $\C$ and suppose
\[
 2p+2\le\dim_\C X\le4p-1,\qquad\text{equivalently}\qquad
 p+1\le s\le2p-1 .
\]
The following isomorphisms of finite $\F_p$-vector spaces are canonical
for maps preserving both filtrations and commuting with the Adams operations.
\[
 \boxed{\begin{aligned}
 \ObBott_a(X)&\cong C_{a+q} &&(2\le a\le s-q),\\
 \Delta_b&\cong
 \bigoplus_{\substack{2\le a\le s-q\\a<b\le a+q}}
 \ObBott_a(X) &&(2\le b\le s+1).
 \end{aligned}}
\]
The remaining kernels and cokernels of the $\delta_b$ vanish.
In these coordinates $\delta_b$ is the identity on common summands
and zero on every source summand absent from the target.
\end{followthm}
\begin{proof}
\emph{The summands.}
Choose $u$ as in the second proof of
Corollary~\ref{cor:first-discrepancy}. Here $q\le r=s-2<2q$.
For $0\le i<j\le r$ the congruence
$w_i\equiv w_j\pmod p$ is equivalent to $j-i=q$.
Fix $b$ and set $m=b-2$. After the cancellations in
\eqref{eq:adams-two-polynomials} the surviving lower and upper
factors occur in pairs with indices
\[
 j<m\le j+q\le r,\qquad 0\le j\le r-q .
\]
If there are no pairs, $\Delta_b=0$. Otherwise let $I_b$ be the set
of lower indices $j$ in these pairs. Since $r-q<q$, the roots
$w_j$ for $j\in I_b$ are distinct modulo $p$. Their linear factors
are therefore pairwise comaximal over $\Z_{(p)}$. As their product
annihilates $\Delta_b$, the Chinese remainder theorem gives
\[
 \Delta_b=\bigoplus_{j\in I_b}\ker(T-w_j),\qquad
 \pi_{j,b}=\prod_{\substack{i\in I_b\\i\ne j}}
                    \frac{T-w_i}{w_j-w_i}.
\]
Indeed the projector polynomial is one at $w_j$ and zero at all
other lower roots. On $\ker(T-w_j)$ the surviving upper product
acts by its value at $w_j$. All factors in this value are units
at $p$ except $w_j-w_{j+q}=u^j(1-u^q)$, of valuation one.
Thus $p$ kills the summand. Finiteness follows from
Theorem~\ref{thm:finite-graded}.

\emph{The maps.}
Write $V_{a,b}=\ker(T-w_{a-2})$ for the summand indexed by
$a=j+2$. Its range is exactly $a<b\le a+q$. All possible lower
indices lie in $[0,r-q]$, so distinct labels have distinct residues
even across levels. Each $\delta_b$ respects these residues.
For $a<b<a+q$, the scalar $w_{b-2}$ on $\ker\delta_b$ and $C_b$
differs modulo $p$ from $w_{a-2}$. The restriction
$V_{a,b+1}\to V_{a,b}$ is therefore injective and surjective.

At $b=a$ the summand in the source maps to zero. At $b=a+q$ the
summand in the target receives no image. All common summands map
isomorphically, so $V_{a,a+1}=\ker\delta_a$ and the quotient map
identifies $V_{a,a+q}$ with $C_{a+q}$. No other kernels or cokernels
occur. The restrictions
\[
 D_{a+1,b}:V_{a,b}\xrightarrow{\ \sim\ }\ker\delta_a
                   \cong\ObBott_a(X)
\]
give the stated coordinates, in which the common summands map by
the identity since $D_{a+1,b}\delta_b=D_{a+1,b+1}$.

\newpage
\pdfbookmark[2]{Independence of the Adams parameter and intrinsic quotients}{hbAdamsIntrinsic}
\emph{Independence of the Adams parameter.}
Write $T_v$ for the operation induced by $\Psi_v$ with $v>1$
prime to $p$, so $T=T_u$. We first justify
\[
 T_uT_v=T_{uv}=T_vT_u .
\]
In the Bott localization model of Theorem~\ref{thm:finite-graded}
the power maps on the space of complex lines compose by
multiplication of the exponents. Equivalently they are the
multiplication maps of the commutative group space $K(\Z,2)$.
On the $p$-local suspension ring they send $\beta$ to $u\beta$
and $v\beta$. Both become units after Bott inversion. The universal
property of localization therefore identifies either composite
on $\KU_{(p)}$ with the extension of the $uv$th power map
\cite{HahnYuan,LurieHA}. Here the powers of $\beta$ are central,
so the localization property for associative ring spectra suffices.
Applying the connective cover followed by the functor
$Y\mapsto\operatorname{cofib}(Y\to Y_{\Q})$ preserves the
homotopies of these composites. Transporting along the same
coefficient equivalence with $E$ gives the asserted equality on
cohomology and its subquotients.

Consequently $T_v$ preserves $V_{a,b}$. It commutes with
$D_{a+1,b}$ and acts by $v^{a-2}$ on $\ker\delta_a$ by
\eqref{eq:both-adams-shifts} for $v$. The isomorphism above gives
\[
 \boxed{V_{a,b}=\{x\in\Delta_b:\ T_vx=v^{a-2}x
                       \text{ for every }v>1\text{ prime to }p\}.}
\]
Indeed one inclusion follows by transport from $\ker\delta_a$,
and the reverse inclusion follows by taking $v=u$. This description
is independent of the chosen generator. The splitting is natural
for maps preserving the two filtrations and commuting with the
Adams operations.
\end{proof}

\paragraph{What the comparison maps alone determine.}
For $2\le a\le s-q$ and $a<b\le a+q$, one has
\[
 \im D_{b,a+q}=\ker D_{a,b},\qquad
 \im D_{b,a+q+1}=\ker D_{a+1,b}.
\]
In fact the two sides of the first equality consist of all summands
at $b$ with index at least $a$. The second equality retains those
with index strictly greater than $a$. Hence $D_{a+1,b}$ induces
\[
 \frac{\im D_{b,a+q}}{\im D_{b,a+q+1}}
    \xrightarrow{\ \sim\ }\ker\delta_a\cong\ObBott_a(X).
\]
At $b=a+q$ this gives $C_{a+q}\cong\ObBott_a(X)$ directly
from the comparison maps. The simultaneous eigenspace selects a
canonical representative subspace for this quotient at every $b$.

For $s=p+1$ only $a=2$ occurs. For $p=3$ and $s=5$, put
$V=\ObBott_2(X)$ and $W=\ObBott_3(X)$. Then
$\Delta_5\to\Delta_4\to\Delta_3$ becomes
\[
 W\lhook\joinrel\longrightarrow V\oplus W
           \longrightarrow V,\qquad w\longmapsto(0,w),\quad
           (v,w)\longmapsto v .
\]
As an abstract diagram this admits every shear
$(v,w)\mapsto(v,w+f(v))$ with $f:V\to W$ linear and the identity
on the ends. For $f\ne0$ the shear moves the first summand.
The Adams operation $T_2$ distinguishes the two summands by
the scalars $1$ and $2$ in $\F_3$.

\newpage
\pdfbookmark[2]{A second proof by decomposing the generic image}{hbSplitGenericImage}
\paragraph{Decomposing the generic image before taking quotients.}
The length $p-1$ of each interval has a simple explanation.
Among the weights $0,\ldots,r$, each residue modulo $q=p-1$
occurs at most twice. On the part of $J$ belonging to one residue,
the two filtrations can differ only between its two occurrences.

\begin{proof}[Second proof of Theorem~\ref{thm:adams-intervals}]
Choose $u>1$ prime to $p$ with $\operatorname{ord}_p(u)=q$
and $v_p(u^q-1)=1$ as before. Write $w_i=u^i$. Apply
\eqref{eq:both-adams-shifts} successively from $B_2=J$ to
$B_{s+1}=0$. This gives
\[
 \prod_{i=0}^r(\Psi_u-w_i)=0\quad\text{on }J .
\]
Group the factors by their exponents modulo $q$. For $0\le j<q$ put
\[
 R_j(t)=\prod_{\substack{0\le i\le r\\i\equiv j\pmod q}}(t-w_i),
 \qquad J^{(j)}=\ker R_j(\Psi_u).
\]
Roots in different products differ by units in $\Z_{(p)}$.
The products are therefore pairwise comaximal in $\Z_{(p)}[t]$.
The Chinese remainder theorem gives $J=\bigoplus_{j=0}^{q-1}J^{(j)}$.
Its projectors are polynomials in $\Psi_u$ over $\Z_{(p)}$.
They preserve $B_b$ and $G_b$, since these are $\Psi_u$-stable
subgroups of a $p$-primary group. Thus both filtrations split.

For $H=B,G$ write $H_b^{(j)}=H_b\cap J^{(j)}$. On
$H_b^{(j)}/H_{b+1}^{(j)}$ the endomorphism $R_j(\Psi_u)$
is zero and also acts by $R_j(w_{b-2})$. This scalar is a unit
unless $b-2\equiv j\pmod q$. Hence a residue occurring once
allows only one change, necessarily from $J^{(j)}$ to zero
in both filtrations, and contributes no discrepancy.

A residue occurs twice precisely when $0\le j\le r-q$.
The two possible changes then occur at $a=j+2$ and $a+q$,
with $2\le a\le s-q$. Writing $H^{(j)}=H_{a+1}^{(j)}$, we obtain
\[
 H_b^{(j)}=
 \begin{cases}
  J^{(j)} & b\le a,\\
  H^{(j)} & a<b\le a+q,\\
  0 & b>a+q .
 \end{cases}
\]
The contribution to $\Delta_b$ is therefore $G^{(j)}/B^{(j)}$
throughout the middle interval, with identity maps there, and zero
elsewhere. This group embeds in $J^{(j)}/B^{(j)}$ and is a quotient
of $G^{(j)}$. By the shifts at $a$ and $a+q$, respectively, $\Psi_u$
acts on it both by $u^j$ and by $u^{j+q}$. Their difference has
valuation one. Thus $p$ kills the group, which is finite by
Theorem~\ref{thm:finite-graded}.

Only this interval starts at $a+1$ and only this interval ends at
$a+q$. Its two ends thus give the identifications
\[
 \ObBott_a(X)\cong\ker\delta_a
     \cong G^{(j)}/B^{(j)}\cong C_{a+q}.
\]
All other kernels and cokernels vanish. Within the interval the
identification with $\ker\delta_a$ is induced by $D_{a+1,b}$,
including the case $q=1$ when the interval has just one level.

Finally every $\Psi_v$ with $v>1$ prime to $p$ commutes with
$\Psi_u$ by the localization argument above. It preserves each
$J^{(j)}$ and acts by $v^j$ on $G^{(j)}/B^{(j)}$ via the embedding
in $J^{(j)}/B^{(j)}$. Since $0\le j<q$, these characters are
distinct. Their simultaneous eigenspaces in $\Delta_b$ recover the
same summands for every such choice of $u$.
\end{proof}

\newpage
\pdfbookmark[2]{The quotient and its character projector}{hbAdamsQuotientProjector}
\paragraph{A direct proof of the quotient formula.}
We can identify the quotient using just one operation satisfying
\eqref{eq:both-adams-shifts}, before decomposing $J$ or $\Delta_b$.
Keep $q\le r<2q$ and the same $u$. For
$2\le\ell\le s+1-q$ and $\ell\le b\le\ell+q$ we claim
\begin{equation}\label{eq:adams-exact-interval}
 \boxed{\im D_{b,\ell+q}=\ker D_{\ell,b}.}
\end{equation}
\begin{proof}
The image of $D_{\ell,\ell+q}$ is killed by $L_{\ell-2}(T_u)$
on the target and by $U_{\ell+q-2}(T_u)$ from the source, using
\eqref{eq:adams-two-polynomials} and equivariance. For a lower
index $i<\ell-2$ and an upper index $k\ge\ell+q-2$ one has
$q<k-i\le r<2q$. Thus no root of one polynomial agrees modulo
$p$ with a root of the other. The polynomials are comaximal over
$\Z_{(p)}$, also when one is $1$. Hence $D_{\ell,\ell+q}=0$,
which gives the inclusion from left to right.

Conversely, represent a class in $\ker D_{\ell,b}$ by
$x\in G_b\cap B_\ell$. Put
\[
 P(t)=\prod_{\ell\le i<b}(t-w_{i-2}),\qquad
 Q(t)=\prod_{b\le i<\ell+q}(t-w_{i-2}).
\]
Together the exponents form $q$ consecutive integers. The roots
are distinct modulo $p$, so $AP+CQ=1$ for some
$A,C\in\Z_{(p)}[t]$. Consequently
\[
 x=A(\Psi_u)P(\Psi_u)x+C(\Psi_u)Q(\Psi_u)x .
\]
The first term belongs to $B_b$ by the shifts starting at $B_\ell$,
and the second belongs to $G_{\ell+q}$ by those starting at $G_b$.
Thus the second term represents a preimage in $\Delta_{\ell+q}$.
\end{proof}

For $2\le a\le s-q$ and $a<b\le a+q$, the map $D_{a+1,b}$
takes $\im D_{b,a+q}$ onto $\im D_{a+1,a+q}=\ker\delta_a$.
Its kernel on this image is $\im D_{b,a+q+1}$ by
\eqref{eq:adams-exact-interval} with $\ell=a+1$. This proves
the quotient formula, including $b=a+1$ and $b=a+q$,
\[
 \frac{\im D_{b,a+q}}{\im D_{b,a+q+1}}
    \xrightarrow[\ D_{a+1,b}\ ]{\ \sim\ }
       \ker\delta_a\cong\ObBott_a(X).
\]

\paragraph{A projector independent of the generator.}
The simultaneous eigenspace description shows that $T_v$ on
$\Delta_b$ depends only on $v\bmod p$. For each $c\in\F_p^\times$
take any integer lift $\widetilde c>1$. Averaging over the group
$\F_p^\times$ gives the projector onto $V_{a,b}$, namely
\begin{equation}\label{eq:adams-character-projector}
 \boxed{\displaystyle
 \Pi_{a,b}=\frac{1}{p-1}\sum_{c\in\F_p^\times}
                  c^{-(a-2)}T_{\widetilde c}.}
\end{equation}
Indeed on $V_{i,b}$ this is the average of $c^{i-a}$, equal to one
for $i=a$. If $i\ne a$, then $0<|i-a|<q$. Choose $z\in\F_p^\times$
with $z^{i-a}\ne1$. Replacing $c$ by $zc$ multiplies the average
by $z^{i-a}$ and leaves it unchanged, so it is zero.
At $p=2$ the average has just one term.

The numerator of the quotient above is the sum of the spaces
$V_{i,b}$ with $i\ge a$ and its denominator retains just $i>a$.
Thus $[x]\mapsto\Pi_{a,b}x$ is a well-defined section of the quotient
map. In the example $p=3$, $s=5$, $b=4$, the two projectors are
$(1+T_2)/2$ and $(1-T_2)/2$ on $V\oplus W$. They recover $V$ and
$W$, respectively, without a choice of complement.

\newpage
\pdfbookmark[2]{Abstract sharpness of the annihilator bounds}{hbAbstractSharpness}
\paragraph{What can be deduced from the filtration shifts alone?}
Fix a prime $p$ and $s\ge2$. Consider two decreasing filtrations of
an abelian $p$-primary group $J$ with
\[
 B_2=G_2=J,\qquad B_b\subseteq G_b,\qquad B_{s+1}=G_{s+1}=0 .
\]
Extend both by zero. Suppose that for each $u>1$ prime to $p$
there is an endomorphism $\Psi_u$ of $J$ satisfying
\[
 (\Psi_u-u^{b-2})B_b\subseteq B_{b+1},\qquad
 (\Psi_u-u^{b-2})G_b\subseteq G_{b+1}\qquad (2\le b\le s).
\]
As before, put $\Delta_b=G_b/B_b$ and let
$\delta_b:\Delta_{b+1}\to\Delta_b$ be induced by inclusion.
Write $\ObBott_b=\ker\delta_b$ and $C_b=\operatorname{coker}\delta_b$.

\begin{followthm}[Abstract sharpness]\label{thm:adams-sharpness}
For $2\le a\le s$ the table gives the least positive integer
annihilating each indicated group in every such system.
\[
 \begin{array}{ccc}
 \ObBott_a & C_a & \text{all }\Delta_b\text{ uniformly in }b\\[2pt]\hline
 \rule{0pt}{14pt}p^{\nu_p(s-a)} & p^{\nu_p(a-2)} & p^{\nu_p(s-2)}
 \end{array}
\]
Each bound is attained in a system with $J$ finite cyclic, even
with the requirement $\Psi_u\Psi_v=\Psi_{uv}$ for all admissible
$u,v$. The systems may depend on the bound and the level.
\end{followthm}
\begin{proof}
The polynomial arguments of Theorems~\ref{thm:finite-graded},
\ref{thm:upper-weights} and~\ref{thm:uniform-discrepancy} for the
annihilators use only the assumptions just stated. Optimizing by
Proposition~\ref{prop:adams-minima} gives the three upper bounds.
Write $\nu=\nu_p$ and $x_+=\max\{x,0\}$. In both constructions
take $J=\Z/p^e\Z$ and $\Psi_u=u^{a-2}\mathrm{id}_J$. These maps
satisfy the composition law. At $b=a$ the shift operator is zero.
For $b\ne a$ its scalar has valuation
\[
 v_p(u^{a-2}-u^{b-2})=v_p(u^{|b-a|}-1)
                   \ge\lambda_p(|b-a|)
\]
by \eqref{eq:adams-increments}.

\emph{The obstruction and uniform bounds.}
Take $e=\nu(s-a)$ and for $2\le b\le s+1$ put
\[
 B_b=\begin{cases}J&b\le a,\\0&b>a,\end{cases}
 \qquad G_b=p^{\nu((b-a-1)_+)}J .
\]
These filtrations have the required endpoints and $B_b\subseteq G_b$.
For $b>a$ the exponent defining $G_b$ increases by $\lambda_p(b-a)$
at the next step, so the shift inclusion holds. The other steps
are immediate. Now $B_a=G_{a+1}=J$ and $B_{a+1}=0$, giving
$\ObBott_a\cong J$. Taking $a=2$ also gives $\Delta_3=J$ of
exponent $p^{\nu(s-2)}$.

\emph{The cokernel bound.}
Take $e=\nu(a-2)$ and set
\[
 G_b=\begin{cases}J&b\le a,\\0&b>a,\end{cases}
 \qquad B_b=p^{e-\nu((a-b)_+)}J .
\]
Here $B_2=J$ and $B_b=0$ for $b\ge a$. At $b<a$ the exponent
defining $B_b$ increases by $\lambda_p(a-b)$, proving the remaining
shift inclusion. Thus $C_a=G_a/(B_a+G_{a+1})=J$.
When $e=0$ the group is trivial and the least annihilator is one.
\end{proof}

For $p=2$, $s=4$, $a=2$ the first example has $J=\Z/16\Z$,
$G_3=J$, $G_4=2J$ and $B_3=G_5=0$. The two shifts use
$2\mid u-1$ and $8\mid u^2-1$ for odd $u$.
Theorem~\ref{thm:geometric-bott} excludes this order geometrically.

\newpage
\pdfbookmark[2]{Simultaneous attainment and the dimension range}{hbAdamsAttainment}
\paragraph{Consequences for abstract filtrations.}
We keep the hypotheses and notation of Theorem~\ref{thm:adams-sharpness}.

\begin{followcor}[Simultaneous attainment and the dimension range]\label{cor:adams-attainment}
\leavevmode
\begin{enumerate}
\item For fixed $p,s$ a single finite abelian $p$-group with two
filtrations attains all the kernel and cokernel bounds simultaneously
as well as the uniform bound for the discrepancies. Its operations
can be chosen to satisfy $\Psi_u\Psi_v=\Psi_{uv}$.
\item The range $s\le2p-1$ for the conclusion $p\Delta_b=0$ at every
level is optimal under the filtration shifts alone.
Already at $s=2p$ a finite cyclic example with the
composition law has
\[
 \Delta_3\cong
 \begin{cases}
  \Z/p^2\Z & p\text{ odd},\\
  \Z/16\Z & p=2 .
 \end{cases}
\]
\end{enumerate}
\end{followcor}
\begin{proof}
For each $2\le a\le s$ take both cyclic models of
Theorem~\ref{thm:adams-sharpness}. Form their finite direct sum
with the filtrations and operations taken componentwise. The shifts
and composition law persist. Each $\delta_b$ is a direct sum of
the corresponding maps, so its kernel and cokernel are the direct
sums of theirs. Each bound holds on the sum and is attained on one
summand. In particular the first model at $a=2$ attains the uniform
bound on $\Delta_3$. The sum need not be cyclic.

For (2), when $s\le2p-1$ one has $\nu_p(s-2)\le1$ by
Proposition~\ref{prop:adams-minima}, so the uniform bound gives
$p\Delta_b=0$. At $s=2p$ use the first model at $a=2$.
Now $s-2=2(p-1)$,
so Proposition~\ref{prop:adams-minima} gives
$\nu_p(s-2)=2+v_p(2!)=2$ for odd $p$ and $\nu_2(2)=4$ at two.
Thus $p\Delta_3\ne0$. In terms of $s=\lfloor d/2\rfloor$ the first
excluded dimension in Theorem~\ref{thm:adams-intervals} is
$d=4p$. The example shows why the shifts alone cannot extend that
theorem. Geometric realization remains open.
\end{proof}

\pdfbookmark[2]{Exact bounds at individual levels for p = 2 and s = 5}{hbAdamsFixedLevel}
\begin{followprop}[Exact bounds at individual levels]\label{prop:adams-fixed-level}
For $p=2$ and $s=5$ the least positive integers annihilating
$\Delta_b$ in every abstract system are given by the last row.
The preceding row records the kernel model at $a=2$ for comparison.
\[
 \begin{array}{l|ccccc}
  \text{level }b&2&3&4&5&6\\ \hline
  \text{exponent in the kernel model at }a=2&1&32&16&2&1\\
  \text{least universal annihilator at level }b&1&32&16&32&1
 \end{array}
\]
\end{followprop}
\begin{proof}
The endpoints vanish. The uniform bound is $2^{\nu_2(3)}=32$.
The kernel model at $a=2$ attains it on $\Delta_3$ and the
cokernel model at $a=5$ attains it on $\Delta_5=C_5$.

At level four take $T=T_3$. Both polynomials in
\eqref{eq:adams-two-polynomials} annihilate $\Delta_4$, so
\[
 0=(T-9)(T-27)-(T-1)(T-3)=16(15-2T).
\]
Here $15-2T$ is invertible. Indeed $15$ is a unit at two,
and $(2T/15)^5=0$ since $32\Delta_4=0$. The finite geometric
sum in $2T/15$ inverts $1-2T/15$. Hence $16\Delta_4=0$.
In the first model at $a=2$ one has $J=\Z/32\Z$ and $B_b=0$
for $b\ge3$. Then $G_3=J$, $G_4=2^{\nu_2(1)}J=2J$ and
$G_5=2^{\nu_2(2)}J=16J$. This verifies the first row of exponents
and attains the level-four bound since $\Delta_4=2J$ is cyclic
of order $16$.
\end{proof}

\newpage
\pdfbookmark[2]{A sharper geometric Bott bound at two}{hbBottTwo}
\subsection*{A sharper geometric bound at two}
The abstract examples use the two shifts \eqref{eq:both-adams-shifts}.
For a function field there is more information. A class in high
generic filtration is a sum of classes on which \emph{all} the odd
Adams operations act by the corresponding powers. This gives a
smaller annihilator by interpolating in the integer indexing the
operation.

\begin{followthm}[Geometric Bott bound at two]\label{thm:geometric-bott}
Let $X$ be smooth, projective and integral over $\C$. Take $p=2$,
$s=\lfloor\dim_\C X/2\rfloor$, $2\le a\le s$ and $h=s-a$. Then
\[
                   \boxed{2^{\,h+v_2(h!)}\ObBott_a(X)=0.}
\]
In particular $8\Delta_3(X)=0$ in dimensions eight and nine.
\end{followthm}
\begin{proof}
\emph{Generators of the generic filtration.}
Write $E=(\ku;D_2)$ and $F=\C(X)$. For $a<j\le s$ take the
pullbacks to dense opens of suspended coefficients
\[
 \widetilde E^4(S^{2j})=\pi_{2j-4}E=D_2 .
\]
They generate $F_\eta^{2a+2}E^4_\eta(F)$ additively. Indeed a term
in column $2j$ comes from a finite coefficient stage. By
Lemma~\ref{lem:symbols} it is a sum of pullbacks of top classes
on spheres, with coefficients. Subtract the corresponding suspended
classes. The remainder moves to the next even column, and the
filtration ends at $2s$ by the affine dimension bound. For each
odd $u\ge1$ the operation $\Psi_u$ acts on each such pullback by
$u^{j-2}$ by naturality and the coefficient calculation in
Theorem~\ref{thm:finite-graded}. We take $\Psi_1=1$. The individual
summands need not extend to $X$.

\emph{Interpolation at zero.}
For $0\le k\le h$ put $u_k=1+2k$ and define
\[
 c_k=(-1)^k\binom hk\prod_{\substack{0\le\ell\le h\\\ell\ne k}}u_\ell,
 \qquad A=\sum_{k=0}^h c_k u_k^{\,2-a}\Psi_{u_k}.
\]
Odd denominators act on all the groups in question. For $\deg P\le h$
Lagrange interpolation gives
\[
 \sum_{k=0}^h c_kP(u_k)=2^h h!\,P(0),\qquad
 c_k=2^h h!\prod_{\ell\ne k}\frac{-u_\ell}{u_k-u_\ell}.
\]
On a summand from $S^{2j}$ take $P(t)=t^{j-a}$. Its exponent is
between $1$ and $h$, so $A$ kills the entire generic filtration
above $2a$. On $B_a/B_{a+1}$, \eqref{eq:both-adams-shifts} gives
the scalar $\sum_k c_k=2^h h!$ instead. For $z\in B_a\cap G_{a+1}$
we therefore have $Az=0$ and $2^h h!\,z\in B_{a+1}$. Removing the
odd factor proves the assertion by Proposition~\ref{prop:filtration-kernel}.

For $s=4$ and $a=2$, $B_2=G_2=J$ gives $\Delta_3=\ObBott_2$.
The operator $15-10\Psi_3+3\Psi_5$ kills the two higher weights
and acts by eight on $B_2/B_3$.
\end{proof}

Writing $k=\lfloor h/2\rfloor$ gives $v_2(h!)=k+v_2(k!)$. The
new exponent of two is smaller by $k$ than $\nu_2(h)$ in
Proposition~\ref{prop:adams-minima}. In the abstract example with
$G_3=J=\Z/16$ and $B_3=0$ every $\Psi_u$ is the identity. The
displayed operator acts by eight on $G_3$, so this example cannot
arise geometrically. Geometric attainment of the new bound remains open.

\newpage
\pdfbookmark[2]{Optimality of interpolation by odd Adams operations}{hbOptimalOdd}
\subsection*{Optimality of interpolation by odd Adams operations}

There are two different sharpness questions here. One asks whether
a smooth projective variety has an obstruction of the largest allowed
order. The other asks whether a different choice of odd Adams operations
and coefficients could lower the bound by the same weight calculation.
We answer the second question.

For $2\le a\le s$ put $h=s-a$. Consider all finite linear combinations
\[
     A=\sum_{u} b_u\Psi_u,\qquad
     b_u\in\Z_{(2)},\qquad u\text{ a positive odd integer}.
\]
We allow $\Psi_1=1$. In weight $a-2+j$ the scalar of $A$ is
\[
                       C_j=\sum_u b_u u^{a-2+j}.
\]
To annihilate all higher weights by a universal identity we require
$C_j=0$ in $\Z_{(2)}$ for $1\le j\le h$. This is precisely the
condition used on the suspended coefficients in
Theorem~\ref{thm:geometric-bott}. We ask how small the valuation
of a nonzero $C_0$ can be.

\begin{followprop}[Optimality for odd Adams interpolation]
\label{prop:odd-optimal}
As $A$ varies subject to these conditions, its possible scalars on
weight $a-2$ form the ideal
\[
              \boxed{\quad 2^h h!\,\Z_{(2)}
                      =2^{\,h+v_2(h!)}\Z_{(2)}.\quad}
\]
Thus no finite choice of odd nodes improves the bound in
Theorem~\ref{thm:geometric-bott}. The nodes $1,3,\ldots,2h+1$
attain the minimum valuation.
\end{followprop}
\begin{proof}
Absorb the unit $u^{a-2}$ into the coefficient by setting
$d_u=b_u u^{a-2}$. The vanishing conditions give
\[
        \sum_u d_u P(u)=C_0 P(0)
        \qquad(P\in\Z_{(2)}[t],\ \deg P\le h).
\]
Choose the polynomial
\[
             Q(t)=\prod_{\ell=0}^{h-1}\big(t-(2\ell+1)\big).
\]
The constant $Q(0)$ is odd, whereas at every positive odd integer
$u=2v+1$ one has
\[
           Q(u)=2^h v(v-1)\cdots(v-h+1)=2^h h!\binom vh .
\]
This includes $0\le v<h$, when both sides vanish. Consequently
$C_0 Q(0)=\sum_u d_u Q(u)$ belongs to $2^h h!\,\Z_{(2)}$.
Dividing by the odd unit $Q(0)$ proves the necessary divisibility.

Conversely, the nodes $1,3,\ldots,2h+1$ and the coefficients of
Theorem~\ref{thm:geometric-bott} give $C_0=2^h h!$.
Scaling that combination gives the entire ideal. For $h=0$ take
$Q=1$ and the identity operation.
\end{proof}

For $h=2$ the test polynomial is $(t-1)(t-3)$. Its values at odd
integers are divisible by eight and its constant term is three.
Thus no such interpolation gives a scalar of valuation less than
three. The existence of a smooth projective example attaining
exponent eight in dimensions eight or nine remains open.

\newpage
\pdfbookmark[2]{The moment lattice and the choice of odd nodes}{hbMomentLattice}
\subsection*{The moment lattice and the choice of odd nodes}

The preceding proof tests one polynomial. A change of basis computes
all the attainable moments simultaneously. As before let
$R=\Z_{(2)}$ and $h=s-a$. Absorbing the unit $u^{a-2}$ into each
coefficient, the possible vectors $(C_0,\ldots,C_h)^t$ form the
$R$-module $\Lambda$ spanned by $c(u)=(1,u,\ldots,u^h)^t$ for
positive odd integers $u$.

\begin{proof}[Independent proof of Proposition~\ref{prop:odd-optimal}]
Change the polynomial basis from $1,t,\ldots,t^h$ to
\[
 Q_i(t)=\prod_{\ell=0}^{i-1}(t-1-2\ell),\qquad 0\le i\le h,\quad Q_0=1 .
\]
Let $U$ be the matrix whose $i$th row lists the coefficients of $Q_i$
in increasing order. It is unit triangular over $\Z$. Then
\[
 Uc(1+2v)=\left(2^i i!\binom vi\right)_{i=0}^h,\qquad
               \boxed{\quad U\Lambda=\bigoplus_{i=0}^h 2^i i!R .\quad}
\]
Indeed every column belongs to the displayed module. For
$v=0,\ldots,h$ the columns give the diagonal factors times the
matrix $(\binom vi)_{0\le i,v\le h}$, triangular with diagonal one.
Thus those columns already span the entire module.

The desired vector $(C_0,0,\ldots,0)^t$ becomes
$(C_0Q_i(0))_{i=0}^h$. All $Q_i(0)$ are units and the coordinate
ideals are nested. Their intersection is $2^h h!R$. This proves
both divisibility and attainment, also for $h=0$.
\end{proof}

\begin{followprop}[Minimum valuation for prescribed nodes]\label{prop:fixed-odd-nodes}
A combination with $C_1=\cdots=C_h=0$ and $C_0\ne0$ requires at
least $h+1$ distinct nodes. For exactly $h+1$ prescribed distinct
positive odd integers $u_0,\ldots,u_h$, the minimum over such
combinations is
\[
 \boxed{\quad\min v_2(C_0)=
 \max_{0\le i\le h}\ \sum_{k\ne i}v_2(u_i-u_k).\quad}
\]
Thus these nodes attain the universal optimum exactly when the
right hand side equals $h+v_2(h!)$.
\end{followprop}
\begin{proof}
With at most $h$ nodes, the product of $t-u$ over the support
vanishes on the support and is odd at zero. The moment identity
forces $C_0=0$. With $h+1$ nodes, applying that identity over $\Q$
to the Lagrange basis determines the unique coefficients
\[
                d_{u_i}=C_0\prod_{k\ne i}\frac{-u_k}{u_i-u_k}.
\]
All numerator factors $u_k$ are odd. Hence all coefficients lie in
$R$ precisely when $v_2(C_0)$ dominates every displayed sum.
Choosing the corresponding power of two realizes equality.
\end{proof}
For $h=2$, the nodes $1,3,11$ require valuation four, while
$1,3,5$ attain three. The freedom to choose the nodes matters.

\newpage
\pdfbookmark[2]{Optimal interpolation from any finite set of nodes}{hbAllowedNodes}
\subsection*{Optimal interpolation from any finite set of nodes}

When more than $h+1$ odd Adams operations are available, could
using all of them lower the valuation below the best value attained
by a subset of size $h+1$? The answer follows by choosing a basis for
the module of possible moment vectors.

\begin{followthm}[Minimum valuation on a finite set of allowed nodes]
\label{thm:allowed-nodes}
Let $\mathcal U$ be a finite set of distinct positive odd integers.
For $d_u\in R=\Z_{(2)}$ put
$C_j=\sum_{u\in\mathcal U}d_u u^j$ for $0\le j\le h$.
Allow zero coefficients. Require $C_0\ne0$ and $C_j=0$ for
$1\le j\le h$. If $|\mathcal U|<h+1$ there is no solution.
Otherwise
\[
 \boxed{\quad
   \min v_2(C_0)=
   \min_{\substack{S\subseteq\mathcal U\\ |S|=h+1}}
       \ \max_{u\in S}\ \sum_{v\in S\setminus\{u\}} v_2(u-v).
 \quad}
\]
Every $(h+1)$-element subset minimizing the valuation of its
Vandermonde determinant attains this minimum.
\end{followthm}
\begin{proof}
The assertion for fewer than $h+1$ nodes follows from
Proposition~\ref{prop:fixed-odd-nodes}. Otherwise choose a subset
$S$ of size $h+1$ minimizing $v_2(\det V_S)$, where $V_S$ has
columns $c(u)=(1,u,\ldots,u^h)^t$, $u\in S$, in increasing order.
The determinant is nonzero since the nodes are distinct.

For $w\in\mathcal U$ express $c(w)$ in these columns over $\Q$.
By Cramer's rule each coordinate is a determinant obtained by
replacing one column, divided by $\det V_S$. The numerator is zero
if a column is repeated. Otherwise it is, up to sign, the determinant
of another allowed subset, with valuation at least $v_2(\det V_S)$.
Thus every coordinate belongs to $R$. In particular
\[
   \sum_{w\in\mathcal U}R\,c(w)=\sum_{u\in S}R\,c(u).
\]
The two modules have the same intersection with the first coordinate
axis. Hence every attainable $C_0$ with vanishing higher moments
can already be attained using $S$. Proposition~\ref{prop:fixed-odd-nodes}
computes its minimum valuation there. No other subset can improve
that value, since its columns also belong to the full module.
\end{proof}

For $h=2$ take $\mathcal U=\{1,3,11,19\}$. Every triple contains
two nodes congruent modulo eight. At either of these nodes the sum
of valuations is at least $3+1=4$. The triple $\{1,3,11\}$ attains
four, so allowing the fourth node $19$ leaves the minimum unchanged.
Adjoining $5$ lowers it to three by the triple $\{1,3,5\}$ and
Proposition~\ref{prop:odd-optimal}. For $h=0$ any single node
gives valuation zero.

Returning to Adams operations, the coefficients are
$b_u=d_u u^{2-a}$. The change uses only units in $R$.
The theorem concerns exact scalar identities on the higher weights,
with the same scope as Proposition~\ref{prop:odd-optimal}.

\newpage
\pdfbookmark[2]{The minimum as a difference of Vandermonde valuations}{hbVandermondeGap}
\subsection*{A difference of minimum valuations}

For a finite set $\mathcal U$ of distinct positive odd integers
write $w(S)$ for the valuation of the Vandermonde determinant on
$S\subseteq\mathcal U$. Put
\[
 w(S)=\sum_{\{u,v\}\subseteq S}v_2(u-v),\qquad
 \Delta_j(\mathcal U)=
       \min_{\substack{S\subseteq\mathcal U\\ |S|=j}}w(S)
                 \quad(0\le j\le|\mathcal U|).
\]
The sum runs over unordered pairs of distinct nodes.
In particular $w(\varnothing)=0$ and $w(\{u\})=0$.
We keep the argument $\mathcal U$ to distinguish these numbers
from the filtration discrepancies above.

\begin{followthm}[Difference of valuations]\label{thm:valuation-difference}
Let $0\le h<|\mathcal U|$. For $d_u\in\Z_{(2)}$ and
$C_j=\sum_{u\in\mathcal U}d_u u^j$, the possible $C_0$ subject
to $C_1=\cdots=C_h=0$ form the ideal $2^e\Z_{(2)}$, where
\[
 \boxed{\quad e=\min_{C_0\ne0}v_2(C_0)
       =\Delta_{h+1}(\mathcal U)-\Delta_h(\mathcal U).\quad}
\]
Every set of $h+1$ nodes minimizing $w$ attains this exponent.
\end{followthm}
\begin{proof}
We give a polynomial argument that also proves
Theorem~\ref{thm:allowed-nodes} independently of the change of
basis there. Put $e_*=\Delta_{h+1}(\mathcal U)-\Delta_h(\mathcal U)$.

\emph{Adjoin one node.}
Choose $T$ of size $h$ with $w(T)=\Delta_h(\mathcal U)$ and let
$P_T(t)=\prod_{v\in T}(t-v)$. For every $u\in\mathcal U\setminus T$,
\[
       v_2(P_T(u))=w(T\cup\{u\})-w(T)\ge e_* .
\]
On $T$ the polynomial vanishes. The moment conditions give
$C_0P_T(0)=\sum_{u\in\mathcal U}d_u P_T(u)$. Since $P_T(0)$ is odd,
every attainable $C_0$ lies in $2^{e_*}\Z_{(2)}$.

\emph{Delete one node.}
Choose $S$ of size $h+1$ with $w(S)=\Delta_{h+1}(\mathcal U)$.
For every $u\in S$,
\[
 \sum_{v\in S\setminus\{u\}} v_2(u-v)
           =w(S)-w(S\setminus\{u\})\le e_* .
\]
By the Lagrange formula in Proposition~\ref{prop:fixed-odd-nodes}
we may take $C_0=2^{e_*}$ on $S$, setting all remaining coefficients
to zero. Scaling gives the whole ideal. This includes $h=0$,
when $P_T=1$ and one node suffices.
\end{proof}

\newpage
\pdfbookmark[2]{Projection of the moment modules}{hbMomentProjection}
\subsection*{Projection of the moment modules}

We give a second explanation of the difference in
Theorem~\ref{thm:valuation-difference}. The two minimum valuations measure
the indices of the moment modules before and after the constant
coordinate is removed.

Keep $R=\Z_{(2)}$ and the finite set $\mathcal U$ of distinct positive
odd integers. For $0\le h<|\mathcal U|$ put
\[
 c_h(u)=(1,u,\ldots,u^h)^t,\qquad
 L_h=\sum_{u\in\mathcal U}R\,c_h(u)\subseteq R^{h+1},
 \qquad Q_h=R^{h+1}/L_h .
\]
Write $e_h(\mathcal U)$ for the minimum valuation of a nonzero
$C_0$ when $C_1=\cdots=C_h=0$. Such scalars exist by
Proposition~\ref{prop:fixed-odd-nodes}. They form, together with
zero, the ideal $2^{e_h(\mathcal U)}R$.

\begin{detailprop}[The first coordinate of the moment module]
\label{prop:moment-projection}
For $1\le h<|\mathcal U|$ there is an exact sequence
\[
 \boxed{\quad 0\longrightarrow R/2^{e_h(\mathcal U)}R
     \xrightarrow{\ \iota\ } Q_h
     \xrightarrow{\ \pi\ } Q_{h-1}\longrightarrow0 .\quad}
\]
Here $\iota$ is induced by the first coordinate vector and $\pi$
deletes the first coordinate.
\end{detailprop}
\begin{proof}
Projection sends $c_h(u)$ to $u c_{h-1}(u)$. Each $u$ is a unit
in $R$, so the projection of $L_h$ is exactly $L_{h-1}$. In
particular $\pi$ is well defined and onto. Every vector representing
a kernel class has its last $h$ coordinates in $L_{h-1}$. Subtract
a lift in $L_h$ to make those coordinates zero. The remaining
representative lies on the first axis $R\mathbf e_0$, and two such
representatives differ by an element of
\[
             L_h\cap R\mathbf e_0=2^{e_h(\mathcal U)}R\mathbf e_0 .
\]
This is precisely the defining moment condition.
\end{proof}

\begin{proof}[Second proof of Theorem~\ref{thm:valuation-difference}]
The matrix of columns $c_h(u)$ has full row rank. Smith reduction
over $R$ identifies the length of $Q_h$ with the valuation of the
ideal of maximal minors. Indeed after reduction both numbers are
the sum of the valuations of the diagonal entries. The maximal minors
of the original matrix are the Vandermonde determinants on the
$(h+1)$-element subsets. Thus
\[
          \operatorname{length}_R Q_h=\Delta_{h+1}(\mathcal U).
\]
Additivity of length in Proposition~\ref{prop:moment-projection}
gives $e_h(\mathcal U)=\Delta_{h+1}(\mathcal U)-\Delta_h(\mathcal U)$.
For $h=0$ we have $L_0=R$ and $e_0(\mathcal U)=0$. Any minimizing
set of $h+1$ columns generates a submodule of $L_h$ of the same
colength and hence equals $L_h$. This proves attainment on each
such set.
\end{proof}

The projection in Proposition~\ref{prop:moment-projection} also
splits. After choosing the nodes successively we construct a
section from a polynomial with constant term one and count all
sections in Proposition~\ref{prop:moment-section}
(p.~\resultpage{prop:moment-section}).

\newpage
\pdfbookmark[2]{Successive choice of nodes and the converse}{hbNodeOrder}
\subsection*{Choosing the nodes successively}

One can find the exponent and an optimal set without listing all the
subsets. Start with $T_0=\varnothing$. For $0\le j<|\mathcal U|$,
choose $u_j\in\mathcal U\setminus T_j$ minimizing
\[
        \lambda_j(u)=\sum_{v\in T_j}v_2(u-v),
         \qquad T_{j+1}=T_j\cup\{u_j\}.
\]
The first choice is arbitrary. Since $\lambda_j(u)$ is the valuation
of $\prod_{v\in T_j}(u-v)$, this is Bhargava's $P$-ordering
\cite{Bhargava} for $P=(2)$ in $\Z$.

\begin{followcor}[Successive optimal choices]\label{cor:optimal-node-order}
Every choice among ties gives
\[
 w(T_j)=\Delta_j(\mathcal U),\qquad
 \lambda_j(u_j)=\Delta_{j+1}(\mathcal U)-\Delta_j(\mathcal U)
                       \qquad(0\le j<|\mathcal U|).
\]
In particular the cost of the last choice in $T_{h+1}$ is the
minimum valuation for the moment problem of order $h$.
\end{followcor}
\begin{proof}
Suppose $T_j$ minimizes $w$ in size $j$, as is true for $j=0$.
In the first half of the proof of
Theorem~\ref{thm:valuation-difference}, use $h=j$ and $T=T_j$.
If every unused node gave strict inequality, the same polynomial
would force divisibility by one further power of two, contradicting
the second half of the proof. Thus equality holds for every
minimizer of $\lambda_j$. Adding its cost to $w(T_j)$ proves the
induction step.
\end{proof}

\paragraph{An optimal set of nodes with larger determinant valuation.}
Take $h=3$ and $\mathcal U=\{1,3,5,9,11\}$.
Start with $1$ and then choose $3$ and $5$. The costs are $0,1,3$.
For the fourth node the two options have costs
\[
 \lambda_3(9)=3+1+2=6,\qquad
 \lambda_3(11)=1+3+1=5 .
\]
Thus $\Delta_3(\mathcal U)=4$, $\Delta_4(\mathcal U)=9$ and the
optimal scalar valuation is five. For a four-element set $S$,
let $b(S)$ be the minimum valuation
of the scalar using just $S$, as in Proposition~\ref{prop:fixed-odd-nodes}.
The two middle columns below record the total pair valuation and
the individual sums at the nodes in increasing order.
\[
 \begin{array}{c|c|c|c}
  S & w(S)&
   \big(\sum_{v\in S\setminus\{u\}}v_2(u-v)\big)_{u\in S} & b(S)\\ \hline
  \{1,3,5,11\}&9 &(4,5,4,5)&5\\
  \{1,3,9,11\}&10&(5,5,5,5)&5
 \end{array}
\]
The second set has the same maximum individual sum as the first,
even though its total pair valuation exceeds $\Delta_4(\mathcal U)$.
This disproves the converse of the last assertion of
Theorem~\ref{thm:allowed-nodes}.

The substitution $b_u=d_u u^{2-a}$ carries each optimal choice
back to the odd Adams operations. The minimum concerns exact scalar
identities on the higher weights. Geometric attainment of the bound
in Theorem~\ref{thm:geometric-bott} remains open.

\newpage
\pdfbookmark[2]{Newton polynomials and all elementary divisors}{hbNewtonDivisors}
\subsection*{Newton polynomials and all elementary divisors}

Fix any order $u_0,\ldots,u_{n-1}$ of $\mathcal U$ obtained by
the successive minimum rule above, where $n=|\mathcal U|$.
For $0\le i<n$ put
\[
 P_i(t)=\prod_{\ell<i}(t-u_\ell),\qquad
 \rho_i=v_2(P_i(u_i)).
\]
In particular $P_0=1$ and $\rho_0=0$. For $h<n$ let $B_h$ be the
matrix whose rows are the coefficients of $P_0,\ldots,P_h$ in
increasing monomial order, starting with the constant coefficient.

\begin{followprop}[Elementary divisors of the moment module]
\label{prop:newton-divisors}
For $0\le h<n$ the columns on the first $h+1$ nodes generate
$L_h$, and
\[
 \boxed{\quad B_h L_h=\bigoplus_{i=0}^h 2^{\rho_i}R,\qquad
 Q_h\simeq\bigoplus_{i=0}^h R/2^{\rho_i}R .\quad}
\]
The exponents satisfy $\rho_{i+1}\ge\rho_i+1$ for $i+1<n$.
The factor with exponent zero in the quotient is trivial.
\end{followprop}
\begin{proof}
Only the defining choice rule is needed. It gives
$P_i(u)\in 2^{\rho_i}R$ for every $u\in\mathcal U$, including
earlier nodes, where the value is zero. At $u_{i+1}$ the extra
factor $u_{i+1}-u_i$ in $P_{i+1}$ is even, giving the inequality.

The matrix $B_h$ is unit lower triangular since each polynomial is
monic. The columns $B_hc_h(u)$ are the evaluation vectors
$(P_i(u))_{i=0}^h$. Divide row $i$ by $2^{\rho_i}$.
Every entry lies in $R$, and on the first $h+1$ columns the resulting
matrix is upper triangular with units on the diagonal. These columns
therefore span $R^{h+1}$. Restoring the row factors proves both
formulas, with the divisibility order supplied by the inequality.
\end{proof}

\begin{proof}[Independent proof of Corollary~\ref{cor:optimal-node-order}]
The target vector $C_0\mathbf e_0$ becomes $(C_0P_i(0))_{i=0}^h$.
Since each $P_i(0)$ is odd, this vector belongs to $B_h L_h$
precisely when $C_0\in 2^{\rho_h}R$. Also every maximal minor
of the evaluation matrix has valuation at least
$\sum_{i=0}^h\rho_i$, with equality on the first $h+1$ columns.
Since $\det B_h=1$, the same holds in the monomial basis. Hence
\[
 w(T_{h+1})=\Delta_{h+1}(\mathcal U)=\sum_{i=0}^h\rho_i,\qquad
 e_h(\mathcal U)=\rho_h=\Delta_{h+1}(\mathcal U)-\Delta_h(\mathcal U).
\]
This proves the claim for every choice among ties, including the
first choice, and recovers Theorem~\ref{thm:valuation-difference}.
\end{proof}

\newpage
\pdfbookmark[2]{Computing the elementary divisors from all minors}{hbMomentMinors}
\subsection*{A calculation by determinantal ideals}

Let $V_h$ be the matrix with columns $c_h(u)$, $u\in\mathcal U$,
in any order. We can recover the elementary divisors before choosing
an ordering of the nodes. This also explains why the same initial
list of exponents occurs at every higher order.

\begin{detailprop}[All determinantal ideals]\label{prop:moment-minors}
For $0\le h<|\mathcal U|$ and $1\le j\le h+1$, let
$I_j(V_h)\subset R$ be the ideal generated by the $j$-rowed minors.
Then
\[
 \boxed{\qquad I_j(V_h)=2^{\Delta_j(\mathcal U)}R.\qquad}
\]
The Smith exponents in increasing order, starting at index zero,
are $s_i=\Delta_{i+1}(\mathcal U)-\Delta_i(\mathcal U)$
for $0\le i\le h$.
\end{detailprop}
\begin{proof}
Fix $j$ rows with exponents $0\le d_1<\cdots<d_j\le h$.
Before evaluating at the chosen nodes, their determinant is
\[
             D(x_1,\ldots,x_j)=\det(x_b^{d_a})_{a,b=1}^j .
\]
Identifying two variables gives equal columns. Thus each
$x_c-x_b$, $b<c$, divides $D$ in $\Z[x_1,\ldots,x_j]$.
These polynomials are pairwise nonassociate primes, so their product
divides $D$. Upon evaluation on a set $S$ of $j$ nodes, the minor
therefore lies in $2^{w(S)}R$. The first $j$ rows give the
Vandermonde determinant itself. Choosing a minimizing $S$ proves
the ideal formula, including $j=1$.

Invertible row and column operations preserve $I_j$ by the
Cauchy--Binet formula applied in both directions. In Smith form
the least valuation of a nonzero $j$-rowed minor is
$s_0+\cdots+s_{j-1}$. Taking successive differences, starting with
$\Delta_0(\mathcal U)=0$, gives the assertion.
\end{proof}

\phantomsection\label{par:minor-division}
\begin{proof}[Independent proof of Proposition~\ref{prop:moment-minors} by polynomial division]
Fix the $j$ columns on a set $S$. Divide each selected power
$t^{d_a}$ by the monic polynomial $\prod_{u\in S}(t-u)$.
The remainder $\sum_{\ell=0}^{j-1}b_{a\ell}t^\ell$ has coefficients
in $R$ and agrees with $t^{d_a}$ on $S$. Thus
\[
  (u^{d_a})_{a,u}=(b_{a\ell})_{a,\ell}
                       (u^\ell)_{0\le\ell<j,\,u\in S}.
\]
Every such minor is a multiple in $R$ of the Vandermonde
determinant on $S$. The first $j$ rows give that determinant, so
the minors on these columns generate exactly $2^{w(S)}R$.
Summing the ideals over $S$ gives $2^{\Delta_j(\mathcal U)}R$.
In Smith form the valuation of the $j$th determinantal ideal is
the sum of the first $j$ exponents. Taking successive differences
gives the claimed formula for $s_i$.
\end{proof}

\begin{proof}[Second proof of Proposition~\ref{prop:newton-divisors}]
By Corollary~\ref{cor:optimal-node-order} the successive greedy costs
$\rho_i$ equal $s_i$. The minimum rule gives
$v_2(P_i(u_{i+1}))\ge\rho_i$, and the extra even factor in
$P_{i+1}(u_{i+1})$ gives $\rho_{i+1}\ge\rho_i+1$.
The same rule gives
\[
       B_h L_h\ \subseteq\ \bigoplus_{i=0}^h 2^{\rho_i}R .
\]
The left side has colength $\Delta_{h+1}(\mathcal U)$ since $B_h$
is unimodular. The right side has this same colength by summation,
so equality holds. The first $h+1$ columns also have determinant
valuation $\Delta_{h+1}(\mathcal U)$, hence generate $L_h$.
Taking the quotient gives the stated decomposition of $Q_h$.
\end{proof}

\newpage
\pdfbookmark[2]{An explicit splitting and the number of sections}{hbMomentSections}
\subsection*{Splitting the projection of the moment modules}

We now split the specific map $\pi$ of
Proposition~\ref{prop:moment-projection}, which deletes the
constant coordinate. Fix $1\le h<|\mathcal U|$ and write
$e_h=e_h(\mathcal U)=\rho_h$. Since all nodes are odd, $P_h(0)$
is a unit in $R$. For a greedy ordering define $a_1,\ldots,a_h$ by
\[
             \frac{P_h(t)}{P_h(0)}=1+\sum_{j=1}^h a_jt^j .
\]

\begin{detailprop}[An explicit section and its ambiguity]\label{prop:moment-section}
The sequence
\[
 0\longrightarrow R/2^{e_h}R\xrightarrow{\ \iota\ } Q_h
       \xrightarrow{\ \pi\ } Q_{h-1}\longrightarrow0
\]
admits a retraction of $\iota$ and a section of $\pi$ given by
\[
 \boxed{\begin{aligned}
 r_P([x_0,\ldots,x_h])&=x_0+\sum_{j=1}^h a_jx_j\pmod{2^{e_h}R},\\
 s_P([y_1,\ldots,y_h])&=\left[-\sum_{j=1}^h a_jy_j,y_1,\ldots,y_h\right].
 \end{aligned}}
\]
The total number of $R$-linear sections of $\pi$ is
$2^{\Delta_h(\mathcal U)}$.
\end{detailprop}
\begin{proof}
The row defining $r_P$ takes $c_h(u)$ to $P_h(u)/P_h(0)$, which
lies in $2^{e_h}R$ for every allowed node by the greedy rule.
Thus $r_P$ descends to $Q_h$ and $r_P\iota=1$.
Exactness shows that $\pi$ maps $\ker r_P$ isomorphically to
$Q_{h-1}$. Indeed each lift $x$ of a class can be replaced by
$x-\iota r_P(x)$, and $\ker r_P\cap\im\iota=0$.
Applying this to the lift represented by $(0,y_1,\ldots,y_h)$
gives the displayed formula and proves its independence of the
representative of $[y]$.

Every section is uniquely $s_P+\iota f$ with
$f\in\operatorname{Hom}_R(Q_{h-1},R/2^{e_h}R)$, since the difference
of two sections takes values in $\ker\pi$. By
Proposition~\ref{prop:newton-divisors} the summand $R/2^{\rho_i}R$
of $Q_{h-1}$ contributes $2^{\rho_i}$ choices for $f$. Indeed the
image of its generator can be any element killed by $2^{\rho_i}$
in $R/2^{e_h}R$, and
$\rho_i\le e_h$ for $i<h$. The product is
$2^{\sum_{i=0}^{h-1}\rho_i}=2^{\Delta_h(\mathcal U)}$.
\end{proof}

\begin{detailexample}[Dependence on the greedy choices]\label{ex:moment-section}
Take $\mathcal U=\{1,3,5\}$ and $h=2$. The greedy orders $(1,3,5)$
and $(5,3,1)$ both cost $0,1,3$. They give $a_2=1/3$ and $1/15$,
respectively. The two sections on $[(0,1)]\in Q_1$ differ by
$\iota(-4/15)$, which is nonzero since $v_2(4/15)=2<3$.
Here $\Delta_2(\mathcal U)=1$, so these are all the sections.
\end{detailexample}

\newpage
\pdfbookmark[2]{Classification of all sections by normalized polynomials}{hbClassifySections}
\subsection*{Classification of all sections}

Fix $1\le h<|\mathcal U|$ and put $e=e_h(\mathcal U)$,
$N=2^e$ and $A=R/NR$. We classify sections of the projection
$\pi\colon Q_h\to Q_{h-1}$ of Proposition~\ref{prop:moment-projection}.
All the polynomials used below induce the zero function on the
nodes. Their coefficients in $A$ distinguish the sections.

\begin{detailthm}[Polynomial classification]\label{thm:section-polynomials}
The $R$-linear sections of $\pi$ are in bijection with the set
\[
 \boxed{\quad
   \left\{F(t)=1+\sum_{j=1}^h a_jt^j\in A[t]:
                          F(u)=0\ \text{for all }u\in\mathcal U\right\}.
 \quad}
\]
Choose any lifts $\widetilde a_j\in R$ of the coefficients.
The section corresponding to $F$ is
\[
  s_F([y_1,\ldots,y_h])=
       \left[-\sum_{j=1}^h\widetilde a_j y_j,\,y_1,\ldots,y_h\right].
\]
\end{detailthm}
\begin{proof}
Write $\widetilde F(t)=1+\sum_{j=1}^h\widetilde a_j t^j$.
Let $\widetilde s_F\colon R^h\to R^{h+1}$ denote the displayed
formula before taking classes. The first coordinate of the input
is the constant moment. On a generating relation of $Q_{h-1}$,
\[
 \widetilde s_F(c_{h-1}(u))
     = u^{-1}c_h(u)-u^{-1}\widetilde F(u)\mathbf e_0 .
\]
The first term belongs to $L_h$ since $u$ is a unit. The second
belongs to $L_h$ exactly when $F(u)=0$ in $A$, since
$L_h\cap R\mathbf e_0=NR\mathbf e_0$. This proves the precise
condition for descent. Changing the lifts changes the output only
by $NR\mathbf e_0$. The tail is $y$, so $\pi s_F=1$.

Conversely, let $s$ be any section and let $f_j$ be the $j$th
standard vector of $R^h$, $1\le j\le h$. Since the two classes
$s([f_j])$ and $[(0,f_j)]$ have the same image under $\pi$,
exactness gives unique coefficients $a_j\in A$ with
\[
           s([f_j])-[(0,f_j)]=\iota(-a_j).
\]
By linearity these coefficients recover $s$ on all representatives.
Since $s$ kills the classes of the generating relations, the
calculation above forces $F$ to vanish on the nodes. This inverts
the construction.
\end{proof}

\phantomsection\label{par:section-retraction-proof}
\begin{proof}[Independent proof of Theorem~\ref{thm:section-polynomials} by retractions]
Sections $s$ of $\pi$ and retractions $r$ of $\iota$ determine each other by
\[
  r_s(x)=\iota^{-1}\bigl(x-s(\pi x)\bigr),\qquad
  s_r(\pi x)=x-\iota r(x).
\]
The first difference lies in $\im\iota$. In the second formula replacing
$x$ by $x+\iota(t)$ changes the result by $\iota(t)-\iota(t)=0$.
These maps satisfy $r_s\iota=1$ and $\pi s_r=1$, and substitution
gives $s_{r_s}=s$ and $r_{s_r}=r$.

Pulling $r$ back to $R^{h+1}$ gives a unique row
$(1,a_1,\ldots,a_h)$ over $A$, since $r([\mathbf e_0])=1$.
Conversely such a row gives a retraction exactly when it kills $L_h$.
On $c_h(u)$ its value is $F(u)$. Taking $x=[(0,y)]$ in the second
formula recovers $s_F$.
\end{proof}

In particular two greedy choices give the same section precisely
when their normalized Newton polynomials agree coefficient by
coefficient modulo $N$. The next calculation enumerates all the
polynomials, including those outside this construction.

\newpage
\pdfbookmark[2]{Counting all sections and the limits of greedy choices}{hbSectionFamily}
\subsection*{Counting sections in Newton coordinates}

\begin{proof}[Independent count in Proposition~\ref{prop:moment-section}]
Fix one greedy ordering. Reduce the monic Newton polynomials $P_i$
modulo $N$. Their coefficient matrix is still unit triangular, so
each polynomial of degree at most $h$ has a unique expression
$F=\sum_{i=0}^h d_iP_i$ over $A$. We claim that
\[
 F|_{\mathcal U}=0
 \quad\Longleftrightarrow\quad
 d_i\in 2^{e-\rho_i}A\qquad(0\le i\le h).
\]
Indeed $P_i(u)\in 2^{\rho_i}R$ on every node, proving sufficiency.
For necessity evaluate successively at $u_0,\ldots,u_h$.
At $u_i$ later basis elements vanish, and earlier terms satisfying
their conditions vanish everywhere. Thus $d_i P_i(u_i)=0$ in $A$.
Since $P_i(u_i)$ has valuation $\rho_i\le e$, this gives exactly
the stated condition.

Choose $d_i$ for $i<h$ independently in the indicated ideals.
There are $2^{\rho_i}$ choices for each. As $\rho_h=e$, the
last coefficient is unrestricted by vanishing. Normalization gives
\[
    d_h=P_h(0)^{-1}\left(1-\sum_{i<h}d_iP_i(0)\right)\quad\text{in }A.
\]
Theorem~\ref{thm:section-polynomials} therefore gives
$2^{\sum_{i<h}\rho_i}=2^{\Delta_h(\mathcal U)}$ sections.
\end{proof}

\begin{detailprop}[How many sections come from greedy choices?]\label{prop:greedy-section-family}
Let $h=2$, $d=2^a$ with $a\ge1$ and
$\mathcal U=\{1,1+d,1+2d\}$. There are $2^a$ linear sections.
Exactly two arise from the normalized Newton polynomials of
greedy orderings.
\end{detailprop}
\begin{proof}
The two adjacent differences have valuation $a$ and the remaining
difference has valuation $a+1$. Thus $\Delta_2=a$,
$\Delta_3=3a+1$ and $e_2=2a+1$. The count follows.
Only the two adjacent pairs can occur as the first two nodes,
and either can occur. Their normalized quadratic coefficients differ by
\[
 \frac{1}{1+d}-\frac{1}{(1+d)(1+2d)}
             =\frac{2d}{(1+d)(1+2d)} .
\]
Its valuation $a+1$ is less than $2a+1$, so the sections are distinct.
\end{proof}

\begin{detailexample}[Four sections, two from greedy choices]\label{ex:four-moment-sections}
At $a=1$ we recover Example~\ref{ex:moment-section}. At $a=2$
the nodes are $1,5,9$ and $N=32$. Write $F=1+a_1t+a_2t^2$.
The relation at $1$ gives $a_1=-1-a_2$. The remaining relations
are $20a_2=4$ and $72a_2=8$ modulo $32$. Thus
$a_2\equiv5\pmod8$. The four coefficient pairs in
Theorem~\ref{thm:section-polynomials} are
\[
\begin{array}{c|rrrr}
 a_1 & 26 & 18 & 10 & 2\\
 a_2 & 5  & 13 & 21 & 29\\ \hline
 \text{greedy pair} & \{5,9\} & \{1,5\} & \text{none} & \text{none}
\end{array}
\]
Indeed $1/45=5$ and $1/5=13$ in $A$. The other two pairs
of coefficients give sections that no greedy ordering produces.
\end{detailexample}

\begin{detailcor}[Degree and reduction]\label{cor:section-degree}
Every $F$ in Theorem~\ref{thm:section-polynomials} has degree exactly $h$
and satisfies $F(t)\equiv(t+1)^h\pmod 2$.
\end{detailcor}
\begin{proof}
In the Newton expansion above, $\rho_i<\rho_h=e$ for $i<h$, so
all $d_i$ with $i<h$ are even. Since $F(0)=1$ and $P_h(0)$ is odd,
$d_h$ is odd. It is the leading coefficient, and each factor of
$P_h$ reduces to $t+1$.
\end{proof}

\newpage
\pdfbookmark[2]{Which sets can start a greedy ordering?}{hbGreedyPrefixes}
\subsection*{Which sets can start a greedy ordering?}

Call an ordering \emph{greedy} if it follows the minimum rule in
Corollary~\ref{cor:optimal-node-order}. A prefix of size $k$ means
the set of its first $k$ nodes. For a nonempty subset $S$ write
$e_j(S)$ for the optimal scalar valuation with nodes restricted to
$S$, for $0\le j<|S|$.

Conditions (1) and (2) below are equivalent by Grinberg--Petrov
\cite[Theorems~4.1--4.2 and Proposition~9.2]{GrinbergPetrov}.
With vertex weights zero and $d(u,v)=-v_2(u-v)$ for $u\ne v$,
their perimeter is $-w(S)$ and their greedy rule is ours.
The proof below relates both conditions to interpolation in every
order.

\begin{followthm}[Greedy prefixes]\label{thm:greedy-prefix}
Let $S\subseteq\mathcal U$ have size $k\ge1$. The following
conditions are equivalent.
\begin{enumerate}
\item $w(S)=\Delta_k(\mathcal U)$.
\item $S$ is a prefix of some greedy ordering of $\mathcal U$.
\item $e_j(S)=e_j(\mathcal U)$ for every $0\le j<k$.
\end{enumerate}
If these conditions hold, every greedy ordering of $S$ extends to
a greedy ordering of $\mathcal U$.
\end{followthm}
\begin{proof}
Giving coefficient zero to all new nodes shows that
$e_j(S)\ge e_j(\mathcal U)$. Telescoping
Theorem~\ref{thm:valuation-difference} for the two sets gives
\[
 \boxed{\quad w(S)-\Delta_k(\mathcal U)
     =\sum_{j=0}^{k-1}\bigl(e_j(S)-e_j(\mathcal U)\bigr).\quad}
\]
Since every summand is nonnegative, (1) and (3) are equivalent.
Corollary~\ref{cor:optimal-node-order} gives (2) $\Rightarrow$ (1).

Assume (3) and take any greedy ordering of $S$. Suppose its first
$j$ choices have been made greedily in $\mathcal U$, starting
with $j=0$. The next choice costs $e_j(S)$ by
Corollary~\ref{cor:optimal-node-order} applied to $S$. The least
available cost at the same prefix in $\mathcal U$ is $e_j(\mathcal U)$
by that corollary applied to $\mathcal U$. These costs agree.
Thus the next choice is allowed in $\mathcal U$. Induction reaches
$S$, after which one can continue by the minimum rule.
\end{proof}

\paragraph{All five supports in the example.}
For $\mathcal U=\{1,3,5,9,11\}$ the order $1,3,5,11,9$ gives
costs $0,1,3,5,7$. The table lists every support of size four.
Here $b(S)=e_3(S)$, and the individual sums are in increasing
node order.
\[
 \begin{array}{c|c|c|c|c}
 S & w(S)&\text{individual sums}& b(S)&\text{greedy prefix}\\ \hline
 \{1,3,5,9\}  &10&(6,3,5,6)&6&\text{no}\\
 \{1,3,5,11\} & 9&(4,5,4,5)&5&\text{yes}\\
 \{1,3,9,11\} &10&(5,5,5,5)&5&\text{no}\\
 \{1,5,9,11\} &10&(6,5,6,3)&6&\text{no}\\
 \{3,5,9,11\} & 9&(5,4,4,5)&5&\text{yes}
 \end{array}
\]
For $\{1,3,9,11\}$ the costs are $0,1,4,5$. The excess in $w$
occurs at order two, although the final scalar is optimal.
In increasing node order, the two choices
\[
 \begin{array}{c|c}
 \{1,3,5,11\}&(66,-55,22,-1)\\
 \{1,3,9,11\}&(297/5,-33,11,-27/5)
 \end{array}
\]
of support and coefficients both give $(C_0,C_1,C_2,C_3)=(32,0,0,0)$.
The denominator five is a unit in $R$.

\newpage
\pdfbookmark[2]{Greedy prefixes and equality of moment modules}{hbAllMoments}
\subsection*{Greedy prefixes preserve all attainable moments}

For a nonempty subset $S\subseteq\mathcal U$ and $0\le j<|S|$ put
\[
          L_j(S)=\sum_{u\in S}R\,c_j(u)\subseteq R^{j+1}.
\]
Thus $L_j(\mathcal U)=L_j$. A vector in this module prescribes all
the moments through order $j$, including the higher moments that
were set to zero in the scalar problem.

\begin{detailthm}[Equality of the moment modules]\label{thm:prefix-modules}
Let $|S|=k\ge1$. Each condition in Theorem~\ref{thm:greedy-prefix}
is equivalent to
\[
 \boxed{\quad L_{k-1}(S)=L_{k-1}(\mathcal U).\quad}
\]
It is also equivalent to $L_j(S)=L_j(\mathcal U)$ for every
$0\le j<k$. For arbitrary $S$ of size $k$ one has
\[
 \left|L_{k-1}(\mathcal U)/L_{k-1}(S)\right|
        =2^{w(S)-\Delta_k(\mathcal U)} .
\]
\end{detailthm}
\begin{proof}
The $k$ columns on $S$ form a square Vandermonde matrix. Hence
$L_{k-1}(S)$ has colength $w(S)$ in $R^k$. By
Proposition~\ref{prop:moment-minors}, $L_{k-1}(\mathcal U)$ has
colength $\Delta_k(\mathcal U)$. The difference is the length of
the indicated quotient. Since $R$ has residue field $\F_2$, this
gives the order formula. The quotient vanishes exactly under
condition~(1) of Theorem~\ref{thm:greedy-prefix}.
Truncation to coordinates $0,\ldots,j$ takes each module onto
the corresponding $L_j$, giving all the lower equalities.
The converse includes $j=k-1$.
\end{proof}

\begin{proof}[Direct proof of the extension assertion in Theorem~\ref{thm:greedy-prefix}]
Suppose the modules agree. At any stage let $T\subset S$ consist
of the $j<k$ nodes already chosen. Apply the coefficient row of
$P_T(t)=\prod_{v\in T}(t-v)$ to $L_j(S)=L_j(\mathcal U)$. This gives
\[
         \sum_{u\in S}R\,P_T(u)=
         \sum_{u\in\mathcal U}R\,P_T(u).
\]
The chosen nodes contribute zero. Both ideals are nonzero and
their valuations are the least costs among unused nodes in the
two sets. Thus every next choice allowed in $S$ is allowed in
$\mathcal U$. Starting with $T=\varnothing$ gives the prescribed
greedy order of $S$, after which one continues on $\mathcal U$.
\end{proof}

For $S=\{1,3,9,11\}$ in the preceding example the quotient has
order two. Its nonzero class is represented by $c_3(5)$, the only
omitted column. Indeed the coefficient of $c_3(1)$ in the expansion
of $c_3(5)$ over $\Q$ on $S$ is the value at $5$ of the Lagrange
polynomial for $1$, namely
\[
        \frac{(5-3)(5-9)(5-11)}{(1-3)(1-9)(1-11)}
             =-\frac{3}{10}\notin R .
\]
Thus this support attains the optimal last scalar while missing
the moment vector $(1,5,25,125)^t$.

\newpage
\pdfbookmark[2]{Relative moment modules and a test by single exchanges}{hbRelativeMoments}
\subsection*{Relative moment modules and a test by single exchanges}

For $\varnothing\ne S\subseteq\mathcal U$, $k=|S|$, put
\[
  \mathcal D_j(S,\mathcal U)=L_j(\mathcal U)/L_j(S)
                         \qquad(0\le j<k).
\]
These groups measure which moment vectors are lost when the
allowed nodes are restricted to $S$. We can test equality of the
modules in Theorem~\ref{thm:prefix-modules} by changing just one
node at a time.

\begin{detailthm}[All orders and the local exchange criterion]\label{thm:moment-exchange}
For every $0\le j<k$ one has
\[
 \boxed{\quad |\mathcal D_j(S,\mathcal U)|
             =2^{\Delta_{j+1}(S)-\Delta_{j+1}(\mathcal U)}.\quad}
\]
The set $S$ is a greedy prefix if and only if
\[
      w((S\setminus\{s\})\cup\{v\})\ge w(S)
         \qquad(s\in S,\ v\in\mathcal U\setminus S).
\]
\end{detailthm}
\begin{proof}
The inclusion $L_j(S)\subseteq L_j(\mathcal U)$ gives an exact sequence
\[
 0\longrightarrow\mathcal D_j(S,\mathcal U)
   \longrightarrow R^{j+1}/L_j(S)
   \longrightarrow R^{j+1}/L_j(\mathcal U)\longrightarrow0 .
\]
By Proposition~\ref{prop:moment-minors} the last two modules have
lengths $\Delta_{j+1}(S)$ and $\Delta_{j+1}(\mathcal U)$.
Taking their difference gives the order formula since $R/2R=\F_2$.

For $v\in\mathcal U\setminus S$ expand the omitted column in the
basis on $S$ over $\Q$. Lagrange interpolation gives
\[
  c_{k-1}(v)=\sum_{s\in S}\ell_s(v)c_{k-1}(s),\qquad
  \ell_s(v)=\prod_{t\in S\setminus\{s\}}\frac{v-t}{s-t}.
\]
The pairs avoiding $s$ are unchanged in the exchange. Hence
\[
 v_2(\ell_s(v))=w((S\setminus\{s\})\cup\{v\})-w(S).
\]
The inequalities hold exactly when every omitted column has all
coordinates in $R$, equivalently when $L_{k-1}(S)=L_{k-1}(\mathcal U)$.
Theorem~\ref{thm:prefix-modules} completes the proof. This includes
$k=1$ by the empty product and $S=\mathcal U$ by vacuity.
\end{proof}

For a single omitted column the same calculation gives
\[
 \operatorname{ord}_{\mathcal D_{k-1}(S,\mathcal U)}[c_{k-1}(v)]
      =2^{\max\{0,\,\max_{s\in S}(-v_2(\ell_s(v)))\}} .
\]
Indeed a multiple belongs to $L_{k-1}(S)$ exactly when it clears
the powers of two in every denominator.
For $S=\{1,3,9,11\}$ and $v=5$ as above, the coordinates are
$(-3/10,1,1/2,-1/5)$, again giving order two.

\newpage
\pdfbookmark[2]{The relative exact sequence and a nonsplit example}{hbRelativeSequence}
\subsection*{The relative exact sequence}

Write $\mathcal D_j=\mathcal D_j(S,\mathcal U)$ for the groups
just defined. To compare consecutive orders we now delete the
constant coordinate. This uses the fact that every node is a unit.
Truncation in Theorem~\ref{thm:prefix-modules} instead retains
the constant coordinate.

\begin{detailthm}[Relative exact sequence]\label{thm:relative-moment-sequence}
For $1\le j<k$ there is an exact sequence
\[
 \boxed{\quad
 0\longrightarrow
     \frac{2^{e_j(\mathcal U)}R}{2^{e_j(S)}R}
  \xrightarrow{\ \alpha_j\ }\mathcal D_j
  \xrightarrow{\ \pi_j\ }\mathcal D_{j-1}\longrightarrow0 .
 \quad}
\]
Here $\alpha_j([t])=[t\mathbf e_0]$ and $\pi_j$ deletes the first
coordinate. In particular $\mathcal D_{k-1}$ has a filtration with
cyclic factors of orders $2^{e_j(S)-e_j(\mathcal U)}$ for
$1\le j<k$, allowing trivial factors.
\end{detailthm}
\begin{proof}
For $B=S$ or $\mathcal U$, deletion takes $c_j(u)$ to
$u c_{j-1}(u)$ and therefore maps $L_j(B)$ onto $L_{j-1}(B)$.
This gives a well-defined surjection on the relative quotients.
If the tail of $x\in L_j(\mathcal U)$ belongs to $L_{j-1}(S)$,
subtract a lift in $L_j(S)$. The resulting representative of
$[x]$ lies on the first axis. On that axis the two lattices satisfy
\[
       L_j(B)\cap R\mathbf e_0=2^{e_j(B)}R\mathbf e_0
\]
by the defining scalar condition. This proves injectivity of
$\alpha_j$ and identifies its image with $\ker\pi_j$.
Since $\mathcal D_0=0$, successively pulling back filtrations
along the surjections proves the final assertion.
\end{proof}

Multiplying the factor orders and using
Theorem~\ref{thm:moment-exchange} recovers the telescoping identity
in Theorem~\ref{thm:greedy-prefix}. The splitting of
Proposition~\ref{prop:moment-section} concerns the ambient quotients
$Q_j$. The relative sequence can fail to split.

\begin{detailexample}[A nonsplit relative sequence]\label{ex:relative-nonsplit}
Let $\mathcal U=\{1,3,5,9\}$ and $S=\{1,5,9\}$.
The greedy orders beginning with $1,3,5$ on $\mathcal U$ and
$1,5,9$ on $S$ give costs $(0,1,3)$ and $(0,2,5)$.
Thus $|\mathcal D_1|=2$ and $|\mathcal D_2|=8$.
The sole omitted column has expansion
\[
       c_2(3)=\tfrac38 c_2(1)+\tfrac34 c_2(5)-\tfrac18 c_2(9).
\]
Its class has order eight, so the sequence at $j=2$ is isomorphic to
\[
  0\longrightarrow\Z/4\xrightarrow{\ \times 2\ }\Z/8
    \xrightarrow{\ \mathrm{mod}\,2\ }\Z/2\longrightarrow0 .
\]
A section would give a direct sum of exponent four, contradicting
the order of this class.
\end{detailexample}

\paragraph{The maps in Example~\ref{ex:relative-nonsplit}.}
Write $g=[c_2(3)]$ and $y=[c_1(3)]$. The sole omitted node generates
both relative groups, so $y$ has order two and $\pi_2(g)=3y=y$.
For the generator $[8]$ of $8R/32R$, the identity
\[
  8\mathbf e_0+2c_2(3)
    =12c_2(1)-3c_2(5)+c_2(9)=(10,6,18)^t
\]
gives $\alpha_2([8])=-2g$. Thus the generators $[8],-g,y$ give
the displayed maps. Every lift of $y$ is an odd multiple of $g$
and has order eight, which also rules out a section.

\newpage
\pdfbookmark[2]{Compatible sections and the relative splitting criterion}{hbRelativeSplitting}
\subsection*{When does the relative sequence split?}

Fix $\varnothing\ne S\subseteq\mathcal U$ and $1\le j<|S|$.
For $B=S,\mathcal U$ write $Q_i(B)=R^{i+1}/L_i(B)$, and put
\[
 a=e_j(\mathcal U),\qquad b=e_j(S),\qquad
 A_n=R/2^nR,\qquad K=2^aR/2^bR\subseteq A_b .
\]
The first-axis ideals satisfy $2^bR\subseteq2^aR$, so $b\ge a$.
We identify $K$ with $2^aA_b$. All sections below are $R$-linear.

\phantomsection\label{par:relative-snake}
\begin{proof}[Independent proof of Theorem~\ref{thm:relative-moment-sequence} by the snake lemma]
Use Proposition~\ref{prop:moment-projection} for $S$ and $\mathcal U$.
The inclusions of lattices give the following commutative diagram with exact rows
\[
\begin{array}{ccccccccc}
 0&\longrightarrow&A_b&\xrightarrow{\ \iota_S\ }&Q_j(S)
 &\xrightarrow{\ p_S\ }&Q_{j-1}(S)&\longrightarrow&0\\
 &&\big\downarrow\mathrlap{\scriptstyle\,\lambda}
 &&\big\downarrow\mathrlap{\scriptstyle\,q_j}
 &&\big\downarrow\mathrlap{\scriptstyle\,q_{j-1}}\\
 0&\longrightarrow&A_a&\xrightarrow{\ \iota_{\mathcal U}\ }&Q_j(\mathcal U)
 &\xrightarrow{\ p_{\mathcal U}\ }&Q_{j-1}(\mathcal U)&\longrightarrow&0 .
\end{array}
\]
Here $\lambda$ is reduction and $q_i$ takes the same representative
modulo the larger lattice. All three vertical maps are onto.
Their kernels are $K,\mathcal D_j,\mathcal D_{j-1}$, respectively.
The snake lemma gives the short exact sequence on these kernels
since $\operatorname{coker}\lambda=0$. Restricting $\iota_S$ and
$p_S$ gives exactly $\alpha_j$ and $\pi_j$. Starting at
$\mathcal D_0=0$ and pulling back the successive filtrations gives
the stated cyclic factors.
\end{proof}

Each row splits by Proposition~\ref{prop:moment-section}.
The issue is whether the sections can be chosen to commute with
the quotient maps. A section $s_S$ of $p_S$ must carry
$\ker q_{j-1}$ into $\ker q_j$ to induce a relative section.
This condition also suffices to define a lower section by
$s_{\mathcal U}(q_{j-1}y)=q_js_S(y)$. The converse problem is to
extend a given relative section to such a pair.

\begin{detailthm}[Relative splitting and enumeration]\label{thm:relative-splitting}
Let $\mathcal P$ be the set of polynomials $F\in A_b[t]$ satisfying
\[
 \boxed{\quad \deg F\le j,\qquad F(0)=1,\qquad
 F(s)=0\ (s\in S),\qquad F(u)\in 2^a A_b\ (u\in\mathcal U).\quad}
\]
The following conditions are equivalent.
\begin{enumerate}
\item The relative projection $\pi_j$ has a section.
\item The two rows admit sections $s_S,s_{\mathcal U}$ with
      $q_j s_S=s_{\mathcal U}q_{j-1}$.
\item $\mathcal P$ is nonempty.
\end{enumerate}
Every section $\sigma$ of $\pi_j$ is obtained by restricting $s_F$
for some $F\in\mathcal P$. The exact number of choices for each $\sigma$ is
\[
 \boxed{\qquad
  \left|\{F\in\mathcal P:s_F|_{\mathcal D_{j-1}}=\sigma\}\right|
          =2^{\Delta_j(\mathcal U)} .\qquad}
\]
In particular, when the sequence splits, the total number of
relative sections is
\[
  \frac{|\mathcal P|}{2^{\Delta_j(\mathcal U)}}
    =\big|\mathcal D_{j-1}[2^{b-a}]\big|,
    \qquad M[2^d]=\{x\in M:2^dx=0\}.
\]
\end{detailthm}

\newpage
\pdfbookmark[2]{Extending and counting relative sections}{hbRelativeExtension}
\begin{proof}[Proof of Theorem~\ref{thm:relative-splitting}]
\emph{Restriction.}
For $F\in\mathcal P$ the reduction $\overline F$ modulo $2^a$ vanishes on
$\mathcal U$. Theorem~\ref{thm:section-polynomials} gives sections
$s_F$ and $s_{\overline F}$ of the upper and lower rows. Using the
same coefficient lifts in both formulas proves commutativity.
Conversely, evaluating a commuting pair on the classes of the standard
vectors of $R^j$ shows that the lower coefficients are the reductions
of the upper ones, since $\iota_{\mathcal U}$ is injective.
Thus (2) and (3) are equivalent. Restricting $s_F$ to
$\ker q_{j-1}$ gives a relative section $\sigma$, proving (1).
The \hyperref[par:section-retraction-proof]{retraction formula}
for $s_F$ gives, for $x\in\mathcal D_j$,
\[
  \iota_S r_{s_F}(x)=x-s_F(p_S x)=x-\sigma(\pi_jx)
                       \in\alpha_j(K).
\]
Since $\alpha_j$ is the restriction of $\iota_S$, the upper
retraction restricts to the one determined by $\sigma$.

\emph{Extension.}
Start with any section $\sigma$ of $\pi_j$. If $b=a$, then $K=0$
and $\pi_j$ is an isomorphism. Any normalized polynomial of
Theorem~\ref{thm:section-polynomials} for $\mathcal U$ belongs to
$\mathcal P$ and induces the unique section.

Suppose $b>a$. Regard the corresponding retraction
\[
 r(x)=\alpha_j^{-1}\bigl(x-\sigma(\pi_j x)\bigr),
 \qquad x\in\mathcal D_j ,
\]
as a map into $A_b$ with values in $K$. We first extend it to
$Q_j(S)$ with values in $A_b$. This finite module is killed by
$2^b$ by Proposition~\ref{prop:newton-divisors}. Suppose the current extension $r_H$ is defined on a submodule $H$,
starting with $H=\mathcal D_j$. For $x\notin H$ let $2^m$ be its
order modulo $H$. Since $2^{b-m}r_H(2^mx)=0$, we have
$r_H(2^mx)\in 2^mA_b$. Choose $y\in A_b$ with $2^my=r_H(2^mx)$ and set
\[
   r_{H+Rx}(z+tx)=r_H(z)+ty\qquad (z\in H,\ t\in R).
\]
This respects every relation because $\{t\in R:tx\in H\}=2^mR$.
Finiteness gives an extension $\widetilde r$ to $Q_j(S)$.

Put $c=\widetilde r([\mathbf e_0])$. Since $r\alpha_j=1$,
we have $2^ac=2^a$ in $A_b$. Hence $c\equiv1\pmod{2^{b-a}}$,
so $c$ is a unit and multiplication by $c^{-1}$ fixes $K$ pointwise.
Thus $c^{-1}\widetilde r$ retracts $\iota_S$ and still restricts to
$r$. Its polynomial $F$ vanishes on $S$. For $u\in\mathcal U$ the
class $[c_j(u)]$ lies in $\mathcal D_j$, so $F(u)\in K$. This gives
$F\in\mathcal P$ inducing the prescribed $\sigma$.

\emph{Enumeration.}
Fix one such retraction of $\iota_S$. All others inducing $\sigma$
are obtained by adding a map to $A_b$ vanishing on both $\mathcal D_j$
and $[\mathbf e_0]$. Indeed $\sigma$ determines $r$ uniquely.
Quotienting first by $\mathcal D_j$ gives $Q_j(\mathcal U)$ and
then by the first axis gives $Q_{j-1}(\mathcal U)$. The choices
therefore form a translate of
$\operatorname{Hom}_R(Q_{j-1}(\mathcal U),A_b)$.
The Smith exponents of $Q_{j-1}(\mathcal U)$ are at most $a\le b$, so each
cyclic factor of order $2^d$ contributes $2^d$ maps. Their product
is $|Q_{j-1}(\mathcal U)|=2^{\Delta_j(\mathcal U)}$.
By Theorem~\ref{thm:section-polynomials} distinct retractions
give distinct polynomials.

Finally, if $\sigma$ exists, every relative section is uniquely
$\sigma+\alpha_j f$ with $f\in\operatorname{Hom}_R(\mathcal D_{j-1},K)$.
Since $K\simeq R/2^{b-a}R$, a cyclic summand of order $2^d$ contributes
$2^{\min(d,b-a)}$ choices, exactly the size of its subgroup killed by
$2^{b-a}$. This proves the total count, also when $b=a$.
\end{proof}

\begin{proof}[A second proof of nonsplitting in Example~\ref{ex:relative-nonsplit}]
Here $b=5$ and $a=3$. The four polynomials $1+a_1t+a_2t^2$
in Example~\ref{ex:four-moment-sections} satisfy $a_1=-1-a_2$
and $a_2\equiv5\pmod8$. Each gives
$F(3)=-2+6a_2\equiv4\pmod8$ at the omitted node.
Thus $\mathcal P$ is empty.
\end{proof}

\newpage
\pdfbookmark[2]{Extending retractions by passing to a quotient}{hbRelativeQuotient}
\subsection*{Extending a prescribed section by a quotient}

Keep the notation of Theorem~\ref{thm:relative-splitting}. Write
$M=Q_j(S)$ and $z=[\mathbf e_0]\in M$. Thus $\iota_S$ identifies
$A_b$ with $Rz$, and $Rz\cap\mathcal D_j=\alpha_j(K)$.

\paragraph{Why enlarge the codomain?}
In the extension step above we regard $r\colon\mathcal D_j\to K$
as a map into $A_b$. This is essential when $b>a$. Indeed $a\ge1$
since $j\ge1$ and the nodes are odd. Any $R$-linear map $f\colon M\to K$ satisfies
\[
        f(2^az)\in 2^aK,\qquad
        r(2^az)=r\bigl(\alpha_j([2^a])\bigr)=[2^a]\notin 2^aK .
\]
The last class generates the nonzero cyclic group $K$.
Thus no extension with values in $K$ exists. The following argument
constructs a normalized extension into $A_b$ directly.

\phantomsection\label{par:relative-quotient}
\begin{proof}[Independent proof of Theorem~\ref{thm:relative-splitting} by a quotient]
The section formulas in Theorem~\ref{thm:section-polynomials}
show that a polynomial in $\mathcal P$ gives a commuting pair by
reduction modulo $2^a$. Conversely, commutation on the standard
vectors forces this reduction coefficient by coefficient.
Such a pair restricts to a relative section.

Fix any section $\sigma$ of $\pi_j$ and put
$C=\sigma(\mathcal D_{j-1})$. The restriction of $p_S$ to $C$
is an isomorphism onto $\mathcal D_{j-1}$. In particular
$C\cap Rz=0$, and $p_S^{-1}(\mathcal D_{j-1})=C+Rz$ by
subtracting $\sigma(p_Sx)$ from any $x$ in this inverse image.
We obtain the exact sequence
\[
 0\longrightarrow A_b\xrightarrow{\ 1\mapsto z+C\ }M/C
   \xrightarrow{\ \overline{q_{j-1}p_S}\ }Q_{j-1}(\mathcal U)
   \longrightarrow0 .
\]
By Proposition~\ref{prop:newton-divisors}, $2^bM=0$. Since $z+C$
has order $2^b$, in a cyclic decomposition of $M/C$ some coordinate
of $z+C$ has that full order. Its factor is $A_b$ and that
coordinate is a unit. If $\ell\colon M/C\to A_b$ is the corresponding
projection, the normalized map
\[
  \widehat r\colon M\longrightarrow A_b,\qquad
  \widehat r(x)=\ell(z+C)^{-1}\ell(x+C)
\]
sends $z$ to one and kills $C$. This construction also works for $b=a$.

For any $x\in\mathcal D_j$ write
\[
   x=\alpha_j(v)+\sigma(\pi_jx),\qquad v\in K .
\]
Then $\widehat r(x)=v$ and
$x-\iota_S\widehat r(x)=\sigma(\pi_jx)$. The polynomial of $\widehat r$
therefore takes values in $K$ on $\mathcal U$, since each $[c_j(u)]$
for $u\in\mathcal U$ belongs to $\mathcal D_j$. Its section restricts
to $\sigma$ by the \hyperref[par:section-retraction-proof]{retraction formula}.
Conversely the retraction of any section inducing $\sigma$ kills $C$.

Thus the polynomials above $\sigma$ correspond exactly to retractions
of the displayed injection. In the splitting $M/C\simeq A_b\oplus Q_{j-1}(\mathcal U)$ each such
retraction is the identity on the first factor and arbitrary on the
second. There are exactly $|Q_{j-1}(\mathcal U)|=2^{\Delta_j(\mathcal U)}$
choices since every cyclic factor of the second summand is killed by
$2^b$. Finally every relative section is uniquely $\sigma+\alpha_j f$
with $f\in\operatorname{Hom}_R(\mathcal D_{j-1},K)$.
Each cyclic summand $A_d$ of $\mathcal D_{j-1}$ contributes
$2^{\min(d,b-a)}$ choices, giving the asserted total count.
\end{proof}

\newpage
\pdfbookmark[2]{Weighted Vandermonde minima and relative splitting}{hbWeightedSplitting}
\subsection*{A splitting criterion using only the nodes}

The congruences in Theorem~\ref{thm:relative-splitting} can be
tested without enumerating any polynomials. Put $t=b-a$ and write
$X$ for the polynomial variable. For $0\le i\le |S|$ define
\[
   W_i(t)=\min_{\substack{T\subseteq\mathcal U\\ |T|=i}}
        \bigl(w(T)+t\,|T\setminus S|\bigr).
\]
Each node outside $S$ contributes an extra $t$ to the valuation.
We write $\operatorname{Sec}(\pi_j)$ for the set of relative sections.

\begin{detailthm}[Weighted splitting criterion]\label{thm:weighted-splitting}
For $1\le j<|S|$ the relative sequence in
Theorem~\ref{thm:relative-moment-sequence} splits precisely when
\[
           \boxed{\quad W_{j+1}(t)-W_j(t)=b .\quad}
\]
In this case
\[
   |\mathcal P|=2^{W_j(t)},\qquad
   |\operatorname{Sec}(\pi_j)|=2^{W_j(t)-\Delta_j(\mathcal U)} .
\]
More generally, the difference from equality is given by
\[
 b-W_{j+1}(t)+W_j(t)
    =\log_2\big|\alpha_j(K)\cap 2^t\mathcal D_j\big| .
\]
\end{detailthm}
\begin{proof}
For $i=j-1,j$ put
\[
 B_i=L_i(S)+2^tL_i(\mathcal U),\qquad N_i=R^{i+1}/B_i .
\]
Use the columns $c_i(u)$ on $S$ and $2^tc_i(u)$ on
$\mathcal U\setminus S$. The maximal minor on a set $T$ of $i+1$
nodes has valuation $w(T)+t|T\setminus S|$ by factoring out the
column scalars. By Smith reduction the minimum
of these valuations is the colength of $B_i$. Hence
\[
                   |N_i|=2^{W_{i+1}(t)}.
\]

Deleting the first coordinate takes $B_j$ onto $B_{j-1}$ since
the nodes are units. As in Proposition~\ref{prop:moment-projection},
the kernel on quotients is generated by $z'=[\mathbf e_0]\in N_j$.
Thus $z'$ has order $|N_j|/|N_{j-1}|=2^{W_{j+1}(t)-W_j(t)}$.

For $y\in A_b$ one has $y\in2^aA_b$ exactly when $2^ty=0$.
Consequently the coefficient rows of $\mathcal P$ are precisely
the linear forms $N_j\to A_b$ taking $z'$ to one.
The group $N_j$ is a quotient of $Q_j(S)$ and is killed by $2^b$.
Such a form exists exactly when $z'$ has order $2^b$, by the
\hyperref[par:relative-quotient]{cyclic projection argument}.
Theorem~\ref{thm:relative-splitting} gives the equivalence.
In this case $N_j\simeq Rz'\oplus N_{j-1}$ and the form is
arbitrary on the second summand. This gives $|N_{j-1}|$ forms.
Dividing by $2^{\Delta_j(\mathcal U)}$ gives the section count.

Finally $N_j=M/2^t\mathcal D_j$ for $M=Q_j(S)$.
The kernel of $Rz\to Rz'$ is
$Rz\cap2^t\mathcal D_j=\alpha_j(K)\cap2^t\mathcal D_j$.
Comparing the orders of $z$ and $z'$ proves the identity.
\end{proof}

In Example~\ref{ex:relative-nonsplit}, $t=2$, $W_2(2)=2$
and $W_3(2)=6$. The difference is $4<b=5$, so the sequence
does not split. The intersection in the theorem has order two.
Indeed, with the generator $g$ of that example, $\alpha_2(K)$ is
generated by $2g$ and $2^t\mathcal D_2$ by $4g$.

\newpage
\pdfbookmark[2]{The smallest split sequence with both end groups nonzero}{hbSmallestSplit}
\subsection*{The first split case with two nonzero end groups}

If $K=0$ or $\mathcal D_{j-1}=0$, the relative sequence splits
automatically. We now determine the smallest order and the smallest
number of nodes for which a splitting can occur with both groups
nonzero.

\begin{detailthm}[Sharp minimality]\label{thm:relative-minimality}
At order $j=2$ the relative sequence splits if and only if
$\mathcal D_1=0$. In general, if it splits with $K\ne0$ and
$\mathcal D_{j-1}\ne0$, then
\[
           \boxed{\quad j\ge3,\qquad |\mathcal U|\ge6 .\quad}
\]
Both bounds are attained simultaneously.
\end{detailthm}
\begin{proof}
At order one the target is $\mathcal D_0=0$.
Let $j=2$ and assume $\mathcal D_1\ne0$. Write
$r=\Delta_2(\mathcal U)$ and $s=\Delta_2(S)$. Then $s>r$ by
Theorem~\ref{thm:moment-exchange}. Choose $u_0,u_1\in S$ with
$v_2(u_1-u_0)=s$. All nodes in $\mathcal U$ agree modulo $2^r$,
and both lifts of this residue modulo $2^{r+1}$ occur.
All of $S$ lies in one lift. A node $v$ in the other satisfies
$v_2(v-u)=r$ for every $u\in S$.

In any triple of nodes agreeing modulo $2^r$, two agree modulo
$2^{r+1}$. Hence $\Delta_3(\mathcal U)\ge3r+1$.
Applying the same argument to $S$ gives
\[
 a=\Delta_3(\mathcal U)-r\ge2r+1,\qquad
 b=\Delta_3(S)-s\ge2s+1 .
\]
Over $A_b$ every polynomial of degree at most two with $F(0)=1$
vanishing on $S$ has the form
\[
 F(X)=d_1(X-u_0)+d_2(X-u_0)(X-u_1).
\]
Evaluation at $u_1$ gives $d_1\in2^{b-s}A_b$.
Thus $d_1$ is even and $d_2$ is odd since $F(0)=1$.
At $v$ the first term is divisible by $2^{s+1+r}$ and the second
has exact valuation $2r$. Consequently $F(v)$ is nonzero modulo
$2^a$. Theorem~\ref{thm:relative-splitting} excludes a section.
The converse holds because a zero target has a unique section.

There must also be at least two omitted nodes. With no omission
$\mathcal D_j=0$, and with one omission $\mathcal D_j$ is cyclic.
A direct sum of two nonzero finite $2$-groups cannot be cyclic.
Hence $|\mathcal U|\ge |S|+2\ge j+3\ge6$.

For equality take $j=3$, $S=\{1,3,9,11\}$ and
$\mathcal U=S\cup\{5,7\}$. The pairs of values
$(\Delta_3,\Delta_4)$ are $(5,10)$ on $S$ and $(4,8)$ on
$\mathcal U$. Indeed differences across the two classes modulo
four have valuation one. Within a class the minimum is three on
$S$ and two on $\mathcal U$. A triple uses at least one internal
pair and a quadruple at least two, with equality attained by
balancing the classes and choosing minimizing pairs.

Thus $a=4$, $b=5$, $t=1$ and both end groups have order two.
A triple in $S$ has weight five, while a triple meeting
$\mathcal U\setminus S$ costs at least $4+1$. A quadruple using
one omitted node contains three nodes of $S$, hence an internal
pair of valuation three. A second internal pair has valuation at
least two, giving weight at least nine before the extra cost.
Using both omitted nodes adds two to the minimum eight. Hence
\[
        W_3(1)=5,\qquad W_4(1)=10,\qquad W_4(1)-W_3(1)=b.
\]
Theorem~\ref{thm:weighted-splitting} gives a splitting and exactly
$2^{5-4}=2$ sections.
\end{proof}

\newpage
\pdfbookmark[2]{Six nodes with arbitrarily many relative sections}{hbSplitFamily}
\subsection*{Six nodes with arbitrarily many relative sections}

The equality case of Theorem~\ref{thm:relative-minimality} belongs to
a family in which the number of nodes stays fixed. We count the
sections directly by distinguishing their retractions on one column.

\begin{detailprop}[A family of split sequences]\label{prop:relative-split-family}
Let $h>r\ge2$ be integers, $H=2^h$, $v=1+2^r$, $v'=3+2^r$ and
\[
 S=\{1,3,1+H,3+H\},\qquad \mathcal U=S\cup\{v,v'\},\qquad j=3 .
\]
Put $t=h-r$. The relative sequence splits with
$K\simeq\mathcal D_2\simeq A_t$ and $\mathcal D_3\simeq A_t^2$.
All $2^{h+2}$ normalized polynomials for $S$ are compatible.
There are exactly $2^t$ relative sections, each induced by
$2^{r+2}$ polynomials.
\end{detailprop}
\begin{proof}
On $S$ and $\mathcal U$ the smallest valuation within each class
modulo four is $m=h$ and $m=r$, respectively. Differences across
classes have valuation one. Thus $\Delta_3=m+2$ and
$\Delta_4=2m+4$, attained by distributing the nodes as evenly as
possible and minimizing within each pair. Consequently $b=h+2$,
$a=r+2$ and $|K|=|\mathcal D_2|=2^t$.

For the greedy order $1,3,1+H,3+H$ on $S$ the costs are
$0,1,h+1,h+2$. Write $P_1=X-1$, $P_2=P_1\cdot(X-3)$ and
$P_3=P_2\cdot(X-1-H)$. The Newton calculation after
Theorem~\ref{thm:section-polynomials} gives all normalized polynomials
over $A_b$ uniquely as
\[
 \begin{aligned}
 F&=2^{h+1}\varepsilon P_1+2q P_2+d_3P_3,\qquad
      \varepsilon\in\{0,1\},\quad q\in A_{h+1},\\
 d_3&=\frac{6q-1-2^{h+1}\varepsilon}{3(1+H)} .
 \end{aligned}
\]
Here $d_3$ follows from $F(0)=1$ and the formula is independent of
the lift of $q$. At $v$ and $v'$ the value of $P_1$ is even, that
of $P_2$ has valuation $r+1$, and $P_3$ is divisible by $2^{r+2}$.
Thus all these polynomials are compatible.

Put $g=[c_3(v)]$. Its image $v[c_2(v)]$ generates $\mathcal D_2$.
Indeed $\Delta_3(S\cup\{v\})=r+2$, so adjoining $v$ alone gives
the full index $2^t$ at order two. Thus $\mathcal D_2\simeq A_t$
and $\mathcal D_3=Rg+\alpha_3(K)$.
A relative retraction is fixed on $\alpha_3(K)$, so its value on
$g$ determines it. Dividing by $2^{r+2}$ identifies $K$ with $A_t$
and gives this value as
\[
 \frac{F(v)}{2^{r+2}}=
 \frac{P_2(v)}{2^{r+1}}\left(q+\frac{v-1-H}{2}d_3\right)
                       \pmod{2^t}.
\]
The term involving $\varepsilon$ vanishes modulo $2^t$.
After substituting $d_3$, the coefficient of $q$ is
\[
  \frac{P_2(v)}{2^{r+1}}
       \left(1+\frac{v-1-H}{1+H}\right)
   =\frac{P_2(v)}{2^{r+1}}\frac{v}{1+H},
\]
a unit. Each of the $2^t$ values therefore fixes one residue of $q$
modulo $2^t$. Each retraction thus occurs $2\cdot2^{h+1-t}=2^{r+2}$
times. The same holds for sections, and $\mathcal D_3\simeq A_t^2$
by the splitting.
\end{proof}

For $h=3$, $r=2$, one has $F(5)\equiv16q$ and
$F(7)\equiv16(q+1)\pmod{32}$. Both omitted columns project to
the nonzero element of $\mathcal D_2$. Its lift in the kernel of
the retraction is $[c_3(5)]$ for even $q$ and $[c_3(7)]$ for odd
$q$. Each of the two sections occurs sixteen times.

\newpage
\pdfbookmark[2]{The minimal cyclic codomain and recovery of all cyclic factors}{hbRelativeFactors}
\subsection*{Recovering the cyclic factors from the nodes}

Keep $R=\Z_{(2)}$, $A_d=R/2^dR$ and the notation of
Theorem~\ref{thm:relative-splitting}. For $1\le j<|S|$ put
$a=e_j(\mathcal U)$, $b=e_j(S)$ and $t=b-a$. We first explain
why two different exponents occur in the extension argument.

\begin{detailprop}[Minimal cyclic codomain]\label{prop:minimal-cyclic-codomain}
Suppose $t>0$ and fix a retraction $r\colon\mathcal D_j\to K$
of $\alpha_j$, where $K=2^a A_b\simeq A_t$. For any embedding
$\eta\colon K\hookrightarrow A_n$, the map $\eta r$ extends to
$Q_j(S)\to A_n$ if and only if $n\ge b$.
\end{detailprop}
\begin{proof}
Put $z=[\mathbf e_0]\in Q_j(S)$. An extension $f$ must satisfy
$2^af(z)=\eta([2^a])$. The right side has order $2^t$, so
$f(z)$ has order $2^{a+t}=2^b$. This forces $n\ge b$.

Conversely, write $\eta([2^a])=u2^{n-t}$ with $u$ a unit.
For $n\ge b$ multiplication by $u2^{n-b}$ defines an embedding
$A_b\hookrightarrow A_n$ restricting to $\eta$ on $K$.
Apply the \hyperref[par:relative-quotient]{quotient proof} of
Theorem~\ref{thm:relative-splitting} to the section with image
$\ker r$. This extends $r$ into $A_b$. Composing with the embedding
gives the required extension into $A_n$.
\end{proof}

For $t=0$ the retraction has zero target and extends by zero
to every $A_n$. The assumption $t>0$ is therefore essential.

The cyclic quotients in Theorem~\ref{thm:relative-moment-sequence}
give a filtration. To recover the cyclic \emph{direct summands},
let the penalty in Theorem~\ref{thm:weighted-splitting} vary.
For every integer $n\ge0$ put
\[
 W_k(n)=\min_{\substack{T\subseteq\mathcal U\\ |T|=k}}
           \bigl(w(T)+n|T\setminus S|\bigr).
\]

\begin{detailthm}[Recovery of all cyclic factors]\label{thm:relative-factors}
For $0\le i<|S|$ write $\mathcal D_i\simeq\bigoplus_\ell A_{d_\ell}$
with $d_\ell>0$. Then
\[
 \boxed{\quad W_{i+1}(n)-\Delta_{i+1}(\mathcal U)
   =\log_2|\mathcal D_i/2^n\mathcal D_i|
   =\sum_\ell\min(n,d_\ell).\quad}
\]
For $n\ge1$ put $h_n=W_{i+1}(n)-W_{i+1}(n-1)$.
There are $h_n$ factors of order at least $2^n$ and exactly
$h_n-h_{n+1}$ factors of order $2^n$.
\end{detailthm}
\begin{proof}
Set $N_i(n)=R^{i+1}/(L_i(S)+2^nL_i(\mathcal U))$.
Factoring $2^n$ out of each selected column outside $S$ gives
$|N_i(n)|=2^{W_{i+1}(n)}$ by the maximal minors. The inclusions
of lattices give
\[
 0\longrightarrow\mathcal D_i/2^n\mathcal D_i\longrightarrow
 N_i(n)\longrightarrow Q_i(\mathcal U)\longrightarrow0 .
\]
The last group has order $2^{\Delta_{i+1}(\mathcal U)}$.
Each $A_d$ contributes $\min(n,d)$ to the logarithm on the left,
and its contribution increases by one exactly for $1\le n\le d$.
This proves both assertions.
\end{proof}

It suffices to compute through $n=e_i(S)$, since
Proposition~\ref{prop:newton-divisors} gives $2^{e_i(S)}Q_i(S)=0$. From then on $W_{i+1}(n)=\Delta_{i+1}(S)$.

\paragraph{Filtration and direct summands.}
In Example~\ref{ex:relative-nonsplit} the filtration quotients have
orders two and four. The triple $S=\{1,5,9\}$ has weight seven. Those containing $3$ have minimum weight four,
attained at $\{1,3,5\}$. Thus $W_3(n)=\min(7,4+n)$.
Its first three increments are one and all subsequent increments
are zero. This recovers the single summand $A_3$ of $\mathcal D_2$
directly from the nodes.

\newpage
\pdfbookmark[2]{The least liftable multiplier and the number of lifts}{hbRelativeMultiplier}
\subsection*{The least liftable multiplier}

Write $D=\mathcal D_j$, $E=\mathcal D_{j-1}$, $\pi=\pi_j$ and
$K'=\alpha_j(K)$. A section lifts the identity of $E$. Even when
there is no section we can ask which multiples of the identity lift.

\begin{detailthm}[Least liftable multiplier]\label{thm:least-liftable-multiplier}
Let $\delta=b-W_{j+1}(t)+W_j(t)$. For $m\in R$ one has
\[
 \boxed{\quad
 \exists\,s\in\operatorname{Hom}_R(E,D)
     \ \text{with }\pi s=m\,\mathrm{id}_E
 \quad\Longleftrightarrow\quad m\in 2^\delta R .\quad}
\]
The least positive integer admitting a lift is $2^\delta$.
For each admissible $m$ there are $2^{W_j(t)-\Delta_j(\mathcal U)}$
lifts. Replacing $F(0)=1$ by $F(0)=[m]$ in
Theorem~\ref{thm:relative-splitting} gives $2^{W_j(t)}$ polynomials,
exactly $2^{\Delta_j(\mathcal U)}$ for each lift.
\end{detailthm}
\begin{proof}
Put $H=K'\cap2^tD$. We first recover the size of $H$ directly.
Reduction of the relative sequence gives
\[
 0\longrightarrow K'/H\longrightarrow D/2^tD
   \longrightarrow E/2^tE\longrightarrow0 .
\]
Indeed, if $\pi x=2^te$, subtracting $2^t$ times any lift of $e$
from $x$ gives a representative in $K'$. By Theorem~\ref{thm:relative-factors} and
$a=\Delta_{j+1}(\mathcal U)-\Delta_j(\mathcal U)$ we obtain
\[
 \log_2|H|=t-\bigl(W_{j+1}(t)-W_j(t)-a\bigr)=\delta ,
       \qquad 0\le\delta\le t .
\]

\emph{Necessity.}
The image of $m\,\mathrm{id}_D-s\pi$ lies in $K'$, so this map
kills $2^tD$. It acts on $K'$ by $m$. Hence $mH=0$.
As $H$ is cyclic of order $2^\delta$, this forces $m\in2^\delta R$.

\emph{Construction.}
In $N_j(t)=Q_j(S)/2^tD$ the image $z'$ of $z=[\mathbf e_0]$
has order $2^{b-\delta}$, since $Rz\cap 2^tD=H$ and $z$ has order $2^b$.
The possible values at $z'$ of forms $N_j(t)\to A_b$ constitute
$2^\delta A_b$. Indeed the order gives the inclusion. In a cyclic
decomposition choose a coordinate of $z'$ of order $2^{b-\delta}$.
In its factor $A_d$ it equals $u2^{d-b+\delta}$ for a unit $u$.
Sending the generator to $u^{-1}2^{b-d}$ and the other factors
to zero realizes $2^\delta$, since $d\le b$.

For admissible $m$ pull back a form with value $[m]$ to
$f\colon Q_j(S)\to A_b$. Then $f(D)\subseteq K$ since $f(2^tD)=0$.
Define
\[
              s(\pi x)=mx-\iota_S f(x)\qquad(x\in D).
\]
Replacing $x$ by $x+vz$ with $v\in K$ adds $mvz-mvz=0$.
Thus $s$ is well defined and $\pi s=m\,\mathrm{id}_E$.

\emph{Counting.}
Lifts differ by arbitrary maps $E\to K\simeq A_t$.
By cyclic decomposition there are $|E/2^tE|$ choices.
A row on $N_j(t)$ with value $[m]$ at $z'$ gives exactly
the required polynomial, since it vanishes on the columns of $S$
and $2^tF(u)=0$ means $F(u)\in K$.
Differences of such rows are arbitrary maps $N_{j-1}(t)\to A_b$,
since deletion has kernel $Rz'$. Two forms give the same lift
exactly when the difference of their pullbacks vanishes on $D+Rz$,
hence factors through $Q_{j-1}(\mathcal U)$. Both quotients are
killed by $2^b$, so each has as many maps to $A_b$ as elements.
Thus the number of distinct lifts constructed is
\[
  \frac{|N_{j-1}(t)|}{|Q_{j-1}(\mathcal U)|}
    =2^{W_j(t)-\Delta_j(\mathcal U)}=|E/2^tE|
\]
by Theorem~\ref{thm:relative-factors}. This accounts for every lift.
\end{proof}

\paragraph{The splitting test in the relative groups.}
For $m=1$ we recover Theorem~\ref{thm:weighted-splitting}.
Indeed if $H=0$ and $t>0$, then $K'$ embeds in $D/2^tD$ with
order $2^t$. Its generator has a unit coordinate in an $A_t$ factor.
Normalized projection gives a retraction and hence a splitting
on pulling back to $D$. For $t=0$, $\pi$ is an isomorphism.

\newpage
\pdfbookmark[2]{Lifting a scalar by extending homomorphisms}{hbScalarExtension}
\phantomsection\label{par:scalar-extension}
\subsection*{Lifting a scalar by extending homomorphisms}

\begin{proof}[Independent proof of Theorem~\ref{thm:least-liftable-multiplier}]
We first solve the lifting problem for any exact sequence of finite
$R$-modules
\[
  0\longrightarrow K'\longrightarrow D\xrightarrow{\ \pi\ }E
        \longrightarrow0,\qquad K'\simeq A_t=R/2^tR .
\]
Identify $K'$ with its image in $D$ and put $H=K'\cap2^tD$.

\emph{Extension into a cyclic module.}
For $d>0$ the ring $A_d$ is injective as a module over itself.
Indeed a homomorphism from the ideal $2^iA_d$, $0\le i\le d$,
sends $2^i$ to an element killed by $2^{d-i}$. This element equals
$2^iy$ for some $y\in A_d$, so multiplication by $y$ extends the
map. These are all the ideals, and Baer's criterion applies.
Consequently any map from a submodule of a module killed by $2^d$
to $A_d$ extends to the whole module. For finite modules this last
step can also be seen by counting. If $B$ is killed by $2^d$, cyclic
decomposition gives $|\operatorname{Hom}_R(B,A_d)|=|B|$. For $U\subset B$
the kernel of restriction has order $|B/U|$, so the image has order
$|U|$ and fills $\operatorname{Hom}_R(U,A_d)$.

\emph{The criterion.}
If $\pi s=m\,\mathrm{id}_E$, then $m\,\mathrm{id}_D-s\pi$ takes
values in $K'$, kills $2^tD$ and acts by $m$ on $K'$. Thus $mH=0$.
Conversely, if $mH=0$, the map
\[
  f_0\colon K'/H\longrightarrow K',\qquad k+H\longmapsto mk
\]
is well defined. View $K'/H$ as a submodule of $D/2^tD$ by
$k+H\mapsto k+2^tD$. For $t>0$ extend $f_0$ to $D/2^tD$ by the
preceding observation and pull back to $f\colon D\to K'$.
For $t=0$ take $f=0$. Now
\[
                     s(\pi x)=mx-f(x)
\]
is independent of the lift $x$, since $f(k)=mk$ on $K'$. It lifts
$m\,\mathrm{id}_E$. In our relative sequence
Theorem~\ref{thm:weighted-splitting} gives $|H|=2^\delta$.
Since $H$ is cyclic, the admissible scalars form $2^\delta R$.
The least positive integer in this ideal is $2^\delta$.
Fix one lift $s$ for such a scalar. Every lift is uniquely $s+u$
with $u\in\operatorname{Hom}_R(E,K')$. Such a $u$ factors through
$E/2^tE$, so Theorem~\ref{thm:relative-factors} gives
\[
  \#\{\text{lifts of }m\,\mathrm{id}_E\}
      =|E/2^tE|=2^{W_j(t)-\Delta_j(\mathcal U)} .
\]

\emph{All polynomials for a prescribed lift.}
Fix such an $s$. In $Q=Q_j(S)$ put $z=[\mathbf e_0]$, so that
$\iota_S(c)=cz$ identifies $A_b$ with $Rz$ and $D\cap Rz=K'$.
Prescribe a form on $D+Rz$ by
\[
 x\longmapsto\iota_S^{-1}\bigl(mx-s(\pi x)\bigr)\quad(x\in D),
 \qquad cz\longmapsto mc\quad(c\in A_b).
\]
The prescriptions agree on $K'$ because $\pi$ kills $K'$. Since $2^bQ=0$ by
Proposition~\ref{prop:newton-divisors}, the form extends to $Q$
with values in $A_b$. Each extension $\ell$ gives the formal polynomial
$F(X)=\sum_{i=0}^j\ell([\mathbf e_i])X^i$. Since $F(u)=\ell([c_j(u)])$,
we have $F(0)=[m]$, $F|_S=0$ and $F(u)\in K=2^aA_b$ for
$u\in\mathcal U$. The formula $mx-\iota_S\ell(x)=s(\pi x)$ holds
on $D$. Conversely the coefficient row of any admissible polynomial
inducing $s$ descends to $Q$ and satisfies both prescriptions.

The differences of extensions are all maps $Q/(D+Rz)\to A_b$.
Quotienting by $D$ gives $Q_j(\mathcal U)$ and deleting the first
coordinate then identifies $Q/(D+Rz)$ with $Q_{j-1}(\mathcal U)$.
This quotient is killed by $2^b$, so its dual into $A_b$ has the
same order $2^{\Delta_j(\mathcal U)}$. Multiplication by the number
of lifts gives $2^{W_j(t)}$ polynomials in all.
\end{proof}

\newpage
\pdfbookmark[2]{The multiplier criterion on cyclic summands}{hbLiftCyclic}
\phantomsection\label{par:cyclic-lift}
\subsection*{The multiplier criterion on cyclic summands}

One can also find the obstruction by lifting the generators of
$E$ one at a time. This gives a direct test of the relations and
counts all possible images of each generator.

\begin{proof}[Proof of the lifting criterion in Theorem~\ref{thm:least-liftable-multiplier}]
Consider any exact sequence of finite $R=\Z_{(2)}$-modules
\[
 0\longrightarrow K'\longrightarrow D\xrightarrow{\ \pi\ }E
       \longrightarrow0,\qquad K'\simeq A_t=R/2^tR .
\]
Identify $K'$ with its image and set $H=K'\cap2^tD$. For $t=0$
the unique lift is $m\pi^{-1}$. Suppose $t>0$ and choose
$E=\bigoplus_i A_{d_i}$ with $d_i>0$. For the generator $e_i$ of
each summand choose $x_i\in D$ above it and put $k_i=2^{d_i}x_i$.

A lift $s$ of $m\,\mathrm{id}_E$ must send $e_i$ to $mx_i+y_i$
for some $y_i\in K'$. The only relations to impose are
\[
                  2^{d_i}y_i=-mk_i\qquad\text{in }K'.
\]
Since $2^{d_i}K'$ is the kernel of multiplication by
$2^{\max(t-d_i,0)}$ on $A_t$, the $i$th equation is solvable
precisely when $m$ kills $h_i=2^{\max(t-d_i,0)}k_i$.

The $h_i$ generate $H$. Indeed there is a canonical surjection
\[
 \partial_t\colon E[2^t]\longrightarrow H,\qquad
            e\longmapsto 2^t\widetilde e,\quad \pi\widetilde e=e .
\]
Any two lifts differ by an element killed by $2^t$. Conversely,
if $2^tx\in K'$ then $\pi x\in E[2^t]$. The generators
$2^{\max(d_i-t,0)}e_i$ of $E[2^t]$ map to $h_i$, as claimed.
In particular $h_i$ is intrinsic to $e_i$. Replacing $x_i$
by $x_i+k$ adds $2^{\max(t,d_i)}k=0$ to $h_i$. We have proved
\[
 \boxed{\quad \exists\,s\text{ with }\pi s=m\,\mathrm{id}_E
           \quad\Longleftrightarrow\quad mH=0 .\quad}
\]
This test involves only the sequence, independently of the chosen
cyclic decomposition.

Each solvable equation has $|K'[2^{d_i}]|=2^{\min(t,d_i)}$
solutions. The choices are independent, giving
\[
      \#\{s:\pi s=m\,\mathrm{id}_E\}
      =\prod_i2^{\min(t,d_i)}=|E/2^tE|
\]
for every admissible $m$, also when $E=0$ by the empty product.
In the relative sequence Theorem~\ref{thm:weighted-splitting}
gives $|H|=2^\delta$. Since $H$ is cyclic the admissible scalars
are exactly $2^\delta R$. Theorem~\ref{thm:relative-factors}
at $i=j-1$ gives $|E/2^tE|=2^{W_j(t)-\Delta_j(\mathcal U)}$.
\end{proof}

\paragraph{Order of the extension class.}
Let $\epsilon\in\operatorname{Ext}^1_R(E,K')$ be the class of the
sequence. The connecting homomorphism
\[
 \operatorname{End}_R(E)\longrightarrow \operatorname{Ext}^1_R(E,K')
\]
sends $\mathrm{id}_E$ to $\epsilon$ by the pullback description.
By $R$-linearity the pullback by $m\,\mathrm{id}_E$ represents
$m\epsilon$.
A section of the pullback is exactly a map $e\mapsto(e,s(e))$
with $\pi s(e)=me$. Thus $\epsilon$ has additive order $|H|$,
which in the relative case is the least liftable multiplier $2^\delta$.

\newpage
\pdfbookmark[2]{An exact sequence for polynomial representatives of lifts}{hbLiftFibers}
\subsection*{An exact sequence for polynomial representatives of lifts}

Return to $D=\mathcal D_j$, $E=\mathcal D_{j-1}$, $\pi=\pi_j$ and
$K'=\iota_S(2^a A_b)\subset Q_j(S)$. For $m\in R$ write
\[
 \mathcal P_m=\{F\in A_b[X]:\deg F\le j,\ F(0)=[m],\
     F|_S=0,\ F(\mathcal U)\subseteq 2^aA_b\}.
\]
Thus $\mathcal P_1$ is the set $\mathcal P$ of
Theorem~\ref{thm:relative-splitting}, and $\mathcal P_0$ is an
$R$-module. We count formal coefficient rows. Write $B^\vee=\operatorname{Hom}_R(B,A_b)$
and let $\ell_F$ be the form on $Q_j(S)$ given by the row of $F$
in increasing powers of $X$.

\begin{liftcor}[Polynomial representatives of a lift]\label{cor:lift-fibers}
There is a natural short exact sequence
\[
 \boxed{\quad 0\longrightarrow Q_{j-1}(\mathcal U)^\vee
    \xrightarrow{\ \eta\ }\mathcal P_0
    \xrightarrow{\ \lambda\ }\operatorname{Hom}_R(E,K')
    \longrightarrow0 .\quad}
\]
With $[\mathbf e_i]$ taken in $Q_{j-1}(\mathcal U)$, the maps are
\[
 \eta(\varphi)=X\sum_{i=0}^{j-1}\varphi([\mathbf e_i])X^i,
 \qquad
 \lambda(F)(\pi x)=-\iota_S\ell_F(x)\quad(x\in D).
\]
For every admissible $m$, translation by any $F_*\in\mathcal P_m$
and its induced lift identifies $\lambda$ with the map from
$\mathcal P_m$ to the lifts of $m\,\mathrm{id}_E$.
\end{liftcor}
\begin{proof}
Put $N=R^j/(L_{j-1}(S)+2^t L_{j-1}(\mathcal U))$.
The lattice inclusions give
\[
  0\longrightarrow E/2^tE\longrightarrow N
       \longrightarrow Q_{j-1}(\mathcal U)\longrightarrow0 .
\]
The middle group is a quotient of $Q_{j-1}(S)$, hence is killed
by $2^b$ by Proposition~\ref{prop:newton-divisors}. Dualizing into
$A_b$ is exact by the \hyperref[par:scalar-extension]{extension
argument}. In particular the restriction of forms is onto. Here the two exponents have
different roles. The quotient $E/2^tE$ is killed by $2^t$, whereas
the forms on $N$ take values in $A_b$.

Every $F\in\mathcal P_0$ is uniquely $XG$ with $\deg G\le j-1$.
Since all nodes are units, its conditions say precisely that the
row of $G$ kills the defining lattice of $N$. This identifies
$N^\vee$ with $\mathcal P_0$ and gives $\eta$. Forms on $E/2^tE$
take values in $A_b[2^t]=2^aA_b$. Composing with $-\iota_S$
identifies this dual with $\operatorname{Hom}_R(E,K')$.
The row of $G$ evaluates on the tail of $x$ as $\ell_F(x)$,
giving exactly $\lambda$.

For $F\in\mathcal P_m$ the induced lift satisfies
$s_F(\pi x)=mx-\iota_S\ell_F(x)$. Thus
$s_F-s_{F_*}=\lambda(F-F_*)$. Such an $F_*$ exists by
Theorem~\ref{thm:least-liftable-multiplier}.
\end{proof}
For each admissible $m$ the three orders in the sequence give
\[
 \underbrace{2^{\Delta_j(\mathcal U)}}_{\text{rows per lift}}
 \ \cdot\
 \underbrace{2^{W_j(t)-\Delta_j(\mathcal U)}}_{\text{lifts}}
  =\underbrace{2^{W_j(t)}}_{\text{rows in }\mathcal P_m}.
\]
Indeed the first two modules in the sequence have orders
$|Q_{j-1}(\mathcal U)|$ and $|N|$, respectively, by finite duality.
The formula also covers $t=0$, when $K'=0$ and all rows give the
unique lift. Example~\ref{ex:multiplier-four} distinguishes formal
polynomials from their functions.

\newpage
\pdfbookmark[2]{When do polynomial representatives admit an additive choice?}{hbLiftNonsplitting}
\subsection*{When can representatives be chosen additively?}

At $m=0$ the lifts form the group $\operatorname{Hom}_R(E,K')$.
Can we assign a polynomial $F_f$ to each lift $f$ so that
$F_{f+g}=F_f+F_g$? Such a choice is precisely a section of $\lambda$
over $R$, since additive maps of finite abelian $2$-groups commute
with division by odd integers. We first compute the kernel directly.

\begin{proof}[Direct proof of exactness in Corollary~\ref{cor:lift-fibers}]
Put $Q=Q_j(S)$ and $z=[\mathbf e_0]$. For $F\in\mathcal P_0$ the
form $\ell_F$ vanishes on $Rz$, since $F(0)=0$. On $D$ it takes
values in $2^a A_b$, since the classes of the columns $c_j(u)$,
$u\in\mathcal U$, generate $D$. Thus $-\iota_S\ell_F|_D$ kills
$K'=D\cap Rz$ and factors through $E$. Injectivity of $\iota_S$ gives
\[
 \lambda(F)=0
 \quad\Longleftrightarrow\quad \ell_F|_D=0
 \quad\Longleftrightarrow\quad F(u)=0\quad(u\in\mathcal U).
\]
Write $F=XG$. All nodes are units, so the last condition says that
$G$ vanishes on $\mathcal U$. Equivalently, the row of $G$ kills
$L_{j-1}(\mathcal U)$ and defines a unique form $\varphi$ on
$Q_{j-1}(\mathcal U)$. Thus $F=\eta(\varphi)$, and the formal
coefficients recover $\varphi$. This proves both
$\ker\lambda=\im\eta$ and injectivity of $\eta$.

For surjectivity, given $f\colon E\to K'$, prescribe the form
\[
 D+Rz\longrightarrow A_b,\qquad
 x+cz\longmapsto -\iota_S^{-1}\bigl(f(\pi x)\bigr)
 \qquad(x\in D,\ c\in R).
\]
Two expressions for the same element have $D$-components differing
by an element of $D\cap Rz=\ker\pi$, so the formula is well defined.
Since $2^bQ=0$ by Proposition~\ref{prop:newton-divisors}, the
\hyperref[par:scalar-extension]{extension argument} gives a form on $Q$.
Its row defines a polynomial $F$ vanishing on $S$, with zero constant
coefficient and values in $2^aA_b$ on $\mathcal U$. Hence
$F\in\mathcal P_0$ and $\lambda(F)=f$.
\end{proof}

\begin{liftthm}[Nonsplitting for polynomial representatives]\label{thm:lift-nonsplitting}
For the odd nodes of Corollary~\ref{cor:lift-fibers}, with $1\le j<|S|$,
every nonzero submodule of $\mathcal P_0$ meets $\ker\lambda$
nontrivially. In particular,
\[
 \boxed{\quad \text{the polynomial sequence splits over }R
       \quad\Longleftrightarrow\quad t=0\ \text{ or }\ E=0 .\quad}
\]
\end{liftthm}
\begin{proof}
The key inclusion is
\[
                 \mathcal P_0[2]\subseteq\ker\lambda=\im\eta .
\]
Indeed $b=e_j(S)\ge1$ since the first two coordinates of every
column on $S$ agree modulo two, whereas those of $\mathbf e_0$
differ. If $2F=0$ as a formal polynomial, every coefficient belongs
to $2^{b-1}A_b$. Hence $F(u)=F(1)$ for every odd $u$. This common
value is zero because $F$ vanishes on the nonempty set $S$.
Thus $F$ vanishes on $\mathcal U$ and the direct kernel calculation
applies.

Every nonzero submodule of the finite $2$-group $\mathcal P_0$
contains an element of order two. Thus no nonzero submodule can
complement the kernel. If $E\ne0$ and $t>0$, a quotient
$E\twoheadrightarrow\Z/2$ followed by an inclusion
$\Z/2\hookrightarrow K'\simeq A_t$ gives a nonzero element of the
right-hand term. If $E=0$ or $t=0$, that term vanishes and
the sequence splits trivially.
\end{proof}

\noindent
The relative sequence of Theorem~\ref{thm:relative-moment-sequence}
can still split. In Proposition~\ref{prop:relative-split-family} take
$h=3$ and $r=2$. Then $E\simeq K'\simeq\Z/2$ and $D\simeq(\Z/2)^2$.
There are two relative sections. In the polynomial sequence, however,
the nonzero map $E\to K'$ has order two and every polynomial
representing it has order at least four. Theorem~\ref{thm:six-node-orders}
below gives the exact order sixteen.

\newpage
\pdfbookmark[2]{Orders and counts of polynomial representatives}{hbLiftOrders}
\subsection*{Orders of polynomial representatives}

\phantomsection\label{par:lift-dimension}
\begin{proof}[Independent proof of Theorem~\ref{thm:lift-nonsplitting} by dimension]
We compare the subgroups killed by two in the source and target
of $\eta$ in Corollary~\ref{cor:lift-fibers}. Since $b\ge1$, each row
of $\mathcal P_0[2]$ has a unique expression
\[
 F=2^{b-1}\sum_{i=1}^j d_i X^i,\qquad d_i\in\F_2 .
\]
At every odd node the value is $2^{b-1}\sum_i d_i$.
Thus vanishing on $S$ imposes just the one equation $\sum_i d_i=0$
over $\F_2$, which already forces vanishing on $\mathcal U$.
On the other hand $Q_{j-1}(\mathcal U)^\vee[2]$ consists of forms
with values in $A_b[2]\simeq\F_2$. The columns $c_{j-1}(u)$ reduce
modulo two to the single nonzero vector $(1,\ldots,1)^{\mathsf T}$.
Consequently
\[
 \dim_{\F_2}\mathcal P_0[2]=j-1
     =\dim_{\F_2}\bigl(Q_{j-1}(\mathcal U)^\vee[2]\bigr).
\]
Injectivity of $\eta$ now gives
$\mathcal P_0[2]=\eta(Q_{j-1}(\mathcal U)^\vee[2])$.
Every nonzero submodule contains an element of order two and hence
meets $\ker\lambda$ nontrivially. A complement can exist only if
$\operatorname{Hom}_R(E,K')=0$. Since $K'\simeq A_t$ and any
nonzero finite abelian $2$-group surjects onto $\Z/2$, this is
equivalent to $E=0$ or $t=0$. In these cases $\eta$ is an isomorphism.
\end{proof}

At $m=0$ we can count formal representatives by the additive order
of their coefficient rows. We use the inclusion of $E$ in the ambient
quotient at degree $j-1$. Write
\[
 M=Q_{j-1}(S),\qquad E=L_{j-1}(\mathcal U)/L_{j-1}(S)\subseteq M,
 \qquad M/E=Q_{j-1}(\mathcal U).
\]
\begin{liftthm}[Exact orders and enumeration]\label{thm:lift-orders}
For $f\in\operatorname{Hom}_R(E,K')$ and $k\ge0$ let $C_k(f)$ count
the $F\in\mathcal P_0$ with $\lambda(F)=f$ and $2^k F=0$. Then
\[
 \boxed{\quad C_k(f)=
 \begin{cases}
  |Q_{j-1}(\mathcal U)/2^kQ_{j-1}(\mathcal U)|,
                    &f(E\cap 2^kM)=0,\\[2pt]
  0,                 &\text{otherwise}.
 \end{cases}\quad}
\]
The least possible order is $2^k$ for the least $k$ satisfying the
vanishing condition. The number of rows of exact order $2^k$ is
$C_k(f)-C_{k-1}(f)$, with $C_{-1}(f)=0$.
\end{liftthm}
\begin{proof}
Write $F=XG$. The row of $G$ gives a form $\varphi:M\to A_b$ since
$G$ vanishes on $S$. On deleting the first coordinate of $x\in D$
we get $\varphi(\pi x)=\ell_F(x)$. Thus the representatives correspond
bijectively to extensions of $-\iota_S^{-1}f$ from $E$ to $M$.
Indeed any such extension gives $F(u)=\varphi([u c_{j-1}(u)])\in 2^a A_b$
for $u\in\mathcal U$. The order of $\varphi$ equals that of $F$
since the standard coordinate classes generate $M$.

The condition $2^k\varphi=0$ means that $\varphi$ factors through
$M/2^kM$. The prescribed form descends to $(E+2^kM)/2^kM$
exactly when it kills $E\cap 2^kM$. It then extends to $M/2^kM$
by the \hyperref[par:scalar-extension]{finite extension argument},
since $2^bM=0$ by Proposition~\ref{prop:newton-divisors}.
Once one extension is fixed, all others are obtained by adding an
arbitrary form on $M/(E+2^kM)\simeq (M/E)/2^k(M/E)$, uniquely.
Finite duality gives the displayed count. The condition holds for
$k=b$, and subtracting successive counts gives the assertion about
exact orders.
\end{proof}

For $k=0$ only the zero map has a representative of order one.
For $k\ge b$ the count is $|Q_{j-1}(\mathcal U)|$ for every $f$,
as in Corollary~\ref{cor:lift-fibers}. More explicitly, whenever the
vanishing condition holds, Proposition~\ref{prop:newton-divisors}
gives $C_k(f)=2^{\sum_{i=0}^{j-1}\min\{k,e_i(\mathcal U)\}}$.

\newpage
\pdfbookmark[2]{Exact orders for the six-node family}{hbSixLiftOrders}
\subsection*{Exact orders for the six-node family}

The intersection in Theorem~\ref{thm:lift-orders} is taken inside $M$.
For instance $E\subseteq 2M$ because every column on $\mathcal U$
agrees modulo two with a column on $S$. At $k=1$ the theorem therefore
recovers the fact that a nonzero map has no representative killed by two.
For six nodes we can determine the order of every representative of a
nonzero map.

\begin{liftthm}[Orders for six nodes]\label{thm:six-node-orders}
In the family of Proposition~\ref{prop:relative-split-family} let
$h>r\ge2$, $j=3$ and
\[
 S=\{1,3,1+2^h,3+2^h\},\qquad
 \mathcal U=S\cup\{1+2^r,3+2^r\}.
\]
If $f\in\operatorname{Hom}_R(E,K')$ has order $2^s>1$, then
\[
 \boxed{\quad
  \#\{F\in\mathcal P_0:\lambda(F)=f\}=2^{r+2},
  \qquad \operatorname{ord}(F)=2^{s+r+1}
  \quad\text{for every such }F .\quad}
\]
\end{liftthm}
\begin{proof}
Put $P_2=(X-1)(X-3)$. The unit triangular change of rows
$1,X-1,P_2$ sends $c_2(u)$ to $(1,u-1,P_2(u))^{\mathsf T}$.
The columns at $1$ and $3$ span the first axis and twice the second.
For $d\ge2$,
\[
 P_2(1+2^d)=2^d(2^d-2),\qquad
 P_2(3+2^d)=2^d(2^d+2).
\]
Both valuations are $d+1$. Taking $d=h$ and then $d=r$ gives
\[
 M\simeq A_1\oplus A_{h+1},\qquad
 E=0\oplus 2^{r+1}A_{h+1},\qquad M/E\simeq A_1\oplus A_{r+1}.
\]
Let $w=(0,1)$ in this decomposition of $M$. The value of $f$ on
$2^{r+1}w$ has order $2^s$ because this element generates $E$.
Every extension $\varphi$ in the proof of Theorem~\ref{thm:lift-orders}
satisfies
\[
     2^{r+1}\varphi(w)=-\iota_S^{-1}f(2^{r+1}w).
\]
Since the right side is nonzero, $\varphi(w)$ has order $2^{s+r+1}$.
The other summand has exponent two, so this is also the order of the
whole row. There are $|M/E|=2^{r+2}$ extensions by finite duality.
\end{proof}

\paragraph{The smallest member.}
Take $h=3$, $r=2$, so $S=\{1,3,9,11\}$ and the omitted nodes are
$5,7$. Here $a=4$, $b=5$ and $E\simeq K'\simeq A_1$.
All sixteen representatives of the nonzero map $E\to K'$ have
order sixteen. This sharpens the lower bound following
Theorem~\ref{thm:lift-nonsplitting}.

\phantomsection\label{par:coefficient-orders}
\begin{proof}[Direct calculation with coefficients]
Since $F(0)=F(1)=0$, write uniquely over $\Z/32$
\[
          F=X(X-1)\bigl(A+B(X-3)\bigr).
\]
At $3$ we need $6A=0$, so $16\mid A$. At $9$ the condition reduces
to $16B=0$, so $B$ is even. At $11$ we likewise have
$110(A+8B)=0$ modulo $32$. At the omitted nodes we find
\[
  F(5)=20(A+2B)\equiv 8B,\qquad
  F(7)=42(A+4B)\equiv 8B\pmod{32}.
\]
Both values lie in $16A_5$.
Thus $\lambda(F)\ne0$ exactly when $B\equiv2\pmod4$.
There are two choices of $A$ and eight of $B$. Each row has order
sixteen since the leading coefficient has that order and all
coefficients are even.
\end{proof}

For comparison, adjoining the row $P_2\cdot(X-9)$ to the three
rows above gives pivots $1,2,48,160$ on $S$. The entry $P_2(11)=80$
is a multiple of $48$ in $R$. Hence $Q_3(S)\simeq A_1\oplus A_4\oplus A_5$,
and the columns at $5,7$ give $(0,8,0)$ and $(0,8,16)$.
Both project to the generator of $E$, so either column gives a
relative section. The order sixteen above concerns representatives
of the difference of these two sections.

\newpage
\pdfbookmark[2]{Elementary extension count and coefficient proof for six nodes}{hbRowDirectProofs}
\subsection*{Two direct calculations of representative orders}

\phantomsection\label{par:elementary-extensions}
\begin{proof}[Elementary extension count for Theorem~\ref{thm:lift-orders}]
Fix $k\ge0$. Writing $F=XG$ identifies the rows representing $f$ with
forms on $M$ that extend $\psi=-\iota_S^{-1}f$ on $E$. Requiring $2^k F=0$
means that the form must factor through $B=M/2^kM$. The prescribed
values give a form on $U=(E+2^kM)/2^kM$ precisely when
$f(E\cap 2^kM)=0$. Suppose this holds.

We extend the form from $U$ to $B$ one subgroup of index two at a time.
The following argument works for any finite $R$-module $B$ killed by
$2^b$, with $b\ge1$. Suppose the form $\theta$ has been defined on
$H$, where $U\subseteq H\subsetneq B$. Choose $x\in B$ whose class
in $B/H$ has order two. Then
\[
  2^{b-1}\theta(2x)=\theta(2^b x)=0 .
\]
Thus $\theta(2x)\in 2A_b$, and the equation $2v=\theta(2x)$ has
exactly two solutions in $A_b$. Each gives an extension by
\[
  H+Rx\longrightarrow A_b,\qquad h+cx\longmapsto\theta(h)+cv.
\]
Indeed $\{c\in R:cx\in H\}=2R$, so the relation at $2x$ suffices.
Conversely every extension must give one of the two values at $x$.

Fixing the chain from $U$ to $B$, we double both the size of the domain
and the number of choices at each step. The final count is therefore
$|B/U|=|M/(E+2^kM)|=|Q_{j-1}(\mathcal U)/2^k Q_{j-1}(\mathcal U)|$.
This also covers $U=B$, when the initial form is already the unique extension.
\end{proof}

\phantomsection\label{par:six-direct}
\begin{proof}[Coefficient proof of Theorem~\ref{thm:six-node-orders} for all $h>r\ge2$]
Here $a=r+2$, $b=h+2$ and $t=h-r$. The equations at $0,1$ give
the unique expression
\[
         F=X(X-1)\bigl(A+B(X-3)\bigr),\qquad A,B\in A_{h+2}.
\]
Indeed we may divide successively by the monic factors $X$ and
$X-1$. At $3$ the condition $6A=0$ gives $A\in 2^{h+1}A_{h+2}$.
Its contribution then vanishes at every odd input. At the two remaining
nodes of $S$ the product $(X-1)(X-3)$ has valuation $h+1$. Thus
$B=2q$ with $q\in A_{h+1}$, and there is no further restriction.
At the two omitted nodes the product has valuation $r+1$, so both
values of $F$ belong to $2^{r+2}A_{h+2}$.

Put $v=1+2^r$, $y=\pi[c_3(v)]$ and $\kappa=\iota_S([2^{r+2}])$.
They generate $E$ and $K'$, respectively, by
Proposition~\ref{prop:relative-split-family} and its proof.
Writing $f(y)=d\kappa$, the condition $\lambda(F)=f$ becomes
\[
  d=-\frac{F(v)}{2^{r+2}}
    =-v(2^{r-1}-1)q\quad\text{in } A_{h-r}.
\]
Division here identifies $2^{r+2}A_{h+2}$ with $A_{h-r}$.
The multiplier of $q$ is odd, so $d$ fixes one residue of $q$
modulo $2^{h-r}$. There are $2^{r+1}$ choices of $q$ and two of $A$.

If $f$ has order $2^s>1$, every such $q$ has valuation $h-r-s$.
Consequently $B=2q$ has order $2^{s+r+1}$ in $A_{h+2}$. It is the
leading coefficient of $F$, and $2A=0$, so the whole coefficient row
has this same order. This proves both assertions.
\end{proof}

\newpage
\pdfbookmark[2]{No gaps in the orders of representatives and an example with two orders}{hbRowNoGaps}
\subsection*{Which orders occur for a fixed map?}

In the six-node family every representative of a fixed nonzero map
has the same order. For general $S\subseteq\mathcal U$, the minimum
order and the exponent of the kernel together determine all possible
orders. As before we count formal polynomial rows.

\begin{liftthm}[No gaps in the orders of representatives]\label{thm:no-gap}
Let $f\in\operatorname{Hom}_R(E,K')$. In the notation of
Theorem~\ref{thm:lift-orders} put
\[
 \nu=\min\{k\ge0:f(E\cap 2^k M)=0\},\qquad
 T=Q_{j-1}(\mathcal U),\qquad d=e_{j-1}(\mathcal U).
\]
Then
\[
 \boxed{\quad
  \{\operatorname{ord}(F):F\in\mathcal P_0,\ \lambda(F)=f\}
       =\{2^k:\nu\le k\le\max(\nu,d)\} .\quad}
\]
In particular all representatives have the same order exactly when
$\nu\ge d$. Write $H_k=\sum_{i=0}^{j-1}\min\{k,e_i(\mathcal U)\}$.
The minimum order occurs $2^{H_\nu}$ times. Each subsequent order
$2^k$, $\nu<k\le d$, occurs
\[
                 2^{H_{k-1}}\bigl(2^{H_k-H_{k-1}}-1\bigr)
                 \quad\text{times}.
\]
\end{liftthm}
\begin{proof}
Choose $F_*$ of minimum order $2^\nu$ by Theorem~\ref{thm:lift-orders}.
The fiber is $F_*+\ker\lambda$. By Corollary~\ref{cor:lift-fibers}
the kernel is isomorphic to $T^\vee$, which has exponent $2^d$ by
the cyclic decomposition in Proposition~\ref{prop:newton-divisors}.
We take the exponent of the zero group to be one. Thus every order
in the fiber is at most $2^{\max(\nu,d)}$.

For $\nu<k\le d$ choose $P\in\ker\lambda$ of order $2^k$ by taking a
suitable multiple of an element of order $2^d$. Then
\[
   2^{k-1}(F_*+P)=2^{k-1}P\ne0,\qquad 2^k(F_*+P)=0 .
\]
This realizes every asserted order. For $k\ge\nu$ the number killed
by $2^k$ is $2^{H_k}$, while for $k<\nu$ it is zero.
Subtraction gives the multiplicities. Indeed $H_k-H_{k-1}$ counts
the indices $i$ with $e_i(\mathcal U)\ge k$, so it is positive
for $1\le k\le d$.
\end{proof}

\begin{liftexample}[Two orders for one nonzero map]\label{ex:two-orders}
Take $j=3$, $S=\{1,5,9,13\}$ and $\mathcal U=S\cup\{3\}$.
The unique nonzero map $E\to K'$ has eight representatives of
order four and eight of order eight.
\end{liftexample}
\begin{proof}
In $S$ the minimum weights for triples and quadruples are $7,14$.
The new node has difference of valuation one with every node of $S$,
so in $\mathcal U$ the minima for pairs, triples and quadruples are
$1,4,10$. Thus $b=7$, $a=6$, $K'\simeq A_1$ and
$T\simeq A_1\oplus A_3$. The single omitted column generates $E$,
of order $2^{7-4}=8$.

Modulo $128$ the row $F_*=32X(X-1)$ vanishes on $S$ and takes
value $64$ at $3$. Hence it represents the nonzero map $f$.
It has order four, and Theorem~\ref{thm:lift-nonsplitting} excludes
order two. Thus $\nu=2$ and $d=3$. The row $P=16X(X-1)(X-3)$
has order eight and vanishes on all nodes since $4\mid u-1$ and
$2\mid u-3$ for $u\in S$. Thus $F_*+P$ gives the other order.
Finally $C_1(f)=0$, $C_2(f)=2^{1+2}=8$ and $C_3(f)=2^{1+3}=16$.
\end{proof}

\newpage
\pdfbookmark[2]{Orders of representatives of a fixed lift of any admissible scalar}{hbScalarRowOrders}
\subsection*{A fixed lift of an arbitrary admissible scalar}

Fix $m\in R$ and a lift $s:E\to D$ with $\pi s=m\,\mathrm{id}_E$.
We now prescribe $s$ itself. Translating $\mathcal P_m$ to
$\mathcal P_0$ preserves differences of rows, but it can change
their additive orders. To retain the constant coefficient we work
in $Q=Q_j(S)$ and put
\[
  z=[\mathbf e_0],\qquad B=D+Rz\subseteq Q,\qquad
  T=Q_{j-1}(\mathcal U),\qquad d=e_{j-1}(\mathcal U).
\]
Using $\iota_S(c)=cz$, prescribe the form
\[
  \theta_s:B\longrightarrow A_b,\qquad
  x+cz\longmapsto \iota_S^{-1}\bigl(mx-s(\pi x)\bigr)+mc
       \qquad(x\in D,\ c\in R).
\]

\begin{liftthm}[Orders for a prescribed scalar lift]\label{thm:scalar-orders}
For $k\ge0$, let $C_k(m,s)$ count the formal rows $F\in\mathcal P_m$
with $s_F=s$ and $2^k F=0$. Then $\theta_s$ is well defined and
\[
 \boxed{\quad C_k(m,s)=
   \begin{cases}
    |T/2^kT|, & \theta_s(B\cap 2^k Q)=0,\\
    0,        & \text{otherwise}.
   \end{cases}\quad}
\]
Write $\nu_{m,s}$ for the least $k\ge0$ satisfying this vanishing
condition, abbreviated to $\nu_s$ when $m$ is fixed.
The orders in the fiber are precisely $2^k$ for
$\nu_{m,s}\le k\le\max(\nu_{m,s},d)$.
The multiplicities are those of Theorem~\ref{thm:no-gap}
with $\nu_{m,s}$ in place of $\nu$.
\end{liftthm}
\begin{proof}
First, $\pi(mx-s(\pi x))=0$, so the argument of $\iota_S^{-1}$
lies in $K'=\iota_S(2^aA_b)$. If $x+cz=0$, then
$x=-cz\in D\cap Rz=K'$, whence $\pi x=0$ and the two terms
cancel. This proves that the displayed prescription defines a form.

Each extension $\ell:Q\to A_b$ of $\theta_s$ gives a polynomial
$F(X)=\sum_{i=0}^j\ell([\mathbf e_i])X^i$. It vanishes on $S$,
has constant coefficient $[m]$ and takes values in $2^a A_b$ on
$\mathcal U$ by restriction to $D$. Moreover,
\[
           s_F(\pi x)=mx-\iota_S\ell(x)=s(\pi x)\qquad(x\in D).
\]
Conversely each row in the fiber gives an extension by this equation
and its value at $z$. This correspondence preserves additive order
because the classes $[\mathbf e_i]$ generate $Q$.

An extension killed by $2^k$ factors through $Q/2^kQ$. The
prescription descends to $(B+2^kQ)/2^kQ$ precisely when it kills
$B\cap 2^kQ$. As $2^bQ=0$, the
\hyperref[par:elementary-extensions]{elementary extension count}
then gives $|Q/(B+2^kQ)|$ choices.
Quotienting by $D$ gives $Q_j(\mathcal U)$ and deleting the first
coordinate kills exactly the image of $Rz$, so $Q/B\simeq T$.
This proves the formula. The condition holds at $k=b$ and persists
as $k$ increases. Subtracting successive counts, starting with
$C_{-1}(m,s)=0$, now gives the asserted interval and multiplicities.
\end{proof}

\paragraph{The zero scalar.}
When $m=0$, deletion $Q\to M$ has kernel $Rz$ and takes $B$ onto $E$.
It takes $B\cap2^kQ$ onto $E\cap2^kM$, since any lift in $2^kQ$
of an element of $E$ lies in its full inverse image $B$.
The form $\theta_s$ factors through $-\iota_S^{-1}s$ on $E$.
This recovers Theorem~\ref{thm:lift-orders}.

\newpage
\pdfbookmark[2]{Orders of translates and all sixteen representatives of one map}{hbPointwiseOrders}
\subsection*{The order of each translate}

The no-gap theorem describes the orders in a fiber. Once we choose a
representative of minimum order, we can also determine the order of each
individual translate. The same argument applies to the fibers in
Theorems~\ref{thm:no-gap} and~\ref{thm:scalar-orders}.

\begin{liftprop}[Order of a translate]\label{prop:row-maximum}
Let $W$ be a subgroup of a finite abelian $2$-group and let $F_*$
have minimum order $2^\nu$ in its coset $F_*+W$. Then for every $P\in W$,
\[
 \boxed{\quad \operatorname{ord}(F_*+P)
       =\max\{2^\nu,\operatorname{ord}(P)\}.\quad}
\]
\end{liftprop}
\begin{proof}
If $2^\nu P=0$, then $2^\nu(F_*+P)=0$. Minimality excludes any
smaller order, including when $P$ and $F_*$ have equal order.
If $\operatorname{ord}(P)=2^k>2^\nu$, then
$2^{k-1}(F_*+P)=2^{k-1}P\ne0$, while $2^k(F_*+P)=0$.
\end{proof}

For a fixed scalar $m$ and lift $s$, the differences of representatives
form $W=\ker\lambda\simeq T^\vee$ by Corollary~\ref{cor:lift-fibers}.
Thus the rows of minimum order are precisely
$F_*+W[2^{\nu_{m,s}}]$. Translation by $F_*$ preserves the order of
every element of $W$ of larger order. Since $|W[2^k]|=2^{H_k}$, this
also recovers the multiplicities in Theorem~\ref{thm:no-gap}.

\phantomsection\label{par:sixteen-cubics}
\begin{proof}[Direct enumeration of all representatives in Example~\ref{ex:two-orders}]
Work in $A_7=\Z/128$ with $S=\{1,5,9,13\}$ and omitted node $3$.
The generator $y=\pi[c_3(3)]$ of $E$ has image $\iota_S([64])$
under the unique nonzero map $f$. Therefore $\lambda(F)=f$ requires
$F(3)=-64=64$ in $A_7$. Conversely this value, together with $F(0)=0$
and vanishing on $S$, suffices since $y$ generates $E$.

The roots $0,1$ give the unique expression
\[
           F=X(X-1)\bigl(A+B(X-3)\bigr),\qquad A,B\in A_7 .
\]
The two conditions at $3$ and $5$ become
\[
 \begin{aligned}
   6A=64 &\quad\Longleftrightarrow\quad A\equiv32\pmod{64},\\
   20(A+2B)=0 &\quad\Longleftrightarrow\quad A+2B\equiv0\pmod{32}.
 \end{aligned}
\]
Thus $16\mid B$. For $u=9,13$ we have $4\mid u-1$ and
$32\mid A+B(u-3)$, so both remaining equations hold. The complete list is
\[
 \boxed{\qquad A\in\{32,96\},\qquad B=16q,\quad q\in\Z/8 .\qquad}
\]
The coefficients of $X^3$ and $X^2$ are $B$ and $A-4B$, so they
recover both parameters. Every coefficient is a linear combination
of $A,B$. Hence $\operatorname{ord}(F)=\max\{\operatorname{ord}(A),
\operatorname{ord}(B)\}$. The eight rows with even $q$ have order
four and the eight with odd $q$ have order eight. The two rows
$F_*$ and $F_*+P$ in the original calculation correspond to
$(A,B)=(32,0)$ and $(32,16)$.
\end{proof}

\newpage
\pdfbookmark[2]{A criterion in terms of the scalar and the lift and two proofs}{hbScalarCriterion}
\subsection*{Testing the scalar and the lift separately}

Write $\bar\pi:Q\to M$ for deletion of the first coordinate, so
$\bar\pi|_D=\pi$ and $\ker\bar\pi=Rz$. The next test only uses the
residue of the scalar and the restriction of $s$ to subgroups of $E$.

\begin{liftthm}[Criterion for an arbitrary admissible scalar]\label{thm:scalar-test}
Fix $m\in R$ and $s:E\to D$ with $\pi s=m\,\mathrm{id}_E$. Write
$\alpha=\log_2\operatorname{ord}_{A_b}([m])$, with $\alpha=0$
when $[m]=0$. For every $k\ge0$,
\[
 \boxed{\quad
   \theta_s(B\cap2^kQ)=0
   \quad\Longleftrightarrow\quad
   2^k[m]=0\text{ in }A_b\ \text{ and }\ s(E\cap2^kM)=0 .
 \quad}
\]
When both tests hold there are $|T/2^kT|$ representatives killed by
$2^k$, and otherwise there are none. In particular the least order
is $2^{\nu_{m,s}}$, where
\[
 \boxed{\quad
 \nu_{m,s}=\max\bigl\{\alpha,\ \min\{k\ge0:s(E\cap2^kM)=0\}\bigr\}.
 \quad}
\]
\end{liftthm}
\begin{proof}
Since $\bar\pi(D)=E$ and $\ker\bar\pi=Rz$, we have
$B=D+Rz=\bar\pi^{-1}(E)$. For $w=x+cz\in B$ the definition gives
\[
              \iota_S\bigl(\theta_s(w)\bigr)=mw-s(\bar\pi w).
\]
In particular $\theta_s(2^kz)=2^k[m]$, which proves the necessity of
the scalar test. Once it holds, $m$ kills $2^kQ$ since $2^bQ=0$.
On $B\cap2^kQ$ the right side is now $-s(\bar\pi w)$. Moreover,
\[
                \bar\pi(B\cap2^kQ)=E\cap2^kM .
\]
Indeed if $2^ku\in E$ for $u\in M$, choose $q\in Q$ above $u$.
Then $2^kq\in B$ maps to $2^ku$. The reverse inclusion is immediate.
Injectivity of $\iota_S$ gives the equivalence. The count follows
from Theorem~\ref{thm:scalar-orders}. Both tests persist as $k$
increases, so the first simultaneous success gives the stated maximum.
\end{proof}

\phantomsection\label{par:ambient-order-proof}
\begin{proof}[Independent proof of the count and minimum by splitting the ambient quotient]
Take the retraction $\rho:Q\to A_b$ of $\iota_S$ from
Proposition~\ref{prop:moment-section}, given by the normalized Newton
polynomial $P_j(X)/P_j(0)$ on $S$. Thus $(\rho,\bar\pi)$ identifies
$Q$ with $A_b\oplus M$. No section of $D\to E$ is needed.

Every form with $\ell(z)=[m]$ is uniquely
$\ell=m\rho+\varphi\bar\pi$ with $\varphi:M\to A_b$. For $x\in D$,
both $mx-s(\pi x)$ and $\iota_S\ell(x)$ lie in $Rz$, where $\rho$ is
injective. Applying $\rho$ shows that their equality for all $x\in D$
is equivalent to $\varphi|_E=-\rho s$. This equality also forces
$\ell(D)\subseteq 2^a A_b$, so the resulting row represents $s$.

In the direct sum, $2^k\ell=0$ exactly when $2^k[m]=0$ and
$2^k\varphi=0$. Under the scalar condition, $y\in E\cap2^kM$
satisfies $\pi s(y)=my=0$. Thus $s(y)\in Rz$ and $\rho s(y)=0$
exactly when $s(y)=0$. The \hyperref[par:elementary-extensions]{extension count}
on $M/2^kM$ now gives $|M/(E+2^kM)|=|T/2^kT|$ choices if the
second test holds, and zero otherwise. The first nonzero count
gives the same minimum.
\end{proof}

\newpage
\pdfbookmark[2]{Sharp degree and node bounds for a nonzero lift with different row orders}{hbRowSharpBounds}
\subsection*{How many nodes are needed for two different orders?}

Fixing both the scalar and the lift is essential here. We compare
formal polynomial representatives in the same fiber and continue to
write $d=e_{j-1}(\mathcal U)$ and $\alpha=\log_2\operatorname{ord}_{A_b}([m])$.

\begin{liftthm}[Sharp minimality for a nonzero lift]\label{thm:sharp-row-bounds}
Let $1\le j<|S|$, and let $s:E\to D$ be a nonzero lift of
$m\,\mathrm{id}_E$ for any admissible scalar $m$. If two representatives
of $s$ in $\mathcal P_m$ have different additive orders, then
\[
           \boxed{\quad j\ge3,\qquad |S|\ge4,\qquad
                               |\mathcal U|\ge5 .\quad}
\]
All three bounds are attained simultaneously.
More precisely, if $j=2$ and $\operatorname{ord}(s)=2^\sigma>1$,
every representative has order
\[
                    2^{\max\{\alpha,d+\sigma\}} .
\]
\end{liftthm}
\begin{proof}
For $j=1$ the group $M=Q_0(S)$ is zero, so $E=0$.
For $j=2$ put $e=e_1(S)$. By Proposition~\ref{prop:newton-divisors},
$M\simeq A_e$ and $M/E=T\simeq A_d$. The cyclic group $M$ has
only one subgroup of index $2^d$, whence $E=2^dM$. For every $k\ge0$,
\[
 E\cap2^kM
    =2^{\max(d,k)}M
    =2^{\max(0,k-d)}E .
\]
Since $s$ has additive order $2^\sigma$, the equality $s(2^iE)=0$
holds exactly for $i\ge\sigma$. Here $\sigma>0$, so the first $k$
for which $s(E\cap2^kM)=0$ is $d+\sigma$.
Theorem~\ref{thm:scalar-test} therefore gives
\[
              \nu_{m,s}=\max\{\alpha,d+\sigma\}>d .
\]
By Theorem~\ref{thm:scalar-orders} all representatives have this same
order $2^{\nu_{m,s}}$.

It follows that different orders require $j\ge3$. Then $|S|\ge j+1$
and at least one node lies outside $S$, since $\mathcal U=S$ would
give $E=0$. In Example~\ref{ex:two-orders} take $m=0$ and regard
the nonzero map $E\to K'$ as a lift into $D$ via $K'\subseteq D$.
Here $j=3$, $|S|=4$ and $|\mathcal U|=5$. The
\hyperref[par:sixteen-cubics]{explicit list} contains rows of orders
four and eight, proving sharpness.
\end{proof}

\paragraph{The zero lift and the dependence on the scalar.}
When $s=0$ and $mE=0$, Theorem~\ref{thm:scalar-test} gives
$\nu_{m,0}=\alpha$. For instance in Example~\ref{ex:multiplier-four}
we have $j=2$, $E\simeq A_3$, $b=9$ and $T\simeq A_1$.
The same zero map lifts multiplication by both zero and eight.
For $m=0$ its two rows are $0$ and $256X(X-1)$, of orders one and
two. This explains the nonzero hypothesis above. For $m=8$ both
rows have order $64$ since $\alpha=6>d=1$.

Indeed in the notation of that example $y=\pi g$ generates $E$ and
$8g=288z$. For $F=(X-1)(cX-8)$ the condition $s_F(y)=0$ becomes
$6c-16\equiv288\pmod{512}$, or $c\equiv136\pmod{256}$.
Both $c=136$ and $c=392$ satisfy the node conditions and give rows
of order $64$.

\newpage
\pdfbookmark[2]{The exact obstruction and cyclic decomposition at order two}{hbRelativeQuadratic}
\subsection*{The exact obstruction at order two}

The proof of Theorem~\ref{thm:relative-minimality} detects a
nonzero obstruction by evaluating a quadratic polynomial. The
weighted minima also determine its size and the middle group.

\begin{detailprop}[Quadratic obstruction]\label{prop:quadratic-obstruction}
Let $j=2$, $r=\Delta_2(\mathcal U)$, $s=\Delta_2(S)$ and $d=s-r$.
If $\mathcal D_1\ne0$, then $\mathcal D_1\simeq A_d$ and
\[
  \boxed{\quad \delta=a-2r,\qquad 1\le\delta\le d<t,\qquad
       \mathcal D_2\simeq A_{d-\delta}\oplus A_{t+\delta}.\quad}
\]
Here $A_0=0$. In particular the least liftable multiplier is
$2^{a-2r}$.
\end{detailprop}
\begin{proof}
Fix $u_0\in S$. For $B=S,\mathcal U$ we have
\[
 L_1(B)=R c_1(u_0)\oplus 2^{\Delta_2(B)}R\mathbf e_1 .
\]
Here $\mathbf e_1$ is the second basis vector. The differences $u-u_0$, $u\in B$, generate the same ideal
as all $u-u'$ with $u,u'\in B$. Taking the quotient gives
$\mathcal D_1\simeq 2^rR/2^sR\simeq A_d$, so $s>r$.

Choose a pair in $S$ realizing $s$. All nodes in $S$ agree modulo
$2^{r+1}$, whereas both lifts of the common residue modulo $2^r$
occur in $\mathcal U$. A node $v$ in the other lift has difference
of valuation $r$ from every node in $S$. Adjoining $v$ to the chosen
pair gives $\Delta_3(\mathcal U)\le s+2r$. In any triple of nodes congruent modulo $2^r$, two agree
modulo $2^{r+1}$. The same observation applies to $S$ with $s$
in place of $r$.
Thus
\[
  2r+1\le a\le s+r,\qquad b\ge2s+1,\qquad t=b-a\ge d+1 .
\]
An outside node in a pair costs at least $r+t>s$, so $W_2(t)=s$.
For triples the bounds according to the number of outside nodes are
\[
\begin{array}{c|ccc}
 |T\setminus S|&0&1&\ge2\\ \hline
 \text{lower bound}&s+b&s+2r+t&r+a+2t .
\end{array}
\]
With one outside node the pair in $S$ costs at least $s$ and
the two other pairs cost at least $r$ each. With two or more we
use $\Delta_3(\mathcal U)=r+a$. The middle bound is attained by the chosen triple and is smaller
than $s+b$ because $a>2r$, while $r+a+2t=r+b+t>s+b$.
Hence $W_3(t)=s+2r+t$, proving $\delta=a-2r$ and the inequalities.

Let $\kappa$ generate $\alpha_2(K)$ and lift a generator of $\mathcal D_1$
to $x$. Write $2^dx=c\kappa$ with $c\in A_t$. A lift of multiplication
by $m$ must send the generator to $mx+u\kappa$. Its defining relation is
$mc+2^du=0$ in $A_t$. Since $\delta>0$, taking $m=1$ fails, so
$c\notin 2^dA_t$. Its valuation is therefore well defined and
strictly below $d<t$. The least power of two $m$ with $mc\in2^dA_t$
is $m=2^{d-v_2(c)}$. Theorem~\ref{thm:least-liftable-multiplier}
gives $v_2(c)=d-\delta$. The relations $2^t\kappa=0$, $2^dx=c\kappa$ present
$\mathcal D_2$, as their determinant has valuation $t+d$ and
$|\mathcal D_2|=2^{t+d}$. The least entry valuation is $d-\delta$.
Smith reduction gives the claimed factors.
\end{proof}

\paragraph{A nonzero lift of doubling.}
For $S=\{1,9,17\}$ and $\mathcal U=S\cup\{3,5\}$ we have
$W_3(n)=\min(10,5+n,4+2n)$ by counting outside nodes.
Its increments $2,1,1,1,1,0,\ldots$ give
$\mathcal D_2\simeq A_1\oplus A_5$ by Theorem~\ref{thm:relative-factors}.
Here $a=3$, $b=7$, $t=4$ and $\mathcal D_1\simeq A_2$.
Thus $\delta=1$. The identity has no lift, while doubling on $A_2$
is nonzero and has $2^{W_2(4)-1}=4$ lifts.

Indeed $4x=2u\kappa$ for some odd $u$. The four possible images
of the generator are $2x-u\kappa+4\ell\kappa$ for $0\le\ell<4$.
Each projects to twice the generator and is killed by four.

\newpage
\pdfbookmark[2]{A least liftable multiplier of four}{hbLiftFour}
\subsection*{A least liftable multiplier of four}

\begin{liftexample}[Eight lifts of multiplication by four]\label{ex:multiplier-four}
Let $j=2$, $S=\{1,17,33\}$ and $\mathcal U=S\cup\{3,9\}$.
Then $E\simeq A_3$ and the least liftable multiplier is four.
For each admissible scalar there are eight lifts, each represented
by two formal polynomials. Multiplication by four on $E$ is nonzero.
\end{liftexample}
\begin{proof}
The pair valuations on $S$ are $4,5,4$. In $\mathcal U$ the node
$3$ differs from every other node by a number of valuation one,
and the remaining nodes are all congruent modulo eight. Thus
$\{1,3,9\}$ attains the minimum triple weight five. We obtain
\[
 \begin{array}{c|cc}
     &i=2&i=3\\ \hline
 \Delta_i(S)&4&13\\
 \Delta_i(\mathcal U)&1&5\\
 W_i(5)&4&11
 \end{array}
 \qquad
 a=4,\quad b=9,\quad t=5,\quad \delta=9-11+4=2 .
\]
Indeed an outside node costs five extra. A triple using one such
node costs at least $4+1+1+5=11$, attained on $\{1,3,17\}$.
Two outside nodes cost at least $5+10$. By
Proposition~\ref{prop:quadratic-obstruction},
$E\simeq A_3$ and $D\simeq A_1\oplus A_7$.
By Theorem~\ref{thm:least-liftable-multiplier} the least liftable
multiplier is $2^2=4$. Each admissible scalar has $2^{4-1}=8$ lifts.

\emph{Direct enumeration.}
Over $A_9=\Z/512$ the equations $F(0)=[m]$ and $F(1)=0$
give a unique expression $F(X)=(X-1)(cX-m)$. The other conditions are
\[
 \begin{array}{c|cc}
    \text{nodes in }S&17c\equiv m\pmod{32}&33c\equiv m\pmod{16}\\
    \text{omitted nodes}&3c\equiv m\pmod8&9c\equiv m\pmod2 .
 \end{array}
\]
The first row reduces to $c\equiv17m\pmod{32}$ since $17^2\equiv1$
modulo $32$. The last congruence follows, and the one at $3$ becomes
$50m\equiv0\pmod8$, exactly $4\mid m$. This leaves sixteen values
of $c$ for each admissible $m$.

For fixed $m$ the two omitted columns generate $D$, so two rows
induce the same lift precisely when their values agree at $3$ and $9$.
Their difference is $(c-c')X(X-1)$. Thus we need $512$ to divide
both $6(c-c')$ and $72(c-c')$, equivalently $256\mid(c-c')$.
Each fiber has two rows, in agreement with Corollary~\ref{cor:lift-fibers}.
They even give the same function on $A_9$, since $X(X-1)$ is even
at every integer.
\end{proof}

For $m=4$ put $g=[c_2(3)]$, $y=\pi g$ and $\kappa=\iota_S([16])$.
The element $y=3[c_1(3)]$ generates $E\simeq2R/16R$ since
$3-1=2$ and $3$ is a unit. With $c=4+32q$ one has
$F(3)=2(3c-4)=16(1+12q)$. Hence the complete list is
\[
       \boxed{\quad s_q(y)=4g-(1+12q)\kappa,\qquad 0\le q<8 .\quad}
\]
Indeed $s_q(y)=4g-\iota_S([F(3)])$. The eight images are distinct
since $\kappa$ has order $32$ and $12\kappa$ has order eight.
Each projects to $4y$, the nonzero element of order two in $E$.
The two representatives of $s_q$ have parameters $4+32q$ and
$4+32(q+8)$ modulo $512$.

\paragraph{The polynomial sequence in this example.}
The rows in $\mathcal P_0$ are $P_q=32qX(X-1)$, $q\in\Z/16$.
Identify $r\in\Z/8$ with the map $y\mapsto4r\kappa$ in
$\operatorname{Hom}_R(E,K')$. Since $P_q(3)=192q$,
$\lambda(P_q)(y)=-12q\kappa$. The nonzero kernel element is
$P_8=256X(X-1)$. Thus the sequence in Corollary~\ref{cor:lift-fibers},
nonsplit by Theorem~\ref{thm:lift-nonsplitting}, becomes
\[
 0\longrightarrow\Z/2\xrightarrow{\ 1\mapsto8\ }\Z/16
   \xrightarrow{\ q\mapsto-3q\bmod8\ }\Z/8\longrightarrow0 .
\]

\newpage
\pdfbookmark[2]{All eight lifts and their sixteen representatives}{hbLiftTable}
\subsection*{All eight lifts in triangular coordinates}
\phantomsection\label{par:eight-lifts}

We first recover the lifts in Example~\ref{ex:multiplier-four} from the columns. The map
\[
 (x_0,x_1,x_2)\longmapsto(x_0,\xi,\zeta)
     =(x_0,\ x_1-x_0,\ x_2-18x_1+17x_0)
\]
has determinant one. It sends $c_2(u)$ to $(1,u-1,(u-1)(u-17))$.
The columns for $1,17,33$ become $(1,0,0),(1,16,0),(1,32,512)$,
which span $R\oplus16R\oplus512R$. Thus $(\xi,\zeta)$ identifies
$Q_2(S)$ with $\Z/16\oplus\Z/512$. The two generators of $D$ are
\[
  g=[c_2(3)]=(2,-28),\qquad g'=[c_2(9)]=(8,-64).
\]
In degree one the difference of the two coordinates identifies
$Q_1(S)$ with $R/16R$. Deletion therefore sends $(\xi,\zeta)$ to
$x_2-x_1=17\xi+\zeta$ modulo $16$. Hence $y=\pi g=6$ generates
$E=2R/16R$ and $\pi g'=8=4y$.

\paragraph{The possible images of $y$.}
The element $\kappa=\iota_S([16])=(0,272)=g'-12g$ has order $32$.
The coordinates give
\[
 8g=(0,288)=18\kappa,\qquad
 h=4g-9\kappa=(8,0),\qquad 16g=4\kappa=(0,64).
\]
The element $g$ has order $128$ and $h$ has order two.
Since $g'=h-16g$ and $64g=(0,256)\ne h$, we have
$D=\langle g\rangle\oplus\langle h\rangle$. A map from $E$ is
determined by the image of $y$, which can be any element of
\[
   D[8]=\langle16g\rangle\oplus\langle h\rangle,
   \qquad \pi(16g)=0,\quad \pi(h)=4y.
\]
Thus $my$ can occur as the projection exactly when $4\mid m$.
For $m=4$ the full list is $h+16rg=(8,64r)$ with $r\in\Z/8$.
Equivalently, $mg+d\kappa$ is killed by eight precisely when
$18m+8d\equiv0\pmod{32}$. At $m=4$ this gives $d\equiv-1\pmod4$.

\paragraph{Matching the representatives.}
Using $16g=4\kappa$ we get
\[
 s_q(y)=4g-(1+12q)\kappa=h+16(2-3q)g.
\]
As $q$ runs through $\Z/8$, so does $r=2-3q$. Write $s_q(y)=4g+d\kappa=(8,64r)$,
where $d=-1-12q$ modulo $32$. Each row lists both values of $c$ in
$F_c(X)=(X-1)(cX-4)$ for the given lift.
\begin{center}
\setlength{\tabcolsep}{9pt}
\renewcommand{\arraystretch}{1.12}
\begin{tabular}{@{}c r r r r c@{}}
\hline
$q$ & $c\bmod512$ & $d\bmod32$ & $r\bmod8$ & $s_q(y)$ & $\operatorname{ord}(s_q(y))$\\
\hline
$0$ & $4,\ 260$   & $31$ & $2$ & $(8,128)$ & $4$\\
$1$ & $36,\ 292$  & $19$ & $7$ & $(8,448)$ & $8$\\
$2$ & $68,\ 324$  & $7$  & $4$ & $(8,256)$ & $2$\\
$3$ & $100,\ 356$ & $27$ & $1$ & $(8,64)$  & $8$\\
$4$ & $132,\ 388$ & $15$ & $6$ & $(8,384)$ & $4$\\
$5$ & $164,\ 420$ & $3$  & $3$ & $(8,192)$ & $8$\\
$6$ & $196,\ 452$ & $23$ & $0$ & $(8,0)$   & $2$\\
$7$ & $228,\ 484$ & $11$ & $5$ & $(8,320)$ & $8$\\
\hline
\end{tabular}
\end{center}
Exactly the four lifts with $q$ odd are injective. For $q=0,4$
the image has order four, and for $q=2,6$ it has order two.

\newpage
\pdfbookmark[2]{An independent Vandermonde calculation of the eight lifts}{hbEightInverse}
\subsection*{The eight lifts from the inverse Vandermonde matrix}

\phantomsection\label{par:lift-inverse}
\begin{proof}[Independent verification of Example~\ref{ex:multiplier-four}]
We compute directly in the quotient by the three original columns.
Let $V=(c_2(1),c_2(17),c_2(33))$. The Lagrange polynomials at these
nodes give
\[
 512V^{-1}c_2(u)=
 \begin{pmatrix}
  (u-17)(u-33)\\
  -2(u-1)(u-33)\\
  (u-1)(u-17)
 \end{pmatrix}.
\]
In particular $512V^{-1}$ has integral entries. The map
$x\mapsto512V^{-1}x\bmod512$ on $R^3$ has kernel $VR^3$, since
$512V^{-1}x\in512R^3$ exactly when $V^{-1}x\in R^3$.
It therefore embeds $Q_2(S)$ in $(\Z/512)^3$.

\emph{The relative subgroup.}
Evaluating at $3$ and $9$, and multiplying the value at $0$ by
$16$, gives respectively
\[
 g=(420,120,484),\qquad g'=(192,384,448),\qquad
 \kappa=(272,480,272).
\]
Direct reduction modulo $512$ gives
\[
 \operatorname{ord}(g)=128,\qquad
 \operatorname{ord}(\kappa)=32,\qquad
 g'-12g=\kappa,\qquad 8g=18\kappa .
\]
In degree one the difference of the two coordinates identifies
$Q_1(S)$ with $R/16R$. Deletion gives $y=\pi g=9-3=6$ and
$\pi g'=81-9=8\bmod16$, so $E=\langle y\rangle$ has order eight.
Since $D$ is generated by $g,\kappa$ and $\pi\kappa=0$, a kernel
element has its $g$-coefficient divisible by eight. The last relation
therefore gives $\ker\pi=\langle\kappa\rangle$.

\emph{Lifting the scalar.}
Fix $m\in R$. The possible elements above $my$ are $mg+d\kappa$,
with $d$ unique modulo $32$. Such an element defines the image of
$y$ under a lift precisely when it is killed by eight, that is, when
\[
                    18m+8d\equiv0\pmod{32}.
\]
This requires $4\mid m$. Conversely for $m=4n$ the equation becomes
$d\equiv-9n\pmod4$, giving eight solutions modulo $32$. In particular
for $m=4$ the eight choices are $d\equiv-1\pmod4$.
The parameters $d=-1-12q$ run through them once as $q$ runs
through $\Z/8$, since $3$ is odd.
\end{proof}

\paragraph{Comparison with the \hyperref[par:eight-lifts]{table}.}
For $x=(x_0,x_1,x_2)^{\mathsf T}$ the last two entries of $512V^{-1}x$ are
\[
 -2x_2+68x_1-66x_0=32\xi-2\zeta,\qquad
 x_2-18x_1+17x_0=\zeta.
\]
Thus we recover $\zeta$ modulo $512$ and then $\xi$ modulo $16$.
For $4g+d\kappa$ the last entry is $400+272d$ modulo $512$.
Substituting $d=-1-12q$ gives $64(2-3q)$ modulo $512$.
The projection to $4y=8$ forces $\xi=8$, recovering all the entries
$(8,64r)$ with $r=2-3q$ modulo eight. Their orders are
$\max\{2,8/\gcd(8,r)\}$, which gives the last column of the table.

The coefficients can also be recovered from these images. For
$F_c=(X-1)(cX-4)$ the equation $s(y)=4g+d\kappa$ requires
$F_c(3)\equiv-16d\pmod{512}$. Substituting $d=-1-12q$ gives
\[
 6c-8\equiv16+192q\pmod{512}
 \quad\Longleftrightarrow\quad c\equiv4+32q\pmod{256}.
\]
Both residues modulo $512$ satisfy the node conditions in
Example~\ref{ex:multiplier-four}. This recovers the two representatives
in each row and checks the sign of the correction term.

\newpage
\pdfbookmark[2]{Integer column identities and the orders at multiplier four}{hbLiftIntegerIdentities}
\subsection*{Integer column identities and the orders at multiplier four}

\phantomsection\label{par:integer-relations}
\begin{proof}[Direct proof of the relations in Example~\ref{ex:multiplier-four}]
Write $c(u)=(1,u,u^2)^{\mathsf T}$. The three identities
\[
 \begin{aligned}
 c(9)-12c(3)-16\mathbf e_0 &=-27c(1),\\
 8c(3)-288\mathbf e_0 &=-309c(1)+39c(17)-10c(33),\\
 512\mathbf e_0 &=561c(1)-66c(17)+17c(33)
 \end{aligned}
\]
hold in $\Z^3$, as is seen by comparing coordinates. The right sides
are combinations of the columns on $S$. Passing to $Q_2(S)$ gives
\[
          g'-12g=\kappa,\qquad 8g=18\kappa,\qquad 32\kappa=0 .
\]
To see that the last relation gives the exact order, use the form
\[
         (x_0,x_1,x_2)\longmapsto x_2-18x_1+17x_0\pmod{512}.
\]
It takes the values $0,0,512$ before reduction on the columns at
$1,17,33$, respectively. It therefore descends to $Q_2(S)$.
Its value on $\kappa$ is $272=16\cdot17$, of order $32$.
In particular $8g=18\kappa$ has order $16$ and $g$ has order $128$.

After deletion $y=\pi g$ generates $E$ of order eight and
$\pi\kappa=0$. Since $g,\kappa$ generate $D$, the relation
$8g=18\kappa$ shows that the kernel is generated by $\kappa$.
Thus the eight lifts of multiplication by four are obtained by
sending $y$ to $4g+d\kappa$ with
$72+8d\equiv0\pmod{32}$, or $d\equiv-1\pmod4$.
This computation uses only the column relations and the order of $\kappa$.
\end{proof}

\paragraph{Order of a row and order of its lift.}
In the \hyperref[par:eight-lifts]{table} the last column gives the order
of $s_q(y)$, hence also the additive order of $s_q$ as a homomorphism
because $y$ generates $E$. Those orders are $2,4,8$. The
sixteen formal representatives of the eight lifts have order $128$.

Indeed in $A_9[X]$ each of the rows is
\[
          F_c(X)=4-(4+c)X+cX^2,\qquad c\equiv4\pmod{32}.
\]
The constant coefficient has order $128$ and every coefficient is
divisible by four. Thus $128F_c=0$ and $64F_c\ne0$.

\paragraph{Check by Theorem~\ref{thm:scalar-orders}.}
For any one of the eight lifts $s$, we have $\theta_s(z)=4$.
In the triangular coordinates on $Q=A_4\oplus A_9$ we have
$z=(-1,17)$, so $2^7 Q$ is generated by $2^7z$.
Consequently
\[
 \theta_s(2^6z)=256\ne0,\qquad
 \theta_s(2^7z)=0\quad\text{in }A_9 .
\]
Both elements lie in $B=D+Rz$, and the second generates $2^7Q$.
The first vanishing index is therefore $\nu_s=7$.
Here $T=Q_1(\mathcal U)\simeq A_1$, so $C_6(4,s)=0$ and
$C_7(4,s)=|T|=2$. This gives exactly two rows of order $128$ per lift.

\newpage
\pdfbookmark[2]{Explicit coordinates for the sections on six nodes}{hbRelativeSectionCoordinates}
\subsection*{Explicit sections for the six-node family}

We now construct the sections of Proposition~\ref{prop:relative-split-family}
from the columns and identify the one selected by each polynomial. Let $h>r\ge2$,
$H=2^h$, $V=2^r$, $v=1+V$ and $v'=3+V$. Recall that
\[
  S=\{1,3,1+H,3+H\},\qquad \mathcal U=S\cup\{v,v'\},
  \qquad (a,b,t)=(r+2,h+2,h-r).
\]
Put $g=[c_3(v)]$, $y=\pi_3(g)=v[c_2(v)]$ and
$\kappa=\alpha_3([2^a])$.

\begin{detailprop}[Coordinates for the relative sections]\label{prop:relative-section-coordinates}
One has $\mathcal D_2=Ry\simeq A_t$ and
$\mathcal D_3=Rg\oplus R\kappa$ with both summands of order $2^t$.
All the sections are given, without repetition, by
\[
 \boxed{\quad \sigma_c(y)=g+c\kappa,\qquad c\in A_t .\quad}
\]
In the Newton coordinates $(\varepsilon,q)$ of
Proposition~\ref{prop:relative-split-family}, the section induced by $F$
has parameter
\[
      c=-\left(\frac V2-1\right)\left(vq-\frac V6\right)
                    \quad\text{in } A_t ,
\]
where $V/6$ denotes $(V/2)/3$ in $R$.
\end{detailprop}
\begin{proof}
The triple $\{1,3,v\}$ gives
$\Delta_3(S\cup\{v\})=r+2=\Delta_3(\mathcal U)$. Thus adjoining
$v$ alone generates the full quotient in degree two by
Theorem~\ref{thm:moment-exchange}, and $v$ is a unit.

To find the order of $g$, expand $c_3(v)$ over $\Q$ in the
basis of columns on $S$. The coefficient at $s$ is
\[
        \ell_s(v)=\frac{\prod_{u\in S\setminus\{s\}}(v-u)}
                            {\prod_{u\in S\setminus\{s\}}(s-u)} .
\]
Each denominator has valuation $h+2$. The numerator has valuation
$r+2$ at $s=1,1+H$ and $2r+1$ at $s=3,3+H$. Thus $2^t$ clears
all denominators over $R$, and $2^{t-1}$ fails at $s=1$.
This proves that $g$ and $y$ have the same order $2^t$.
Consequently $\pi_3$ restricts to an isomorphism on $Rg$ and its
kernel is $R\kappa$. Every lift of $y$ is killed by $2^t$, so
each defines exactly one section.

For the parameter, division by $2^a$ means the isomorphism
$2^a A_b\to A_t$, $[2^au]\mapsto [u]$. Set $\lambda_F=F(v)/2^a$.
The retraction of $F$ takes $g+c\kappa$ to $2^a(\lambda_F+c)$,
so the section has $c=-\lambda_F$. At $v$ the term with $P_1$
vanishes modulo $2^b$. Since $d_3\equiv 2q-1/3\pmod{2^t}$ and
$H/2\equiv0\pmod{2^t}$, we get
\[
 \lambda_F=\left(\frac V2-1\right)
       \left(q+\frac{V-H}{2}d_3\right)
    =\left(\frac V2-1\right)\left(vq-\frac V6\right)
                   \quad\text{in } A_t .
\]
Both $v$ and $V/2-1$ are units. Conversely a prescribed $c$ requires
\[
 q\equiv v^{-1}\left(\frac V6-\frac{c}{V/2-1}\right)\pmod{2^t}.
\]
This fixes one residue of $q$ and leaves $\varepsilon$ free,
giving $2\cdot2^{h+1-t}=2^{r+2}$ polynomials per section.
\end{proof}

\paragraph{The two lifts in the smallest example.}
For $(h,r)=(3,2)$ the coefficients at $1,3,9,11$ of the columns
at $5$ and $7$ are $(-3/10,1,1/2,-1/5)$ and
$(-1/5,1/2,1,-3/10)$, respectively. Their second entries differ
by $1/2\notin R$. The classes are distinct, and both project to
$y$ by the triple indices. Hence they are $g$ and $g+\kappa$,
in that order, in agreement with $c\equiv q\pmod2$.

\newpage
\pdfbookmark[2]{An independent cubic count and the induced polynomial functions}{hbRelativeCubics}
\subsection*{Formal cubics and their polynomial functions}

One can count the sections in ordinary coefficients. The difference
of the roots $1$ and $3$ is a zero divisor in $A_b$. Thus if
$F=(X-1)G$ and $F(3)=0$, one can only infer $2G(3)=0$.
Retaining both possible values of $G(3)$ is essential.

\begin{proof}[Independent proof of the enumeration in Proposition~\ref{prop:relative-split-family}]
Write $F(X)=1+AX+BX^2+CX^3$ over $A_b$, where $b=h+2$.
The conditions at $1$ and $3$ give
\[
 A=-1-B-C,\qquad 6B+24C=2 .
\]
Thus $B\equiv 1/3-4C\pmod{2^{h+1}}$. The two lifts of this
coefficient give the unique expression
\[
 \boxed{\quad F(X)=(X-1)(X-3)(CX+1/3)
                       +2^{h+1}\eta X(X-1),\qquad
       C\in A_b,\quad \eta\in\{0,1\} .\quad}
\]
The last term vanishes at every integral input because $X(X-1)$
is even there. At $1+H$ and $3+H$ the product $(X-1)(X-3)$
has valuation $h+1$. Vanishing at these nodes is therefore
equivalent to $C$ being odd. At $v$ and $v'$ the same product
has valuation $r+1$ and the remaining factor is even, giving
compatibility at both nodes. We obtain $2^{h+1}\cdot2=2^{h+2}$
normalized polynomials.

To count the induced sections, use the column generators of
Proposition~\ref{prop:relative-section-coordinates}, whose orders
were computed without the Newton expansion. Write $C=1+2u$ with
$u\in A_{h+1}$. Evaluating the displayed factorization gives
\[
    \frac{F(v)}{2^{r+2}}=
          \left(\frac V2-1\right)
          \left(vu+\frac{v+1/3}{2}\right)
                 \quad\text{in } A_t .
\]
Here $(v+1/3)/2$ belongs to $R$. The slope is odd, so each
section parameter $-F(v)/2^{r+2}$ fixes one residue of $u$
modulo $2^t$. Both choices of $\eta$ remain. This gives
$2^t$ sections and $2\cdot2^{h+1-t}=2^{r+2}$ polynomials for each.
\end{proof}

\begin{detailcor}[Counting the induced functions]\label{cor:relative-cubic-functions}
The $2^{h+2}$ formal polynomials define $2^h$ functions on $A_b$
and $2^{h-2}$ functions on its odd elements. Each induced function has four formal
representatives on the first domain and sixteen on the second.
\end{detailcor}
\begin{proof}
At integral inputs the difference of the two polynomial values is
$(C-C')X(X-1)(X-3)$. The minimum valuation of the cubic factor
is one on all integers, attained at $2$. On odd integers it is
three, attained at $5$, since one of $X-1,X-3$ is divisible
by four and the other by two. Thus equality of functions is
equivalent to $C\equiv C'$ modulo $2^{b-1}$ and $2^{b-3}$,
respectively. Counting odd residues gives the two totals.
The free choice of $\eta$ doubles each coefficient multiplicity.
\end{proof}

Since $v$ is odd, either function determines the section by
evaluation at $v$. Dividing by the respective multiplicities gives
\[
 \begin{array}{l|c|c}
  \text{Objects counted} & \text{Total} & \text{Over one section}\\ \hline
  \text{Formal polynomials} &2^{h+2}&2^{r+2}\\
  \text{Functions on } A_b&2^h&2^r\\
  \text{Functions on } A_b^\times &2^{h-2}&2^{r-2}
 \end{array}
\]
For $r=2$ the induced functions on $A_b^\times$ correspond
bijectively to the relative sections.

\newpage

\paragraph{The sixfolds.}
Take $p=2$ and $X=X(2,2,m)$ with $m\ge3$ odd.
The independent edges of the mixed products in
Proposition~\ref{prop:six-cover} give $G_3(Y\times Y)=0$.
Restriction to $Y\times Y$ preserves generic filtration and is
injective on $J_2(X)$ by Proposition~\ref{prop:stable}, since
the degree $m$ is odd. Hence $G_3(X)=0$ and $\ObBott_2(X)=0$.
The vanishing of $B_3(X)$ alone would leave $G_3(X)/B_3(X)$
undetermined. In terms of global representatives,
Proposition~\ref{prop:filtration-representatives} and
Corollary~\ref{cor:coniveau-edge} now give
\[
 e_2\bigl(\ku^4(X;D_2)\bigr)\cap N^1H^4(X;D_2)
 =e_2(\ker q_2)=e_2(N^1M_2).
\]
Thus every global edge in this intersection is already the edge
of a connective class that vanishes on a dense open. Equivalently,
by Proposition~\ref{prop:bott-kernel}, if $w\in P_3$ and $\beta w$
lifts to $X$, then $w$ itself lifts. Here the stronger equality
$G_3(X)=0$ even forces $w=0$, since $\beta w\in G_3(X)$ and
generic Bott multiplication is injective.

Theorem~\ref{thm:cokernel-size} still gives a strict inclusion of
cokernels at $a=2$. These sixfolds thus illustrate how strictness
can coexist with a vanishing obstruction.

\paragraph{Dimension four.}
Can a unirational complex fourfold have zero Brauer group and
nonzero $J_p$? The torsion-support formula gives a concrete test.
A successful example would have maximal comparison dimension.
The vanishing result for Fano complete intersections rules out
a direct argument of this kind on smooth cubic fourfolds.

\paragraph{Degrees and supports.}
For each odd $m\ge3$ Theorem~\ref{thm:all-point} gives
$\Tor^{(0)}(X(2,2,m))=2$. Does a degree-two rational parametrization
exist? If the minimum is four, is the gcd of all parametrization
degrees two or four? Is the stable comparison minimum four or five?
For the deformed conic bundles one can ask whether a global lift
exists on the very general member itself.

\paragraph{Divided powers and global lifts.}
When $a_i\ge p$, which of the classes
$\prod_i\gamma_{a_i}(w_{i,n})$ of Section~\ref{sec:sym} belong to
$L_p^{s\sum_i a_i}(Z_n)$? Already for $X(2,2,3)$ it would be useful
to decide whether the two divided squares on $Z_2$ lift. A lift of
a nonzero class of weight $n$ on every $Z_n$ would imply
$d_{\LQ}^{\rm sb}(Z_n)\ge sn$ by Theorem~\ref{thm:ql}.

\paragraph{The Fano family.}
Which smooth members of the Ottem--Rennemo family satisfy the index
and essential dimension formulas of Theorem~\ref{thm:ORzeta}?
The argument uses algebraic independence of the coefficients of a
very general linear section. In particular it leaves open the case of
sections defined over $\overline{\Q}$.

\paragraph{Finite representatives.}
Can one make the uniform bound of Corollary~\ref{cor:uniform-rank}
effective by constructing diagrams directly from the norm equations?
For the sixfolds, which transferred classes admit representatives
at initial size two?

\paragraph{Scope and disclosure.}
The ordinary coniveau quotients and the use of unramified classes in rationality problems have substantial precedents. We make no priority claim for the connective invariant or for the quantitative examples. OpenAI's ChatGPT was used in developing arguments, searching the literature, checking intermediate calculations, and drafting and revising the manuscript.

\clearpage
\appendix
\addtocontents{toc}{\protect\medskip\protect\noindent\protect\textit{Appendices}\protect\par}
\section{Divided powers on products of sixfolds}\label{app:words}

Return to Theorem~\ref{thm:six-heights}. Fix $X=X(2,2,m)$ with
$m\ge3$ odd, $h=m-1$ and $Z_n=Z_n(X)$. For a product $P$ of
these models, $\Phi_P$ counts degree-four classes by height.
We first compare two such products, then describe the algebra
generated by divided powers. The classes in degree four have
global connective lifts. The divided powers used here take
values in unramified cohomology.

\paragraph{Guide to the appendices.}
Theorem~\ref{thm:six-invariant-algebra} identifies the graded
algebra by ordering the points. Appendix~\ref{app:orbits}
uses multiplication to recover the blocks and classify the
orbits in weight one. Appendix~\ref{app:kernel} describes the
automorphisms invisible on that weight. Two questions about
this action can then be read separately. Appendix~\ref{app:triples}
asks which vectors determine an automorphism and counts the
determining triples in weight eight, including a
\hyperref[par:complementary-count]{count by excluded symmetries}.
Appendix~\ref{app:sections} returns to the small block with
$h=n=2$ and classifies the sections of restriction.
\begin{example}[Two products of the same dimension]\label{ex:six-heights}
For $m=3$ each factor contributes $1+3z^n$. Both $Z_1\times Z_3$
and $Z_2^2$ have dimension $24$ and a four-dimensional $\mathcal W_4$,
yet
\[
 \Phi_{Z_1\times Z_3}=1+3z+3z^3+9z^4,\qquad
 \Phi_{Z_2^2}=1+6z^2+9z^4 .
\]
Each polynomial counts sixteen classes. Only the first product
admits a class of height one.
\end{example}

\phantomsection\label{par:six-square}
\begin{proof}[Independent proof of inequivalence in Example~\ref{ex:six-heights}]
Put $X=X(2,2,3)$, $P=Z_1\times Z_3$ and $Q=Z_2\times Z_2$.
To distinguish these products we count the nonzero classes whose divided square vanishes.
\[
 e(T)=\#\{0\ne v\in\mathcal W_4(T):\gamma_2(v)=0\}.
\]
It is stable birationally invariant by naturality of $\gamma_2$ and
injectivity of field cohomology under adjoining variables. We count
zeros because the divided square need not be additive.

By Lemma~\ref{lem:six-ordinary} and Theorem~\ref{thm:six-marked},
marked transfer identifies $\mathcal W_4(Z_n)$ with
$\mathcal W_4(X)\simeq\F_2^2$, and $\mathcal W_i(Z_n)=0$ for $1\le i<4$.
Global Künneth and constant slices therefore identify each degree-four
class in the generic image on either product with a unique pair
$(a,b)$ of inputs on $X$. Pulling back
to the ordered product $X^4$ gives the sum of the four entries in
\[
 (a,b,b,b)\quad\text{for }P,\qquad
 (a,a,b,b)\quad\text{for }Q,
\]
each pulled back from its own position. Every input on $X$ descends
to the four-dimensional base of Corollary~\ref{cor:symcyclic}, so its
divided square vanishes. The addition rule gives the sum of the six
pair products for the pullback of $\gamma_2(v)$.

Suppose two positions carry the same nonzero input $u$. If the sum
vanished generically, we could choose global representatives of the
inputs and a dense open of $X^4$ on which the sum of pair products
vanishes. Through a complex point of this open take the slice with
just those two positions free. It meets the open densely and kills
every term except $u\boxtimes u$. This class is nonzero since
$u\otimes u\ne0$ and the word map in Corollary~\ref{cor:symcyclic}
is injective. Thus $\gamma_2(v)$ is nonzero already downstairs.

On $P$ this applies when $b\ne0$. For $b=0$ the class already comes
from $Z_1$ and has vanishing divided square by descent to the base.
On $Q$ every nonzero pair has a repeated nonzero input. Hence
$e(P)=2^2-1=3$ and $e(Q)=0$.
\end{proof}

\newpage
\pdfbookmark[2]{Nonvanishing and independence of external products}{hbHeightPowers}
\begin{prop}[Nonvanishing up to the height]\label{prop:six-all-weights}
In the notation of Theorem~\ref{thm:six-heights}, write
$v=(v_i)_i\in\mathcal W_4(P)$ under the direct sum decomposition.
For every integer $j\ge0$,
\[
 \gamma_j(v)\ne0
 \quad\Longleftrightarrow\quad
 0\le j\le H(v)=\sum_{i:v_i\ne0}n_i .
\]
\end{prop}
\begin{proof}
The height formula gives the upper bound, and $\gamma_0(v)=1$.
Write $v_i=A_{n_i,1}u_i$. On $X^N$, $N=\sum_i n_i$, let $w_\ell$
be the pullback of $u_i$ to position $\ell$ in block $i$. Let $A$
be the set of positions in blocks with $u_i\ne0$, so $|A|=H(v)$.
The pullback of $v$ is $\sum_{\ell\in A}w_\ell$. Descent to the
four-dimensional base gives $\gamma_r(u_i)=0$ for $r\ge2$.
The addition formula therefore gives
\[
 \gamma_j(v)|_{\C(X^N)}
   =\sum_{\substack{J\subseteq A\\ |J|=j}}\prod_{\ell\in J}w_\ell .
\]
For $1\le j\le |A|$ fix one such $J$. A generic vanishing would hold
on a dense open for the sum formed from global representatives.
Keep the positions in $J$ free and fix all others at a complex point
of that open. Every other summand uses a constant position, so only
the chosen product survives generically on the slice. It is the image
of a tensor of $j$ nonzero vectors under the injective word map of
Corollary~\ref{cor:symcyclic}, a contradiction. This argument uses
global representatives only for the inputs to the divided powers.
\end{proof}

\paragraph{Why the positions can be separated.}
On an ordered product each term in the divided power occupies
some subset of the positions. To isolate one such subset we
fill its complement with a fixed nonzero class. A term using
any of those complementary positions now has two factors of
degree four there and vanishes. The remaining terms use all
positions once, where the independence of words applies.
\pdfbookmark[2]{Independence of external products and a second proof by cup products}{hbSixCup}
\begin{lemma}[Independence of external products]\label{lem:six-positions}
Let $X=X(2,2,m)$ with $m\ge3$ odd, $k=\F_2$ and $W=\mathcal W_4(X)$.
For $N\ge1$ put $[N]=\{1,\ldots,N\}$. If
$J=\{\ell_1<\cdots<\ell_j\}\subseteq[N]$, define
\[
 \iota_J:W^{\otimes j}\longrightarrow H^{4j}(\C(X^N);k),\qquad
 u_1\otimes\cdots\otimes u_j\longmapsto
 \prod_{a=1}^j\mathrm{pr}_{\ell_a}^{*}u_a .
\]
For $j=0$ take $W^{\otimes0}=k$ and $\iota_\varnothing(1)=1$.
For every $0\le j\le N$ the map
\[
 \bigoplus_{\substack{J\subseteq[N]\\ |J|=j}} W^{\otimes j}
 \longrightarrow H^{4j}(\C(X^N);k),\qquad
 (t_J)_J\longmapsto\sum_J\iota_J(t_J)
\]
is injective.
\end{lemma}
\newpage
\begin{proof}
For $j=N$ this is the independence of words proved in
Corollary~\ref{cor:symcyclic}. Indeed, the letters form a basis of
$W$ by Lemma~\ref{lem:six-ordinary}, and Lemma~\ref{symbols} on
$2N$ blocks detects their tensor words after restriction to $Y^{2N}$.

To isolate a single summand, fix $0\ne c\in W$ and multiply by the
class occupying the complementary positions,
\[
 C_J=\prod_{\ell\in[N]\setminus J}\mathrm{pr}_\ell^*c .
\]
Let $s_J:W^{\otimes j}\to W^{\otimes N}$ place the inputs in the
positions of $J$ in order and insert $c$ elsewhere. For $|K|=j$,
\[
 C_J\cup\iota_K(t_K)=
 \begin{cases}
  0 & \text{if }K\ne J,\\
  \iota_{[N]}(s_J(t_J)) & \text{if }K=J .
 \end{cases}
\]
Indeed, if $K\ne J$, a position in $K\setminus J$ contributes two
degree-four factors in every pure tensor term. Their product vanishes
because $\C(X)$ has cohomological dimension six, so $H^8(\C(X);k)=0$.
If $K=J$, each position occurs exactly once. Applying a functional
$\lambda\in W^\vee$ with $\lambda(c)=1$ in the inserted positions
gives a left inverse to $s_J$. Thus multiplying a relation by $C_J$
and using injectivity of $\iota_{[N]}$ gives $t_J=0$ for every $J$.
\end{proof}

\begin{proof}[Second proof of Proposition~\ref{prop:six-all-weights} by cup products]
Write $v_i=A_{n_i,1}u_i$ and put $N=\sum_i n_i$.
As in Theorem~\ref{thm:six-heights}, each $v_i$ descends to
$\C(\Sym^{n_i}B)$ of cohomological dimension $4n_i$.
Thus $\gamma_r(v_i)=0$ for $r>n_i$. The addition rule gives
$\gamma_j(v)=0$ for $j>\sum_{u_i\ne0}n_i$ on $P$ itself.

On $X^N$ put $a_\ell=u_i$ for each position $\ell$ in block $i$
and $A=\{\ell:a_\ell\ne0\}$. The marked covers split over ordered
configurations, giving $v|_{\C(X^N)}=\sum_{\ell\in A}\mathrm{pr}_\ell^*a_\ell$.
For $r\ge2$ we have $\gamma_r(a_\ell)=0$ since $4r>6$.
The addition rule now gives
\[
 \gamma_j(v)|_{\C(X^N)}
   =\sum_{\substack{K\subseteq A\\ |K|=j}}
       \iota_K\Bigl(\bigotimes_{\ell\in K}a_\ell\Bigr).
\]
For $1\le j\le |A|$ fix $J\subseteq A$ of size $j$. Multiplication by $C_J$
leaves exactly the external product with entries $a_\ell$ on $J$
and $c$ elsewhere. It is nonzero by Lemma~\ref{lem:six-positions},
since every entry is nonzero. Hence $\gamma_j(v)\ne0$ on $P$.
Only nonvanishing is tested on the ordered product.
Finally $\gamma_0(v)=1$, also when $v=0$.
\end{proof}

\newpage
\pdfbookmark[2]{A residue proof of independence of external products}{hbSixResidues}
\begin{proof}[Independent proof of Lemma~\ref{lem:six-positions} by residues]
We give a test that detects both the set of occupied positions and
the letter in each position. It uses the specialization of
Lemma~\ref{symbols} and works directly in weight $j$.

\emph{One position.}
Recall the classes $\theta_d$ of Section~\ref{sec:quotient} for $p=r=2$.
Writing $E=\C(Y^2)$, we have
\[
 \theta_d=\operatorname{cor}_{E/\C(X)}(\alpha_0\boxtimes\alpha_d),
 \qquad
 \operatorname{res}_{E/\C(X)}\theta_d
    =\sum_{a\bmod m}\alpha_a\boxtimes\alpha_{a+d}.
\]
The classes with $0\le d\le m-2$ form a basis of $W$ by
Section~\ref{sec:quotient} and Lemma~\ref{lem:six-ordinary}.
At $t=0$ the symbol $\alpha_a$ becomes $\{x,g(\zeta^a y)\}$
modulo two, since $\{x,x\}=0$. Here $g(y)=(y-1)(y-\zeta)$. The residue at $x=0$ followed by the order at $y=\zeta^s$
gives $D_{sa}=\delta_{s,-a}+\delta_{s,1-a}$, with indices modulo $m$.

Apply these two residues with index $s$ on the first copy of $Y$
and index zero on the second. For $0\le s,d\le m-2$ the resulting
matrix over $k$ is
\[
 M_{sd}=\sum_{a\bmod m}D_{sa}D_{0,a+d}
       =\delta_{s,d-1}+\delta_{s,d+1}.
\]
Indeed only $a=-d$ and $a=1-d$ contribute, and the two terms
$\delta_{s,d}$ cancel. Omitting the last index of the cycle leaves
a tridiagonal matrix with zero diagonal and ones immediately above
and below it. Expanding along the first row and then the first
column gives the determinant recurrence
\[
 \Delta_q=\Delta_{q-2}\quad(q\ge2),\qquad \Delta_0=1,\quad\Delta_1=0 .
\]
Since $h=m-1$ is even, $\det M=\Delta_h=1$.

\emph{Specializing a relation.}
Suppose $\sum_{|K|=j}\iota_K(t_K)=0$, where $1\le j\le N$.
Expand each $t_K$ in the basis above, restrict the relation to
$Y^{2N}$ and specialize all terms together. By norm residue
\cite{NR} the restricted relation holds in Milnor $K$-theory modulo
two. It is a finite sum of defining relations. As in
Lemma~\ref{symbols}, spread out the finitely many auxiliary constants
over the algebraic closure of $\overline{\Q}(t)$ in $\C$ and take a
closed point preserving all required nonvanishings. The remaining
constants lie in a finite extension of $\overline{\Q}(t)$. At a place above $t=0$,
take a uniformizer $\pi$ at the generic point of the integral special
fiber of the smooth norm open after base change. The homomorphism
$z\mapsto\partial_\pi(\{\pi\}z)$ reduces the displayed unit symbols
without a ramification factor. It applies to the whole relation
even if auxiliary symbols have nonunit entries. The special norm equations have
rational points over their respective bases, so cyclic Hilbert~90
leaves only extra independent variables.

\emph{Separating the supports.}
For a fixed $j$-element subset $J$, apply the four residues above
in each of its positions, in increasing order, with independent choices
of $s$. If $K\ne J$, a position in $J\setminus K$ is unused. At the
first residue there all remaining entries are units, giving zero.
For $K=J$ the variables of the pairs are independent, so the matrix
is $M^{\otimes j}$. After the $4j$ residues the outputs are scalars.
Ordering the tests and the input tensors by support gives the matrix
\[
                I_{\binom Nj}\otimes M^{\otimes j}.
\]
The matrix has rank $\binom Nj h^j$, so every $t_K$ vanishes. For $j=0$ the map
is the identity on $k$.
\end{proof}

\newpage
\pdfbookmark[2]{Inverting the residue matrix and specializing over a smaller field}{hbSixInverse}
\paragraph{An explicit inverse for the residue test.}
In the residue proof of Lemma~\ref{lem:six-positions}, write $b=Mc$
over $k=\F_2$, with coordinates indexed from $0$ to $h-1$. After
deleting the last vertex of the cycle the equations are
\[
 b_s=c_{s-1}+c_{s+1},\qquad c_{-1}=c_h=0 .
\]
The even rows determine the odd coordinates starting at the left
endpoint. The odd rows determine the even coordinates starting at
the right endpoint, since $h$ is even. Summing from the respective
endpoints gives the following formulas, since each interior term
occurs twice and cancels in $k$.
\[
 \boxed{\displaystyle
 c_{2q+1}=\sum_{r=0}^{q} b_{2r},\qquad
 c_{2q}=\sum_{r=q}^{h/2-1} b_{2r+1}
 \qquad(0\le q<h/2).}
\]
In matrix form, for $0\le d,s<h$,
\[
 (M^{-1})_{ds}=
 \begin{cases}
  1,&\min(d,s)\text{ is even and }\max(d,s)\text{ is odd},\\
  0,&\text{otherwise}.
 \end{cases}
\]
For $m=3$ this matrix simply interchanges the two coordinates.
In weight $j$ the operator $I_{\binom Nj}\otimes(M^{-1})^{\otimes j}$
recovers the coefficients of every $t_J$ from the residue values.

\begin{proof}[Alternative proof of the specialization step in Lemma~\ref{lem:six-positions}]
One can keep the auxiliary transcendental constants as parameters.
Put $K=\overline{\Q}$ and use the product of the $2N$ norm charts
of Section~\ref{sec:norm} over $K(t)$, with independent coordinates
and common $t$. As above, expand the restricted relation in Milnor
$K$-theory modulo two. Express its vanishing by finitely many
multilinearity and Steinberg relations and multiples of two.
Let $L\subseteq\C$ be generated over $K(t)$ by the coefficients
of the finitely many fractions occurring in this expression.
The chart is geometrically integral, so its function field over $L$
embeds in the one over $\C$. All identities between the chosen
fractions thus hold over $L$. The same finite expression proves
vanishing over $L$ without assuming injectivity on Milnor $K$-groups.

Choose a transcendence basis $S$ of $L/K(t)$. Then $t$ is
transcendental over $K(S)$ and $L$ is finite over $K(S)(t)$.
Extend the $t$-adic valuation, trivial on $K(S)$, to $L$.
Its valuation ring is a discrete valuation ring with residue field
$\kappa$ containing $K(S)$. Over this ring invert $x$ and all $f_a$
in each factor. After an \'etale splitting the norm equation is a
product of two coordinates equal to a unit. The family is smooth
with geometrically integral special fiber. At its generic point take
a uniformizer $\pi$ of the resulting discrete valuation ring.
The homomorphism
\[
 K^M_{4j}(F)/2\longrightarrow K^M_{4j}(F_0)/2,\qquad
 z\longmapsto\partial_\pi(\{\pi\}z),
\]
where $F$ and $F_0$ are its fraction and residue fields, reduces
the displayed symbols of units. No unit condition is needed on the
auxiliary entries. Using $\pi$ avoids the ramification factor that
could occur with $t$.

Over $\kappa$ the special right hand side is
$\lambda x^m(y^m-1)^2$, a norm since $N(u)=-x$ for $u^2=x$
and $K$ contains the required constant roots. As in
Lemma~\ref{symbols}, the special function field is rational over the
field of the independent base variables. On this specialized
rational field we take the $x$-residue followed by the order at
$y=\zeta^s$ in the first factor of each chosen pair, and use index
zero in the second. These valuations exist even though $x$ was
inverted on the smooth open. They give the same matrix $M$ over $k$.
\end{proof}

\newpage
\pdfbookmark[2]{The motivic measure on products of symmetric powers}{hbSixMeasure}
\begin{cor}[The motivic measure on products]\label{cor:six-product-measure}
Fix an odd $m\ge3$, put $h=m-1$ and let $P=\prod_{i=1}^b Z_{n_i}$
as in Theorem~\ref{thm:six-heights}. Write
$V_i=\mathrm{pr}_i^*\mathcal W_4(Z_{n_i})\subseteq\mathcal W_4(P)$.
For every $j\ge2$,
\[
 U_{4,j}(P)
 =\operatorname{span}_{\F_2}\{v\in\mathcal W_4(P):\gamma_j(v)=0\}
 =\bigoplus_{n_i<j}V_i .
\]
In particular
\[
 \boxed{\displaystyle
 b_{4,j}(P)=h\,\#\{i:n_i\ge j\},\qquad
 \mu_{2,4}([P])=\prod_{j\ge2}q_j^{\,h\,\#\{i:n_i\ge j\}} .}
\]
\end{cor}
\begin{proof}
Proposition~\ref{prop:six-all-weights} identifies the zero set of
$\gamma_j$ on this space with the classes of height $<j$. If a
class has a nonzero component in $V_i$ with $n_i\ge j$, its height
is at least $j$. Thus every generator of $U_{4,j}(P)$ belongs to
the displayed direct sum. Conversely, if $n_i<j$ then every
nonzero class in $V_i$ has height $n_i$, so all of $V_i$ belongs
to $U_{4,j}(P)$. This proves both inclusions after taking spans.

The quotient is the direct sum of the remaining $V_i$, each of
dimension $h$. Its dimension gives the exponent $b_{4,j}(P)$.
Equation~\eqref{eq:symmeasure} now gives the product formula, in
which all exponents vanish for $j>\max_i n_i$. By \eqref{eq:shein}
the same measure is obtained for the product of the singular
symmetric powers.
\end{proof}

\paragraph{Recovering the multiplicities.}
Write $c_j=\#\{i:n_i=j\}$ and $d_4(P)=\dim_{\F_2}\mathcal W_4(P)$.
Taking first differences of the exponents and using $d_4(P)=hb$ gives
\[
 c_j=\frac{b_{4,j}(P)-b_{4,j+1}(P)}{h}\quad(j\ge2),\qquad
 c_1=\frac{d_4(P)-b_{4,2}(P)}{h}.
\]
For fixed $m$ the measure therefore loses precisely the multiplicity
of size one. For example,
\[
 \mu_{2,4}([Z_2])=\mu_{2,4}([Z_1\times Z_2])=q_2^h,\qquad
 d_4(Z_2)=h,\qquad d_4(Z_1\times Z_2)=2h .
\]
Together the measure and $d_4$ give another way to recover the
full multiset in Theorem~\ref{thm:six-heights}.

The \hyperref[par:six-square]{divided-square count} gives a second formula for $c_1$.
By Proposition~\ref{prop:six-all-weights}, a nonzero $v$ satisfies
$\gamma_2(v)=0$ exactly when its support consists of one index $i$
with $n_i=1$. Each such $V_i$ contributes $2^h-1$ nonzero vectors,
and these sets are disjoint. Thus
\[
 \boxed{\displaystyle c_1=\frac{e(P)}{2^h-1}
             =\frac{d_4(P)-b_{4,2}(P)}{h}.}
\]
For fixed $m$, the measure and $e(P)$ therefore recover all the sizes.

\paragraph{The two products in Example~\ref{ex:six-heights}.}
For $m=3$ let $P=Z_1\times Z_3$ and $Q=Z_2^2$. The
\hyperref[par:six-square]{divided-square calculation} gives
$e(P)=3$ and $e(Q)=0$. Corollary~\ref{cor:six-product-measure}
also distinguishes the two products directly.
\[
\renewcommand{\arraystretch}{1.45}
\setlength{\arraycolsep}{9pt}
\begin{array}{c|ccc|c}
 T & b_{4,2}(T)& b_{4,3}(T)& b_{4,j}(T)\ (j\ge4)&\mu_{2,4}([T])\\ \hline
 Z_1\times Z_3&2&2&0&q_2^2q_3^2\\
 Z_2^2&4&0&0&q_2^4
\end{array}
\]
On $P$ the first summand equals both $U_{4,2}(P)$ and $U_{4,3}(P)$.
On $Q$ the span in the definition of $U_{4,j}$ is essential. Exactly
seven vectors have height $<3$, namely zero and the six nonzero
vectors supported on one factor. They span all of $\mathcal W_4(Q)$,
even though the other nine vectors have height four. Thus
$b_{4,3}(Q)=0$. Neither test requires a global connective lift of a
divided square.

\newpage
\pdfbookmark[2]{Size-one summands and the algebra of divided powers}{hbSixAlgebra}
\begin{prop}[Intrinsic characterization of the size-one summands]\label{prop:six-one}
In the notation of Corollary~\ref{cor:six-product-measure}, the
$V_i$ with $n_i=1$ are exactly the maximal nonzero linear subspaces
of $\mathcal W_4(P)$ contained in the zero set of $\gamma_2$.
Thus the divided square recovers these summands up to permutation.
\end{prop}
\begin{proof}
By Proposition~\ref{prop:six-all-weights} the zero set is the disjoint union
\[
 \{0\}\ \sqcup\ \bigsqcup_{i:n_i=1}\bigl(V_i\setminus\{0\}\bigr).
\]
If a subspace of this zero set contained nonzero vectors from two
distinct size-one summands, their sum would have height two and
nonzero divided square.
Hence every nonzero subspace in the zero set lies in one $V_i$ with
$n_i=1$. Each such $V_i$ is contained in the zero set, which proves
maximality. When $c_1=0$ the zero set consists only of zero.
\end{proof}

We next determine which products of divided powers are detected by
ordering the points. Set $k=\F_2$, $W=\mathcal W_4(X)$ and
$R=k\oplus W$, with $W$ of weight one and $W\cdot W=0$.
Using Section~\ref{subsec:six-divided}, write
\[
 \mathcal D(P)=\bigoplus_{j\ge0}\mathcal D_j(P),\qquad
 \mathcal D_0(P)=k,\qquad
 \mathcal D_j(P)=\mathcal D_j(\mathcal W_4,P)\quad(j\ge1).
\]
Weight $j$ has cohomological degree $4j$. On $X^N$, where $N=\sum_i n_i$,
the external product embeds $R^{\otimes N}$ as a graded subalgebra
of field cohomology. Indeed, products in one position vanish by
$H^8(\C(X);k)=0$, and Lemma~\ref{lem:six-positions} gives injectivity
in each weight.

\begin{theorem}[The algebra detected by ordering the points]\label{thm:six-invariant-algebra}
Let $G=\prod_i S_{n_i}$ permute the positions within each block.
For $P$ as in Theorem~\ref{thm:six-heights}, restriction along
$X^N\dashrightarrow P$ induces an isomorphism of graded $k$-algebras
\[
       \boxed{\displaystyle
       \mathcal D(P)\xrightarrow{\ \sim\ }(R^{\otimes N})^G .}
\]
\end{theorem}
\begin{proof}
Choose a basis $u_1,\ldots,u_h$ of $W$. By Theorem~\ref{thm:six-heights}
and its product decomposition the classes
$x_{ia}=\mathrm{pr}_i^*A_{n_i,1}u_a$ form a basis of $\mathcal W_4(P)$.
The addition and multiplication rules \cite[Properties~2.3]{Vial}
expand products of divided powers into linear combinations of
\[
 B_{\mathbf r}=\prod_{i,a}\gamma_{r_{ia}}(x_{ia}),\qquad
 r_{ia}\ge0,\qquad \sum_a r_{ia}\le n_i\quad\text{for each }i .
\]
Indeed repeated factors for one input combine with a binomial
coefficient in $k$. Terms exceeding a block bound vanish already
on that factor by simultaneous descent to $\C(\Sym^{n_i}B)$ of
cohomological dimension $4n_i$.

Let $I_i$ be the set of positions of block $i$ on the ordered product.
Since $\gamma_s(u_a)=0$ for $s\ge2$, splitting the marked cover gives
\[
 \operatorname{res}\gamma_r(x_{ia})=
 \sum_{\substack{J\subseteq I_i\\|J|=r}}
                 \prod_{\ell\in J}\mathrm{pr}_\ell^*u_a .
\]
When these expressions are multiplied, overlapping subsets give zero.
Thus $B_{\mathbf r}$ restricts to the sum of all distinct tensor words
having $r_{ia}$ copies of $u_a$ in block $i$ and units elsewhere.
Each word specifies its subsets uniquely, so occurs once.
These are exactly the orbit sums in the tensor basis. They are
independent by Lemma~\ref{lem:six-positions} and span the invariants
since invariant coefficients are constant on each orbit.
\end{proof}

\newpage
\pdfbookmark[2]{Dimensions and a third formula for the multiplicity of size one}{hbSixDimensions}
Theorem~\ref{thm:six-invariant-algebra} concerns restriction on the
subalgebra $\mathcal D(P)$. The proof uses a sum over the distinct
words in each orbit. Summing over the group would multiply that sum
by the order of the stabilizer, which can be even. In particular,
the argument requires no injectivity of restriction on the entire
cohomology of $\C(P)$.

\begin{cor}[Dimensions and the multiplicity of size one]\label{cor:six-dimensions}
Let $P$ be as in
Theorem~\ref{thm:six-invariant-algebra}. Put $d=d_4(P)$ and $h=m-1$. The Hilbert series in the weight grading is
\[
 \operatorname{Hilb}_{\mathcal D(P)}(z)
 :=\sum_{j\ge0}\dim_k\mathcal D_j(P)\,z^j
 =\prod_{i=1}^{b}\left(\sum_{s=0}^{n_i}
                   \binom{h+s-1}{s}z^s\right).
\]
In particular the number of factors of size one is given by
\[
 \boxed{\displaystyle
 c_1=\frac{\binom{d+1}{2}-\dim_k\mathcal D_2(P)}
                 {\binom{h+1}{2}} .}
\]
\end{cor}
\begin{proof}
For block $i$ and weight $s\le n_i$, an orbit is specified by the
$h$ multiplicities of the nonunit basis letters, summing to $s$.
The remaining $n_i-s$ positions carry the unit. There are
$\binom{h+s-1}{s}$ choices, independently in each block. This proves
the product formula.

In weight two there are initially $\binom d2$ products of distinct
basis inputs and $d$ divided squares, giving $\binom{d+1}2$ possibilities.
A block bound excludes a term precisely when both letters lie in
one block of size one. This removes $\binom h2+h=\binom{h+1}2$
possibilities per such block, with no double counting.
All remaining terms are independent by Theorem~\ref{thm:six-invariant-algebra}.
Taking dimensions over $k$ and solving the resulting equality of
integers gives the formula.
\end{proof}

\paragraph{Three ways to count the same factors.}
For fixed $m$ the three calculations give
\[
 c_1=\frac{d-b_{4,2}(P)}{h}
 =\frac{e(P)}{2^h-1}
 =\frac{\binom{d+1}{2}-\dim_k\mathcal D_2(P)}{\binom{h+1}{2}} .
\]
They use respectively the dimension of the span of the zero set,
the number of its nonzero elements, and the dimension in degree eight
of the algebra generated by divided powers.

For $m=3$ take $P=Z_1\times Z_3$ and $Q=Z_2^2$ as in
Example~\ref{ex:six-heights}. Both have $d=4$ and $h=2$. We obtain
\[
\begin{aligned}
 \operatorname{Hilb}_{\mathcal D(P)}(z)
   &=(1+2z)(1+2z+3z^2+4z^3)
     =1+4z+7z^2+10z^3+8z^4,\\
 \operatorname{Hilb}_{\mathcal D(Q)}(z)
   &=(1+2z+3z^2)^2
     =1+4z+10z^2+12z^3+9z^4 .
\end{aligned}
\]
The coefficients of $z^2$ give $(10-7)/3=1$ for $P$ and
$(10-10)/3=0$ for $Q$. 

For $Z_1^2$ the two size-one summands
are the planes of Proposition~\ref{prop:six-one}. Their union has
six nonzero elements while their span has fifteen. A basis in weight two consists of the
four products pairing a basis vector of one plane with a basis
vector of the other. The third formula gives $(10-4)/3=2$.

\clearpage
\section{Reconstruction and orbits in weight one}\label{app:orbits}

Starting from Theorem~\ref{thm:six-invariant-algebra}, we ask
what the graded multiplication alone determines about the
summands of weight one and the orbits of their vectors.

\begin{theorem}[Reconstruction from graded multiplication]\label{thm:six-reconstruction}
Let $P=\prod_{i=1}^b Z_{n_i}$ be as in
Theorem~\ref{thm:six-invariant-algebra}, with $b\ge1$. Put
$A=\mathcal D(P)$, $A_j=\mathcal D_j(P)$ and $A_{-1}=0$. The
graded $k$-algebra $A$ determines the subspaces
\[
 V_i=\mathrm{pr}_i^*\mathcal W_4(Z_{n_i})\subseteq
 A_1=\mathcal W_4(P)
\]
together with their sizes $n_i$, up to permutation, even after
forgetting the divided-power operations. In particular it determines
$h$ and $m$.

More precisely, for $v=\sum_i v_i\in A_1$ with $v_i\in V_i$, let
$d_v$ be multiplication by $v$. Then $d_v^2=0$, and the first weight
with nonzero cohomology satisfies
\[
 \boxed{\displaystyle
 L(v):=\min\left\{j\ge0:
 \frac{\ker(d_v:A_j\to A_{j+1})}{d_v(A_{j-1})}\ne0\right\}
 =\sum_{i:v_i\ne0}n_i=H(v).}
\]
\end{theorem}
\begin{proof}
We have $v^2=2\gamma_2(v)=0$. By
Theorem~\ref{thm:six-invariant-algebra} the algebra $A$ is the
tensor product over $k$ of the block algebras
$A^{(i)}=(R^{\otimes n_i})^{S_{n_i}}$. Indeed, each orbit of
words is the product of its block orbits, so the tensor products
of their orbit sums form the orbit basis of $A$. The weight-one
space of $A^{(i)}$ identifies with $V_i$.

\emph{One block.}
Suppose $v_i\ne0$ and write $n=n_i$. Choose a basis of $W$ whose
first letter corresponds to $v_i$ under the marked transfer.
For $\mathbf a=(a_1,\ldots,a_h)$ of nonnegative integers with
$|\mathbf a|\le n$, let $B_{\mathbf a}$ be the orbit sum with
these letter multiplicities. Then
\[
 v_iB_{\mathbf a}=
 \begin{cases}
 (a_1+1)B_{\mathbf a+\mathbf e_1},& |\mathbf a|<n,\\
 0,& |\mathbf a|=n .
 \end{cases}
\]
Indeed, in an output word any one of the $a_1+1$ occurrences of
the first letter can come from $v_i$. At the top weight every
position is occupied and $W^2=0$.

Below weight $n$ each basis vector with $a_1$ even thus maps to
a distinct basis vector with first exponent odd. Each vector with
odd first exponent has a unique such predecessor and maps to zero.
The unpaired vectors are precisely those of weight $n$ with $a_1$ even. They represent a basis of
cohomology, and at least one exists since $h\ge2$ permits
$\mathbf a=(0,n,0,\ldots,0)$. For $v_i=0$ the differential is zero
and the first nonzero cohomology is in weight zero.

\emph{Passing to the product.}
In characteristic two $d_v$ is the tensor product differential.
By the K\"unneth formula over $k$ the first nonzero weights add.
This proves the formula for $L(v)$, including $L(0)=0$, and
Proposition~\ref{prop:six-all-weights} identifies it with $H(v)$.

\emph{Recovering the subspaces.}
Set $S_r=\{v\in A_1:L(v)\le r\}$. For $r\ge1$ we have
\[
 \operatorname{span}_k S_{r-1}=\bigoplus_{n_i<r}V_i,\qquad
 \{0\}\cup\bigl(S_r\setminus\operatorname{span}_k S_{r-1}\bigr)
 =\{0\}\cup\bigcup_{n_i=r}V_i .
\]
Indeed, $S_{r-1}$ contains each $V_i$ with $n_i<r$ and lies in
their sum. Outside that sum the bound $L(v)\le r$ forces exactly
one nonzero component, of size $r$. Two nonzero vectors from distinct
such blocks have a sum of height $2r$. Thus the maximal nonzero
subspaces of the second set are exactly the $V_i$ with $n_i=r$,
as in Proposition~\ref{prop:six-one}. Every graded algebra isomorphism
preserves $L$ and hence these collections. The recovered subspaces
have common dimension $h$, giving $m=h+1$.
\end{proof}

\newpage
\pdfbookmark[2]{Cohomology of multiplication and a polynomial proof}{hbSixPolynomials}
\begin{prop}[Cohomology of multiplication]\label{prop:six-multiplication}
In the notation of Theorem~\ref{thm:six-reconstruction}, let
$I=\{i:v_i\ne0\}$ and put
\[
 C_{h,n}=\sum_{q=0}^{\lfloor n/2\rfloor}
               \binom{n-2q+h-2}{h-2},
 \qquad
 F_{h,n}(z)=\sum_{s=0}^n\binom{h+s-1}{s}z^s .
\]
The cohomology of multiplication by $v$, graded by weight, satisfies
\[
 \boxed{\displaystyle
 \mathcal P_v(z):=\sum_{j\ge0}\dim_k H^j(A,d_v)\,z^j
 =z^{\sum_{i\in I}n_i}
   \prod_{i\in I} C_{h,n_i}\prod_{i\notin I} F_{h,n_i}(z).}
\]
In particular its lowest exponent is $\sum_{i\in I}n_i=H(v)$.
\end{prop}
\begin{proof}[Polynomial proof of the formula and independent calculation of $L(v)$]
We start from the ordered tensor model of
Theorem~\ref{thm:six-invariant-algebra}. In one block put
$B(n)=(R^{\otimes n})^{S_n}$, where $R=k\oplus W$, $W^2=0$ and
$k=\F_2$. Write $B_s(n)$ for its weight-$s$ subspace.
The element of $B_1(n)$ corresponding to $w\in W$ is the sum of
its copies in the $n$ positions. Its square is zero since each
copy squares to zero and the cross terms occur twice.

\emph{The dual of a block.}
For $0\le s\le n$ there is a perfect pairing
\[
 B_s(n)\times\Sym^s(W^*)\longrightarrow k .
\]
To evaluate $\ell_1\cdots\ell_s$ on an invariant tensor, apply
the linear forms in $s$ distinct positions, extending them by zero
on $k$, and apply the projection $R\to k$ elsewhere. Invariance
makes the result independent of the positions and their order.
For a basis of $W$ with dual coordinates $T_1,\ldots,T_h$, a monomial
$T_1^{a_1}\cdots T_h^{a_h}$ evaluates to one on the orbit sum
with these multiplicities and to zero on all others. Indeed, only
one word can match all the chosen positions. This proves perfectness
without dividing by factorials.

\emph{The transpose.}
In pairing a product with $\ell_1\cdots\ell_s$, the new letter $w$
must occupy one of the tested positions. At that position the
original tensor contributes only its scalar part. Hence the
transpose of multiplication from weight $s-1$ to weight $s$ is
\[
 D_w(\ell_1\cdots\ell_s)=
     \sum_{p=1}^s\ell_p(w)\prod_{q\ne p}\ell_q .
\]
This is directional differentiation on the space of formal
polynomials of degrees $0$ through $n$, with differential lowering
degree. All spaces are finite dimensional, so its homology in
degree $s$ is dual to the original cohomology in weight $s$.

\emph{The top degree.}
If $w\ne0$, choose $w$ as the first basis vector. Then
$D_w=\partial/\partial T_1$. For a homogeneous cycle $f$ of degree
less than $n$, the polynomial $T_1f$ is still allowed and
\[
 D_w(T_1f)=f+T_1D_w f=f .
\]
At degree $n$ there are no incoming boundaries. The kernel has
basis the monomials with even first exponent, since the remaining
monomials have distinct nonzero derivatives. For first exponent
$2q$ there are $\binom{n-2q+h-2}{h-2}$ choices. Thus the block
contributes $C_{h,n}z^n$, with $C_{h,n}>0$ since $h\ge2$ permits
$T_2^n$. For $w=0$ the differential vanishes and the contribution
is $F_{h,n}(z)$.

The block orbit sums tensor together to give the orbit basis of
$A$. Multiplication by $v$ is the sum of the block differentials,
which is the tensor product differential in characteristic two.
The K\"unneth formula over $k$ now gives the displayed product.
Its lowest exponent gives $L(v)$, including $L(0)=0$.
Proposition~\ref{prop:six-all-weights} identifies it with $H(v)$.
\end{proof}

\newpage
\pdfbookmark[2]{Reconstruction by strict subadditivity}{hbSixSubadditivity}
\begin{prop}[Reconstruction by strict subadditivity]\label{prop:six-subadditivity}
Let $A$ and $L$ be as in Theorem~\ref{thm:six-reconstruction}.
For $x,y\in A_1$ one has
\[
 L(x+y)\le L(x)+L(y),
\]
with equality precisely when the supports of $x$ and $y$ are disjoint.
Let $E$ consist of the nonzero $v\in A_1$ for which
\[
 \boxed{\displaystyle
 L(v)<L(x)+L(y)\quad
 \text{for every }v=x+y\text{ with }x,y\ne0.}
\]
Then $E=\bigsqcup_i(V_i\setminus\{0\})$. On $E$ the relation
\[
 x\sim y\quad\Longleftrightarrow\quad L(x+y)<L(x)+L(y)
\]
is an equivalence relation. Adjoining zero to each equivalence
class recovers a summand $V_i$, and the common value of $L$ on the
class recovers its size $n_i$.
\end{prop}
\begin{proof}
Proposition~\ref{prop:six-multiplication} gives
$L(x)=\sum_{i:x_i\ne0}n_i$. In particular, a block used by just
one of $x,y$ contributes equally to both sides of the inequality.
A block used by both contributes $2n_i$ on the right, and either
$n_i$ or zero on the left. More explicitly,
\[
 L(x)+L(y)-L(x+y)
 =\sum_{\substack{i:x_i,y_i\ne0\\ x_i\ne y_i}} n_i
  +2\sum_{i:x_i=y_i\ne0}n_i .
\]
Here we used characteristic two. Since every $n_i$ is positive,
equality holds exactly for disjoint supports.

If $v$ uses at least two blocks, take one nonzero component as
$x$ and the sum of the others as $y$. This is a decomposition
into nonzero vectors with disjoint supports, so $v\notin E$.
Conversely, if $v$ uses only one block, a decomposition into
nonzero vectors with disjoint supports is impossible. Their sum
would use at least two blocks. This proves the description of $E$.

For $x,y\in E$ strict inequality is now equivalent to the two
singleton supports being equal. This includes $x=y$, since
$L(0)=0<2L(x)$. The equivalence classes are therefore exactly
the punctured summands, even when several summands have the
same size.

All steps can be performed using graded multiplication alone.
Indeed, writing $\rho_j(v)=\operatorname{rank}_k(d_v:A_j\to A_{j+1})$
and $\rho_{-1}(v)=0$, rank--nullity gives
\[
 L(v)=\min\{j\ge0:\dim_k A_j-\rho_j(v)-\rho_{j-1}(v)>0\}.
\]
Thus the tests defining $E$ and $\sim$ require no prior knowledge of
the supports, the sizes or $h$. The dimension of any recovered
summand gives $h$ and hence $m=h+1$. Together with the polynomial
calculation this gives a second proof of
Theorem~\ref{thm:six-reconstruction}.
\end{proof}

\paragraph{Two ways to have height two.}
Take $m=3$ and $P=Z_1^2\times Z_2$, so $h=2$. Choose
$0\ne x\in V_1$, $0\ne y\in V_2$ and $0\ne u\in V_3$.
Both $u$ and $x+y$ have height two, but $u\in E$ whereas
$L(x+y)=L(x)+L(y)$ excludes $x+y$ from $E$.
Proposition~\ref{prop:six-multiplication} gives
\[
 \mathcal P_u(z)=2z^2(1+2z)^2,\qquad
 \mathcal P_{x+y}(z)=z^2(1+2z+3z^2).
\]
In the original reconstruction $x+y$ belongs to
$\operatorname{span}_k S_1$ even though it lies outside $S_1$.
This explains the use of the span in
Theorem~\ref{thm:six-reconstruction}.

\newpage
\pdfbookmark[2]{Generating functions and the exact decomposition count}{hbSixCounts}
\paragraph{Generating functions for the cohomology dimensions.}
In Proposition~\ref{prop:six-multiplication} the integer $C_{h,n}$
counts the degree-$n$ monomials in $h$ variables with even first
exponent. Set $C_{h,0}=1$. The first variable contributes the series
$1+t^2+t^4+\cdots$, and each of the other $h-1$ variables contributes
$1+t+t^2+\cdots$. Thus in $\Z[[t]]$ we have
\[
 \boxed{\displaystyle
 \sum_{n\ge0}C_{h,n}t^n
 =\frac{1}{(1-t^2)(1-t)^{h-1}}
 =\frac{1}{(1+t)(1-t)^h}.}
\]
Multiplication by $1+t$ and comparison of coefficients give
\[
 C_{h,n}+C_{h,n-1}=\binom{n+h-1}{h-1}\qquad(n\ge1).
\]
Iterating from $C_{h,0}=1$ gives the alternating sum
\[
 C_{h,n}=\sum_{s=0}^n(-1)^{n-s}\binom{h+s-1}{s}
        =(-1)^n F_{h,n}(-1).
\]
This is also the Euler characteristic identity for a single block
with nonzero component. Its cohomology is concentrated in weight
$n$. In particular $C_{2,n}=\lfloor n/2\rfloor+1$ by the monomial
count, giving $C_{2,1}=1$ and $C_{2,2}=2$ in the preceding example.

For the product, write $\operatorname{Hilb}_A(z)=\sum_j\dim_k A_j\,z^j$
and use the ranks $\rho_j(v)$ of
Proposition~\ref{prop:six-subadditivity}. Since $d_v^2=0$, the
difference between $\dim_k A_j$ and $\dim_k H^j(A,d_v)$ is
$\rho_{j-1}(v)+\rho_j(v)$. Hence
\[
 \operatorname{Hilb}_A(z)-\mathcal P_v(z)
 =(1+z)\sum_{j\ge0}\rho_j(v)z^j .
\]
In particular $\mathcal P_v(-1)=\operatorname{Hilb}_A(-1)$ for every
$v$. These equalities concern integer dimensions even though the
differential is defined over $\F_2$.

\paragraph{Counting decompositions attaining equality.}
For $v\in A_1$ put $I(v)=\{i:v_i\ne0\}$ and $s(v)=|I(v)|$.
The number of ordered pairs attaining equality in
Proposition~\ref{prop:six-subadditivity} is
\[
 \boxed{\displaystyle
 \#\bigl\{(x,y)\in A_1\times A_1:
 x+y=v,\ L(x)+L(y)=L(v)\bigr\}=2^{s(v)}.}
\]
Indeed, equality forces the supports of $x$ and $y$ to be disjoint.
At a position outside $I(v)$ both components must therefore be zero.
At every $i\in I(v)$ the pair $(x_i,y_i)$ is either $(v_i,0)$ or
$(0,v_i)$. Equivalently, the required pairs are in bijection with
the subsets $J\subseteq I(v)$ via
\[
 J\longmapsto
 \left(\sum_{i\in J}v_i,\ \sum_{i\in I(v)\setminus J}v_i\right).
\]
For $v=0$ the only pair is $(0,0)$. For $v\ne0$, removing $(0,v)$
and $(v,0)$ leaves exactly $2^{s(v)}-2$ ordered pairs with both terms
nonzero. Thus a nonzero vector $v$ belongs to $E$ precisely when
$s(v)=1$. In the example above, $u$ admits no
such nonzero pair, while $x+y$ admits precisely $(x,y)$ and $(y,x)$.

\newpage
\pdfbookmark[2]{Classification of weight-one orbits by the cohomology polynomial}{hbSixOrbits}
\begin{theorem}[Classification of weight-one orbits]\label{thm:six-orbits}
Fix $A=\mathcal D(P)$ as in Proposition~\ref{prop:six-multiplication}.
For $r\ge1$ put
\[
 c_r=\#\{i:n_i=r\},\qquad
 a_r(v)=\#\{i:n_i=r,\ v_i\ne0\}\qquad(v\in A_1).
\]
For $v,w\in A_1$ the following conditions are equivalent.
\begin{enumerate}
\setlength{\itemsep}{0pt}
\item[(i)] $\mathcal P_v(z)=\mathcal P_w(z)$.
\item[(ii)] $a_r(v)=a_r(w)$ for every $r\ge1$.
\item[(iii)] A graded $k$-algebra automorphism of $A$ carries $v$ to $w$.
\end{enumerate}
Thus $\mathcal P_v$ classifies the orbit of $v$, and the number
of distinct cohomology polynomials is
\[
 \boxed{\displaystyle
 \#\{\mathcal P_v:v\in A_1\}=\prod_{r:c_r>0}(c_r+1).}
\]
\end{theorem}
\begin{proof}
\emph{Recovering the unused blocks.}
Let $\lambda_v=[z^{L(v)}]\mathcal P_v(z)$ be the positive
coefficient of the lowest power of $z$ in $\mathcal P_v$.
Proposition~\ref{prop:six-multiplication} gives
\[
 Q_v(z):=\frac{\mathcal P_v(z)}{\lambda_v z^{L(v)}}
       =\prod_{r\ge1} F_{h,r}(z)^{b_r(v)},\qquad
 b_r(v)=c_r-a_r(v).
\]
In particular $Q_v\in\Z[z]$ and $Q_v(0)=1$. We show that $Q_v$
determines the multiplicities $b_r(v)$ without any irreducibility
assumption on the factors.

Suppose we have removed the factors of sizes less than $r$,
starting with $r=1$. Denote the remaining product by $Q^{(r)}$
and its number of factors by $B_r$. Since each has linear
coefficient $h$, we have $B_r=[z]Q^{(r)}/h$. Each remaining
factor agrees with $(1-z)^{-h}$ through degree $r$. In degree
$r+1$ precisely a factor of size $r$ omits the term with
coefficient $\binom{h+r}{r+1}$. These omissions add, since the
other factors contribute their constant terms. Hence
\[
 b_r(v)=
 \frac{[z^{r+1}]\bigl((1-z)^{-hB_r}-Q^{(r)}(z)\bigr)}
      {\binom{h+r}{r+1}} .
\]
Dividing by $F_{h,r}^{b_r(v)}$ gives $Q^{(r+1)}$.
The procedure ends at the empty product $1$. As the $c_r$ are
fixed, this proves \textup{(i)}$\Rightarrow$\textup{(ii)}.

\emph{Realizing an automorphism.}
Assume \textup{(ii)}. In the model of
Theorem~\ref{thm:six-invariant-algebra}, permute blocks of equal
size to match the supports. Such a permutation normalizes
$G=\prod_i S_{n_i}$ and hence acts on the invariant algebra.
After this permutation identify each $V_i$ with $W$ by marked
transfer. Choose a linear automorphism of $W$ sending the component
of $v$ to $w_i$, using the identity if both vanish. Each map
extends by the identity on $k$ to an algebra
automorphism of $R=k\oplus W$ because $W^2=0$. Applying it in every
position of its block commutes with $S_{n_i}$. The resulting maps
on the invariant algebras, composed with the block permutation,
give \textup{(iii)}.

Finally, if $g(v)=w$ as in \textup{(iii)}, then $g d_v=d_w g$,
so $g$ identifies
the two complexes weight by weight. This gives \textup{(i)}.
Every choice $0\le a_r\le c_r$ occurs by choosing a nonzero
component in each selected block. This proves the count.
\end{proof}

For $Z_1^2\times Z_2$ with $m=3$ there are $(2+1)(1+1)=6$
orbits. In particular the two height-two vectors above lie in
different orbits, with $(a_1,a_2)=(0,1)$ for $u$ and $(2,0)$ for $x+y$.

\newpage
\pdfbookmark[2]{Logarithmic differentiation and the group induced on weight one}{hbSixAction}
\begin{proof}[Alternative proof of \textup{(i)}$\Rightarrow$\textup{(ii)} in Theorem~\ref{thm:six-orbits}]
Logarithmic differentiation recovers the unused block sizes directly.
Write $f_j=\binom{h+j-1}{j}$, so
$F_{h,r}(z)=\sum_{j=0}^r f_j z^j$. The relation
$(j+1)f_{j+1}=(h+j)f_j$ gives
\[
 (1-z)F_{h,r}'(z)=hF_{h,r}(z)-(h+r)f_r z^r .
\]
The recurrence gives the terms below degree $r$. On the left, $[z^r](1-z)F_{h,r}'=-rf_r$.

As in the first proof, divide $\mathcal P_v$ by its lowest nonzero
term to obtain $Q_v=\prod_{r\ge1}F_{h,r}^{b_r(v)}$. Put
$q_1=[z]Q_v=h\sum_r b_r(v)$. The product rule gives
\[
 \boxed{\displaystyle
 q_1-(1-z)\frac{Q_v'(z)}{Q_v(z)}
  =\sum_{r\ge1} b_r(v)(h+r)f_r\frac{z^r}{F_{h,r}(z)} .}
\]
All denominators have constant term one, so this identity holds
in $\Z[[z]]$. In degree $r$ the terms indexed by smaller sizes
are already known, and larger sizes contribute zero. The remaining
coefficient is $b_r(v)(h+r)f_r$, with strictly positive multiplier.
Starting at $r=1$ this determines all $b_r(v)$ without removing any
factors from $Q_v$. Equality of the polynomials thus gives equality
of all $a_r(v)=c_r-b_r(v)$.
\end{proof}

\begin{prop}[The group induced on weight one]\label{prop:six-action}
Let $A$ be as in Theorem~\ref{thm:six-orbits} and let
$\rho:\Aut_{\mathrm{gr},k}(A)\to\GL(A_1)$ be restriction.
Identify each $V_i$ with $W$ by marked transfer. Then
\[
 \boxed{\displaystyle
 \im\rho=\prod_{r:c_r>0}\bigl(\GL(W)^{c_r}\rtimes S_{c_r}\bigr),}
\]
where $S_{c_r}$ permutes the copies of $\GL(W)$ indexed by blocks of size $r$.
The map $\rho$ onto its image admits a group section.
\end{prop}
\begin{proof}
By Theorem~\ref{thm:six-reconstruction}, any graded automorphism
permutes the summands $V_i$ preserving their sizes. Thus its action
lies in the displayed group. Write an element of this group as
$(T,\sigma)$, with $\sigma$ a size-preserving permutation of the
blocks and $T_j\in\GL(W)$ acting in the target block $j$. Its
action in the chosen coordinates is
\[
 (u_i)_i\longmapsto\bigl(T_j u_{\sigma^{-1}(j)}\bigr)_j .
\]

In Theorem~\ref{thm:six-orbits}, let $u_i,u'_i\in W$ represent $v_i,w_i$.
Once $\sigma$ matches the supports, choose $T_j$ with
\mbox{$T_j u_{\sigma^{-1}(j)}=u'_j$}, using the identity if both components vanish.

Write $\Phi:A\xrightarrow{\sim}(R^{\otimes N})^G$ for the
isomorphism of Theorem~\ref{thm:six-invariant-algebra}.
Number the positions in each block $i$ from $1$ to $n_i$.
Let $P_\sigma$ carry position $(i,p)$ to $(\sigma(i),p)$.
Extend $T_j$ to $\widetilde T_j$ on $R=k\oplus W$ by fixing $k$,
and put $D_T=\bigotimes_j\widetilde T_j^{\otimes n_j}$.
Since $W^2=0$, these are graded algebra automorphisms.
The operator $P_\sigma$ normalizes $G$ and $D_T$ commutes with $G$.
Thus $D_TP_\sigma$ restricts to the invariant algebra. It carries
the sum of copies of $u_i$ in block $i$ to the sum of copies of
$T_{\sigma(i)}u_i$ in block $\sigma(i)$. Projecting onto any one
position of that block recovers this vector with coefficient one,
even when the block size is even.

Conjugation by $P_\sigma$ permutes the block maps, giving
\[
 (D_TP_\sigma)(D_UP_\tau)
 =D_{(T_j U_{\sigma^{-1}(j)})_j}P_{\sigma\tau}.
\]
This is the composition law on weight one. Transporting these
restrictions through $\Phi$ therefore gives a homomorphism
$S(T,\sigma)=\Phi^{-1}D_TP_\sigma\Phi$ with
$\rho S(T,\sigma)=(T,\sigma)$.
\end{proof}

\newpage
\pdfbookmark[2]{A nontrivial kernel and a second complete orbit invariant}{hbSixDecompositions}
\paragraph{A nontrivial kernel.}
The restriction in Proposition~\ref{prop:six-action} need not be
injective. Take $m=3$ and a single block of size two. In the model
$A=(R^{\otimes 2})^{S_2}$ write $W=ka\oplus kb$. The basis vectors
$a\otimes1+1\otimes a$ and $b\otimes1+1\otimes b$ of $A_1$ square
to zero and their product is $p=a\otimes b+b\otimes a$. A basis of
$A_2$ is
\[
 a\otimes a,\qquad p,\qquad b\otimes b .
\]
Fix the unit, $A_1$ pointwise, $p$ and $b\otimes b$, and send
$a\otimes a$ to $a\otimes a+p$. This linear map is an involution
in characteristic two. It fixes all products of weight-one elements,
and $A_2$ annihilates every element of positive weight. Hence it is
a nonidentity graded algebra automorphism in $\ker\rho$.

\begin{prop}[The decomposition polynomial]\label{prop:six-decompositions}
For $v\in A_1$ record the height $L(x)$ of the first term in each
ordered decomposition attaining equality in
Proposition~\ref{prop:six-subadditivity}. Then
\[
 \boxed{\displaystyle
 D_v(t):=\sum_{\substack{x,y\in A_1\\ x+y=v\\ L(x)+L(y)=L(v)}} t^{L(x)}
     =\prod_{i\in I(v)}(1+t^{n_i})
     =\prod_{r\ge1}(1+t^r)^{a_r(v)}
     \quad\text{in }\Z[t].}
\]
For a fixed $A$ this is a second complete orbit invariant. More
precisely, for $v,w\in A_1$,
\[
 D_v=D_w
 \quad\Longleftrightarrow\quad
 w\in\Aut_{\mathrm{gr},k}(A)\cdot v
 \quad\Longleftrightarrow\quad
 \mathcal P_v=\mathcal P_w .
\]
\end{prop}
\begin{proof}
A subset $J\subseteq I(v)$ contributes $t^{\sum_{i\in J}n_i}$
by the bijection preceding Theorem~\ref{thm:six-orbits}.
Summing gives the product formula. Thus $D_0=1$, $D_v(1)=2^{s(v)}$
and $\deg D_v=L(v)$.

If $D_v\ne1$, the least positive exponent $r$ in $D_v$ is the
smallest occupied size. Only a single block of size $r$ can supply
that exponent, so $[t^r]D_v=a_r(v)$. Divide by
$(1+t^r)^{a_r(v)}$ and repeat. This recovers every occupied
multiplicity. Thus $D_v=D_w$ is equivalent to condition
\textup{(ii)} of Theorem~\ref{thm:six-orbits}, proving both
equivalences. In particular, $D_v$ recovers the occupied block sizes
directly, while $Q_v$ recovers the unused ones.
\end{proof}

\paragraph{Orbit sizes.}
For each $r$ choose $a_r(v)$ of the $c_r$ blocks and a nonzero
vector in each chosen block. Theorem~\ref{thm:six-orbits} shows
that these choices give precisely the vectors in the orbit, so
\[
 |\Aut_{\mathrm{gr},k}(A)\cdot v|
 =\prod_{r:c_r>0}\binom{c_r}{a_r(v)}(2^h-1)^{a_r(v)} .
\]
For $Z_1^2\times Z_2$ with $m=3$, write $F_1=1+2z$ and
$F_2=1+2z+3z^2$. The six orbits account for all $2^6$ vectors.
The two rows of height two are distinguished by either polynomial.

\begin{center}
\renewcommand{\arraystretch}{1.1}
\begin{tabular*}{.88\linewidth}{@{\extracolsep{\fill}}ccllr@{}}
\hline
$(a_1,a_2)$ & $L(v)$ & $D_v(t)$ & $\mathcal P_v(z)$ & Orbit size\\
\hline
$(0,0)$ & 0 & $1$ & $F_1^2 F_2$ & 1\\
$(1,0)$ & 1 & $1+t$ & $zF_1F_2$ & 6\\
$(2,0)$ & 2 & $(1+t)^2$ & $z^2F_2$ & 9\\
$(0,1)$ & 2 & $1+t^2$ & $2z^2F_1^2$ & 3\\
$(1,1)$ & 3 & $(1+t)(1+t^2)$ & $2z^3F_1$ & 18\\
$(2,1)$ & 4 & $(1+t)^2(1+t^2)$ & $2z^4$ & 27\\
\hline
\end{tabular*}
\end{center}

\newpage
\pdfbookmark[2]{Inverting the decomposition polynomial and characterizing the section}{hbSixLifts}
\begin{proof}[Alternative inversion in Proposition~\ref{prop:six-decompositions}]
Since $D_v(0)=1$, logarithmic differentiation of the product
in $\Z[[t]]$ gives
\[
 \frac{tD_v'(t)}{D_v(t)}
 =\sum_{r\ge1}r a_r(v)\frac{t^r}{1+t^r}
 =\sum_{r\ge1}r a_r(v)\sum_{q\ge1}(-1)^{q-1}t^{rq}.
\]
Thus for $j\ge1$ we have
\[
 \boxed{\displaystyle
 e_j:=[t^j]\frac{tD_v'(t)}{D_v(t)}
     =\sum_{r\mid j}(-1)^{j/r-1}r a_r(v).}
\]
The term for $r=j$ is $j a_j(v)$. Subtracting the terms for proper
divisors and dividing by $j$ in the integers recovers $a_j(v)$
successively, without removing factors. It suffices to go up to
$\deg D_v$, with all counts zero if $D_v=1$. Theorem~\ref{thm:six-orbits}
now gives completeness. For instance $a_1=e_1$ and
$a_2=(e_2+e_1)/2$. The two height-two rows above give
$(e_1,e_2)=(2,-2)$ and $(0,2)$ respectively. The distinction
would be lost over $\F_2$, where $(1+t)^2=1+t^2$.
\end{proof}

\begin{prop}[Characterization of the section]\label{prop:six-section}
For each $g\in\im\rho$ in Proposition~\ref{prop:six-action},
$S(g)$ is the unique graded $k$-algebra automorphism $f$ of $A$
with $\rho(f)=g$ such that
\[
 f(\gamma_s(v))=\gamma_s(gv)\qquad(v\in A_1,\ s\ge0).
\]
In particular the section is independent of the numbering within each block.
\end{prop}
\begin{proof}
Write $g=(T,\sigma)$ and let $(u_i)_i$ be the marked coordinates
of $v$. Let $u_i^{(i,p)}$ denote the tensor with $u_i$ in position
$p$ of block $i$ and units elsewhere. By the addition rule and
the restriction formula in Theorem~\ref{thm:six-invariant-algebra},
\[
 \sum_{s\ge0}\Phi(\gamma_s(v))z^s
   =\prod_i\prod_{p=1}^{n_i}(1+z\,u_i^{(i,p)}).
\]
Applying $D_TP_\sigma$ gives the product for $gv$, since block $j$
now carries $T_j u_{\sigma^{-1}(j)}$. Comparing coefficients proves
the required identity for $S(g)$. Products of the $\gamma_s(v)$
span $A$ by the orbit basis of Theorem~\ref{thm:six-invariant-algebra},
so their prescribed images determine $f$. Also, two position
permutations inducing $\sigma$ differ by an element of $G$, which
acts trivially on the invariant algebra.
\end{proof}

\begin{prop}[The kernel for one block with $h=n=2$]\label{prop:six-kernel}
In the example preceding Proposition~\ref{prop:six-decompositions},
\[
 \ker\rho\cong\operatorname{Stab}_{\GL(A_2)}(p)\cong S_4,
 \qquad |\Aut_{\mathrm{gr},k}(A)|=144 .
\]
\end{prop}
\begin{proof}
Let $x,y$ be the weight-one sums for $a,b$. Fixing $A_1$ pointwise
forces $p=xy$ to be fixed. Conversely, since $x^2=y^2=0$ and
$A_2A_{>0}=0$, every invertible linear map of $A_2$ fixing $p$
extends to an algebra automorphism by the identity on $k\oplus A_1$.
There are $8-2$ choices for the image of $a\otimes a$ outside $kp$,
then $8-4$ for the image of $b\otimes b$ outside the resulting plane.

The stabilizer acts on the four forms $\ell\in A_2^*$ with $\ell(p)=1$
by $f\cdot\ell=\ell\circ f^{-1}$. These forms span $A_2^*$ since
their differences span the annihilator of $p$. The action is faithful,
so the stabilizer of order $6\cdot4=24$ is isomorphic to $S_4$.
By Proposition~\ref{prop:six-action}, $\im\rho=\GL_2(\F_2)$ in
the chosen basis, giving $24\cdot6=144$ automorphisms.
\end{proof}

\clearpage
\section{Kernels of graded automorphisms}\label{app:kernel}

Proposition~\ref{prop:six-action} describes the action on weight one.
We determine when this action is faithful, then study the kernel
for a single block by successively truncating the algebra.

\begin{theorem}[Faithfulness on weight one]\label{thm:six-faithfulness}
Under the hypotheses of Proposition~\ref{prop:six-action}, the restriction
$\rho:\Aut_{\mathrm{gr},k}(A)\to\GL(A_1)$ satisfies
\[
 \boxed{\quad \ker\rho=\{1\}
 \quad\Longleftrightarrow\quad n_1=\cdots=n_b=1 .\quad}
\]
Every block of size at least two supports a nonidentity involution
in $\ker\rho$ acting trivially on the other blocks.
\end{theorem}
\begin{proof}
By Theorem~\ref{thm:six-invariant-algebra} and the block decomposition
in Theorem~\ref{thm:six-reconstruction},
\[
 A\cong\bigotimes_{i=1}^b B(n_i),\qquad
 B(n)=(R^{\otimes n})^{S_n},\qquad R=k\oplus W,\quad W^2=0 .
\]
If all $n_i=1$, each factor is generated by its weight-one space
as a unital $k$-algebra. Then $A$ is generated by $A_1$, proving
injectivity.

\emph{Multiplication in a block.}
Fix a block of size $n\ge2$ and a basis $u_1,\ldots,u_h$ of $W$.
For $\alpha=(\alpha_1,\ldots,\alpha_h)$ with nonnegative entries
and $|\alpha|=\sum_\ell\alpha_\ell\le n$, let $B_\alpha$ be the sum
of the distinct words with $\alpha_\ell$ copies of $u_\ell$ and units
elsewhere. These sums form a basis. For $|\alpha|+|\beta|\le n$,
\[
 B_\alpha B_\beta
  =\left(\prod_{\ell=1}^h
       \binom{\alpha_\ell+\beta_\ell}{\alpha_\ell}\right)
    B_{\alpha+\beta}.
\]
Indeed the two words must occupy disjoint positions. For a fixed
output word one chooses which $\alpha_\ell$ occurrences of $u_\ell$
came from the first word. If the total weight exceeds $n$, every
product has an overlap and vanishes.

\emph{Generators from binary expansions.}
For $1\le\ell\le h$ and $s\ge0$ with $2^s\le n$ put
$X_{\ell,s}=B_{2^s\mathbf e_\ell}$, of weight $2^s$.
In $k=\F_2$, if $d=\sum_s d_s2^s$ with $d_s\in\{0,1\}$, then
\[
 (1+t)^d=\prod_{s:d_s=1}(1+t^{2^s}).
\]
Comparing coefficients of $t^{2^s}$ gives $\binom{d}{2^s}=d_s$ in $k$.
When $|\alpha|+2^s\le n$, the coefficient in $B_\alpha X_{\ell,s}$
is therefore the binary digit of $\alpha_\ell+2^s$ in position $s$.
It is one exactly when that digit of $\alpha_\ell$ was zero.
In particular $X_{\ell,s}^2=0$.

Every squarefree monomial of weight at most $n$ consequently gives
one basis vector $B_\alpha$, and binary expansion gives each
$B_\alpha$ exactly once. Hence the defining ideal in the commutative
polynomial ring on these generators is generated by their squares
and the monomials of weight greater than $n$. Indeed the remaining
monomials map bijectively to the basis just described.

\emph{An involution.}
Since $h=m-1\ge2$, we may fix every generator except $X_{1,1}$ and set
\[
 X_{1,1}\longmapsto X_{1,1}+X_{1,0}X_{2,0}.
\]
The substitution preserves weights, and the new image squares to
zero in characteristic two. Thus it respects the defining relations.
Its square is the identity, and $X_{1,0}X_{2,0}=B_{\mathbf e_1+\mathbf e_2}$
is nonzero. It fixes weight one pointwise. Tensoring with the identity
on every other factor gives the asserted element of $\ker\rho$.

By the restriction formula, $\gamma_2(X_{1,0})=X_{1,1}$ in this model.
Thus the involution moves a divided square while fixing its input.
For $h=n=2$ and $(u_1,u_2)=(a,b)$ it sends $a\otimes a$ to
$a\otimes a+p$, as in the example of Proposition~\ref{prop:six-kernel}.
\end{proof}

\newpage
\pdfbookmark[2]{A derivation on orbit sums and a reduced test for the section}{hbSixDerivation}
\begin{prop}[The involution on orbit sums]\label{prop:six-derivation}
In a block $B(n)$ with $n\ge2$, write $\alpha=(a,b,\ldots)$ and
abbreviate $B_{(r,s,0,\ldots,0)}$ to $B_{(r,s)}$. The involution
$F$ of Theorem~\ref{thm:six-faithfulness} satisfies
\[
 \boxed{\displaystyle
 F(B_\alpha)=
 \begin{cases}
 B_\alpha+B_{\alpha-\mathbf e_1+\mathbf e_2},
    &a\equiv2\pmod4,\quad b\equiv0\pmod2,\\
 B_\alpha,&\text{otherwise.}
 \end{cases}}
\]
\end{prop}
\begin{proof}[Independent construction by derivations]
Use the orbit multiplication formula of
Theorem~\ref{thm:six-faithfulness} with no bound on $|\alpha|$.
This defines an associative algebra since any finite product can
be computed in a block of sufficiently large size. The quotient by
the ideal of weights above $n$ is $B(n)$.

For $q=2,4$ put $L_q B_\alpha=B_{\alpha-q\mathbf e_1}$, with a
negative index giving zero. Each $L_q$ is a derivation. Indeed, for
first coordinates $a,c$ with $a+c\ge q$, comparing coefficients of
$t^a$ in $(1+t)^{a+c}=(1+t^q)(1+t)^{a+c-q}$ over $k=\F_2$ gives
\[
 \binom{a+c}{a}=\binom{a+c-q}{a-q}+\binom{a+c-q}{a}.
\]
This is the Leibniz rule in the first coordinate, with out-of-range
coefficients zero. The other coordinates contribute identical factors.
If $a+c<q$, both sides of the Leibniz rule vanish.

The derivation $\Delta=B_{(1,1)}L_2+B_{(3,1)}L_4$ preserves weight.
Thus it preserves the ideal of weights above $n$ and descends to $B(n)$,
although the individual $L_q$ need not. For $a=0$ it kills $B_\alpha$.
For $a\ge1$ the product formula gives
\[
 \Delta B_\alpha=(b+1)
 \left(\binom{a-1}{1}+\binom{a-1}{3}\right)
 B_{\alpha-\mathbf e_1+\mathbf e_2}.
\]
Since $(1+t)^4=1+t^4$ over $k$, the coefficients of $t$ and $t^3$
in $(1+t)^{a-1}$ depend only on $a-1$ modulo four. Their sum is one
exactly for $a\equiv2\pmod4$.

Every output term of $\Delta$ has odd second coordinate, so $\Delta^2=0$.
Two such terms multiply to zero since the binomial for the second
coordinate has even upper index and odd lower index. Thus
$F=\mathrm{id}+\Delta$ satisfies
\[
 F(x)F(y)=xy+x\Delta(y)+\Delta(x)y=F(xy),\qquad F^2=\mathrm{id} .
\]
It fixes weight one and adds $B_{(1,1)}$ to $X_{1,1}$. All other
generators are fixed, identifying it with the stated involution.
For instance, if $n\ge4$, it takes $B_{(2,2)}=B_{(2,0)}B_{(0,2)}$
to $B_{(2,2)}+B_{(1,3)}$.
\end{proof}

\begin{cor}[A reduced test for the section]\label{cor:six-reduced-test}
Let $g=\rho(f)$ for $f\in\Aut_{\mathrm{gr},k}(A)$. On the marked basis
$x_{i\ell}$ of Theorem~\ref{thm:six-invariant-algebra}, one has $f=S(g)$
if and only if
\[
 f(\gamma_{2^s}(x_{i\ell}))=\gamma_{2^s}(g x_{i\ell})
 \qquad(1\le\ell\le h,\quad 2\le2^s\le n_i)
\]
for each block $i$. These $h\sum_i\lfloor\log_2 n_i\rfloor$ tests are irredundant.
\end{cor}
\begin{proof}
Proposition~\ref{prop:six-section} gives necessity. By ordered restriction,
$\gamma_{2^s}(x_{i\ell})$ corresponds to $X_{\ell,s}$ in block $i$.
The tests therefore make $f$ and $S(g)$ agree on all generators above
weight one. They already agree on $A_1$, proving sufficiency.

Omit one test and send its generator to $X_{\ell,s}+X_{d,s}$ with
$d\ne\ell$ in the same block, fixing every other generator.
The presentation in Theorem~\ref{thm:six-faithfulness} makes this an
involution $J$ fixing $A_1$. Then $S(g)\circ J$ passes all the
remaining tests and fails the omitted one.
\end{proof}

\newpage
\pdfbookmark[2]{The kernel for a single block and the full group for h = n = 2}{hbSixBlockGroup}
\begin{prop}[Order of the kernel for one block]\label{prop:six-kernel-order}
For a single block $B=B(n)$ let
$\rho:\Aut_{\mathrm{gr},k}(B)\to\GL(B_1)$ be restriction.
For $2^s\le n$ put $m_s=\binom{h+2^s-1}{2^s}-h$. Then
\[
 \boxed{\displaystyle
 |\ker\rho|=
 \prod_{s=1}^{\lfloor\log_2 n\rfloor}
 \left(|\GL_h(\F_2)|\,2^{h m_s}\right).}
\]
\end{prop}
\begin{proof}
Write $B_+=\bigoplus_{j>0}B_j$. By the presentation in
Theorem~\ref{thm:six-faithfulness}, the classes of the generators
$X_{\ell,s}$ form a basis of $B_+/(B_+)^2$. In weight $d=2^s\le n$,
\[
 B_d=\bigoplus_{\ell=1}^h k X_{\ell,s}\ \oplus\ ((B_+)^2)_d .
\]
Indeed the other basis monomials of this weight have at least two
factors. The orbit basis gives $\dim_k B_d=\binom{h+d-1}{d}$ by
counting multiplicity vectors of total size $d$. Thus the subspace
of decomposable elements $((B_+)^2)_d$ has dimension $m_s$.

Every positive-weight monomial squares to zero, hence so does
every element of $B_+$ in characteristic two. Assigning to each generator
any element of the same weight therefore respects the square relations.
All monomials of weight above $n$ still vanish, so the assignment
defines a graded endomorphism.

Such an endomorphism is invertible exactly when it induces an
invertible matrix on the indecomposable quotient in each weight
$2^s\le n$. Necessity is immediate. For sufficiency, proceed in
increasing weights. Each decomposable correction to the image of
a generator is a polynomial in lower-weight generators, already in
the image by induction. Subtracting these corrections and inverting
the matrix puts all generators of the current weight in the image.
Surjectivity implies invertibility by finite dimensionality.

In the kernel, the weight-one generators are fixed. At each higher
level $s$ one independently chooses a matrix in $\GL_h(\F_2)$ and
one of $2^{m_s}$ corrections for each of the $h$ generators.
Multiplying gives the formula. When $n=1$ the product is empty.
When $h=n=2$ it gives $6\cdot2^2=24$, recovering
Proposition~\ref{prop:six-kernel}.
\end{proof}

\begin{cor}[The full group for $h=n=2$]\label{cor:six-full-group}
For the single block of Proposition~\ref{prop:six-kernel},
\[
 \boxed{\displaystyle
 \Aut_{\mathrm{gr},k}(A)
 \cong\GL(A_1)\times\operatorname{Stab}_{\GL(A_2)}(p)
 \cong S_3\times S_4 .}
\]
Under this identification $\rho$ is projection onto the first factor.
\end{cor}
\begin{proof}
Write $x,y$ for the weight-one sums for $a,b$ and
$u=a\otimes a$, $w=b\otimes b$. A graded linear automorphism fixing
the unit is given by a pair $(U,L)$ on $A_1,A_2$. Since
$x^2=y^2=0$ and $xy=p$,
\[
 (Ux)(Uy)=(\det U)p=p
\]
for every $U\in\GL_2(\F_2)$. All squares in $A_1$ vanish and
$A_2A_{>0}=0$. Hence the sole remaining condition is $L(p)=p$,
independent of $U$. Composition is componentwise.
The first factor permutes the three nonzero vectors of $A_1$
faithfully and has order six. Proposition~\ref{prop:six-kernel}
identifies the second factor with $S_4$.
\end{proof}

\paragraph{The section in the direct product.}
The three vectors $\gamma_2(x)=u$, $\gamma_2(y)=w$ and
$\gamma_2(x+y)=u+w+p$ form a basis of $A_2$ with sum $p$.
Let $\eta(U)$ permute this basis as $U$ permutes $x,y,x+y$.
These permutations fix $p$. By Proposition~\ref{prop:six-section},
$S(U)=(U,\eta(U))$, so the image of the section preserving divided
powers is the graph of $\eta$. The section $U\mapsto(U,\mathrm{id})$
fails the divided-square test for every nonidentity $U$.

\newpage
\pdfbookmark[2]{Two proofs of the binary differentiation identity}{hbSixBinaryTests}
\begin{prop}[Differentiation in a binary generator]\label{prop:six-binary-partial}
In the unbounded orbit algebra of Proposition~\ref{prop:six-derivation},
put $L_{\ell,q}B_\alpha=B_{\alpha-q\mathbf e_\ell}$, with negative
indices giving zero. For $1\le\ell\le h$ and $d=2^s$, $s\ge0$, one has
\[
 \boxed{\displaystyle
 \frac{\partial}{\partial X_{\ell,s}}
    =L_{\ell,d}+X_{\ell,s}L_{\ell,2d}.}
\]
In particular the derivation of Proposition~\ref{prop:six-derivation}
is $\Delta=B_{(1,1)}\,\partial/\partial X_{1,1}$.
\end{prop}
\begin{proof}
Without the weight bound, the binary presentation in
Theorem~\ref{thm:six-faithfulness} has only the relations
$X_{\ell,s}^2=0$. Formal differentiation respects these relations
in characteristic two. On the squarefree monomial for $B_\alpha$,
it removes $X_{\ell,s}$ if present and gives zero otherwise.

Write $a=\alpha_\ell$. For $a<d$ both sides vanish. For $a\ge d$
the right side on $B_\alpha$ is
\[
 \left(1+\binom{a-d}{d}\right)B_{\alpha-d\mathbf e_\ell}.
\]
Indeed the second term is zero for $a<2d$, and otherwise its
coefficient follows from orbit multiplication. The binomial is
the digit of $a-d$ in position $s$, counting from zero. Subtracting
$d$ toggles that digit, so the coefficient in parentheses is the
digit of $a$ in position $s$. This is precisely the test for the
presence of $X_{\ell,s}$.

Now $B_{(1,1)}X_{1,1}=B_{(3,1)}$, giving the asserted formula for
$\Delta$. The composite preserves weight and hence descends
to $B(n)$. On a monomial it replaces $X_{1,1}$ by $X_{1,0}X_{2,0}$
provided the former is present and the latter two are absent.
For $\alpha=(a,b,\ldots)$ this occurs precisely when
\mbox{$a\equiv2\pmod4$} and $b$ is even, recovering the orbit formula.
\end{proof}

\begin{proof}[Independent proof by complementary projections]
Work in the unbounded algebra. Fix $X=X_{\ell,s}$ and $L=L_{\ell,d}$
with $d=2^s$. Let $C$ be the subalgebra spanned by the squarefree
monomials omitting $X$. Separating the monomials that contain $X$
gives a unique expression
\[
 f=u+Xv,\qquad u,v\in C,\qquad \frac{\partial f}{\partial X}=v .
\]
Write $XL$ for lowering followed by multiplication by $X$.
We claim that $XL$ projects onto $XC$ along $C$. First, $L(Xv)=v$
because adjoining the missing binary digit adds exactly $d$ to
the $\ell$th multiplicity. Second, $L(C)\subseteq XC$. Indeed, if
the digit in position $s$ is absent, subtraction of $d$ either
gives a negative index or borrows from a higher position and sets
that digit to one. Hence $XL(u)=0$ by $X^2=0$.

Thus $XL(f)=Xv$ and $(1+XL)(f)=u$ in characteristic two. In
particular $L(f)=L(u)+v$ with $L(u)\in XC$, so
\[
 \frac{\partial f}{\partial X}=(1+XL)L(f)
       =(L+XL^2)(f).
\]
Since two successive lowerings give $L^2=L_{\ell,2d}$, this proves
the identity. For $X=X_{1,1}$ multiplication by $B_{(1,1)}$
gives $\Delta$, as $B_{(1,1)}X=B_{(3,1)}$.
\end{proof}

The weight bound matters here. For instance, in $B(2)$ one has
$B_{(2,0)}B_{(0,1)}=0$. Applying the lowering rule for $L_{1,2}$
directly to the truncated basis would give $B_{(0,1)}$ on the
right of the Leibniz rule and zero on the left.

\newpage
\pdfbookmark[2]{Prescribed tests and exact failure sets}{hbSixExactFailures}
\begin{cor}[Counting lifts with prescribed tests]\label{cor:six-partial-tests}
In a single block $B(n)$ fix $g\in\GL(B_1)$. For each
$1\le s\le r=\lfloor\log_2 n\rfloor$ omit any $q_s$ of the $h$
tests of weight $2^s$ in Corollary~\ref{cor:six-reduced-test}.
With $m_s=\binom{h+2^s-1}{2^s}-h$, the number of graded algebra
automorphisms lifting $g$ and passing every retained test is
\[
 \boxed{\displaystyle
 \prod_{s=1}^{r}|\GL_{q_s}(k)|\,2^{q_s(m_s+h-q_s)}},
 \qquad |\GL_0(k)|=1 .
\]
\end{cor}
\begin{proof}
Replacing $f$ by $S(g)^{-1}f$ identifies these lifts with elements
of $\ker\rho$ fixing the tested generators. In weight $2^s$ let
$Q_s$ be the space of
indecomposables and $H_s\subseteq Q_s$ the span of the $h-q_s$
tested generator classes. The images of the other $q_s$ generators
must project to
an ordered basis of $Q_s/H_s$, giving $|\GL_{q_s}(k)|$ choices.
Each basis vector has $2^{h-q_s}$ lifts to $Q_s$, each of which
admits $2^{m_s}$ decomposable corrections. By the proof of
Proposition~\ref{prop:six-kernel-order} these choices are independent
and sufficient at every level. Multiplication gives the formula.
\end{proof}

Keeping every test gives the unique lift $S(g)$, while omitting
all of them recovers the order in Proposition~\ref{prop:six-kernel-order}.
Omitting just one test at level $s$ leaves $2^{m_s+h-1}$ lifts,
including $S(g)$. For $h=2$ and $n=4$ this gives three additional
lifts for a missing weight-two test and fifteen for a missing
weight-four test.

Omitting a test allows either outcome. To count lifts with
specified failures, we now require each omitted test to fail.

\begin{cor}[Exact failure sets]\label{cor:six-exact-failures}
With $g$ and $r$ as in Corollary~\ref{cor:six-partial-tests},
fix for each $s$ a subset $F_s\subseteq\{1,\ldots,h\}$ of
cardinality $a_s$. Put
\[
 N_s(q)=|\GL_q(k)|\,2^{q(m_s+h-q)},\qquad
 P_s(a)=\sum_{q=0}^{a}(-1)^{a-q}\binom aq N_s(q).
\]
The number of lifts of $g$ failing exactly the tests indexed by
$F_s$ at every level $s$ is $\prod_{s=1}^r P_s(a_s)$.
If $\nu(f)$ counts the failed tests of $f$, then
\[
 \boxed{\displaystyle
 \sum_{\rho(f)=g}t^{\nu(f)}
   =\prod_{s=1}^r\left(\sum_{a=0}^h\binom ha P_s(a)t^a\right).}
\]
\end{cor}
\begin{proof}
For each tuple $J_s\subseteq F_s$, the number of lifts with all
failures at each level $s$ confined to $J_s$ is
$\prod_s N_s(|J_s|)$ by Corollary~\ref{cor:six-partial-tests}.
Sum these counts over all such tuples with sign
$(-1)^{\sum_s(a_s-|J_s|)}$. A lift with a failure outside some
$F_s$ never occurs. If it passes even one test in some $F_s$,
toggling that index in $J_s$ pairs terms of opposite sign.
Each lift with precisely the prescribed failures occurs once.
Factoring the sum gives the first assertion. There are
$\binom ha$ possible failure sets of size $a$ at each level,
which gives the polynomial.
\end{proof}

\newpage
\pdfbookmark[2]{An independent generating-function proof by counting successful tests}{hbSixSuccessfulTests}
\begin{proof}[Independent generating-function proof of Corollary~\ref{cor:six-exact-failures}]
Fix $g$ and let $[h]=\{1,\ldots,h\}$. For a lift $f$ of $g$
write $\epsilon_{s,\ell}(f)=1$ if test $\ell$ at level $s$ passes
and $0$ otherwise. Introduce a variable $t_{s,\ell}$ for each test.
In the polynomial ring over $\Z$ form
\[
 \mathcal P_g(\mathbf t)=
 \sum_{\rho(f)=g}\prod_{s=1}^r\prod_{\ell=1}^h
 \bigl(t_{s,\ell}+(1-t_{s,\ell})\epsilon_{s,\ell}(f)\bigr).
\]
Each successful test contributes one and each failed test contributes
its own variable. Thus every lift contributes the squarefree monomial
recording its exact failure set.

Expand the product, choosing the term containing $\epsilon_{s,\ell}$
for $\ell$ in a subset $J_s\subseteq[h]$ at each level.
Summing the resulting product of indicators over $f$ counts
the lifts passing at least those tests. To see the count directly,
compose on the left with $S(g)^{-1}$. In weight $2^s$ this fixes
$|J_s|$ generator columns, since $S(g)$ respects divided powers.
Put $q=h-|J_s|$. After choosing $i$ additional columns modulo
decomposables, the next one must avoid a span of dimension $h-q+i$
in the $h$-dimensional quotient. Each of the $q$ new columns
admits $2^{m_s}$ lifts. This gives
\[
 2^{qm_s}\prod_{i=0}^{q-1}(2^h-2^{h-q+i})
    =2^{q(m_s+h-q)}|\GL_q(k)|=N_s(q)
\]
choices. The choices at different weights are independent by
Proposition~\ref{prop:six-kernel-order}. Hence
\[
 \mathcal P_g(\mathbf t)=
 \prod_{s=1}^r\left(
  \sum_{J\subseteq[h]}N_s(h-|J|)
  \prod_{\ell\in J}(1-t_{s,\ell})
  \prod_{\ell\notin J}t_{s,\ell}\right).
\]
For the monomial $\prod_{\ell\in F_s}t_{s,\ell}$ in the $s$th
factor we must have $[h]\setminus J\subseteq F_s$.
If $|[h]\setminus J|=q$ there are $\binom{a_s}{q}$ such choices.
The remaining $a_s-q$ variables must come from the negative
terms in $1-t_{s,\ell}$, so each choice contributes
$(-1)^{a_s-q}N_s(q)$. The coefficient is therefore $P_s(a_s)$.
Multiplying these coefficients gives the exact count.

Setting all variables equal to $t$ and grouping by $j=|J|$
gives a second expression for the same polynomial,
\[
 \boxed{\displaystyle
 \sum_{\rho(f)=g}t^{\nu(f)}
  =\prod_{s=1}^r\left(
    \sum_{j=0}^h\binom hj (1-t)^j t^{h-j}N_s(h-j)\right).}
\]
Grouping instead by the sizes of the failure sets gives the
formula in the corollary. When $n=1$ the empty product is one.
\end{proof}

For $h=2,n=4$ we have $m_1=1$, $m_2=3$. The values of
$P_s(0),P_s(1),P_s(2)$ are $(1,3,17)$ and $(1,15,353)$,
respectively. Thus for each fixed $g$ the polynomial is
\[
 (1+6t+17t^2)(1+30t+353t^2)
 =1+36t+550t^2+2628t^3+6001t^4.
\]
At $t=0$ we recover the unique compatible lift and at $t=1$
all $9216$ lifts.

\newpage
\pdfbookmark[2]{Truncation and the action on decomposable elements}{hbSixTruncationSections}
\begin{prop}[Truncation of a single block]\label{prop:six-truncation}
Put $B=B(n)$ and let $K_n$ be the group of graded $k$-algebra
automorphisms of $B$ fixing weight one pointwise. For $n\ge2$ truncation gives
a split surjection $\pi_n:K_n\to K_{n-1}$. It is an isomorphism
unless $n=2^s$. In that case put
$D=((B_+)^2)_n$ and $E=\langle X_{\ell,s}:1\le\ell\le h\rangle$.
Restriction to $B_n=D\oplus E$ identifies
\[
 \ker\pi_n\cong
 \left\{\begin{pmatrix} I&C\\0&M\end{pmatrix}
  \ \middle|\ C\in\operatorname{Hom}_k(E,D),\ M\in\GL(E)\right\}.
\]
\end{prop}
\begin{proof}
The top weight $B_n$ is an invariant ideal and the orbit formula
gives $B/B_n\cong B(n-1)$. Lift each element of $K_{n-1}$ by its
formulas on generators of weight below $n$, fixing all generators
of weight $n$. The images square to zero and all relations above
weight $n$ still hold. Composition on lower generators involves
only weights below $n$, where the quotient is injective. Thus
lifting respects composition, identities and inverses, giving a
group section.

An element of $\ker\pi_n$ fixes each lower weight pointwise, hence
every product of positive weights summing to $n$. Conversely any
invertible map of the top weight fixing these products extends by
the identity below it, since the top weight annihilates $B_+$.
By the squarefree basis of Theorem~\ref{thm:six-faithfulness},
these products span the top weight except for the single generators
of weight $n$, which exist precisely at powers of two. This gives
the stated matrices.
\end{proof}

\begin{proof}[Second proof of Proposition~\ref{prop:six-kernel-order}]
At $n=2^s$ the orbit basis gives $\dim D=\binom{h+n-1}{n}-h=m_s$
and $\dim E=h$. Thus $|K_n|/|K_{n-1}|=2^{hm_s}|\GL_h(k)|$
at these steps and equals one elsewhere. Starting with $K_1=1$
gives the product formula.
\end{proof}

\emph{Interaction between weights.}
For $h=2,n=4$ write $x=X_{1,0}$, $y=X_{2,0}$, $u=X_{1,1}$,
$w=X_{2,1}$ and $z=X_{1,2}$. Let $F$ send $u$ to $u+xy$ and
$J$ send $z$ to $z+uw$, fixing all other generators. Then
\[
 (FJ)(z)=z+uw+xyw,\qquad (JF)(z)=z+uw .
\]
Here $F$ belongs to the lifted $K_3$ and $J$ to $\ker\pi_4$.
Since $xyw=B_{(1,3)}\ne0$, these two subgroups do not commute.

\paragraph{The action on top-weight products.}
For each $n\ge2$ write $B=B(n)$, $D=((B_+)^2)_n$ and
$B_n=D\oplus E$, where $E$ is spanned by the generators of
weight $n$ and is zero if there are none. Let $q:B\to B(n-1)$
be the quotient and $q_i$ its restriction to weight $i<n$.
For $g\in K_{n-1}$ put $g_i=q_i^{-1}gq_i$.
The section $\sigma_n$ of Proposition~\ref{prop:six-truncation}
is given on generators of weight $d=2^s$ by
\[
 \sigma_n(g)(X_{\ell,s})=
 \begin{cases}
  g_d(X_{\ell,s}),& d<n,\\
  X_{\ell,s},& d=n .
 \end{cases}
\]
The linear inverses $q_i^{-1}$ need not assemble to an algebra
map. The product of two distinct marked generators of weight one
vanishes in $B(1)$ but survives in $B(2)$.

Every lift of $g$ acts by $g_i$ in weight $i<n$, since $q_i$
is an isomorphism. Consequently all lifts have the same restriction
$R_n(g)$ to $D$, determined on spanning products by
\[
 R_n(g)(ab)=g_i(a)\,g_{n-i}(b)
 \qquad(a\in B_i,\ b\in B_{n-i},\ 0<i<n).
\]
The existence of $\sigma_n(g)$ ensures that this prescription
respects all relations among products. Restricting the section to
$D$ gives a representation $R_n:K_{n-1}\to\GL(D)$.
For example, the lift $F$ above fixes both generators of weight
four but sends the product $uw$ to $uw+xyw$.

\newpage
\pdfbookmark[2]{The semidirect product and its explicit action}{hbSixSemidirect}
\begin{theorem}[Structure of the kernel for a single block]\label{thm:six-semidirect}
For $n\ge2$ and $B_n=D\oplus E$ as above there is an isomorphism
\[
 \boxed{\displaystyle
 K_n\cong\operatorname{Hom}_k(E,D)\rtimes
             \bigl(\GL(E)\times K_{n-1}\bigr),\qquad
 (M,g)\cdot T=R_n(g)\,T M^{-1}.}
\]
The first factor is additive. In these coordinates $\pi_n$ is
projection to $K_{n-1}$ and $\sigma_n(g)$ corresponds to $(0,I,g)$.
The convention $\GL(0)=1$ includes the steps with $E=0$.
\end{theorem}
\begin{proof}
Use column vectors in the order $D\oplus E$. Let $f\in K_n$
and $g=\pi_n(f)$. The action of $f$ below weight $n$ is forced by
$g$. In weight $n$ the space $D$ is invariant and the induced map
on $B_n/D\cong E$ is invertible. Thus
\[
 f|_{B_n}=
 \begin{pmatrix} R_n(g)&C\\0&M\end{pmatrix},
 \qquad C\in\operatorname{Hom}_k(E,D),\quad M\in\GL(E).
\]
To realize all these matrices, first construct the diagonal action.
Proposition~\ref{prop:six-truncation} allows any $M$ on $E$ fixing
$D$ and all lower weights. This automorphism commutes with
$\sigma_n(g)$. Their product $L(M,g)$ acts on the top weight by
$\operatorname{diag}(R_n(g),M)$ and lifts $g$. The rule
$(M,g)\mapsto L(M,g)$ embeds the direct product, since the lower
weights recover $g$ and $B_n/D$ recovers $M$.

For $T:E\to D$ let $U_T$ be the element of $\ker\pi_n$ acting by
$(d,e)\mapsto(d+Te,e)$ on $D\oplus E$. We have
$U_TU_{T'}=U_{T+T'}$ and
\[
 \begin{pmatrix}R_n(g)&C\\0&M\end{pmatrix}
 =
 \begin{pmatrix}I&CM^{-1}\\0&I\end{pmatrix}
 \begin{pmatrix}R_n(g)&0\\0&M\end{pmatrix}.
\]
Hence every choice of $C,M,g$ occurs. The factorization
$f=U_T L(M,g)$ is unique, with $T=CM^{-1}$. In particular the
additive coordinate is obtained from the upper-right entry by
right multiplication by $M^{-1}$. Conjugation gives
\[
 L(M,g)U_T L(M,g)^{-1}=U_{R_n(g)T M^{-1}},
\]
as both sides fix the lower weights and agree on the top weight.
Consequently the group law is
\[
 (T,M,g)(T',M',g')=
 \bigl(T+R_n(g)T'M^{-1},\,MM',\,gg'\bigr).
 \qedhere
\]
\end{proof}

\emph{Choice of complement.}
Every other complement of $D$ is the graph of a unique map
$A:E\to D$. The section fixing that graph pointwise is
$g\mapsto U_A\sigma_n(g)U_A^{-1}$, since $U_A$ carries $E$ onto
the graph and acts trivially below weight $n$.

\emph{The commutator in weight four.}
Return to the example with $h=2$ and $n=4$. Here
$D=\langle xyu,xyw,uw\rangle$ and $E=\langle z,X_{2,2}\rangle$.
Propositions~\ref{prop:six-truncation} and~\ref{prop:six-kernel}
give $K_3\cong K_2\cong S_4$. Substitution in
Theorem~\ref{thm:six-semidirect} yields
\[
 K_4\cong (\F_2)^6\rtimes(S_3\times S_4),
 \qquad |K_4|=2^6\cdot6\cdot24=9216 .
\]
In these coordinates $F=L(I,g)$ for $g=\pi_4(F)$ and $J=U_T$ with $T(z)=uw$ and
$T(X_{2,2})=0$. Hence $FJF^{-1}J^{-1}=U_{R_4(g)T-T}$.
It sends $z$ to $z+B_{(1,3)}$ and fixes every other generator.

\newpage
\pdfbookmark[2]{The intrinsic split exact sequence and the choice of a splitting}{hbSixIntrinsic}
\begin{cor}[The intrinsic split exact sequence]\label{cor:six-intrinsic}
Let $n\ge2$, $B=B(n)$, $D=((B_+)^2)_n$ and $Q=B_n/D$. Write
$\iota:D\hookrightarrow B_n$ and $p:B_n\to Q$ for the inclusion and
quotient. There is a canonical exact sequence
\[
 \boxed{\displaystyle
 1\longrightarrow\operatorname{Hom}_k(Q,D)
   \xrightarrow{\ U\ }K_n
   \xrightarrow{\ \Theta\ }\GL(Q)\times K_{n-1}
   \longrightarrow1 .}
\]
Here $\Theta(f)=(\bar f,\pi_n(f))$ with $\bar f$ induced on $Q$.
The map $U$ sends $T$ to the automorphism acting by
$I+\iota Tp$ on $B_n$ and by the identity below weight $n$.
Any linear section of $p$ gives a group splitting. The action of
the quotient on the additive kernel is independent of that choice
and is given by
\[
 (M,g)\cdot T=R_n(g)T M^{-1}.
\]
\end{cor}
\begin{proof}
Both $B_n$ and $D$ are preserved by graded automorphisms, so
$\Theta$ is a well-defined homomorphism. For $T:Q\to D$ the map
$U_T=U(T)$ fixes $D$ pointwise. This subspace contains
all products of positive weights adding to $n$. As $B_nB_+=0$,
this suffices for multiplicativity. Since $p\circ\iota=0$,
$U_TU_{T'}=U_{T+T'}$ and $U_{-T}$ is the inverse of $U_T$.
The resulting homomorphism $U$ is injective because $p$ is onto
and $\iota$ is injective.

If $\Theta(f)=(I,1)$, then $f$ fixes all lower weights and hence
$D$ pointwise. Since $\bar f=I$, the map $(f-I)|_{B_n}$ takes
values in $D$ and vanishes on $D$. It factors uniquely as $\iota Tp$.
Conversely every $U_T$ belongs to $\ker\Theta$, proving exactness
at $K_n$.

Choose $j:Q\to B_n$ with $pj=I$. Define $L_j(M,g)$ to act as $g_i$
in weight $i<n$ and by
\[
 \iota(d)+j(v)\longmapsto \iota(R_n(g)d)+j(Mv)
 \qquad(d\in D,\ v\in Q)
\]
on $B_n$. Here $g_i$ is the action of $g$ transported through
the weight-$i$ quotient isomorphism. Products of total weight
below $n$ are preserved because $g$ is multiplicative. Products
of two positive weights summing to $n$ are preserved by the
defining formula for $R_n$, and products above $n$ vanish.
Linearity takes care of multiplication by scalars in weight $n$.
Since $R_n$ is a representation, $L_j$ respects composition and
identities, hence also inverses. Thus $L_j$ is a group
homomorphism with $\Theta L_j=\mathrm{id}$.

Finally any $f$ above $(M,g)$ satisfies $f\iota=\iota R_n(g)$ and
$pf^{-1}=M^{-1}p$ on the top weight. Therefore
\[
 (fU_Tf^{-1})|_{B_n}=I+\iota R_n(g)TM^{-1}p .
\]
Below weight $n$ the conjugate is the identity. This proves the
action formula directly, without choosing $j$.
\end{proof}

Every other linear section $j'$ has the form $j+\iota A$ for a
unique $A:Q\to D$, since $p(j'-j)=0$. Thus $j'=U_Aj$ and
$L_{j'}(M,g)=U_A L_j(M,g)U_A^{-1}$. In the coordinates defined
by $j$, the group law of Theorem~\ref{thm:six-semidirect} gives the
new splitting explicitly as
\[
 (M,g)\longmapsto \bigl(A-R_n(g)AM^{-1},M,g\bigr).
\]
Identifying $Q$ with $E$ by the generator complement recovers
Theorem~\ref{thm:six-semidirect}.

\newpage
\pdfbookmark[2]{Faithfulness of the action on decomposable elements at powers of two}{hbSixFaithfulAction}
\begin{theorem}[Faithfulness at powers of two]\label{thm:six-faithful-action}
Let $h\ge2$, $n=2^s$ with $s\ge1$, and put
$D_n=((B(n)_+)^2)_n$, $Q_n=B(n)_n/D_n$. The representation
\[
 R_n:K_{n-1}\longrightarrow\GL(D_n)
\]
is faithful. Consequently the action of $\GL(Q_n)\times K_{n-1}$
on $\operatorname{Hom}_k(Q_n,D_n)$ in
Corollary~\ref{cor:six-intrinsic} is faithful.
\end{theorem}
\begin{proof}
We first prove injectivity of $R_n$ by induction on $s$.
For $n=2$ we have $K_1=1$. Suppose $n=2d$ with $d=2^{s-1}\ge2$.
In $B(2d)$ let $V$ be the span of the $h$ generators of weight $d$
and $A$ the subalgebra generated in weights strictly below $d$.
Write $A_j$ for its component of weight $j$.
Sorting squarefree monomials by the number of generators of
weight $d$ gives
\[
 D_{2d}= A_{2d}\ \oplus\ (V\otimes_k A_d)\
                    \oplus\ \bigwedge\nolimits^2 V .
\]
Indeed multiplication identifies the middle summand with the
monomials having one such generator. On $V\times V$ multiplication
is alternating and maps the basis wedges to the distinct products
of two generators. The three sets of basis monomials are disjoint
and exhaust the decomposables of weight $2d$.
Truncation identifies $A_d$ with $D_d$, and $A_d\ne0$ since one
can multiply two distinct generators of weight $d/2$.

Let $g\in K_{2d-1}$ satisfy $R_{2d}(g)=I$ and let $g_0\in K_{d-1}$
be its truncation. Use the lift $\sigma_{2d}(g)$ on $B(2d)$.
It preserves $A$ because the image of each lower generator still
has weight below $d$. Its truncation to $B(d)$ is a lift of $g_0$,
so the action on $A_d=D_d$ is $R_d(g_0)$. On $V$ it has the form
\[
 v\longmapsto Pv+c(v),\qquad P\in\GL(V),\quad c:V\to A_d,
\]
because $V$ maps isomorphically to the indecomposable quotient
in weight $d$. For $v\in V$, $a\in A_d$, project the equality
$\sigma_{2d}(g)(va)=va$ to $V\otimes A_d$. The term containing
$c(v)$ lies in $A_{2d}$, so
\[
 Pv\otimes R_d(g_0)a=v\otimes a .
\]
For nonzero $v,a$, equality of these simple tensors identifies the
factors up to reciprocal scalars. Since $k^\times=\{1\}$, we obtain
$P=I$ and $R_d(g_0)=I$. The induction hypothesis gives $g_0=1$.

For distinct basis vectors $v_i,v_j$ of $V$, project the equality
$\sigma_{2d}(g)(v_iv_j)=v_iv_j$ to the same summand. It gives
\[
 v_i\otimes c(v_j)+v_j\otimes c(v_i)=0 .
\]
Applying the two dual basis vectors in the first factor gives
$c(v_j)=c(v_i)=0$. Every index belongs to such a pair since $h\ge2$.
Thus $g$ fixes $V$ pointwise. It fixes the lower generators since
$g_0=1$, and there are no generator weights strictly between $d$
and $2d$. Hence $g=1$.

Finally, under $\operatorname{Hom}_k(Q_n,D_n)=D_n\otimes_k Q_n^*$,
the element $(M,g)\in\GL(Q_n)\times K_{n-1}$ acts by
$R_n(g)\otimes(M^{-1})^*$. Both factors are nonzero, since
there are generators of weight $n$ and products of two distinct
generators of weight $n/2$. The same simple-tensor argument gives
$R_n(g)=I$ and $M=I$ for an element in the kernel. Thus $g=1$ as well.
\end{proof}

If $n\ge2$ is not a power of two, $Q_n=0$ and the additive
factor is zero. At such a step truncation already identifies
$K_n$ with $K_{n-1}$ by Proposition~\ref{prop:six-truncation}.

\newpage
\pdfbookmark[2]{Recovering each generator from two products and a noninductive proof of faithfulness}{hbSixRecoverTwo}
\paragraph{Recovering a generator from two products.}
The preceding induction uses a direct sum of vector spaces. Its
projections need not commute with the action. We now recover the
image of each generator directly, using two products in $D_n$.

\begin{prop}[Reconstruction from two products]\label{prop:six-recover-two}
Let $h\ge2$, $n=2^s$ with $s\ge1$, and $k=\F_2$. For every
generator $v$ of weight $q$ with $2\le q<n$ there are two
squarefree monomials $m_1,m_2\in D_n$, independent of $g$, such
that $R_n(g)m_1$ and $R_n(g)m_2$ determine $g(v)$ for every
$g\in K_{n-1}$.
\end{prop}
\begin{proof}
Retain the generators of weights below $n$ and impose only the
square relations in the auxiliary algebra
\[
 P=k[X_{\ell,j}\mid 1\le\ell\le h,\ 0\le j<s]\big/(X_{\ell,j}^2),
 \qquad \operatorname{wt}(X_{\ell,j})=2^j .
\]
The squarefree basis of Theorem~\ref{thm:six-faithfulness} identifies
$P_i$ with $B(n-1)_i$ for $i<n$ and $P_n$ with $D_n$. Indeed
the only monomials of weight $n$ missing from $P$ are the single
generators of that weight. For $b\in P_n$ put
\[
 \operatorname{Ann}_q(b)=\ker\bigl(P_q\xrightarrow{\ \cdot b\ }P_{n+q}\bigr).
\]
It is essential to multiply in $P$. In $B(n)$ every such product
would vanish by truncation.

Choose a generator $w\ne v$ of weight $q$ and distinct generators
$x,y$ of weight $q/2$. Let $Z$ be the product of one generator in
each weight $2q,4q,\ldots,n/2$, with $Z=1$ for $q=n/2$.
Its weight is $n-2q$, so we may take
\[
 m_1=vwZ,\qquad m_2=vxyZ .
\]
For a monomial $m$, the space $\operatorname{Ann}_q(m)$ is spanned
by the monomials of weight $q$ sharing a variable with $m$. All
other basis monomials give distinct nonzero products with $m$.
No variable of $Z$ occurs in weight $q$, and either $v$ or $w$
alone exhausts that weight. Thus
$\operatorname{Ann}_q(m_1)=\langle v,w\rangle$. Since $vm_2=0$
and $wm_2\ne0$, intersecting with $\operatorname{Ann}_q(m_2)$ gives $kv$.

The generator images under $g$ lift uniquely in their respective
weights to $P$. Their squares vanish, so substitution gives an
endomorphism $\widetilde g$ of $P$. Lifting $g^{-1}$ in the same way
gives its inverse on every generator, since their weights are below
$n$. On $P_n$ the substitution is $R_n(g)$ by the formula on
products. Transporting the intersection by $\widetilde g$ gives
\[
 \boxed{\operatorname{Ann}_q(R_n(g)m_1)\cap
        \operatorname{Ann}_q(R_n(g)m_2)=k\,g(v).}
\]
This gives an explicit linear calculation. Put $b_i=R_n(g)m_i$.
In the squarefree bases form the matrix of
\[
 P_q\longrightarrow P_{n+q}\oplus P_{n+q},\qquad
 a\longmapsto(ab_1,ab_2).
\]
Its kernel is the line just computed. Row reduction recovers
$g(v)$ as the unique nonzero vector in that kernel.
\end{proof}

\begin{proof}[Noninductive proof of Theorem~\ref{thm:six-faithful-action}]
Proposition~\ref{prop:six-recover-two} recovers all generator images
above weight one, and $g$ fixes weight one. Thus $R_n(g)$ determines
$g$, also for $n=2$ when $K_1=1$. If $(M,g)$ acts trivially, then
$R_n(g)T=TM$ for all $T:Q_n\to D_n$. Each line of $D_n$
is the image of some $T$, since $\dim Q_n=h$. As $M$ is invertible,
$R_n(g)$ preserves each such line, hence fixes it pointwise over
$\F_2$. Thus $g=1$, and $TM=T$ for all $T$ implies $M=I$ since
$D_n\ne0$ and these maps separate points.
\end{proof}

\newpage
\pdfbookmark[2]{Shared products, the centralizer of the additive subgroup and the centre of the kernel}{hbSixKernelCentre}
\paragraph{Using the same products for several generators.}
For $n=2^s$ with $s\ge2$, one can choose a set $\mathcal M\subset D_n$
of monomials for which
\[
 K_{n-1}\longrightarrow\prod_{m\in\mathcal M}D_n,\qquad
 g\longmapsto\bigl(R_n(g)m\bigr)_{m\in\mathcal M}
 \quad\text{is injective,}\qquad
 |\mathcal M|\le
 \begin{cases}
  2s-1& h=2,\\
  h(s-1)& h\ge3 .
 \end{cases}
\]
To see this for $h=2$, write $v_j=X_{1,j}$, $w_j=X_{2,j}$ and
$Z_j=\prod_{j<a<s}v_a$. For each $1\le j<s$ take
\[
 v_jw_jZ_j,\qquad
 v_jv_{j-1}w_{j-1}Z_j,\qquad w_jv_{j-1}w_{j-1}Z_j .
\]
Pairing the first product with the second or third recovers the
images of $v_j$ or $w_j$, respectively, by
Proposition~\ref{prop:six-recover-two}. For $2\le j<s$ the second
product is the first at level $j-1$, since $Z_{j-1}=v_jZ_j$.
This leaves at most $3(s-1)-(s-2)=2s-1$ products.

For $h\ge3$, order the generators of each weight $q=2^j$,
$1\le j<s$, cyclically as $v_1,\ldots,v_h$. Use the same $Z$
as in Proposition~\ref{prop:six-recover-two} throughout that weight
and take the $h$ products $v_iv_{i+1}Z$, with indices modulo $h$.
The weight-$q$ annihilators of the two products adjacent to $v_i$
are $\langle v_{i-1},v_i\rangle$ and $\langle v_i,v_{i+1}\rangle$.
Their intersection is $kv_i$. Transporting it as before recovers
$g(v_i)$ for every $i$.

\emph{Five products in weight eight.}
For $h=2$, write $x,y$, $u,w$ and $z,z'$ for the generators in
weights $1,2,4$, respectively. In the seven-dimensional space $D_8$
we can use the five products
\[
 uwz,\qquad uxyz,\qquad wxyz,\qquad zz',\qquad uwz'.
\]
For $u,w$ use the first product with the second and third,
respectively. For $z,z'$ use the fourth with the first and fifth.
Thus these five images distinguish all $9216$ elements of $K_7$,
since truncation identifies $K_7$ with $K_4$.

For example, let $g$ send $u$ to $u+xy$ and fix the other
generators of $B(7)$. The first two images are $b_1=uwz+xywz$
and $b_2=uxyz$. For $a=\alpha u+\beta w+\gamma xy\in P_2$,
multiplication in $P$ gives
\[
 ab_1=(\alpha+\gamma)\,uwxyz,\qquad
 ab_2=\beta\,uwxyz .
\]
As $uwxyz\ne0$ in $P_{10}$, the two equations $ab_1=ab_2=0$
give $\gamma=\alpha$ and $\beta=0$. Their unique nonzero solution
is $u+xy$, including the decomposable correction.

\newpage
\begin{cor}[Centralizer and centre]\label{cor:six-kernel-centre}
Let $h\ge2$. For $n=2^s\ge2$ the additive subgroup
$U_n=\{U_T:T\in\operatorname{Hom}_k(Q_n,D_n)\}$ of
Corollary~\ref{cor:six-intrinsic} is self-centralizing in $K_n$.
For every $n\ge1$ the centre of $K_n$ is trivial.
\end{cor}
\begin{proof}
At a power of two, $U_n$ is abelian and the quotient $K_n/U_n$
acts faithfully on it by Theorem~\ref{thm:six-faithful-action}.
Thus $C_{K_n}(U_n)=U_n$. A central element must therefore be
$U_T$, with $TM^{-1}=T$ for every $M\in\GL(Q_n)$ by the action
formula. In a basis $e_1,\ldots,e_h$ of $Q_n$, fix $i$ and choose
$j\ne i$. Take $M^{-1}$ to send $e_j$ to $e_j+e_i$ and to fix the
other basis vectors. Evaluating at $e_j$ gives $T(e_i)=0$. Hence
$T=0$. At every other step $n>1$ truncation is an isomorphism by
Proposition~\ref{prop:six-truncation}. Since $K_1=1$, we obtain
\[
 \boxed{Z(K_n)=1\qquad(h\ge2,\ n\ge1).}\qedhere
\]
\end{proof}

\emph{Dependence on the linear section.}
At $n=2^s\ge2$ the splittings $L_j$ in
Corollary~\ref{cor:six-intrinsic} are conjugate under $U_n$.
They determine $j$ uniquely. Indeed, if
$j'=j+\iota A$ and $L_{j'}=L_j$, the change-of-section formula at
$(M,1)$ gives $A=AM^{-1}$ for every $M$. The same transvections
give $A=0$, hence $j'=j$.

\pdfbookmark[2]{A second proof of triviality of the centre}{hbSixCentreByTruncation}
\begin{proof}[Independent proof of the centre assertion in Corollary~\ref{cor:six-kernel-centre}]
We use only the truncation description of
Proposition~\ref{prop:six-truncation}. Induct on $n$, starting with
$K_1=1$. If $f\in Z(K_n)$, the surjectivity of $\pi_n$ implies
$\pi_n(f)\in Z(K_{n-1})$. Thus $\pi_n(f)=1$ by induction.
If $n$ is not a power of two, $\pi_n$ is an isomorphism and we are done.

At a power of two, write $B(n)_n=D_n\oplus E$ using the generator
complement. The top matrix of $f$ has the form
$\left(\begin{smallmatrix}I&C\\0&M\end{smallmatrix}\right)$.
Every $T:E\to D_n$ gives a shear in $\ker\pi_n$. Commuting $f$ with
these shears gives
\[
 \begin{pmatrix}I&C+T\\0&M\end{pmatrix}
 =
 \begin{pmatrix}I&C+TM\\0&M\end{pmatrix}.
\]
Thus $T=TM$ for all $T$. Two distinct generators of weight $n/2$
have nonzero product, so $D_n\ne0$ and these maps separate points
of $E$. Hence $M=I$. Commuting with
$\operatorname{diag}(I,A)$ gives $CA=C$ for every $A\in\GL(E)$.
Since $\GL(E)$ acts transitively on the nonzero vectors, $C$ takes
one value $c$ on all of them. Two independent vectors and their
sum give $c=c+c$, so $c=0$. Thus $f$ fixes every weight.
\end{proof}

\clearpage
\section{Determining monomials, vectors and triples}\label{app:triples}

Theorem~\ref{thm:six-faithful-action} shows that the action
$R_n$ on $D_n$ detects $K_{n-1}$ at powers of two. How many
vectors suffice? In weight eight with two letters we classify
determining triples by flags and the reduced pairs by rank. We also
count by \hyperref[par:kernel-count]{kernels} and by
\hyperref[par:complementary-count]{excluding nontrivial symmetries},
and compute the orbit sizes by rank in
Corollaries~\ref{cor:rank-exclusion} and~\ref{cor:rank-orbits}.
Proposition~\ref{prop:flag-coordinates} gives coordinates for all
$22$ orbits. Corollary~\ref{cor:intrinsic-flags} describes them intrinsically
and reconstructs representatives. Finally we group triples by
their three-dimensional spans.

\paragraph{Which products determine the automorphism?}
Fix $h\ge2$, $n=2^s$ with $s\ge1$ and $k=\F_2$. A set
$\mathcal M\subseteq D_n$ is \emph{determining} if the map
\[
 K_{n-1}\longrightarrow\prod_{m\in\mathcal M}D_n,\qquad
 g\longmapsto (R_n(g)m)_{m\in\mathcal M}
\]
is injective. The tests are fixed in advance and each returns the
entire image of its specified input. Equivalently, the pointwise
stabilizer of $\mathcal M$ is trivial. Indeed $g$ and $g'$ give
the same images precisely when $(g')^{-1}g$ fixes all the inputs.
Write $M_{\rm mon}(h,n)$ for the
least size of a determining set of squarefree basis monomials and
$M_{\rm vec}(h,n)$ for the least size with arbitrary vectors allowed.
A sum of several distinct basis monomials counts as one vector
test. For $n=2$ both numbers are zero since $K_1=1$.

\begin{prop}[Monomial criterion]\label{prop:six-monomial-criterion}
A set $\mathcal M$ of basis monomials of $D_n$ is determining if and
only if for every generator $v$ of weight $2\le q<n$ and every
basis monomial $t\ne v$ of weight $q$, there is an $m\in\mathcal M$
which contains $v$ and shares no variable with $t$.
\end{prop}
\begin{proof}
A monomial $t\ne v$ of weight $q$ cannot contain $v$. Thus
$v\mapsto v+t$, fixing all other generators, defines a nonidentity
involution in $K_{n-1}$ by Theorem~\ref{thm:six-faithfulness}.
If the condition fails for $v,t$, then $t(m/v)=0$ whenever
$m\in\mathcal M$ contains $v$. The involution fixes every test.

Conversely, work in the auxiliary algebra $P$ of
Proposition~\ref{prop:six-recover-two}. The condition gives
\[
 \bigcap_{\substack{m\in\mathcal M\\v\mid m}}\operatorname{Ann}_q(m)=kv .
\]
Indeed each annihilator is spanned by the basis monomials sharing
a variable with $m$. Their intersection contains $v$ and excludes
every other basis monomial. Applying the lift $\widetilde g$ of
Proposition~\ref{prop:six-recover-two} therefore gives
\[
 \bigcap_{\substack{m\in\mathcal M\\v\mid m}}
    \operatorname{Ann}_q(R_n(g)m)=k\,g(v).
\]
The left side uses only the known inputs and their images. Its
unique nonzero vector recovers $g(v)$. This determines $g$ since
weight one is fixed.
\end{proof}

\newpage
\pdfbookmark[2]{The sharp two-letter bound and the count of minimum families}{hbSixTwoLetterMinimum}
\begin{theorem}[Sharp two-letter bound and enumeration]\label{thm:six-two-letter-minimum}
Let $h=2$ and $n=2^s$ with $s\ge2$. Then
\[
 \boxed{\displaystyle M_{\rm mon}(2,2^s)=s+1.}
\]
For a fixed labelled set of generators the number of determining
sets of monomials of this minimum size is
\[
 \boxed{\displaystyle \prod_{j=2}^{s-1}(2^{j+1}-2).}
\]
The product is one for $s=2$.
\end{theorem}
\begin{proof}
Write $v_j=X_{1,j}$ and $w_j=X_{2,j}$. Call $j$ the level of these
two variables. A monomial in $D_n$ \emph{starts at $r$} if $r$
is its least occupied level. Every such monomial has the form
\[
 v_rw_r\prod_{a=r+1}^{s-1}u_a,\qquad
 u_a\in\{v_a,w_a\},\qquad 0\le r<s .
\]
Indeed the multiplicity at $r$ is positive and even by reduction
of the weight modulo $2^{r+1}$, so it is two. At each subsequent
level $a<s$ the remaining weight is $2^s-2^a$. Dividing by $2^a$
shows that the multiplicity at $a$ is odd, hence one. Removing this
variable leaves $2^s-2^{a+1}$, proving the description at the next
level.

\emph{Lower bound.}
For each $1\le j<s$, apply Proposition~\ref{prop:six-monomial-criterion}
to $v_j$ and $t=v_{j-1}w_{j-1}$. A monomial containing $v_j$
but avoiding both variables at level $j-1$ must start at $j$.
This forces at least $s-1$ distinct monomials. Applying the same
criterion to $(v_1,w_1)$ and $(w_1,v_1)$ forces two more, both
starting at zero and taking different letters at level one.

\emph{Attainment.}
Take the $s-1$ monomials $A_j=v_jw_j\prod_{a=j+1}^{s-1}v_a$
for $1\le j<s$, together with
\[
 B=v_0w_0\prod_{a=1}^{s-1}v_a,\qquad
 C=v_0w_0\prod_{a=1}^{s-1}w_a .
\]
In $P$ the weight-$2^j$ annihilator of $A_j$ is
$\langle v_j,w_j\rangle$. Intersecting it with the annihilator
of $B$ gives $kv_j$, and using $C$ gives $kw_j$.
Transporting these intersections recovers all generator images.

\emph{Counting minimum sets.}
Equality forces one start at each positive level below $s$ and
two at zero. The latter are distinguished by their level-one letter.
For $2\le j<s$ exactly $j+1$ monomials have started below $j$.
Each takes one letter there, and both letters must occur by the
criterion for $(v_j,w_j)$ and $(w_j,v_j)$. Conversely this condition
suffices at every level. The monomial starting at $j$ gives the
plane above, and one earlier monomial of each kind cuts it to the
required lines. Thus there are $2^{j+1}-2$ choices independently at
level $j$, the two excluded choices being the constant ones.
The starting levels and the two different level-one letters already
distinguish the monomials, so each set is counted once.
\end{proof}

\begin{center}
\renewcommand{\arraystretch}{1.1}
\begin{tabular}{@{}c|rrrr@{}}
$n$ & $4$ & $8$ & $16$ & $32$\\ \hline
$M_{\rm mon}(2,n)$ & $3$ & $4$ & $5$ & $6$\\
Number of minimum sets & $1$ & $6$ & $84$ & $2520$
\end{tabular}
\end{center}

\newpage
\pdfbookmark[2]{A shorter determining set for three or more letters}{hbSixShorterGeneral}
\paragraph{Reusing the tests from the first positive level.}
In the earlier construction with $h\ge3$, the $h$ products at each
level recover the generator images at that level. By varying the
higher factors of the first $h$ products we can also use them to
distinguish the two generators in any pair at a higher level.

\begin{theorem}[A bound for three or more letters]\label{thm:six-shorter-general}
For $h\ge3$ and $s\ge2$,
\[
 \boxed{\displaystyle
 M_{\rm mon}(h,2^s)\le h+(s-2)\left\lceil\frac h2\right\rceil .}
\]
In particular $M_{\rm mon}(h,4)=h$. For $s\ge3$ the displayed bound
is strictly smaller than $h(s-1)$.
\end{theorem}
\begin{proof}
First take the $h$ products
\[
 B_i=X_{i,1}X_{i+1,1}\prod_{a=2}^{s-1}X_{i,a},
 \qquad 1\le i\le h ,
\]
where the first index is read cyclically. These have weight $2^s$.
In the algebra $P$ of Proposition~\ref{prop:six-recover-two} we have
\[
 \operatorname{Ann}_2(B_i)=\langle X_{i,1},X_{i+1,1}\rangle.
\]
Intersecting the planes for $B_{i-1}$ and $B_i$ recovers $kX_{i,1}$
since the two neighbors are distinct. The higher factors do not
affect this computation.

At each level $2\le j<s$, cover the indices by $\lceil h/2\rceil$
pairs. Pair consecutive indices and, if one is left over, pair it
with the first. For each pair $\{i,\ell\}$ use one more product
\[
 A_{i,\ell,j}=X_{i,j}X_{\ell,j}\prod_{a=j+1}^{s-1}X_{1,a}.
\]
Its weight is $2^{j+1}+(2^s-2^{j+1})=2^s$. At $q=2^j$ we have
$\operatorname{Ann}_q(A_{i,\ell,j})=\langle X_{i,j},X_{\ell,j}\rangle$.
Of these two variables $B_i$ contains only $X_{i,j}$, while
$B_\ell$ contains only $X_{\ell,j}$. Thus
\[
 \begin{aligned}
 \operatorname{Ann}_q(A_{i,\ell,j})\cap\operatorname{Ann}_q(B_i)
    &= kX_{i,j},\\
 \operatorname{Ann}_q(A_{i,\ell,j})\cap\operatorname{Ann}_q(B_\ell)
    &= kX_{\ell,j}.
 \end{aligned}
\]
Transporting these intersections as in
Proposition~\ref{prop:six-recover-two} gives both images from one
additional product. There are $s-2$ such levels, proving the bound.

For sharpness when $s=2$, each test of weight four contains at most
two variables of weight two. Every weight-two variable must occur
by Proposition~\ref{prop:six-monomial-criterion}. If one occurs
only once, it is the sole weight-two variable of that test, since
otherwise the criterion fails for it and its companion.
If $r$ variables occur only once, they occupy $r$ separate tests.
The remaining $h-r$ variables occur at least twice each outside
those tests, requiring at least $h-r$ further tests. This gives
the lower bound $h$.
\end{proof}

\emph{Example.}
For $h=4$ and $n=8$, put $u_i=X_{i,1}$ and $z_i=X_{i,2}$.
The six monomials
\[
 u_1u_2z_1,\quad u_2u_3z_2,\quad u_3u_4z_3,\quad
 u_4u_1z_4,\quad z_1z_2,\quad z_3z_4
\]
suffice. For instance the last product gives the plane
$\langle z_3,z_4\rangle$ and the third product singles out $kz_3$.

\newpage
\pdfbookmark[2]{Three vectors and four monomials in weight eight}{hbSixThreeVectors}
\paragraph{From five products to four monomials and three vectors.}
Return to $h=2$, $n=8$ and write $x,y$, $u,w$ and $z,z'$ for the
generators of weights $1,2,4$. The first product $uwz$ can be
dropped from the earlier list of five. Indeed the four monomials
\[
 uxyz,\qquad wxyz,\qquad zz',\qquad uwz'
\]
are determining. In weight two, $uwz'$ gives the plane
$\langle u,w\rangle$, and the first two products cut it to $ku$
and $kw$, respectively. In weight four, $zz'$ gives the plane
$\langle z,z'\rangle$, and $uxyz$ and $uwz'$ cut it to the two
coordinate lines. This is one of the six minimum sets of
Theorem~\ref{thm:six-two-letter-minimum}.

Allowing a sum of monomials as a single input changes the minimum.
The output of each test is still one vector in $D_8$.

\begin{theorem}[Three vectors in weight eight]\label{thm:six-three-vectors}
For $h=2$ one has
\[
 \boxed{M_{\rm vec}(2,8)=3,\qquad M_{\rm mon}(2,8)=4.}
\]
Put $a=uw$, $b=uxy$, $c=wxy$. A determining triple is
\[
                  zz',\qquad za+z'b,\qquad zc+z'a .
\]
\end{theorem}
\begin{proof}
The monomial assertion follows from
Theorem~\ref{thm:six-two-letter-minimum}. Put $V=\langle z,z'\rangle$
and $E=D_4=\langle a,b,c\rangle$, identified with its copy in
weight four. The four lower variables $x,y,u,w$ have total weight
six. Thus $EE=0$, and sorting the squarefree basis gives
\[
              D_8=kzz'\oplus(V\otimes E)
\]
via multiplication. For $g\in K_7$ let $g_0$ be its truncation
in $K_3$. On $E$ the action is $R=R_4(g_0)$, and on $V$ it has
the form $v\mapsto Lv+d(v)$, with $L\in\GL(V)$ and $d:V\to E$.
Since $EE=0$, the six-dimensional summand $V\otimes E$ is
invariant with action $L\otimes R$. On the quotient the action is
multiplication by $\det L=1$. Thus each vector stays in its
original coset of $V\otimes E$ and has at most $2^6=64$ possible
images. Two tests yield at most $64^2=4096$ ordered pairs, fewer
than the $9216$ elements of $K_7$.

Suppose now that $g$ fixes all three displayed vectors under $R_8$.
The $V\otimes E$ component of the image of $zz'$ gives
\[
 Lz\otimes d(z')+Lz'\otimes d(z)=0 .
\]
Independence of $Lz,Lz'$ implies $d=0$. Regard the last two
vectors as maps $F_1,F_2:V^*\to E$ by contraction in $V$. Thus
\[
 F_1(\lambda)=\lambda(z)a+\lambda(z')b,\qquad
 F_2(\lambda)=\lambda(z)c+\lambda(z')a .
\]
Both are injective. Under $L\otimes R$ a map $F$ becomes
$\lambda\mapsto R F(\lambda\circ L)$. Invariance therefore gives
$RF_iL^*=F_i$, where $L^*(\lambda)=\lambda\circ L$.

It follows that $R$ preserves the two image planes and hence fixes
$a$, the unique nonzero vector in their intersection. Since
$F_iL^*=R^{-1}F_i$, the map $L^*$ fixes the unique preimage of $a$
under each $F_i$. These preimages are the two dual basis vectors.
Thus $L=I$, and $R$ fixes both image planes pointwise. They span
$E$, so $R=I$. By Theorem~\ref{thm:six-faithful-action} at $n=4$
we get $g_0=1$. All generator images are now fixed, hence $g=1$.
This proves that the triple has trivial pointwise stabilizer.
\end{proof}

\newpage
\pdfbookmark[2]{Counting two-letter determining sets of every size}{hbSixAllSizes}
\paragraph{Counting monomial tests by cardinality.}
The last pair of generators gives another proof of
Theorem~\ref{thm:six-two-letter-minimum}. The same argument counts
all determining sets, including those larger than the minimum.

\begin{prop}[Generating polynomial for two letters]\label{prop:six-all-sizes}
For $h=2$ and $s\ge2$ let
\[
 \mathcal F_s(t)=\sum_{\mathcal M}t^{|\mathcal M|}\in\Z[t],
\]
where $\mathcal M$ runs over the determining subsets of the squarefree
monomial basis of $D_{2^s}$ with the generators labelled. Then
\[
 \boxed{\mathcal F_2(t)=t^3,\qquad
 \mathcal F_s(t)=t\bigl(\mathcal F_{s-1}(2t+t^2)
                      -2\mathcal F_{s-1}(t)\bigr)\quad(s\ge3).}
\]
\end{prop}
\begin{proof}
Put $d=2^{s-1}$, write $p,q$ for the generators of weight $d$,
and set $V=\langle p,q\rangle$, $E=D_d$. All generators below
weight $d$ together have weight $2(d-1)$. Hence $EE=0$, and the
squarefree basis gives
\[
 D_{2d}=k\,pq\oplus(V\otimes E),\qquad v\otimes u\longmapsto vu.
\]
Every element of $K_{2d-1}$ is specified by its truncation
$g_0\in K_{d-1}$ and the substitution $v\mapsto Lv+\delta(v)$
on $V$, with $L\in\GL(V)$ and $\delta\in\operatorname{Hom}_k(V,E)$.
These choices are independent by the triangular substitutions of
Theorem~\ref{thm:six-semidirect}, since there are no new generators
strictly between $d$ and $2d$. With $R=R_d(g_0)$ the action is
\[
 pq\longmapsto pq+Lp\otimes\delta(q)+Lq\otimes\delta(p),
 \qquad vu\longmapsto Lv\otimes Ru
 \quad(v\in V,\ u\in E).
\]
Here $\det L=1$ over $k=\F_2$.

Thus $pq$ is compulsory. Without it every shear with $L=I$ and
$g_0=1$ fixes all tests. Fixing $pq$ forces $\delta=0$ by independence
of $Lp,Lq$. Among the other tests both forms $pu$ and $qu$ must
occur, since a nonidentity transvection can fix either letter.
The set $\mathcal U$ of distinct factors $u$ left after removing
$p$ or $q$ must determine $g_0$, since any element fixing $\mathcal U$
lifts with $L=I$ and $\delta=0$. Conversely these conditions suffice.
Equality of nonzero simple tensors over $\F_2$ forces equality of
both factors. Thus fixing the tests forces $L=I$ and then $g_0=1$.

For $s=2$ the space $E$ has just one basis monomial and $K_1=1$,
so the three tests are necessary and sufficient. For $s\ge3$ each
determining set $\mathcal U$ is nonempty since $K_{d-1}$ contains
a transvection on the weight-two generators. If $|\mathcal U|=j$, each $u$ contributes $pu$, $qu$
or both. The polynomial for these choices is $(2t+t^2)^j$.
The two choices using only one letter throughout contribute $2t^j$.
Subtract these and multiply by $t$ for $pq$. Each resulting set
recovers its own $\mathcal U$, proving the recurrence.
\end{proof}

\emph{Independent proof of the minimum and its multiplicity.}
If the lowest term of $\mathcal F_{s-1}$ is $A_{s-1}t^s$, the
substitution $2t+t^2$ multiplies its coefficient by $2^s$ and
preserves its degree. Thus the lowest term of $\mathcal F_s$ is
$A_st^{s+1}$ with $A_s=(2^s-2)A_{s-1}>0$. Starting with $A_2=1$
we recover Theorem~\ref{thm:six-two-letter-minimum} independently
of the monomial criterion,
\[
 M_{\rm mon}(2,2^s)=s+1,\qquad A_s=\prod_{j=2}^{s-1}(2^{j+1}-2).
\]
For example, $\mathcal F_3(t)=6t^4+12t^5+6t^6+t^7$ counts all
$25$ determining sets of basis monomials in weight eight.

\newpage
\pdfbookmark[2]{Minimum sets in weight four and cycles on the letters}{hbSixCycles}
\begin{cor}[Cycles in weight four]\label{cor:six-cycles}
Let $h\ge3$ and put $u_i=X_{i,1}$. The minimum determining sets of
basis monomials in $D_4$ are exactly
\[
 \{u_i u_j:\{i,j\}\text{ is an edge of }\Gamma\},
\]
where $\Gamma$ is a simple graph on the $h$ labelled letters in which
every vertex has degree two. Thus the cycles have length at least
three and together cover all letters.
\end{cor}
\begin{proof}
Each $u_i$ must occur at least twice. If it occurs only in $u_i t$,
then $t$ is a weight-two monomial distinct from $u_i$. The substitution
$u_i\mapsto u_i+t$ fixing the other generators fixes this test since
$t^2=0$, and fixes all remaining tests. If $u_i$ is absent, any
other $u_j$ can serve as $t$. Both cases contradict determination.

By Theorem~\ref{thm:six-shorter-general} the minimum is $h$. Each
test contains at most two of the $u_i$. Equality therefore forces
two in every test and exactly two occurrences of every $u_i$.
The edges are distinct since the tests form a set. Conversely, at a
vertex $i$ with neighbours $j$ and $\ell$ the two annihilator planes
$\langle u_i,u_j\rangle$ and $\langle u_i,u_\ell\rangle$ meet in
$ku_i$. Transporting the intersections as in
Proposition~\ref{prop:six-recover-two} recovers the image of each $u_i$.
\end{proof}

For $h=3$ there is one triangle. For $h=4$ the three possible
four-cycles are the complements of the three perfect matchings.
At $h=6$ two disjoint triangles also give a minimum set.

\pdfbookmark[2]{Recovering the substitution from three images}{hbSixTripleRecovery}
\paragraph{Recovering the substitution in weight eight.}
Return to the notation of Theorem~\ref{thm:six-three-vectors}.
Put $e=zz'$, $U=V^*$ and $W=V\otimes E=\operatorname{Hom}_k(U,E)$,
so $D_8=ke\oplus W$. Write $\lambda_1,\lambda_2$ for the basis dual
to $z,z'$. The two maps $F_1,F_2$ have columns $(a,b)$ and $(c,a)$.

\begin{prop}[Reconstruction from the three images]\label{prop:six-triple-recovery}
Let $e+w_0,G_1,G_2$ be the respective images of $e,F_1,F_2$ under
$R_8(g)$. If $a'$ is the unique nonzero vector in
$\im G_1\cap\im G_2$, then
\[
 (L^*)^{-1}\lambda_i=G_i^{-1}(a'),\qquad
 RF_i=G_i(L^*)^{-1}\quad(i=1,2),
\]
where the inverses of $G_i$ are taken on their images.
These formulas and $w_0$ recover all generator images of $g$.
\end{prop}
\begin{proof}
Since $G_i=RF_iL^*$, the intersection is $kRa$ and
$F_i(\lambda_i)=a$. This gives the two columns of $(L^*)^{-1}$
and hence $L$. The two formulas for $RF_i$ give $Ra,Rb,Rc$.
For the first output,
$w_0=Lz\otimes d(z')+Lz'\otimes d(z)$. Contracting with the basis
dual to $Lz,Lz'$ therefore gives
\[
 d(z')=w_0\bigl((L^*)^{-1}\lambda_1\bigr),\qquad
 d(z)=w_0\bigl((L^*)^{-1}\lambda_2\bigr).
\]
Adding these corrections to $Lz'$ and $Lz$, respectively, recovers
$g$ on $V$.

For the lower generators put $p=xy$. Multiplication by $p$ identifies
$\langle u,w\rangle$ with $\langle b,c\rangle$. Find $\bar u,\bar w$
in the first plane from $p\bar u=Rb$, $p\bar w=Rc$. Writing
$g(u)=\bar u+\mu p$ and $g(w)=\bar w+\nu p$, we obtain
\[
 Ra=(\bar u+\mu p)(\bar w+\nu p)=a+\nu Rb+\mu Rc .
\]
Indeed $\bar u\bar w=a$ since the change of basis has determinant
one. Reading the coordinates of $Ra+a$ gives $\nu,\mu$ uniquely.
Finally $x,y$ are fixed.
\end{proof}

\newpage
\pdfbookmark[2]{The maximum orbit of a pair in weight eight}{hbSixPairOrbit}
\paragraph{How much can two vectors determine?}
The bound $64^2$ in Theorem~\ref{thm:six-three-vectors} uses only
the two cosets of $W$. To find the exact maximum and then classify
triples, we describe the action within these cosets. Retain
$D_8=ke\oplus W$ and $W=\operatorname{Hom}_k(U,E)$, and put
\[
 J=\langle b,c\rangle\subset E,\qquad
 P_J=\{R\in\GL(E):R(J)=J\},\qquad H=\GL(V)\times P_J .
\]

\begin{prop}[Sharp pair bound]\label{prop:six-pair-orbit}
The largest orbit of an ordered pair in $D_8$ under $K_7$ has size
$2304$. It is attained by $(e,za+z'b)$. Equivalently, every pair
has pointwise stabilizer of order at least four, and equality occurs.
\end{prop}
\begin{proof}
\emph{The action on the two cosets.}
The image of $K_3$ on $E$ is precisely $P_J$.
Indeed $J=xy\langle u,w\rangle$ is invariant. The lower substitution
in Proposition~\ref{prop:six-triple-recovery} has six choices of
basis $\bar u,\bar w$ and four choices of $(\mu,\nu)$, all giving
different $R$. These exhaust $P_J$ since its elements can act by
any of six basis changes on $J$ and send $a$ to any of four vectors
outside $J$.

Given any lower substitution, we can send $v\in V$ to $Lv+d(v)$
for arbitrary $L\in\GL(V)$ and $d\in\operatorname{Hom}_k(V,E)$ by
Theorem~\ref{thm:six-semidirect} in weight four. This specifies an
element of $K_7$ since truncation $K_7\to K_4$ is an isomorphism
in the absence of generators of weights five through seven. For fixed $L$ and $R$ the map
\[
 \operatorname{Hom}_k(V,E)\longrightarrow W,\qquad
 d\longmapsto\omega=Lz\otimes d(z')+Lz'\otimes d(z)
\]
is bijective because $Lz,Lz'$ form a basis. Thus we obtain exactly
the following transformations
\[
 \epsilon e+F\longmapsto
 \epsilon e+RFL^*+\epsilon\omega,
 \qquad \epsilon\in k,\quad F,\omega\in W,\quad (L,R)\in H.
\]
In particular $|H|=144$. The translations fix $W$ pointwise and
act freely and transitively on $e+W$.

\emph{Reduction of a pair.}
A pair in $W$ has orbit size at most $144$. Otherwise choose the
first entry outside $W$ as origin $o$. If the other entry also lies
outside $W$, add $o$ to it. For each fixed pattern of cosets this
change of variables is reversible and commutes with the action.
We obtain $o\in e+W$ and $F\in W$. For every possible image of $F$
the translation gives all $64$ images of $o$. Hence the orbit size
is $64\,|H F|$.

The $H$-orbits of maps $F:U\to E$ are as follows.
\begin{center}
\renewcommand{\arraystretch}{1.1}
\begin{tabular}{@{}clrrr@{}}
$\rk F$ & Position of $\im F$ & Images & Maps per image & $|H F|$\\ \hline
$0$ & Zero space                   & $1$ & $1$ & $1$\\
$1$ & Line in $J$                  & $3$ & $3$ & $9$\\
$1$ & Line outside $J$             & $4$ & $3$ & $12$\\
$2$ & Plane equal to $J$           & $1$ & $6$ & $6$\\
$2$ & Plane different from $J$     & $6$ & $6$ & $36$
\end{tabular}
\end{center}
Indeed $P_J$ is transitive on the subspaces in each row, by
extending bases of their intersections with $J$ to bases adapted
to both subspaces. For a fixed image, changes of basis in $U$
act transitively on the surjections onto it. A line admits three
such maps and a plane admits six. There are seven lines and seven
planes in $E$, and the last column sums to $64$.

It follows that a pair has maximum orbit precisely when it meets
$e+W$ and the reduced map has rank two with image different from
$J$. For example, $(e,za+z'b)$ gives the map $F_1$ with image
$\langle a,b\rangle$. Its orbit has $64\cdot36=2304$ elements.
The stabilizer assertion follows from $|K_7|=9216$.
\end{proof}

\newpage
\pdfbookmark[2]{Classification and enumeration of determining triples}{hbSixTripleFlags}
\paragraph{Which triples determine the automorphism?}
Keep $J=\langle b,c\rangle$ and $U=V^*$. A triple contained in $W$
cannot be determining because all translations fix it. Otherwise
choose any entry $o\in e+W$ as origin. Add $o$ to
each of the other entries lying in $e+W$, leaving entries of $W$
unchanged. Denote the two resulting maps $U\to E$ by $F,G$ and put
\[
 T:U\oplus U\longrightarrow E,\qquad T(\lambda,\eta)=F(\lambda)+G(\eta).
\]

\begin{theorem}[Classification and count of determining triples]\label{thm:six-triple-flags}
For $h=2$ a triple in $D_8$ meeting $e+W$ is determining if and
only if $T$ is onto and its flag $K=\ker T\subset S=T^{-1}(J)$
satisfies
\[
 \boxed{\text{There is no line }\ell\subset U
           \text{ with }K\subseteq\ell\oplus\ell\subseteq S.}
\]
The criterion is independent of the origin and the ordering.
There are exactly $139\,776$ unordered determining triples.
Of these, $59\,904$, $59\,904$ and $19\,968$ have respectively
one, two and three entries outside $W$.
\end{theorem}
\begin{proof}
\emph{Reduction to a flag.}
Write $o=e+F_0$. For each $(L,R)\in H$ exactly one translation
makes the action in Proposition~\ref{prop:six-pair-orbit} fix $o$,
namely $\omega=F_0+RF_0L^*$. By linearity, fixing the other
entries is then equivalent to fixing $F,G$. Writing
$A=L^*$, this says
\[
 R\,T(A\oplus A)=T .
\]
If $\im T$ lies in a plane $I\subset E$, choose $0\ne t\in I\cap J$
and a linear form $f$ with kernel $I$. Then $v\mapsto v+f(v)t$
is a nonidentity involution in $P_J$ fixing $I$ pointwise. Taking
$A=1$ gives a nontrivial stabilizer.

Suppose $T$ is onto. Then $K$ is a line and $S$ a hyperplane.
The equation determines $R$ uniquely for a given $A$. Such an
$R\in P_J$ exists precisely when $A\oplus A$ preserves $K$ and $S$.
Indeed preservation is necessary by the equation. Conversely use
$T$ to identify $(U\oplus U)/K$ with $E$ and take $R$ to be the
inverse of the induced map. It preserves $J$ since $S/K$ corresponds
to $J$.

\emph{The obstruction.}
If $A\ne1$ preserves the flag diagonally, it fixes both components
of the unique nonzero vector of $K$. At least one component is
nonzero. In a basis of $U$ starting with this component, $A$ adds
the first basis vector to the second. Hence
$\ker(A-1)=\im(A-1)=\ell$ for a line $\ell$. Thus
$K\subseteq\ell\oplus\ell$. The induced action on the
one-dimensional quotient by $S$ is trivial, so
$\ell\oplus\ell=\im((A\oplus A)-1)\subseteq S$.
Conversely these inclusions make the transvection fixing $\ell$
preserve the flag. This proves the criterion for every choice of
origin and ordering. For the triple of Theorem~\ref{thm:six-three-vectors},
$K$ is generated by $(\lambda_1,\lambda_2)$, which already excludes
every such $\ell$.

For comparison, take $e,zb+z'a,zb+z'c$. Here $T$ is onto, but
$K$ is generated by $(\lambda_1,\lambda_1)$ and both maps send
$\lambda_1$ to $b\in J$. The line $k\lambda_1$ gives the obstruction.

\emph{Enumeration.}
There are $15$ choices of $K$ and $7$ hyperplanes through each.
For each of the three lines $\ell$ the plane $\ell\oplus\ell$
contains three lines and lies in three hyperplanes. Distinct such
planes meet only in zero, so exactly $15\cdot7-3\cdot3\cdot3=78$
flags qualify. Each allows $|P_J|=24$ isomorphisms from the quotient
onto $E$ carrying $S/K$ to $J$. Each isomorphism specifies $T$
and hence an ordered pair $(F,G)$, giving $78\cdot24=1872$ pairs.

For a fixed pattern of $r\ge1$ entries outside $W$, take the first
such entry as origin. Its $64$ choices and the reduced pair recover
the ordered triple uniquely by reversing the additions. The entries
are distinct since no pair suffices. Thus the unordered count for
$r$ is $\binom{3}{r}64\cdot1872/3!$. Summing gives
\[
 \frac{(2^3-1)\cdot64\cdot1872}{3!}
 =59\,904+59\,904+19\,968=\boxed{139\,776}.\qedhere
\]
\end{proof}

\newpage
\pdfbookmark[2]{Counting monomial sets by inclusion-exclusion}{hbSixInclusion}
\paragraph{Counting by the levels at which the letters agree.}
The recurrence in Proposition~\ref{prop:six-all-sizes} removes the
last level. We give a second calculation of the same polynomial by
keeping all levels and excluding the failures of determination.

\begin{prop}[Inclusion--exclusion for two letters]\label{prop:six-inclusion}
Let $h=2$, $s\ge2$ and $I_s=\{1,\ldots,s-1\}$. For $A\subseteq I_s$
and $0\le r<s$ put $m_r(A)=|\{j\in I_s:j>r,\ j\notin A\}|$.
Then the generating polynomial for determining sets of basis
monomials in $D_{2^s}$ is
\[
 \boxed{\displaystyle
 \mathcal F_s(t)=\sum_{A\subseteq I_s}(-2)^{|A|}
   \prod_{r=0}^{s-1}\left((1+t)^{2^{m_r(A)}}-1\right).}
\]
\end{prop}
\begin{proof}
Write $v_j,w_j$ for the letters of weight $2^j$. As in
Theorem~\ref{thm:six-two-letter-minimum}, a monomial whose least
occupied level is $r$ starts with $v_rw_r$ and contains one letter
at each higher level below $s$. A determining set must have every start. Indeed
$v_j\mapsto v_j+v_{j-1}w_{j-1}$ for $1\le j<s$ moves precisely
the monomials starting at $j$. For each such $j$, the monomials
starting below $j$ must use both letters collectively at $j$ to
detect the two opposite transvections. At $j=1$ this forces start
zero. Conversely these conditions suffice by
Proposition~\ref{prop:six-monomial-criterion}. A test starting at
$j$ avoids every decomposable replacement of weight $2^j$, and
the earlier tests separate the two single letters.

Begin with all selections having at least one test of each start.
For $j\in I_s$ let $E_j$ be the event that the tests starting
below $j$ all use the same letter at $j$. To impose $E_j$ for
every $j\in A$, choose these common letters in $2^{|A|}$ ways.
A test starting at zero records all of them, so these choices
give disjoint families. For start $r$ exactly $m_r(A)$ positions
remain free. The nonempty subsets of the $2^{m_r(A)}$ available
monomials contribute $(1+t)^{2^{m_r(A)}}-1$. The starts are
disjoint and the choices are now independent. Multiplication and
inclusion--exclusion give the formula.
\end{proof}

For example, set $Q_m=(1+t)^{2^m}-1$. At $s=3$ the four terms
corresponding to $\varnothing,\{1\},\{2\},\{1,2\}$ give
\[
 \mathcal F_3(t)=tQ_2Q_1-2tQ_1^2-2t^2Q_1+4t^3
                =6t^4+12t^5+6t^6+t^7 .
\]
Thus $45-18-6+4=25$ of the subsets are determining.

\pdfbookmark[2]{Counting minimum sets in weight four by cycles}{hbSixCycleCount}
\begin{cor}[Counting the labelled cycle families]\label{cor:six-cycle-count}
Let $C_h$ count simple $2$-regular graphs on $h$ labelled vertices.
For $h\ge3$ this is the number of minimum determining monomial sets
in weight four. With $C_0=1$ and $C_1=C_2=0$ we have
\[
 C_h=\sum_{j=3}^h\binom{h-1}{j-1}\frac{(j-1)!}{2}C_{h-j}
 \qquad(h\ge3).
\]
\end{cor}
\begin{proof}
Use Corollary~\ref{cor:six-cycles}. If the cycle containing vertex
one has length $j$, choose its other $j-1$ vertices and list them
in order starting from one. The two orientations give the same
cycle and are distinct since $j\ge3$. The remaining vertices carry
an arbitrary family of cycles. The empty family accounts for $C_0$.
\end{proof}

For $h=3,4,5,6,7$ the counts are $1,3,12,70,465$.
For example, the $70$ families on six letters consist of $60$
six-cycles and $\binom63/2=10$ pairs of triangles.

\newpage
\pdfbookmark[2]{Pointwise stabilizers and the three maximum pair orbits}{hbSixPairStabilizers}
\paragraph{A direct calculation of the pair stabilizers.}
For the rest of the calculation let $h=2$ and $n=8$. Retain the
notation of Proposition~\ref{prop:six-pair-orbit}. Thus $U=V^*$,
$\dim U=2$, $J=\langle b,c\rangle$ is a plane in
$E=\langle a,b,c\rangle$, and
\[
 D_8=ke\oplus W,\qquad W=\operatorname{Hom}_k(U,E),\qquad
 H=\GL(V)\times P_J,\qquad P_J=\{R\in\GL(E):R(J)=J\}.
\]
The following calculation gives the sharp bound independently of
the transitivity argument and identifies the group left undetected
by a pair attaining the bound.

\begin{prop}[Stabilizers of ordered pairs]\label{prop:six-pair-stabilizers}
For a pair meeting $e+W$, let $F\in W$ be its reduced map. The
orders of the pointwise stabilizer and the orbit under $K_7$ are
\begin{center}
\renewcommand{\arraystretch}{1.1}
\begin{tabular}{@{}lrr@{}}
Type of $F$ & Stabilizer order & Orbit size\\ \hline
Zero & $144$ & $64$\\
Rank one, image in $J$ & $16$ & $576$\\
Rank one, image not contained in $J$ & $12$ & $768$\\
Rank two, image $J$ & $24$ & $384$\\
Rank two, image different from $J$ & $4$ & $2304$
\end{tabular}
\end{center}
In the last case the stabilizer is isomorphic to $(\Z/2)^2$.
Exactly $6912$ ordered pairs attain the maximum, in three orbits.
\end{prop}
\begin{proof}
Choose an outside entry $o=e+F_0$ and add it to the other entry
if that too lies outside $W$. Write $A=L^*$. Recall the action from Proposition~\ref{prop:six-pair-orbit},
\[
 \epsilon e+F\longmapsto\epsilon e+RFA+\epsilon\omega,
 \qquad (L,R)\in H,\quad\omega\in W .
\]
For each $(L,R)$ exactly one choice $\omega=F_0+RF_0A$ fixes $o$.
Projection to $(L,R)$ therefore identifies the pair stabilizer with
\[
 H_F=\{(L,R)\in H:RFL^*=F\}.
\]
For $F=0$ this is all of $H$, of order $6\cdot24=144$.

In rank one write $F=t\varphi$ with $0\ne t\in E$ and
$0\ne\varphi\in U^*$. Over $\F_2$ we need $Rt=t$ and
$\varphi A=\varphi$. The second condition gives two choices.
For $t\in J$ there are two changes of basis on $J$ fixing $t$ and
four possible images of $a$. For $t\notin J$ each of the six
basis changes on $J$ extends uniquely by fixing $t$.

In rank two put $I=\im F$. Projection to $R$ identifies $H_F$
with the subgroup of $P_J$ preserving $I$, since then
$A=F^{-1}(R|_I)^{-1}F$ is forced. If $I=J$ this gives $24$
choices. Otherwise take $0\ne t\in I\cap J$, $v\in I\setminus J$
and $w\in J\setminus I$. In the basis $t,v,w$ the maps preserving
both planes are precisely
\[
 t\longmapsto t,\qquad v\longmapsto v+\alpha t,\qquad
 w\longmapsto w+\beta t,\qquad (\alpha,\beta)\in\F_2^2 .
\]
Composition adds the parameters. This proves the group assertion.

Dividing $|K_7|=9216$ by the stabilizer orders gives the table.
Pairs in $W^2$ have at most $144$ images. For each of the three
remaining coset patterns there are $64$ choices of $o$, six
planes $I\ne J$ and six isomorphisms $U\to I$. Thus all
$64\cdot6\cdot6=2304$ maximizing pairs in that pattern form one
orbit, giving $3\cdot2304=6912$ in total.
\end{proof}

\newpage
\pdfbookmark[2]{A classification of reduced pairs by their ranks}{hbSixRankPairs}
\paragraph{A second classification of determining triples.}
After fixing an outside entry, the two remaining tests give maps
$F,G:U\to E$. Their ranks and the positions of their images give
an alternative to counting flags in Theorem~\ref{thm:six-triple-flags}.
As before, $P_J$ preserves the plane $J$ in $E$.

\begin{theorem}[Classification by the ranks of the reduced maps]\label{thm:six-rank-pairs}
An ordered pair $(F,G)$ has trivial pointwise stabilizer in $H$ if
and only if $\im F+\im G=E$ and the appropriate condition below
holds.
\begin{enumerate}
\item In ranks $(1,2)$ let $u$ be the nonzero vector of $\ker F$.
Then $Gu\notin J$ is required. In ranks $(2,1)$ interchange the maps.
\item In ranks $(2,2)$ let $v$ be the nonzero vector of
$\im F\cap\im G$. Then $F^{-1}v\ne G^{-1}v$ or $v\notin J$ is
required. Each inverse is taken on its image.
\end{enumerate}
The counts in ranks $(1,2)$, $(2,1)$ and $(2,2)$ are respectively
$288$, $288$ and $1296$.
\end{theorem}
\begin{proof}
The equations for a stabilizer element, with $A=L^*$, are
\[
 RF=FA^{-1},\qquad RG=GA^{-1}.
\]
If both images lie in a plane $I$, choose $0\ne t\in I\cap J$
and a linear form $f$ with kernel $I$. Then $R=1+tf$ is a
nonidentity involution preserving $J$ and fixing $I$ pointwise,
so $A=1$ suffices. We may therefore assume the images span $E$.
Only the listed ranks are possible, and $A$ determines $R$ uniquely.

\emph{Ranks one and two.}
Write $\im F=kt$ and $I=\im G$, so $E=kt\oplus I$. We must have
$Rt=t$ and $Au=u$. Apart from the identity, the only candidate
for $A$ is the transvection fixing $u$. It gives $FA^{-1}=F$,
since it acts trivially modulo $\ker F$. On $I$ we must take
$R|_I=GA^{-1}G^{-1}$. These prescriptions define an invertible
map of $E$ with $\im(R-1)=kGu$. For any invertible $R$ we have
\[
 R(J)=J\quad\Longleftrightarrow\quad \im(R-1)\subseteq J,
\]
because the only invertible map of $E/J$ is the identity.
Thus the transvection gives an obstruction exactly when $Gu\in J$.

For trivial stabilizer we have six choices of $I\ne J$, four
lines $kt$ outside $I$ and six isomorphisms $G:U\to I$.
Since $I\cap J$ is a line, exactly two choices of $u$ have
$Gu\notin J$. The kernel and image determine
the rank-one map over $\F_2$. This gives $6\cdot4\cdot6\cdot2=288$
pairs and as many in the reverse order.

\emph{Two maps of rank two.}
Here $R$ preserves both planes, so $Rv=v$ and $A$ fixes
$r=F^{-1}v$ and $s=G^{-1}v$. If $r\ne s$, they form a basis and
$A=1$. If $r=s$, the unique nonidentity candidate is the
transvection fixing $r$. The two prescribed maps
$FA^{-1}F^{-1}$ and $GA^{-1}G^{-1}$ agree on $kv$, giving an
invertible map $R$ on the sum. On each plane the image of $R-1$
is $kv$. Thus $R$ preserves $J$ exactly when $v\in J$.

There are $7\cdot6=42$ ordered pairs of distinct planes. For each,
prescribing the preimage of $v$ leaves two choices per isomorphism.
Hence $3\cdot2\cdot2^2=24$ map pairs have distinct preimages and
$3\cdot2^2=12$ have equal ones. Each of the four $v\notin J$ lies
in three planes, giving $4\cdot3\cdot2=24$ ordered plane pairs
where equal preimages also work. The count is
$42\cdot24+24\cdot12=1296$.
\end{proof}

For instance, the column pairs $(a,b),(a,c)$ give a trivial
stabilizer. The preimages of $a$ coincide, but $a\notin J$.
For $(b,a),(b,c)$ the preimages of $b$ coincide and $b\in J$,
as in the second example of Theorem~\ref{thm:six-triple-flags}.

\newpage
\pdfbookmark[2]{Counting triples by the kernel of the combined map}{hbSixKernelCount}
\phantomsection\label{par:kernel-count}
\begin{proof}[Independent count of the triples in Theorem~\ref{thm:six-triple-flags}]
We count surjections with a given kernel directly from the action in
Proposition~\ref{prop:six-pair-orbit}. Over $k=\F_2$ write
$D_8=ke\oplus W$, where $W=\operatorname{Hom}_k(U,E)$,
$\dim U=2$, $\dim E=3$ and $J\subset E$ is a fixed plane.

\emph{Remove the translation.}
An ordered determining triple must meet $e+W$, since translations
fix $W$ pointwise. Choose the nonempty set of positions outside $W$,
then the first such entry $o=e+F_0$ in $64$ ways. Add $o$ to each
remaining outside entry, leaving the inside entries unchanged.
The resulting ordered pair $F,G\in W$ and $o$ recover the triple.
Write the linear action as $F\mapsto RFA$, with
$A=L^*$ and $R$ stabilizing $J$. Fixing $o$ forces the translation
$\omega=F_0+RF_0A$. It remains to count the pairs for which
\[
 R\,T(A\oplus A)=T,\qquad T(x,y)=Fx+Gy,\quad
 A\in\GL(U),\quad R\in P_J
\]
has only the identity solution. If $\im T$ lies in a plane $I$,
take $A=1$ and $R=1+tf$, where $0\ne t\in I\cap J$ and
$f:E\to k$ is a linear form with kernel $I$. Then $R$ fixes $I$
pointwise, preserves $J$ and squares to the identity since $f(t)=0$.
This gives a nonidentity solution.

\emph{Count the quotient isomorphisms.}
For a surjection write $K=\ker T=k(u,v)$. Each of the $15$
lines admits $|\GL_3(k)|=7\cdot6\cdot4=168$ choices of
$\bar T:(U\oplus U)/K\xrightarrow{\sim}E$. A candidate $A$ must
fix $u,v$ individually, since $K$ has just one nonzero vector.
It forces $R=\bar T\,\overline{(A\oplus A)}^{-1}\bar T^{-1}$.
There are $3\cdot2=6$ independent pairs $(u,v)$.
They force $A=1$, hence $R=1$, so every choice of $\bar T$ works.

The remaining nine generators are $(u,0),(0,u),(u,u)$ with $u\ne0$.
There is just one nonidentity $A$ fixing $u$. It adds $u$ to a
complementary basis vector, so $A^{-1}=A$ and $\im(A-1)=ku$.
On the quotient the difference from the identity has image
$M=(ku\oplus ku)/K$, a line. Thus $R$ preserves $J$ exactly when
$\bar T(M)\subseteq J$. Indeed, preservation forces the identity
on the one-dimensional quotient $E/J$, and the converse follows
from $\im(R-1)=\bar T(M)$. To exclude this symmetry, the nonzero
vector of $M$ must land outside $J$. Its seven possible images
occur equally often, by postcomposition with $\GL(E)$.
Four lie outside $J$, leaving $168\cdot4/7=96$ choices per line.

Consequently there are $6\cdot168+9\cdot96=1872$ reduced pairs.
A map $F$ fails to be injective exactly when $K$ lies in the
first copy of $U$, and similarly for $G$ in the second copy.
These two cases contribute $3\cdot96=288$ each, leaving $1296$
with both maps injective. The pair bound excludes repeated entries.
There are seven nonempty sets of outside positions and $64$ choices
of $o$ for each. Dividing by the six orderings gives
\[
 \boxed{\frac{7\cdot64\cdot1872}{6}=139\,776.}
\]
For exactly $r$ entries outside $W$, replace $7$ by $\binom3r$.
This gives $59\,904$, $59\,904$ and $19\,968$ for $r=1,2,3$.
\end{proof}

\newpage
\pdfbookmark[2]{Counting triples by excluding nontrivial symmetries}{hbSixComplementaryCount}
\phantomsection\label{par:complementary-count}
\begin{proof}[Complementary count of the triples in Theorem~\ref{thm:six-triple-flags}]
We count the surjections that admit a nonidentity symmetry.
The key point is that each such surjection will be subtracted
exactly once.

Work over $k=\F_2$ with $\dim U=2$, $\dim E=3$ and $P_J$ the
stabilizer of the plane $J\subset E$. In the action of
Proposition~\ref{prop:six-pair-orbit} the translations fix $W$
pointwise. Thus a determining triple must have an entry in $e+W$.
Fixing the first such entry determines the translation uniquely
for every choice of linear part. Add this entry to each other
outside entry and leave the entries in $W$ unchanged. For the two
resulting tests $F,G:U\to E$ put $T=[F\ G]:U\oplus U\to E$.
We need the identity to be the only solution of
\[
 R\,T(A\oplus A)=T,\qquad A\in\GL(U),\quad R\in P_J .
\]
If $\im T$ lies in a plane $I$, take $A=1$ and $R=1+tf$, where
$0\ne t\in I\cap J$ and $\ker f=I$. Then $R$ fixes $I$ pointwise
and preserves $J$. It is a nonidentity involution since $f(t)=0$.
Hence $T$ must be onto. There are
$(16-1)(16-2)(16-4)=2520$ surjections, by choosing three
independent rows.

\emph{Uniqueness of a nonidentity symmetry.}
The map $A\oplus A$ must fix the unique nonzero vector $(u,v)$
in $\ker T$. At least one of $u,v$ is nonzero. Its stabilizer in
$\GL(U)$ has order two, so at most one $A\ne1$ is possible.
Surjectivity determines $R$ from $A$, and $A=1$ forces $R=1$.

\emph{Possible involutions.}
There are three candidates for $A\ne1$. For each nonzero $p\in U$
the unique nonidentity element fixing $p$ sends a complementary
basis vector $q$ to $q+p$, so its fixed line is precisely $kp$.
Since $A^2=1$, the equation implies
$R^2=1$. If $R=1$, the two-dimensional image of
$(A\oplus A)-1$ would lie in $\ker T$, which has dimension one.
Thus $R-1$ is nonzero and has square zero. Its image lies in its
kernel, so its rank in dimension three is one. Write
\[
 R=1+tf,\qquad 0\ne t\in E,\quad 0\ne f\in E^*,\quad f(t)=0 .
\]
This expression is unique over $k$. If $R$ preserves $J$ it induces
the identity on $E/J$, so $t\in J$. Conversely, $t\in J$ suffices. There are three nonzero $t$ in $J$ and three nonzero
forms annihilating each $t$, giving nine choices of $R$.

\emph{Surjections for a fixed pair.}
Use this basis $p,q$ for $A$. As $R^2=1$, the equation is
equivalent to $FA=RF$ and $GA=RG$. Choose $Fq,Gq$ freely and set
\[
 Fp=(R-1)Fq,\qquad Gp=(R-1)Gq .
\]
These are all solutions, since $(R-1)^2=0$ ensures that $R$ fixes
$Fp$ and $Gp$.
The map $T$ is onto exactly when $Fq,Gq$ project to a basis of
$E/kt$. Necessity follows since $Fp,Gp\in kt$. Conversely, a basis
cannot lie in the line $(\ker f)/kt$, so at least one of $Fp,Gp$
equals $t$. Together the four columns then span $E$.
There are six ordered bases of $E/kt$ and two lifts of each vector,
hence $6\cdot2^2=24$ surjections for each pair of involutions.

By uniqueness the excluded sets are disjoint. The number of
successful reduced pairs and the number of unordered triples are
therefore
\[
 \boxed{2520-3\cdot9\cdot24=1872,\qquad
        \frac{7\cdot64}{6}\,1872=139\,776.}
\]
Indeed there are seven nonempty patterns of outside positions and
$64$ choices of the first outside entry for each. Reversing the
additions recovers the ordered triple uniquely. The pair bound excludes
repetitions, so each unordered triple has six orderings. With exactly
$r$ outside entries the count is $\binom{3}{r}\,64\cdot1872/6$, giving
$59\,904$, $59\,904$ and $19\,968$ for $r=1,2,3$.
\end{proof}

\newpage
\pdfbookmark[2]{The complementary count by ranks}{hbSixRankExclusion}
\paragraph{Which rank pairs does a symmetry exclude?}
The \hyperref[par:complementary-count]{complementary count}
also recovers the three numbers of Theorem~\ref{thm:six-rank-pairs}.
The ranks refer to the ordered reduced pair after fixing the origin
and the order of the other two tests.

\begin{followcor}[The complementary count by ranks]\label{cor:rank-exclusion}
Each of the $27$ nonidentity symmetries in the complementary
count fixes exactly eight surjections $T=[F\ G]$ of each rank type
$(1,2)$, $(2,1)$ and $(2,2)$. The counts for ordered pairs $(F,G)$
are as follows.
\begin{center}
\renewcommand{\arraystretch}{1.15}
\begin{tabular}{@{}lrrr@{}}
$(\rk F,\rk G)$ & \textup{Surjective $T$} & \textup{Excluded} &
\textup{Trivial stabilizer}\\ \hline
$(1,2)$ & $504$  & $216$ & $288$\\
$(2,1)$ & $504$  & $216$ & $288$\\
$(2,2)$ & $1512$ & $216$ & $1296$\\ \hline
\textup{Total} & $2520$ & $648$ & $1872$
\end{tabular}
\end{center}
\end{followcor}
\begin{proof}
Fix $A$ and $R=1+tf$ as in the preceding proof. Take $Ap=p$
and $Aq=q+p$ in a basis of $U$. The images of $Fq,Gq$ in $E/kt$
form an ordered basis. Let $s$ be the unique nonzero vector in
the line $(\ker f)/kt$. The formula
\[
           Fp=f(Fq)t
\]
shows that $F$ has rank one exactly when $Fq$ projects to $s$.
Indeed in that case $Fp=0$ and $Fq\ne0$. Otherwise $Fp=t$ is
independent of $Fq$, since $Fq$ has nonzero image in $E/kt$.
The same reasoning applies to $G$.

Among the six ordered bases of $E/kt$, the vector $s$ occurs
twice first, twice second and twice in neither position. Each basis
has four lifts to $(Fq,Gq)$, all giving the same ranks, since
$f(t)=0$. This gives $2\cdot4=8$ surjections of each type per
symmetry. By uniqueness of the nonidentity symmetry the excluded
sets are disjoint. Thus each rank type accounts for
$27\cdot8=216$ excluded pairs.

It remains to count all surjections in each row. In ranks $(1,2)$
choose the image line of $F$ in seven ways and the surjection onto
it in three ways. Of the seven planes in $E$, three contain that
line, corresponding to the three lines in the quotient by it.
Each of the four remaining planes admits six isomorphisms from $U$.
This gives $7\cdot3\cdot4\cdot6=504$ pairs and the same number
with ranks reversed. In ranks $(2,2)$ the two image planes must be
distinct, giving $7\cdot6\cdot6^2=1512$. No other rank pair can span
$E$. Subtracting the excluded pairs gives the last column.
\end{proof}

As a check, the group $H$ has order $144$. On the surjections the
$1872$ pairs with trivial stabilizer form $13$ orbits of size $144$,
while the $648$ excluded pairs have stabilizer of order two and
form $9$ orbits of size $72$.

\newpage
\pdfbookmark[2]{Counting by the centralizer of a transvection}{hbRankCentralizer}
\begin{proof}[Second proof of the fixed counts in Corollary~\ref{cor:rank-exclusion}]
Fix one of the $27$ pairs $(A,R)$ of involutions in the
\hyperref[par:complementary-count]{complementary count}. Write
$D=A\oplus A$ on $U\oplus U$, with $\ker(A-1)=kp$.
Since $R^2=1$, the equation for $T$ is $TD=RT$.
For a surjection, $D$ fixes the unique nonzero vector of
$K=\ker T$. Thus $K$ is one of the three lines
\[
  k(p,0),\qquad k(0,p),\qquad k(p,p).
\]
Intersecting $K$ with the two coordinate copies of $U$ gives
the respective ranks $(1,2)$, $(2,1)$ and $(2,2)$.

Fix any one of these lines. Since
$\im(D-1)=kp\oplus kp$ contains $K$, the endomorphism induced by
$D-1$ on $(U\oplus U)/K$ has rank one. Thus the induced involution
$D_K$ is a transvection. In dimension three over $k=\F_2$ all
transvections are conjugate. For $R=1+tf$, extend $t$ to a basis of
$\ker f$ and append a vector on which $f$ takes value one. This
gives the same matrix for every transvection. In the full group
$\GL(E)$ there are seven choices of $t$ and three nonzero forms
annihilating it, with no scalar ambiguity. Consequently
\[
 |C_{\GL(E)}(R)|=\frac{|\GL_3(k)|}{7\cdot3}
                =\frac{168}{21}=8.
\]
There is an isomorphism $h:(U\oplus U)/K\to E$ with
$hD_K=Rh$. All others are uniquely $ch$ for $c\in C_{\GL(E)}(R)$.
Here the full centralizer is required. We fixed $R\in P_J$ but
imposed no condition on $h^{-1}(J)$. Composing with the quotient
map gives exactly eight surjections for this $K$. Uniqueness of
the nonidentity symmetry now gives $27\cdot8=216$ exclusions per row.
\end{proof}

\pdfbookmark[2]{Orbits of surjections by rank and size}{hbRankOrbits}
\begin{followcor}[Orbits of ordered reduced pairs]\label{cor:rank-orbits}
The $H$-action on surjections $T=[F\ G]$ has $22$ orbits.
Their distribution by the ranks of the ordered pair is
\begin{center}
\renewcommand{\arraystretch}{1.1}
\begin{tabular}{@{}lrrr@{}}
$(\rk F,\rk G)$ & \textup{Size $144$} & \textup{Size $72$} & \textup{All orbits}\\ \hline
$(1,2)$ & $2$ & $3$ & $5$\\
$(2,1)$ & $2$ & $3$ & $5$\\
$(2,2)$ & $9$ & $3$ & $12$\\ \hline
\textup{Total} & $13$ & $9$ & $22$
\end{tabular}
\end{center}
\end{followcor}
\begin{proof}
Both ranks are invariant under the action. By uniqueness of a
nonidentity symmetry the stabilizer has order one or two.
Orbit--stabilizer applied to Corollary~\ref{cor:rank-exclusion}
gives $288/144=2$, $288/144=2$ and $1296/144=9$ free orbits,
and $216/72=3$ further orbits in each row.
\end{proof}

\paragraph{A check by flags.}
Modulo postcomposition by $P_J$, a surjection is determined by the
flag $K=\ker T\subset S=T^{-1}(J)$ of dimensions one and three.
Choose an isomorphism $(U\oplus U)/K\to E$ taking $S/K$ to $J$.
All such choices differ by a unique element of $P_J$, giving
$24$ maps for each flag. For $K=k(u,v)$
with $u,v$ independent, the six such kernels form one free
$\GL(U)$-orbit. The seven hyperplanes above one representative
give seven free $H$-orbits, all in ranks $(2,2)$.

The remaining kernels form three orbits represented by the lines
in the second proof above, one per rank type. In each case the
stabilizer of $K$ has order two and acts on $(U\oplus U)/K$
by the transvection $D_K$. A plane is fixed precisely when it
contains $\im(D_K-1)$, since the quotient by the plane has
dimension one over $\F_2$. Three planes
are fixed and the other four form two pairs. Thus each rank type
adds three orbits of size $3\cdot24$ and two of size $6\cdot24$.

\newpage
\pdfbookmark[2]{The full centralizer and the plane stabilizer}{hbRankMatrices}
\paragraph{Which centralizer acts on the isomorphisms?}
In the second proof of Corollary~\ref{cor:rank-exclusion} fix
$R=1+tf\in P_J$ as above. Write $e_1=t$, complete it by $e_2$
to a basis of $\ker f$ and choose $e_3$ with $f(e_3)=1$.
Then $R-1$ sends $e_3$ to $e_1$ and kills $e_1,e_2$.
A commuting automorphism preserves the image line and the kernel
plane of $R-1$. Over $\F_2$ it therefore fixes $e_1$ and $f$.
Conversely these two conditions imply commutation. Invertibility
forces the middle diagonal entry to be one, giving
\[
 C_{\GL(E)}(R)=
 \left\{\begin{pmatrix}1&b&d\\0&1&e\\0&0&1\end{pmatrix}
                  : b,d,e\in\F_2\right\}.
\]
This gives eight choices directly. The intersection with $P_J$
depends on the position of $J$. If $J=\ker f$, all eight matrices
preserve $J$. Otherwise $e_3$ may be chosen in $J$ and then
$J=\langle e_1,e_3\rangle$. Preservation of $J$ requires exactly
$e=0$, leaving four matrices. For each of the three nonzero
$t\in J$, just one of the three possible $f$ has kernel $J$.
Thus $|C_{P_J}(R)|$ is eight for three target involutions and
four for the other six. Every intertwiner $h$ is allowed in the
fixed count because its preimage $h^{-1}(J)$ is free to vary.

\pdfbookmark[2]{Coordinates for the 22 orbits}{hbFlagCoordinates}
\paragraph{Coordinates for the flags.}
Let $K=k(u,v)$ and $S=T^{-1}(J)=\ker\ell$ be the flag of a
surjection $T=[F\ G]$. Write $\ell=(\ell_1,\ell_2)$ for the
unique nonzero defining form on $U\oplus U$. For a basis $p,q$
of $U$, set
\[
 x=(\ell_1(p),\ell_2(p)),\qquad y=(\ell_1(q),\ell_2(q)).
\]
Under $T\mapsto RT(A\oplus A)$ the kernel generator becomes
$(A^{-1}u,A^{-1}v)$ and $\ell$ becomes $\ell\circ(A\oplus A)$.
Compute $x,y$ after the normalization below.

\begin{followprop}[Complete orbit coordinates]\label{prop:flag-coordinates}
The $H$-orbits in Corollary~\ref{cor:rank-orbits} are classified
by the following data.
\begin{enumerate}
\item For $u,v$ independent, normalize $(u,v)$ to $(p,q)$.
Each nonzero pair $(x,y)$ with $x_1+y_2=0$ gives one orbit of
size $144$. All seven have ranks $(2,2)$.
\item Otherwise normalize to $(r_1p,r_2p)$ with $0\ne r\in k^2$.
The data are $r$, $x\in r^\perp$ for the standard dot product,
and $y$ modulo $kx$, with $(x,y)\ne(0,0)$.
For each $r$ the three choices with $x=0$ give orbits of size
$72$ and the two with $x\ne0$ give orbits of size $144$.
\end{enumerate}
\end{followprop}
\begin{proof}
Each flag gives one $P_J$-orbit of $24$ maps. In the first case
the basis change is unique and $K\subset S$ says $x_1+y_2=0$.
In the second, incidence says $r\cdot x=0$. The only remaining
nonidentity change sends $q$ to $q+p$, taking $y$ to $y+x$.
It fixes the flag exactly when $x=0$. Otherwise $x$ is the unique
nonzero vector of $r^\perp$ and $k^2/kx$ has two elements.
The three values $(1,0),(0,1),(1,1)$ of $r$ give ranks
$(1,2),(2,1),(2,2)$ respectively by intersection with the
coordinate copies of $U$. This accounts for every flag and gives
the stated sizes by orbit--stabilizer.
\end{proof}

\paragraph{A check by fixed points.}
The identity fixes $504$, $504$ and $1512$ surjections in the
three rank types. In each row the $27$ nonidentity symmetries
with fixed points contribute $27\cdot8=216$ by
Corollary~\ref{cor:rank-exclusion}. Burnside's formula gives
$(504+216)/144=5$ orbits in each of the first two rows and
$(1512+216)/144=12$ in the last. These ranks refer throughout
to ordered reduced pairs with fixed origin.

\newpage
\pdfbookmark[2]{Intrinsic orbit labels and their inverse}{hbFlagIntrinsic}
\paragraph{Reading the coordinates without choosing a basis.}
Let $\lambda$ be the unique nonzero form on $E$ vanishing on $J$.
Thus $\ell=\lambda T$. Package its two components as a map
\[
  D:U\longrightarrow k^2,\qquad
  D(w)=(\ell_1(w),\ell_2(w)).
\]
In the action of $H=\GL(V)\times P_J$ we have $U=V^*$ and
$A=L^*$ for $L\in\GL(V)$. Dualization reverses composition, as
required for the right factor in $RT(A\oplus A)$. In particular
$A$ ranges over all of $\GL(U)$.

\begin{followcor}[Intrinsic labels and reconstruction]\label{cor:intrinsic-flags}
For the surjections of Proposition~\ref{prop:flag-coordinates}
the following data give complete orbit invariants.
\begin{enumerate}
\item For $u,v$ independent, take the ordered pair $D(u),D(v)$.
\item Otherwise write $(u,v)=(r_1w,r_2w)$ with $w\ne0$ and
$r\ne0$. Take $r$ and $x=D(w)$. If $x=0$, also record the line
$\im D$. If $x\ne0$, instead record the single bit indicating
whether $\rk D=2$.
\end{enumerate}
Every admissible label determines a representative up to the action
of $H$.
\end{followcor}
\begin{proof}
Since $\lambda R=\lambda$, the substitution changes $D$ to $DA$
and $(u,v)$ to $(A^{-1}u,A^{-1}v)$. This proves invariance in (1)
and gives the normalized columns of Proposition~\ref{prop:flag-coordinates}.
In (2) the vectors $r,w$ are unique over $\F_2$. Choose $q$
complementary to $w$ and put $y=D(q)$. When $x=0$, the line
$\im D$ has just one nonzero vector, namely $y$. Otherwise
$kx=r^\perp$ by incidence. The bit $r\cdot y$ equals one exactly
when $D$ has rank two, and it distinguishes the two cosets of
$kx$. It is unchanged when $q$ is replaced by $q+w$.

Conversely choose a basis $p,q$ and in (2) take $w=p$.
In (1) use the given columns $x,y$. In (2) take $y$ to be the
nonzero vector of the specified line if $x=0$. If $x\ne0$ and the specified
bit is $\varepsilon$, choose either solution of $r\cdot y=\varepsilon$.
Define $D$ by $D(p)=x$ and $D(q)=y$ and recover $\ell$ from
its coordinate forms. Let $K$ be generated by $(p,q)$ in (1) or by $(r_1p,r_2p)$
in (2). The incidence condition is exactly $K\subseteq\ker\ell$.
Choose an isomorphism $(U\oplus U)/K\to E$ taking the plane
$(\ker\ell)/K$ to $J$ and compose it with the quotient map.
Changing this isomorphism amounts to postcomposition by $P_J$.
The basis and coset choices give precisely the source changes
already accounted for in Proposition~\ref{prop:flag-coordinates}.
\end{proof}

\paragraph{The diagonal case.}
Take $r=x=(1,1)$, $w=p$ and $J=\{(a,b,0):a,b\in k\}$.
With columns $Fp,Fq,Gp,Gq$, consider
\[
 T_0=\begin{pmatrix}0&1&0&0\\0&0&0&1\\1&0&1&0\end{pmatrix},
 \qquad
 T_1=\begin{pmatrix}0&1&0&0\\0&0&0&1\\1&1&1&0\end{pmatrix}.
\]
Both have kernel $k(p,p)$ and ranks $(2,2)$. Their last rows give
$y=(0,0)$ and $y=(1,0)$ respectively. Thus $r\cdot y$ is zero
for $T_0$ and one for $T_1$. Hence the two matrices
represent distinct orbits of size $144$ and exhaust the possibilities
for this $r$ and nonzero $x$.

\newpage
\pdfbookmark[2]{Determining three-dimensional subspaces and their bases}{hbSixDeterminingSpaces}
\paragraph{Counting the spans before their bases.}
The pointwise stabilizer of any set of vectors is the pointwise
stabilizer of its span. Call a subspace of $D_8$ \emph{determining}
if this stabilizer in $K_7$ is trivial. We can now recover the count
in Theorem~\ref{thm:six-triple-flags} without choosing an order on
the tests.

\begin{theorem}[Determining three-dimensional subspaces]\label{thm:six-determining-spaces}
Let $\mathcal D$ be the set of determining three-dimensional
subspaces of $D_8$. A three-dimensional subspace $M$ belongs to
$\mathcal D$ if and
only if $M\not\subseteq W$ and the plane $P=M\cap W$ has trivial
pointwise stabilizer in $H$. There are $312$ such planes $P$ and
$16$ determining subspaces above each. The unordered determining
triples are precisely the unordered bases of these subspaces. Thus
\[
 \boxed{|\mathcal D|=312\cdot16=4992,\qquad
        \#\{\text{determining triples}\}=4992\cdot28=139\,776.}
\]
\end{theorem}
\begin{proof}
Translations fix $W$ pointwise, so $M\subseteq W$ cannot be
determining. Otherwise $\dim(M\cap W)=2$ since $W$ has codimension
one. Choose $o=e+F_0\in M$ and write $M=P\oplus ko$. Each
$(L,R)\in H$ fixing $P$ pointwise lifts uniquely to an element
fixing $M$ pointwise by taking $\omega=F_0+RF_0L^*$.
Replacing $F_0$ by $F_0+p$ for $p\in P$ leaves this expression
unchanged, since $RpL^*=p$. This proves the criterion intrinsically.

By Theorem~\ref{thm:six-rank-pairs} the number of ordered pairs
in $W$ with trivial pointwise stabilizer in $H$ is
$288+288+1296=1872$. Each such pair is independent, since a single
map has nontrivial stabilizer by the calculation in
Proposition~\ref{prop:six-pair-stabilizers}. Each plane has
$(4-1)(4-2)=6$ ordered bases. Thus there are $1872/6=312$
admissible planes. For each one the assignment
\[
 W/P\longrightarrow\{M:\dim M=3,\ M\cap W=P\},\qquad
 F_0+P\longmapsto P+k(e+F_0)
\]
is bijective. Indeed the outside entries of the resulting space
form exactly $e+F_0+P$. This gives $64/4=16$ spaces per plane.

A dependent triple would have the same pointwise stabilizer as at
most two of its entries, which cannot determine the action by
Proposition~\ref{prop:six-pair-orbit}. Hence every determining
triple is a basis of a unique determining space. Conversely every
basis of such a space works. Each has $(8-1)(8-2)(8-4)/3!=28$
unordered bases.
\end{proof}

\emph{Independence of the origin in the flag criterion.}
For a basis of $M$ the two reduced maps form a basis of $P$.
More generally, for any triple meeting $e+W$, swapping the two
remaining entries exchanges $F,G$. To change the origin from $o$
to $o+F$, swap first if necessary. The old origin reduces to $F$,
and the other reduced map stays $G$ or becomes $G+F$ according as
its original entry lies in $W$ or in $e+W$. These operations
precompose $T$ in Theorem~\ref{thm:six-triple-flags} by invertible
maps of $U\oplus U$ with scalar blocks. Each preserves every
$\ell\oplus\ell$, so surjectivity and the flag test are unchanged.

\emph{Refinement by the number of outside entries.}
In each $M$ the four outside points form a coset of $P$. With one
outside point choose two distinct nonzero points of $P$. With two
outside points choose a nonzero point of $P$ different from their
sum. Any three distinct outside points form a basis, since their
sum is outside $W$ and hence nonzero. This gives
\begin{center}
\renewcommand{\arraystretch}{1.1}
\begin{tabular}{@{}crr@{}}
Entries outside $W$ & Unordered bases per $M$ & All triples\\ \hline
$1$ & $4\binom32=12$ & $59\,904$\\
$2$ & $\binom42\cdot2=12$ & $59\,904$\\
$3$ & $\binom43=4$ & $19\,968$
\end{tabular}
\end{center}

\clearpage
\section{The 34 sections and their agreement}\label{app:sections}

We return to the small block of Corollary~\ref{cor:six-full-group}.
Here $\rho:S_3\times S_4\to S_3$ is the first projection.
We compare its sections first with the section defined by
divided powers and then with each other.

\begin{cor}[The 34 sections for $h=n=2$]\label{cor:six-sections}
In Corollary~\ref{cor:six-full-group} the restriction $\rho$ has
exactly $34$ group sections. Under conjugation by $\ker\rho$ they
form four orbits of sizes $1,6,3,24$. Precisely one section
preserves all divided powers on weight one.
\end{cor}
\begin{proof}
A section is $U\mapsto(U,\varphi(U))$ for a homomorphism
$\varphi:S_3\to S_4$. There is one trivial map. The alternating
subgroup is the only proper nontrivial normal subgroup of $S_3$,
so every other noninjective map factors through the sign and
selects one of six transpositions or three double transpositions.

A subgroup of order six fixes a point. An orbit of size four is
impossible, and two orbits of size two would give order at most
four. Thus the image of an embedding is one of the four point
stabilizers. Each admits six isomorphisms from $S_3$, obtained by
sending two generating transpositions to any ordered pair of
distinct transpositions. The total is $1+6+3+4\cdot6=34$.

The kernel conjugates $\varphi$ in $S_4$. Each involution type is a
single conjugacy class. The embeddings form one orbit since $S_4$
is transitive on the four points and each stabilizer acts transitively
by conjugation on the six ordered pairs just described.

By Proposition~\ref{prop:six-section} only the section with
$\varphi=\eta$ preserves divided powers. The three divided squares
$u,w,u+w+p$ form a basis with sum $p$. The form $\ell$ taking value one
on each therefore satisfies $\ell(p)=1$. Its stabilizer contains
$\eta(S_3)$ and equals it since both have order six.
\end{proof}

\begin{proof}[Independent classification by generators and centralizers]
Take $r=(123)$ and $t=(12)$ in $S_3$. The relations
$r^3=t^2=1$ and $trt^{-1}=r^{-1}$ suffice since they reduce every
word to one of the six forms $r^it^j$, $0\le i<3$, $0\le j<2$.
Put $a=\varphi(r)$, $b=\varphi(t)$. If $a=1$, then $b$ is the
identity or one of nine involutions. Otherwise $a$ is one of
eight three-cycles. A permutation inverting $a$ fixes its unique
fixed point and transposes two letters in its support. Each $a$
therefore allows three choices of $b$, giving $10+8\cdot3=34$.

The stabilizer of the section in $\ker\rho$ is the common
centralizer of $a,b$ in $S_4$. For $a=1$ its order is $24$, $4$
or $8$ according as $b$ is trivial, a transposition or a double
transposition. Indeed one can permute a moved pair and its
complement independently, or flip either of two pairs and
interchange the pairs. For $a\ne1$ its centralizer is $\langle a\rangle$,
of which only the identity commutes with $b$. The orbit sizes
$1,6,3,24$ exhaust the four cases. Finally, compatibility prescribes
the action on the basis of three divided squares and hence forces
$\varphi=\eta$.
\end{proof}

\newpage
\begin{cor}[Agreement with the distinguished section]\label{cor:six-agreement}
For a section with second component $\varphi$, let
$H_\varphi=\{U\in S_3:\varphi(U)=\eta(U)\}$. This subgroup
consists of the elements at which the section preserves all
divided powers on weight one. Its distribution is
\[
 \begin{array}{c|rrrr}
 |H_\varphi| & 1 & 2 & 3 & 6\\ \hline
 \text{Number of sections} &19&12&2&1
 \end{array}
\]
\end{cor}
\begin{proof}
The equalizer of two homomorphisms is a subgroup, and
Proposition~\ref{prop:six-section} gives the compatibility criterion.
The $24$ embeddings are parametrized without repetition by
conjugating $\eta$ by elements of $S_4$. For a fixed transposition
$t$, the element $\eta(t)$ is a transposition in a point stabilizer.
Exactly four embeddings agree there, by its centralizer order,
and one sign map agrees there as well. Excluding $\eta$ leaves
four maps with $H_\varphi=\langle t\rangle$, since any larger
subgroup containing $t$ is $S_3$. This gives $3\cdot4=12$.
At a three-cycle only embeddings can agree, and its image has
centralizer of order three. Removing $\eta$ leaves two maps
agreeing on the unique subgroup of order three. Only $\eta$
agrees everywhere, leaving $34-12-2-1=19$ with trivial equalizer.
\end{proof}

Thus compatibility singles out one section even among the
six maps $\varphi$ with image $\eta(S_3)$.

\pdfbookmark[2]{Pairwise agreement among the 34 sections}{hbSixPairwise}
\begin{cor}[Pairwise agreement of sections]\label{cor:six-pairwise}
In the setting of Corollary~\ref{cor:six-sections}, identify a
section with its second component $\varphi:S_3\to S_4$ and put
\[
 H(\varphi,\psi)=\{U\in S_3:\varphi(U)=\psi(U)\}.
\]
For each fixed $\varphi$ the last four columns give the numbers of
sections $\psi$ with the indicated agreement order, including
$\psi=\varphi$.
\begin{center}
\upshape
\renewcommand{\arraystretch}{1.13}
\begin{tabular}{@{}lr|rrrr@{}}
 & Choices of & \multicolumn{4}{c}{$|H(\varphi,\psi)|$}\\
 Type of $\varphi$ & $\varphi$ & $1$ & $2$ & $3$ & $6$\\
 \hline
 Trivial & 1 & 24 & 0 & 9 & 1\\
 Sign through a transposition & 6 & 12 & 12 & 9 & 1\\
 Sign through a double transposition & 3 & 24 & 0 & 9 & 1\\
 Embedding & 24 & 19 & 12 & 2 & 1
\end{tabular}
\end{center}
Among unordered pairs of distinct sections the numbers with
agreement orders $1,2,3$ are $312,180,69$, respectively.
\end{cor}
\begin{proof}
For $u\in S_3$ let $c_u(b)$ count the homomorphisms $\psi$ with
$\psi(u)=b$. Fix a transposition $t$ and a three-cycle $r$.
By Corollary~\ref{cor:six-sections}, the ten noninjective maps
comprise the trivial map and the nine maps through the sign with
nontrivial image. On $t$ they take the ten distinct values of
order dividing two. On $r$ they are all trivial.

The $24$ embeddings are obtained by conjugating $\eta$,
once for each element of $S_4$. The elements $\eta(t)$ and
$\eta(r)$ are a transposition and a three-cycle. For each
possible image of the same cycle type the conjugating elements
form a coset of the corresponding centralizer, of order four or
three, respectively. Adding the noninjective maps gives
\[
 \begin{array}{c|rrrr}
 b & 1 & \text{transposition} & \text{double transposition}
   & \text{three-cycle}\\ \hline
 c_t(b)&1&5&1&0\\
 c_r(b)&10&0&0&3
 \end{array}
\]
where each entry counts maps for one specified $b$. All other
values are zero.

For $\psi\ne\varphi$ the equalizer is a proper subgroup of $S_3$.
If it contains $t$, it is $\langle t\rangle$. If it contains $r$,
it is $\langle r\rangle$. There are three subgroups of order two
and one of order three. Since all transpositions are conjugate,
the counts of orders two and three for a fixed $\varphi$ are
\[
 3\bigl(c_t(\varphi(t))-1\bigr)
 \qquad\text{and}\qquad c_r(\varphi(r))-1 .
\]
The subtraction removes $\varphi$ itself. Subtracting both counts
from $33$ gives the order-one column. For example, if $\varphi$
factors through the sign with image generated by a transposition,
the two counts are $3(5-1)=12$ and $10-1=9$, leaving $12$
trivial equalizers. The row for $\varphi=\eta$ recovers
Corollary~\ref{cor:six-agreement}.

Weighting the first three agreement columns by the number of
choices of $\varphi$ gives $624,360,138$ ordered pairs of distinct
sections. Dividing by two gives the asserted counts, whose sum is
$\binom{34}{2}=561$.
\end{proof}

\pdfbookmark[2]{Refined agreement counts by fixed points of the two actions}{hbSixRefinedPairs}
\paragraph{Counting pairs by their actions on four points.}
The total counts in Corollary~\ref{cor:six-pairwise} can also be
obtained directly from the evaluation fibres. Write $N_i$ for the
number of unordered pairs of distinct maps with equalizer of order
$i$. For any finite target group, two distinct homomorphisms from
$S_3$ agreeing on a transposition or a three-cycle have precisely
the subgroup it generates as equalizer. Fix a transposition $t$
and a three-cycle $r$. With $c_u(b)$ denoting the number of maps
taking $u$ to $b$, we count pairs within each fibre once for each
subgroup of order two or three. For target $S_4$ we obtain
\[
 \begin{aligned}
 N_2&=3\sum_{b\in S_4}\binom{c_t(b)}2
     =3\cdot6\binom52=180,\\
 N_3&=\sum_{b\in S_4}\binom{c_r(b)}2
     =\binom{10}2+8\binom32=69 .
 \end{aligned}
\]
The three transpositions give equal counts by conjugacy, whereas
$r$ and $r^{-1}$ impose the same condition. This leaves $312$ pairs
with trivial equalizer.

\newpage
We now give an independent count that also records whether the
two images of $S_3$ are the same point stabilizer.

\begin{cor}[Agreement by type of pair]\label{cor:six-refined-pairs}
For $h=n=2$, classify each section by its second component as in
Corollary~\ref{cor:six-pairwise}. The numbers of unordered pairs of
distinct sections are as follows.
\begin{center}
\upshape
\renewcommand{\arraystretch}{1.13}
\begin{tabular}{@{}l|rrr|r@{}}
 &\multicolumn{3}{c|}{$|H(\varphi,\psi)|$}&\\
 Type of pair & $1$ & $2$ & $3$ & Total\\ \hline
 Both noninjective &0&0&45&45\\
 Exactly one embedding &168&72&0&240\\
 Embeddings with the same fixed point &0&36&24&60\\
 Embeddings with different fixed points &144&72&0&216\\ \hline
 Total &312&180&69&561
\end{tabular}
\end{center}
\end{cor}
\begin{proof}
The ten noninjective maps agree on $A_3$ and any two distinct ones
disagree on every transposition. This gives $\binom{10}2=45$ pairs.
For each embedding, the three images of the transpositions specify
three distinct sign maps, each agreeing with it on a subgroup of
order two. The other seven noninjective maps agree with it only at
the identity. Thus the mixed pairs contribute $24\cdot3=72$ and
$24\cdot7=168$, respectively.

If $\varphi,\psi$ are embeddings with the same fixed point, their
common image is its stabilizer. Their equalizer is the fixed subgroup of
$\varphi^{-1}\psi\in\Aut(S_3)$, where the inverse is taken on that
image. All automorphisms of $S_3$ are inner, since they permute
the three transpositions faithfully and conjugation realizes all
six permutations. For fixed $\varphi$ the five other isomorphisms
therefore give three centralizers of order two and two of order
three. This gives $24\cdot3/2=36$ and $24\cdot2/2=24$ pairs.

For different fixed points the two image groups intersect in the
order-two subgroup permuting the two remaining letters. Let $b$
be its transposition. For fixed $\varphi$ and each of the three
other fixed points, exactly two of the six isomorphisms $\psi$
send $\varphi^{-1}(b)$ to $b$, since a second generating
transposition has two possible images. The remaining four
give trivial equalizers. Dividing by two gives $24\cdot3\cdot2/2=72$
pairs of order two and $24\cdot3\cdot4/2=144$ of order one.
\end{proof}

\clearpage
\small
\phantomsection

\end{document}